\documentclass[11pt,a4paper,openany,notitlepage]{report}
\usepackage[utf8]{inputenc}
\usepackage[T1]{fontenc}
\usepackage[margin=2.6cm]{geometry}
\usepackage{amsmath}   
\usepackage{amssymb}
\usepackage{amsthm}
\usepackage{bm}
\usepackage{graphicx}
\usepackage{booktabs}
\usepackage{xcolor}
\usepackage{enumitem}
\usepackage{tikz}
\usetikzlibrary{arrows.meta,positioning,calc,decorations.pathmorphing,decorations.markings,decorations.pathreplacing}
\usepackage{pgfplots}\pgfplotsset{compat=1.16}\usepgfplotslibrary{groupplots}
\usepackage{cite}
\usepackage[colorlinks=true,linkcolor=blue!50!black,citecolor=green!40!black,urlcolor=blue!50!black]{hyperref}

\newtheorem{theorem}{Theorem}[section]
\newtheorem{proposition}[theorem]{Proposition}
\newtheorem{lemma}[theorem]{Lemma}
\newtheorem{corollary}[theorem]{Corollary}
\theoremstyle{definition}
\newtheorem{remark}[theorem]{Remark}

\numberwithin{equation}{section}
\usepackage{etoolbox,xpatch}
\xpatchcmd{\proof}{\itshape}{\bfseries}{}{\PackageWarning{deltaBEM}{proof heading not patched}}
\newcommand{\proofstep}[1]{\par\addvspace{\smallskipamount}\noindent\emph{#1}\enspace\ignorespaces}
\newenvironment{hypcheck}{\begin{enumerate}[label=\emph{Hypothesis \textup{(\alph*)}.},wide,leftmargin=\parindent,labelindent=\parindent,itemsep=\smallskipamount,topsep=\smallskipamount]}{\end{enumerate}}
\newcounter{proofstepno}
\newcommand{\step}[1]{\refstepcounter{proofstepno}\proofstep{Step \theproofstepno: #1}}
\AtBeginEnvironment{proof}{\setcounter{proofstepno}{0}}

\newcommand{\bs}{\boldsymbol}
\newcommand{\avg}[1]{\bs{\{}#1\bs{\}}_h}   
\newcommand{\DD}{{\mathrm D}}
\newcommand{\EE}[1]{{\mathrm E_{#1}}}
\newcommand{\HH}{{\mathrm H}}
\renewcommand{\AA}{{\mathrm A}}
\newcommand{\VV}{{\mathrm V}}
\newcommand{\WW}{{\mathrm W}}
\newcommand{\KK}{{\mathrm K}}
\newcommand{\JJ}{{\mathrm J}}
\newcommand{\II}{{\mathrm I}}
\newcommand{\Vn}{{\mathrm V_{\bs n}}}        
\newcommand{\R}{\mathbb R}
\newcommand{\C}{\mathbb C}
\newcommand{\Z}{\mathbb Z}
\newcommand{\PDO}{\Psi}
\newcommand{\DO}{\mathcal P}                 
\newcommand{\Qm}{\mathrm Q_{1/24}}             
\newcommand{\Qh}{\mathcal Q_h}
\newcommand{\bQh}{\breve{\mathcal Q}_h}
\newcommand{\Dh}{\mathcal D_h}
\newcommand{\Eh}{\mathcal E_h}
\newcommand{\Fh}{\mathcal F_h}
\newcommand{\Th}{\mathcal I_h}   
\newcommand{\Uh}{\mathcal U_h}
\newcommand{\spC}{\mathcal C_\star}
\newcommand{\sumN}[1]{\sum_{#1=1}^N}
\renewcommand{\imath}{\mathrm i}
\newcommand{\SL}{\mathrm{SL}}
\newcommand{\DL}{\mathrm{DL}}
\newcommand{\LambdaN}{\Lambda_N}
\newcommand{\eqexp}{\stackrel{\text{\rm exp}}{=}}
\newcommand{\PA}{\mathrm P_{\AA}}
\newcommand{\LA}[1]{\mathrm L^{\AA}_{#1}}
\newcommand{\ulC}{\underline C}
\newcommand{\dist}{\mathcal D'}
\newcommand{\Dcal}{\mathcal D}
\DeclareMathOperator{\sinc}{sinc}

\DeclareRobustCommand{\new}{\bgroup\color{red}\let\next=}
\DeclareRobustCommand{\fmdef}[1]{\raisebox{1.5\ht\strutbox}[0pt][0pt]{\hypertarget{fm:#1}{}}\textup{(#1)}}
\DeclareRobustCommand{\fmanchor}[1]{\raisebox{1.5\ht\strutbox}[0pt][0pt]{\hypertarget{fm:#1}{}}}
\DeclareRobustCommand{\fm}[1]{\hyperlink{fm:#1}{\textup{(#1)}}}
\newcommand{\Dg}[1]{[#1]_h}
\newcommand{\notes}[1]{\ignorespaces}
\newcommand{\plan}[1]{\ignorespaces}

\title{A theory of deltaBEM for the Helmholtz Calder\'on calculus on smooth domains in $\mathbb{R}^2$:\\
	stability and convergence }
\author{V\'\i ctor Dom\'\i nguez\thanks{Departamento de Estad\'{\i}stica, Inform\'atica y Matem\'aticas, Universidad P\'ublica de Navarra, Campus de Tudela, 31500 Tudela, Spain, and Institute for Advanced Materials and Mathematics (INAMAT$^2$), Universidad P\'ublica de Navarra, 31006 Pamplona, Spain. E-mail: \texttt{victor.dominguez@unavarra.es}}
	\and Francisco-Javier Sayas\thanks{Department of Mathematical Sciences, University of Delaware, Newark, DE 19716, USA. Deceased, April 2019.}}
\date{December 23, 2026}

\usepackage{placeins}
\begin{document}
\maketitle

\begin{abstract}
deltaBEM is a fully discrete boundary element method for integral equations on smooth closed curves in the plane. The trial spaces consist of piecewise constant functions for Dirichlet-type unknowns and Dirac deltas for Neumann-type ones, on a uniform grid. Equations posed in Dirichlet terms are tested with Dirac deltas, and those posed in Neumann terms with piecewise constants, in both cases on companion meshes shifted by one sixth of the mesh size and weighted by a mixing parameter $a\in(\tfrac12,1]$. The deltas act purely by point evaluation, while a simple look-around quadrature formula reduces every remaining integral---both on the trial and on the test side---to a short linear combination of nodal values. Thus the method requires only point evaluations of the kernels, and four matrices serve all the standard boundary integral formulations of the Helmholtz equation. We give the first complete analysis of the third-order method (originally introduced in \cite{DoLuSa:2014b} and later extended to elasticity \cite{DoSaSa:2015}): uniform stability in a scale of periodic Sobolev spaces, third-order convergence for the densities, their nodal values and the potentials, and asymptotic error expansions that justify Richardson extrapolation. These expansions also show that the order is sharp: the leading term in $h^3$ is explicit and does not vanish in general, so the method is of order three, and not higher. The analysis is carried out for generic classes of periodic pseudodifferential operators, covering direct, indirect and combined formulations for Dirichlet, Neumann and Robin problems at once.
\end{abstract}

{\small

}

\begin{center}\small\itshape
Dedicated to the memory of Francisco-Javier ``Pancho'' Sayas (1968--2019).
\end{center}
{\small\tableofcontents}
{\small\listoffigures}
{\small\listoftables}

\chapter{Introduction}\label{sec:intro}

Time-harmonic acoustic scattering by a smooth obstacle in the plane, with sound-soft (Dirichlet), sound-hard (Neumann) or impedance (Robin) boundary conditions, is one of the classical testing grounds for boundary integral equations \cite{CoKr:2013,Nedelec:2001,HsWe:2008,SaSc:2011,Steinbach:2008}. A single boundary value problem can be recast in many ways: as a direct formulation for the missing Cauchy datum or an indirect one for a layer density; as a first-kind equation with the single layer or hypersingular operator, or a second-kind equation with the double layer operator or its adjoint; or, to avoid spurious resonances, as a combined Brakhage--Werner or Burton--Miller formulation \cite{BrWe1965,BurMil:1971,CoKr:1998,ChGrLaSp:2012}, uniquely solvable for every wave number. All of these equations are built from the same four operators of the Calder\'on calculus and the two layer potentials. A discretization that handles all four operators on the same footing, with the same building blocks, \`a la LEGO, and the same order of accuracy, can therefore serve every formulation at once.

deltaBEM, introduced more than a decade ago \cite{DoLuSa:2014b,DoSaSa:2015}, is such a discretization. After parametrizing and uniformly sampling the boundary curve, we approximate Neumann-type unknowns (single layer densities) by combinations of Dirac deltas at the nodes, and Dirichlet-type unknowns (double layer densities) by piecewise constant functions on the grid. The equations are tested by averaged point evaluations at observation nodes shifted by one sixth of the mesh size from the sampled points. On the implementation side, the user only assembles four matrices---filled with point values of the fundamental solution and its gradient---together with a handful of sparse circulant matrices with fixed entries. There is no singular integration of the kernels, no kernel splitting, and no diagonal correction: the only quadrature is the look-around rule, which uses kernel values at the nodes. The four matrices are assembled in about fifty lines of MATLAB \cite{deltaBEM2027} (Section \ref{sec:method}). In practice, deltaBEM owes its existence to the suite developed by F.-J. Sayas, his students and his collaborators \cite{deltaBEM2019}, which implemented the full discrete Calder\'on calculus and made it available to everyone; the merit of deltaBEM as a usable tool is theirs. The experiments in this work are run with a new version, deltaBEM 2027 \cite{deltaBEM2027}, which extends the original package, runs in MATLAB and GNU Octave, contains the scripts producing every table and figure of Section \ref{sec:num}, and will be maintained by the first author as companion software. Across all the formulations mentioned above, deltaBEM was observed to converge with order three in the densities, their nodal values and the potentials, with errors admitting Richardson extrapolation. Proving this is the purpose of the present work.

The two discrete spaces are chosen to work together: differentiation maps piecewise constant functions directly to Dirac deltas. By Maue's formula \eqref{eq:ops:W}, the hypersingular operator is $-\DD\VV\DD$ plus a term of lower order, where $\DD$ is the parameter derivative and $\VV$ is the single layer operator, whose kernel has a logarithmic singularity. When it is applied to piecewise constant functions and tested with piecewise constant functions on a shifted mesh, one derivative can be moved to the test function by duality; both derivatives then turn piecewise constants into Dirac deltas, and all that remains is the evaluation of the kernel of $\VV$ at pairs of breakpoints. Its principal part is therefore discretized simply as a single layer operator on a shifted grid, with no quadrature at all (Remark \ref{rem:spaces}). What is a priori the most delicate operator of the Calder\'on calculus becomes one of the simplest.

How does deltaBEM compare with existing boundary element methods? Galerkin and collocation methods with splines \cite{ArWe:1985,HsWe:2008,SaSc:2011} enjoy a complete theory, but require integrating singular kernels in one or two dimensions. Galerkin and Petrov--Galerkin schemes with trigonometric polynomials \cite{Arnold:1983,SaVa:2002} converge exponentially on smooth curves, yet still face singular integrals during assembly. Nystr\"om methods that combine the Kussmaul--Martensen rule for the logarithmic part of the kernel with the trapezoidal rule for its smooth part \cite{Kussmaul:1969,Martensen:1963,Kress:2014,Atkinson:1997} are also spectrally accurate and straightforward to code, but they rely on that explicit splitting of the kernel---a splitting that changes from equation to equation; for the hypersingular operator, Maue's formula leads to a third, Cauchy-singular term with its own quadrature rule \cite{Kress:1995}. High-order Nystr\"om schemes using corrected quadratures or local expansions \cite{BrKu:2001,HaBaMaYo:2014,KlBaGrOn:2013} share that difficulty to varying degrees. Many of these methods achieve higher order than deltaBEM, at the price of singular integration or kernel-specific quadratures. This is the main weakness of deltaBEM: its order is three, and no more. It is mitigated by the asymptotic expansions of the error, which justify Richardson extrapolation: one step raises the order of the potentials to four, and to five for the single layer formulation; further steps, which we do not analyze, raise it again at the cost of more terms of the expansions (Section \ref{sec:num}). In exchange, relying only on kernel evaluations makes it robust where kernel splitting is not, as for the complex wave numbers of convolution quadrature (see below).

Only the quadrature methods discussed next match the simplicity of assembly of deltaBEM. In Kress's Nystr\"om method \cite{Kress:1995,Kress:2014}, unknowns and equations live on the same uniform grid, and the discretizations of all four Calder\'on operators are mutually compatible, so that the discrete operators can be multiplied as blocks, for instance to precondition or to solve transmission problems; this was analyzed in \cite{BoTuDo:2016,DoTu:2016}, with superalgebraic convergence for analytic curves. deltaBEM pursues the same compatibility but faces a harder constraint: Dirichlet-type unknowns are piecewise constants whose breakpoints are shifted by half a step from the nodes of the Neumann-type deltas, and the equations are tested on up to four additional grids (two when the hypersingular operator is absent), namely the observation nodes and, for the hypersingular operator, the shifted breakpoints.

Closer in spirit are qualocation \cite{ChSl:1990,Sloan:2000}, where the outer integrals of a Petrov--Galerkin scheme are replaced by quadrature rules (though the kernel must still be integrated against the trial functions), and the fully discrete quadrature methods of Sloan and Burn \cite{SlBu:1992} and Saranen, Schroderus and Sloan \cite{SaSl:1992,SaSc:1993}. Their analysis in the framework of periodic pseudodifferential operators \cite{SaVa:2002} serves as the model for ours, and the observation nodes at one sixth of the mesh size already appear in \cite{SlBu:1992,SaSl:1992,SaSc:1993} as the zero of the periodic logarithm. In fact, the closest antecedent to deltaBEM is the third-order method of Sloan and Burn \cite{SlBu:1992} for the logarithmic-kernel equation, which uses Dirac deltas as trial functions and evaluates the test integrals at one sixth and five sixths of each subinterval. Our analytical strategy---combining consistency expansions with a discrete inf-sup condition to derive asymptotic error expansions rather than mere norm bounds---was developed for spline Galerkin, collocation, Petrov--Galerkin and qualocation methods \cite{CrSa:1998,CeSa:2001,DoSa:2001a,DoSa:2003,Dominguez:2000}, and later adapted to delta and delta-spline methods \cite{CeDoSa:2002,RaSa:2008,DoRaSa:2008}, with Dirac deltas as trial functions going back to \cite{RuSa:1987}.

For the hypersingular operator, the idea of discretizing $-\DD\VV\DD$ plus a term of lower order via nodal differences of the kernel matrix and a quadrature rule for the remainder was introduced and analyzed at order two in \cite{DoLuSa:2014}. Paired with the quadrature method of Saranen and Schroderus \cite{SaSc:1993}, it produced the second-order fully discrete Calder\'on calculus of \cite{DoLuSa:2014a}, a precursor halfway between the earlier delta methods and deltaBEM; there, some proofs were only sketched, and stability followed from known results for the two constituent discretizations. The third-order deltaBEM was then introduced in \cite{DoLuSa:2014b} and soon applied to the elastic wave equation \cite{DoSaSa:2015} as well as to the spatial discretization of convolution quadrature for the wave equation \cite{DoLuSa:2014b,DoGa:2026}. In \cite{DoGa:2026}, where the Laplace-domain problems involve complex wave numbers, deltaBEM was chosen precisely because it avoids splitting the kernel into singular and regular parts---a splitting that suffers from severe cancellation for those wave numbers. It also forms the basis for a recent extension to three-dimensional axisymmetric domains \cite{DoTu:2026}. The history of these ideas is recounted in the \hyperref[sec:postscript]{Postscript}.

Two features set deltaBEM apart: all four operators of the Calder\'on calculus are discretized with the same ingredients and to the same order, and the non-conformity is pushed to the extreme, with both trial and test spaces built from point objects so that nothing beyond point evaluations is computed exactly. Crucially, the averaging at the observation nodes that delivers third-order accuracy breaks the structure on which the stability of the second-order method rested. Both the consistency expansions and the inf-sup conditions therefore have to be established from scratch in a fully discrete setting (Sections \ref{sec:cons} and \ref{sec:stab}, Appendix \ref{app:F}).

Until now, a rigorous analysis of the third-order method \cite{DoLuSa:2014b,DoSaSa:2015} was missing. In \cite{DoLuSa:2014b}, the scheme was derived from formal Taylor and Euler--Maclaurin expansions of the averaged kernel evaluations and validated numerically, with no proofs---not even of consistency---and nothing on stability; the elasticity paper \cite{DoSaSa:2015} relied on the same formal arguments. Those heuristics were nonetheless remarkably effective: they yielded both the mass-matrix weight $b=\frac{7-6a}{18}$, which ties the discretization of the identity to the mixing parameter $a$, and the choice $a=\frac56$ for elasticity.

This text provides the first complete analysis of deltaBEM for all the Helmholtz formulations above. Specifically, we establish:
\begin{enumerate}[nosep,label=\textup{(\alph*)}]
\item uniform stability in $h$, across a scale of periodic Sobolev spaces, for the four discrete sesquilinear forms of the method---those of the identity, the logarithmic operators, the hypersingular operators, and the identity plus a logarithmic operator (Section \ref{sec:stab});
\item third-order convergence for the densities in weak Sobolev norms ($H^{-1}$ for Dirac deltas, $L^2$ for piecewise constants), for their nodal values, and for the postprocessed potentials, together with asymptotic error expansions for the densities and potentials and the leading error term for the nodal values, both for indirect formulations and for direct formulations with computed right-hand sides (Section \ref{sec:conv}). The expansions also show that the order is sharp: the leading term in $h^3$ is explicit and does not vanish in general, so the method is of order three, and not higher;
\item the application of these results to all fifteen exterior and interior Helmholtz formulations (Dirichlet, Neumann and Robin; direct, indirect and combined), under the sole requirement that the continuous equation be uniquely solvable (Section \ref{sec:helmholtz});
\item the exact role of the mixing parameter $a$ weighting the observation nodes: every $a\in(\frac12,1]$ works, whereas $a=\frac12$ fails (contrary to \cite{DoSaSa:2015}, where $[\frac12,1]$ was thought admissible for acoustics, at $a=\frac12$ the test spaces lose one dimension for even $N$ and the matrices become singular), and the value $a=\frac56$ used in \cite{DoLuSa:2014b,DoSaSa:2015} is only needed when the Hilbert transform itself, an operator of order zero, enters the equations, as in singular integral equations and elasticity. That case, though a natural continuation of this work, is deferred to a companion paper \cite{DoSa:2026}. For the Helmholtz equation, $a=1$ is the natural a priori choice: it uses only the two observation nodes $t_i\pm\frac h6$, it is the admissible value farthest from the degenerate one $a=\frac12$, and the value of $a$ that minimizes the error depends on the wave number and is not known in advance (Section \ref{sec:num}).
\end{enumerate}
Transmission problems are not analyzed in full either; their analysis follows the same lines and is sketched at the end of Section \ref{sec:helmholtz}. The analysis is asymptotic in $h$ for a fixed wave number: its constants are not explicit in $k$, and it says nothing about the high-frequency regime. Curves with corners, which would require graded meshes, are also outside its scope.

Nothing in the analysis is tied to the Helmholtz kernel. Following \cite{SaVa:2002,DoSa:2001,DoSa:2003}, we work with generic classes of periodic pseudodifferential operators defined by asymptotic expansions in terms of the Hilbert transform and antiderivatives. Since these classes encompass all the Helmholtz operators, consistency and stability are proved once at the abstract level, and the Helmholtz formulations are read off at the end. Our toolkit combines the Fourier analysis of the discrete spaces (whose elements are characterized by the aliasing of their Fourier coefficients) with asymptotic expansions of averaged evaluations of logarithmic operators applied to discrete projections. These expansions are written in terms of Bernoulli functions and their Hilbert transforms, in the spirit of \cite{DoSa:2001,CeDoSa:2002}, which explains where each constant of the method comes from. For stability, an explicit Fourier representation of the discrete model logarithmic form reduces the inf-sup condition to the positivity of a series function $F(a,x)$, which holds precisely when $a>\frac12$; a compact perturbation argument then lifts this stability, across the Sobolev scale, to general operators without requiring explicit constants.

We have tried to make the exposition as self-contained as possible. Some of the tools we rely on are standard in the boundary integral literature, while others appeared in the papers that led to deltaBEM. We give references for all of them, and include proofs whenever they are short or illuminate the techniques used here. Moreover, several key ingredients---notably the pseudodifferential expansions and the error expansions for the optimal projection onto piecewise constants---are scattered across papers spanning two decades, with varying notation and hypotheses; we have chosen to restate them, and in most cases reprove them, in the exact form needed here.

Several tables and figures in the text serve not as results but as roadmaps. The ideas behind deltaBEM are simple once understood, yet they combine in many ways---fifteen formulations, four matrices, two types of unknowns and of test functionals---so we include guides to help the reader keep track of them. Figure \ref{fig:blocks} shows the building blocks of the method and Figure \ref{fig:roadmap} the structure of the analysis; Table \ref{tab:symbols} collects the symbols used in the Fourier proofs; Tables \ref{tab:cons:map} and \ref{tab:stab:map} map the consistency and stability results to the forms they apply to; and Tables \ref{tab:helm} and \ref{tab:helm:comb} assign each Helmholtz formulation to the generic scheme that covers it.

The remainder of the text is organized as follows. Chapter \ref{part:method} sets up the problem and the method: Section \ref{sec:bie} recalls the continuous and parametrized boundary integral formulations, Section \ref{sec:method} details the discretization and what is actually computed, and Section \ref{sec:glance} looks at the scheme as a whole. Chapter \ref{part:analysis} develops the theory, presenting the main result and analytical framework (Section \ref{sec:analysis}), consistency (Section \ref{sec:cons}), the abstract convergence theorem (Section \ref{sec:conv:abstract}) and stability (Section \ref{sec:stab}). Chapter \ref{part:results} turns to the applications: convergence for the generic equations (Section \ref{sec:conv}), the fifteen Helmholtz formulations (Section \ref{sec:helmholtz}) and numerical experiments (Section \ref{sec:num}). We close with conclusions in Chapter \ref{sec:conclusions}, followed by three appendices proving the positivity of $F(a,\cdot)$, a technical lemma on the averaged discrete spaces (Lemma \ref{lemma:separation}), and the expansion theorem (Theorem \ref{th:expDh}).

\chapter{The deltaBEM for the Helmholtz equation}\label{part:method}

Before turning to the analysis, we set up the continuous problem and its discretization. Section \ref{sec:bie} recalls the boundary integral formulations of the interior and exterior Helmholtz problems, first on the curve and then transported to the parameter domain, where all the analysis takes place. Section \ref{sec:method} presents deltaBEM itself: the discrete spaces, the averaged evaluations used for testing, the four matrices shared by every equation, and the resulting linear systems. Finally, Section \ref{sec:glance} looks at the method as a whole, summarizing its building blocks and recasting it as a Petrov--Galerkin scheme---the form in which it will be analyzed in Chapter \ref{part:analysis}.

\section{Boundary integral equations}\label{sec:bie}

\subsection{Boundary integral equations on \texorpdfstring{$\Gamma$}{Gamma}}\label{sec:bie:gamma}

\subsubsection{Helmholtz problems, layer potentials and boundary integral equations}\label{sec:bie:geom}

\begin{figure}[ht]
\centering
\begin{tikzpicture}[>=Stealth]
\def\curve{plot[smooth cycle,tension=0.8] coordinates {(0,1.2) (1.3,0.9) (1.6,-0.3) (0.6,-1.1) (-0.9,-0.9) (-1.4,0.2)}}
\begin{scope}
  \draw[thick,fill=gray!15] \curve;
  \node[align=center] at (0.1,0.05) {$\Omega_-$\\[2pt] $k_-$};
  \node[align=center] at (2.3,1.1) {$\Omega_+$\\[2pt] $k_+$};
  \node at (-1.55,-0.95) {$\Gamma$};
  \draw[->,thick] (1.6,-0.3) -- ++(0.75,-0.26) node[right] {$\bs\nu$};
  \node at (0.1,-1.75) {(a)};
\end{scope}
\begin{scope}[xshift=7.4cm]
  \draw[thick,fill=gray!15] \curve;
  \node at (0.1,0.05) {$U^-$};
  \node at (2.3,1.1) {$U^+$};
  \node at (-1.55,-0.95) {$\Gamma$};
  \draw[->,thick,gray,decorate,decoration={snake,amplitude=2pt,segment length=8pt,post length=5pt}] (-3.0,2.0) -- (-1.45,0.95);
  \node[gray] at (-1.5,1.8) {$U^{\rm inc}$};
  \node at (0.1,-1.75) {(b)};
\end{scope}
\end{tikzpicture}
\caption[Geometry and unknown fields]{(a) The geometry: the curve $\Gamma$ encloses $\Omega_-$, $\Omega_+$ is the exterior domain and $\bs\nu$ points towards $\Omega_+$; in the transmission problem \eqref{eq:transmission} the wave number is $k_\pm$ in $\Omega_\pm$ (the interior and exterior problems \eqref{eq:bvp} are dealt with separately, and we simply write $k$ for $k_-$ or $k_+$). (b) The unknown fields: $U^-$ in $\Omega_-$ and $U^+$ in $\Omega_+$ (the interior and exterior problems have only one of them, written $U$). In scattering, the data come from an incident wave $U^{\rm inc}$, and $U^+$ is the scattered field.}\label{fig:domains}
\end{figure}
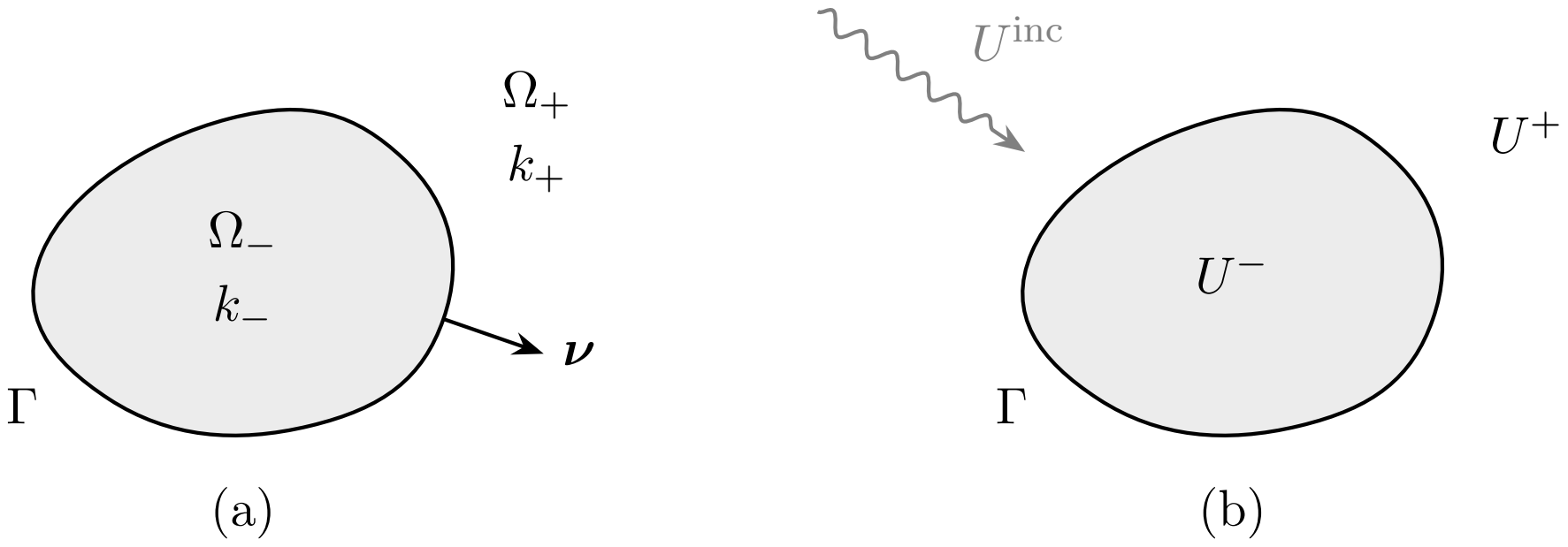

\paragraph{Geometry and boundary value problems.} Let $\Gamma$ be a smooth ($\mathcal C^\infty$) simple closed curve in the plane. We write $\Omega_-$ for the bounded domain enclosed by $\Gamma$, and $\Omega_+:=\R^2\setminus\overline{\Omega_-}$ for the exterior domain, so that $\Gamma=\partial\Omega_\pm$. The unit normal vector on $\Gamma$ pointing towards $\Omega_+$ is denoted $\bs\nu$. We denote by $\gamma^\pm$ and $\partial_\nu^\pm$ the trace and the normal derivative (with respect to $\bs\nu$) on $\Gamma$ taken from $\Omega_\pm$ (Figure \ref{fig:domains}).

Let $k\in\C\setminus(-\infty,0]$ with $\mathrm{Im}\,k\ge0$ be the wave number. The case $k>0$ is that of time-harmonic acoustics with the time convention $e^{-\imath\omega t}$; complex wave numbers with $\mathrm{Im}\,k>0$ appear when the method is used as the spatial discretization of a Convolution Quadrature scheme for the wave equation \cite{Sayas:2016,BaSa:2022,DoLuSa:2014b,DoSaSa:2015}. For $\mathrm{Im}\,k>0$ the equations of Table \ref{tab:bie} below are uniquely solvable, and the analysis of this text covers them with no change (all constants are allowed to depend on $k$; see Remark \ref{rem:helm:k}). The combined formulations of Table \ref{tab:combined} are only needed for $k>0$. We consider the exterior and interior Dirichlet and Neumann problems: given $g$ or $\lambda$ on $\Gamma$, find $U$ such that
\begin{equation}\label{eq:bvp}
\Delta U+k^2U=0\ \text{ in }\Omega_\pm,\qquad
\gamma^\pm U=g\quad\text{(Dirichlet)}\qquad\text{or}\qquad \partial_\nu^\pm U=\lambda\quad\text{(Neumann)},
\end{equation}
where, for the exterior problem, $U$ is additionally required to be radiating. For $k>0$ this is the Sommerfeld radiation condition
\[
\partial_rU-\imath kU=o(r^{-1/2}),\qquad r=|\bs z|\to\infty .
\]
For $\mathrm{Im}\,k>0$ it is simply the requirement that $U$ be bounded, and $U$ then decays exponentially. The exterior problems are uniquely solvable for every such $k$ \cite[Chapter 3]{CoKr:1998}. The interior Dirichlet (resp. Neumann) problem is uniquely solvable if and only if $k^2$ is not a Dirichlet (resp. Neumann) eigenvalue of $-\Delta$ in $\Omega_-$. This never happens if $\mathrm{Im}\,k>0$, since these eigenvalues are real and nonnegative.

\paragraph{Layer potentials and boundary integral operators.} Let
\begin{equation}\label{eq:Phik}
\Phi_k(\bs z):=\tfrac{\imath}4 H_0^{(1)}(k|\bs z|),\qquad \bs z\in\R^2\setminus\{\bs 0\},
\end{equation}
be the radiating fundamental solution of the Helmholtz equation, where $H_n^{(1)}$ is the Hankel function of the first kind and order $n$. We will use the identity $(H_0^{(1)})'=-H_1^{(1)}$, so that
\[
\nabla\Phi_k(\bs z)=-\tfrac{\imath k}4 H_1^{(1)}(k|\bs z|)\frac{\bs z}{|\bs z|}.
\]
For densities $\lambda,f:\Gamma\to\C$ the single and double layer potentials are
\begin{equation}\label{eq:potGamma}
(\SL_\Gamma\lambda)(\bs z):=\int_\Gamma\Phi_k(\bs z-\bs y)\lambda(\bs y)\,\mathrm d\sigma_{\bs y},\qquad
(\DL_\Gamma f)(\bs z):=\int_\Gamma\partial_{\bs\nu(\bs y)}\Phi_k(\bs z-\bs y)\,f(\bs y)\,\mathrm d\sigma_{\bs y},\qquad \bs z\in\R^2\setminus\Gamma,
\end{equation}
where $\partial_{\bs\nu(\bs y)}\Phi_k(\bs z-\bs y)=\bs\nu(\bs y)\cdot\nabla_{\bs y}[\Phi_k(\bs z-\bs y)]=\tfrac{\imath k}4H_1^{(1)}(k|\bs z-\bs y|)\frac{(\bs z-\bs y)\cdot\bs\nu(\bs y)}{|\bs z-\bs y|}$. Both potentials are radiating solutions of the Helmholtz equation in $\Omega_-\cup\Omega_+$. The four boundary integral operators are
\begin{equation}\label{eq:opsGamma}
\begin{alignedat}{6}
(\VV_\Gamma\lambda)(\bs x)&:=\int_\Gamma\Phi_k(\bs x-\bs y)\lambda(\bs y)\,\mathrm d\sigma_{\bs y},
&\quad
(\KK_\Gamma f)(\bs x)&:=\int_\Gamma\partial_{\bs\nu(\bs y)}\Phi_k(\bs x-\bs y)\,f(\bs y)\,\mathrm d\sigma_{\bs y},\\
(\KK_\Gamma^\top\lambda)(\bs x)&:=\int_\Gamma\partial_{\bs\nu(\bs x)}\Phi_k(\bs x-\bs y)\,\lambda(\bs y)\,\mathrm d\sigma_{\bs y},
&\quad
\WW_\Gamma f&:=-\partial_\nu^\pm\DL_\Gamma f,
\end{alignedat}
\quad \bs x\in\Gamma,
\end{equation}
(single layer, double layer, adjoint double layer and hypersingular operators), related to the potentials through the jump relations
\begin{equation}\label{eq:jumpsGamma}
\gamma^\pm\SL_\Gamma\lambda=\VV_\Gamma\lambda,\qquad
\partial_\nu^\pm\SL_\Gamma\lambda=\mp\tfrac12\lambda+\KK_\Gamma^\top\lambda,\qquad
\gamma^\pm\DL_\Gamma f=\pm\tfrac12f+\KK_\Gamma f,\qquad
\partial_\nu^\pm\DL_\Gamma f=-\WW_\Gamma f.
\end{equation}
The hypersingular operator is never evaluated as such: it is only used through its weak form (Maue's formula; see \cite[Lemma 2.5.6]{SaVa:2002} or \cite{Nedelec:2001})
\begin{equation}\label{eq:MaueGamma}
\begin{aligned}
\int_\Gamma(\WW_\Gamma f)\,\overline g\,\mathrm d\sigma
=\ &\int_\Gamma\int_\Gamma\Phi_k(\bs x-\bs y)\,\partial_{\bs\tau}f(\bs y)\,\overline{\partial_{\bs\tau}g(\bs x)}\,\mathrm d\sigma_{\bs y}\mathrm d\sigma_{\bs x}\\
&-k^2\int_\Gamma\int_\Gamma\Phi_k(\bs x-\bs y)\,\bs\nu(\bs x)\cdot\bs\nu(\bs y)\,f(\bs y)\,\overline{g(\bs x)}\,\mathrm d\sigma_{\bs y}\mathrm d\sigma_{\bs x},
\end{aligned}
\end{equation}
where $\partial_{\bs\tau}$ is the tangential derivative ($\bs\tau$ is the unit tangent vector, so that $\partial_{\bs\tau}$ is the derivative with respect to arc length). The operators $\KK_\Gamma$ and $\KK_\Gamma^\top$ are transposes of each other, and $\VV_\Gamma$, $\WW_\Gamma$ are symmetric, with respect to the \emph{bilinear} form $\int_\Gamma f\lambda\,\mathrm d\sigma$ (their kernels are complex symmetric, not Hermitian).

If $U$ is a solution of the Helmholtz equation in $\Omega_\pm$ (radiating if in $\Omega_+$, and smooth enough up to the boundary), with Cauchy data $g:=\gamma^\pm U$, $\lambda:=\partial_\nu^\pm U$, then
\begin{equation}\label{eq:reprGamma}
U=\pm\big(\DL_\Gamma g-\SL_\Gamma\lambda\big)\quad\text{in }\Omega_\pm,
\end{equation}
and taking traces and normal derivatives in \eqref{eq:reprGamma} with \eqref{eq:jumpsGamma} we obtain the first and second Calder\'on identities
\begin{subequations}
	\label{eq:CalderonGamma}
\begin{align}
(\mp\tfrac12\II+\KK_\Gamma)g-\VV_\Gamma\lambda\ &=\ 0,
	\label{eq:CalderonGamma:01}\\
\WW_\Gamma g+(\pm\tfrac12\II+\KK_\Gamma^\top)\lambda \ &=\ 0 
	\label{eq:CalderonGamma:02}.
\end{align}
\end{subequations}
Here, as in \eqref{eq:reprGamma}, the upper and lower signs correspond to the exterior and the interior domain, respectively.

\paragraph{Boundary integral equations.} Table \ref{tab:bie} collects the boundary integral equations for the problems \eqref{eq:bvp} that will be discretized in this text. The \emph{indirect} formulations look for $U$ as a layer potential with an unknown density, and the equation is the boundary condition written with the jump relations \eqref{eq:jumpsGamma}. The \emph{direct} formulations use the representation \eqref{eq:reprGamma} and one of the Calder\'on identities \eqref{eq:CalderonGamma} to obtain the missing Cauchy datum from the given one. In both cases, the only difference between the exterior and the interior problems is the sign of the identity terms; the method of Section \ref{sec:method} uses the same matrices for both.

\begin{table}[ht]
\centering
\renewcommand{\arraystretch}{1.35}
\small
\begin{tabular}{llll}
\toprule
 & Equation & Unknown & Solution in $\Omega_\pm$ \\
\midrule
\multicolumn{4}{l}{\emph{Indirect formulations}}\\
\fmdef{iD1} & $\VV_\Gamma\eta=g$ & $\eta$ Neumann-type & $U=\SL_\Gamma\eta$\\
\fmdef{iD2} & $(\pm\tfrac12\II+\KK_\Gamma)f=g$ & $f$ Dirichlet-type & $U=\DL_\Gamma f$\\
\fmdef{iN1} & $(\mp\tfrac12\II+\KK_\Gamma^\top)\eta=\lambda$ & $\eta$ Neumann-type & $U=\SL_\Gamma\eta$\\
\fmdef{iN2} & $\WW_\Gamma f=-\lambda$ & $f$ Dirichlet-type & $U=\DL_\Gamma f$\\
\multicolumn{4}{l}{\emph{Direct formulations} ($g=\gamma^\pm U$, $\lambda=\partial_\nu^\pm U$)}\\
\fmdef{dD1} & $\VV_\Gamma\lambda=(\mp\tfrac12\II+\KK_\Gamma)g$ & $\lambda=\partial_\nu^\pm U$ & $U=\pm(\DL_\Gamma g-\SL_\Gamma\lambda)$ \\
\fmdef{dD2} & $(\pm\tfrac12\II+\KK_\Gamma^\top)\lambda=-\WW_\Gamma g$ & $\lambda=\partial_\nu^\pm U$ & $U=\pm(\DL_\Gamma g-\SL_\Gamma\lambda)$ \\
\fmdef{dN1} & $(\mp\tfrac12\II+\KK_\Gamma)g=\VV_\Gamma\lambda$ & $g=\gamma^\pm U$ & $U=\pm(\DL_\Gamma g-\SL_\Gamma\lambda)$\\
\fmdef{dN2} & $\WW_\Gamma g=-(\pm\tfrac12\II+\KK_\Gamma^\top)\lambda$ & $g=\gamma^\pm U$ & $U=\pm(\DL_\Gamma g-\SL_\Gamma\lambda)$\\
\bottomrule
\end{tabular}
\caption[Boundary integral equations (Dirichlet and Neumann problems)]{Boundary integral equations for the exterior (upper signs) and interior (lower signs) Dirichlet ($\gamma^\pm U=g$) and Neumann ($\partial_\nu^\pm U=\lambda$) problems \eqref{eq:bvp}. The labels Dirichlet-type and Neumann-type refer to the Sobolev regularity of the unknowns ($H^{1/2}(\Gamma)$ and $H^{-1/2}(\Gamma)$ respectively, see Section \ref{sec:bie:eqs}) and will decide how they are discretized. The labels are those of \cite{DoLuSa:2014b} and of the deltaBEM code (where they are written (iD01), \dots, (dN02)): for the exterior problems, the equations with index 1 fail exactly at the Dirichlet eigenvalues of $\Omega_-$ and those with index 2 at the Neumann eigenvalues (Theorem \ref{prop:solvability}). }\label{tab:bie}
\end{table}

\paragraph{Robin problems.} The Robin (impedance) problems replace the boundary condition in \eqref{eq:bvp} by
\begin{equation}\label{eq:robin}
\partial_\nu^\pm U+\mu_\Gamma\,\gamma^\pm U=\ell\quad\text{on }\Gamma,
\end{equation}
with $\mu_\Gamma:\Gamma\to\C$ smooth, typically a constant. In the equations of this section a function also denotes the operator of multiplication by it, as in $\KK_\Gamma^\top\mu_\Gamma g=\KK_\Gamma^\top(\mu_\Gamma g)$; from the discretization rules of Section \ref{sec:method:eqs} on, where these multipliers are handled as operators, they are written in boldface. The Robin problems are solved by the direct method: the representation \eqref{eq:reprGamma} holds with $\lambda=\ell-\mu_\Gamma g$, and each of the two Calder\'on identities \eqref{eq:CalderonGamma} gives an equation for the missing Cauchy datum.

With the first identity \eqref{eq:CalderonGamma:01} and $g=\mu_\Gamma^{-1}(\ell-\lambda)$, which requires $\mu_\Gamma\ne0$ on $\Gamma$, the unknown is $\lambda$:
\[
(\mp\tfrac12\II+\KK_\Gamma)\mu_\Gamma^{-1}\lambda+\VV_\Gamma\lambda=(\mp\tfrac12\II+\KK_\Gamma)\mu_\Gamma^{-1}\ell .
\]
The unknown appears divided by the coefficient, and it is convenient to take $p:=\mu_\Gamma^{-1}\lambda=\mu_\Gamma^{-1}\ell-g$ as the unknown:
\begin{equation}\label{eq:robin1:bie}\tag{R1}
\begin{gathered}
\fmanchor{R1}\big(\mp\tfrac12\II+\KK_\Gamma+\VV_\Gamma\mu_\Gamma\big)p=(\mp\tfrac12\II+\KK_\Gamma)\mu_\Gamma^{-1}\ell,\\
U=\pm\big(\DL_\Gamma(\mu_\Gamma^{-1}\ell-p)-\SL_\Gamma(\mu_\Gamma p)\big),\qquad \partial_\nu^\pm U = \mu_\Gamma p .
\end{gathered}
\end{equation}
Although $\lambda$ is of Neumann type, $p$ differs from $g$ by the smooth datum $\mu_\Gamma^{-1}\ell$ and has the regularity of $g$: it is a Dirichlet-type unknown, and \fm{R1} is a second kind equation of the same class as \fm{dN1}, with the perturbation $\KK_\Gamma+\VV_\Gamma\mu_\Gamma$.

The second identity \eqref{eq:CalderonGamma:02}, with $\lambda=\ell-\mu_\Gamma g$ and the unknown $g=\gamma^\pm U$, yields
\begin{equation}\label{eq:robin:bie}\tag{R2}
\begin{gathered}
\fmanchor{R2}\big(\WW_\Gamma-(\pm\tfrac12\II+\KK_\Gamma^\top)\mu_\Gamma\big)g=-(\pm\tfrac12\II+\KK_\Gamma^\top)\ell,\\
U=\pm(\DL_\Gamma g-\SL_\Gamma\lambda),\qquad\lambda=\ell-\mu_\Gamma g .
\end{gathered}
\end{equation}
The operator is the hypersingular operator plus a zero order term with a variable coefficient, $\mp\frac12\mu_\Gamma$, plus an operator of lower order, as in \fm{dN2}.

\paragraph{Combined formulations for the exterior problems.} The equations of Table \ref{tab:bie} for the exterior problems fail to be uniquely solvable when $k^2$ is an eigenvalue of the interior Laplacian (see Theorem \ref{prop:solvability}), although the exterior problems themselves are \emph{always} uniquely solvable. These exceptional wave numbers are the \emph{spurious resonances}. The classical remedy is to combine the single and double layer potentials (Brakhage--Werner \cite{BrWe1965}, indirect) or the two Calder\'on identities (Burton--Miller \cite{BurMil:1971}, direct) with a coupling parameter. Table \ref{tab:combined} lists the four resulting equations, and the Burton--Miller equation for the Robin problem. In it, $\alpha_\Gamma:\Gamma\to(0,\infty)$ is a smooth positive function. The combined formulations only make sense for the exterior problems. For the interior ones, the exceptional values of $k$ in Table \ref{tab:bie} are the true eigenvalues of the boundary value problem, and there is nothing to remove. In the direct formulations \fm{BM-D} and \fm{BM-N}, the pair $(g,\lambda)$ must be the Cauchy data of a radiating solution of the Helmholtz equation in $\Omega_+$. The equations are combinations of the two exterior Calder\'on identities \eqref{eq:CalderonGamma}: \fm{BM-D} is the first identity minus $\imath\alpha_\Gamma$ times the second, and \fm{BM-N} is the second identity minus $\imath\alpha_\Gamma$ times the first. In both, the right-hand side is computed from the given datum. For the Robin problem \eqref{eq:robin}, \fm{BM-N} with $\lambda=\ell-\mu_\Gamma g$ is the equation \fm{BM-R} of Table \ref{tab:combined}; if $\mathrm{Im}\,\mu_\Gamma\ge0$, it is uniquely solvable for every $k>0$ (Theorem \ref{prop:solvability}\ref{item:prop:solvability:e}).

\begin{table}[ht]
\centering
\renewcommand{\arraystretch}{1.35}
\footnotesize
\begin{tabular}{@{}l@{\ }l@{\quad}l@{\quad}l@{}}
\toprule
 & Equation & Unknown & Solution in $\Omega_+$ \\
\midrule
\multicolumn{4}{l}{\emph{Indirect formulations} (Brakhage--Werner)}\\
\fmdef{BW-D} & $(\tfrac12\II+\KK_\Gamma-\imath\VV_\Gamma\alpha_\Gamma)f=g$ & $f$ Dirichlet-type & $U=\DL_\Gamma f-\imath\SL_\Gamma(\alpha_\Gamma f)$\\
\fmdef{BW-N} & $(\WW_\Gamma-\tfrac{\imath}2\alpha_\Gamma+\imath\KK_\Gamma^\top\alpha_\Gamma)f=-\lambda$ & $f$ Dirichlet-type & $U=\DL_\Gamma f-\imath\SL_\Gamma(\alpha_\Gamma f)$\\
\multicolumn{4}{l}{\emph{Direct formulations} (Burton--Miller; $g=\gamma^+U$, $\lambda=\partial_\nu^+U$)}\\
\fmdef{BM-D} & $\big(\VV_\Gamma+\imath\alpha_\Gamma(\tfrac12\II+\KK_\Gamma^\top)\big)\lambda=(-\tfrac12\II+\KK_\Gamma)g-\imath\alpha_\Gamma\WW_\Gamma g$ & $\lambda=\partial_\nu^+U$ & $U=\DL_\Gamma g-\SL_\Gamma\lambda$\\
\fmdef{BM-N} & $\big(\WW_\Gamma+\imath\alpha_\Gamma(\tfrac12\II-\KK_\Gamma)\big)g=-(\tfrac12\II+\KK_\Gamma^\top)\lambda-\imath\alpha_\Gamma\VV_\Gamma\lambda$ & $g=\gamma^+U$ & $U=\DL_\Gamma g-\SL_\Gamma\lambda$\\
\fmdef{BM-R} & \begin{tabular}[t]{@{}l@{}}$\big(\WW_\Gamma-(\tfrac12\II+\KK_\Gamma^\top)\mu_\Gamma+\imath\alpha_\Gamma(\tfrac12\II-\KK_\Gamma-\VV_\Gamma\mu_\Gamma)\big)g$\\ $\quad=-(\tfrac12\II+\KK_\Gamma^\top)\ell-\imath\alpha_\Gamma\VV_\Gamma\ell$\end{tabular} & $g=\gamma^+U$ & \begin{tabular}[t]{@{}l@{}}$U=\DL_\Gamma g-\SL_\Gamma\lambda$,\\ $\lambda=\ell-\mu_\Gamma g$\end{tabular}\\
\bottomrule
\end{tabular}
\caption[Combined boundary integral equations]{Combined boundary integral equations for the exterior Dirichlet ($\gamma^+U=g$), Neumann ($\partial_\nu^+U=\lambda$) and Robin ($\partial_\nu^+U+\mu_\Gamma\gamma^+U=\ell$, \eqref{eq:robin}) problems, with a smooth coupling function $\alpha_\Gamma:\Gamma\to(0,\infty)$. }\label{tab:combined}
\end{table}

\begin{remark}[the coupling function]\label{rem:alpha}
In the classical formulations \cite{BrWe1965,BurMil:1971,CoKr:1998} the coupling parameter is a constant, $\alpha_\Gamma\equiv\alpha\in\R\setminus\{0\}$. We allow a positive function because the combined formulations mix Dirichlet- and Neumann-type quantities. In the parametrized framework of Section \ref{sec:bie:param} the Jacobian is hidden in the Neumann-type quantities, and a suitable non-constant $\alpha_\Gamma$ (Remark \ref{rem:weighted}) keeps it out of the equations. Theorem \ref{prop:solvability}\ref{item:prop:solvability:c} holds for every smooth positive $\alpha_\Gamma$ when $k>0$, and the regularity of $\alpha_\Gamma$ only matters for the regularity of the solution.
\end{remark}

\paragraph{Transmission problems.} Boundary integral formulations where all four operators appear at once, with two different wave numbers, arise in transmission problems, and it is there that a discretization treating the four operators uniformly shows its full strength. Let $k_+:=k$, let $k_-\in\C\setminus(-\infty,0]$ with $\mathrm{Im}\,k_-\ge0$ be a second wave number, and let $\rho>0$ be a constant. The transmission problem is: given $g$ (Dirichlet-type) and $\lambda$ (Neumann-type),  find $U^+$ in $\Omega_+$ and $U^-$ in $\Omega_-$ (Figure \ref{fig:domains}) such that
\begin{equation}\label{eq:transmission}
\left|\begin{array}{ll}
\Delta U^++k_+^2U^+=0\ \text{ in }\Omega_+, & U^+\text{ radiating},\\[2pt]
\Delta U^-+k_-^2U^-=0\ \text{ in }\Omega_-, & \\[2pt]
\gamma^-U^--\gamma^+U^+=g, & \rho\,\partial_\nu^-U^--\partial_\nu^+U^+=\lambda .
\end{array}\right.
\end{equation}
Under mild conditions on $k_\pm$ and $\rho$, which hold in practice, it is uniquely solvable \cite{KrRo:1978,CoSt:1985}. We tag the operators and potentials with the wave number they are built with: $\VV_\Gamma^\pm$, $\KK_\Gamma^\pm$, $\KK_\Gamma^{\top,\pm}$, $\WW_\Gamma^\pm$, $\SL_\Gamma^\pm$, $\DL_\Gamma^\pm$ correspond to $k_\pm$. We consider two formulations, and for each of them two cases: general data $(g,\lambda)$, and data coming from an incident wave, the case of scattering, where the right-hand sides simplify. The \emph{direct} symmetric formulation of Costabel--Stephan \cite{CoSt:1985} (see also \cite{LaRaSa:2009} and \cite[Section 6]{DoLuSa:2014a}) has as unknowns the interior Cauchy data 
\[ 
f:=\gamma^-U^- \text{ (Dirichlet-type)} \quad \text{and} \quad  \eta:=\rho\,\partial_\nu^-U^- \text{ (Neumann-type)},
\]
so that the exterior Cauchy data are  
\[  
\gamma^+U^+=f-g,\quad \partial_\nu^+U^+=\eta-\lambda.
\]
By \eqref{eq:CalderonGamma}, the Cauchy data of $U^+$ (first line) and of $U^-$ (second line) satisfy the four Calder\'on identities
\begin{alignat*}{2}
(-\tfrac12\II+\KK_\Gamma^+)(f-g)-\VV_\Gamma^+(\eta-\lambda)&=0,&\qquad
\WW_\Gamma^+(f-g)+(\tfrac12\II+\KK_\Gamma^{\top,+})(\eta-\lambda)&=0,\\
(\tfrac12\II+\KK_\Gamma^-)f-\rho^{-1}\VV_\Gamma^-\eta&=0,&\qquad
\WW_\Gamma^-f+(-\tfrac12\II+\KK_\Gamma^{\top,-})\rho^{-1}\eta&=0 .
\end{alignat*}
The first row of \eqref{eq:CS} is the sum of the two Neumann-type identities (right column), the one of $U^-$ multiplied by $\rho$. The second row is the sum of the two Dirichlet-type identities (left column), with the sign changed. This gives
\begin{equation}\label{eq:CS}\tag{CS}
\begin{bmatrix}\WW_\Gamma^++\rho\,\WW_\Gamma^- & \KK_\Gamma^{\top,+}+\KK_\Gamma^{\top,-}\\[1mm] -\KK_\Gamma^+-\KK_\Gamma^- & \VV_\Gamma^++\rho^{-1}\VV_\Gamma^-\end{bmatrix}
\begin{bmatrix}f\\[1mm] \eta\end{bmatrix}
=\begin{bmatrix}\WW_\Gamma^+ & \tfrac12\II+\KK_\Gamma^{\top,+}\\[1mm] \tfrac12\II-\KK_\Gamma^+ & \VV_\Gamma^+\end{bmatrix}
\begin{bmatrix}g\\[1mm] \lambda\end{bmatrix}
\end{equation}
The solution of \eqref{eq:transmission} is then written as
\[
U^+ =\DL_\Gamma^+(f-g)-\SL_\Gamma^+(\eta-\lambda),\quad U^-=\rho^{-1}\SL_\Gamma^-\eta-\DL_\Gamma^-f.
\]
The formulation of Kress--Roach \cite{KrRo:1978} (in the form of \cite[Section 4]{DoTu:2016}) has the same unknowns and the same representation of $U^+$ and $U^-$; the four Calder\'on identities are now combined with weights chosen so that the identity terms add up and the principal parts of the operators cancel. The first row is $\rho$ times the Dirichlet-type identity of $U^-$ minus that of $U^+$. The second row is $\rho$ times the Neumann-type identity of $U^+$ minus $\rho$ times that of $U^-$:
\begin{equation}\label{eq:KR}\tag{KR}
\begin{bmatrix}\tfrac{1+\rho}2\II+\rho\,\KK_\Gamma^--\KK_\Gamma^+ & \VV_\Gamma^+-\VV_\Gamma^-\\[1mm] \rho\,(\WW_\Gamma^+-\WW_\Gamma^-) & \tfrac{1+\rho}2\II+\rho\,\KK_\Gamma^{\top,+}-\KK_\Gamma^{\top,-}\end{bmatrix}
\begin{bmatrix}f\\[1mm] \eta\end{bmatrix}
=\begin{bmatrix}\tfrac12\II-\KK_\Gamma^+ & \VV_\Gamma^+\\[1mm] \rho\,\WW_\Gamma^+ & \rho\,(\tfrac12\II+\KK_\Gamma^{\top,+})\end{bmatrix}
\begin{bmatrix}g\\[1mm] \lambda\end{bmatrix}.
\end{equation}
The right-hand side is that of \eqref{eq:CS}, with the rows exchanged and the second one multiplied by $\rho$. In \eqref{eq:CS} the first row is a Neumann-type equation and the second a Dirichlet-type one, in \eqref{eq:KR} conversely. \eqref{eq:CS} is of the first kind. Its diagonal blocks are symmetric with respect to the bilinear form $\int_\Gamma f\lambda\,\mathrm d\sigma$, and its off-diagonal blocks are transposes of each other up to sign. \eqref{eq:KR} is of the second kind, since $\VV_\Gamma^+-\VV_\Gamma^-$, $\WW_\Gamma^+-\WW_\Gamma^-$ and the double layer operators are of lower order (Proposition \ref{prop:classes}).

\paragraph{Incident waves.} In scattering, the data of \eqref{eq:transmission} come from an incident wave $U^{\rm inc}$ (a plane wave, or a point source in $\Omega_+$): $U^+$ is the scattered field, $U^++U^{\rm inc}$ the total field outside, and $g=\gamma U^{\rm inc}$, $\lambda=\partial_\nu U^{\rm inc}$. The unknowns are then the Cauchy data of the total field: 
\[
f=\gamma^+(U^++U^{\rm inc}), \quad \eta=\partial_\nu^+(U^++U^{\rm inc})
\]
 and $f-g$, $\eta-\lambda$ those of the scattered field $U^+$. Since $U^{\rm inc}$ solves the Helmholtz equation with $k_+$ in a neighborhood of $\overline{\Omega_-}$, $(g,\lambda)$ are interior Cauchy data and satisfy the interior Calder\'on identities \eqref{eq:CalderonGamma} with $k_+$. In other words: 
  \[ 
  \KK_\Gamma^+g=\VV_\Gamma^+\lambda-\tfrac12g, \quad \WW_\Gamma^+g=(\tfrac12\II-\KK_\Gamma^{\top,+})\lambda.
  \] 
Then the right-hand side of \eqref{eq:CS} reduces to $(\lambda,g)$, that of \eqref{eq:KR} to $(g,\rho\lambda)$, and $\DL_\Gamma^+g-\SL_\Gamma^+\lambda=0$ in $\Omega_+$ by \eqref{eq:reprGamma}, so that \eqref{eq:CS} becomes 
\begin{equation}\label{eq:CSinc}
\begin{bmatrix}\WW_\Gamma^++\rho\,\WW_\Gamma^- & \KK_\Gamma^{\top,+}+\KK_\Gamma^{\top,-}\\[1mm] -\KK_\Gamma^+-\KK_\Gamma^- & \VV_\Gamma^++\rho^{-1}\VV_\Gamma^-\end{bmatrix}
\begin{bmatrix}f\\[1mm] \eta\end{bmatrix}
=\begin{bmatrix}\lambda\\[1mm] g\end{bmatrix},
\qquad
\begin{aligned}U^+&=\DL_\Gamma^+f-\SL_\Gamma^+\eta,\\ U^-&=\rho^{-1}\SL_\Gamma^-\eta-\DL_\Gamma^-f .\end{aligned}
\end{equation}
For incident waves, \eqref{eq:CS} and \eqref{eq:KR} have the same unknowns (the Cauchy data of the total field), the same data, $(g,\lambda)$, and the same representation of the fields; they only differ in the way the four Calder\'on identities are combined. The general forms \eqref{eq:CS} and \eqref{eq:KR} are only needed for jumps $(g,\lambda)$ that are not the Cauchy data of a solution in $\Omega_-$.

These fifteen equations and the two systems \eqref{eq:CS}, \eqref{eq:KR} are the ones that the method of Section \ref{sec:method} solves, all of them with the same four matrices (two copies of each in the transmission case). The two types of unknowns, Dirichlet-type and Neumann-type, are discretized differently, and this is the only distinction the method makes between them.

\subsubsection{Sobolev spaces on \texorpdfstring{$\Gamma$}{Gamma} and solvability}\label{sec:bie:eqs}

For $s\in\R$, $H^s(\Gamma)$ denotes the usual Sobolev space on the smooth closed curve $\Gamma$ \cite[Chapter 3]{McLean:2000}, \cite[Chapter 4]{HsWe:2008}, \cite[Chapter 2]{Steinbach:2008}. We make a minimal use of these spaces, and we do not detail them; since $\Gamma$ is $\mathcal C^\infty$, the whole scale $s\in\R$ is available, and $H^s(\Gamma)$ can be defined by transporting the periodic Sobolev spaces through any smooth regular parametrization (see \eqref{eq:HsGamma} in Section \ref{sec:bie:periodic}). The relevant spaces are the trace space $H^{1/2}(\Gamma)$ and its dual $H^{-1/2}(\Gamma)$ with respect to the $L^2(\Gamma)$ pairing: the trace operators $\gamma^-$ and $\gamma^+$ map $H^1(\Omega_-)$ and $H^1_{\mathrm{loc}}(\Omega_+)$, respectively, onto $H^{1/2}(\Gamma)$, and for solutions of the Helmholtz equation in these spaces the normal derivatives $\partial^\pm_\nu$ are well defined in $H^{-1/2}(\Gamma)$ by Green's formula. We say that a quantity is of \emph{Dirichlet type} if it naturally lives in $H^{1/2}(\Gamma)$ (traces, double layer densities) and of \emph{Neumann type} if it lives in $H^{-1/2}(\Gamma)$ (normal derivatives, single layer densities). Dirichlet-type quantities are denoted by Latin letters ($f$, $g$; $g$ is reserved for the trace $\gamma^\pm U$ when it is a datum) and Neumann-type ones by Greek letters ($\eta$, $\lambda$; $\lambda=\partial_\nu^\pm U$). This convention is kept throughout the text, in the parametrized framework and in the discrete spaces of Section \ref{sec:method} ($f_h\in S_h$, $\eta_h\in T_h$) and in the test functions of Section \ref{sec:cons} ($r_h^\star\in S_h^\star$, $\psi_h^\star\in T_h^\star$), so that the type of every quantity can be read off its symbol.

The layer potentials are bounded $\SL_\Gamma:H^{-1/2}(\Gamma)\to H^1_{\mathrm{loc}}(\R^2)$ and $\DL_\Gamma:H^{1/2}(\Gamma)\to H^1_{\mathrm{loc}}(\R^2\setminus\Gamma)$, the jump relations \eqref{eq:jumpsGamma} hold in $H^{\pm1/2}(\Gamma)$, and the boundary integral operators are bounded
\begin{equation}\label{eq:mappingGamma}
\VV_\Gamma:H^{s}(\Gamma)\to H^{s+1}(\Gamma),\quad
\KK_\Gamma,\KK_\Gamma^\top:H^{s}(\Gamma)\to H^{s+3}(\Gamma),\quad
\WW_\Gamma:H^{s}(\Gamma)\to H^{s-1}(\Gamma),\qquad s\in\R,
\end{equation}
with $\VV_\Gamma$ and $\WW_\Gamma$ Fredholm of index zero \cite{SaVa:2002,Kress:2014}; the gain of three orders of $\KK_\Gamma$, $\KK_\Gamma^\top$ is specific to smooth curves in the plane. It comes from the behavior of the kernel of $\KK_\Gamma$ near the diagonal, like $|\bs x-\bs y|^2\log|\bs x-\bs y|$. For $k=0$ this kernel is smooth. In particular all the equations of Tables \ref{tab:bie} and \ref{tab:combined} are Fredholm equations of index zero in $H^{1/2}(\Gamma)$ or in $H^{-1/2}(\Gamma)$, according to the type of the unknown, and unique solvability reduces to injectivity. For the sake of completeness, we collect the solvability results for the equations of Tables \ref{tab:bie} and \ref{tab:combined}. They are well known \cite[Section 3.2]{Nedelec:2001}, \cite[Chapter 3]{CoKr:1998}, \cite[Prop.~2.1]{DoLuSa:2014a}, and they explain why so many equations have been listed. For the exterior problems, each equation of Table \ref{tab:bie} fails at a set of spurious resonances, the Dirichlet or the Neumann eigenvalues of $\Omega_-$, and having both families, or the combined equations, allows one to avoid them. For the interior problems, the exceptional wave numbers are those of the boundary value problem itself. In the rest of the text, the unique solvability of the continuous equation is the only hypothesis of the convergence theorems, and Theorem \ref{prop:solvability} says when it holds.

\begin{theorem}[solvability]\label{prop:solvability} 
Let $k\in\C\setminus(-\infty,0]$ with $\mathrm{Im}\,k\ge0$. The operators act on the Sobolev scale as in \eqref{eq:mappingGamma}.
\begin{enumerate}[label=\textup{(\alph*)},ref=\textup{(\alph*)}]
	\item\label{item:prop:solvability:a} The operators
	\[
	\VV_\Gamma,\qquad -\tfrac12\II+\KK_\Gamma,\qquad -\tfrac12\II+\KK_\Gamma^\top
	\]
	are invertible if and only if $k^2$ is not a Dirichlet eigenvalue of $-\Delta$ in $\Omega_-$. The operators
	\[
	\WW_\Gamma,\qquad \tfrac12\II+\KK_\Gamma,\qquad \tfrac12\II+\KK_\Gamma^\top
	\]
	are invertible if and only if $k^2$ is not a Neumann eigenvalue of $-\Delta$ in $\Omega_-$. In particular, all six operators are invertible if $\mathrm{Im}\,k>0$.
	\item\label{item:prop:solvability:b} For the exterior problems, the equations \fm{iD1}, \fm{iN1}, \fm{dD1} and \fm{dN1} are uniquely solvable if and only if $k^2$ is not a Dirichlet eigenvalue. The equations \fm{iD2}, \fm{iN2}, \fm{dD2} and \fm{dN2} are uniquely solvable if and only if $k^2$ is not a Neumann eigenvalue.
	For the interior problems, the four Dirichlet equations are uniquely solvable if and only if $k^2$ is not a Dirichlet eigenvalue, and the four Neumann equations if and only if $k^2$ is not a Neumann eigenvalue. These are the conditions for the unique solvability of the interior boundary value problems themselves.
	\item\label{item:prop:solvability:c} For every $k$ as above, the four combined equations \fm{BW-D}, \fm{BW-N}, \fm{BM-D} and \fm{BM-N} are uniquely solvable for every smooth function $\alpha_\Gamma:\Gamma\to(0,\infty)$.
	\item\label{item:prop:solvability:d} Under mild conditions on $k_\pm$ and $\rho$, which hold in practice, the transmission systems \eqref{eq:CS} and \eqref{eq:KR} are uniquely solvable in $H^{1/2}(\Gamma)\times H^{-1/2}(\Gamma)$.
	\item\label{item:prop:solvability:e} Let $k$ be as above and let $\mu_\Gamma$ be smooth, with $\mu_\Gamma\ne0$ on $\Gamma$ when \fm{R1} is considered. If $\mathrm{Im}\,\mu_\Gamma\ge0$ on $\Gamma$, the exterior Robin problem \eqref{eq:robin} is uniquely solvable, and so are the exterior equations: \fm{R1} if $k^2$ is not a Dirichlet eigenvalue, \fm{R2} if $k^2$ is not a Neumann eigenvalue, and \fm{BM-R} for every smooth $\alpha_\Gamma:\Gamma\to(0,\infty)$. The interior equations \fm{R1} and \fm{R2} are uniquely solvable if and only if the interior Robin problem is, in particular for every $k>0$ if $\mathrm{Im}\,\mu_\Gamma>0$ on $\Gamma$ or $\mathrm{Im}\,\mu_\Gamma<0$ on $\Gamma$.
\end{enumerate}
\end{theorem}
Items \ref{item:prop:solvability:a}--\ref{item:prop:solvability:c} are classical, also for complex $k$ \cite{Sayas:2016}, and item \ref{item:prop:solvability:e} follows from the same arguments, with the jump relations \eqref{eq:jumpsGamma} and Green's formula. Injectivity is proved in \cite{CoKr:2013} in spaces of H\"older continuous functions. Since $\Gamma$ is smooth, the operators are Fredholm of index zero in every $H^s(\Gamma)$, and the elements of their kernels are smooth functions. Hence the kernels do not depend on $s$, and injectivity in one space gives invertibility in all of them. In item \ref{item:prop:solvability:c} the coupling function $\alpha_\Gamma$ need not be constant, because the classical proof only uses that $\alpha_\Gamma>0$. For item \ref{item:prop:solvability:d} we refer to \cite{CoSt:1985,KrRo:1978,LaRaSa:2009}.

\subsection{The parametrized version}\label{sec:bie:param}

\label{sec:bie:param:ops}%
In this subsection the equations are transported to the parameter domain: the unknowns become $1$-periodic \emph{functions} and the operators act on them. All we need is a smooth, regular, $1$-periodic parametrization of $\Gamma$. Different parametrizations give different, but equivalent, integral equations (integro-differential, for $\WW$). The numerical method, though, depends on the parametrization, since it samples the curve uniformly in the parameter.

From now on we assume that $\Gamma$ is given by a parametrization $\mathbf x:\R\to\Gamma\subset\R^2$ satisfying:
\begin{enumerate}[nosep,label=\textup{(\alph*)}]
	\item (1-periodic) $\mathbf x(1+t)=\mathbf x(t)$ for all $t\in\R$ and $\mathbf x\in\mathcal C^\infty$;
	\item (simple) $\mathbf x(t)\ne\mathbf x(\tau)$ if $t-\tau\notin\Z$;
	\item (regular) $|\mathbf x'(t)|\ne0$ for all $t\in\R$;
	\item (positively oriented) $\Gamma$ is traversed counterclockwise, so that
	\begin{equation}\label{eq:normal}
	\bs n(t):=(x_2'(t),-x_1'(t))
	\end{equation}
	is a normal vector pointing towards $\Omega_+$.
\end{enumerate}
The vector $\bs n(t)$ is not normalized: $|\bs n(t)|=|\mathbf x'(t)|$ and $\bs\nu(\mathbf x(t))=\bs n(t)/|\mathbf x'(t)|$. The unit normal $\bs\nu$ will hardly ever be used from now on: keeping the Jacobian inside the normal vector is what makes the parametrized operators (and the discrete method) take their simplest form.

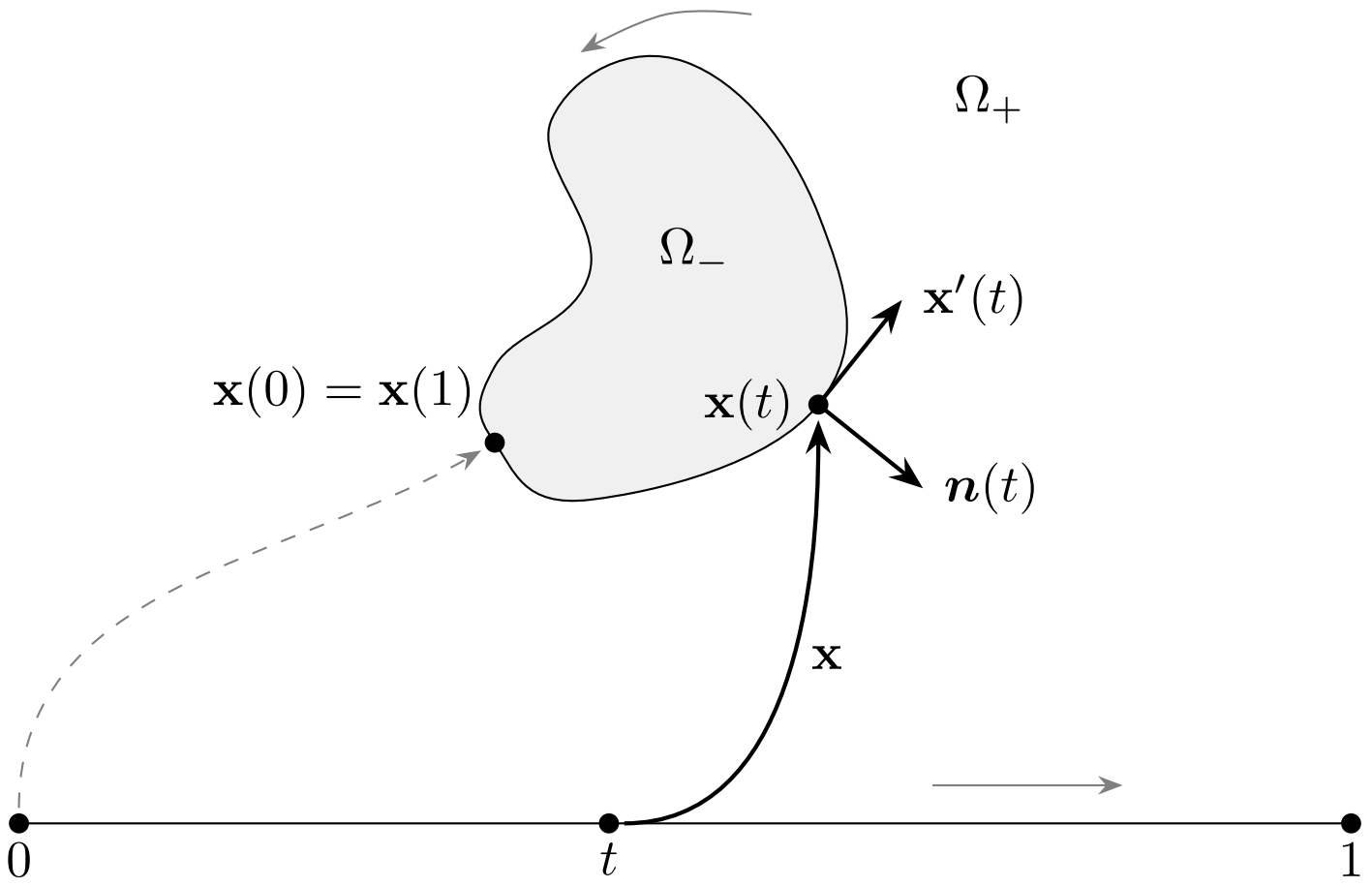
\begin{figure}[ht]
\centering
\begin{tikzpicture}[>=Stealth, font=\small, scale=1.3]
\coordinate (a) at (1,0.8);   \coordinate (b) at (1.5,0.5); \coordinate (c) at (2.7,1);
\coordinate (d) at (2.7,2);   \coordinate (e) at (2,2.8);   \coordinate (f) at (1.3,2.5);
\coordinate (h) at (1.5,1.7); \coordinate (i) at (1,1.2);
\draw[fill=gray!12] plot[smooth cycle, tension=0.75] coordinates {(a) (b) (c) (d) (e) (f) (h) (i)};
\node at (2.05,1.8) {$\Omega_-$};
\node at (3.6,2.6) {$\Omega_+$};
\draw[->,gray] plot[smooth, tension=0.7] coordinates {(2.35,3.05) (1.9,3.05) (1.45,2.85)};
\draw[->,thick] (c) -- ++(0.44,0.55) node[right] {$\mathbf x'(t)$};
\draw[->,thick] (c) -- ++(0.55,-0.44) node[right] {$\bs n(t)$};
\fill (c) circle[radius=1.5pt] node[left=1pt] {$\mathbf x(t)$};
\fill (a) circle[radius=1.5pt] node[above left=1pt and 0pt] {$\mathbf x(0)=\mathbf x(1)$};
\draw (-1.5,-1.2) -- (5.5,-1.2);
\fill (-1.5,-1.2) circle[radius=1.5pt] node[below] {$0$};
\fill (5.5,-1.2)  circle[radius=1.5pt] node[below] {$1$};
\fill (1.6,-1.2)  circle[radius=1.5pt] node[below] {$t$};
\draw[->,gray] (3.3,-1.0) -- (4.3,-1.0);
\draw[->,thick,shorten >=3pt,shorten <=3pt] (1.6,-1.2) to[out=0,in=-90] node[pos=0.55,right] {$\mathbf x$} (c);
\draw[->,gray,dashed,shorten >=3pt,shorten <=3pt] (-1.5,-1.2) to[out=90,in=-150] (a);
\end{tikzpicture}
\caption[The parametrization of $\Gamma$]{The parametrization $\mathbf x$ maps $[0,1)$ onto $\Gamma$ counterclockwise, with $\mathbf x(0)=\mathbf x(1)$. At $\mathbf x(t)$, the tangent $\mathbf x'(t)$ and the normal $\bs n(t)=(x_2'(t),-x_1'(t))$ have the same length $|\mathbf x'(t)|$, and $\bs n$ points towards $\Omega_+$.}\label{fig:geometry}
\end{figure}

All the analysis is done on $1$-periodic functions of the parameter. We transfer the quantities on $\Gamma$ to the parameter domain with the following convention, which we will keep throughout the text:
\begin{enumerate}[nosep,label=\textup{(\roman*)},ref=\textup{(\roman*)}]
	\item \emph{Dirichlet-type} quantities are simply composed with the parametrization:
	\[
	f:=f_\Gamma\circ\mathbf x .
	\]
	\item \emph{Neumann-type} quantities are composed with the parametrization \emph{and multiplied by the Jacobian}:
	\[
	\lambda:=|\mathbf x'|\,(\lambda_\Gamma\circ\mathbf x).
	\]
\end{enumerate}
In this section only, quantities and operators on $\Gamma$ carry the subscript $\Gamma$ and their parametrized counterparts do not. In particular, for a function $U$ defined around $\Gamma$ the parametrized Cauchy data are
\begin{equation}\label{eq:cauchy}
\gamma^\pm U:=(U|_\Gamma)\circ\mathbf x,\qquad
\partial_n^\pm U:=\big((\nabla U)|_\Gamma\circ\mathbf x\big)\cdot\bs n,
\end{equation}
i.e., the parametrized normal derivative is taken with respect to the non-normalized normal vector \eqref{eq:normal}. The reason for this convention is that the $L^2(\Gamma)$ pairing of a Dirichlet-type and a Neumann-type quantity becomes the plain $L^2(0,1)$ pairing,
\begin{equation}\label{eq:pairing}
\int_\Gamma \overline{f_\Gamma}\,\lambda_\Gamma\,\mathrm d\sigma=\int_0^1\overline{f(t)}\,\lambda(t)\,\mathrm dt=:(f,\lambda),
\end{equation}
with no Jacobian in sight. Since in all boundary integral equations the duality $H^{1/2}(\Gamma)\times H^{-1/2}(\Gamma)$ is the one that appears, the Jacobian will be hidden either in a Neumann-type density or in the normal vector of a kernel, and the discrete method will never have to compute it explicitly: it only enters through the sampled normal vectors $\bs n(t_i)$ of Section \ref{sec:method:ops}.

With this convention the parametrized boundary integral operators are
\begin{subequations}\label{eq:ops}
\begin{alignat}{6}
(\VV\lambda)(t)&:=\int_0^1\Phi_k(\mathbf x(t)-\mathbf x(\tau))\,\lambda(\tau)\,\mathrm d\tau,\label{eq:ops:V}\\
(\KK f)(t)&:=\int_0^1\tfrac{\imath k}4 H_1^{(1)}(k|\mathbf x(t)-\mathbf x(\tau)|)\frac{(\mathbf x(t)-\mathbf x(\tau))\cdot\bs n(\tau)}{|\mathbf x(t)-\mathbf x(\tau)|}\,f(\tau)\,\mathrm d\tau,\label{eq:ops:K}\\
(\KK^\top\lambda)(t)&:=\int_0^1\tfrac{\imath k}4 H_1^{(1)}(k|\mathbf x(t)-\mathbf x(\tau)|)\frac{(\mathbf x(\tau)-\mathbf x(t))\cdot\bs n(t)}{|\mathbf x(t)-\mathbf x(\tau)|}\,\lambda(\tau)\,\mathrm d\tau,\label{eq:ops:J}\\
\WW f&:=-\DD\VV\DD f-k^2\,\Vn f,
\qquad
(\Vn f)(t):=\int_0^1\Phi_k(\mathbf x(t)-\mathbf x(\tau))\,\big(\bs n(t)\cdot\bs n(\tau)\big)\,f(\tau)\,\mathrm d\tau,\label{eq:ops:W}
\end{alignat}
\end{subequations}
where $\DD$ is the derivative with respect to the parameter $t$. It is not the tangential derivative of \eqref{eq:MaueGamma} but its parametrized version, which carries the Jacobian,
\[
\DD(\varphi\circ\mathbf x)=|\mathbf x'|\,(\partial_{\bs\tau}\varphi)\circ\mathbf x .
\]
The parametrized operators are related to the operators on $\Gamma$ by
\begin{equation}\label{eq:opsrel}
\VV\lambda=(\VV_\Gamma\lambda_\Gamma)\circ\mathbf x,\qquad
\KK f=(\KK_\Gamma f_\Gamma)\circ\mathbf x,\qquad
\KK^\top\lambda=|\mathbf x'|\,(\KK_\Gamma^\top\lambda_\Gamma)\circ\mathbf x,\qquad
\WW f=|\mathbf x'|\,(\WW_\Gamma f_\Gamma)\circ\mathbf x,
\end{equation}
that is, $\VV$ and $\KK$ output Dirichlet-type functions, while $\KK^\top$ and $\WW$ output Neumann-type functions. The formula for $\WW$ in \eqref{eq:ops:W} is Maue's formula \eqref{eq:MaueGamma} after parametrization. Indeed, the Jacobians of the two arc-length derivatives cancel with those of the surface measures, and
\[
\bs\nu(\bs x)\cdot\bs\nu(\bs y)\,\mathrm d\sigma_{\bs x}\mathrm d\sigma_{\bs y}=\bs n(t)\cdot\bs n(\tau)\,\mathrm dt\,\mathrm d\tau .
\]
The pairing \eqref{eq:pairing} is sesquilinear: conjugate-linear in its first argument and linear in the second. All the discrete forms of this text have the same structure, with the conjugation on the test function (see the bracket \eqref{eq:bracket} in Section \ref{sec:cons:forms}). Hence every discrete form is linear in the unknown, and its matrix is read off directly. The transposition relations between the operators are kept. They are written with the bilinear version of \eqref{eq:pairing},
\begin{equation}\label{eq:bilinear}
\langle f,\lambda\rangle:=\int_0^1 f(t)\,\lambda(t)\,\mathrm dt=(\overline f,\lambda),
\end{equation}
which, as \eqref{eq:pairing}, is extended to distributions as usual (Section \ref{sec:bie:periodic}): $\KK$ and $\KK^\top$ are transposes of each other and $\VV$, $\WW$ are symmetric,
\begin{equation}\label{eq:transpose}
\langle\KK f,\lambda\rangle=\langle f,\KK^\top\lambda\rangle,\qquad
\langle\VV\lambda,\eta\rangle=\langle\lambda,\VV\eta\rangle,\qquad
\langle\WW f,g\rangle=\langle f,\WW g\rangle.
\end{equation}
These identities are not used in the analysis, which works with one operator at a time.

The parametrized layer potentials are, for $\bs z\in\R^2\setminus\Gamma$,
\begin{equation}\label{eq:pot}
\begin{aligned}
(\SL\lambda)(\bs z)&:=\int_0^1\Phi_k(\bs z-\mathbf x(\tau))\lambda(\tau)\,\mathrm d\tau,\\
(\DL f)(\bs z)&:=\int_0^1\tfrac{\imath k}4 H_1^{(1)}(k|\bs z-\mathbf x(\tau)|)\frac{(\bs z-\mathbf x(\tau))\cdot\bs n(\tau)}{|\bs z-\mathbf x(\tau)|}f(\tau)\,\mathrm d\tau,
\end{aligned}
\end{equation}
so that $\SL\lambda=\SL_\Gamma\lambda_\Gamma$, $\DL f=\DL_\Gamma f_\Gamma$ and the jump relations \eqref{eq:jumpsGamma} read, with the operators \eqref{eq:cauchy},
\begin{equation}\label{eq:jumps}
\gamma^\pm\SL\lambda=\VV\lambda,\ \
\partial_n^\pm\SL\lambda=\mp\tfrac12\lambda+\KK^\top\lambda,\ \
\gamma^\pm\DL f=\pm\tfrac12f+\KK f,\ \
\partial_n^\pm\DL f=-\WW f.
\end{equation}
The representation formula \eqref{eq:reprGamma} and the Calder\'on identities \eqref{eq:CalderonGamma} keep their form: if $g=\gamma^\pm U$ and $\lambda=\partial_n^\pm U$, then
\begin{equation}\label{eq:repr}
U=\pm(\DL g-\SL\lambda)\ \text{ in }\Omega_\pm,\qquad
(\mp\tfrac12\II+\KK)g-\VV\lambda=0,\qquad
\WW g+(\pm\tfrac12\II+\KK^\top)\lambda=0 .
\end{equation}
Consequently, all the equations of Table \ref{tab:bie} keep their form in the parametrized framework, with $\VV_\Gamma,\KK_\Gamma,\KK_\Gamma^\top,\WW_\Gamma$ replaced by $\VV,\KK,\KK^\top,\WW$ and with parametrized data and unknowns: the Dirichlet-type ones composed with $\mathbf x$, the Neumann-type ones composed with $\mathbf x$ and multiplied by $|\mathbf x'|$. We will refer to them with the same labels \fm{iD1}, \dots, \fm{dN2}. The same applies to the transmission systems \eqref{eq:CS} and \eqref{eq:KR}: in each row all the terms produce quantities of the same type (Dirichlet-type in the rows built with $\gamma^\pm$, Neumann-type in those built with $\partial_n^\pm$), and $\rho$ is a constant, so that no Jacobian appears in their parametrized form either.

The combined formulations of Table \ref{tab:combined} mix quantities of the two types, and the coupling function has to be transferred accordingly. In \fm{BW-D}, \fm{BW-N} and \fm{BM-N} the function $\alpha_\Gamma$ turns a Dirichlet-type quantity into a Neumann-type one (it multiplies the double layer density $f$ in the potential, and the Dirichlet-type Calder\'on identity in \fm{BM-N}), while in \fm{BM-D} it turns the Neumann-type Calder\'on identity into a Dirichlet-type one. With
\begin{equation}\label{eq:alphaparam}
\alpha:=|\mathbf x'|\,(\alpha_\Gamma\circ\mathbf x)\quad\text{in \fm{BW-D}, \fm{BW-N}, \fm{BM-N}},\qquad
\alpha:=\frac{\alpha_\Gamma\circ\mathbf x}{|\mathbf x'|}\quad\text{in \fm{BM-D}},
\end{equation}
the parametrized combined equations are
\begin{subequations}\label{eq:combined}
\begin{alignat}{3}
&\text{\fm{BW-D}}\quad& (\tfrac12\II+\KK-\imath\VV\alpha)f&=g, & U&=\DL f-\imath\SL(\alpha f),\label{eq:combined:BWD}\\
&\text{\fm{BW-N}}& (\WW-\tfrac{\imath}2\alpha+\imath\KK^\top\alpha)f&=-\lambda, & U&=\DL f-\imath\SL(\alpha f),\label{eq:combined:BWN}\\
&\text{\fm{BM-D}}& \big(\VV+\imath\alpha(\tfrac12\II+\KK^\top)\big)\lambda&=(-\tfrac12\II+\KK)g-\imath\alpha\WW g,\qquad & U&=\DL g-\SL\lambda,\label{eq:combined:BMD}\\
&\text{\fm{BM-N}}& \big(\WW+\imath\alpha(\tfrac12\II-\KK)\big)g&=-(\tfrac12\II+\KK^\top)\lambda-\imath\alpha\VV\lambda, & U&=\DL g-\SL\lambda,\label{eq:combined:BMN}
\end{alignat}
\end{subequations}

\begin{remark}[choice of the coupling function]\label{rem:weighted}
Two choices of the coupling function are considered in this text. In the \emph{weighted} formulations, the parametrized coupling function $\alpha$ in \eqref{eq:combined} is a \emph{positive constant}. By \eqref{eq:alphaparam}, on $\Gamma$ this corresponds to
\[
\alpha_\Gamma=\alpha\,\big(1/|\mathbf x'|\big)\circ\mathbf x^{-1}\ \text{ in \fm{BW-D}, \fm{BW-N}, \fm{BM-N}},\qquad
\alpha_\Gamma=\alpha\,|\mathbf x'|\circ\mathbf x^{-1}\ \text{ in \fm{BM-D}},
\]
a smooth positive function on $\Gamma$, so that Theorem \ref{prop:solvability}\ref{item:prop:solvability:c} applies and the four equations \eqref{eq:combined} are uniquely solvable for every $k>0$. The combined potential of \fm{BW-D} and \fm{BW-N} is then 
\[
U=\DL_\Gamma f_\Gamma-\imath\alpha\SL_\Gamma(w f_\Gamma), \qquad  w=1/|\mathbf x'|\circ\mathbf x^{-1},
\]
a weighted variant of the Brakhage--Werner potential. The point of this choice is that the Jacobian never enters the equations \eqref{eq:combined}: the zero order terms of \fm{BW-N} and \fm{BM-N} are constants, and the discrete systems of Section \ref{sec:method} use the same four matrices as the formulations of Table \ref{tab:bie}, with no extra diagonal factor. In the \emph{classical} formulations $\alpha_\Gamma$ is a positive constant, and $\alpha$ is the smooth function \eqref{eq:alphaparam}: the Jacobian enters the equations, as a variable coefficient of the zero order terms and inside the operators. The method handles it with the rules of Section \ref{sec:method:eqs}, and the analysis covers both choices (Section \ref{sec:helmholtz}); see Remark \ref{rem:jac}.
\end{remark}

\begin{remark}[the Jacobian as an operator]\label{rem:jac}
The Jacobian appears explicitly whenever a Dirichlet-type function is fed to an operator expecting a Neumann-type one, or conversely. We use the same symbol $|\mathbf x'|$ for the Jacobian and for the operator of multiplication by it, also in the rest of the text: $\VV|\mathbf x'|f$ is the single layer operator applied to the Neumann-type function $|\mathbf x'|f$.

With the weighted choice of Remark \ref{rem:weighted} this never happens. It happens with the classical Brakhage--Werner equations \fm{BW-D} and \fm{BW-N}, 
with the classical Burton--Miller equations \fm{BM-D}, \fm{BM-N} and \fm{BM-R}, and with the Robin equations \fm{R1} and \fm{R2}, through $\lambda=\ell-\mu g$, where $\ell$ is the parametrized datum, of Neumann type, and $\mu:=|\mathbf x'|\,(\mu_\Gamma\circ\mathbf x)$. The parametrized Robin equations are \eqref{eq:robin1:bie} and \eqref{eq:robin:bie} with $\mu_\Gamma$ replaced by $\mu$ (and $\mu_\Gamma^{-1}\ell$ by $\mu^{-1}\ell$, a Dirichlet-type datum).

In the method, the Jacobian is one more variable coefficient, a smooth $1$-periodic function: its sampled values enter through a diagonal matrix, with the rules of Section \ref{sec:method:eqs}, and the analysis of Section \ref{sec:helmholtz} covers these cases.
\end{remark}

\section{The deltaBEM discretization}\label{sec:method}

\subsection{Discrete spaces and their vector representation}\label{sec:method:spaces}

Let $N\ge5$ be the discretization parameter, and consider the two uniform meshes on which the trial spaces are built:
\begin{equation}\label{eq:grid}
h:=1/N,\qquad t_i:=i\,h,\qquad t_{i-1/2}:=t_i-\tfrac h2,\qquad i\in\Z .
\end{equation}
Since the unknowns are $1$-periodic, these are uniform meshes of $[0,1]$ extended by $1$-periodicity, and all indices are understood modulo $N$, so that $t_{i+N}$ is identified with $t_i$ and $i\pm1$ denotes the next/previous index in cyclic order. The bound $N\ge5$ only excludes degenerate cases on very coarse grids. It guarantees that the indices $i-2,\ldots,i+2$ are distinct, so that the banded circulant matrices of the test functions (Section \ref{sec:method:test} and Appendix \ref{app:tech}) have no overlapping entries. We call the $t_i$ the \emph{nodes} and the $t_{i-1/2}$ the \emph{breakpoints}. The method uses two discrete spaces of $1$-periodic distributions:
\begin{equation}\label{eq:ThSh}
T_h:=\mathrm{span}\{\delta_i\,:\,i=1,\ldots,N\},\qquad
S_h:=\mathrm{span}\{\chi_i\,:\,i=1,\ldots,N\},
\end{equation}
where $\delta_i:=\delta_{t_i}$ is the Dirac delta at the node $t_i$; with the pairings \eqref{eq:pairing} and \eqref{eq:bilinear} extended to distributions,
\[
\langle\delta_i,f\rangle=(\delta_i,f)=f(t_i),\qquad (f,\delta_i)=\overline{\langle f,\delta_i\rangle}=\overline{f(t_i)},
\]
and $\chi_i$ is the characteristic function of the element $(t_{i-1/2},t_{i+1/2}]$ (extended periodically), i.e., the piecewise constant function with jumps at the breakpoints and value one around the node $t_i$. The rule is:
\begin{center}
\emph{Neumann-type unknowns are approximated in $T_h$ (Dirac deltas); Dirichlet-type unknowns in $S_h$ (piecewise constants).}
\end{center}
The choice is dictated by the regularity of each type of quantity. With $H^s$ the periodic Sobolev spaces (Section \ref{sec:bie:periodic}), $T_h\subset H^{s}$ exactly for $s<-1/2$, just below the space $H^{-1/2}\simeq H^{-1/2}(\Gamma)$ of Neumann-type quantities, and $S_h\subset H^{s}$ exactly for $s<1/2$, just below the space $H^{1/2}\simeq H^{1/2}(\Gamma)$ of Dirichlet-type quantities. Dirac deltas are the simplest ``non-conforming'' approximation of a function in $H^{-1/2}$, and they make the integral operators trivial to apply, as we see next; why the two spaces are taken together is explained in Remark \ref{rem:spaces}.

Elements of the discrete spaces are identified with vectors of $\C^N$:
\begin{equation}\label{eq:vectors}
\begin{aligned}
T_h\ni\eta_h&=\sumN j\eta_j\,\delta_j\ \longleftrightarrow\ \bs\eta_h=(\eta_1,\ldots,\eta_N)^\top\in\C^N,\\
S_h\ni f_h&=\sumN j f_j\,\chi_j\ \longleftrightarrow\ \bs f_h=(f_1,\ldots,f_N)^\top\in\C^N .
\end{aligned}
\end{equation}
The typographical rule is: an italic letter with the subscript $h$ ($f_h$, $\eta_h$) is an element of a discrete space, the same letter in boldface ($\bs f_h$, $\bs\eta_h$) is its vector of coefficients, and the letter with an index ($f_j$, $\eta_j$) is a coefficient. The meaning of the coefficients is different in the two cases. For a Dirichlet-type function, $f_j$ approximates the \emph{nodal value} $f(t_j)$, but only to second order: the third order approximation of $f(t_j)$ is $(\Qm\bs f_h)_j$, with the matrix $\Qm$ of \eqref{eq:Q} below. For a Neumann-type function, $\eta_j$ approximates $h\,\eta(t_j)$, which is the \emph{integral} of $\eta$ over the element $(t_{j-1/2},t_{j+1/2})$ up to $\mathcal O(h^3)$. 

\paragraph{The operators and their action on the trial functions.} In parametrized form, all the operators of Section \ref{sec:bie:param} are built from three kinds of elementary operators and their compositions (cf. Proposition \ref{prop:classes}):
\begin{enumerate}[nosep,label=\textup{(\roman*)},ref=\textup{(\roman*)}]
\item \emph{regular} integral operators, with a continuous kernel: $\KK$ and $\KK^\top$ (near the diagonal their kernels behave like $|\mathbf x(t)-\mathbf x(\tau)|^2\log|\mathbf x(t)-\mathbf x(\tau)|$, see Section \ref{sec:bie:eqs});
\item \emph{logarithmic} integral operators, with a kernel of the form $\log|\mathbf x(t)-\mathbf x(\tau)|$ times a smooth function plus a smooth function: $\VV$ and $\Vn$;
\item the derivative $\DD$ with respect to the parameter;
\end{enumerate}
the hypersingular operator $\WW=-\DD\VV\DD-k^2\Vn$ being a composition of these. The method computes the action of each of them on the trial functions as follows.

If $\AA$ is a regular or logarithmic operator with kernel $A(t,\tau)$, i.e., 
\[ 
(\AA\varphi)(t)=\int_0^1A(t,\tau)\varphi(\tau)\,\mathrm d\tau,
\]
and $\eta_h=\sumN j\eta_j\delta_j\in T_h$, there is nothing to compute:
\begin{equation}\label{eq:Adelta}
\AA\eta_h=\sumN j\eta_j\,A(\cdot,t_j),
\end{equation}
a function with sources at the nodes which, when $\AA$ is logarithmic, is singular at the nodes; the method never evaluates it there.

If $\AA$ is regular and is applied to $f_h=\sumN jf_j\chi_j\in S_h$, then 
\[ 
\AA f_h=\sum_j f_j\int_{t_j-h/2}^{t_j+h/2}A(\cdot,\tau)\,\mathrm d\tau.
\] 
Unlike the previous case, this requires integrals that cannot be computed in closed form. For all of them we use the same \emph{look-around quadrature formula},
\begin{equation}\label{eq:Qrule}
\int_{t_j-h/2}^{t_j+h/2}w\approx\frac h{24}\big(w(t_{j-1})+22w(t_j)+w(t_{j+1})\big),
\end{equation}
which is exact for polynomials of degree three (it is of order four) and uses no new points: only the values of $w$ at the nodes enter, those of the cell and of its two neighbors, whence the name \cite{DoSaSa:2015}. We encode it in a circulant matrix. Throughout, $\mathrm{circ}(c_0,c_1,\ldots,c_{N-1})$ denotes the $N\times N$ circulant matrix with first row $(c_0,c_1,\ldots,c_{N-1})$,
\[
\mathrm{circ}(c_0,c_1,\ldots,c_{N-1})=
\begin{bmatrix}
c_0     & c_1     & c_2     & \cdots & c_{N-1}\\
c_{N-1} & c_0     & c_1     & \cdots & c_{N-2}\\
c_{N-2} & c_{N-1} & c_0     & \cdots & c_{N-3}\\
\vdots  & \vdots  & \vdots  & \ddots & \vdots \\
c_1     & c_2     & c_3     & \cdots & c_0
\end{bmatrix},
\]
in which each row is the previous one shifted cyclically one place to the right, that is, the matrix with entries $c_{(j-i)\bmod N}$ in row $i$ and column $j$; all our circulant matrices are banded and most of them are symmetric. The rule \eqref{eq:Qrule} is
\begin{equation}\label{eq:Q}
\Qm:=\frac1{24}\,\mathrm{circ}(22,1,0,\ldots,0,1).
\end{equation} 
With this rule,
\begin{equation}\label{eq:Achi}
\AA f_h\approx h\sumN j(\Qm\bs f_h)_j\,A(\cdot,t_j),
\end{equation}
i.e., $f_h$ is replaced by the element of $T_h$ with coefficients $h\,\Qm\bs f_h$ and \eqref{eq:Adelta} is applied. The same rule is used for $\Vn f_h$, in spite of the logarithmic singularity of its kernel. This does not spoil the order of the method, because the term $k^2\Vn$ is of lower order in $\WW$. Its quadrature error is that of the form \eqref{eq:formD}, which is estimated in Theorem \ref{th:cons:log:S}. Proposition \ref{prop:conv:hyp} shows how this error enters the error of the hypersingular equation, together with that of the principal part.

Finally, the derivative is applied only to Dirichlet-type quantities, hence only to elements of $S_h$, and its action is exact:
\begin{equation}\label{eq:Dchi}
\DD f_h=\sumN j f_j\big(\delta_{t_{j-1/2}}-\delta_{t_{j+1/2}}\big)=\sumN j(f_j-f_{j-1})\,\delta_{t_{j-1/2}},
\end{equation}
a combination of Dirac deltas at the breakpoints. Hence, for a regular or logarithmic $\AA$,
\begin{equation}\label{eq:ADchi}
\AA\DD f_h=\sumN j f_j\big(A(\cdot,t_{j-1/2})-A(\cdot,t_{j+1/2})\big)=\sumN j(f_j-f_{j-1})\,A(\cdot,t_{j-1/2}),
\end{equation}
exactly. In particular, $\VV\DD f_h$ is again of the form \eqref{eq:Adelta}, with sources at the breakpoints instead of the nodes, and the inner part of $-\DD\VV\DD f_h$ is computed exactly; the outer derivative will be moved to the test side (Section \ref{sec:method:test}). In short: Dirac deltas are evaluated, piecewise constants are integrated with \eqref{eq:Qrule}, derivatives of piecewise constants are Dirac deltas, and nothing else is ever needed.

\subsection{Testing}\label{sec:method:test}

Section \ref{sec:method:spaces} explains how the method computes $\AA\varphi_h$ for a trial function $\varphi_h$ and any of the operators of Section \ref{sec:bie:param}. The discrete equations are now obtained by \emph{testing the equality of functions}
\[
\AA\varphi_h=\beta
\]
at $N$ places.
The equality is an identity in a function space: in $H^{1/2}$ when $\AA\varphi$ is Dirichlet-type (as in $\VV\eta=g$) and in $H^{-1/2}$ when it is Neumann-type (as in $\WW f=-\lambda$). The convention mirrors the one for the unknowns. An identity in $H^{1/2}$ is tested with Dirac deltas, i.e., by \emph{evaluating} both sides at a few points, never by integrating against the trial functions. An identity in $H^{-1/2}$ is tested by \emph{integration} against piecewise constant functions. Compared with the trial spaces, the actual configuration of the test elements is slightly more elaborate. The trial functions live on two uniform meshes: the nodes $t_i$, where the Dirac deltas sit, and the breakpoints $t_{i-1/2}$, where the piecewise constants jump. The test elements live on the same two meshes shifted by $\pm\frac h6$, the \emph{companion meshes}
\begin{equation}\label{eq:grid:test}
\{t_i\pm\tfrac h6\}_{i\in\Z},\qquad \{t_{i-1/2}\pm\tfrac h6\}_{i\in\Z}.
\end{equation}
The test deltas sit on the first one, the test piecewise constants jump on the second one, and both are averaged with weights that depend on a parameter $a$. The shifts by $\pm\frac56h$ that appear below land on the same points, since $t_i+\frac56h=t_{i+1}-\frac h6$.

At first sight the companion meshes may look strange, and one may wonder why the trial meshes are not used for testing as well. With the testing strategy described below, this would require evaluating the kernels of the single layer and of the hypersingular operators at their sources, that is, precisely where they are singular. The other natural choice, a shift by $\frac h2$, avoids the singularity, but it leads to an unstable method, as Sloan and Burn showed for the logarithmic kernel \cite{SlBu:1992}. The other shifts give stable methods for the logarithmic kernel, but only of order one \cite{SlBu:1992}, and in deltaBEM too the consistency error would only be of order one. The shift $\frac h6$, equivalently $\frac56h$, is the exception, because $\frac16$ is a zero of the periodic logarithm (see the paragraph \emph{On the choice of the constants} below, and Section \ref{sec:cons:cancel}). The good properties of these meshes were first observed for quadrature methods for the logarithmic-kernel equation \cite{SlBu:1992,SaSl:1992,SaSc:1993}; how they reached deltaBEM is told in the \hyperref[sec:postscript]{Postscript}.

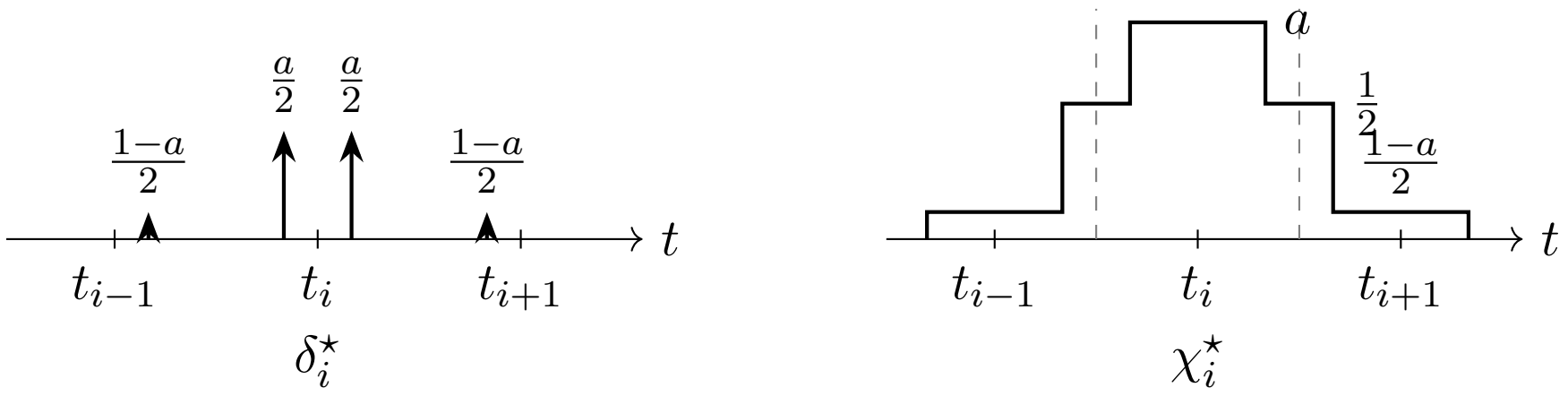
\begin{figure}[ht]
\centering
\begin{tikzpicture}[scale=1]
\begin{scope}
\draw[->] (-2.3,0) -- (2.4,0) node[right] {$t$};
\foreach \x/\l in {-1.5/$t_{i-1}$, 0/$t_i$, 1.5/$t_{i+1}$} {\draw (\x,0.07)--(\x,-0.07) node[below] {\l};}
\draw[-{Stealth},thick] (0.25,0)--(0.25,0.8) node[above] {$\frac a2$};
\draw[-{Stealth},thick] (-0.25,0)--(-0.25,0.8) node[above] {$\frac a2$};
\draw[-{Stealth},thick] (1.25,0)--(1.25,0.2) node[above] {$\frac{1-a}2$};
\draw[-{Stealth},thick] (-1.25,0)--(-1.25,0.2) node[above] {$\frac{1-a}2$};
\node at (0,-0.9) {$\delta_i^\star$};
\end{scope}
\begin{scope}[xshift=6.5cm]
\draw[->] (-2.3,0) -- (2.4,0) node[right] {$t$};
\foreach \x/\l in {-1.5/$t_{i-1}$, 0/$t_i$, 1.5/$t_{i+1}$} {\draw (\x,0.07)--(\x,-0.07) node[below] {\l};}
\draw[dashed,gray] (-0.75,0)--(-0.75,1.7); \draw[dashed,gray] (0.75,0)--(0.75,1.7);
\draw[thick] (-2.0,0)--(-2.0,0.2)--(-1.0,0.2)--(-1.0,1.0)--(-0.5,1.0)--(-0.5,1.6)--(0.5,1.6)--(0.5,1.0)--(1.0,1.0)--(1.0,0.2)--(2.0,0.2)--(2.0,0);
\node[right] at (0.5,1.6) {$a$}; \node[right] at (1.0,1.0) {$\frac12$}; \node[above] at (1.5,0.2) {$\frac{1-a}2$};
\node at (0,-0.9) {$\chi_i^\star$};
\end{scope}
\end{tikzpicture}
\caption[The test elements $\delta_i^\star$ and $\chi_i^\star$]{The test elements for $a<1$ (drawn for $a=0.8$). Left: the four Dirac deltas of $\delta_i^\star$, at $t_i\pm\frac h6$ with weights $\frac a2$ and at $t_i\pm\frac{5h}6$ with weights $\frac{1-a}2$. Right: the ``ziggurat'' $\chi_i^\star$, piecewise constant with values $a$ for $|t-t_i|<\frac h3$, $\frac12$ for $\frac h3<|t-t_i|<\frac{2h}3$ and $\frac{1-a}2$ for $\frac{2h}3<|t-t_i|<\frac{4h}3$; the dashed lines mark the support of $\chi_i$. For $a=1$ only the two inner deltas and the two upper steps remain.}\label{fig:test}
\end{figure}

\paragraph{Test elements.} The method depends on a parameter $a\in(1/2,1]$, the \emph{mixing parameter}; the default is $a=1$. The parameter $a$ is fixed throughout the text: all discrete objects (the test elements and averaged evaluations below, the matrices, the test spaces of Section \ref{sec:method:pg}) depend on it, and we do not indicate this dependence in the notation. The test elements are the averaged versions of the basis functions of Section \ref{sec:method:spaces},
\begin{equation}\label{eq:teststar}
\begin{aligned}
\delta_i^\star&:=\tfrac a2\big(\delta_{t_i+h/6}+\delta_{t_i-h/6}\big)+\tfrac{1-a}2\big(\delta_{t_i+5h/6}+\delta_{t_i-5h/6}\big),\\
\chi_i^\star&:=\tfrac a2\big(\chi_i(\cdot-\tfrac h6)+\chi_i(\cdot+\tfrac h6)\big)+\tfrac{1-a}2\big(\chi_i(\cdot-\tfrac56h)+\chi_i(\cdot+\tfrac56h)\big),
\end{aligned}
\end{equation}
see Figure \ref{fig:test}: $\delta_i^\star$ is a combination of four Dirac deltas at the points $t_i\pm\frac h6$, $t_i\pm\frac56h$, which we call the \emph{observation nodes} (for $a=1$ only $t_i\pm\frac h6$ are used), and $\chi_i^\star$ (a ``ziggurat'') is piecewise constant with breakpoints at $t_i\pm\frac h2\pm\frac h6$ and $t_i\pm\frac h2\pm\frac56h$. For a function $w$ that can be evaluated at the observation nodes, the action of $\delta_i^\star$ is the \emph{averaged evaluation}
\begin{equation}\label{eq:avg}
\{w\}_i:=\frac a2\Big(w(t_i+\tfrac h6)+w(t_i-\tfrac h6)\Big)+\frac{1-a}2\Big(w(t_i+\tfrac56h)+w(t_i-\tfrac56h)\Big),\qquad i=1,\ldots,N,
\end{equation}
and we collect these numbers in the vector of averaged evaluations
\begin{equation}\label{eq:avgvec}
\avg{w}:=(\{w\}_1,\ldots,\{w\}_N)^\top\in\C^N .
\end{equation}

\paragraph{Dirichlet-type identities.} If $f=g$ is an identity of Dirichlet type, the discrete equations are
\begin{equation}\label{eq:testD}
\avg{f}=\avg{g},
\end{equation}
that is, by \eqref{eq:avg},
\[
\langle\delta_i^\star,f\rangle=\langle\delta_i^\star,g\rangle,\qquad i=1,\ldots,N.
\]
This is where they come from: two continuous functions coincide if and only if $\langle\delta_s,f-g\rangle=0$ for all $s\in[0,1)$, and the discretization retains only the $N$ test elements $\delta_i^\star$. The identity is tested by \emph{evaluation}.

\paragraph{Neumann-type identities.} If $f=g$ is an identity of Neumann type, the discrete equations are
\begin{equation}\label{eq:testN}
h\,\Qm\avg{f}=h\,\Qm\avg{g}.
\end{equation}
The rule \eqref{eq:Qrule} of Section \ref{sec:method:spaces}, applied to each of the four shifted copies of $\chi_i$ in \eqref{eq:teststar}, gives
\[
\langle\chi_i^\star,w\rangle\approx h\,(\Qm\avg{w})_i,
\]
so that \eqref{eq:testN} is simply the discrete form of
\[
\langle\chi_i^\star,f\rangle=\langle\chi_i^\star,g\rangle,\quad i=1,\ldots,N.
\]
This is where it comes from: two elements of $H^{-1/2}$ coincide if and only if $\langle f-g,\varphi\rangle=0$ for all $\varphi\in H^{1/2}$, and the discretization retains only the $N$ test elements $\chi_i^\star$. In practice, then, both tests are evaluations at the observation nodes: a Neumann-type identity is observed and then multiplied by $h\Qm$.

\paragraph{Identities with a derivative.} If
\[
\DD f=f'=g
\]
is an identity of Neumann type ($f\in H^{1/2}$, so that $\DD f$ and $g$ are in $H^{-1/2}$), the discrete equations are
\begin{equation}\label{eq:testDer}
\{f\}_{i+1/2}-\{f\}_{i-1/2}=h\,(\Qm\avg{g})_i,\qquad i=1,\ldots,N,
\end{equation}
where $\{w\}_{i-1/2}$ is the averaged evaluation \eqref{eq:avg} centered at the breakpoint $t_{i-1/2}$, i.e., at the points $t_{i-1/2}\pm\frac h6$, $t_{i-1/2}\pm\frac56h$. The right-hand side is \eqref{eq:testN}. On the left we recognize
\[
\langle\chi_i^\star,\DD f\rangle=-\langle\DD\chi_i^\star,f\rangle=\{f\}_{i+1/2}-\{f\}_{i-1/2},
\]
and $\DD\chi_i^\star$ is a combination of Dirac deltas at the shifted breakpoints, because $\DD\chi_i=\delta_{t_{i-1/2}}-\delta_{t_{i+1/2}}$: the identity is tested by \emph{evaluation} of $f$, with no quadrature at all. This is exactly how the hypersingular operator is tested (Remark \ref{rem:spaces}). In $\WW f_h=-\DD\VV\DD f_h-k^2\Vn f_h$ the first term is the derivative of $-\VV\DD f_h$, a function with sources at the breakpoints $t_{j-1/2}$, see \eqref{eq:ADchi}; after moving the derivative onto $\chi_i^\star$, what is left is a combination of evaluations of the kernel of $\VV$ at the shifted breakpoints, with sources at the breakpoints. The second term, $\Vn f_h$, is in contrast the only place in the formulations of Table \ref{tab:bie} where the quadrature rule acts on both sides: on the trial side, \eqref{eq:Achi}, and on the test side, \eqref{eq:testN}. The two pieces are the matrices $\mathrm W_h^{\DD}$ and $\Qm\mathrm R_h\Qm$ of Section \ref{sec:method:ops}.

\begin{remark}[why Dirac deltas and piecewise constants]\label{rem:spaces}
The regularity argument of Section \ref{sec:method:spaces} explained why each type of unknown goes where it does, but did not explain why these two spaces were taken together. We find the reason now, in the treatment of the hypersingular operator. The derivative maps $S_h$ onto combinations of Dirac deltas at the breakpoints, $\DD\chi_j=\delta_{t_{j-1/2}}-\delta_{t_{j+1/2}}$, and maps the test elements $\chi_i^\star$ to combinations of Dirac deltas at the shifted breakpoints. In
\[
\langle\chi_i^\star,\DD\VV\DD f_h\rangle=-\langle\DD\chi_i^\star,\VV\DD f_h\rangle
\]
the derivative is therefore applied exactly on both sides, and the hypersingular operator, a priori the most delicate term, reduces to evaluations of the kernel of the single layer operator, on a shifted grid: no quadrature, no singular integrals and no regularization of the kernel.
\end{remark}

\paragraph{The identity operator.} The identity, which appears in all equations of the second kind, requires a separate discretization and therefore is the exception to the rules above. Applied to $f_h\in S_h$, \eqref{eq:testD} gives
\[
\avg{f_h}=\mathrm{circ}(a,\tfrac{1-a}2,0,\ldots,0,\tfrac{1-a}2)\,\bs f_h,
\]
which is \emph{not} the right matrix: it coincides with the matrix $\mathrm M_b$ below only for $a=\frac23$. The rule \eqref{eq:testN} cannot even be applied to $\eta_h\in T_h$, which has no point values. In both cases the identity is tested through the \emph{mass matrix}
\begin{equation}\label{eq:MbQ}
\mathrm M_b:=\mathrm{circ}(1-2b,\,b,\,0,\ldots,0,\,b),\qquad b:=\frac{7-6a}{18},
\end{equation}
that is,
\[
\avg{f_h}\ \rightsquigarrow\ \mathrm M_b\bs f_h,\qquad
\big(\langle\chi_i^\star,\eta_h\rangle\big)_{i=1}^N\ \rightsquigarrow\ \mathrm M_b\bs\eta_h .
\]
The matrix $\mathrm M_b$ is then a replacement of the pairings $\langle\delta_i^\star,f\rangle$ and $\langle\chi_i^\star,\eta\rangle$ for smooth $f$ and $\eta$ which is consistent to the order of the method, in a sense that is made precise in Section \ref{sec:cons:results} (Theorem \ref{th:cons:id}). There is no factor $h$ in the second case, because the coefficients of $\eta_h$ already carry it: $\eta_j\approx h\,\eta(t_j)$.

The same matrix is used whenever a discrete quantity is not in the space that the context requires and has to be moved to the right one. This happens in two more situations. First, in the direct formulations (Section \ref{sec:method:eqs}) a datum is also the argument of an integral operator or of a potential, and has to be replaced by an element of $S_h$ or $T_h$. We use the \emph{projections}
\begin{equation}\label{eq:dataproj}
\bs g_h:=\mathrm M_b^{-1}\avg{g}\ \ (\text{coefficients of }g_h\in S_h),\qquad
\bs\lambda_h:=h\,\mathrm M_b^{-1}\Qm\avg{\lambda}\ \ (\text{coefficients of }\lambda_h\in T_h),
\end{equation}
i.e., the discrete elements whose test, \eqref{eq:testD} or \eqref{eq:testN} with the identity replaced by $\mathrm M_b$, coincides with that of the datum. For smooth data a Taylor expansion gives
\[
(\mathrm M_b^{-1}\avg{g})_j=g(t_j)-\tfrac{h^2}{24}g''(t_j)+\mathcal O(h^4),\qquad\text{i.e.,}\qquad
\bs g_h=\Qm^{-1}\big(g(t_j)\big)_{j=1}^N+\mathcal O(h^4).
\]
Hence the coefficients of an element of $S_h$ are not the nodal values of the function it approximates, up to third order; the entries of $\Qm\bs g_h$ are. Second, in the combined formulations the identity is applied to an unknown $f_h\in S_h$ in an equation that is tested with the $\chi_i^\star$. The pairings $\langle\chi_i^\star,f_h\rangle$ of two piecewise constant functions could be computed exactly, but the resulting matrix does not preserve the order of the method. Instead, $f_h$ is first replaced by Dirac deltas: by \eqref{eq:Qrule} and the symmetry of $\Qm$,
\[
\langle f_h,w\rangle\approx h\sumN j(\Qm\bs f_h)_j\,w(t_j)\qquad\text{for smooth }w,
\]
i.e., $f_h\approx h\sumN j(\Qm\bs f_h)_j\delta_j$ as a distribution acting on smooth functions. (The approximation \eqref{eq:Achi} is the case $w=A(t,\cdot)$.) Then the deltas are paired with $\chi_i^\star$ through $\mathrm M_b$. In summary, the identity is always discretized by
\begin{equation}\label{eq:idrules}
\langle\delta_i^\star,f_h\rangle\rightsquigarrow(\mathrm M_b\bs f_h)_i,\qquad
\langle\chi_i^\star,\eta_h\rangle\rightsquigarrow(\mathrm M_b\bs\eta_h)_i,\qquad
\langle\chi_i^\star,f_h\rangle\rightsquigarrow h\,(\mathrm M_b\Qm\bs f_h)_i ,
\end{equation}
together with the inverses of the first two for the data, \eqref{eq:dataproj}. The third replacement, like $\mathrm M_b$ itself, is not an exact computation. Its consistency is Proposition \ref{prop:cons:idSS}, and the factor $\Qm$ accounts for the shift between coefficients and nodal values noted above. The replacement of $f_h$ by deltas and its inverse,
\begin{align}
f_h&\ \rightsquigarrow\ h\sumN j(\Qm\bs f_h)_j\,\delta_j\ \in T_h ,\label{eq:StoT}\\
\eta_h&\ \rightsquigarrow\ h^{-1}\sumN j(\Qm^{-1}\bs\eta_h)_j\,\chi_j\ \in S_h ,\label{eq:TtoS}
\end{align}
are the two conversions between $S_h$ and $T_h$. They are not on an equal footing. Since $H^{1/2}\subset H^{-1/2}$, a Dirichlet-type quantity can always be read as a Neumann-type one, and \eqref{eq:StoT} is used freely in the combined formulations below. The converse needs additional regularity, which a Neumann-type quantity does not have in general. In the Robin problem it does: for smooth data $\ell$, the Neumann trace $\lambda=\ell-\mu g$, with $\mu$ as in Remark \ref{rem:jac}, has the regularity of the Dirichlet trace $g$, and it can be read in $H^{1/2}$ as well. This is what \fm{R1} does: its unknown $p=\mu^{-1}\lambda$ lies in $S_h$, and its identity term is the first rule of \eqref{eq:idrules}. Written for the Neumann-type unknown $\lambda_h\in T_h$ instead, the system gives the same discrete solution, with \eqref{eq:TtoS} in the identity term. In general, the unknown is placed in the space where the principal part of the equation is discretized by the rules above, and the conversions then act only on terms of lower order. The same conversions allow discrete compositions of operators, such as the Calder\'on products of Section \ref{sec:num}.

\paragraph{On the choice of the constants.} None of the numbers $\frac h6$, $\frac56h$, $b$ and the weight $\frac1{24}$ in $\Qm$ is arbitrary. The distance $\frac h6$ between main and observation nodes is chosen at a zero of the function $\ulC_1$ (the periodic logarithm \eqref{eq:loghash}) that drives the first term of the consistency expansions, and the values of $b$ and of the weight $\frac1{24}$ are the ones that cancel the $h^2$ terms of these expansions. We come back to this in Section \ref{sec:cons:cancel}.

\subsection{Sampled geometry, discrete operators and potentials}\label{sec:method:ops}

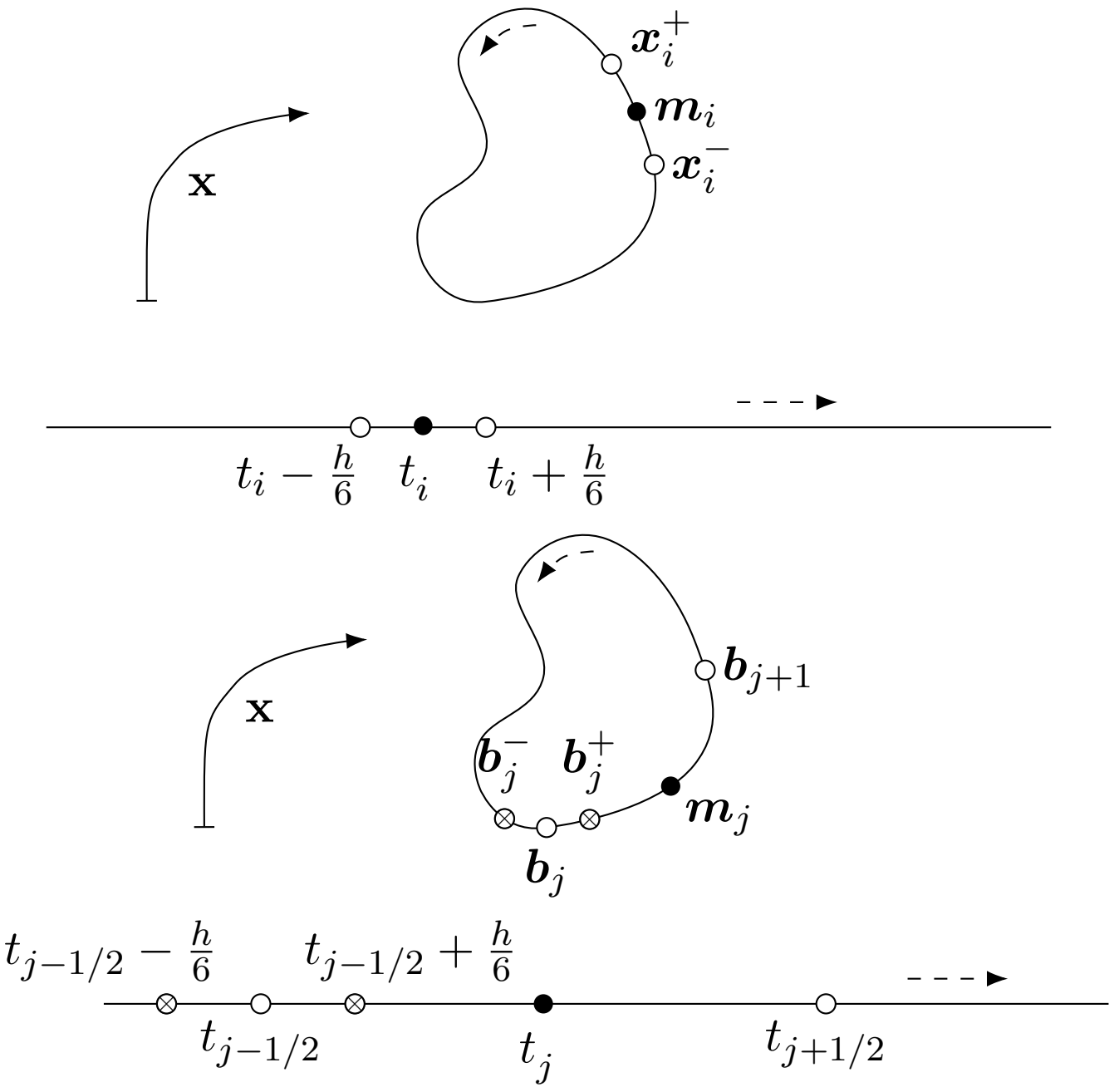
\begin{figure}[ht]
\centering
\begin{tikzpicture}
\coordinate (o) at (0,0);
\coordinate (a) at (1,0.8); \coordinate (b) at (1.5,0.5); \coordinate (c) at (2.7,1);
\coordinate (d) at (2.7,2); \coordinate (e) at (2,2.8); \coordinate (f) at (1.3,2.5);
\coordinate (g) at (1.5,2); \coordinate (h) at (1.5,1.7); \coordinate (i) at (1,1.2);
 \coordinate (arrowE) at (1.9,2.7); \coordinate (arrowEF) at (1.65,2.65);
 \coordinate (arrowF) at (1.45,2.45);
\draw plot [smooth, tension=0.75] coordinates { (a) (b) (c) (d) (e) (f) (h) (i) (a)};
\draw[dashed,-Latex] plot [smooth, tension=0.7] coordinates { (arrowE) (arrowEF) (arrowF)};
\coordinate (dMinus) at (2.84,1.59);
\coordinate (dPlus) at (2.5,2.39);
\node at (d) {\textbullet}; \node[right] at (d) {$\bs m_i$};
\draw [fill=white] (dMinus) circle[radius= 0.2 em]; \node[right] at (dMinus) {$\bs x_i^-$};
\draw [fill=white] (dPlus) circle[radius= 0.2 em]; \node[above,xshift=0.4cm,yshift=-0.15cm] at (dPlus) {$\bs x_i^+$};
\coordinate (lineA) at (-2,-0.5); \coordinate (lineB) at (6.0,-0.5);
\coordinate (lineArrowA) at (3.5,-0.3); \coordinate (lineArrowB) at (4.3,-0.3);
\coordinate (tiMinus) at (0.5,-0.5); \coordinate (tiPlus) at (1.5,-0.5);
 \coordinate (ti) at (1,-0.5);
\draw [-] (lineA) -- (lineB);
\draw [fill=white] (tiMinus) circle[radius= 0.2 em]; \node[left,below] at (tiMinus) {$t_i-\tfrac h 6 \hspace{1.0cm}$};
\draw [fill=white] (tiPlus) circle[radius= 0.2 em]; \node[below] at (tiPlus) {$\hspace{1.0cm}t_i+\tfrac h 6$};
\node[black] at (ti) {\textbullet}; \node[below] at (ti) {$t_i^{\phantom{+}}$};
\draw[dashed,-Latex] plot coordinates { (lineArrowA) (lineArrowB) };
\coordinate (arrowA) at (-1.2,0.5); \coordinate (arrowC) at (0.1,2);
\coordinate (arrowB) at (-0.95,1.65);
\draw[|-Latex] plot [smooth, tension=0.7] coordinates { (arrowA) (arrowB) (arrowC) };
\node[right,below] at (arrowB) {$\quad\mathbf x$};
\end{tikzpicture}
\hfill
\begin{tikzpicture}
\coordinate (a) at (1,0.8); \coordinate (b) at (1.5,0.5); \coordinate (c) at (2.7,1);
\coordinate (d) at (2.7,2); \coordinate (e) at (2,2.8); \coordinate (f) at (1.3,2.5);
\coordinate (h) at (1.5,1.7); \coordinate (i) at (1,1.2);
\draw[postaction={decorate}, decoration={markings,
    mark=at position 0.30cm with {\coordinate (bim);},
    mark=at position 0.65cm with {\coordinate (bj);},
    mark=at position 1.00cm with {\coordinate (bip);},
    mark=at position 1.70cm with {\coordinate (mj);},
    mark=at position 2.75cm with {\coordinate (bjp);}}]
  plot [smooth, tension=0.75] coordinates {(a) (b) (c) (d) (e) (f) (h) (i) (a)};
\draw[dashed,-Latex] plot [smooth, tension=0.7] coordinates {(1.9,2.7) (1.65,2.65) (1.45,2.45)};
\fill (mj) circle[radius=0.2em];                  \node[below right=-1pt] at (mj) {$\bs m_j$};
\draw[fill=white] (bj) circle[radius=0.2em];      \node[below=1pt] at (bj) {$\bs b_j$};
\draw[fill=white] (bjp) circle[radius=0.2em];     \node[right] at (bjp) {$\bs b_{j+1}$};
\foreach \p/\s in {bim/-, bip/+}{
  \draw[fill=white] (\p) circle[radius=0.2em]; \node at (\p) {\tiny$\otimes$};}
\node[above=2pt] at (bim) {$\bs b_j^-$};
\node[above=2pt] at (bip) {$\bs b_j^+$};
\draw (-2,-0.9) -- (6,-0.9);
\draw[dashed,-Latex] (4.4,-0.7) -- (5.2,-0.7);
\fill (1.5,-0.9) circle[radius=0.2em];            \node[below] at (1.5,-0.9) {$t_j^{\phantom{+}}$};
\draw[fill=white] (-0.75,-0.9) circle[radius=0.2em]; \node[below] at (-0.75,-0.9) {$t_{j-1/2}$};
\draw[fill=white] (3.75,-0.9) circle[radius=0.2em];  \node[below] at (3.75,-0.9) {$t_{j+1/2}$};
\foreach \x in {-1.5,0}{
  \draw[fill=white] (\x,-0.9) circle[radius=0.2em]; \node at (\x,-0.9) {\tiny$\otimes$};}
\node[above left=1pt and -4pt] at (-1.1,-0.9) {$t_{j-1/2}-\tfrac h6$};
\node[above right=1pt and -4pt] at (-0.4,-0.9) {$t_{j-1/2}+\tfrac h6$};
\draw[|-Latex] plot [smooth, tension=0.7] coordinates {(-1.2,0.5) (-0.95,1.65) (0.1,2)};
\node[right,below] at (-0.95,1.65) {$\quad\mathbf x$};
\end{tikzpicture}
\caption[Trial and test points on the curve]{Top: trial points $\bs m_i$ (where the Dirac deltas of $T_h$ sit and where the nodal values of $S_h$ are attached) and near test points $\bs x_i^\pm$. Bottom: trial points $\bs m_j$, $\bs b_j$ (the breakpoints of the piecewise constant functions of $S_h$) and the shifted breakpoints $\bs b_j^\pm$, used by the hypersingular operator. For $a<1$ the far test points $\mathbf x(t_i\pm\frac56h)$ are also needed, but they are the points $\bs x_{i\pm1}^\mp$ of the picture.}\label{fig:sampled}
\end{figure}

\paragraph{The trial points.} The method needs very little information from the curve. By Section \ref{sec:method:spaces}, the trial side involves only the images of the nodes and of the breakpoints, together with the scaled normal vectors at the nodes,
\begin{equation}\label{eq:trialpts}
\bs m_i:=\mathbf x(t_i),\qquad \bs b_i:=\mathbf x(t_{i-1/2}),\qquad \bs n_i:=h\,\bs n(t_i),
\end{equation}
the \emph{trial points}, see Figure \ref{fig:sampled}: the sources of \eqref{eq:Adelta} and \eqref{eq:Achi} sit at the $\bs m_j$, those of \eqref{eq:ADchi} at the $\bs b_j$, and the scaled normals carry the Jacobian, $|\bs n_i|=h|\mathbf x'(t_i)|$ being the length of the arc of $\Gamma$ assigned to $\bs m_i$ up to $\mathcal O(h^3)$. In terms of the original (non-parametrized) quantities on $\Gamma$, the coefficients of the unknowns are read as
\[
(\Qm\bs f_h)_j\approx U(\bs m_j),\qquad \eta_j\approx h\,\partial_nU(t_j)=\nabla U(\bs m_j)\cdot\bs n_j ,
\]
i.e., from samples of $U$ and $\nabla U$ on the curve, with no Jacobian to compute.

\paragraph{The test points.} The test side, by Section \ref{sec:method:test}, involves the images of the observation nodes, the \emph{test points}, with the scaled normals at them, and the images of the shifted breakpoints at which $\DD\chi_i^\star$ sits:
\begin{equation}\label{eq:sampled}
\begin{alignedat}{6}
\bs x_i^\pm&:=\mathbf x(t_i\pm\tfrac h6), &\qquad \bs n_i^\pm&:=h\,\bs n(t_i\pm\tfrac h6), &\qquad & \text{(near test points)}\\
\bs y_i^\pm&:=\mathbf x(t_i\pm\tfrac56h), & \widetilde{\bs n}_i^\pm&:=h\,\bs n(t_i\pm\tfrac56h), & & \text{(far test points)}\\
\bs b_i^\pm&:=\mathbf x(t_{i-1/2}\pm\tfrac h6), & \bs c_i^\pm&:=\mathbf x(t_{i-1/2}\pm\tfrac56h). & & \text{(shifted breakpoints)}
\end{alignedat}
\end{equation}
Since $\bs y_i^+=\bs x_{i+1}^-$ and $\bs y_i^-=\bs x_{i-1}^+$, the far test points are not new points: the two families together are the $2N$ points $\{\mathbf x(t_i\pm\frac h6)\}$, and similarly $\bs c_i^\pm\in\{\bs b_j^\pm\}$.

\paragraph{Functions on $\Gamma$.} The same symbols are used for a function $F:\Gamma\to\C$ of a point of $\Gamma$:
\[
\{F\}_i:=\frac a2\big(F(\bs x_i^+)+F(\bs x_i^-)\big)+\frac{1-a}2\big(F(\bs y_i^+)+F(\bs y_i^-)\big),\qquad \avg{F}:=(\{F\}_i)_{i=1}^N .
\]

\paragraph{The mixing matrices.} Since $\bs y_i^+=\bs x_{i+1}^-$ and $\bs y_i^-=\bs x_{i-1}^+$, the averaged evaluations only need the values at the $2N$ near test points:
\begin{equation}\label{eq:Ppm}
\avg{F}=\mathrm P_{a,+}F(\bs x^+)+\mathrm P_{a,-}F(\bs x^-),\qquad F(\bs x^\pm):=\big(F(\bs x_i^\pm)\big)_{i=1}^N,
\end{equation}
where $\mathrm P_{a,+}$ is the circulant matrix with $\frac a2$ on the diagonal and $\frac{1-a}2$ on the subdiagonal (and in the entry $(1,N)$), and $\mathrm P_{a,-}:=\mathrm P_{a,+}^\top$. For $a=1$, $\mathrm P_{a,\pm}=\frac12\mathrm I$. The matrices \eqref{eq:matrices} below are built in the same way, row by row: each one is $\mathrm P_{a,+}$ times the matrix of evaluations at the $\bs x_i^+$ plus $\mathrm P_{a,-}$ times the matrix of evaluations at the $\bs x_i^-$ (at the $\bs b_i^\pm$ for $\widetilde{\mathrm V}_h$). Hence the number of kernel evaluations does not depend on $a$, and the mixing parameter enters the method only through $\mathrm P_{a,\pm}$ and $\mathrm M_b$.

\paragraph{Discrete operators.} All the matrices of the method are \emph{averaged evaluations of the kernels} \eqref{eq:ops}, with sources at the trial points, i.e., they are obtained by applying the continuous operators to Dirac deltas and observing the result with \eqref{eq:avg}. For $i,j=1,\ldots,N$ let
\begin{subequations}\label{eq:matrices}
\begin{alignat}{6}
(\mathrm V_h)_{ij}&:=\big\{\Phi_k(\mathbf x(\cdot)-\bs m_j)\big\}_i
=\tfrac a2\big(\Phi_k(\bs x_i^+-\bs m_j)+\Phi_k(\bs x_i^--\bs m_j)\big)\notag\\
&\qquad\qquad\qquad\qquad\quad+\tfrac{1-a}2\big(\Phi_k(\bs y_i^+-\bs m_j)+\Phi_k(\bs y_i^--\bs m_j)\big),\label{eq:Vh}\\
(\mathrm K_h)_{ij}&:=\Big\{\tfrac{\imath k}4H_1^{(1)}(k|\mathbf x(\cdot)-\bs m_j|)\frac{(\mathbf x(\cdot)-\bs m_j)\cdot\bs n_j}{|\mathbf x(\cdot)-\bs m_j|}\Big\}_i,\label{eq:Kh}\\
(\mathrm J_h)_{ij}&:=\Big\{\tfrac{\imath k}4H_1^{(1)}(k|\mathbf x(\cdot)-\bs m_j|)\frac{(\bs m_j-\mathbf x(\cdot))\cdot h\bs n(\cdot)}{|\mathbf x(\cdot)-\bs m_j|}\Big\}_i,\label{eq:Jh}\\
(\mathrm R_h)_{ij}&:=\big\{\Phi_k(\mathbf x(\cdot)-\bs m_j)\,\big(h\bs n(\cdot)\cdot\bs n_j\big)\big\}_i,\label{eq:Rh}\\
(\widetilde{\mathrm V}_h)_{ij}&:=\tfrac a2\big(\Phi_k(\bs b_i^+-\bs b_j)+\Phi_k(\bs b_i^--\bs b_j)\big)+\tfrac{1-a}2\big(\Phi_k(\bs c_i^+-\bs b_j)+\Phi_k(\bs c_i^--\bs b_j)\big),\label{eq:Vtilde}
\end{alignat}
\end{subequations}
where in \eqref{eq:Jh} and \eqref{eq:Rh} the scaled normal $h\bs n(\cdot)$ is evaluated at the observation nodes, i.e., it is $\bs n_i^\pm$ or $\widetilde{\bs n}_i^\pm$. The matrix $\widetilde{\mathrm V}_h$ is the single layer matrix \eqref{eq:Vh} for the \emph{shifted grid} of breakpoints: $\bs b_j$ plays the role of $\bs m_j$ and $\bs b_i^\pm,\bs c_i^\pm$ the role of $\bs x_i^\pm,\bs y_i^\pm$. No diagonal is singular, because the observation nodes never coincide with the sources: modulo $1$,
\[
|t_i\pm\tfrac h6-t_j|\ge\tfrac h6,\qquad |t_{i-1/2}\pm\tfrac h6-t_{j-1/2}|\ge\tfrac h6,
\]
the second inequality for $\widetilde{\mathrm V}_h$, and the same holds for the far nodes $t_i\pm\frac56h$. This is why the observation nodes are placed off the grid; the particular value $\frac h6$ is explained at the end of Section \ref{sec:method:test}. In general, $\mathrm J_h$ is not the transpose of $\mathrm K_h$, and $\mathrm V_h$ and $\mathrm W_h$ are not symmetric, although $\KK^\top$ is the transpose of $\KK$ and $\VV$, $\WW$ are symmetric, see \eqref{eq:transpose}. The reason is that all the matrices have their sources at the trial points and their evaluations at the test points, and these are different sets. The transposition relations between the formulations of Section \ref{sec:bie:geom} therefore do not carry over to the discrete level.

The discrete hypersingular matrix is built from Maue's formula \eqref{eq:ops:W}:
\begin{equation}\label{eq:Wh}
\mathrm W_h:=\mathrm W_h^{\DD}-k^2\,\Qm\,\mathrm R_h\,\Qm,\qquad
\mathrm W_h^{\DD}:=\mathrm D_h^\top\widetilde{\mathrm V}_h\mathrm D_h,\qquad
\mathrm D_h:=\mathrm{circ}(1,0,\ldots,0,-1),
\end{equation}
where $\mathrm D_h$ is the difference matrix of \eqref{eq:Dchi}, $(\mathrm D_h\bs f_h)_j=f_j-f_{j-1}$, so that $(\mathrm W_h^{\DD})_{ij}=(\widetilde{\mathrm V}_h)_{ij}-(\widetilde{\mathrm V}_h)_{i+1,j}-(\widetilde{\mathrm V}_h)_{i,j+1}+(\widetilde{\mathrm V}_h)_{i+1,j+1}$. These four terms are the difference in $j$ of \eqref{eq:ADchi} and the difference in $i$ of \eqref{eq:testDer}, with no quadrature involved. The term $\Vn$ is discretized with \eqref{eq:Achi} on the trial side and with \eqref{eq:testN} on the test side. This way of discretizing the hypersingular operator, differences of the kernel matrix for the principal part and a quadrature rule for the lower order part, goes back to \cite{DoLuSa:2014}.

The discrete potentials are, for $\bs z\in\R^2\setminus\Gamma$,
\begin{equation}\label{eq:poth}
\SL_h(\bs z)\bs\eta_h:=\sumN j\Phi_k(\bs z-\bs m_j)\,\eta_j,\quad
\DL_h(\bs z)\bs f_h:=\sumN j\tfrac{\imath k}4H_1^{(1)}(k|\bs z-\bs m_j|)\frac{(\bs z-\bs m_j)\cdot\bs n_j}{|\bs z-\bs m_j|}\,(\Qm\bs f_h)_j .
\end{equation}
These are the rules \eqref{eq:Adelta} and \eqref{eq:Achi} of Section \ref{sec:method:spaces} applied to the kernels of the potentials: the single layer potential of $\eta_h$ is computed exactly, the double layer potential of $f_h$ with the rule \eqref{eq:Qrule} on each element.

\subsection{Data and linear systems}\label{sec:method:eqs}

The data are also sampled on the curve. For Dirichlet data $g$ (a Dirichlet-type function, $g=\gamma^+U$) and Neumann data $\lambda$ ($\lambda=\partial_n^+U$, Neumann-type) we store the vectors of averaged evaluations \eqref{eq:avgvec} at the observation nodes,
\begin{equation}\label{eq:data}
\avg{g}=\avg{U\circ\mathbf x},\qquad
h\avg{\lambda}=\avg{\nabla U(\mathbf x(\cdot))\cdot h\bs n(\cdot)} ,
\end{equation}
the second one with the scaled normals and no separate factor $h$. These sampled vectors are all that is needed whenever a datum is \emph{tested}, i.e., when it appears as the right-hand side of an identity or under the identity operator, which is the case in the indirect formulations, see Table \ref{tab:systems}.

\begin{table}[ht]
\centering
\renewcommand{\arraystretch}{1.35}
\small
\begin{tabular}{llll}
\toprule
 & Linear system & Unknown & Potential\\
\midrule
\fm{iD1} & $\mathrm V_h\bs\eta_h=\avg{g}$ & $\bs\eta_h\leftrightarrow\eta_h\in T_h$ & $U_h=\SL_h\bs\eta_h$\\
\fm{iD2} & $(\tfrac12\mathrm M_b+\mathrm K_h\Qm)\bs f_h=\avg{g}$ & $\bs f_h\leftrightarrow f_h\in S_h$ & $U_h=\DL_h\bs f_h$\\
\fm{iN1} & $(-\tfrac12\mathrm M_b+\Qm\mathrm J_h)\bs\eta_h=h\Qm\avg{\lambda}$ & $\bs\eta_h\leftrightarrow\eta_h\in T_h$ & $U_h=\SL_h\bs\eta_h$\\
\fm{iN2} & $\mathrm W_h\bs f_h=-h\Qm\avg{\lambda}$ & $\bs f_h\leftrightarrow f_h\in S_h$ & $U_h=\DL_h\bs f_h$\\
\bottomrule
\end{tabular}
\caption[Discrete indirect formulations]{The discrete indirect formulations (exterior problems of Table \ref{tab:bie}). For the interior problems, the terms with $\mathrm M_b$ change sign.}\label{tab:systems}
\end{table}

\paragraph{Direct formulations.} In the direct formulations a datum is also the argument of an integral operator and of a potential: it then plays the role of a trial function, and it is replaced by the projected datum \eqref{eq:dataproj},
\[
g_h\in S_h\ \text{ with }\ \bs g_h=\mathrm M_b^{-1}\avg{g},\qquad
\lambda_h\in T_h\ \text{ with }\ \bs\lambda_h=h\,\mathrm M_b^{-1}\Qm\avg{\lambda}.
\]
The resulting systems are collected in Table \ref{tab:dirsystems}. Up to $\mathcal O(h^4)$, $\bs\lambda_h$ is the vector of samples $(\nabla U(\bs m_j)\cdot\bs n_j)_j$, and $\Qm\bs g_h$ the vector of nodal values $(g(t_j))_j=(U(\bs m_j))_j$, which is what enters \fm{dD1} through $\mathrm K_h\Qm$. In \fm{dD2}, however, $\bs g_h$ enters $\mathrm W_h$ without $\Qm$, and the projected datum cannot be replaced by the nodal values: doing so reduces the order to two (observed numerically; the variant is not analyzed, see Remark \ref{rem:helm}).

\begin{table}[ht]
\centering
\renewcommand{\arraystretch}{1.35}
\small
\begin{tabular}{llll}
\toprule
 & Linear system & Unknown & Potential\\
\midrule
\fm{dD1} & $\mathrm V_h\bs\eta_h=-\tfrac12\avg{g}+\mathrm K_h\Qm\bs g_h$ & $\bs\eta_h\approx(\nabla U(\bs m_j)\cdot\bs n_j)_j$ & $U_h=\DL_h\bs g_h-\SL_h\bs\eta_h$\\
\fm{dD2} & $(\tfrac12\mathrm M_b+\Qm\mathrm J_h)\bs\eta_h=-\mathrm W_h\bs g_h$ & idem & idem\\
\fm{dN1} & $(-\tfrac12\mathrm M_b+\mathrm K_h\Qm)\bs f_h=\mathrm V_h\bs\lambda_h$ & $\Qm\bs f_h\approx(U(\bs m_j))_j$ & $U_h=\DL_h\bs f_h-\SL_h\bs\lambda_h$\\
\fm{dN2} & $\mathrm W_h\bs f_h=-\tfrac12h\Qm\avg{\lambda}-\Qm\mathrm J_h\bs\lambda_h$ & idem & idem\\
\bottomrule
\end{tabular}
\caption[Discrete direct formulations]{The discrete direct formulations (exterior problems of Table \ref{tab:bie}), with the projected data \eqref{eq:dataproj}. For the interior problems, the terms with the factor $\frac12$ and the potential change sign.}\label{tab:dirsystems}
\end{table}

\paragraph{Combined formulations.} The eight systems of Tables \ref{tab:systems} and \ref{tab:dirsystems} follow the rules of Sections \ref{sec:method:spaces} and \ref{sec:method:test} to the letter: each equation is of one type, its unknown is of the matching type, and every term is computed with \eqref{eq:Adelta}--\eqref{eq:ADchi} and tested with \eqref{eq:testD}--\eqref{eq:testDer}. The combined formulations of Table \ref{tab:combined} do not: they add an equation that holds in $H^{1/2}$ to one that holds in $H^{-1/2}$, or apply to the same unknown operators that expect arguments of both types. The unknown is then of one type and the equation is tested in one of the two spaces, and the terms of the ``other'' type have to be converted. Besides the projected data \eqref{eq:dataproj}, there are two conversions, one on each side:
\begin{enumerate}[nosep,label=\textup{(\alph*)}]
\item on the trial side, $f_h\in S_h$ is used as a Neumann-type quantity, as the argument of an operator (\fm{BW-D}, \fm{BW-N}) or under the identity in an equation tested with the $\chi_i^\star$ (\fm{BW-N}, \fm{BM-N}).  In both cases $f_h$ is replaced by the deltas \eqref{eq:StoT}.
The operator is then applied to these deltas as in \eqref{eq:Achi}, and the identity pairs them with the $\chi_i^\star$ through $\mathrm M_b$, \eqref{eq:idrules};

\item on the test side, a Dirichlet-type function is tested as if it were of Neumann type ($\VV\eta_h$, the datum $g$ and $\KK g_h$ in \fm{BM-D}; $\KK f_h$ and $\VV\lambda_h$ in \fm{BM-N}): it is observed and multiplied by $h\Qm$, \eqref{eq:testN}. Unlike (a), this involves no choice: it is a well defined integral of a function and \eqref{eq:testN} is the rule used for all of them.
\end{enumerate}
Equation \fm{BM-D}, as written in \eqref{eq:combined:BMD}, adds a Dirichlet-type identity to a Neumann-type one. We discretize it in the second kind form obtained by multiplying it by $(\imath\bs\alpha)^{-1}$,
\[
\big(\tfrac12\II+\KK^\top+(\imath\bs\alpha)^{-1}\VV\big)\lambda=(\imath\bs\alpha)^{-1}(-\tfrac12\II+\KK)g-\WW g .
\]
Its principal part is the identity acting on a Neumann-type unknown, and it is tested with the $\chi_i^\star$, as in \fm{dD2}. The matrices are the same as before; only the way they are combined changes. Both conversions occur only in terms of lower order than the principal part of the equation. The explicit factors $h$ in Table \ref{tab:combsystems} are those that the scaled normals do not carry; without them the systems are still combined formulations, but with the coupling constant $\alpha/h$ instead of $\alpha$ (and $\alpha h$ in \fm{BM-D}).

\begin{table}[ht]
\centering
\renewcommand{\arraystretch}{1.3}
\begin{tabular}{@{}lll@{}}
\toprule
 & Linear system & Unknown and potential\\
\midrule
\fm{BW-D} & $(\tfrac12\mathrm M_b+\mathrm K_h\Qm-\imath\alpha h\mathrm V_h\Qm)\bs f_h=\avg{g}$ & $\bs f_h\leftrightarrow f_h\in S_h$\\
 & & $U_h=\DL_h\bs f_h-\imath\alpha h\SL_h\Qm\bs f_h$\\[1mm]
\fm{BW-N} & $(\mathrm W_h-\tfrac{\imath\alpha}2h\mathrm M_b\Qm+\imath\alpha h\Qm\mathrm J_h\Qm)\bs f_h$ & idem\\
 & $\quad=-h\Qm\avg{\lambda}$ & \\[1mm]
\fm{BM-D} & $(\tfrac12\mathrm M_b+\Qm\mathrm J_h+\tfrac{h}{\imath\alpha}\Qm\mathrm V_h)\bs\eta_h=\bs r_{\rm BM}$, & $\bs\eta_h\approx(\nabla U(\bs m_j)\cdot\bs n_j)_j$\\
 & $\quad\bs r_{\rm BM}:=\tfrac{h}{\imath\alpha}(-\tfrac12\Qm\avg{g}+\Qm\mathrm K_h\Qm\bs g_h)$ & $U_h=\DL_h\bs g_h-\SL_h\bs\eta_h$\\
 & $\qquad\qquad-\mathrm W_h\bs g_h$ & \\[1mm]
\fm{BM-N} & $(\mathrm W_h+\tfrac{\imath\alpha}2h\mathrm M_b\Qm-\imath\alpha h\Qm\mathrm K_h\Qm)\bs f_h=\bs s_{\rm BM}$, & $\Qm\bs f_h\approx(U(\bs m_j))_j$\\
 & $\quad\bs s_{\rm BM}:=-\tfrac12h\Qm\avg{\lambda}-\Qm\mathrm J_h\bs\lambda_h$ & $U_h=\DL_h\bs f_h-\SL_h\bs\lambda_h$\\
 & $\qquad\qquad-\imath\alpha h\Qm\mathrm V_h\bs\lambda_h$ & \\
\bottomrule
\end{tabular}
\caption[Discrete combined formulations]{The discrete combined formulations of Table \ref{tab:combined} ($\alpha$ is the parametrized coupling constant of Remark \ref{rem:weighted}). Everything is tested with $S_h^\star$ in \fm{BM-D}, \fm{BW-N} and \fm{BM-N}, and with $T_h^\star$ in \fm{BW-D}.}\label{tab:combsystems}
\end{table}

\paragraph{Variable coefficients.} In the classical combined formulations ($\alpha_\Gamma$ constant, Remark \ref{rem:weighted}) and in the Robin equations \eqref{eq:robin1:bie}, \eqref{eq:robin:bie} and \fm{BM-R}, smooth coefficients multiply the unknown and the operators. Four rules cover all the cases; where the coefficient is placed matters, see Section \ref{sec:num}.
\begin{enumerate}[nosep,label=\textup{(\roman*)}]
\item \emph{Identity with a coefficient, unknown in $S_h$.} The term $\bs\vartheta f$ with $\vartheta$ smooth and $1$-periodic, tested with $\chi_i^\star$, is discretized by
\begin{equation}\label{eq:idmu}
\langle\chi_i^\star,\bs\vartheta f_h\rangle\rightsquigarrow h\,(\mathrm M_b\Dg{\vartheta}\Qm\bs f_h)_i,\qquad\Dg{\vartheta}:=\mathrm{diag}\big(\vartheta(t_1),\ldots,\vartheta(t_N)\big),
\end{equation}
i.e., the coefficient multiplies the nodal values $\Qm\bs f_h$ of \eqref{eq:idrules}. For an unknown in $T_h$ the rule is $(\mathrm M_b\Dg{\vartheta}\bs\eta_h)_i$; the coefficient enters exactly, since $\bs\vartheta\delta_j=\vartheta(t_j)\delta_j$.
\item \emph{Operators with a coefficient on the right.} The operator $\AA\bs\vartheta$ has the kernel $A(t,\tau)\vartheta(\tau)$: the coefficient multiplies the density, and nothing new is computed. On $T_h$, $\bs\vartheta\eta_h=\sum_j\vartheta(t_j)\eta_j\delta_j$, and therefore the matrix is $\mathrm A_h\Dg{\vartheta}$. On $S_h$, $f_h$ is first converted to $T_h$ by \eqref{eq:StoT} with the coefficient on the nodal values,
\[
\bs\vartheta f_h\rightsquigarrow h\sum_j\vartheta(t_j)(\Qm\bs f_h)_j\,\delta_j,
\]
so that the matrix becomes  $h\mathrm A_h\Dg{\vartheta}\Qm$, and the potential of $\bs\vartheta f_h$ is $\SL_h(h\Dg{\vartheta}\Qm\bs f_h)$. A coefficient on the left of an operator is never discretized as such: in the formulations of this text it only appears in front of a whole Dirichlet-type identity, and it is treated by (iv).
\item \emph{Data.} Coefficients multiplying the data are applied before sampling, exactly.
\item \emph{A coefficient on a Dirichlet-type identity.} In \fm{BM-N} and \fm{BM-R} the coefficient $\alpha$, and in \fm{BM-D} the coefficient $(\imath\alpha)^{-1}$, multiplies a whole Dirichlet-type identity $r=0$ inside an equation of Neumann type, so that $\bs\vartheta r$ has to be tested with the $\chi_i^\star$. The discrete terms of $r$ form a vector $\bs\varrho\approx\avg{r}$ of averaged evaluations; in \fm{BM-N},
\[
r=(\tfrac12\II-\KK)g+\VV\lambda\quad\rightsquigarrow\quad
\bs\varrho=\big(\tfrac12\mathrm M_b-\mathrm K_h\Qm\big)\bs f_h+\mathrm V_h\bs\lambda_h.
\]
For a constant $\vartheta$ the test is $h\vartheta\Qm\bs\varrho$, by \eqref{eq:testN}. For a variable one, $\bs\varrho$ is first read as an element $r_h\in S_h$, with coefficients $\mathrm M_b^{-1}\bs\varrho$, as the data in \eqref{eq:dataproj}, and then (i) is applied to $\bs\vartheta r_h$:
\begin{equation}\label{eq:residmu}
\langle\chi_i^\star,\bs\vartheta r\rangle\rightsquigarrow\langle\chi_i^\star,\bs\vartheta r_h\rangle\rightsquigarrow(\mathrm G_\vartheta\bs\varrho)_i,\qquad\mathrm G_\vartheta:=h\,\mathrm M_b\Dg{\vartheta}\Qm\mathrm M_b^{-1}.
\end{equation}
The rule agrees with the previous ones: for a constant $\vartheta$, $\mathrm G_\vartheta=h\vartheta\Qm$, since $\mathrm M_b$ and $\Qm$ commute, and on the term $\frac12\mathrm M_b\bs f_h$ it gives \eqref{eq:idmu}. No kernel is evaluated again: the system uses only the matrices \eqref{eq:matrices}, $\mathrm M_b$, $\Qm$ and diagonal matrices. Its consistency is proved in Corollary \ref{cor:cons:log:mu}.
\end{enumerate}

\paragraph{The classical combined formulations.} With the classical choice, $\alpha$ is the smooth function \eqref{eq:alphaparam}. In \fm{BW-D} and \fm{BW-N} it multiplies the density $f_h\in S_h$ before any operator acts on it, so that rules (i) and (ii) apply: $\alpha\Qm$ becomes $\Dg{\alpha}\Qm$ in the identity term, in the operators and in the potential, and nothing new has to be computed. In \fm{BM-D} and \fm{BM-N} it multiplies a whole Dirichlet-type identity, and we use rule (iv): the factor $\alpha h\Qm$ (or $\frac h{\imath\alpha}\Qm$) in front of the Dirichlet-type terms becomes $\mathrm G_\alpha$ (or $\mathrm G_{(\imath\alpha)^{-1}}$). The four systems are in Table \ref{tab:varsystems}; for a constant $\alpha$ they are those of Table \ref{tab:combsystems}.

\paragraph{The Robin equations.} The three Robin equations are direct formulations in which the Neumann datum is replaced by $\lambda=\ell-\bs\mu g$, with $\mu:=|\mathbf x'|\,(\mu_\Gamma\circ\mathbf x)$ (Remark \ref{rem:jac}). The datum $\ell$, of Neumann type, is sampled and projected as $\lambda$ in \eqref{eq:data} and \eqref{eq:dataproj}, $\bs\ell_h:=h\,\mathrm M_b^{-1}\Qm\avg{\ell}$, and the term $\bs\mu g$, a coefficient times the unknown, is discretized by rules (i)--(iii). The systems are in Table \ref{tab:varsystems}.
\begin{itemize}[nosep,leftmargin=4.2em,labelwidth=3.6em,labelsep=0.6em,align=left]
\item[\fm{R1}] The unknown $p=\mu^{-1}\ell-g$ is of Dirichlet type, $p_h\in S_h$, and the equation is tested with the $\delta_i^\star$, as \fm{dN1}. The datum $\tilde g:=\mu^{-1}\ell$ is of Dirichlet type: the coefficient is applied before sampling (rule (iii)), and $\tilde g$ is sampled and projected as $g$, $\bs{\tilde g}_h:=\mathrm M_b^{-1}\avg{\tilde g}$. By rule (ii), $\VV\bs\mu$ on $S_h$ has the matrix $h\mathrm V_h\Dg{\mu}\Qm$, and the same conversion gives $\lambda_h=\bs\mu p_h\rightsquigarrow h\Dg{\mu}\Qm\bs p_h$ in the potential.
\item[\fm{R2}] It is \fm{dN2} with $\lambda=\ell-\bs\mu g$, replaced by rule (i) where $\lambda$ is tested and by rule (ii) where it is the argument of an operator or of the potential:
\[
h\Qm\avg{\lambda}\rightsquigarrow h\Qm\avg{\ell}-h\mathrm M_b\Dg{\mu}\Qm\bs g_h,\qquad \bs\lambda_h\rightsquigarrow\bs\ell_h-h\Dg{\mu}\Qm\bs g_h.
\]
\item[\fm{BM-R}] It is \fm{BM-N} with the same two replacements, and the coefficient $\alpha$ of the Dirichlet-type identity is treated by rule (iv).
\end{itemize}
For the interior problems, \fm{R1} and \fm{R2} change the sign of the terms with the factor $\frac12$ and of the potential, as in Table \ref{tab:dirsystems}.

\begin{table}[ht]
\centering
\renewcommand{\arraystretch}{1.3}
\small
\begin{tabular}{@{}lll@{}}
\toprule
 & Linear system & Unknown and potential\\
\midrule
\fm{BW-D} & $(\tfrac12\mathrm M_b+\mathrm K_h\Qm-\imath h\mathrm V_h\Dg{\alpha}\Qm)\bs f_h=\avg{g}$ & $\bs f_h\leftrightarrow f_h\in S_h$\\
 & & $U_h=\DL_h\bs f_h-\imath h\SL_h\Dg{\alpha}\Qm\bs f_h$\\[1mm]
\fm{BW-N} & $(\mathrm W_h-\tfrac{\imath}2h\mathrm M_b\Dg{\alpha}\Qm+\imath h\Qm\mathrm J_h\Dg{\alpha}\Qm)\bs f_h$ & idem\\
 & $\quad=-h\Qm\avg{\lambda}$ & \\[1mm]
\fm{BM-D} & $(\tfrac12\mathrm M_b+\Qm\mathrm J_h+\mathrm G_{(\imath\alpha)^{-1}}\mathrm V_h)\bs\eta_h$ & $\bs\eta_h\approx(\nabla U(\bs m_j)\cdot\bs n_j)_j$\\
 & $\quad=\mathrm G_{(\imath\alpha)^{-1}}(-\tfrac12\avg{g}+\mathrm K_h\Qm\bs g_h)-\mathrm W_h\bs g_h$ & $U_h=\DL_h\bs g_h-\SL_h\bs\eta_h$\\[1mm]
\fm{BM-N} & $\big(\mathrm W_h+\imath\,\mathrm G_\alpha(\tfrac12\mathrm M_b-\mathrm K_h\Qm)\big)\bs f_h$ & $\Qm\bs f_h\approx(U(\bs m_j))_j$\\
 & $\quad=-\tfrac12h\Qm\avg{\lambda}-\Qm\mathrm J_h\bs\lambda_h-\imath\,\mathrm G_\alpha\mathrm V_h\bs\lambda_h$ & $U_h=\DL_h\bs f_h-\SL_h\bs\lambda_h$\\
\midrule
\fm{R1} & $(\tfrac12\mathrm M_b-\mathrm K_h\Qm-h\mathrm V_h\Dg{\mu}\Qm)\bs p_h$ & $(\Qm\bs p_h)_j\approx\partial_\nu U(\bs m_j)/\mu_\Gamma(\bs m_j)$\\
 & $\quad=\tfrac12\avg{\tilde g}-\mathrm K_h\Qm\bs{\tilde g}_h$ & $U_h=\DL_h(\bs{\tilde g}_h-\bs p_h)-h\SL_h\Dg{\mu}\Qm\bs p_h$\\[1mm]
\fm{R2} & $(\mathrm W_h-\tfrac12h\mathrm M_b\Dg{\mu}\Qm-h\Qm\mathrm J_h\Dg{\mu}\Qm)\bs g_h$ & $\Qm\bs g_h\approx(U(\bs m_j))_j$\\
 & $\quad=-\tfrac12h\Qm\avg{\ell}-\Qm\mathrm J_h\bs\ell_h$ & $U_h=\DL_h\bs g_h-\SL_h\bs\lambda_h$,\\
 & & $\bs\lambda_h:=\bs\ell_h-h\Dg{\mu}\Qm\bs g_h$\\[1mm]
\fm{BM-R} & $\big(\mathrm W_h-\tfrac12h\mathrm M_b\Dg{\mu}\Qm-h\Qm\mathrm J_h\Dg{\mu}\Qm$ & idem\\
 & $\quad+\imath\,\mathrm G_\alpha(\tfrac12\mathrm M_b-\mathrm K_h\Qm-h\mathrm V_h\Dg{\mu}\Qm)\big)\bs g_h$ & \\
 & $\quad=-\tfrac12h\Qm\avg{\ell}-\Qm\mathrm J_h\bs\ell_h-\imath\,\mathrm G_\alpha\mathrm V_h\bs\ell_h$ & \\
\bottomrule
\end{tabular}
\caption[Discrete combined formulations with variable coupling; discrete Robin equations]{Top: the discrete combined formulations with a variable coupling function $\alpha$ \eqref{eq:alphaparam}, with $\mathrm G_\vartheta$ as in \eqref{eq:residmu}; for a constant $\alpha$, $\Dg{\alpha}=\alpha\mathrm I$ and $\mathrm G_\alpha=\alpha h\Qm$, and these are the systems of Table \ref{tab:combsystems}. Bottom: the discrete Robin equations, with $\mu:=|\mathbf x'|\,(\mu_\Gamma\circ\mathbf x)$, $\bs\ell_h:=h\,\mathrm M_b^{-1}\Qm\avg{\ell}$, $\tilde g:=\mu^{-1}\ell$ and $\bs{\tilde g}_h:=\mathrm M_b^{-1}\avg{\tilde g}$. Exterior problems. Everything is tested with $T_h^\star$ in \fm{BW-D} and \fm{R1}, and with $S_h^\star$ in the other systems.}\label{tab:varsystems}
\end{table}

\paragraph{Transmission problems.} The systems \eqref{eq:CS} and \eqref{eq:KR} need two copies of the four matrices and of the potentials, $\mathrm V_h^\pm$, $\mathrm K_h^\pm$, $\mathrm J_h^\pm$, $\mathrm W_h^\pm$, $\SL_h^\pm$, $\DL_h^\pm$, built with $k_\pm$ on the same sampled geometry, and nothing else. The unknowns are $f_h\in S_h$ and $\eta_h\in T_h$. The Neumann-type rows (the first one in \eqref{eq:CS}, the second one in \eqref{eq:KR}) are tested with the $\chi_i^\star$, and the Dirichlet-type rows with the $\delta_i^\star$. Every block receives a density of its own type, and the identities are the first two replacements of \eqref{eq:idrules}. Hence, unlike in the combined formulations, no conversion of type is needed. Both systems are direct, with the same right-hand side up to the order of the rows and the factor $\rho$. The data enter as projected data \eqref{eq:dataproj}. As in \fm{dD2}, $\bs g_h$ enters $\mathrm W_h^+$ without $\Qm$, and the projected datum cannot be replaced by nodal values. For an incident wave, however, only the sampled data \eqref{eq:data} are needed. The right-hand sides reduce to
\[
(h\Qm\avg{\lambda},\avg{g})\quad\text{in \eqref{eq:CS}},\qquad (\avg{g},\rho\,h\Qm\avg{\lambda})\quad\text{in \eqref{eq:KR}},
\]
with neither projections nor matrices applied to the data, and the scattered field is $U_h^+=\DL_h^+\bs f_h-\SL_h^+\bs\eta_h$. The reduction for \eqref{eq:CS} is the discrete version of \eqref{eq:CSinc}. It uses the Calder\'on identities of the incident wave, which the discrete operators are expected to satisfy only up to $\mathcal O(h^3)$, by the consistency estimates of Section \ref{sec:cons}. Transmission is not analyzed in this text, but it is expected that this perturbation is of the order of the method and that the problem admits an analysis with the machinery developed here, adapted to its matrix nature (see the end of Section \ref{sec:helmholtz}). The two systems are collected in Table \ref{tab:transsystems}.

\begin{table}[ht]
\centering
\footnotesize
\resizebox{\textwidth}{!}{$\displaystyle
\begin{aligned}
\text{\eqref{eq:CS}}\quad&
\begin{bmatrix}\mathrm W_h^++\rho\,\mathrm W_h^- & \Qm(\mathrm J_h^++\mathrm J_h^-)\\[1mm] -(\mathrm K_h^++\mathrm K_h^-)\Qm & \mathrm V_h^++\rho^{-1}\mathrm V_h^-\end{bmatrix}
\begin{bmatrix}\bs f_h\\[1mm] \bs\eta_h\end{bmatrix}
=\begin{bmatrix}\mathrm W_h^+\bs g_h+\tfrac12h\Qm\avg{\lambda}+\Qm\mathrm J_h^+\bs\lambda_h\\[1mm] \tfrac12\avg{g}-\mathrm K_h^+\Qm\bs g_h+\mathrm V_h^+\bs\lambda_h\end{bmatrix},\\
&U_h^+=\DL_h^+(\bs f_h-\bs g_h)-\SL_h^+(\bs\eta_h-\bs\lambda_h),\qquad U_h^-=\rho^{-1}\SL_h^-\bs\eta_h-\DL_h^-\bs f_h,\\
&\Qm\bs f_h\approx(\gamma^-U^-(\bs m_j))_j,\qquad \bs\eta_h\approx(\rho\,\nabla U^-(\bs m_j)\cdot\bs n_j)_j;\\[3mm]
\text{\eqref{eq:KR}}\quad&
\begin{bmatrix}\tfrac{1+\rho}2\mathrm M_b+(\rho\,\mathrm K_h^--\mathrm K_h^+)\Qm & \mathrm V_h^+-\mathrm V_h^-\\[1mm] \rho\,(\mathrm W_h^+-\mathrm W_h^-) & \tfrac{1+\rho}2\mathrm M_b+\Qm(\rho\,\mathrm J_h^+-\mathrm J_h^-)\end{bmatrix}
\begin{bmatrix}\bs f_h\\[1mm] \bs\eta_h\end{bmatrix}
=\begin{bmatrix}\tfrac12\avg{g}-\mathrm K_h^+\Qm\bs g_h+\mathrm V_h^+\bs\lambda_h\\[1mm] \rho\,(\mathrm W_h^+\bs g_h+\tfrac12h\Qm\avg{\lambda}+\Qm\mathrm J_h^+\bs\lambda_h)\end{bmatrix},\\
&U_h^+,\ U_h^-\ \text{and the reading of }\bs f_h,\ \bs\eta_h\ \text{as in \eqref{eq:CS}}.
\end{aligned}$}
\caption[Discrete transmission systems]{The discrete transmission systems \eqref{eq:CS} and \eqref{eq:KR}, with the projected data \eqref{eq:dataproj} (for an incident wave, the right-hand sides reduce to sampled data, see the text). The superscripts $\pm$ indicate the wave number $k_\pm$; the first row of \eqref{eq:CS} and the second row of \eqref{eq:KR} are tested with $S_h^\star$, the other two with $T_h^\star$.}\label{tab:transsystems}
\end{table}

\section{The method at a glance}\label{sec:glance}

This section looks at the method as a whole, in two ways: as it is implemented, a combination of a few fixed matrices (Section \ref{sec:method:nutshell}), and as it is analyzed, a Petrov--Galerkin scheme (Section \ref{sec:method:pg}).

\subsection{Building blocks, cost and output}\label{sec:method:nutshell}

Section \ref{sec:method} has put the method together piece by piece. Here we collect what it is made of, in the form in which it is implemented. One parametrized curve is sampled once, at the nodes and at the observation nodes; every matrix is a table of point evaluations of a kernel, averaged over the observation nodes; and every decision of the method (which space an unknown lives in, how it is tested, how it is converted and where a coefficient is placed) is an algebraic rule on the same matrices. To change the formulation is to change the combination, not the implementation. All of this is tested, formulation by formulation, in Section \ref{sec:num}; the code and the scripts are in the repository \cite{deltaBEM2027}.

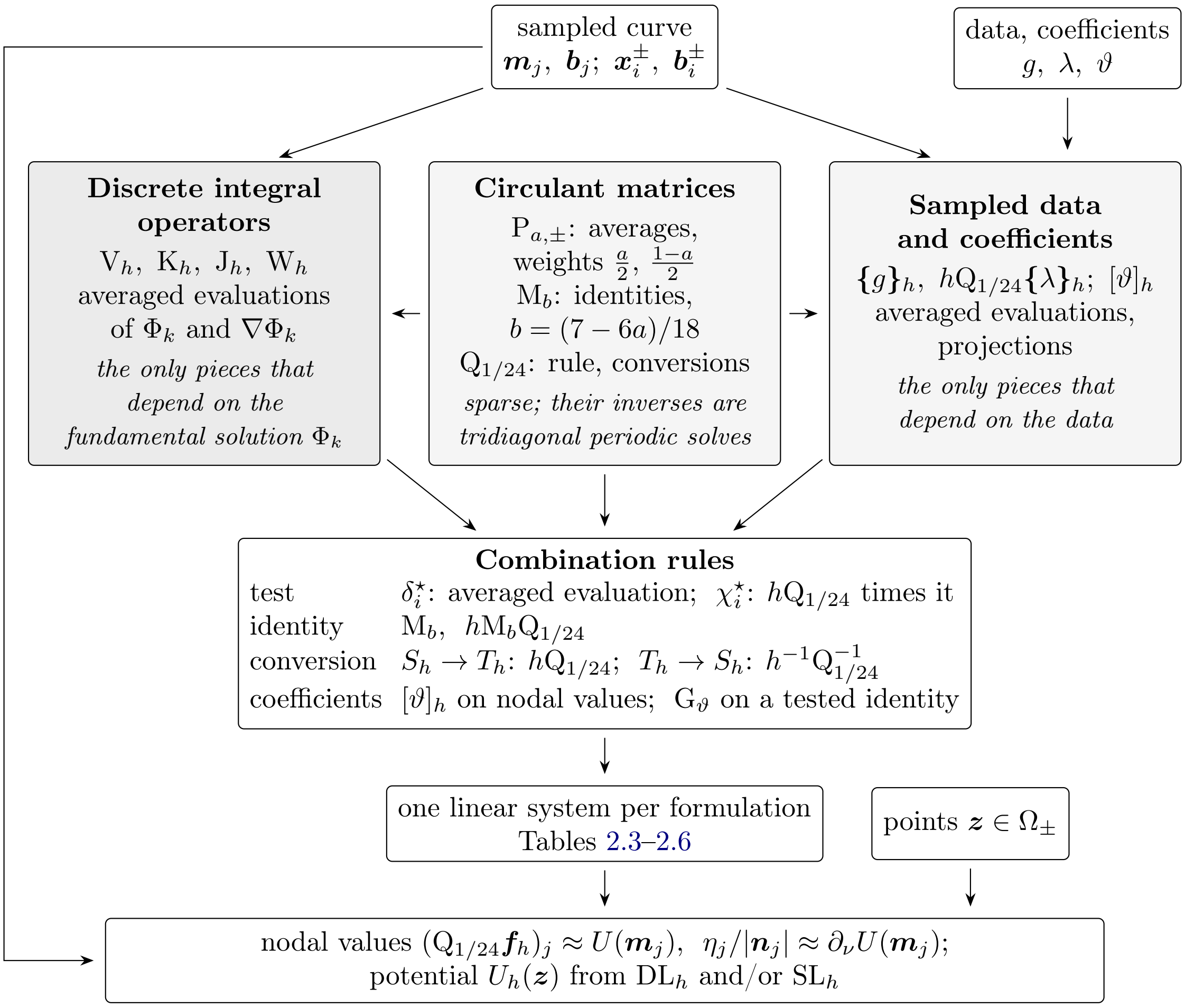
\begin{figure}[ht]
\centering
\newcommand*{\figsub}[1]{{\small #1}}                  
\newcommand*{\fignote}[1]{{\footnotesize\itshape #1}}   
\begin{tikzpicture}[
  >=Stealth, font=\small,                
  shorten >=4pt, shorten <=3pt,          
  node distance=9mm and 6mm,             
  box/.style={draw, rounded corners=2pt, align=center, inner sep=4pt, minimum height=9mm},
  block/.style={box, minimum width=44mm, minimum height=38mm},  
  kern/.style={block, fill=black!8},
  circ/.style={block, fill=black!4},
  ]

\node[circ] (C) {%
  \textbf{Circulant matrices}\\[2pt]
  \figsub{$\mathrm P_{a,\pm}$: averages,}\\
  \figsub{weights $\frac a2$, $\frac{1-a}2$}\\
  \figsub{$\mathrm M_b$: identities,}\\
  \figsub{$b=(7-6a)/18$}\\
  \figsub{$\Qm$: rule, conversions}\\[2pt]
  \fignote{sparse; their inverses are}\\
  \fignote{tridiagonal periodic solves}};

\node[kern, left=of C] (K) {%
  \textbf{Discrete integral}\\
  \textbf{operators}\\[2pt]
  $\mathrm V_h,\ \mathrm K_h,\ \mathrm J_h,\ \mathrm W_h$\\
  \figsub{averaged evaluations}\\
  \figsub{of $\Phi_k$ and $\nabla\Phi_k$}\\[2pt]
  \fignote{the only pieces that}\\
  \fignote{depend on the}\\
  \fignote{fundamental solution $\Phi_k$}};

\node[circ, right=of C] (A) {%
  \textbf{Sampled data}\\
  \textbf{and coefficients}\\[2pt]
  $\avg g,\ h\Qm\avg\lambda;\ \Dg{\vartheta}$\\
  \figsub{averaged evaluations,}\\
  \figsub{projections}\\[2pt]
  \fignote{the only pieces that}\\
  \fignote{depend on the data}};

\node[box, above=of C] (geo) {%
  sampled curve\\
  $\bs m_j,\ \bs b_j;\ \bs x_i^\pm,\ \bs b_i^\pm$};

\node[box, above=of A.north east, anchor=south east] (dat) {%
  data, coefficients\\
  $g,\ \lambda,\ \vartheta$};

\node[box, below=of C] (R) {%
  \textbf{Combination rules}\\[2pt]
  \begin{tabular}{@{}l@{\ \ }l@{}}
    test         & $\delta_i^\star$: averaged evaluation;\ \ $\chi_i^\star$: $h\Qm$ times it\\
    identity     & $\mathrm M_b$,\ \ $h\mathrm M_b\Qm$\\
    conversion   & $S_h\to T_h$: $h\Qm$;\ \ $T_h\to S_h$: $h^{-1}\Qm^{-1}$\\
    coefficients & $\Dg{\vartheta}$ on nodal values;\ \ $\mathrm G_\vartheta$ on a tested identity
  \end{tabular}};

\node[box, below=7mm of R] (S) {%
  one linear system per formulation\\
  Tables \ref{tab:systems}--\ref{tab:varsystems}};

\node[box, right=6mm of S] (Z) {%
  points $\bs z\in\Omega_\pm$};

\node[box, below=7mm of S, minimum width=125mm] (O) {%
  nodal values $(\Qm\bs f_h)_j\approx U(\bs m_j)$,\ \ $\eta_j/|\bs n_j|\approx\partial_\nu U(\bs m_j)$;\\
  potential $U_h(\bs z)$ from $\DL_h$ and/or $\SL_h$};

\draw[->] (geo) -- ($(K.north)+(8mm,0)$);
\draw[->] (geo) -- ($(A.north)+(-8mm,0)$);
\draw[->] (dat.south) -- (dat.south |- A.north);
\draw[->] (C) -- (K);
\draw[->] (C) -- (A);
\foreach \n in {K,C,A} \draw[->] (\n) -- (R);
\draw[->] (R) -- (S);
\draw[->] (S) -- (O);
\draw[->] (Z.south) -- (Z.south |- O.north);
\coordinate (xl) at ($(K.west)+(-3mm,0)$);
\draw[->] (geo.west) -| (xl |- O.west) -- (O.west);
\end{tikzpicture}
\caption[The building blocks of deltaBEM]{The building blocks of deltaBEM. The curve is sampled once, on six uniform grids of $N$ points: two for the trial points $\bs m_j$, $\bs b_j$ and four for the test points $\bs x_i^\pm$, $\bs b_i^\pm$ \eqref{eq:sampled}; the four kernel matrices are computed once; the circulant matrices are sparse and depend only on the mixing parameter $a$: $\mathrm P_{a,\pm}$ carry the averages over the observation nodes, with which the kernel matrices and the vectors of data are built (horizontal arrows), $\mathrm M_b$ discretizes the identity, and $\Qm$ the corrected rule and the conversions between $S_h$ and $T_h$; the data enter through averaged evaluations at the observation nodes, the coefficients through their values at the nodes. Each formulation is a different combination of these pieces, through the rules of Sections \ref{sec:method:spaces}--\ref{sec:method:eqs}: the eight equations of Table \ref{tab:bie}, for the exterior and the interior problems, the five combined equations of Table \ref{tab:combined} and the two Robin equations \eqref{eq:robin1:bie} and \eqref{eq:robin:bie}, fifteen integral equations in all (the transmission systems \eqref{eq:CS} and \eqref{eq:KR} are left aside).}\label{fig:blocks}
\end{figure}

\paragraph{The building blocks.} All the formulations of Section \ref{sec:method} are assembled from the same pieces: the four dense $N\times N$ matrices $\mathrm V_h$, $\mathrm K_h$, $\mathrm J_h$, $\mathrm W_h$ of the boundary integral operators (the last one built from $\widetilde{\mathrm V}_h$ and $\mathrm R_h$), the only ones that depend on the fundamental solution $\Phi_k$ of the Helmholtz equation; the circulant matrices $\mathrm M_b$, for the identities \eqref{eq:idrules}, $\Qm$, for the corrected rule, and $\mathrm P_{a,\pm}$, for the averaged evaluations \eqref{eq:Ppm}; and the two conversions \eqref{eq:StoT} and \eqref{eq:TtoS} between $S_h$ and $T_h$, which are $h\Qm$ and $h^{-1}\Qm^{-1}$. Variable coefficients enter through diagonal matrices, and the data through vectors of averaged evaluations. The circulant matrices also act through their inverses, $\mathrm M_b^{-1}$ to project data \eqref{eq:dataproj} and to read a tested identity as an element of $S_h$ (rule (iv)), and $\Qm^{-1}$; these are tridiagonal periodic solves. A new formulation is a new combination of the same matrices: nothing is recomputed. Figure \ref{fig:blocks} illustrates this philosophy.

\paragraph{Cost.} Each of the kernel matrices \eqref{eq:matrices} is filled with $\mathcal O(N^2)$ evaluations of the kernels at the test points. There is no quadrature on the diagonal, no singularity extraction and no special function beyond $H_0^{(1)}$ and $H_1^{(1)}$. For the Laplace equation ($k=0$), the matrices are built in the same way from $\Phi_0(\bs z)=-\frac1{2\pi}\log|\bs z|$ and its gradient $\nabla\Phi_0(\bs z)=-\frac{\bs z}{2\pi|\bs z|^2}$, and then $\mathrm W_h=\mathrm W_h^{\DD}$. The continuous formulations then need the usual modifications (behavior at infinity, kernel of $\WW$, logarithmic capacity), which we do not consider.

\paragraph{How the solution is read.} The vectors delivered by the linear systems are read as in Section \ref{sec:method:ops}: $(\Qm\bs f_h)_j\approx U(\bs m_j)$ for a Dirichlet-type unknown and $\eta_j/|\bs n_j|\approx\partial_\nu U(\bs m_j)$ for a Neumann-type one; the solution away from $\Gamma$ is the discrete potential \eqref{eq:poth}. For the exterior and interior problems, Sections \ref{sec:conv} and \ref{sec:helmholtz} show that all three quantities carry an $\mathcal O(h^3)$ error for smooth data, that the error of the potential admits an asymptotic expansion in powers of $h$, and that the first term of the error of the nodal values is identified as well.

\subsection{The method as a Petrov--Galerkin scheme}\label{sec:method:pg}

Everything in Section \ref{sec:method} has been described in terms of vectors and matrices, which is how the method is implemented. For the analysis it is convenient to read the same objects as a Petrov--Galerkin scheme. Let
\begin{equation}\label{eq:testspaces:pg}
T_h^\star:=\mathrm{span}\{\delta_i^\star\,:\,i=1,\ldots,N\},\qquad
S_h^\star:=\mathrm{span}\{\chi_i^\star\,:\,i=1,\ldots,N\}
\end{equation}
be the spans of the test elements \eqref{eq:teststar}. Every linear system of Tables \ref{tab:systems}--\ref{tab:varsystems} is of the form
\begin{equation}\label{eq:pg}
\text{find }u_h\in X_h\quad\text{such that}\quad a_h(v_h^\star,u_h)=\ell_h(v_h^\star)\qquad\forall\,v_h^\star\in Y_h^\star ,
\end{equation}
where the trial space $X_h\in\{T_h,S_h\}$ is fixed by the type of the unknown (Section \ref{sec:method:spaces}) and the test space $Y_h^\star\in\{T_h^\star,S_h^\star\}$ by the type of the equation (Section \ref{sec:method:test}). The two choices are independent. The four combinations occur: $T_h^\star\times T_h$ in \fm{iD1}, $T_h^\star\times S_h$ in \fm{iD2}, $S_h^\star\times T_h$ in \fm{iN1} and $S_h^\star\times S_h$ in \fm{iN2}. The forms $a_h$ and $\ell_h$ are the discrete versions of the exact pairings $(v_h^\star,\AA u_h)$ and $(v_h^\star,\beta)$, written as in \eqref{eq:pairing}, obtained by applying the rules of Sections \ref{sec:method:spaces} and \ref{sec:method:test}. (The functional $\ell_h$ is not to be confused with the projected Robin datum $\bs\ell_h$ of Section \ref{sec:method:eqs}.) In this reading, every matrix of Tables \ref{tab:systems}--\ref{tab:varsystems} is assembled from three ingredients:
\begin{enumerate}[nosep,label=\textup{(\roman*)}]
\item \emph{trial side}: $\eta_h\in T_h$ enters as it is, \eqref{eq:Adelta}; $f_h\in S_h$ enters through its derivative, \eqref{eq:ADchi}, in $-\DD\VV\DD$, and through the delta-replacement \eqref{eq:StoT} everywhere else except in the identity, item (iii). This produces the factors $\Qm$ and $h\Qm$ to the \emph{right} of the matrices;
\item \emph{test side}: a Dirichlet-type function is evaluated against the $\delta_i^\star$, \eqref{eq:testD}; a Neumann-type function is integrated against the $\chi_i^\star$, with the rule, \eqref{eq:testN}, or exactly after moving a derivative, \eqref{eq:testDer}. This produces the factors $\Qm$ and $h\Qm$ to the \emph{left} of the matrices;
\item \emph{identity}: the three replacements \eqref{eq:idrules}, and their inverses \eqref{eq:dataproj} for the data.
\end{enumerate}
In particular, the four matrices associated to the Helmholtz boundary integral operators are
\begin{enumerate}[nosep,leftmargin=70pt,labelwidth=48pt,labelsep=8pt,align=left]
\item[$\mathrm V_h$:] $\VV$ applied to $\delta_j$ and evaluated against $\delta_i^\star$, the simplest case;
\item[$\mathrm K_h\Qm$:] $\KK$ applied to \eqref{eq:StoT} and evaluated against $\delta_i^\star$;
\item[$\Qm\mathrm J_h$:] $\KK^\top\eta_h$ integrated against $\chi_i^\star$ with the rule;
\item[$\mathrm W_h^{\DD}$:] $\VV\DD f_h$ paired with $\DD\chi_i^\star$, which is exact.
\end{enumerate}
In the indirect and direct formulations, $a_h$ is a single form of this kind, or, in \fm{iD2}, \fm{iN1}, \fm{dD2} and \fm{dN1}, the sum of an identity form \eqref{eq:idrules} and one such form; in the combined formulations it is a sum of forms acting on the same trial space, of different orders and possibly built with different rules (in \fm{BW-N}: a hypersingular form, an identity form \eqref{eq:idrules} and a regular form through \eqref{eq:StoT}, all on $S_h^\star\times S_h$), and each summand is analyzed separately. The transmission systems of Table \ref{tab:transsystems} are block versions of \eqref{eq:pg}, with trial space $S_h\times T_h$ and test space $S_h^\star\times T_h^\star$ (in \eqref{eq:CS}) or $T_h^\star\times S_h^\star$ (in \eqref{eq:KR}); each block is one of the forms just described, with the wave number $k_+$ or $k_-$.

The precise sesquilinear forms are introduced in Section \ref{sec:cons:forms}, and the structure of the analysis is outlined in Section \ref{sec:cons:overview}.

\chapter{Consistency and stability}\label{part:analysis}

Rather than working with the Helmholtz kernels directly, we develop the consistency and stability theory for generic classes of periodic pseudodifferential equations, introduced in Section \ref{sec:bie:periodic}. Section \ref{sec:analysis} states the main result in simplified form and outlines the overall strategy. Section \ref{sec:cons} establishes the consistency expansions for all discrete forms, Section \ref{sec:conv:abstract} shows how consistency and stability combine into asymptotic error expansions, and Section \ref{sec:stab} proves the required discrete inf-sup conditions.

\section{Main result, overview and analytical framework}\label{sec:analysis}
We first state the main result of this work, on the convergence of deltaBEM, in a simplified form. The precise statements are Theorems \ref{th:helm} and \ref{th:helm:comb}.
\begin{theorem}[main result, simplified version]\label{th:main}
Let $k$ be as in Section \ref{sec:bie:geom} and $a\in(\frac12,1]$. Consider any of the deltaBEM systems of Section \ref{sec:method} (Tables \ref{tab:systems}--\ref{tab:varsystems}; the transmission systems of Table \ref{tab:transsystems} are discussed at the end of Section \ref{sec:helmholtz}) under its uniqueness condition, with smooth data. Its unknown, $\eta_h\in T_h$ or $f_h\in S_h$, is a discrete approximation of a $1$-periodic function $u$, the parametrized version (Section \ref{sec:bie:param}) of a function on $\Gamma$: a density in the indirect formulations, the missing Cauchy datum of $U$ in the direct ones. Then, for $h$ small enough:
\begin{enumerate}[nosep,label=\textup{(\alph*)},ref=\textup{(\alph*)}]
\item\label{item:th:main:a} the system is uniquely solvable;
\item\label{item:th:main:b} \emph{(convergence on $\Gamma$)} the nodal values converge with order three:
\begin{align*}
\max_i|h^{-1}\eta_i-u(t_i)|&\le Ch^3 &&\text{if the unknown is }\eta_h=\sumN i\eta_i\delta_i\in T_h,\\
\max_i|(\Qm\bs f_h)_i-u(t_i)|&\le Ch^3 &&\text{if it is }f_h=\sumN if_i\chi_i\in S_h,
\end{align*}
where $\bs f_h=(f_1,\ldots,f_N)^\top$ and $\Qm$ is the circulant matrix \eqref{eq:Q};
\item\label{item:th:main:c} \emph{(convergence of the potential)} the discrete potential $U_h$ built from the discrete unknown (and from the discrete datum, in the direct formulations) converges to $U$ with order three, uniformly on compact subsets of $\Omega_+$;
\item\label{item:th:main:d} \emph{(error expansion)} the error of the unknown in its natural norm and the error of the potential admit asymptotic expansions in integer powers of $h$, starting with $h^3$; the nodal errors of \ref{item:th:main:b} share the first term of the expansion. For the potential,
\[
U_h(\bs z)=U(\bs z)-h^3U_3(\bs z)+\mathcal O(h^4),
\]
uniformly on compact subsets of $\Omega_+$, with $U_3$ independent of $h$. One step of Richardson extrapolation therefore raises the order of the potential to four.
\end{enumerate}
The constants depend on $\Gamma$, $k$, the mixing parameter $a$, the formulation (for the combined ones, on $\alpha$), the compact set where the potential is evaluated and a finite number of derivatives of the data, but not on $h$.
\end{theorem}

\paragraph{On the error expansions.} The proofs below write the expansions of item \ref{item:th:main:d} up to the term needed for a remainder $\mathcal O(h^4)$, and in some cases one term further. Nothing singles out this length. The consistency expansions of Section \ref{sec:cons} come from Taylor expansions of the kernels and of the quadrature rules, and every further term is computed in the same way, at the price of more derivatives of the data. The proof of Theorem \ref{th:conv:abstract} extends to longer consistency expansions and then gives more terms in the error expansion. From $h^6$ on, the coefficients $\rho_j$ also collect the consistency errors of the lower ones, which is why the theorem is stated for $m\le6$. Each of these terms is the solution of the same integral equation, with a right-hand side computed from the exact solution and the datum. We stop at the terms that the nodal estimates need. Theorem \ref{th:conv:abstract} measures the error in the norm of the inf-sup condition, $\|\cdot\|_{-1}$ on $T_h$ and $\|\cdot\|_0$ on $S_h$. The nodal values are read from these weak norms through inverse inequalities, which lose powers of $h$ (Lemma \ref{lemma:conv:transfer}\ref{item:lemma:conv:transfer:a}). The loss is compensated by subtracting the first term of the expansion on $S_h$ and the first two on $T_h$: since the $\rho_j$ are smooth and independent of $h$, their nodal values contribute only $\mathcal O(h^3)$, and the first term of the nodal error is identified as well (Corollary \ref{cor:conv:transfer}). Further steps of Richardson extrapolation, with more terms of the expansions and the regularity they require, would follow the same lines. We do not pursue them, since they would add length without new ideas.

\subsection{Overview of the analysis}\label{sec:cons:overview}

Chapters \ref{part:analysis} and \ref{part:results} are long and technical. This subsection explains how Theorem \ref{th:main} is proved and where each result is, so that the sections can be read selectively.

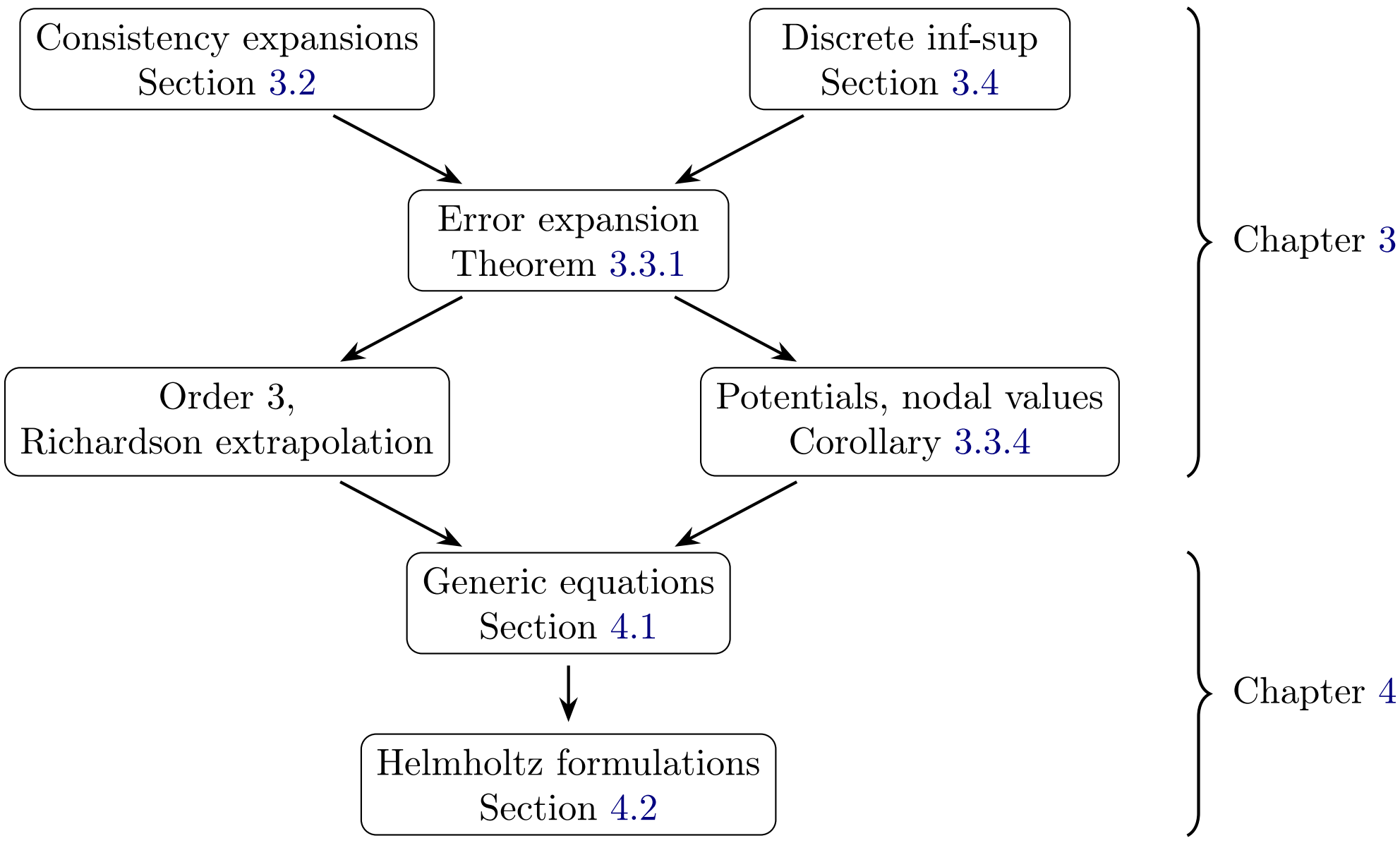
\begin{figure}[ht] 
\centering
\begin{tikzpicture}[
  box/.style={draw,rounded corners,align=center,font=\small,inner sep=4pt,minimum width=30mm},
  arr/.style={-{Stealth},thick,shorten <=3pt,shorten >=3pt}, 
  chap/.style={decorate,decoration={brace,amplitude=6pt},thick},
]
\def\colL{-3.2}\def\colC{0}\def\colR{3.2}                       
\def\rowA{0}\def\rowB{-1.7}\def\rowC{-3.4}\def\rowD{-5.1}\def\rowE{-6.8} 
\node[box] (cons)  at (\colL,\rowA) {Consistency expansions\\ Section \ref{sec:cons}};
\node[box] (stab)  at (\colR,\rowA) {Discrete inf-sup\\ Section \ref{sec:stab}};
\node[box] (err)   at (\colC,\rowB) {Error expansion\\ Theorem \ref{th:conv:abstract}};
\node[box] (order) at (\colL,\rowC) {Order 3,\\ Richardson extrapolation};
\node[box] (nodal) at (\colR,\rowC) {Potentials, nodal values\\ Corollary \ref{cor:conv:transfer}};
\node[box] (conv)  at (\colC,\rowD) {Generic equations\\ Section \ref{sec:conv}};
\node[box] (helm)  at (\colC,\rowE) {Helmholtz formulations\\ Section \ref{sec:helmholtz}};
\draw[arr] (cons)  -- (err);
\draw[arr] (stab)  -- (err);
\draw[arr] (err)   -- (order);
\draw[arr] (err)   -- (nodal);
\draw[arr] (order) -- (conv);
\draw[arr] (nodal) -- (conv);
\draw[arr] (conv)  -- (helm);
\def\braceX{5.8}
\coordinate (bx) at (\braceX,0);
\draw[chap] (bx |- stab.north) -- (bx |- nodal.south)
  node[midway,right=8pt,font=\small] {Chapter \ref{part:analysis}};
\draw[chap] (bx |- conv.north) -- (bx |- helm.south)
  node[midway,right=8pt,font=\small] {Chapter \ref{part:results}};
\end{tikzpicture}
\caption[Structure of the analysis]{Structure of the analysis (this chapter) and its application to the generic equations and to the Helmholtz formulations (Chapter \ref{part:results}).}\label{fig:roadmap}
\end{figure}

Two features of the Petrov--Galerkin form \eqref{eq:pg} determine the analysis. The scheme is non-conforming on both sides: neither the trial nor the test spaces are contained in the energy spaces, so the usual Strang-type arguments do not apply. And nothing is integrated exactly except the pairings with Dirac deltas, which are evaluations: every other integral is replaced by the \emph{same} quadrature rule \eqref{eq:Qrule}, and the identity by the mass matrix $\mathrm M_b$. Consistency and stability have therefore to be proved directly for each discrete form. The argument has three steps, summarized in Figure \ref{fig:roadmap}.

\paragraph{1. Consistency expansions (Section \ref{sec:cons}).} Let $w$ be a smooth function, and let $\Pi_hw$ be a projection of $w$ onto the trial space $X_h$, defined in Section \ref{sec:cons:forms} by matching the central Fourier coefficients. It is the natural projection to compare with, because it is \emph{optimal}: its error is of the best possible order in the norms of the analysis, $H^{-1}$ on $T_h$ and $L^2$ on $S_h$ (Lemma \ref{lemma:approx}). Each discrete form of Section \ref{sec:method:pg}, applied to $\Pi_hw$, differs from the exact pairing it replaces by an \emph{asymptotic expansion}
\[
(v_h^\star,\AA w)-a_h(v_h^\star,\Pi_hw)=-h^3(v_h^\star,\mathrm P_3w)-h^4(v_h^\star,\mathrm P_4w)-\cdots ,\qquad v_h^\star\in Y_h^\star,
\]
with $Y_h^\star\in\{S_h^\star,T_h^\star\}$ and operators $\mathrm P_j$ that are explicit and independent of $h$. The leading one, $\mathrm P_3$, is a differential operator (Section \ref{sec:cons:tools}); the following ones combine $\DD^4$ with the operators of the equation. The terms in $h$ and $h^2$ are absent \emph{by design}. They are removed by the observation nodes at $\pm\frac h6$, the symmetry of the averaging and the constants $b$ and $\frac1{24}$ (Section \ref{sec:cons:cancel}). The term in $h^3$ is in general not zero. Hence, in general, the order three of deltaBEM cannot be improved. On the other hand, the error inherits the expansion in integer powers of $h$, and this is what justifies Richardson extrapolation.

\paragraph{2. From consistency to error expansions (Section \ref{sec:conv:abstract}).} A consistency expansion is not an error estimate. What turns one into the other is a discrete inf-sup condition, uniform in $h$, in weak norms adapted to each trial space ($H^{-1}$ on $T_h$, $L^2$ on $S_h$); in this step it is assumed, and Step 3 proves it. Take $w=u$, the solution of $\AA u=\mathrm B\beta$ ($\mathrm B=\II$ in the indirect formulations), and let $u_h\in X_h$ be the discrete solution,
\[
a_h(v_h^\star,u_h)=\ell_h(v_h^\star)\qquad\forall v_h^\star\in Y_h^\star,
\]
with $\ell_h$ the discrete right-hand side. The discrete right-hand side has an expansion of its own,
\[
\ell_h(v_h^\star)=(v_h^\star,\mathrm B\beta)+h^3(v_h^\star,\beta_3)+h^4(v_h^\star,\beta_4)+\cdots .
\]
Subtracting the consistency expansion with $w=u$ from the discrete equation gives an expansion in powers of $h$ of $a_h(v_h^\star,u_h-\Pi_hu)$, the discrete form applied to an element of the trial space. These values of $a_h$ say nothing about $u_h-\Pi_hu$ itself unless the form is invertible uniformly in $h$, which is what the inf-sup condition provides. With it, the expansion of the form becomes an \emph{error expansion} (Theorem \ref{th:conv:abstract}):
\[
u_h=\Pi_h\big(u-h^3\rho_3-h^4\rho_4-\cdots\big)+\mathcal O(h^t),\qquad
\rho_j:=\AA^{-1}\big(\mathrm P_ju-\beta_j\big).
\]
The remainder is measured in the norm of the inf-sup condition, and $t$ goes up to the length of the consistency expansion. The functions $\rho_j$ are independent of $h$. Each of them solves the \emph{continuous} equation, with the right-hand side $\mathrm P_ju-\beta_j$. The discrete inf-sup condition is used only to bound the remainder.

The error expansion is stated in weak Sobolev norms, which are not what one computes. What is computed are potentials at points away from $\Gamma$ and nodal values on $\Gamma$. Both are estimated from the error expansion (Lemma \ref{lemma:conv:transfer}, Corollary \ref{cor:conv:transfer}).
\begin{enumerate}[nosep,label=\textup{(\roman*)},ref=\textup{(\roman*)}]
\item \emph{Error in potentials.} A potential is a pairing $(u_h,\xi)$ with a smooth $\xi$, the kernel at a point away from $\Gamma$. On $S_h$ the density is first converted to Dirac deltas, \eqref{eq:StoT}, as in the discrete double layer potential \eqref{eq:poth}. This is the weakest possible way of measuring $u_h$. The expansion applies directly, with $t$ up to the length of the consistency expansion ($t\le4$ on $S_h$).
\item \emph{Error in nodal values.} The nodal values approximate $h\,u(t_i)$ on $T_h$ and, after the correction by the matrix $\Qm$ of \eqref{eq:Q}, $u(t_i)$ on $S_h$. They are read through inverse inequalities, and the loss of powers of $h$ is compensated by one or two terms of the expansion, at the price of more regularity (see the paragraph after Theorem \ref{th:main}).
\end{enumerate}
This is the main use of the expansions; Richardson extrapolation is a by-product.

\paragraph{3. Stability (Section \ref{sec:stab}).} As seen in Step 2, the inf-sup conditions are what turns the consistency expansions into error expansions. They are proved for the discrete forms of the identity, of the logarithmic operators and of the hypersingular operator, in the whole scale of Sobolev spaces $H^s$ with $s$ in a half line. The strategy is the same in the three cases: a model operator with constant coefficients, whose discrete form is diagonal in Fourier space thanks to the aliasing structure of the discrete spaces, and whose inf-sup constant is the minimum of an explicit function of $nh$, positive exactly when $a>\frac12$ (Appendix \ref{app:F}); a perturbation argument (Theorem \ref{lemma:stab:pert}), which absorbs lower order terms using the stability of the model form \emph{in the scale} $H^s$, the consistency estimates of Section \ref{sec:cons} and the injectivity of the continuous operator; and, for variable coefficients, a discrete change of variables. This is where the mixing parameter enters, and Remark \ref{rem:stab:a} shows that the restriction $a>\frac12$ is genuine. Chapter \ref{part:results} applies Theorem \ref{th:conv:abstract} to the generic equations and reads off the Helmholtz formulations.

Section \ref{sec:helmholtz}, which states what is proved for each formulation, can be read right after Sections \ref{sec:method} and \ref{sec:bie:periodic}. The tools of Section \ref{sec:cons:tools}, the proofs of Sections \ref{sec:cons:proofs} and \ref{sec:stab}, and the appendices can be skipped on a first reading.

\subsection{Analytical framework: periodic Sobolev spaces and pseudodifferential operators}\label{sec:bie:periodic}

The main reference for this subsection is \cite{SaVa:2002}: periodic distributions, Fourier diagonal operators and Sobolev spaces are in its Chapter 5, and periodic pseudodifferential operators in its Chapter 7. We fix the notation and state only what is used. The departures from \cite{SaVa:2002} are the definition of the classes $\PDO(m)$ by boundedness and of the classes $\mathcal E(-m)$ by expansions in the monomials $\HH\DD_{-n}$.

\paragraph{Periodic distributions and Fourier coefficients.} Let $\Dcal$ be the space of $1$-periodic $\mathcal C^\infty$ functions $\R\to\C$ and $\dist$ its dual (the periodic distributions). The Fourier coefficients of $u\in\dist$ are
\[
\widehat u(n):=\langle e_{-n},u\rangle,\qquad n\in\Z,\qquad\text{where}\quad e_n(t):=e^{2\pi\imath nt}
\]
are the trigonometric exponentials; $u$ is uniquely determined by them. As usual, a locally integrable $1$-periodic function $u$ is identified with the distribution
\[
f\longmapsto\int_0^1f\,u=\langle f,u\rangle,
\]
as in \eqref{eq:bilinear}, so that $\widehat u(n)=(e_n,u)$ is the classical Fourier coefficient. The Dirac delta at $t_0$ is $\langle f,\delta_{t_0}\rangle=f(t_0)$, with $\widehat{\delta_{t_0}}(n)=e_{-n}(t_0)$.

\paragraph{Diagonal operators.} An operator $\mathrm T:\dist\to\dist$ is \emph{diagonal in Fourier space} if there is a sequence $(\sigma(n))_{n\in\Z}$ of polynomial growth, its \emph{symbol}, such that $\widehat{\mathrm Tu}(n)=\sigma(n)\widehat u(n)$ for all $n$. In other words, with convergence in $\dist$,
\[
\mathrm Tu=\sum_{n\in\Z}\sigma(n)\widehat u(n)\,e_n,
\qquad\text{and}\qquad
\mathrm Tu(t)=\langle u,\check\sigma(t-\cdot)\rangle\quad(u\in\Dcal),\qquad
\check\sigma:=\sum_{n\in\Z}\sigma(n)\,e_n\in\dist ,
\]
that is, $\mathrm T$ is the periodic convolution with $\check\sigma$, which is the classical one when $\check\sigma,u\in L^1(0,1)$. Diagonal operators commute with each other, and all the properties we need follow from their symbols. The following ones are used throughout:
\begin{equation}\label{eq:diagops}
\small
\begin{array}{@{}ll@{\quad}l@{}}
\text{derivative} & \widehat{\DD u}(n)=2\pi\imath n\,\widehat u(n), & \langle w,\DD u\rangle=-\langle w',u\rangle,\\[1mm]
\text{antiderivative} & \widehat{\DD_{-1}u}(n)=\dfrac{\widehat u(n)}{2\pi\imath n}\ (n\ne0),\ \widehat{\DD_{-1}u}(0)=0, & (\DD_{-1}u)'=u-\widehat{u}(0),\\[3mm]
\text{Hilbert transform} & \widehat{\HH u}(n)=\operatorname{sign}(n)\,\widehat u(n), & (\HH u)(t)=\imath\,\mathrm{p.v.}\!\displaystyle\int_0^1\cot(\pi(t-\tau))u(\tau)\,\mathrm d\tau,\\[3mm]
\text{mean value} & \widehat{\JJ u}(n)=\delta_{n,0}\widehat u(0), & \JJ u=\displaystyle\int_0^1u,\\[3mm]
\text{shift} & \widehat{\EE\tau u}(n)=e_{-n}(\tau)\widehat u(n), & (\EE\tau u)(t)=u(t-\tau).
\end{array}
\end{equation}
Thus $\DD_{-1}u$ is the periodic antiderivative of $u-\JJ u$ with zero mean. Note that
\[
\DD\DD_{-1}=\DD_{-1}\DD=\II-\JJ,\qquad \HH^2=\II-\JJ.
\]
We write $\DD^0:=\II$ and, for $j\ge1$,
\[
\DD_{-j}:=(\DD_{-1})^j,\quad \text{so that}\quad
\widehat{\DD_{-j} u }(n) = (2\pi\imath n)^{-j} \widehat{u}(n)\ \ (n\ne 0),\qquad \widehat{\DD_{-j} u }(0)=0.
\]
 The shifts satisfy $\EE\tau=\EE{\tau+1}$ and $(\EE\tau u,v)=(u,\EE{-\tau}v)$.

\paragraph{Periodic Sobolev spaces.} We follow closely \cite[Chapter 5]{SaVa:2002}; see also \cite[Chapter 8]{Kress:2014}. For $s\in\R$,
\begin{equation}\label{eq:Hs}
H^s:=\{u\in\dist\,:\,\|u\|_s<\infty\},\qquad
\|u\|_s^2:=|\widehat u(0)|^2+\sum_{n\ne0}|n|^{2s}|\widehat u(n)|^2 .
\end{equation}
These spaces form a Hilbert scale: $H^r\subset H^s$ with dense compact embedding for $r>s$; $\cup_sH^s=\dist$, $\cap_sH^s=\Dcal$. The $L^2$ inner product $(u,v)$ of \eqref{eq:pairing} can be extended to provide a representation of the duality $H^{t}\times H^{-t}$ for every $t$,
\begin{equation}\label{eq:duality}
|(u,v)|\le\|u\|_{t}\|v\|_{-t},\qquad \|u\|_t=\sup_{0\ne v\in H^{-t}}\frac{|(u,v)|}{\|v\|_{-t}} .
\end{equation}
The operators in \eqref{eq:diagops} are bounded: for every $s$,
\[
\DD:H^{s+1}\to H^s,\qquad \DD_{-1}:H^s\to H^{s+1},\qquad \HH,\JJ,\EE\tau:H^s\to H^s\quad(\EE\tau\text{ is an isometry}).
\]
Two facts will be used constantly:
\begin{enumerate}[nosep,label=\textup{(\roman*)},ref=\textup{(\roman*)}]
	\item \emph{Sobolev embedding.} For $s>1/2$ and $v\in H^s$, the Cauchy--Schwarz inequality gives
  \[
  \sum_{n\in\Z}|\widehat v(n)|\le\Big(1+2\sum_{n=1}^\infty n^{-2s}\Big)^{1/2}\|v\|_s=\big(1+2\zeta(2s)\big)^{1/2}\|v\|_s,
  \]
  with $\zeta$ the celebrated Riemann zeta function. The constant is the norm $\|\delta_{t_0}\|_{-s}$ of a Dirac delta, since $|\widehat{\delta_{t_0}}(n)|=1$ for all $n$, and it blows up as $s\to\frac12$. Hence the Fourier series of $v$ converges absolutely and uniformly, and
  \[
  \max_t|v(t)|\le\big(1+2\zeta(2s)\big)^{1/2}\|v\|_s
  \]
  (see \cite[Lemma 5.3.2]{SaVa:2002}, with the same norm, and \cite[Theorem 8.4]{Kress:2014}). Therefore $H^s\subset\mathcal C$ with compact embedding, and we can talk about point values, maximum norms and nodal errors of elements of
	\[
	\spC:=\bigcup_{s>1/2}H^s .
	\]
	In particular $(\delta_{t_0},v)=v(t_0)$ for $v\in\spC$: Dirac deltas belong to $H^s$ for all $s<-1/2$, which is why Neumann-type unknowns can be approximated by them.
	\item \emph{Multiplication.} Multiplication by a smooth function is bounded in every $H^s$.
\end{enumerate}
Interpolation of Sobolev norms will be used to extend estimates proved for integer orders. The Sobolev spaces on $\Gamma$ of Section \ref{sec:bie:eqs} are, by definition,
\begin{equation}\label{eq:HsGamma}
H^s(\Gamma):=\{u_\Gamma\,:\,u_\Gamma\circ\mathbf x\in H^s\},\qquad \|u_\Gamma\|_{H^s(\Gamma)}:=\|u_\Gamma\circ\mathbf x\|_s .
\end{equation}
A different smooth regular parametrization gives the same space with an equivalent norm; see \cite[Chapter 8]{Kress:2014} and \cite[Chapter 4]{HsWe:2008} for this identification. Multiplication by $|\mathbf x'|$ is an isomorphism of $H^s$ for every $s$. Hence the Jacobian convention of Section \ref{sec:bie:param:ops} transfers Dirichlet-type and Neumann-type quantities isomorphically from $H^{\pm1/2}(\Gamma)$ to $H^{\pm1/2}$ and vice versa. Therefore the mapping properties \eqref{eq:mappingGamma} hold verbatim for the parametrized operators \eqref{eq:ops}. The same holds for the solvability statements of Theorem \ref{prop:solvability} and the parametrized equations.

\paragraph{Periodic pseudodifferential operators.} The boundedness properties of the diagonal operators listed above are instances of the notion of \emph{order}. For $m\in\Z$, the \emph{periodic pseudodifferential operators of order $m$} are, in this text,
\begin{equation}\label{eq:PDO}
\PDO(m):=\big\{\AA:\dist\to\dist\ \text{linear}\,:\,\AA:H^s\to H^{s-m}\ \text{is bounded for all }s\in\R\big\}.
\end{equation}
This class is defined by boundedness alone. It contains the periodic pseudodifferential operators of order $m$ of \cite[Chapter 7]{SaVa:2002}, which are defined through symbols, and it is larger; see the end of this subsection. (The general theory allows real orders; in this text all orders are integers.) Thus $\DD\in\PDO(1)$, $\DD_{-1}\in\PDO(-1)$ and $\HH,\JJ,\EE\tau\in\PDO(0)$. Two subclasses of \eqref{eq:PDO} will be needed. The \emph{smoothing operators} are
\begin{equation}\label{eq:PDOinf}
\PDO(-\infty):=\bigcap_{m\in\Z}\PDO(m)=\Big\{u\longmapsto\int_0^1\kappa(\cdot,\tau)u(\tau)\,\mathrm d\tau\,:\,\kappa\in\mathcal C^\infty(\R^2)\ \text{$1$-periodic in each variable}\Big\},
\end{equation}
i.e., the integral operators with smooth kernel (the identity between both descriptions is \cite[Chapter 7]{SaVa:2002}). The \emph{differential operators of order $m\ge0$} with coefficients in $\Dcal$ are
\begin{equation}\label{eq:DO}
\DO(m):=\Big\{\sum_{j=0}^m\bs a_j\DD^j\,:\,a_j\in\Dcal\Big\}\subset\PDO(m),
\end{equation}
where, for $\phi\in\Dcal$, $\bs\phi$ denotes the operator of multiplication by $\phi$, written in boldface,
\begin{equation}\label{eq:mult}
\bs\phi\,u:=\phi\,u ;
\end{equation}
they include the identity ($m=0$) and $\DD$. Two consequences of \eqref{eq:PDOinf}: $\JJ\in\PDO(-\infty)$ (its kernel is $\kappa\equiv1$), and for $\phi\in\Dcal$ the commutator
\begin{equation}\label{eq:commH}
[\bs\phi,\HH]:=\bs\phi\HH-\HH\bs\phi\in\PDO(-\infty),
\end{equation}
since by \eqref{eq:diagops} its kernel 
is smooth. Apart from the differential operators \eqref{eq:DO}, every boundary integral operator in this text is built from $\HH$, the antiderivatives $\DD_{-n}$, multiplications by smooth functions and smoothing operators: this is the class we now introduce, the most important one for us.

\paragraph{Logarithmic operators.} An operator $\AA\in\PDO(-1)$ is \emph{of logarithmic type}, and we write $\AA\in\mathcal E(-1)$, if there is a sequence $(a_n)_{n\ge1}\subset\Dcal$ such that
\begin{equation}\label{eq:logclass}
\AA-\sum_{n=1}^m\bs a_n\HH\DD_{-n}\in\PDO(-m-1)\quad\forall m\ge1,\qquad\text{written}\qquad \AA\eqexp\sum_{n\ge1}\bs a_n\HH\DD_{-n}.
\end{equation}
The function $a_1$ is the \emph{leading coefficient} of $\AA$. If $a_1(t)\ne0$ for all $t$ we say that $\AA$ is \emph{elliptic}.
More generally, for an integer $m\ge1$, an operator $\AA\in\PDO(-m)$ belongs to $\mathcal E(-m)$ if there is a sequence $(a_n)_{n\ge m}\subset\Dcal$ such that
\begin{equation}\label{eq:logclass:m}
\AA-\sum_{n=m}^M\bs a_n\HH\DD_{-n}\in\PDO(-M-1)\qquad\forall M\ge m .
\end{equation}
Its leading coefficient is $a_m$. For $m=1$ this is \eqref{eq:logclass}. Taking $a_m=0$ shows that $\mathcal E(-m-1)\subset\mathcal E(-m)$, and $\PDO(-\infty)\subset\mathcal E(-m)$ for every $m\ge1$.
Expansions of the form \eqref{eq:logclass} are equivalent to the symbol expansions of \cite{SaVa:2002}, but this way is more suitable for our purposes. The classes $\mathcal E(-m)$ are particular cases of the \emph{expandable operators} of \cite[Section 2]{DoSa:2003}, which allow monomials of the two families $\DD_{j}$ and $\HH\DD_{j}$ and all integer orders. The class was introduced in \cite[Section 1.5]{Dominguez:2000} and is also the setting of \cite{DoSa:2001}. What makes the class useful is its characterization by kernels \cite[Theorems A.17 and A.18]{Dominguez:2000}: every $\AA\in\mathcal E(-1)$ is an integral operator
\begin{equation}\label{eq:logkernel}
(\AA u)(t)=\int_0^1\kappa_1(t,\tau)\log|2\sin\pi(t-\tau)|\,u(\tau)\,\mathrm d\tau+\int_0^1\kappa_2(t,\tau)\,u(\tau)\,\mathrm d\tau,
\end{equation}
with $\kappa_1$, $\kappa_2$ smooth and $1$-periodic in each variable, and the sequence $(a_n)$ is determined by the Taylor expansion of $\kappa_1$ along the diagonal. Conversely, every operator of the form \eqref{eq:logkernel} is in $\mathcal E(-1)$. The first two coefficients are
\begin{equation}\label{eq:logkernel:a12}
\kappa_1(t,t)=\tfrac\imath\pi\,a_1(t),\qquad \partial_\tau\kappa_1(t,\tau)\big|_{\tau=t}=-\tfrac\imath\pi\,a_2(t).
\end{equation}
Indeed, by \eqref{eq:diagops} and
\[
\sum_{n\ge1}\frac{\cos2\pi nx}{n}=-\log|2\sin\pi x|,\qquad x\notin\Z
\]
(see \cite[Lemma 8.23]{Kress:2014}), the periodic logarithmic operator $\HH\DD_{-1}$ is
\begin{equation}\label{eq:V0}
\begin{aligned}
&\widehat{\HH\DD_{-1}\eta}(n)=\frac{\widehat\eta(n)}{2\pi\imath|n|}\ (n\ne0),\qquad \widehat{\HH\DD_{-1}\eta}(0)=0,\\
&(\HH\DD_{-1}\eta)(t)=-\frac{1}{\pi\imath}\int_0^1\log|2\sin\pi(t-\tau)|\,\eta(\tau)\,\mathrm d\tau,
\end{aligned}
\end{equation}
that is, $\HH\DD_{-1}$ is of the form \eqref{eq:logkernel} with $\kappa_1\equiv\frac\imath\pi$ and $\kappa_2\equiv0$. The operator $\HH\DD_{-2}$ belongs to $\mathcal E(-2)\subset\mathcal E(-1)$, so it is also of the form \eqref{eq:logkernel},
\[
(\HH\DD_{-2}\varphi)(t)=\int_0^1 b_1(t,\tau)\log|2\sin\pi(t-\tau)|\,\varphi(\tau)\,\mathrm d\tau+\int_0^1 b_2(t,\tau)\,\varphi(\tau)\,\mathrm d\tau .
\]
Since $\DD\HH\DD_{-2}=\HH\DD_{-1}$, the derivative in $t$ of this kernel is the kernel of \eqref{eq:V0}:
\[
\partial_tb_1(t,\tau)\log|2\sin\pi(t-\tau)|+\pi\,b_1(t,\tau)\cot(\pi(t-\tau))+\partial_tb_2(t,\tau)=\frac\imath\pi\log|2\sin\pi(t-\tau)|.
\]
Hence $b_1(t,t)=0$, since otherwise the second term would have a non-integrable singularity, absent from the right-hand side. The second term is then smooth, because $b_1$ vanishes on the diagonal. Comparing the coefficients of the logarithm on the diagonal gives $\partial_tb_1(t,t)=\frac\imath\pi$ and, differentiating $b_1(t,t)=0$,
\[
\partial_\tau b_1(t,\tau)\big|_{\tau=t}=-\frac\imath\pi .
\]
In the same way, the coefficient of the logarithm in the kernel of $\HH\DD_{-n}$, $n\ge3$, vanishes to order $n-1$ on the diagonal. Hence the coefficient of the logarithm in the kernel of $\AA$ is
\[
\kappa_1(t,\tau)=\frac\imath\pi\,a_1(t)+a_2(t)\,b_1(t,\tau)+\mathcal O\big((t-\tau)^2\big),
\]
and \eqref{eq:logkernel:a12} follows by evaluating $\kappa_1$ and $\partial_\tau\kappa_1$ at $\tau=t$.

In particular, $\HH\DD_{-1}$ is of logarithmic type with $a_1\equiv1$ and $a_n\equiv0$ for $n\ge2$. Any operator of the form $\bs a_1\HH\DD_{-1}+\mathrm B$ with $\mathrm B\in\mathcal E(-2)$ is in $\mathcal E(-1)$.

The classes are stable under the operations that the stability proofs of Section \ref{sec:stab} perform on them. Let $\phi\in\Dcal$ and $\AA\in\mathcal E(-m)$, with leading coefficient $a_m$. Then:
\begin{enumerate}[nosep,label=\textup{(\roman*)},ref=\textup{(\roman*)}]
\item\label{item:closure:mult} $\bs\phi\AA$ and $\AA\bs\phi$ belong to $\mathcal E(-m)$, with leading coefficient $\phi\,a_m$, and the commutator gains one order,
\[
[\bs\phi,\AA]:=\bs\phi\AA-\AA\bs\phi\in\mathcal E(-m-1);
\]
\item\label{item:closure:int} compositions with $\DD_{-j}$, $j\ge1$, on either side, map $\mathcal E(-m)$ into $\mathcal E(-m-j)$;
\item\label{item:closure:diff} compositions with $\DD$, on either side, map $\mathcal E(-m-1)$ into $\mathcal E(-m)$.
\end{enumerate}
This is the asymptotic Leibniz rule of the underlying calculus, (3) and (4) in \cite{DoSa:2003}. Moving a multiplication through a monomial $\HH\DD_{-n}$ costs two commutators: $[\bs\phi,\HH]$, which is smoothing by \eqref{eq:commH}, and $[\bs\phi,\DD_{-n}]$, which expands in the monomials $\DD_{-n-\ell}$, $\ell\ge1$, with derivatives of $\phi$ as coefficients and no Hilbert transform. The expansion of $[\bs\phi,\DD_{-n}]$ follows by iterating
\[
[\bs\phi,\DD_{-1}]-\DD_{-1}\bs\phi'\DD_{-1}\in\PDO(-\infty).
\]

Through \eqref{eq:logkernel} the class also acts smoothly away from singular points. For a finite combination of Dirac deltas,
\[
\AA\sum_jc_j\delta_{x_j}=\sum_jc_j\big(\kappa_1(\cdot,x_j)\log|2\sin(\pi(\cdot-x_j))|+\kappa_2(\cdot,x_j)\big),
\]
which is $\mathcal C^\infty$ outside the points $x_j+\Z$. This is what gives a meaning in Section \ref{sec:cons} to the evaluation of $\AA\eta_h$, $\eta_h\in T_h$, near (but not at) the points where its deltas sit. It is an elementary instance of the pseudolocality of the pseudodifferential operators defined through symbols \cite[Section 7.9]{SaVa:2002}. The definition \eqref{eq:PDO}, by boundedness alone, does not provide it: the shift $\EE{1/2}\in\PDO(0)$ maps $\delta_{t_0}$ to $\delta_{t_0+1/2}$.

\paragraph{Injectivity and invertibility.} The stability proofs of Section \ref{sec:stab} turn, several times, the injectivity of a continuous operator into its invertibility in every $H^s$. The argument is the classical Fredholm alternative (see, e.g., \cite[Chapter 4]{Kress:2014}), together with a regularity bootstrap. We state it once.

\begin{lemma}[Fredholm alternative]\label{lemma:fredholm}
Let $m\in\Z$, let $\mathrm T_0\in\PDO(m)$ be an isomorphism from $H^t$ onto $H^{t-m}$ for every $t\in\R$, and let $\mathrm C\in\PDO(-1)$. Let
\[
\mathrm T:=\mathrm T_0(\II+\mathrm C).
\]
Then, for every $s\in\R$, the following holds.
\begin{enumerate}[nosep,label=\textup{(\alph*)},ref=\textup{(\alph*)}]
\item\label{item:lemma:fredholm:a} $\mathrm T:H^s\to H^{s-m}$ is Fredholm of index zero, and its null space is contained in $\Dcal$. In particular, the null space does not depend on $s$.
\item\label{item:lemma:fredholm:b} If $\mathrm T$ is injective on $\Dcal$, then $\mathrm T:H^s\to H^{s-m}$ is an isomorphism, and $\mathrm T^{-1}\in\PDO(-m)$.
\end{enumerate}
\end{lemma}

\begin{proof}
We first reduce the statement to $\II+\mathrm C$, and then prove \ref{item:lemma:fredholm:a} and \ref{item:lemma:fredholm:b} for it.

\proofstep{Reduction.} Since $\mathrm T_0:H^s\to H^{s-m}$ is an isomorphism, $\mathrm T:H^s\to H^{s-m}$ and $\II+\mathrm C:H^s\to H^s$ have the same null space, and one of them is Fredholm of index zero if and only if the other one is. If $\II+\mathrm C$ is invertible in every $H^t$, then
\[
\mathrm T^{-1}=(\II+\mathrm C)^{-1}\mathrm T_0^{-1},
\]
where $\mathrm T_0^{-1}$ is bounded from $H^{t-m}$ onto $H^t$ for every $t$.

\proofstep{Proof of \ref{item:lemma:fredholm:a}.} Since $\mathrm C\in\PDO(-1)$, the operator $\mathrm C$ is bounded from $H^s$ into $H^{s+1}$. The embedding of $H^{s+1}$ into $H^s$ is compact. Hence $\mathrm C$ is compact in $H^s$, and $\II+\mathrm C$ is Fredholm of index zero in $H^s$. Let $u\in H^s$ with $(\II+\mathrm C)u=0$. Then $u=-\mathrm Cu$, and each application of $\mathrm C$ gains one derivative:
\[
u\in H^s\ \Longrightarrow\ u\in H^{s+1}\ \Longrightarrow\ u\in H^{s+2}\ \Longrightarrow\ \cdots
\]
Hence $u\in\cap_tH^t=\Dcal$.

\proofstep{Proof of \ref{item:lemma:fredholm:b}.} By \ref{item:lemma:fredholm:a}, the null space of $\II+\mathrm C$ in $H^s$ is contained in $\Dcal$, where $\II+\mathrm C$ is injective. Hence $\II+\mathrm C$ is injective in $H^s$. Since $\mathrm C$ is compact in $H^s$, the Riesz theory \cite[Theorem 3.4]{Kress:2014} shows that $\II+\mathrm C$ is an isomorphism of $H^s$. This holds for every $s$, so that $(\II+\mathrm C)^{-1}\in\PDO(0)$. By the reduction, $\mathrm T^{-1}\in\PDO(-m)$.
\end{proof}

\begin{corollary}[elliptic operators of logarithmic type]\label{cor:logiso}
Let $\AA\in\mathcal E(-1)$ be elliptic and injective on $\Dcal$. Then $\AA:H^s\to H^{s+1}$ is an isomorphism for every $s\in\R$, and $\AA^{-1}\in\PDO(1)$.
\end{corollary}

\begin{proof}
We write $\AA$ as a perturbation of an isomorphism and apply Lemma \ref{lemma:fredholm}. Write
\[
\AA=\bs a_1\HH\DD_{-1}+\mathrm B,\qquad\mathrm B\in\mathcal E(-2).
\]
By \eqref{eq:diagops}, the operator $\HH\DD_{-1}+\JJ$ is diagonal, with symbol $(2\pi\imath|n|)^{-1}$ for $n\ne0$ and $1$ for $n=0$. Hence it is an isomorphism from $H^t$ onto $H^{t+1}$ for every $t$, and so is
\[
\mathrm T_0:=\bs a_1(\HH\DD_{-1}+\JJ),
\]
because $a_1$ does not vanish. Then
\[
\AA=\mathrm T_0+(\mathrm B-\bs a_1\JJ)=\mathrm T_0(\II+\mathrm C),\qquad\mathrm C:=\mathrm T_0^{-1}(\mathrm B-\bs a_1\JJ)\in\PDO(-1),
\]
since $\mathrm T_0^{-1}\in\PDO(1)$ and $\mathrm B-\bs a_1\JJ\in\PDO(-2)$. Lemma \ref{lemma:fredholm}\ref{item:lemma:fredholm:b}, with $m=-1$, shows that $\AA:H^s\to H^{s+1}$ is an isomorphism for every $s$ and that $\AA^{-1}\in\PDO(1)$.
\end{proof}

Logarithmic operators and differentiation are all we need. The next proposition places every operator of Section \ref{sec:bie} in these classes. Together with the solvability statements of Theorem \ref{prop:solvability}, it is all that the analysis uses about the Helmholtz equation. The class also covers the Laplace equation ($k=0$, with the usual care for the logarithmic capacity in $\VV$) and the two-dimensional Maxwell equations in TE/TM polarization, which reduce to the Helmholtz equation. The Stokes equations lead to $2\times2$ systems whose single layer operator is a matrix logarithmic operator and whose double layer operator has a smooth kernel: they require the extension to systems, but not the Hilbert transform. The boundary integral operators of elasticity (the Lam\'e--Navier equations, static or time-harmonic) also require the Hilbert transform $\HH$ itself, through the Cauchy-singular part of the double layer operator. They are not treated here: a good part of the machinery below is common to them or easily adapted, but it is not sufficient. They are the object of a companion paper \cite{DoSa:2026}.

\begin{proposition}[the Helmholtz operators]\label{prop:classes}
Let $k\in\C\setminus(-\infty,0]$ with $\mathrm{Im}\,k\ge0$, as in Section \ref{sec:bie:geom}. The parametrized operators \eqref{eq:ops} satisfy:
\begin{enumerate}[nosep,label=\textup{(\alph*)},ref=\textup{(\alph*)}]
	\item\label{item:prop:classes:a} $\VV\in\mathcal E(-1)$, with constant leading coefficient $a_1\equiv\tfrac{\imath}2$. In particular, $\VV$ is elliptic. It is an isomorphism $H^s\to H^{s+1}$ for all $s$ if and only if $k^2$ is not a Dirichlet eigenvalue in $\Omega_-$. Moreover, $\Vn\in\mathcal E(-1)$, with leading coefficient $\tfrac\imath2|\mathbf x'|^2$.
	\item\label{item:prop:classes:b} $\KK,\KK^\top\in\mathcal E(-3)$, that is, they are in $\mathcal E(-1)$ with $a_1\equiv a_2\equiv0$. In particular, $\KK,\KK^\top\in\PDO(-3)$.
	\item\label{item:prop:classes:c} $\WW=-\DD\VV\DD-k^2\Vn\in\PDO(1)$, $\WW:H^s\to H^{s-1}$ is Fredholm of index zero for all $s$, and an isomorphism if and only if $k^2$ is not a Neumann eigenvalue in $\Omega_-$.
\end{enumerate}
\end{proposition}
The classes $\mathcal E(m)$ are those of \cite[Chapter 7]{SaVa:2002}, written in terms of the monomials $\HH\DD_{-n}$. The expansions of the Helmholtz operators in these classes were worked out in \cite{Dominguez:2000} and used in \cite{DoSa:2001}; they come from the series of the Hankel function, valid for complex $k$. The invertibility statements are Theorem \ref{prop:solvability} transported by \eqref{eq:HsGamma}.

\begin{remark}[the generic equations]\label{rem:generic}
Every equation in Tables \ref{tab:bie} and \ref{tab:combined}, in its parametrized form, is of one of the following four generic forms.
\begin{enumerate}[nosep,label=\textup{(\roman*)},ref=\textup{(\roman*)}]
\item \emph{Logarithmic equation of the first kind}: $\VV\eta=\beta$, with $\VV\in\mathcal E(-1)$ elliptic.
\item \emph{Hypersingular equation}:
\[
\WW f=\beta,\qquad \WW=-\DD\VV_p\DD+\VV_r,\quad \VV_p,\VV_r\in\mathcal E(-1),\ \VV_p\ \text{elliptic}.
\]
\item \emph{Second kind equations}, with the unknown of Dirichlet or Neumann type:
\[
(\II+\AA)f=\beta\quad\text{or}\quad(\II+\AA)\eta=\beta,\qquad \AA\in\mathcal E(-1).
\]
The Robin equation \fm{R1} is of the first of these two forms, with $\AA=\mp2(\KK+\VV\bs\mu)$.
\item \emph{Hypersingular equation plus zero order terms}, for \fm{BW-N}, \fm{BM-N} and the Robin equations \fm{R2} and \fm{BM-R}:
\[
(\WW+\bs\vartheta+\AA)f=\beta,\qquad \AA\in\mathcal E(-1),
\]
where $\vartheta\in\Dcal$ is a constant or a smooth function and $\bs\vartheta$ is the multiplication by $\vartheta$, \eqref{eq:mult} ($\bs\vartheta=\vartheta\,\II$ if $\vartheta$ is constant). By Remark \ref{rem:weighted}, $\vartheta=-\frac{\imath\alpha}2$ in \fm{BW-N} and $\vartheta=\frac{\imath\alpha}2$ in \fm{BM-N}, a constant in the weighted choice and a multiple of the function $|\mathbf x'|\alpha_\Gamma$ in the classical one; $\vartheta=-\frac12\mu$ in \fm{R2} and $\vartheta=-\frac12\mu+\frac{\imath\alpha}2$ in \fm{BM-R}.
\end{enumerate}
The transmission systems \eqref{eq:CS} and \eqref{eq:KR} are $2\times2$ block versions of these: their diagonal blocks are of the types above, and the couplings are in $\PDO(-3)$ or in $\mathcal E(-1)$ (see the end of Section \ref{sec:helmholtz}, where $\VV^+-\VV^-\in\mathcal E(-3)$ and $\WW^+-\WW^-\in\mathcal E(-1)$ are explained). Transmission problems are not analyzed in this text: Sections \ref{sec:stab} and \ref{sec:conv} are written for one operator at a time, and the extension to these systems, which requires the perturbation arguments to be stated on $S_h\times T_h$, is not carried out here. 
\end{remark}

\section{Consistency}\label{sec:cons}

This section proves the consistency expansions of Step 1 of Section \ref{sec:cons:overview}. Section \ref{sec:cons:forms} writes each discrete form of deltaBEM with averaging and quadrature operators, and Section \ref{sec:cons:tools} collects the tools. Section \ref{sec:cons:cancel} explains which ingredient of the method removes each term in $h$ and $h^2$. The consistency theorems are stated in Section \ref{sec:cons:results} and proved in Section \ref{sec:cons:proofs}. A closing paragraph explains why they are not yet error estimates. Throughout the section, the mixing parameter satisfies $a\in(\frac12,1]$, as in Theorem \ref{th:main}.

\subsection{Discrete forms and projections}\label{sec:cons:forms}

\paragraph{Averaging operators and test spaces.} The averaged evaluation \eqref{eq:avg} is the action of the distribution $\Delta_h^\star\delta_i$, where
\begin{equation}\label{eq:Deltastar}
\Delta_h^\star:=\tfrac{1-a}2\EE{-\frac56h}+\tfrac a2\EE{-\frac16h}+\tfrac a2\EE{\frac16h}+\tfrac{1-a}2\EE{\frac56h}
\end{equation}
is a symmetric averaging operator, diagonal in Fourier space with symbol $g_a(nh)$, where
\begin{equation}\label{eq:symbol:ga}
g_a(x):=a\cos\tfrac{\pi x}3+(1-a)\cos\tfrac{5\pi x}3 .
\end{equation}
Since the symbol depends on $n$ and $h$ only through $nh$, we also call the function $g_a$ the symbol of $\Delta_h^\star$. The same convention is used for the other averaging operators below.
It will also be convenient to split $\Delta_h^\star$ into a positive and a negative part,
\begin{equation}\label{eq:avg:split}
\Delta_h^\star=\tfrac12\Delta_h^++\tfrac12\Delta_h^-,\qquad \Delta_h^\pm:=(1-a)\EE{\mp\frac56h}+a\EE{\pm\frac16h}.
\end{equation}
The two other averaging operators of the method are
\begin{equation}\label{eq:Deltab}
\Delta_h^c:=c\,\EE{-h}+(1-2c)\,\II+c\,\EE{h},\qquad c\in[0,1],
\end{equation}
used with
\[
c=b=\tfrac{7-6a}{18}\quad(\Delta_h^b,\ \text{mass matrix }\mathrm M_b),\qquad
c=\tfrac1{24}\quad(\Delta_h^{1/24},\ \text{quadrature matrix }\Qm).
\]
It is also diagonal in Fourier space, with symbol $\sigma_c(nh)$, where
\begin{equation}\label{eq:sigmac}
\sigma_c(x):=1-2c+2c\cos2\pi x .
\end{equation} The test spaces \eqref{eq:testspaces:pg} can then be written as
\begin{equation}\label{eq:testspaces}
T_h^\star=\Delta_h^\star T_h=\mathrm{span}\{\Delta_h^\star\delta_i\},\qquad
S_h^\star=\Delta_h^\star S_h=\mathrm{span}\{\Delta_h^\star\chi_i\},
\end{equation}
since the test elements \eqref{eq:teststar} are $\delta_i^\star=\Delta_h^\star\delta_i$ and $\chi_i^\star=\Delta_h^\star\chi_i$. We will systematically write $\psi_h^\star=\Delta_h^\star\psi_h$ with $\psi_h\in T_h$ and $r_h^\star=\Delta_h^\star r_h$ with $r_h\in S_h$. 

\paragraph{The curly bracket.} Let $\psi_h=\sumN i\psi_i\delta_i\in T_h$, and let $w$ be a function that is continuous around the nodes $t_i$ and the observation nodes. The function $w$ need not be in $\spC$, so that $(\psi_h^\star,w)$ may not make sense. We define
\begin{equation}\label{eq:bracket}
\begin{aligned}
\{\psi_h,w\}&:=\sumN i\overline{\psi_i}\,w(t_i)=\bs\psi_h^*\bs w_h,\\
\{\psi_h^\star,w\}&:=\sumN i\overline{\psi_i}\,\Big(\tfrac{1-a}2\,w(t_i-\tfrac56h)+\tfrac a2\,w(t_i-\tfrac h6)+\tfrac a2\,w(t_i+\tfrac h6)+\tfrac{1-a}2\,w(t_i+\tfrac56h)\Big)\\
&\phantom{:}=\sumN i\overline{\psi_i}\,(\Delta_h^\star w)(t_i)=\bs\psi_h^*\avg{w},
\end{aligned}
\end{equation}
with $\bs\psi_h:=(\psi_1,\ldots,\psi_N)^\top$, $\bs w_h:=(w(t_1),\ldots,w(t_N))^\top$ and $\avg{w}$ the vector of averaged evaluations \eqref{eq:avgvec}. These coincide with $(\psi_h,w)$ and $(\psi_h^\star,w)$ when $w\in\spC$. The second bracket makes sense for $w=\AA\eta_h$ with $\eta_h\in T_h$ and $\AA\in\mathcal E(-1)$, because $\AA\eta_h$ is smooth away from the nodes, by \eqref{eq:logkernel}. The first one does not, since it evaluates $\AA\eta_h$ at the nodes. Both make sense for $w=\AA\DD f_h$ with $f_h\in S_h$, which is smooth away from the breakpoints for the same reason. These are the evaluations that the matrices \eqref{eq:matrices} compute.

The hypersingular form also tests with the derivatives of the elements of $S_h^\star$. For $r_h=\sumN ir_i\chi_i\in S_h$, by \eqref{eq:Dchi} and since $\Delta_h^\star$ commutes with $\DD$,
\[
\DD r_h^\star=\Delta_h^\star\DD r_h=\sumN j(r_j-r_{j-1})\,\Delta_h^\star\delta_{t_{j-1/2}},
\]
a combination of the averaging deltas centered at the breakpoints $t_{j-1/2}:=t_j-\frac h2$. Accordingly, for a function $w$ that is continuous around the points $t_{j-1/2}\pm\frac h6$ and $t_{j-1/2}\pm\frac56h$, we define
\begin{equation}\label{eq:bracketD}
\{\DD r_h^\star,w\}:=\sumN j\overline{(r_j-r_{j-1})}\,(\Delta_h^\star w)(t_{j-1/2}) .
\end{equation}
It coincides with $(\DD r_h^\star,w)$ when $w\in\spC$, and it makes sense for $w=\AA\DD f_h$ with $f_h\in S_h$ and $\AA\in\mathcal E(-1)$, since $\AA\DD f_h$ is smooth away from the breakpoints.

\paragraph{A discrete norm.} The remainders of the method are measured in
\begin{equation}\label{eq:hnorm}
\|\eta\|_h:=\|\eta\|_0+h\|\eta\|_1,\qquad\text{which satisfies}\qquad h\sumN i|\eta(t_i)|^2\le2\pi\|\eta\|_h^2\quad\forall\eta\in H^1 .
\end{equation}
It is the norm that controls the nodal values, on which the curly bracket and the quadrature operators below act. To prove the inequality, let $x$ be in the cell $I_i:=(t_i-\frac h2,t_i+\frac h2)$. The derivative of $|\eta|^2$ is bounded by $2|\eta||\eta'|$, and therefore
\[
|\eta(t_i)|^2\le|\eta(x)|^2+2\int_{I_i}|\eta||\eta'| .
\]
Averaging over $I_i$ and multiplying by $h$,
\[
h|\eta(t_i)|^2\le\|\eta\|_{L^2(I_i)}^2+2h\int_{I_i}|\eta||\eta'| .
\]
We sum over the cells and use the Cauchy--Schwarz inequality and $\|\eta'\|_{L^2}\le2\pi\|\eta\|_1$, which follows from \eqref{eq:Hs}:
\[
h\sumN i|\eta(t_i)|^2\le\|\eta\|_0^2+2h\|\eta\|_0\|\eta'\|_{L^2}\le\|\eta\|_0^2+4\pi h\|\eta\|_0\|\eta\|_1\le2\pi\|\eta\|_h^2 .
\]

\paragraph{Quadrature operators.} The look-around quadrature rule \eqref{eq:Qrule} is encoded in the operators
\begin{equation}\label{eq:Qops}
\begin{gathered}
\Qh:\spC\to T_h,\quad \Qh\eta:=h\sumN i\eta(t_i)\delta_i;\qquad
\bQh:S_h\to T_h,\quad \bQh\Big(\sumN if_i\chi_i\Big):=h\sumN if_i\delta_i;\\
\bQh^\star:S_h^\star\to T_h^\star,\quad \bQh^\star\chi_i^\star:=h\,\delta_i^\star,
\end{gathered}
\end{equation}
The name comes from
\begin{equation}\label{eq:Qh:midpoint}
(\Qh\eta,f)=h\sumN i\overline{\eta(t_i)}\,f(t_i)\approx (\eta,f),
\end{equation}
which is the composite midpoint rule for $(\eta,f)$ when $\eta$ and $f$ are continuous. The operator $\bQh$ is the same operator acting on the coefficients of an element of $S_h$, so that
\[
(\bQh\Delta_h^{1/24}f_h,\eta)=\frac h{24}\sumN i\overline{(f_{i-1}+22f_i+f_{i+1})}\,\eta(t_i)=h\sumN i\overline{(\Qm\bs f_h)_i}\,\eta(t_i)\approx(f_h,\eta),
\]
with $\bs\eta$ the vector of nodal values of $\eta$, is the rule \eqref{eq:Qrule} applied elementwise to $(f_h,\eta)$, and $(\bQh^\star\Delta_h^{1/24}r_h^\star,\eta)=\{\bQh^\star\Delta_h^{1/24}r_h^\star,\eta\}$ is the same rule for $(r_h^\star,\eta)$, using only the $2N$ values of $\eta$ at the observation nodes (for $a=1$). In other words, 
\[
\bQh\Delta_h^{1/24}f_h=h\sumN i(\Qm\bs f_h)_i\delta_i
\]
is the conversion \eqref{eq:StoT} of the method, written as an operator. Applied to the constant function $1$ they give the \emph{Dirac combs}
\begin{equation}\label{eq:comb}
\xi_h:=\Qh1=h\sumN i\delta_i\in T_h,\qquad \xi_h^\star:=\Delta_h^\star\xi_h=h\sumN i\delta_i^\star\in T_h^\star,
\end{equation}
the rectangular rules as elements of the discrete spaces, with $\widehat{\xi_h}(0)=\widehat{\xi_h^\star}(0)=1$. The Fourier coefficients of $\xi_h$ are $1$ on $N\Z$ and $0$ elsewhere, so that
\[
\xi_h-1=\sum_{k\ne0}e_{kN} .
\]
Hence, for $s<-\frac12$,
\begin{equation}\label{eq:comb:norm}
\|\xi_h-1\|_s^2=2\sum_{k\ge1}(kN)^{2s}=2\zeta(-2s)\,h^{-2s},
\end{equation}
where $\zeta$ is the Riemann zeta function. In particular,
\[
\|\xi_h-1\|_{-1}=\frac{\pi}{\sqrt3}\,h,\qquad\|\xi_h-1\|_{-2}=\frac{\pi^2}{\sqrt{45}}\,h^2 .
\]

\paragraph{The discrete sesquilinear forms.} The deltaBEM replaces each exact pairing $(v_h^\star,\mathcal A u_h)$, with $u_h$ in a trial space $X_h\in\{T_h,S_h\}$ and $v_h^\star$ in a test space $Y_h^\star\in\{T_h^\star,S_h^\star\}$, by a computable sesquilinear form on $Y_h^\star\times X_h$, whose matrix is one of the matrices of Section \ref{sec:method}. Throughout, we write
\[
\eta_h=\sumN j\eta_j\delta_j,\qquad f_h=\sumN jf_j\chi_j,\qquad \psi_h^\star=\sumN i\psi_i\delta_i^\star,\qquad r_h^\star=\sumN ir_i\chi_i^\star
\]
(so that $\psi_h=\sumN i\psi_i\delta_i$ and $r_h=\sumN ir_i\chi_i$), and $\bs\eta_h$, $\bs f_h$, $\bs\psi_h$, $\bs r_h\in\C^N$ for the corresponding vectors of coefficients. There are two families.
\begin{enumerate}[leftmargin=*,label=\textup{(\roman*)},ref=\textup{(\roman*)}]
\item \emph{Integral operators.} For $\AA\in\mathcal E(-1)$ the method uses the five forms
\begin{subequations}\label{eq:forms}
\begin{alignat}{2}
T_h^\star\times T_h\ni(\psi_h^\star,\eta_h)&\longmapsto\{\psi_h^\star,\AA\eta_h\}&&=\bs\psi_h^*\mathrm A_h\bs\eta_h,\label{eq:formA}\\
T_h^\star\times S_h\ni(\psi_h^\star,f_h)&\longmapsto\{\psi_h^\star,\AA\bQh\Delta_h^{1/24}f_h\}&&=\bs\psi_h^*\,h\,\mathrm A_h\Qm\bs f_h,\label{eq:formB}\\
S_h^\star\times T_h\ni(r_h^\star,\eta_h)&\longmapsto\{\bQh^\star\Delta_h^{1/24}r_h^\star,\AA\eta_h\}&&=\bs r_h^*\,h\,\Qm\mathrm A_h\bs\eta_h,\label{eq:formC}\\
S_h^\star\times S_h\ni(r_h^\star,f_h)&\longmapsto\{\bQh^\star\Delta_h^{1/24}r_h^\star,\AA\bQh\Delta_h^{1/24}f_h\}&&=\bs r_h^*\,h^2\,\Qm\mathrm A_h\Qm\bs f_h,\label{eq:formD}\\
S_h^\star\times S_h\ni(r_h^\star,f_h)&\longmapsto\{\DD r_h^\star,\AA\DD f_h\}&&=\bs r_h^*\mathrm D_h^\top\widetilde{\mathrm A}_h\mathrm D_h\bs f_h,\label{eq:formE}
\end{alignat}
\end{subequations}
where, if $A(t,\tau)$ is the kernel of $\AA$,
\[
(\mathrm A_h)_{ij}:=\{A(\cdot,t_j)\}_i,\qquad(\widetilde{\mathrm A}_h)_{ij}:=\{A(\cdot,t_{j-1/2})\}_{i-1/2}
\]
are the matrices of averaged evaluations of the kernel at the nodes and at the breakpoints, as in \eqref{eq:matrices}, and $\mathrm D_h$ is the difference matrix of \eqref{eq:Wh}. The factors $h$ and $h^2$ come from \eqref{eq:Qops}. Indeed, $\bQh\Delta_h^{1/24}f_h$ and $\bQh^\star\Delta_h^{1/24}r_h^\star$ are combinations of $\delta_j$ and $\delta_i^\star$ with coefficients $h\Qm\bs f_h$ and $h\Qm\bs r_h$. For the Helmholtz operators these are the matrices of Section \ref{sec:method:ops}:
\[
\begin{array}{c@{\qquad}c@{\qquad}c@{\qquad}c}
\AA=\VV, & \AA=\KK, & \AA=\KK^\top, & \AA=\Vn,\\[1mm]
\mathrm A_h=\mathrm V_h, & h\mathrm A_h=\mathrm K_h, & h\mathrm A_h=\mathrm J_h, & h^2\mathrm A_h=\mathrm R_h .
\end{array}
\]
The factors $h$ in the last three are carried by the scaled normals. Moreover, $\mathrm D_h^\top\widetilde{\mathrm V}_h\mathrm D_h$ is the matrix $\mathrm W_h^{\DD}$ of \eqref{eq:Wh}. The hypersingular form, for $\WW=-\DD\VV_p\DD+\VV_r$, is the combination of \eqref{eq:formE} and \eqref{eq:formD}
\begin{equation}\label{eq:omegah}
\begin{aligned}
\omega_h(r_h^\star,f_h)&:=\{\DD r_h^\star,\VV_p\DD f_h\}+\{\bQh^\star\Delta_h^{1/24}r_h^\star,\VV_r\bQh\Delta_h^{1/24}f_h\}\\
&\phantom{:}=\bs r_h^*\big(\mathrm D_h^\top\widetilde{\mathrm V}_{p,h}\mathrm D_h+h^2\,\Qm\mathrm V_{r,h}\Qm\big)\bs f_h,
\end{aligned}
\end{equation}
with $\widetilde{\mathrm V}_{p,h}$ and $\mathrm V_{r,h}$ the matrices $\widetilde{\mathrm A}_h$ and $\mathrm A_h$ of $\AA=\VV_p$ and $\AA=\VV_r$. For the Helmholtz operator, $\VV_p=\VV$ and $\VV_r=-k^2\Vn$, and the matrix is $\mathrm W_h$ of \eqref{eq:Wh}.
\item \emph{The identity.} The identity is not discretized as a logarithmic operator but by the three replacements \eqref{eq:idrules}, one for each pair of spaces in which it appears. With $b=\frac{7-6a}{18}$,
\begin{subequations}\label{eq:fakeform}
\begin{alignat}{2}
T_h^\star\times S_h\ni(\psi_h^\star,f_h)&\longmapsto\{\psi_h,\Delta_h^bf_h\}&&=\bs\psi_h^*\mathrm M_b\bs f_h,\label{eq:fakeform:TS}\\
S_h^\star\times T_h\ni(r_h^\star,\eta_h)&\longmapsto\{r_h,\Delta_h^b\eta_h\}&&=\bs r_h^*\mathrm M_b\bs\eta_h,\label{eq:fakeform:ST}\\
S_h^\star\times S_h\ni(r_h^\star,f_h)&\longmapsto(r_h^\star,f_h)_h:=\{r_h,\Delta_h^b\bQh\Delta_h^{1/24}f_h\}&&=\bs r_h^*\,h\mathrm M_b\Qm\bs f_h,\label{eq:pairingSS}
\end{alignat}
\end{subequations}
where, for $r_h\in S_h$ and $\psi_h\in T_h$, $\{r_h,\psi_h\}:=\overline{\{\psi_h,r_h\}}$: $r_h$ is evaluated at the deltas of $\psi_h$, which sit at points of continuity of $r_h$. We call the first two \emph{fake inner products}. In them the test function is $\psi_h$ (or $r_h$), not $\psi_h^\star$, because the averaging has been traded for the mass matrix $\mathrm M_b$. The pair $T_h^\star\times T_h$ does not occur. Indeed, an identity acting on a Neumann-type unknown only appears in Neumann-type equations, which are tested with $S_h^\star$.
\end{enumerate}

\paragraph{Projections.} Each of the discrete forms is compared with the exact pairing it approximates when the discrete argument is replaced by a projection of a smooth function. Two projections appear: $\Eh:\dist\to T_h$ and $\Dh:\dist\to S_h$, defined by \emph{matching the central Fourier coefficients},
\begin{equation}\label{eq:DhEh}
\widehat{\Eh\eta}(n)=\widehat{\Dh\eta}(n)=\widehat\eta(n)\qquad\forall n\in\LambdaN:=\{n\in\Z\,:\,-N/2<n\le N/2\} .
\end{equation}
They are well defined because an element of $T_h$, respectively $S_h$, is determined by its $N$ central Fourier coefficients (Lemma \ref{lemma:aliasing}). They are not computable, and they are not needed to run the method. They are the right objects to compare with, because they have optimal approximation properties in the norms in which the discrete unknowns are measured, $H^{-1}$ for $T_h$ and $H^0$ for $S_h$ (Lemma \ref{lemma:approx}). The discrete solutions are close to these projections, not to the interpolants. For $T_h$ the difference is negligible; for $S_h$ it is a shift of order $h^2$ in the coefficients, which is why the nodal values are read instead from $\Qm\bs f_h$ (Lemma \ref{lemma:nodal}). 

\subsection{Tools for the consistency expansions}\label{sec:cons:tools}

\paragraph{Fourier characterization of the discrete spaces (aliasing).}
\begin{lemma}\label{lemma:aliasing}
Let $\psi,r\in\dist$. Then:
\begin{enumerate}[nosep,label=\textup{(\alph*)},ref=\textup{(\alph*)}]
\item\label{item:lemma:aliasing:a} $\psi\in T_h$ if and only if
\begin{equation}\label{eq:aliasing:Trel}
\widehat\psi(n+kN)=\widehat\psi(n)\qquad\forall n\in\LambdaN,\ k\in\Z ;
\end{equation}
\item\label{item:lemma:aliasing:b} $r\in S_h$ if and only if
\begin{equation}\label{eq:aliasing:Srel}
(n+kN)\,\widehat r(n+kN)=(-1)^k\,n\,\widehat r(n)\qquad\forall n\in\LambdaN,\ k\in\Z .
\end{equation}
\end{enumerate}
(Item \ref{item:lemma:aliasing:a} is \cite[Lemma 1]{CeDoSa:2002} with $\varepsilon=0$.)
In particular, elements of $T_h$ and $S_h$ are determined by their central Fourier coefficients, and the projections $\Eh$, $\Dh$ of \eqref{eq:DhEh} are well defined, with
\[
\Eh\eta=\sum_{n\in\LambdaN}\widehat\eta(n)\sum_{k\in\Z}e_{n+kN},\qquad
\Dh\eta=\widehat\eta(0)+\sum_{0\ne n\in\LambdaN}n\,\widehat\eta(n)\sum_{k\in\Z}\frac{(-1)^k}{n+kN}e_{n+kN}.
\]
\end{lemma}

\begin{proof}
We compute the Fourier coefficients of the elements of $T_h$ and $S_h$, and then show that the aliasing relations characterize these spaces.

\proofstep{The relations.} For $\psi=\sumN i\psi_i\delta_i\in T_h$, the Fourier coefficients are the discrete Fourier transform of the coefficient vector,
\[
\widehat\psi(n)=\sumN i\psi_i\,e_{-n}(t_i)=\sumN i\psi_ie^{-2\pi\imath n i/N},
\]
which is $N$-periodic in $n$ because $Nt_i=i\in\Z$: this is \eqref{eq:aliasing:Trel}. A direct computation gives
\[
\widehat{\chi_i}(n)=\int_{t_i-h/2}^{t_i+h/2}e_{-n}=h\,e_{-n}(t_i)\sinc(\pi nh),\qquad \sinc x:=\begin{cases}
  \dfrac{\sin x}{x}, &x\ne 0,\\[4pt]
  1,&x=0,
\end{cases}
\]
and therefore
\begin{equation}\label{eq:aliasing:S}
r=\sumN ir_i\chi_i\in S_h\quad \Rightarrow\quad 
n\,\widehat r(n)=\frac{\sin\pi nh}\pi\sumN ir_i e_{-n}(t_i),
\end{equation}
and $\sin\pi(n+kN)h=(-1)^k\sin\pi nh$ gives \eqref{eq:aliasing:Srel} (for $n=0$ it says $\widehat r(kN)=0$ for $k\ne0$, which is \eqref{eq:aliasing:S} at $n=kN$).

\proofstep{The converse.} It is a dimension argument. Let $\mathcal A_T$ and $\mathcal A_S$ be the subspaces of $\dist$ of the distributions that satisfy \eqref{eq:aliasing:Trel} and \eqref{eq:aliasing:Srel}, respectively. Then
\[
T_h\subset\mathcal A_T,\qquad S_h\subset\mathcal A_S,\qquad \dim T_h=\dim S_h=N=\dim\mathcal A_T = \dim \mathcal A_S ,
\]
since the Fourier coefficients of the elements of $\mathcal A_T$ and $\mathcal A_S$ are determined by the central ones. Therefore $T_h=\mathcal A_T$ and $S_h=\mathcal A_S$.

\proofstep{The projections.} The map $u\mapsto(\widehat u(n))_{n\in\LambdaN}\in\C^N$ is injective on $T_h$ and on $S_h$, which have dimension $N$, so it is bijective: the central coefficients of an element of $T_h$, or of $S_h$, can be prescribed freely and determine it. Hence $\Eh$ and $\Dh$ are well defined, and their formulas are the two aliasing relations written out with the central coefficients $\widehat\eta(n)$.
\end{proof}

\paragraph{The bracket between $T_h$ and $S_h$.} The aliasing formula \eqref{eq:aliasing:S} gives the nodal values of an element of $S_h$, and the brackets of $T_h$ with $S_h$, in terms of central Fourier coefficients. The factor that appears is the even function
\begin{equation}\label{eq:G}
G(x):=\frac{\pi x}{\sin\pi x}\quad(0<|x|<1),\qquad G(0):=1 ,
\end{equation}
which is analytic in $(-1,1)$ and satisfies
\begin{equation}\label{eq:G:props}
1\le G(x)\le\tfrac\pi2\quad\text{for }|x|\le\tfrac12,\qquad
G(x)=1+\tfrac{\pi^2}6x^2+\tfrac{7\pi^4}{360}x^4+\mathcal O(x^6).
\end{equation}

\begin{lemma}[the bracket in Fourier variables]\label{lemma:bracketTS}
Let 
\[ 
r_h=\sumN ir_i\chi_i\in S_h, \quad \psi_h=\sumN i\psi_i\delta_i\in T_h.
\]
Then:
\begin{enumerate}[nosep,label=\textup{(\alph*)},ref=\textup{(\alph*)}]
\item\label{item:lemma:bracketTS:a} the element $\bQh r_h=h\sumN ir_i\delta_i\in T_h$ of \eqref{eq:Qops} has the central Fourier coefficients
\[
\widehat{\bQh r_h}(n)=h\sumN ir_i\,e_{-n}(t_i)=G(nh)\,\widehat r_h(n),\qquad n\in\LambdaN ;
\]
\item\label{item:lemma:bracketTS:b} the nodal values of $r_h$ are
\[
r_i=\sum_{n\in\LambdaN}G(nh)\,\widehat r_h(n)\,e_n(t_i),\qquad i=1,\ldots,N ;
\]
\item\label{item:lemma:bracketTS:c} the bracket \eqref{eq:bracket} of $\psi_h$ and $r_h$ is
\[
\{\psi_h,r_h\}=\sumN i\overline{\psi_i}\,r_i=\sum_{n\in\LambdaN}G(nh)\,\overline{\widehat\psi_h(n)}\,\widehat r_h(n).
\]
\end{enumerate}
\end{lemma}

\begin{proof}
We use the discrete Fourier transform of a vector $(v_1,\ldots,v_N)$ and its inverse,
\[
\widehat v(n):=\sumN iv_i\,e_{-n}(t_i)\quad(n\in\LambdaN),\qquad v_i=h\sum_{n\in\LambdaN}\widehat v(n)\,e_n(t_i),
\]
which is the orthogonality relation $h\sumN ie_{m-n}(t_i)=\delta_{mn}$ for $m,n\in\LambdaN$.

\proofstep{Proof of \ref{item:lemma:bracketTS:a}.} The first equality is the definition of the Fourier coefficients of $h\sumN ir_i\delta_i$. For $0\ne n\in\LambdaN$ we have $\sin\pi nh\ne0$, and \eqref{eq:aliasing:S} gives
\[
h\sumN ir_i\,e_{-n}(t_i)
=G(nh)\,\widehat r_h(n).
\]
For $n=0$ both sides are $h\sumN ir_i=\int_0^1r_h=\widehat r_h(0)$.

\proofstep{Proof of \ref{item:lemma:bracketTS:b}.} The inverse transform of the vector $(r_i)$, with the coefficients of \ref{item:lemma:bracketTS:a}, is
\[
r_i=h\sum_{n\in\LambdaN}\Big(\sumN jr_j\,e_{-n}(t_j)\Big)e_n(t_i)=\sum_{n\in\LambdaN}G(nh)\,\widehat r_h(n)\,e_n(t_i).
\]

\proofstep{Proof of \ref{item:lemma:bracketTS:c}.} The Fourier coefficients of $\psi_h$ and the inverse transform are
\[
\widehat\psi_h(n)=\sumN i\psi_ie_{-n}(t_i),\qquad \psi_i=h\sum_{n\in\LambdaN}\widehat\psi_h(n)e_n(t_i).
\]
Substituting in the bracket and using \ref{item:lemma:bracketTS:a},
\[
\sumN i\overline{\psi_i}\,r_i
=\sum_{n\in\LambdaN}\overline{\widehat\psi_h(n)}\;h\sumN ir_i\,e_{-n}(t_i)
=\sum_{n\in\LambdaN}G(nh)\,\overline{\widehat\psi_h(n)}\,\widehat r_h(n).
\]
\end{proof}

\paragraph{Discrete symbols.} A sesquilinear form $\mathcal B_h$ on $Y_h\times X_h$, with $X_h,Y_h\in\{T_h,S_h\}$, is \emph{diagonal in the central Fourier coefficients} if there is a sequence $(\varrho_h(n))_{n\in\LambdaN}$, its \emph{discrete symbol}, such that
\begin{equation}\label{eq:discsymbol}
\mathcal B_h(v_h,u_h)=\sum_{n\in\LambdaN}\overline{\widehat{v_h}(n)}\,\varrho_h(n)\,\widehat{u_h}(n)\qquad\forall v_h\in Y_h,\ u_h\in X_h .
\end{equation}
It is the discrete counterpart of the symbol of a diagonal operator, and only the central coefficients appear because they determine the elements of $T_h$ and $S_h$ (Lemma \ref{lemma:aliasing}). A form tested with $v_h^\star=\Delta_h^\star v_h$ is written as a form in $v_h$, as in \eqref{eq:fakeform:TS}--\eqref{eq:pairingSS}. By Lemma \ref{lemma:bracketTS}\ref{item:lemma:bracketTS:c}, the bracket itself is diagonal in the central Fourier coefficients, with discrete symbol $G(nh)$.

For ease of reference, the symbols of the averaging operators, and the other functions of $x=nh$ that appear in the Fourier proofs below, are collected in Table \ref{tab:symbols}.

\begin{table}[ht]
\centering\footnotesize
\renewcommand{\arraystretch}{1.3}\setlength{\tabcolsep}{4pt}
\begin{tabular}{@{}lll@{}}
\toprule
Definition & Symbol of & Property used\\
\midrule
$g_a(x)=a\cos\frac{\pi x}3+(1-a)\cos\frac{5\pi x}3$, \eqref{eq:symbol:ga} & $\Delta_h^\star$ & $g_a\ge c_a$ on $[-\frac12,\frac12]$, \eqref{eq:ga}\\
\addlinespace[6pt]
$\sigma_c(x)=1-2c+2c\cos2\pi x$, \eqref{eq:sigmac} & \begin{tabular}[t]{@{}l@{}}$\Delta_h^c$;\\ $c=b$: $\mathrm M_b$,\\ $c=\frac1{24}$: $\Qm$\end{tabular} & $1-4c\le\sigma_c\le1$, by \eqref{eq:sigmac}\\
\addlinespace[6pt]
$G(x)=\pi x/\sin\pi x$, \eqref{eq:G} & the bracket on $T_h\times S_h$ & \begin{tabular}[t]{@{}l@{}}$1\le G\le\frac\pi2$ on $[-\frac12,\frac12]$,\\ \eqref{eq:G:props}\end{tabular}\\
\addlinespace[6pt]
\begin{tabular}[t]{@{}l@{}}$\tau_0=\sigma_{1/24}G-1$,\\ $\tau=\tau_0-\frac{17}{5760}(2\pi\imath x)^4$,\\ Lemma \ref{lemma:corrinterp}\end{tabular} & \begin{tabular}[t]{@{}l@{}}error of the corrected\\ interpolant, $g_h-\Fh f$\end{tabular} & $\tau_0\in\mathcal M_4$, $\tau\in\mathcal M_6$, \eqref{eq:nodal:symbol}\\
\addlinespace[6pt]
$\varepsilon_a=\sigma_bG-g_a$, \eqref{eq:fake:error} & \begin{tabular}[t]{@{}l@{}}error of the fake\\ inner products\end{tabular} & $\varepsilon_a(x)=-d_2(2\pi\imath x)^4+\mathcal O(x^6)$, \eqref{eq:fake:symbol}\\
\addlinespace[6pt]
$F(a,x)$, the series \eqref{eq:Fax} & \begin{tabular}[t]{@{}l@{}}model logarithmic form,\\ times $\theta/|n|$\end{tabular} & \begin{tabular}[t]{@{}l@{}}$F(a,\cdot)>0$ on $[-\frac12,\frac12]$ iff $a>\frac12$,\\ Prop.~\ref{prop:Fpositive}, Remark \ref{rem:stab:a}\end{tabular}\\
\bottomrule
\end{tabular}
\caption[The symbols]{The functions of $x=nh$ used in the Fourier proofs. The functions $g_a$, $\sigma_c$, $\tau_0$ and $\tau$ are symbols of operators that are diagonal in Fourier space; $G$, $\varepsilon_a$ and $\theta F(a,\cdot)/|n|$ are discrete symbols \eqref{eq:discsymbol} of forms.}\label{tab:symbols}
\end{table}

\paragraph{The truncated Fourier series and the trigonometric interpolant.} Let 
\begin{equation}\label{eq:def:Uh}
\Uh:=\mathrm{span}\{e_n:n\in\LambdaN\},
\end{equation}
and denote by
\begin{equation}\label{eq:def:Fh}
\Fh:\dist\to\Uh,\qquad \Fh u:=\sum_{n\in\LambdaN}\widehat{u}(n)\,e_{n},
\end{equation}
the truncation of the Fourier series, which is also the $H^s$-orthogonal projection for every $s$. The trigonometric interpolant at the nodes $t_i$ is
\begin{equation}\label{eq:def:Th}
\Uh \ni \Th w:=\sum_{n\in\LambdaN}\Big(h\sumN i w(t_i)\,e_{-n}(t_i)\Big)e_n\quad\text{satisfies}\quad (\Th w)(t_i)=w(t_i),\quad i=1,\ldots,N .
\end{equation}
(The coefficients of $\Th w$ are the discrete Fourier transform of the nodal values, computed in practice with the FFT.) It is defined for $w\in\spC$, and also for $w\in S_h$, whose value at the node $t_i$, the midpoint of the element $(t_{i-1/2},t_{i+1/2}]$, is its $i$th coefficient.

Since $\Dh$ and $\Eh$ only see the central Fourier coefficients, $\Qh$ only sees the nodal values, and $\Qh=\Eh$ on $\Uh$,
\begin{equation}\label{eq:DhFhQh}
\Dh=\Dh\Fh,\qquad \Eh=\Eh\Fh=\Qh\Fh,\qquad \Qh=\Qh\Th ,
\end{equation}
(the identity $\Eh=\Qh\Fh$ is in \cite[Lemma 5]{CeDoSa:2002}) and the inverse inequality
\begin{equation}\label{eq:inverse}
\|u_h\|_t\le(2h)^{s-t}\|u_h\|_s\qquad\forall u_h\in\Uh,\quad t\ge s,
\end{equation}
holds. 

The approximation properties of these operators are known. For $\Fh$ and $\Th$ see \cite[Theorems 8.2.1 and 8.3.1]{SaVa:2002}. The projection $\Dh$ is the solution operator of the spline-trigonometric method of \cite{Arnold:1983}, and its estimates are the case $d=0$ (piecewise constant splines) of \cite[Lemma 13.3.1]{SaVa:2002} and of \cite[Section 3, (5)]{DoSa:2001}; see also \cite{Dominguez:2000}. The projection $\Eh$ onto the Dirac deltas, and the estimates for $\Eh$ and for $\Eh-\Qh$, are in \cite[Lemma 6, with $\varepsilon=0$]{CeDoSa:2002}. We collect these results in the next lemma and include the proofs for the sake of completeness.

\begin{lemma}[approximation]\label{lemma:approx}
For $\eta\in H^t$,
\begin{alignat*}{6}
\|\Fh\eta-\eta\|_s&\le(2h)^{t-s}\|\eta\|_t,&\qquad& s\le t,\\
\|\Dh\eta-\eta\|_s&\le Ch^{t-s}\|\eta\|_t,&& s\le t\le1,\ s<\tfrac12,\\
\|\Eh\eta-\eta\|_s&\le Ch^{t-s}\|\eta\|_t,&& s\le t\le0,\ s<-\tfrac12,\\
\|\Eh\eta-\Qh\eta\|_s&\le Ch^{t}\|\eta\|_t,&& t>\tfrac12,\ s<-\tfrac12,
\end{alignat*}
with $C$ depending only on $s$ and $t$. Furthermore, the trigonometric interpolant satisfies
\begin{equation}\label{eq:interp:err}
\|\Th\eta-\Fh\eta\|_0\le Ch^t\|\eta\|_t,\qquad t>\tfrac12.
\end{equation}
Moreover, $\Fh$ commutes with all the averaging operators $\Delta_h^\circ$, $\circ\in\{+,-,\star,c\}$, and, for every $c\in[0,1]$, $\Delta_h^c$ maps $T_h$ and $S_h$ into themselves and commutes with $\Dh$ and $\Eh$.
\end{lemma}

\begin{proof}
All the estimates are computed in Fourier space with Lemma \ref{lemma:aliasing}. Two elementary facts are used throughout. First, for $n\in\LambdaN$ and $k\ne0$ we have $|n+kN|\ge N(|k|-\frac12)\ge\frac12N|k|\ge|k|\max\{1,|n|\}$ (recall $N\ge5$), so that, for $\alpha>1$ and $n\in\LambdaN$,
\begin{equation}\label{eq:aliasing:sum}
\begin{aligned}
\sum_{k\ne0}|n+kN|^{-\alpha}&\le\Big(\frac N2\Big)^{-\alpha}\sum_{k\ne0}|k|^{-\alpha}=2\zeta(\alpha)\,(2h)^\alpha,\\
\sum_{k\in\Z}\max\{1,|n+kN|\}^{-\alpha}&\le\big(1+2\zeta(\alpha)\big)\max\{1,|n|\}^{-\alpha},
\end{aligned}
\end{equation}
where $\zeta$ is the Riemann zeta function.
Second, for $n\notin\LambdaN$ we have $|n|\ge N/2$.

\proofstep{The truncation.} Since $\widehat{\Fh\eta}(n)=\widehat\eta(n)$ for $n\in\LambdaN$ and $0$ otherwise,
\[
\|\Fh\eta-\eta\|_s^2=\sum_{n\notin\LambdaN}|n|^{2s}|\widehat\eta(n)|^2\le\Big(\frac N2\Big)^{2(s-t)}\sum_{n\notin\LambdaN}|n|^{2t}|\widehat\eta(n)|^2\le(2h)^{2(t-s)}\|\eta\|_t^2\qquad(s\le t).
\]

\proofstep{The projection $\Dh$.} By Lemma \ref{lemma:aliasing}, $\Dh\eta-\Fh\eta$ has the coefficients $(-1)^kn\widehat\eta(n)/(n+kN)$ at $n+kN$, $0\ne n\in\LambdaN$, $k\ne0$, and no others. Hence, by \eqref{eq:aliasing:sum} with $\alpha=2-2s>1$,
\[
\begin{aligned}
\|\Dh\eta-\Fh\eta\|_s^2&=\sum_{0\ne n\in\LambdaN}\Big(\sum_{k\ne0}|n+kN|^{2s-2}\Big)|n|^2|\widehat\eta(n)|^2\\
&\le Ch^{2(1-s)}\|\Fh\eta\|_1^2\le Ch^{2(t-s)}\|\Fh\eta\|_t^2\le Ch^{2(t-s)}\|\eta\|_t^2,
\end{aligned}
\]
by the inverse inequality \eqref{eq:inverse} in $\Uh$, $\|\Fh\eta\|_1\le(2h)^{t-1}\|\Fh\eta\|_t$, valid for $t\le1$, and $\|\Fh\eta\|_t\le\|\eta\|_t$. The triangle inequality with the estimate for the truncation gives the second estimate.

\proofstep{The projection $\Eh$.} In the same way, $\Eh\eta-\Fh\eta$ has the coefficients $\widehat\eta(n)$ at $n+kN$, $n\in\LambdaN$, $k\ne0$, so that, by \eqref{eq:aliasing:sum} with $\alpha=-2s>1$,
\[
\|\Eh\eta-\Fh\eta\|_s^2=\sum_{n\in\LambdaN}\Big(\sum_{k\ne0}|n+kN|^{2s}\Big)|\widehat\eta(n)|^2\le Ch^{-2s}\|\Fh\eta\|_0^2\le Ch^{2(t-s)}\|\eta\|_t^2
\]
for $t\le0$, by \eqref{eq:inverse} again, now with $\|\Fh\eta\|_0\le(2h)^{t}\|\Fh\eta\|_t$, and the triangle inequality gives the third estimate.

\proofstep{The quadrature operator $\Qh$.} Let $t>\frac12$, $s<-\frac12$, and $w:=\Fh\eta-\eta$, whose Fourier series converges absolutely, with $\widehat w(n)=0$ for $n\in\LambdaN$ and $\widehat w(n)=-\widehat\eta(n)$ otherwise. Since $\Qh\Fh=\Eh$, \eqref{eq:DhFhQh}, we have $\Eh\eta-\Qh\eta=\Qh w$, and the coefficients of $\Qh w=h\sumN iw(t_i)\delta_i$ are the aliased sums
\[
\widehat{\Qh w}(n)=h\sumN i\Big(\sum_{j\in\Z}\widehat w(j)e_j(t_i)\Big)e_{-n}(t_i)=\sum_{k\in\Z}\widehat w(n+kN)=-\sum_{k\ne0}\widehat\eta(n+kN),\qquad n\in\LambdaN,
\]
$N$-periodic in $n$. By the Cauchy--Schwarz inequality and the first bound of \eqref{eq:aliasing:sum} with $\alpha=2t>1$,
\begin{equation}\label{eq:approx:Qw}
\begin{aligned}
|\widehat{\Qh w}(n)|^2&\le\Big(\sum_{k\ne0}|n+kN|^{-2t}\Big)\Big(\sum_{k\ne0}|n+kN|^{2t}|\widehat\eta(n+kN)|^2\Big)\\
&\le2\zeta(2t)\,(2h)^{2t}\sum_{k\ne0}|n+kN|^{2t}|\widehat\eta(n+kN)|^2 ,\qquad n\in\LambdaN.
\end{aligned}
\end{equation}
Summing over $n\in\LambdaN$, the right-hand sides add up to at most $2\zeta(2t)(2h)^{2t}\|\eta\|_t^2$. By the $N$-periodicity and the second bound of \eqref{eq:aliasing:sum} with $\alpha=-2s>1$, therefore,
\[
\begin{aligned}
\|\Qh w\|_{s}^2&=\sum_{n\in\LambdaN}|\widehat{\Qh w}(n)|^2\sum_{j\in\Z}\max\{1,|n+jN|\}^{2s}\\
&\le\big(1+2\zeta(-2s)\big)\sum_{n\in\LambdaN}|\widehat{\Qh w}(n)|^2\le\big(1+2\zeta(-2s)\big)\,2\zeta(2t)\,(2h)^{2t}\|\eta\|_t^2 .
\end{aligned}
\]

\proofstep{The trigonometric interpolant.} Since $\Qh\eta=\Qh\Th\eta=\Eh\Th\eta$, \eqref{eq:DhFhQh}, the elements $\Th\eta\in\Uh$ and $\Qh\eta\in T_h$ have the same central coefficients, and therefore
\[
\widehat{\Th\eta}(n)=\widehat{\Qh\eta}(n), \qquad
\widehat{(\Th-\Fh)\eta}(n)=\widehat{\Qh\eta}(n)-\widehat\eta(n)=-\widehat{\Qh w}(n),\qquad n\in\LambdaN.
\]
By Parseval's identity and \eqref{eq:approx:Qw},
\[
\|\Th\eta-\Fh\eta\|_0^2=\sum_{n\in\LambdaN}|\widehat{\Qh w}(n)|^2\le2\zeta(2t)\,(2h)^{2t}\|\eta\|_t^2,
\]
which is \eqref{eq:interp:err}.

\proofstep{Commutation.} Let $\mathrm T$ be diagonal in Fourier space, with symbol $\sigma$, that is,
\[
\mathrm Tu=\sum_{n\in\Z}\sigma(n)\,\widehat{u}(n)\,e_n .
\]
Clearly,
\[
\widehat{\mathrm T\Fh\eta}(n)=\widehat{\mathrm T\eta}(n)=\widehat{\Fh\mathrm T\eta}(n)\quad\text{if }n\in\LambdaN,\qquad
\widehat{\mathrm T\Fh\eta}(n)=0=\widehat{\Fh\mathrm T\eta}(n)\quad\text{if }n\notin\LambdaN .
\]
Hence $\mathrm T\Fh=\Fh\mathrm T$. All the averaging operators $\Delta_h^\circ$ are diagonal in Fourier space, so they commute with $\Fh$.

On the other hand, by Lemma \ref{lemma:aliasing},
\[
\begin{aligned}
\Eh\eta&=\sum_{n\in\LambdaN}\widehat\eta(n)\,\varepsilon_n,&\qquad \varepsilon_n&:=\sum_{k\in\Z}e_{n+kN},\\
\Dh\eta&=\sum_{n\in\LambdaN}\widehat\eta(n)\,d_n,&\qquad d_n&:=\sum_{k\in\Z}\frac{(-1)^kn}{n+kN}\,e_{n+kN}\quad(d_0:=1).
\end{aligned}
\]
If $\sigma$ is $N$-periodic, then
\[
\mathrm T\varepsilon_n=\sigma(n)\varepsilon_n, \qquad \mathrm Td_n=\sigma(n)d_n,
\]
and, as a by-product, $\mathrm T\Eh=\Eh\mathrm T$ and $\mathrm T\Dh=\Dh\mathrm T$. Since $\Eh$ and $\Dh$ are onto $T_h$ and $S_h$, in particular $\mathrm T$ maps $T_h$ and
$S_h$ into themselves. This is the case of $\Delta_h^c$, whose symbol $\sigma_c(nh)$ is $N$-periodic
because $\sigma_c$ is $1$-periodic.
\end{proof}

Note that $\Delta_h^\star$ and $\Delta_h^\pm$ do not commute with $\Eh$. The symbol $g_a(nh)$ of $\Delta_h^\star$ is not $N$-periodic in $n$: for instance $g_a(0)=1$ and $g_a(1)=\frac12$. Accordingly, $\Delta_h^\star\delta_i$ is supported at $t_i\pm\frac h6$ and $t_i\pm\frac56h$, so $\Delta_h^\star$ maps $T_h$ onto $T_h^\star\ne T_h$. Then $\Delta_h^\star\Eh\eta\in T_h^\star$ and $\Eh\Delta_h^\star\eta\in T_h$, which are different in general. The same holds for $\Delta_h^\pm$.

\paragraph{Separation of positive and negative parts.} By \eqref{eq:avg:split}, the test elements split as $\psi_h^\star=\frac12\psi_h^++\frac12\psi_h^-$ with $\psi_h^\pm:=\Delta_h^\pm\psi_h$, and similarly in $S_h^\star$. For $a\ne\frac12$, the whole controls $\psi_h$, and hence the two parts, uniformly in $h$.

\begin{lemma}[separation]\label{lemma:separation}
Let $a\in[0,1]\setminus\{\frac12\}$ and set
\[
C_a:=\begin{cases}
  \sqrt{\frac23}\,|1-2a|, & a\ge a_\flat:=\frac14(3-\sqrt2),\\[2pt]
  \sqrt{\frac23}\,(1-2a_\flat)=\frac{\sqrt2-1}{\sqrt6}, & \text{otherwise}.
\end{cases}
\]
For $r_h\in S_h$ and $\psi_h\in T_h$, with $r_h^\circ:=\Delta_h^\circ r_h$, $\psi_h^\circ:=\Delta_h^\circ\psi_h$, $\circ\in\{+,-,\star\}$,
\begin{align*}
C_a\|r_h\|_0&\le\|r_h^\star\|_0\le\|r_h\|_0,&|1-2a|\,\|r_h\|_0&\le\|r_h^\pm\|_0\le\|r_h\|_0,\\
C_a\|\psi_h\|_{-1}&\le\|\psi_h^\star\|_{-1}\le\|\psi_h\|_{-1},&\frac{|1-2a|}{\sqrt{1+\pi^2/75}}\,\|\psi_h\|_{-1}&\le\|\psi_h^\pm\|_{-1}\le\|\psi_h\|_{-1} .
\end{align*}
In particular $\|r_h^\pm\|_0\le C_a^{-1}\|r_h^\star\|_0$ and $\|\psi_h^\pm\|_{-1}\le C_a^{-1}\|\psi_h^\star\|_{-1}$. 
\end{lemma}
The lower bounds for $r_h^\pm$ and $\psi_h^\pm$ are not used in the text; they show that $\Delta_h^\pm$ are also uniformly invertible on the discrete spaces for $a\ne\frac12$. They vanish at $a=\frac12$, which is the first appearance of this exceptional value; Remark \ref{rem:stab:a} shows that the exclusion is genuine.

\paragraph{Symbols vanishing at the origin.} Several estimates below reduce to bounds for a symbol $\sigma(x)$, $x=nh$, near $x=0$: on $\R$ when $n$ runs over $\Z$, and on $[-\frac12,\frac12]$ for the discrete symbols, $n\in\LambdaN$. Let $I\subset\R$ be an interval containing $0$. For $q\ge0$ we write $\sigma\in\mathcal M_q(I)$ if there exists $C$ such that
\begin{equation}\label{eq:Mq}
|\sigma(x)|\le C\min\{1,|x|^q\}\qquad\forall x\in I .
\end{equation}
Given such a function $\sigma$ and $\Lambda=\Z$ or $\Lambda=\LambdaN$, we consider the operator
\begin{equation}\label{eq:Mh}
\mathrm T_{\sigma,h}u:=\sum_{n\in\Lambda}\sigma(nh)\,\widehat u(n)\,e_n ,
\end{equation}
which is diagonal in Fourier space, with symbol $n\mapsto\sigma(nh)$ on $\Lambda$ and $0$ outside. For $\Lambda=\LambdaN$, $\mathrm T_{\sigma,h}u\in\Uh$. The following lemma is the basic tool of the Fourier proofs of this chapter.

\begin{lemma}[symbols vanishing at the origin]\label{lemma:Mq}
Let $I\subset\R$ be an interval containing $0$, and $q\ge p\ge0$.
\begin{enumerate}[label=\textup{(\alph*)},ref=\textup{(\alph*)}]
\item\label{item:lemma:Mq:a} $\mathcal M_q(I)\subset\mathcal M_p(I)$.
\item\label{item:lemma:Mq:b} If $\sigma\in\mathcal M_q(I)$, then $|\sigma(x)|\le C|x|^t$ for all $x\in I$ and $t\in[0,q]$, with the constant $C$ of \eqref{eq:Mq}.
\item\label{item:lemma:Mq:c} If $\sigma$ is bounded on $I$ and $\sigma(x)=\mathcal O(|x|^q)$ as $x\to0$, then $\sigma\in\mathcal M_q(I)$.
\item\label{item:lemma:Mq:d} $\mathcal M_p(I)\cdot\mathcal M_q(I)\subset\mathcal M_{p+q}(I)$. In particular, since $\mathcal M_0(I)$ is the set of bounded functions on $I$, the product of a bounded function and an element of $\mathcal M_q(I)$ is in $\mathcal M_q(I)$.
\item\label{item:lemma:Mq:e} Let $\Lambda=\Z$ in \eqref{eq:Mh}, and $\sigma(x)=x^k\nu(x)$ with an integer $k\ge0$ and $\nu\in\mathcal M_q(\R)$. Then, for all $s\in\R$,
\[
\|\mathrm T_{\sigma,h}\eta\|_s\le Ch^t\|\eta\|_{s+t},\qquad t\in[k,k+q].
\]
\item\label{item:lemma:Mq:f} Let $\Lambda=\LambdaN$ in \eqref{eq:Mh}, and $\sigma\in\mathcal M_q([-\frac12,\frac12])$. Then, for all $s,r\in\R$, $t\in[0,q]$ and $\psi\in\dist$,
\[
\|\mathrm T_{\sigma,h}\eta\|_s\le Ch^t\|\eta\|_{s+t},\qquad
\Big|\sum_{n\in\LambdaN}\sigma(nh)\,\overline{\widehat\psi(n)}\,\widehat\eta(n)\Big|\le Ch^t\|\Fh\psi\|_{-r}\|\eta\|_{t+r} .
\]
\end{enumerate}
In \ref{item:lemma:Mq:e} and \ref{item:lemma:Mq:f}, $C$ is the constant of \eqref{eq:Mq} for $\nu$ and $\sigma$, respectively.
\end{lemma}
\begin{proof}
The proofs of \ref{item:lemma:Mq:a}--\ref{item:lemma:Mq:d} are elementary: \ref{item:lemma:Mq:a}, \ref{item:lemma:Mq:b} and \ref{item:lemma:Mq:d} follow by considering $|x|\le1$ and $|x|\ge1$ separately, and \ref{item:lemma:Mq:c} by considering a neighborhood of $0$ and its complement.

\proofstep{Proof of \ref{item:lemma:Mq:e} and \ref{item:lemma:Mq:f}.} Let $t$ be in the range of each item. In case \ref{item:lemma:Mq:e}, item \ref{item:lemma:Mq:b} for $\nu$, with $t-k\in[0,q]$, gives
\[
|\sigma(x)|=|x|^k\,|\nu(x)|\le C|x|^k\,|x|^{t-k}=C|x|^t\qquad\forall x\in\R .
\]
In case \ref{item:lemma:Mq:f}, item \ref{item:lemma:Mq:b} gives $|\sigma(x)|\le C|x|^t$ for $|x|\le\frac12$, and $|nh|\le\frac12$ for $n\in\LambdaN$. In both cases,
\[
|\sigma(nh)|\le Ch^t|n|^t\quad(0\ne n\in\Lambda),\qquad \sigma(0)=0\ \text{ if }t>0,\qquad |\sigma(0)|\le C\ \text{ if }t=0 .
\]
Hence, by \eqref{eq:Hs},
\[
\|\mathrm T_{\sigma,h}\eta\|_s^2=|\sigma(0)|^2|\widehat\eta(0)|^2+\sum_{0\ne n\in\Lambda}|n|^{2s}|\sigma(nh)|^2|\widehat\eta(n)|^2\le C^2h^{2t}\|\eta\|_{s+t}^2 .
\]
For the sum in \ref{item:lemma:Mq:f}, since $\mathrm T_{\sigma,h}\eta\in\Uh$, Parseval's identity and the duality \eqref{eq:duality} give
\[
\Big|\sum_{n\in\LambdaN}\sigma(nh)\,\overline{\widehat\psi(n)}\,\widehat\eta(n)\Big|=|(\Fh\psi,\mathrm T_{\sigma,h}\eta)|\le\|\Fh\psi\|_{-r}\|\mathrm T_{\sigma,h}\eta\|_r\le Ch^t\|\Fh\psi\|_{-r}\|\eta\|_{t+r} .\qedhere
\]
\end{proof}

\begin{lemma}[low order asymptotics of the averaging operators]\label{lemma:avg}
There exists $C$ independent of $h$ and $s$ such that for $\eta\in H^{s+t}$
\begin{subequations}
\begin{alignat}{6}
\|\eta-\Delta_h^\star\eta\|_s&\le Ch^t\|\eta\|_{s+t},&\quad&t\in[0,2],&\qquad
\|\eta-\Delta_h^\star\eta+\tfrac{25-24a}{72}h^2\DD^2\eta\|_s&\le Ch^t\|\eta\|_{s+t},&\quad&t\in[2,4],\label{eq:avgstar}\\
\|\eta-\Delta_h^c\eta\|_s&\le Ch^t\|\eta\|_{s+t},&&t\in[0,2],&
\|\eta-\Delta_h^c\eta+c\,h^2\DD^2\eta\|_s&\le Ch^t\|\eta\|_{s+t},&&t\in[2,4],\label{eq:avgb}
\end{alignat}
and
\begin{alignat}{6}
\|\tfrac12(\Delta_h^+-\Delta_h^-)\eta\|_s&\le Ch^t\|\eta\|_{s+t},&\quad&t\in[0,1],\notag\\
\|\tfrac12(\Delta_h^+-\Delta_h^-)\eta-(\tfrac56-a)h\DD\eta\|_s&\le Ch^t\|\eta\|_{s+t},&&t\in[1,3].\label{eq:avgpm}
\end{alignat}
The expansion of $\Delta_h^c$ continues with a term in $h^4$:
\begin{alignat}{6}
\|\eta-\Delta_h^c\eta+c\,h^2\DD^2\eta+\tfrac c{12}h^4\DD^4\eta\|_s&\le Ch^t\|\eta\|_{s+t},&&t\in[4,6].\label{eq:avgb4}
\end{alignat}
\end{subequations}
Consequently, for $\psi_h^\star=\frac12\psi_h^++\frac12\psi_h^-\in T_h^\star$ (with $\psi_h^\pm:=\Delta_h^\pm\psi_h$) and $\eta\in H^{t+1}$,
\begin{equation}\label{eq:pmdiff}
|\tfrac12(\psi_h^+-\psi_h^-,\eta)+(\tfrac56-a)h(\psi_h^\star,\DD\eta)|\le Ch^t\|\psi_h^\star\|_{-1}\|\eta\|_{t+1},\qquad t\in[1,3],
\end{equation}
and the same with $r_h^\star\in S_h^\star$, $\|r_h^\star\|_0$ and $\|\eta\|_t$.
\end{lemma}
\begin{proof}
All the operators are diagonal in Fourier space, and each estimate is of the form
\[
\|\mathrm T_{\sigma,h}\eta\|_s\le Ch^t\|\eta\|_{s+t}
\]
for an operator $\mathrm T_{\sigma,h}$ as in \eqref{eq:Mh}, with $\Lambda=\Z$ and a symbol $\sigma$. We compute the symbols and apply Lemma \ref{lemma:Mq}\ref{item:lemma:Mq:e}.

\proofstep{The symbols.} With $x=nh$, the symbols of $\Delta_h^\star$ and $\Delta_h^c$ are $g_a$ and $\sigma_c$, and that of $\frac12(\Delta_h^+-\Delta_h^-)$ is
\[
\tau_a(x):=\imath\big[(1-a)\sin\tfrac{5\pi x}3-a\sin\tfrac{\pi x}3\big].
\]
Their Taylor expansions at $x=0$ are
\begin{align*}
g_a(x)&=1-\tfrac{25-24a}{18}\pi^2x^2+\tfrac{625-624a}{1944}\pi^4x^4+\mathcal O(x^6),\\
\sigma_c(x)&=1-4c\pi^2x^2+\tfrac43c\pi^4x^4+\mathcal O(x^6),\\
\tau_a(x)&=\tfrac{5-6a}3\pi\imath x+\mathcal O(x^3).
\end{align*}

\proofstep{The estimates.} The symbols of the operators in \eqref{eq:avgstar}--\eqref{eq:avgb4} are the functions $\sigma(x)=x^k\nu(x)$ of the following table:
\begin{center}
\begin{tabular}{@{}llcc@{}}
\toprule
Estimate & $\sigma(x)$ & $k$ & $q$\\
\midrule
\eqref{eq:avgstar}, $t\in[0,2]$ & $1-g_a(x)$ & $0$ & $2$\\
\eqref{eq:avgstar}, $t\in[2,4]$ & $1-g_a(x)-\frac{25-24a}{18}\pi^2x^2$ & $2$ & $2$\\
\eqref{eq:avgb}, $t\in[0,2]$ & $1-\sigma_c(x)$ & $0$ & $2$\\
\eqref{eq:avgb}, $t\in[2,4]$ & $1-\sigma_c(x)-4c\pi^2x^2$ & $2$ & $2$\\
\eqref{eq:avgpm}, $t\in[0,1]$ & $\tau_a(x)$ & $0$ & $1$\\
\eqref{eq:avgpm}, $t\in[1,3]$ & $\tau_a(x)-\frac{5-6a}3\pi\imath x$ & $1$ & $2$\\
\eqref{eq:avgb4}, $t\in[4,6]$ & $1-\sigma_c(x)-4c\pi^2x^2+\frac43c\pi^4x^4$ & $4$ & $2$\\
\bottomrule
\end{tabular}
\end{center}
In each case $\nu\in\mathcal M_q(\R)$, by Lemma \ref{lemma:Mq}\ref{item:lemma:Mq:c}. On the one hand, $\nu(x)=\mathcal O(x^q)$ as $x\to0$, by the expansions above. On the other hand, $\nu$ is bounded: near $x=0$ by the same expansions, and for $|x|\ge1$ because $g_a$, $\sigma_c$ and $\tau_a$ are bounded and the polynomial subtracted from them has degree $k$. Then Lemma \ref{lemma:Mq}\ref{item:lemma:Mq:e} gives each estimate for $t\in[k,k+q]$, which is the range in the table. This proves \eqref{eq:avgstar}--\eqref{eq:avgb4}.

\proofstep{The estimate \eqref{eq:pmdiff}.} Since $(\EE\tau)^*=\EE{-\tau}$, the adjoint of $\Delta_h^\pm$ is $\Delta_h^\mp$ and that of $\Delta_h^\star$ is itself, so that for $\psi_h^\star=\Delta_h^\star\psi_h$
\begin{align*}
\tfrac12(\psi_h^+-\psi_h^-,\eta)+(\tfrac56-a)h(\psi_h^\star,\DD\eta)&=(\psi_h,g),\\
g&:=\big[(\tfrac56-a)h\DD\eta-\tfrac12(\Delta_h^+-\Delta_h^-)\eta\big]+(\tfrac56-a)h(\Delta_h^\star-\II)\DD\eta .
\end{align*}
We bound $g$ in $H^1$. We use \eqref{eq:avgpm} with $s=1$ for the bracket, and \eqref{eq:avgstar} with $s=1$ and $t-1\in[0,2]$ in place of $t$ for the last term:
\[
\|g\|_1\le Ch^t\|\eta\|_{t+1}+Ch\cdot h^{t-1}\|\DD\eta\|_t\le Ch^t\|\eta\|_{t+1}.
\]
Hence, by \eqref{eq:duality} and Lemma \ref{lemma:separation},
\[
|\tfrac12(\psi_h^+-\psi_h^-,\eta)+(\tfrac56-a)h(\psi_h^\star,\DD\eta)|\le\|\psi_h\|_{-1}\|g\|_1\le Ch^tC_a^{-1}\|\psi_h^\star\|_{-1}\|\eta\|_{t+1}.
\]
For $r_h^\star=\Delta_h^\star r_h\in S_h^\star$ and $\eta\in H^t$ the identity is the same, with $r_h$ in place of $\psi_h$ and the same $g$. We bound $g$ in $H^0$, with \eqref{eq:avgpm} and \eqref{eq:avgstar} for $s=0$:
\[
\|g\|_0\le Ch^t\|\eta\|_t+Ch\cdot h^{t-1}\|\DD\eta\|_{t-1}\le Ch^t\|\eta\|_t .
\]
Hence, by Lemma \ref{lemma:separation},
\[
|\tfrac12(r_h^+-r_h^-,\eta)+(\tfrac56-a)h(r_h^\star,\DD\eta)|\le\|r_h\|_0\|g\|_0\le Ch^tC_a^{-1}\|r_h^\star\|_0\|\eta\|_t .\qedhere
\]
\end{proof}

\begin{lemma}[quadrature on $S_h$]\label{lemma:quad}
There exists $C$ independent of $h$ such that, for all $f_h\in S_h$:
\begin{enumerate}[nosep,label=\textup{(\alph*)},ref=\textup{(\alph*)}]
\item\label{item:lemma:quad:a} Stability:
\[ 
2h\|f_h\|_0\le\|\bQh f_h\|_{-1}\le C\|f_h\|_0, \qquad 
|(\bQh f_h,\eta)|\le C\|f_h\|_0\|\eta\|_h\ \text{ for all }\eta\in H^1;
\]
\item\label{item:lemma:quad:b} Convergence: for $ \eta\in H^t$, $t>\frac12$,
\[ 
\|\Qh\eta-\eta\|_{-t}\le Ch^t\|\eta\|_t;
\]
\item\label{item:lemma:quad:c} Euler--Maclaurin: for $\eta\in H^t$, the midpoint rule satisfies
\begin{alignat*}{2}
|(\bQh f_h-f_h,\eta)|&\le Ch^t\|f_h\|_0\|\eta\|_t,&\qquad&t\in(\tfrac12,2],\\
|(\bQh f_h-f_h,\eta)+\tfrac1{24}h^2(f_h,\DD^2\eta)|&\le Ch^t\|f_h\|_0\|\eta\|_t,&&t\in[2,4],\\
|(\bQh f_h-f_h,\eta)+\tfrac1{24}h^2(f_h,\DD^2\eta)-\tfrac7{5760}h^4(f_h,\DD^4\eta)|&\le Ch^t\|f_h\|_0\|\eta\|_t,&&t\in[4,6], 
\intertext{and the corrected rule satisfies}
|(\bQh\Delta_h^{1/24}f_h-f_h,\eta)|&\le Ch^t\|f_h\|_0\|\eta\|_t,&&t\in(\tfrac12,4],\\
|(\bQh\Delta_h^{1/24}f_h-f_h,\eta)-\tfrac{17}{5760}h^4(f_h,\DD^4\eta)|&\le Ch^t\|f_h\|_0\|\eta\|_t,&&t\in[4,6].
\end{alignat*}
\end{enumerate}
\end{lemma}

\begin{proof}
We first write the quadrature in Fourier variables, and then prove \ref{item:lemma:quad:a}, \ref{item:lemma:quad:b} and \ref{item:lemma:quad:c}.

\proofstep{A Fourier identity.} For $f_h=\sumN if_i\chi_i\in S_h$ let
\[
\widehat{\bQh f_h}(n)=h\sumN if_i\,e_{-n}(t_i),\qquad n\in\Z,
\]
be the Fourier coefficients of $\bQh f_h$, the discrete Fourier transform of the coefficients of $f_h$: an $N$-periodic sequence which satisfies, by Parseval,
\begin{equation}\label{eq:quad:parseval}
\sum_{n\in\LambdaN}|\widehat{\bQh f_h}(n)|^2=h\sumN i|f_i|^2=\|f_h\|_0^2 .
\end{equation}
By \eqref{eq:aliasing:S}, the relation of Lemma \ref{lemma:bracketTS}\ref{item:lemma:bracketTS:a} extends to all $n\in\Z$ in the form
\begin{equation}\label{eq:quad:sinc}
\widehat f_h(n)=\widehat{\bQh f_h}(n)\,\sinc(\pi nh) .
\end{equation}

\proofstep{Proof of \ref{item:lemma:quad:a}, the pairing.} For $\eta\in H^1$, by the Cauchy--Schwarz inequality,
\[
|(\bQh f_h,\eta)|=\Big|h\sumN i\overline{f_i}\,\eta(t_i)\Big|\le\|f_h\|_0\Big(h\sumN i|\eta(t_i)|^2\Big)^{1/2},
\]
and \eqref{eq:hnorm} bounds the last factor by $\sqrt{2\pi}\,\|\eta\|_h$.

\proofstep{Proof of \ref{item:lemma:quad:a}, the norm.} The upper bound is the bound for the pairing with $\|\eta\|_h\le C\|\eta\|_1$ and the duality \eqref{eq:duality}. For the lower bound, since $|n|\le N/2$ for $n\in\LambdaN$,
\[
\|\bQh f_h\|_{-1}^2\ge\sum_{n\in\LambdaN}\max\{1,|n|\}^{-2}|\widehat{\bQh f_h}(n)|^2\ge\Big(\frac N2\Big)^{-2}\sum_{n\in\LambdaN}|\widehat{\bQh f_h}(n)|^2=4h^2\|f_h\|_0^2 .
\]

\proofstep{Proof of \ref{item:lemma:quad:b}.} Let $t>\frac12$. By the triangle inequality and the last two estimates of Lemma \ref{lemma:approx}, both with $s=-t<-\frac12$ (the third one with $0$ in place of $t$),
\[
\|\Qh\eta-\eta\|_{-t}\le\|\Qh\eta-\Eh\eta\|_{-t}+\|\Eh\eta-\eta\|_{-t}\le Ch^t\|\eta\|_t+Ch^t\|\eta\|_0\le Ch^t\|\eta\|_t .
\]

\proofstep{Proof of \ref{item:lemma:quad:c}: reduction to the central frequencies.} Let $\eta\in H^t$ with $t>\frac12$, and let $g_h\in S_h$ be $f_h$ or $\Delta_h^{1/24}f_h$. The operator $\Delta_h^{1/24}$ acts on the coefficients of $f_h$ through the circulant matrix $\Qm$, whose symbol is $\sigma_{1/24}(nh)=1-\frac16\sin^2(\pi nh)\in[\frac56,1]$, so that
\begin{equation}\label{eq:quad:corr}
\widehat{\bQh\Delta_h^{1/24}f_h}(n)=\big(1-\tfrac16\sin^2(\pi nh)\big)\,\widehat{\bQh f_h}(n),\qquad\text{and}\qquad\|g_h\|_0\le\|f_h\|_0
\end{equation}
by \eqref{eq:quad:parseval}. Since $\bQh g_h$ only sees the nodal values, $(\bQh g_h,\eta)=(\bQh g_h,\Th\eta)$, and $\Th\eta=\Fh\eta+(\Th-\Fh)\eta$. The pairing of $\bQh g_h$ with an element of $\Uh$ only involves the central coefficients, so by the Cauchy--Schwarz inequality, \eqref{eq:quad:parseval} and \eqref{eq:interp:err},
\[
|(\bQh g_h,\eta)-(\bQh g_h,\Fh\eta)|=|(\bQh g_h,(\Th-\Fh)\eta)|\le\|g_h\|_0\|(\Th-\Fh)\eta\|_0\le Ch^t\|f_h\|_0\|\eta\|_t .
\]
On the other hand, for $j=0,1,2$ and $t\ge2j$, the first estimate of Lemma \ref{lemma:approx} gives
\begin{align*}
h^{2j}|(f_h,\DD^{2j}\eta)-(f_h,\DD^{2j}\Fh\eta)|&\le h^{2j}\|f_h\|_0\|(\II-\Fh)\DD^{2j}\eta\|_0\\
&\le h^{2j}(2h)^{t-2j}\|f_h\|_0\|\DD^{2j}\eta\|_{t-2j}\le Ch^t\|f_h\|_0\|\eta\|_t .
\end{align*}
Therefore, in each of the five expressions of \ref{item:lemma:quad:c} we can replace $\eta$ by $\Fh\eta$ at the cost of $Ch^t\|f_h\|_0\|\eta\|_t$, provided that $t\ge2j$ for every term $h^{2j}(f_h,\DD^{2j}\eta)$ that appears. It remains to bound the expressions with $\Fh\eta$, which are sums over the central frequencies.

\proofstep{Proof of \ref{item:lemma:quad:c}: the midpoint rule.} By Parseval and \eqref{eq:quad:sinc}, with $y:=\pi nh$,
\begin{align*}
(\bQh f_h,\Fh\eta)&=\sum_{n\in\LambdaN}\overline{\widehat{\bQh f_h}(n)}\,\widehat\eta(n),\\
h^{2j}(f_h,\DD^{2j}\Fh\eta)&=\sum_{n\in\LambdaN}\overline{\widehat{\bQh f_h}(n)}\,\sinc(y)\,(-1)^j(2y)^{2j}\,\widehat\eta(n),
\end{align*}
so that the three expressions of the midpoint rule, with $\Fh\eta$ in place of $\eta$, are
\[
\sum_{n\in\LambdaN}\overline{\widehat{\bQh f_h}(n)}\,\widehat\eta(n)m_j(\pi nh),\qquad j=0,1,2,
\]
with
\[
m_0(y):=1-\sinc(y),\qquad
m_1(y):=1-\sinc(y)\big(1+\tfrac{y^2}6\big),\qquad
m_2(y):=1-\sinc(y)\big(1+\tfrac{y^2}6+\tfrac{7y^4}{360}\big).
\]
 From the Taylor expansion
\[
\sinc(y)=1-\tfrac{y^2}6+\tfrac{y^4}{120}+\mathcal O(y^6)
\]
one checks easily that 
\[
m_0(y)=\tfrac{y^2}6+\mathcal O(y^4),\qquad m_1(y)=\tfrac{7y^4}{360}+\mathcal O(y^6),\qquad m_2(y)=\mathcal O(y^6).
\]
For $n\in\LambdaN$ we have $|y|\le\frac\pi2$, where $m_j$ is bounded, so Lemma \ref{lemma:Mq}\ref{item:lemma:Mq:c} gives $m_j(\pi\,\cdot)\in\mathcal M_{2j+2}([-\frac12,\frac12])$. Hence, for $t\le2j+2$, Lemma \ref{lemma:Mq}\ref{item:lemma:Mq:f} with $r=0$ and $\psi=\bQh f_h$ gives
\[
\Big|\sum_{n\in\LambdaN}\overline{\widehat{\bQh f_h}(n)}\,\widehat\eta(n)m_j(\pi nh)\Big|\le Ch^t\|\Fh\bQh f_h\|_0\|\eta\|_t=Ch^t\|f_h\|_0\|\eta\|_t ,
\]
since $\|\Fh\bQh f_h\|_0=\|f_h\|_0$ by \eqref{eq:quad:parseval}. Together with the reduction step (which requires $t\ge2j$), this proves the three estimates, in the ranges $t\in(\frac12,2]$, $t\in[2,4]$ and $t\in[4,6]$, respectively.

\proofstep{Proof of \ref{item:lemma:quad:c}: the corrected rule.} By \eqref{eq:quad:corr}, and as for the midpoint rule, the two expressions of the corrected rule, with $\Fh\eta$ in place of $\eta$, are
\[
\sum_{n\in\LambdaN}\overline{\widehat{\bQh f_h}(n)}\,\widehat\eta(n)\widetilde m_j(\pi nh),\qquad j=0,1,
\]
with
\[
\widetilde m_0(y):=1-\tfrac16\sin^2y-\sinc(y),\qquad
\widetilde m_1(y):=1-\tfrac16\sin^2y-\sinc(y)\big(1+\tfrac{17y^4}{360}\big).
\]
From the Taylor expansion  
\[
\tfrac16\sin^2y=\tfrac{1}6y^2-\tfrac{1}{18}y^4+\mathcal O(y^6)
\] 
we get 
\[
\widetilde m_0(y)=\tfrac{17}{360}y^4+\mathcal O(y^6),
\quad  \widetilde m_1(y)=\mathcal O(y^6).
\] 
The sums are bounded exactly as before: by Lemma \ref{lemma:Mq}\ref{item:lemma:Mq:c},
\[
\widetilde m_0(\pi\,\cdot)\in\mathcal M_4([-\tfrac12,\tfrac12]),\qquad \widetilde m_1(\pi\,\cdot)\in\mathcal M_6([-\tfrac12,\tfrac12]),
\]
and Lemma \ref{lemma:Mq}\ref{item:lemma:Mq:f} with $r=0$ bounds them by $Ch^t\|f_h\|_0\|\eta\|_t$ for $t\le4$ and $t\le6$, respectively. Together with the reduction step (with $g_h=\Delta_h^{1/24}f_h$, and $t\ge4$ for the second estimate), this proves the two estimates in the ranges $t\in(\frac12,4]$ and $t\in[4,6]$.
\end{proof}

The coefficients of $\Delta_h^{1/24}\Dh f$ are its values at the nodes, the midpoints of the elements. Their trigonometric interpolant is a smooth function that reproduces the corrected rule, and it is used several times below.

\begin{lemma}[the corrected interpolant]\label{lemma:corrinterp}
For $f\in H^0$, let $f_h:=\Dh f$, with coefficient vector $\bs f_h$, and let
\[
g_h:=\Th\Delta_h^{1/24}\Dh f\in\Uh ,\qquad\text{that is,}\qquad g_h(t_i)=(\Qm\bs f_h)_i,\quad i=1,\ldots,N .
\]
Then
\begin{enumerate}[nosep,label=\textup{(\alph*)},ref=\textup{(\alph*)}]
\item\label{item:lemma:corrinterp:a} $\bQh\Delta_h^{1/24}\Dh f=\Qh g_h=\Eh g_h$.
\item\label{item:lemma:corrinterp:b} $\|g_h\|_t\le C\|f\|_t$ for every $t$, and, for $f\in H^t$,
\begin{equation}\label{eq:corrinterp:est}
\begin{alignedat}{2}
\|g_h-\Fh f\|_s&\le Ch^{t-s}\|f\|_t,&\qquad&0\le t-s\le4,\\
\|g_h-\Fh f-\tfrac{17}{5760}h^4\DD^4\Fh f\|_s&\le Ch^{t-s}\|f\|_t,&&0\le t-s\le6 .
\end{alignedat}
\end{equation}
\end{enumerate}
\end{lemma}

\begin{proof}
Item \ref{item:lemma:corrinterp:a} is a computation at the nodes. Item \ref{item:lemma:corrinterp:b} follows from the Fourier coefficients of $g_h$, which are those of $f$ multiplied by a symbol close to $1$.

\proofstep{Proof of \ref{item:lemma:corrinterp:a}.} The coefficients of $\Delta_h^{1/24}f_h$ in the basis $\{\chi_i\}$ are $(\Qm\bs f_h)_i$ (see \eqref{eq:StoT}), and they are its values at the nodes. Hence 
\[ 
\Qh g_h=h\sumN i(\Qm\bs f_h)_i\delta_i=\bQh\Delta_h^{1/24}f_h.
\] 
Since $g_h\in\Uh$, also $\Qh g_h=\Qh\Fh g_h=\Eh g_h$.

\proofstep{The Fourier coefficients of $g_h$.} The central coefficients of $\Dh f$ are $\widehat f(n)$, by \eqref{eq:DhEh}; $\Delta_h^{1/24}$ multiplies them by $\sigma_{1/24}(nh)$; and $\bQh$ multiplies them by $G(nh)$, by Lemma \ref{lemma:bracketTS}\ref{item:lemma:bracketTS:a}. Since $\Eh g_h$ and $g_h$ have the same central coefficients, \ref{item:lemma:corrinterp:a} gives
\[
\widehat g_h(n)=\sigma_{1/24}(nh)\,G(nh)\,\widehat f(n),\qquad n\in\LambdaN .
\]

\proofstep{The symbol.} Let
\[
\tau_0(x):=\sigma_{1/24}(x)\,G(x)-1,\qquad
\tau(x):=\tau_0(x)-\tfrac{17}{5760}(2\pi\imath x)^4 .
\]
The Taylor expansions
\[
\sigma_{1/24}(x)=1-\tfrac{\pi^2}6x^2+\tfrac{\pi^4}{18}x^4+\mathcal O(x^6),\qquad
G(x)=1+\tfrac{\pi^2}6x^2+\tfrac{7\pi^4}{360}x^4+\mathcal O(x^6),
\]
the second one from \eqref{eq:G:props}, give
\begin{equation}\label{eq:nodal:taylor}
\tau_0(x)=\tfrac{17}{5760}(2\pi\imath x)^4+\mathcal O(x^6),\qquad
\tau(x)=\mathcal O(x^6) .
\end{equation}
Both functions are bounded on $[-\frac12,\frac12]$, because $\sigma_{1/24}G$ is analytic in $(-1,1)$. Hence, by Lemma \ref{lemma:Mq}\ref{item:lemma:Mq:c},
\begin{equation}\label{eq:nodal:symbol}
\tau_0\in\mathcal M_4([-\tfrac12,\tfrac12]),\qquad
\tau\in\mathcal M_6([-\tfrac12,\tfrac12]) .
\end{equation}

\proofstep{Proof of \ref{item:lemma:corrinterp:b}: the bound of $g_h$.} By \eqref{eq:Deltab}, $\sigma_{1/24}(x)=1-\frac1{12}(1-\cos2\pi x)$. With \eqref{eq:G:props}, for $|x|\le\frac12$,
\begin{equation}\label{eq:symbol:bounds}
1\le G(x)\le\tfrac\pi2,\qquad \tfrac56\le\sigma_{1/24}(x)\le1 .
\end{equation}
Hence $|\widehat g_h(n)|\le\frac\pi2|\widehat f(n)|$ for $n\in\LambdaN$. Since $g_h\in\Uh$,
\[
\|g_h\|_t\le\tfrac\pi2\|\Fh f\|_t\le\tfrac\pi2\|f\|_t .
\]

\proofstep{Proof of \ref{item:lemma:corrinterp:b}: the two estimates.} By the Fourier coefficients of $g_h$, the two functions to be bounded are
\[
g_h-\Fh f=\mathrm T_{\tau_0,h}f,\qquad
g_h-\Fh f-\tfrac{17}{5760}h^4\DD^4\Fh f=\mathrm T_{\tau,h}f ,
\]
the operators \eqref{eq:Mh} with $\Lambda=\LambdaN$ and $\sigma=\tau_0,\tau$. By \eqref{eq:nodal:symbol}, Lemma \ref{lemma:Mq}\ref{item:lemma:Mq:f}, with $t-s$ in place of $t$, gives \eqref{eq:corrinterp:est}.
\end{proof}

The corrected rule also acts at the nodes. When the unknown is in $S_h$, the method returns the coefficients of $\Delta_h^{1/24}f_h$ as nodal values (Section \ref{sec:method:ops}). For $f_h=\Dh f$ these coefficients approximate $f(t_i)$ to order four, with an explicit term in $h^4$ whose constant, $\frac{17}{5760}$, is that of Lemma \ref{lemma:quad}\ref{item:lemma:quad:c}. The next lemma derives this from Lemma \ref{lemma:bracketTS} and the truncation argument of Lemma \ref{lemma:approx}. It is not needed for consistency: it is used in Section \ref{sec:conv:abstract} to read nodal values from the error expansion (Corollary \ref{cor:conv:transfer}), which is then applied in Sections \ref{sec:conv} and \ref{sec:helmholtz}.

\begin{lemma}[nodal values of the corrected projection]\label{lemma:nodal}
There exists $C$ independent of $h$ such that, for $f\in H^1$,
\[
\max_i|(\Dh f)(t_i)|+\max_i|(\Delta_h^{1/24}\Dh f)(t_i)|\le C\|f\|_1,
\]
for $f\in H^s$ with $\frac12<s<\frac92$,
\[
\max_i\big|(\Delta_h^{1/24}\Dh f)(t_i)-f(t_i)\big|\le Ch^{s-1/2}\|f\|_s ,
\]
and for $f\in H^s$ with $\frac92<s<\frac{13}2$,
\[
\max_i\big|(\Delta_h^{1/24}\Dh f)(t_i)-f(t_i)-\tfrac{17}{5760}h^4(\DD^4f)(t_i)\big|\le Ch^{s-1/2}\|f\|_s .
\]
\end{lemma}

\begin{proof}
We first write the nodal values in Fourier variables, and then prove the three bounds.

\proofstep{The nodal values in Fourier variables.} By \eqref{eq:DhEh}, the central Fourier coefficients of $\Dh f\in S_h$ are $\widehat f(n)$, $n\in\LambdaN$. The operator $\Delta_h^{1/24}$ of \eqref{eq:Deltab} maps $S_h$ into itself and is diagonal in Fourier space, with symbol $\sigma_{1/24}(nh)$, where
\[
\sigma_{1/24}(x)=1-\tfrac1{12}(1-\cos2\pi x) .
\]
Hence the central coefficients of $\Delta_h^{1/24}\Dh f\in S_h$ are $\sigma_{1/24}(nh)\widehat f(n)$. Lemma \ref{lemma:bracketTS}\ref{item:lemma:bracketTS:b} gives then the nodal values
\begin{align*}
(\Dh f)(t_i)&=\sum_{n\in\LambdaN}G(nh)\,\widehat f(n)\,e_n(t_i),\\
(\Delta_h^{1/24}\Dh f)(t_i)&=\sum_{n\in\LambdaN}\sigma_{1/24}(nh)\,G(nh)\,\widehat f(n)\,e_n(t_i).
\end{align*}

\proofstep{The first bound.} For $n\in\LambdaN$ we have $|nh|\le\frac12$, and \eqref{eq:symbol:bounds} (in the proof of Lemma \ref{lemma:corrinterp}) applies. Therefore each of the two nodal values is bounded by $\frac\pi2\sum_{n\in\Z}|\widehat f(n)|$. By the Cauchy--Schwarz inequality,
\[
\sum_{n\in\Z}|\widehat f(n)|\le|\widehat f(0)|+\Big(\sum_{n\ne0}|n|^{-2}\Big)^{1/2}\Big(\sum_{n\ne0}|n|^2|\widehat f(n)|^2\Big)^{1/2}\le C\|f\|_1 ,
\]
and hence
\[
\max_i|(\Dh f)(t_i)|+\max_i|(\Delta_h^{1/24}\Dh f)(t_i)|\le\pi\sum_{n\in\Z}|\widehat f(n)|\le C\|f\|_1 .
\]

\proofstep{Two auxiliary bounds.} The other two bounds of the lemma split the error into the frequencies in $\LambdaN$ and those outside. We bound each part with the following estimates, valid for $f\in H^s$ and $p\ge0$:
\begin{alignat}{2}
\sum_{0\ne n\in\LambdaN}|n|^p|\widehat f(n)|&\le CN^{p-s+1/2}\|f\|_s,&\qquad&\text{if }p>s-\tfrac12,\label{eq:nodal:in}\\
\sum_{n\notin\LambdaN}|n|^p|\widehat f(n)|&\le CN^{p-s+1/2}\|f\|_s,&&\text{if }p<s-\tfrac12 .\label{eq:nodal:out}
\end{alignat}
Both follow from the Cauchy--Schwarz inequality: for a set $\Lambda\subset\Z\setminus\{0\}$,
\[
\sum_{n\in\Lambda}|n|^p|\widehat f(n)|\le\Big(\sum_{n\in\Lambda}|n|^{2(p-s)}\Big)^{1/2}\Big(\sum_{n\in\Lambda}|n|^{2s}|\widehat f(n)|^2\Big)^{1/2}\le\Big(\sum_{n\in\Lambda}|n|^{2(p-s)}\Big)^{1/2}\|f\|_s .
\]
For $\Lambda=\LambdaN\setminus\{0\}$, the elements satisfy $1\le|n|\le\frac N2$, and the exponent satisfies $2(p-s)>-1$. For $\Lambda=\Z\setminus\LambdaN$, they satisfy $|n|\ge\frac N2$, and the exponent satisfies $2(p-s)<-1$. In both cases
\[
\sum_{n\in\Lambda}|n|^{2(p-s)}\le CN^{2(p-s)+1} .
\]

\proofstep{The second bound.} Let $\frac12<s<\frac92$. By \eqref{eq:nodal:out} with $p=0$, the Fourier series $f(t_i)=\sum_{n\in\Z}\widehat f(n)e_n(t_i)$ converges absolutely. We split it into the frequencies in $\LambdaN$ and those outside:
\[
(\Delta_h^{1/24}\Dh f)(t_i)-f(t_i)=\sum_{n\in\LambdaN}\tau_0(nh)\,\widehat f(n)\,e_n(t_i)-\sum_{n\notin\LambdaN}\widehat f(n)\,e_n(t_i) ,
\]
with $\tau_0$ as in the proof of Lemma \ref{lemma:corrinterp}. The term $n=0$ of the first sum vanishes. We use \eqref{eq:nodal:symbol} and Lemma \ref{lemma:Mq}\ref{item:lemma:Mq:b}, $|\tau_0(x)|\le Cx^4$ for $|x|\le\frac12$, then \eqref{eq:nodal:in} with $p=4$, which requires $s<\frac92$, and \eqref{eq:nodal:out} with $p=0$, which requires $s>\frac12$:
\begin{align*}
\big|(\Delta_h^{1/24}\Dh f)(t_i)-f(t_i)\big|
&\le Ch^4\sum_{0\ne n\in\LambdaN}|n|^4|\widehat f(n)|+\sum_{n\notin\LambdaN}|\widehat f(n)|\\
&\le C\big(h^4N^{9/2-s}+N^{1/2-s}\big)\|f\|_s\\
&=Ch^{s-1/2}\|f\|_s ,
\end{align*}
since $h=1/N$.

\proofstep{The third bound.} Let $\frac92<s<\frac{13}2$. The operator $\DD^4$ has the symbol $(2\pi\imath n)^4$, so by \eqref{eq:nodal:out} with $p=4$, the series $(\DD^4f)(t_i)=\sum_{n\in\Z}(2\pi\imath n)^4\widehat f(n)e_n(t_i)$ converges absolutely. We write
\[
\varepsilon_i:=(\Delta_h^{1/24}\Dh f)(t_i)-f(t_i)-\tfrac{17}{5760}h^4(\DD^4f)(t_i) .
\]
With the same splitting as before, and $\tau$ as in the proof of Lemma \ref{lemma:corrinterp},
\[
\varepsilon_i=\sum_{n\in\LambdaN}\tau(nh)\,\widehat f(n)\,e_n(t_i)-\sum_{n\notin\LambdaN}\big(1+\tfrac{17}{5760}(2\pi\imath nh)^4\big)\widehat f(n)\,e_n(t_i) .
\]
We use \eqref{eq:nodal:symbol} and Lemma \ref{lemma:Mq}\ref{item:lemma:Mq:b}, $|\tau(x)|\le Cx^6$ for $|x|\le\frac12$, then \eqref{eq:nodal:in} with $p=6$, which requires $s<\frac{13}2$, and \eqref{eq:nodal:out} with $p=0$ and with $p=4$, which requires $s>\frac92$:
\begin{align*}
|\varepsilon_i|
&\le Ch^6\sum_{0\ne n\in\LambdaN}|n|^6|\widehat f(n)|+\sum_{n\notin\LambdaN}\big(1+Ch^4|n|^4\big)|\widehat f(n)|\\
&\le C\big(h^6N^{13/2-s}+N^{1/2-s}+h^4N^{9/2-s}\big)\|f\|_s\\
&=Ch^{s-1/2}\|f\|_s .
\end{align*}
\end{proof}

When the test function is in $S_h^\star$, the method applies the corrected rule to it: the test function $r_h^\star$ is replaced by $\bQh^\star\Delta_h^{1/24}r_h^\star\in T_h^\star$ (forms \eqref{eq:formC} and \eqref{eq:formD}). The next lemma collects what is needed about this element.

\begin{lemma}[quadrature of the test functions in $S_h^\star$]\label{lemma:quadstar}
Let $r_h^\star=\Delta_h^\star r_h\in S_h^\star$, $\psi_h:=\bQh\Delta_h^{1/24}r_h\in T_h$ and $\psi_h^\pm:=\Delta_h^\pm\psi_h$, so that
\[
\psi_h^\star:=\bQh^\star\Delta_h^{1/24}r_h^\star=\Delta_h^\star\psi_h=\tfrac12\psi_h^++\tfrac12\psi_h^- .
\]
There exist $c,C>0$ independent of $h$ such that:
\begin{enumerate}[nosep,label=\textup{(\alph*)},ref=\textup{(\alph*)}]
\item\label{item:lemma:quadstar:a} Stability:
\[
ch\|r_h^\star\|_0\le\|\psi_h^\star\|_{-1}\le C\|r_h^\star\|_0,\qquad
|(\psi_h^\star,\eta)|\le C\|r_h^\star\|_0\|\eta\|_h\ \text{ for all }\eta\in H^1;
\]
\item\label{item:lemma:quadstar:b} Euler--Maclaurin: for $\eta\in H^t$,
\begin{alignat*}{2}
|(\psi_h^\star-r_h^\star,\eta)|&\le Ch^t\|r_h^\star\|_0\|\eta\|_t,&\qquad&t\in(\tfrac12,4],\\
|(\psi_h^\star-r_h^\star,\eta)-\tfrac{17}{5760}h^4(r_h^\star,\DD^4\eta)|&\le Ch^t\|r_h^\star\|_0\|\eta\|_t,&&t\in[4,6];
\end{alignat*}
\item\label{item:lemma:quadstar:c} The analogue of \eqref{eq:pmdiff}:
\begin{alignat*}{2}
|\tfrac12(\psi_h^+-\psi_h^-,w)|&\le Ch\|r_h^\star\|_0\|w\|_1,&\qquad&w\in H^1,\\
|\tfrac12(\psi_h^+-\psi_h^-,w)+(\tfrac56-a)h(\psi_h^\star,\DD w)|&\le Ch^t\|r_h^\star\|_0\|w\|_t,&&w\in H^t,\ t\in[2,3].
\end{alignat*}
\end{enumerate}
\end{lemma}

\begin{proof}
Everything is reduced to Lemma \ref{lemma:quad} through one identity.

\proofstep{The identity behind all items.} For $r_h^\star=\Delta_h^\star r_h\in S_h^\star$ and $w$ continuous at the observation nodes, since $\bQh^\star\chi_i^\star=h\delta_i^\star=h\Delta_h^\star\delta_i$, since $\Delta_h^{1/24}$ acts on $S_h$ and on $S_h^\star$ through the coefficients, and since $\Delta_h^\star$ is self-adjoint,
\begin{equation}\label{eq:quad:star}
\begin{gathered}
\bQh^\star\Delta_h^{1/24}r_h^\star=\Delta_h^\star\bQh\Delta_h^{1/24}r_h,\\
(\bQh^\star\Delta_h^{1/24}r_h^\star,w)=(\bQh\Delta_h^{1/24}r_h,\Delta_h^\star w),\qquad
(r_h^\star,w)=(r_h,\Delta_h^\star w).
\end{gathered}
\end{equation}

\proofstep{Proof of \ref{item:lemma:quadstar:a}, the pairing.} By \eqref{eq:quad:star} and Lemma \ref{lemma:quad}\ref{item:lemma:quad:a},
\[
|(\psi_h^\star,\eta)|=|(\bQh\Delta_h^{1/24}r_h,\Delta_h^\star\eta)|\le C\|\Delta_h^{1/24}r_h\|_0\|\Delta_h^\star\eta\|_h\le C\|r_h^\star\|_0\|\eta\|_h ,
\]
since the symbols of $\Delta_h^{1/24}$ and $\Delta_h^\star$ are bounded by $1$ and $\|r_h\|_0\le C_a^{-1}\|r_h^\star\|_0$ (Lemma \ref{lemma:separation}).

\proofstep{Proof of \ref{item:lemma:quadstar:a}, the norm.} We use Lemma \ref{lemma:separation} for $\psi_h^\star=\Delta_h^\star\psi_h$, Lemma \ref{lemma:quad}\ref{item:lemma:quad:a} for $\psi_h=\bQh\Delta_h^{1/24}r_h$, and $\frac56\|r_h\|_0\le\|\Delta_h^{1/24}r_h\|_0\le\|r_h\|_0$ (the symbol of $\Delta_h^{1/24}$ lies in $[\frac56,1]$):
\begin{align*}
\|\psi_h^\star\|_{-1}&\ge C_a\|\psi_h\|_{-1}\ge2C_ah\|\Delta_h^{1/24}r_h\|_0\ge\tfrac53C_ah\|r_h\|_0\ge\tfrac53C_ah\|r_h^\star\|_0,\\
\|\psi_h^\star\|_{-1}&\le\|\psi_h\|_{-1}\le C\|\Delta_h^{1/24}r_h\|_0\le CC_a^{-1}\|r_h^\star\|_0 .
\end{align*}

\proofstep{Proof of \ref{item:lemma:quadstar:b}.} By \eqref{eq:quad:star}, and since $\Delta_h^\star$ commutes with $\DD$,
\[
(\psi_h^\star-r_h^\star,\eta)=(\bQh\Delta_h^{1/24}r_h-r_h,\Delta_h^\star\eta),\qquad (r_h^\star,\DD^4\eta)=(r_h,\DD^4\Delta_h^\star\eta).
\]
These are the expressions of the corrected rule in Lemma \ref{lemma:quad}\ref{item:lemma:quad:c}, with $r_h$ in place of $f_h$ and $\Delta_h^\star\eta$ in place of $\eta$. Hence they are bounded by $Ch^t\|r_h\|_0\|\Delta_h^\star\eta\|_t$. Finally, $\|\Delta_h^\star\eta\|_t\le\|\eta\|_t$, because the symbol of $\Delta_h^\star$ is bounded by $1$, and $\|r_h\|_0\le C_a^{-1}\|r_h^\star\|_0$ by Lemma \ref{lemma:separation}.

\proofstep{Proof of \ref{item:lemma:quadstar:c}.} Since $(\EE\tau)^*=\EE{-\tau}$, the adjoint of $\Delta_h^\pm$ is $\Delta_h^\mp$ and $\Delta_h^\star$ is self-adjoint; hence, as in the proof of \eqref{eq:pmdiff},
\begin{align*}
\tfrac12(\psi_h^+-\psi_h^-,w)&=-(\psi_h,g_1),\\
\tfrac12(\psi_h^+-\psi_h^-,w)+(\tfrac56-a)h(\psi_h^\star,\DD w)&=(\psi_h,g_2),
\end{align*}
with
\[
g_1:=\tfrac12(\Delta_h^+-\Delta_h^-)w,\qquad
g_2:=\big[(\tfrac56-a)h\DD w-\tfrac12(\Delta_h^+-\Delta_h^-)w\big]+(\tfrac56-a)h(\Delta_h^\star-\II)\DD w .
\]
Now $\psi_h=\bQh f_h$ with $f_h:=\Delta_h^{1/24}r_h$, and $\|f_h\|_0\le\|r_h\|_0\le C_a^{-1}\|r_h^\star\|_0$ (the symbol of $\Delta_h^{1/24}$ lies in $[\frac56,1]$, and Lemma \ref{lemma:separation}). By Lemma \ref{lemma:quad}\ref{item:lemma:quad:a},
\[
|(\psi_h,g)|\le C\|r_h^\star\|_0\big(\|g\|_0+h\|g\|_1\big),\qquad g=g_1,g_2 .
\]
For $g_1$, Lemma \ref{lemma:avg} (the estimate for $\frac12(\Delta_h^+-\Delta_h^-)$ with $t\in[0,1]$) with $(s,t)=(0,1)$ and $(1,0)$ gives
\[
\|g_1\|_0+h\|g_1\|_1\le Ch\|w\|_1+Ch\|w\|_1 .
\]
For $g_2$ and $t\in[2,3]$, \eqref{eq:avgpm} with $(s,t)$ and $(1,t-1)$, and the estimate for $\II-\Delta_h^\star$ in \eqref{eq:avgstar} with $(s,t)=(0,t-1)$ and $(1,t-2)$ applied to $\DD w$, give
\begin{align*}
\|g_2\|_0&\le Ch^t\|w\|_t+Ch\cdot h^{t-1}\|\DD w\|_{t-1}\le Ch^t\|w\|_t,\\
h\|g_2\|_1&\le Ch\cdot h^{t-1}\|w\|_t+Ch^2\cdot h^{t-2}\|\DD w\|_{t-1}\le Ch^t\|w\|_t .
\end{align*}
Inserting the bounds for $g_1$ and $g_2$ in the estimate of $|(\psi_h,g)|$ gives the two estimates of \ref{item:lemma:quadstar:c}.
\end{proof}

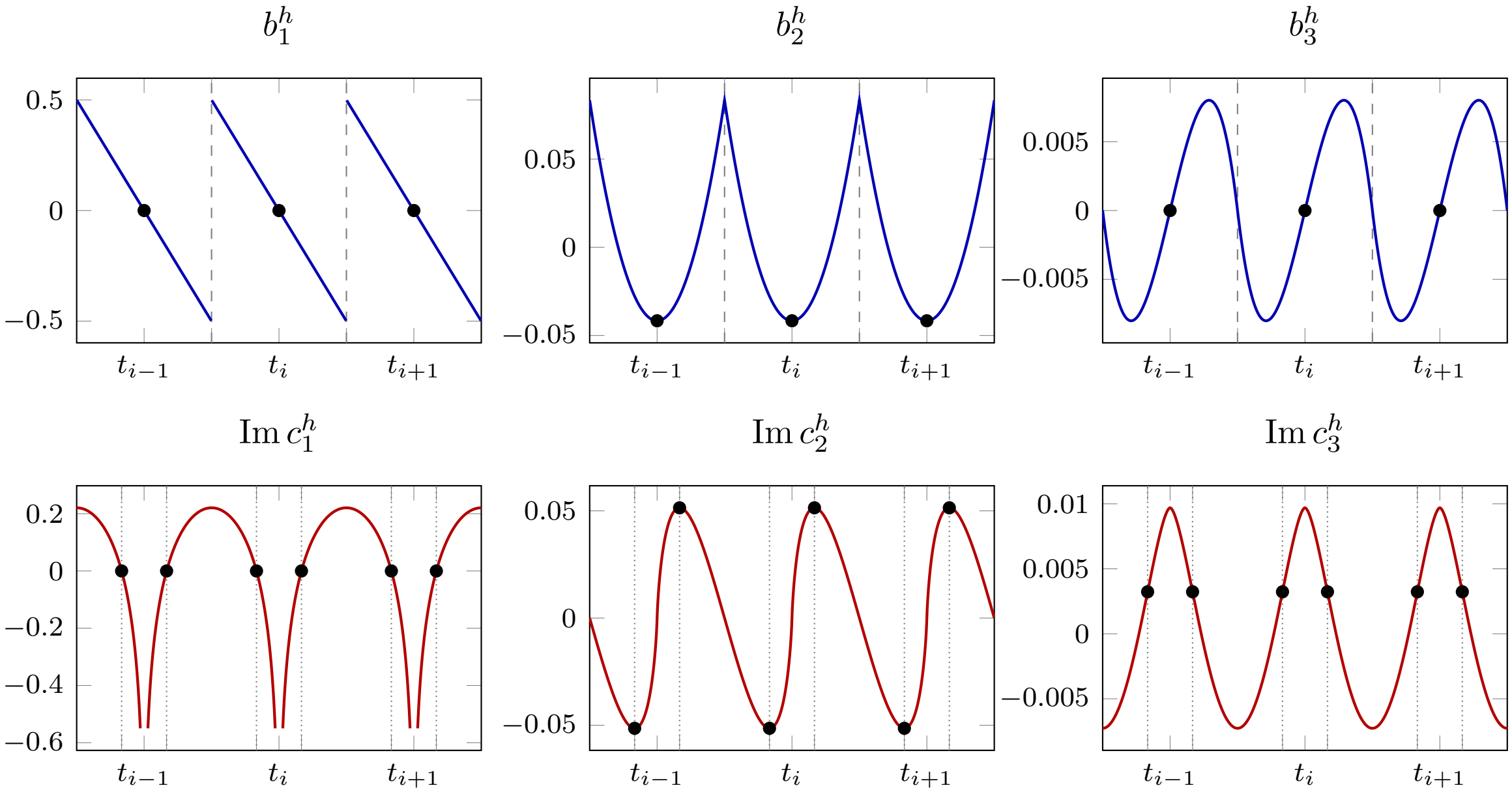
\begin{figure}[t]
\centering
\begin{tikzpicture}
\begin{groupplot}[
  group style={group size=3 by 2, horizontal sep=1.1cm, vertical sep=1.45cm},
  width=0.36\textwidth, height=0.27\textwidth,
  xmin=-1.5, xmax=1.5, xtick={-1,0,1}, xticklabels={$t_{i-1}$,$t_i$,$t_{i+1}$},
  unbounded coords=jump, tick label style={font=\scriptsize}, title style={font=\small},
  every axis plot/.append style={thick},
  scaled y ticks=false, yticklabel style={/pgf/number format/fixed, /pgf/number format/precision=3},
]
\pgfplotsset{bpts/.style={extra x ticks={-0.5,0.5}, extra x tick labels={}, extra x tick style={grid=major, grid style={dashed,gray}}}}
\pgfplotsset{obs/.style={extra x ticks={-1.1667,-0.8333,-0.1667,0.1667,0.8333,1.1667}, extra x tick labels={}, extra x tick style={grid=major, grid style={densely dotted,gray}}}}
\nextgroupplot[title={$b_1^h$}, bpts]
\addplot[blue!70!black] table[x=x,y=b1]{fig_trains.dat};
\addplot[only marks, mark=*, mark size=1.5pt] coordinates {(-1,0) (0,0) (1,0)};
\nextgroupplot[title={$b_2^h$}, bpts]
\addplot[blue!70!black] table[x=x,y=b2]{fig_trains.dat};
\addplot[only marks, mark=*, mark size=1.5pt] coordinates {(-1,-0.0416667) (0,-0.0416667) (1,-0.0416667)};
\nextgroupplot[title={$b_3^h$}, bpts]
\addplot[blue!70!black] table[x=x,y=b3]{fig_trains.dat};
\addplot[only marks, mark=*, mark size=1.5pt] coordinates {(-1,0) (0,0) (1,0)};
\nextgroupplot[title={$\mathrm{Im}\,c_1^h$}, obs]
\addplot[red!70!black] table[x=x,y=c1]{fig_trains.dat};
\addplot[only marks, mark=*, mark size=1.5pt] coordinates {(-1.1667,0) (-0.8333,0) (-0.1667,0) (0.1667,0) (0.8333,0) (1.1667,0)};
\nextgroupplot[title={$\mathrm{Im}\,c_2^h$}, obs]
\addplot[red!70!black] table[x=x,y=c2]{fig_trains.dat};
\addplot[only marks, mark=*, mark size=1.5pt] coordinates {(-1.1667,-0.0514175) (-0.8333,0.0514175) (-0.1667,-0.0514175) (0.1667,0.0514175) (0.8333,-0.0514175) (1.1667,0.0514175)};
\nextgroupplot[title={$\mathrm{Im}\,c_3^h$}, obs]
\addplot[red!70!black] table[x=x,y=c3]{fig_trains.dat};
\addplot[only marks, mark=*, mark size=1.5pt] coordinates {(-1.1667,0.00323068) (-0.8333,0.00323068) (-0.1667,0.00323068) (0.1667,0.00323068) (0.8333,0.00323068) (1.1667,0.00323068)};
\end{groupplot}
\end{tikzpicture}
\caption[The Bernoulli trains]{The Bernoulli trains for $\ell=1,2,3$ over three periods. Top: $b_\ell^h$, with breakpoints at $\{t_i\pm\frac h2\}$ (dashed); the dots are the nodal values $b_\ell^h(t_i)=\underline B_\ell(\frac12)$, that is, $0$, $-\frac1{24}$ and $0$. Bottom: $\mathrm{Im}\,c_\ell^h$ (the trains $c_\ell^h$ are imaginary valued); the dots are the values at the observation nodes $\{t_i\pm\frac h6\}=\{t_i\pm\frac56h\}$ (dotted), that is, $\ulC_\ell(\pm\frac16)$. For $\ell=1$ they vanish, by \eqref{eq:loghash}.}
\label{fig:trains}
\end{figure}

\paragraph{Bernoulli trains.} For $\ell\ge1$ let
\[
\underline B_\ell:=(-1)^{\ell+1}\sum_{n\ne0}(2\pi\imath n)^{-\ell}e_n .
\]
These are rescaled Bernoulli functions, real valued: in terms of the Bernoulli polynomials, $\underline B_\ell=(-1)^\ell B_\ell(\cdot-\lfloor\cdot\rfloor)/\ell!$. They satisfy
\[
\DD\underline B_\ell=-\underline B_{\ell-1}\quad(\ell\ge2),\qquad \DD\underline B_1=\delta_0-1,
\]
and
\begin{equation}\label{eq:Bern}
\underline B_2(\tfrac12)=-\tfrac1{24},\qquad\underline B_4(\tfrac12)=\tfrac7{5760},\qquad\underline B_{2\ell+1}(\tfrac12)=0 .
\end{equation}
Their Hilbert transforms $\ulC_\ell:=\HH\underline B_\ell=(-1)^{\ell+1}\sum_{n\ne0}\mathrm{sign}(n)(2\pi\imath n)^{-\ell}e_n$ are imaginary valued and satisfy $\ulC_\ell(-t)=(-1)^{\ell+1}\ulC_\ell(t)$. The first one is the periodic logarithm,
\begin{equation}\label{eq:loghash}
\ulC_1=\log_\#:=-\frac1{2\pi\imath}\log\big(4\sin^2\pi\,\cdot\,\big),\qquad \ulC_1(\pm\tfrac16)=0 .
\end{equation}
The \emph{Bernoulli trains} are the $h$-periodic functions
\[
b_\ell^h:=\underline B_\ell\big(\tfrac\cdot h+\tfrac12\big)=(-1)^{\ell+1}\sum_{k\ne0}\frac{(-1)^k}{(2\pi\imath k)^\ell}e_{kN},\qquad
c_\ell^h:=\ulC_\ell\big(\tfrac\cdot h\big)=\EE{h/2}\HH b_\ell^h,\qquad
\widetilde c_\ell^h:=\ulC_\ell\big(\tfrac\cdot h+\tfrac12\big).
\]
Being $h$-periodic with zero mean, they only have Fourier coefficients at the frequencies $kN$, $k\ne0$. We write $\bs b_\ell^h$, $\bs c_\ell^h$, $\widetilde{\bs c}_\ell^h$ for the corresponding multiplication operators. The first three trains are plotted in Figure \ref{fig:trains}. Two facts matter. First, $b_\ell^h$ is smooth near the nodes (its breakpoints are at $t_i\pm\frac h2$) and $b_\ell^h(t_i)=\underline B_\ell(\frac12)$, so that
\begin{equation}\label{eq:Qb}
\{\psi_h,\bs b_\ell^hw\}=\underline B_\ell(\tfrac12)\,\{\psi_h,w\}\qquad\forall\psi_h\in T_h .
\end{equation}
Together with \eqref{eq:Bern}, this is the origin of the weight $\frac1{24}$ in $\Qm$. Second, $c_\ell^h$ takes at the observation nodes $t_i\pm\frac h6$, $t_i\pm\frac56h$ the values $\ulC_\ell(\pm\frac16)$, so that for $\psi_h^\star=\frac12\psi_h^++\frac12\psi_h^-\in T_h^\star$
\begin{equation}\label{eq:bracketc}
\{\psi_h^\star,\bs c_\ell^h f\}=\big(\tfrac12\psi_h^++(-1)^{\ell+1}\tfrac12\psi_h^-,\ulC_\ell(\tfrac16)f\big)\quad(\ell\ge2),\qquad \{\psi_h^\star,\bs c_1^h f\}=0 .
\end{equation}
The last identity is the origin of the observation nodes. For the shifted trains and $r_h^\star\in S_h^\star$, since $\EE{h/2}\DD r_h^\star\in T_h^\star$ has positive and negative parts $\EE{h/2}\DD r_h^\pm$, the same computation gives
\begin{equation}\label{eq:bracketctilde}
\{\DD r_h^\star,\widetilde{\bs c}_\ell^h f\}=-\big(\tfrac12r_h^++(-1)^{\ell+1}\tfrac12r_h^-,\ulC_\ell(\tfrac16)\DD f\big)\quad(\ell\ge2),\qquad\{\DD r_h^\star,\widetilde{\bs c}_1^h f\}=0 .
\end{equation}

\begin{theorem}[expansion of the approximation operators]\label{th:expDh}
Let $m\ge1$ and, for $\AA\in\mathcal E(-1)$ with coefficients $(a_n)$ as in \eqref{eq:logclass},
\begin{equation}\label{eq:LA}
\LA\ell:=\sum_{n=1}^\ell(-1)^n\binom{\ell-1}{\ell-n}\bs a_n\DD^{\ell-n}\in\DO(\ell-1),\qquad \ell\ge1 .
\end{equation}
There exists $C$ independent of $h$ and $\eta$ such that:
\begin{enumerate}[nosep,label=\textup{(\alph*)},ref=\textup{(\alph*)}]
\item\label{item:th:expDh:a} Expansion of $\Dh$:
\[
\Dh\eta=\Fh\eta+\sum_{\ell=1}^mh^\ell\,\bs b_\ell^h\DD^\ell\Fh\eta+\mathcal R_h^m\eta,\qquad
\|\mathcal R_h^m\eta\|_h\le Ch^{m+1}\|\eta\|_{m+1};
\]
\item\label{item:th:expDh:b} Expansion of $\Eh$ after a logarithmic operator: for $\AA\in\mathcal E(-1)$,
\[
\AA\Eh\eta=\AA\Fh\eta-\sum_{\ell=1}^mh^\ell\,\bs c_\ell^h\LA\ell\Fh\eta-\mathcal S^h_{m,\AA}\eta,\qquad
\|\mathcal S^h_{m,\AA}\eta\|_h\le Ch^{m+1}\|\eta\|_m;
\]
\item\label{item:th:expDh:c} Expansion of $\DD\Dh$ after a logarithmic operator: for $\AA\in\mathcal E(-1)$,
\[
\AA\DD\Dh\eta=\AA\DD\Fh\eta-\sum_{\ell=1}^mh^\ell\,\widetilde{\bs c}_\ell^h\LA\ell\DD\Fh\eta-\mathcal S'^h_{m,\AA}\eta,\qquad
\|\mathcal S'^h_{m,\AA}\eta\|_h\le Ch^{m+1}\|\eta\|_{m+1}.
\]
\end{enumerate}
\end{theorem}
Theorem \ref{th:expDh} is not new, but its pieces are scattered. Item \ref{item:th:expDh:a} is proved in \cite[Proposition~2.16]{Dominguez:2000} for splines of any degree (here of degree $0$), and stated without proof in \cite[Proposition~1]{DoSa:2001}. Items \ref{item:th:expDh:b} and \ref{item:th:expDh:c} are, up to the normalization of the expandable operators and of the Bernoulli functions, \cite[Proposition~16 and the proof of Theorem~7]{CeDoSa:2002}, with the deltas at the nodes for \ref{item:th:expDh:b} and at the breakpoints for \ref{item:th:expDh:c}; there they are deduced from the analogue of \ref{item:th:expDh:a} for splines of higher degree. These references bound the remainders in $H^0$ (in $H^s$ in \cite{Dominguez:2000}), whereas the forms of the method need them in $\|\cdot\|_h$, and with the coefficients in the normalization used here. For these reasons a self-contained proof, directly in Fourier variables, is given in Appendix \ref{app:expDh}. In \cite{CeDoSa:2002} the link between the two projections is the identity
\[
\DD_{-1}\Eh\eta=\EE{-h/2}\Dh\EE{h/2}\DD_{-1}\eta+(\DD_{-1}\xi_h)\JJ\eta
\]
of \cite[(27)]{CeDoSa:2002}, with $\xi_h$ the Dirac comb \eqref{eq:comb}. The proof in Appendix \ref{app:expDh} uses its differentiated form $\EE{h/2}\Eh\EE{-h/2}\DD\eta=\DD\Dh\eta$ (Lemma \ref{lemma:app:shift}).

With this notation, the operator in the error expansions of the logarithmic forms (Theorems \ref{th:cons:log:T}--\ref{th:cons:log:S} below) is
\begin{equation}\label{eq:PA}
\PA:=(\tfrac56-a)\,\ulC_2(\tfrac16)\,\DD\LA2-\ulC_3(\tfrac16)\,\LA3\in\DO(2),
\end{equation}
which only involves $a_1,a_2,a_3$. For $\AA=\VV$ the leading coefficient is the constant $a_1\equiv\frac\imath2$ (Proposition \ref{prop:classes}), and $a_2=0$. Indeed, the coefficient of the logarithmic part of the kernel, $\kappa_1(t,\tau)$ in \eqref{eq:logkernel}, is $-\frac1{2\pi}J_0(k|\mathbf x(t)-\mathbf x(\tau)|)$, a smooth function of $|\mathbf x(t)-\mathbf x(\tau)|^2$. Hence $\kappa_1(t,\tau)-\kappa_1(t,t)=\mathcal O((t-\tau)^2)$, so that $\partial_\tau\kappa_1(t,t)=0$, and $a_2=0$ by \eqref{eq:logkernel:a12}. By \eqref{eq:LA},
\[
\LA2=-\bs a_1\DD+\bs a_2,\qquad \LA3=-\bs a_1\DD^2+2\bs a_2\DD-\bs a_3 .
\]
With $a_1$ constant and $a_2=0$, \eqref{eq:PA} reduces to
\[
\mathrm P_\VV=\big(\ulC_3(\tfrac16)-(\tfrac56-a)\,\ulC_2(\tfrac16)\big)\,a_1\DD^2+\ulC_3(\tfrac16)\,\bs a_3 .
\]
The coefficient of $\DD^2$ vanishes for one value of the mixing parameter,
\begin{equation}\label{eq:astar}
a^*:=\tfrac56-\frac{\ulC_3(\frac16)}{\ulC_2(\frac16)}=\tfrac56-\frac{\zeta(3)}{6\pi\,\mathrm{Cl}_2(\pi/3)}=0.7705\ldots\in(\tfrac12,1],
\end{equation}
since $\ulC_2(\frac16)=\imath\,\mathrm{Cl}_2(\pi/3)/(2\pi^2)$ and $\ulC_3(\frac16)=\imath\,\zeta(3)/(12\pi^3)$, where $\mathrm{Cl}_2$ is the Clausen function. For $a=a^*$, $\mathrm P_\VV$ is the multiplication by $\ulC_3(\frac16)a_3$, and $a_3$ is proportional to $k^2$, since the coefficient of the logarithm in the kernel of $\VV$ is $\kappa_1=-\frac1{2\pi}+\frac{k^2}{8\pi}|\mathbf x'(t)|^2(t-\tau)^2+\mathcal O((t-\tau)^3)$. The term in $h^3$ does not disappear for $k>0$, but its coefficient $\VV^{-1}\mathrm P_\VV\eta$ is as smooth as $\VV^{-1}\eta$, and in the experiments the error of the single layer equation, as a function of $a$, has a minimum that moves to $a^*$ as $k\to0$. For the Laplace equation, $a_3=0$, so that $\mathrm P_\VV=0$ for $a=a^*$. Then the single layer equation is expected to be of order five, since the consistency expansion of the logarithmic form has no term in $h^4$ either (Proposition \ref{prop:conv:log}). The experiments of Section \ref{sec:num} confirm it, although the Laplace equation, with its augmented system, is not covered by the analysis. 

\paragraph{Euler--Maclaurin for $\Dh$.} Theorem \ref{th:expDh}, \eqref{eq:Qb} and \eqref{eq:Bern} give, for $f\in\Uh$ and $\psi_h\in T_h$,
\begin{equation}\label{eq:EMDh}
\{\psi_h,\Dh f\}=(\psi_h,f)-\tfrac1{24}h^2(\psi_h,\DD^2f)+\tfrac7{5760}h^4(\psi_h,\DD^4f)+\{\psi_h,\mathcal R_h^4f\},
\end{equation}
with
\[
|\{\psi_h,\mathcal R_h^4f\}|\le Ch^{-1}\|\psi_h\|_{-1}\|\mathcal R_h^4f\|_h\le Ch^4\|\psi_h\|_{-1}\|f\|_5 .
\]
The first bound follows from the Cauchy--Schwarz inequality, \eqref{eq:hnorm}, and Lemma \ref{lemma:quad}\ref{item:lemma:quad:a} applied to $f_h:=h^{-1}\sumN i\psi_i\chi_i$, for which $\bQh f_h=\psi_h$. The second one is the bound of the remainder in Theorem \ref{th:expDh}\ref{item:th:expDh:a}.
There are no odd powers of $h$ in \eqref{eq:EMDh}, because $\underline B_{2\ell+1}(\frac12)=0$. The term in $h^2$ is the one of the midpoint rule, $\underline B_2(\frac12)=-\frac1{24}$.

\subsection{Why the consistency error is of order three}\label{sec:cons:cancel}

We explain which term of the consistency expansion each ingredient of deltaBEM removes. This is the reason for the parameters $\frac16$, $b$ and $\frac1{24}$ of Section \ref{sec:method}. The mixing parameter $a$, on the other hand, is not fixed by consistency. The computation is done for the logarithmic forms with test functions in $T_h^\star$ (the matrix $\mathrm V_h$), and the other forms are discussed at the end. Remainders are ignored here. Section \ref{sec:cons:proofs} bounds them.

The starting point is Theorem \ref{th:expDh}. Up to higher order terms,
\[
(\psi_h^\star,\AA\eta)-\{\psi_h^\star,\AA\Eh\eta\}\approx\sum_{\ell\ge1}h^\ell\,\{\psi_h^\star,\bs c_\ell^h\LA\ell\eta\},
\]
an expansion in all the powers of $h$, whose coefficients are the trains $c_\ell^h$ evaluated at the observation nodes. The end result is \eqref{eq:consAexp}:
\[
(\psi_h^\star,\AA\eta)-\{\psi_h^\star,\AA\Eh\eta\}=-h^3(\psi_h^\star,\PA\eta)+\mathcal O(h^5).
\]
The first two paragraphs below explain why there are no terms in $h$ and $h^2$. The term $\ell=1$ vanishes, and the term $\ell=2$ is in fact of order $h^3$. The term $\ell=3$ is $h^3(\psi_h^\star,\ulC_3(\frac16)\LA3\eta)$ by \eqref{eq:bracketc}. It gives the second part of $\PA$ in \eqref{eq:PA}. The third and fourth paragraphs do the same for the identity and for the quadrature, and the fifth one covers the other forms.

\paragraph{The observation nodes $t_i\pm\frac h6$ remove the term in $h$.} The first term of the expansion of $(\psi_h^\star,\AA\eta)-\{\psi_h^\star,\AA\Eh\eta\}$ is
\[
h\,\{\psi_h^\star,\bs c_1^h\LA1\eta\}=h\,\ulC_1(\tfrac16)\,\{\psi_h^\star,\LA1\eta\},
\]
because $c_1^h$ takes the same value at the four observation nodes ($\ulC_1$ is even and $1$-periodic). This term vanishes, since $\ulC_1(\pm\frac16)=-\frac1{2\pi\imath}\log(4\sin^2\frac\pi6)=0$. This is the only reason for $\frac16$: it is the zero of the periodic logarithm, as already observed in \cite{SlBu:1992,SaSl:1992,SaSc:1993,CeDoSa:2002}. Without it, the consistency error would only be of order one.

\paragraph{The symmetric averaging pushes the term in $h^2$ to order three.} By \eqref{eq:bracketc} with $\ell=2$, the term in $h^2$ is
\[
h^2\,\{\psi_h^\star,\bs c_2^h\LA2\eta\}=h^2\big(\tfrac12\psi_h^+-\tfrac12\psi_h^-,\ \ulC_2(\tfrac16)\LA2\eta\big),
\]
and by \eqref{eq:pmdiff} the difference $\frac12\psi_h^+-\frac12\psi_h^-$ acts like $-(\frac56-a)h\DD$ on the other argument. The sign comes from the adjoint, $(\Delta_h^\pm)^*=\Delta_h^\mp$. The term is therefore of order $h^3$. It contributes $(\frac56-a)\,\ulC_2(\frac16)\,\DD\LA2$ to $\PA$, and together with the term $\ell=3$ the term in $h^3$ is
\[
-h^3(\psi_h^\star,\PA\eta),\qquad \PA=(\tfrac56-a)\,\ulC_2(\tfrac16)\,\DD\LA2-\ulC_3(\tfrac16)\,\LA3 .
\]
This contribution disappears for $a=\frac56$. The term coming from $\LA3$ does not depend on $a$, so no choice of $a$ removes the term in $h^3$ for all the operators of the class. The restriction $a>\frac12$, rather than $a<\frac12$, comes from stability, not from consistency (Remark \ref{rem:stab:a}).

\paragraph{The mass matrix $\mathrm M_b$ makes the identity of order four.} We want
\[ 
\{\psi_h,\Delta_h^b\Dh\eta\}=(\psi_h^\star,\eta)+\mathcal O(h^r),\qquad (\psi_h^\star,\eta)=(\psi_h,\Delta_h^\star\eta),
\]
with $r$ as large as possible. The second equality is exact. The terms in $h^2$ of the two sides are
\[
\underbrace{\big(b-\tfrac1{24}\big)h^2\DD^2}_{\Delta_h^b\ \eqref{eq:avgb},\ \ \Dh\ \eqref{eq:EMDh}}
\qquad\text{and}\qquad
\underbrace{\tfrac{25-24a}{72}\,h^2\DD^2}_{\Delta_h^\star\ \eqref{eq:avgstar}},
\]
since $\Delta_h^b$ contributes $+b\,h^2\DD^2$ and $\Dh$ contributes $\underline B_2(\frac12)h^2\DD^2=-\frac1{24}h^2\DD^2$. They coincide exactly when
\[
b-\tfrac1{24}=\tfrac{25-24a}{72},\qquad\text{i.e.,}\qquad b=\tfrac{7-6a}{18}.
\]
For $a=\frac23$, $\mathrm M_b$ is the averaged evaluation of $f_h$ itself.
The odd terms vanish by symmetry, so the error is $\mathcal O(h^4)$.

\paragraph{The matrix $\Qm$ (the weight $\frac1{24}$) makes the midpoint rule of order four.} The operator $\bQh$ is the midpoint rule, whose term in $h^2$ is $\underline B_2(\frac12)h^2\DD^2=-\frac1{24}h^2\DD^2$. Composing with $\Delta_h^{1/24}$ adds $+\frac1{24}h^2\DD^2$, and the rule becomes of order four with no new evaluation points.

\paragraph{The other combinations.} These four mechanisms cover all the forms of the method. With test functions in $S_h^\star$, the forms \eqref{eq:formC} and \eqref{eq:formD} reduce to the previous ones through the quadrature of the test function (Lemma \ref{lemma:quadstar}). The form \eqref{eq:formE} is evaluated on $\DD r_h^\star$, whose shift $\EE{h/2}\DD r_h^\star$ lies in $T_h^\star$. The same computation with the shifted trains $\widetilde c_\ell^h$, \eqref{eq:bracketctilde}, removes the term in $h$ and pushes the term in $h^2$ to order three. The hypersingular form, $\{\DD r_h^\star,\VV_p\DD f_h\}$, is of this kind. The identity tested with $S_h^\star$ gives $\mathrm M_b$ by the same computation as above when the unknown is in $T_h$. When the unknown is in $S_h$, it uses the mass matrix and the quadrature matrix at the same time, $h\mathrm M_b\Qm$ (Proposition \ref{prop:cons:idSS}; see \eqref{eq:idrules}).

The parameters $\frac16$, $b$ and $\frac1{24}$ are not tuned to the Helmholtz kernel: they depend only on the structure $\AA\eqexp\sum\bs a_n\HH\DD_{-n}$ of the class $\mathcal E(-1)$, which is why the same four matrices serve all the formulations of Table \ref{tab:bie}, and the same construction would serve any other boundary integral equation with operators in this class.

\subsection{Consistency results}\label{sec:cons:results}

In the statements below $C$ denotes a constant independent of $h$, which depends on $a$, $\AA$ and $t$. All the estimates hold for every element of the corresponding test space. All the proofs are collected in Section \ref{sec:cons:proofs}. The operator in the error expansions of the logarithmic forms is the differential operator of order two \eqref{eq:PA},
\[
\PA=(\tfrac56-a)\,\ulC_2(\tfrac16)\,\DD\LA2-\ulC_3(\tfrac16)\,\LA3\in\DO(2).
\]
Its coefficients are smooth, and they are determined by the mixing parameter and by the first three coefficients $a_1,a_2,a_3$ of the expansion \eqref{eq:logclass} of $\AA$.

Table \ref{tab:cons:map} is the index of this section: for each kind of term of the formulations, the pair of spaces in which it is discretized, its discrete form, and the result that proves its consistency and gives the first terms of its error expansion. There is no identity on $T_h^\star\times T_h$ (Dirac deltas on both sides), because it does not appear in any formulation. The section ends with bounds for all the forms (Proposition \ref{prop:cons:bound}), uniform for those with a quadrature on at least one side. The stability of each form is in Table \ref{tab:stab:map}.

\begin{table}[t]
\centering
\footnotesize
\begin{tabular}{@{}l@{\ \ }l@{\ \ }l@{\ \ }l@{\ \ }c@{}}
\toprule
Term & Test $\times$ trial & Form & Consistency & Expansion\\
\midrule
$\AA\in\mathcal E(-1)$ & $T_h^\star\times T_h$ & \eqref{eq:formA} & Th.~\ref{th:cons:log:T}, \eqref{eq:consA} & $h^3$\\
$\AA\in\mathcal E(-1)$ & $T_h^\star\times S_h$ & \eqref{eq:formB} & Th.~\ref{th:cons:log:T}, \eqref{eq:consB} & $h^3,h^4$\\
$\AA\in\mathcal E(-1)$ & $S_h^\star\times T_h$ & \eqref{eq:formC} & Th.~\ref{th:cons:log:S}, \eqref{eq:consC} & $h^3,h^4$\\
$\AA\in\mathcal E(-1)$ & $S_h^\star\times S_h$ & \eqref{eq:formD} & Th.~\ref{th:cons:log:S}, \eqref{eq:consD} & $h^3,h^4$\\
$\DD\AA\DD$ & $S_h^\star\times S_h$ & \eqref{eq:formE} & Th.~\ref{th:cons:log:S}, \eqref{eq:consE} & $h^3$\\
$\WW=-\DD\VV_p\DD+\VV_r$ & $S_h^\star\times S_h$ & \eqref{eq:omegah} & the two previous rows & $h^3$\\
\midrule
Identity & $T_h^\star\times S_h$ & \eqref{eq:fakeform:TS} & Th.~\ref{th:cons:id}, \eqref{eq:consIdT} & $h^4$\\
Identity & $S_h^\star\times T_h$ & \eqref{eq:fakeform:ST} & Th.~\ref{th:cons:id}, \eqref{eq:consIdS} & $h^4$\\
Identity & $S_h^\star\times S_h$ & \eqref{eq:pairingSS} & Prop.~\ref{prop:cons:idSS} & $h^4$\\
\midrule
$\bs\vartheta\cdot$identity & $S_h^\star\times S_h$ & \eqref{eq:pairingSS:mu} & Prop.~\ref{prop:cons:idSS:mu} & $h^4$\\
$\bs\vartheta\cdot$identity & $S_h^\star\times T_h$ & \eqref{eq:pairingST:mu} & Prop.~\ref{prop:cons:idST:mu} & $h^4$\\
$\AA\bs\vartheta$ (rule (ii)) & all & \eqref{eq:forms} for $\AA\bs\vartheta$ & Remark \ref{rem:cons:mu} & as for $\AA$\\
$\bs\vartheta\AA$ & --- & not used & Remark \ref{rem:cons:mu} & ---\\
$\bs\vartheta\cdot$(Dirichlet-type identity) & $S_h^\star\times T_h$ & \eqref{eq:formC:mu} & Cor.~\ref{cor:cons:log:mu} & $h^3,h^4$\\
\quad tested with the Neumann rule (rule (iv)) & $S_h^\star\times S_h$ & \eqref{eq:formD:mu} & Cor.~\ref{cor:cons:log:mu} & $h^3,h^4$\\
\bottomrule
\end{tabular}
\caption[Map of the consistency results]{Map of the consistency results of Section \ref{sec:cons:results}. For each term, the spaces in which it is discretized (test $\times$ trial), its discrete form, the result that proves its consistency, and the powers of $h$ for which the error expansion is explicit. Rules (ii) and (iv) are those of Section \ref{sec:method:eqs}.}
\label{tab:cons:map}
\end{table}

\begin{theorem}[logarithmic forms, $T_h^\star$ test]\label{th:cons:log:T}
Let $\AA\in\mathcal E(-1)$. For $t\in[0,3]$ and $\eta\in H^t$,
\begin{subequations}
\begin{alignat}{6}
|(\psi_h^\star,\AA\eta)-\{\psi_h^\star,\AA\Eh\eta\}|&\le Ch^t\|\psi_h^\star\|_{-1}\|\eta\|_t,\label{eq:consA}\\
|(\psi_h^\star,\AA\eta)-\{\psi_h^\star,\AA\bQh\Delta_h^{1/24}\Dh\eta\}|&\le Ch^t\|\psi_h^\star\|_{-1}\|\eta\|_t .\label{eq:consB}
\end{alignat}
Moreover, the first terms of the error expansion are explicit:
\begin{alignat}{6}
|(\psi_h^\star,\AA\eta)-\{\psi_h^\star,\AA\Eh\eta\}+h^3(\psi_h^\star,\PA\eta)|&\le Ch^t\|\psi_h^\star\|_{-1}\|\eta\|_t,&\qquad&t\in[3,5],\label{eq:consAexp}\\
|(\psi_h^\star,\AA\eta)-\{\psi_h^\star,\AA\bQh\Delta_h^{1/24}\Dh\eta\}+h^3(\psi_h^\star,\PA\eta)|&\le Ch^t\|\psi_h^\star\|_{-1}\|\eta\|_t,&&t\in[3,4].\label{eq:consBexp}
\end{alignat}
The expansion of the second form continues with a term in $h^4$. For $t\in[4,5]$,
\begin{equation}
|(\psi_h^\star,\AA\eta)-\{\psi_h^\star,\AA\bQh\Delta_h^{1/24}\Dh\eta\}+h^3(\psi_h^\star,\PA\eta)+\tfrac{17}{5760}h^4(\psi_h^\star,\AA\DD^4\eta)|\le Ch^t\|\psi_h^\star\|_{-1}\|\eta\|_t .\label{eq:consBexp4}
\end{equation}
\end{subequations}
\end{theorem}

\begin{theorem}[logarithmic forms, $S_h^\star$ test]\label{th:cons:log:S}
Let $\AA\in\mathcal E(-1)$. For $t\in[0,3]$,
\begin{subequations}
\begin{alignat}{6}
|(r_h^\star,\AA\eta)-\{\bQh^\star\Delta_h^{1/24}r_h^\star,\AA\Eh\eta\}|&\le Ch^t\|r_h^\star\|_0\|\eta\|_{t-1},&\qquad&\eta\in H^{t-1},\label{eq:consC}\\
|(r_h^\star,\AA\eta)-\{\bQh^\star\Delta_h^{1/24}r_h^\star,\AA\bQh\Delta_h^{1/24}\Dh\eta\}|&\le Ch^t\|r_h^\star\|_0\|\eta\|_t,&&\eta\in H^t,\label{eq:consD}\\
|(\DD r_h^\star,\AA\DD\eta)-\{\DD r_h^\star,\AA\DD\Dh\eta\}|&\le Ch^t\|r_h^\star\|_0\|\eta\|_{t+1},&&\eta\in H^{t+1},\label{eq:consE}
\end{alignat}
and the error expansions are
\begin{alignat}{6}
|(r_h^\star,\AA\eta)-\{\bQh^\star\Delta_h^{1/24}r_h^\star,\AA\Eh\eta\}+h^3(r_h^\star,\PA\eta)|&\le Ch^t\|r_h^\star\|_0\|\eta\|_{t-1},&\qquad&t\in[3,4],\label{eq:consCexp}\\
|(r_h^\star,\AA\eta)-\{\bQh^\star\Delta_h^{1/24}r_h^\star,\AA\bQh\Delta_h^{1/24}\Dh\eta\}+h^3(r_h^\star,\PA\eta)|&\le Ch^t\|r_h^\star\|_0\|\eta\|_t,&&t\in[3,4],\label{eq:consDexp}\\
|(\DD r_h^\star,\AA\DD\eta)-\{\DD r_h^\star,\AA\DD\Dh\eta\}-h^3(r_h^\star,\DD\PA\DD\eta)|&\le Ch^t\|r_h^\star\|_0\|\eta\|_{t+1},&&t\in[3,5].\label{eq:consEexp}
\end{alignat}
For $t\in[4,5]$ the expansions \eqref{eq:consCexp} and \eqref{eq:consDexp} continue with a term in $h^4$:
\begin{multline}
\big|(r_h^\star,\AA\eta)-\{\bQh^\star\Delta_h^{1/24}r_h^\star,\AA\Eh\eta\}+h^3(r_h^\star,\PA\eta)+\tfrac{17}{5760}h^4(r_h^\star,\DD^4\AA\eta)\big|\\
\le Ch^t\|r_h^\star\|_0\|\eta\|_{t-1},\label{eq:consCexp4}
\end{multline}
\begin{multline}
\big|(r_h^\star,\AA\eta)-\{\bQh^\star\Delta_h^{1/24}r_h^\star,\AA\bQh\Delta_h^{1/24}\Dh\eta\}+h^3(r_h^\star,\PA\eta)\\
+\tfrac{17}{5760}h^4\big(r_h^\star,(\DD^4\AA+\AA\DD^4)\eta\big)\big|\le Ch^t\|r_h^\star\|_0\|\eta\|_t.\label{eq:consDexp4}
\end{multline}
\end{subequations}
\end{theorem}

\begin{theorem}[fake inner products]\label{th:cons:id}
Let $b=\frac{7-6a}{18}$. For $t\in[0,4]$,
\begin{subequations}
\begin{alignat}{6}
|\{\psi_h,\Delta_h^b\Dh\eta\}-(\psi_h^\star,\eta)|&\le Ch^t\|\psi_h^\star\|_{-1}\|\eta\|_{t+1},&\qquad&\eta\in H^{t+1},\label{eq:consIdT}\\
|\{r_h,\Delta_h^b\Eh\eta\}-(r_h^\star,\eta)|&\le Ch^t\|r_h^\star\|_{0}\|\eta\|_{t},&&\eta\in H^{t}.\label{eq:consIdS}
\end{alignat}
The first term of the expansion is of order four. Let
\[
d_2:=\frac{13-30a}{4860}.
\]
Then, for $t\in[4,6]$,
\begin{alignat}{6}
|\{\psi_h,\Delta_h^b\Dh\eta\}-(\psi_h^\star,\eta)+d_2h^4(\psi_h^\star,\DD^4\eta)|&\le Ch^t\|\psi_h^\star\|_{-1}\|\eta\|_{t+1},\label{eq:consIdTexp}\\
|\{r_h,\Delta_h^b\Eh\eta\}-(r_h^\star,\eta)+d_2h^4(r_h^\star,\DD^4\eta)|&\le Ch^t\|r_h^\star\|_{0}\|\eta\|_{t}.\label{eq:consIdSexp}
\end{alignat}
\end{subequations}
\end{theorem}

The identity on $S_h^\star\times S_h$ appears in the combined formulations \fm{BW-N} and \fm{BM-N}. It is discretized by the pairing \eqref{eq:pairingSS}, which is consistent as well.

\begin{proposition}[identity on $S_h^\star\times S_h$]\label{prop:cons:idSS}
Let $b=\frac{7-6a}{18}$. For $t\in[0,4]$ and $f\in H^t$,
\[
|(r_h^\star,f)-(r_h^\star,\Dh f)_h|\le Ch^t\|r_h^\star\|_0\|f\|_t ,
\]
and for $t\in[4,6]$
\[
\big|(r_h^\star,f)-(r_h^\star,\Dh f)_h+\big(\tfrac{17}{5760}-d_2\big)h^4(r_h^\star,\DD^4f)\big|\le Ch^t\|r_h^\star\|_0\|f\|_t ,
\]
with $d_2$ as in Theorem \ref{th:cons:id}.
\end{proposition}
The identity with a variable coefficient, rule \eqref{eq:idmu}, corresponds to the pairing
\begin{equation}\label{eq:pairingSS:mu}
(r_h^\star,f_h)_{\vartheta,h}:=\{r_h,\Delta_h^b\,\bs\vartheta\,\bQh\Delta_h^{1/24}f_h\}=\bs r_h^*\,h\mathrm M_b\Dg{\vartheta}\Qm\bs f_h,\qquad\vartheta\in\Dcal,
\end{equation}
where $\bs\vartheta\bQh\Delta_h^{1/24}f_h\in T_h$ because $\bs\vartheta\delta_j=\vartheta(t_j)\delta_j$. For $\vartheta\equiv1$ it is \eqref{eq:pairingSS}. It is consistent with the same orders.

\begin{proposition}[identity with a variable coefficient on $S_h^\star\times S_h$]\label{prop:cons:idSS:mu}
Let $b=\frac{7-6a}{18}$ and $\vartheta\in\Dcal$. For $t\in[0,4]$ and $f\in H^t$,
\[
|(r_h^\star,\vartheta f)-(r_h^\star,\Dh f)_{\vartheta,h}|\le Ch^t\|r_h^\star\|_0\|f\|_t ,
\]
and for $t\in[4,6]$
\[
\big|(r_h^\star,\vartheta f)-(r_h^\star,\Dh f)_{\vartheta,h}+h^4(r_h^\star,\mathrm P_\vartheta f)\big|\le Ch^t\|r_h^\star\|_0\|f\|_t ,\qquad
\mathrm P_\vartheta f:=\tfrac{17}{5760}\,\vartheta\,\DD^4f-d_2\,\DD^4(\vartheta f),
\]
with $d_2$ as in Theorem \ref{th:cons:id}. The constant $C$ depends on $\vartheta$ through a finite number of its derivatives.
\end{proposition}
For $\vartheta\equiv1$ it is Proposition \ref{prop:cons:idSS}, since $\mathrm P_1=(\tfrac{17}{5760}-d_2)\DD^4$.

The identity on $S_h^\star\times T_h$ with a coefficient is the term $(r_h^\star,\vartheta\eta)$ with a Neumann-type unknown $\eta$. Its discrete form is
\begin{equation}\label{eq:pairingST:mu}
\{r_h,\Delta_h^b\bs\vartheta\eta_h\}=\bs r_h^*\mathrm M_b\Dg{\vartheta}\bs\eta_h,\qquad\eta_h=\Eh\eta,
\end{equation}
with no quadrature, because the unknown already consists of Dirac deltas (Section \ref{sec:method:eqs}). For $\vartheta\equiv1$ it is the form $\{r_h,\Delta_h^b\Eh\eta\}$ of Theorem \ref{th:cons:id}, and the next proposition reduces to \eqref{eq:consIdS} and \eqref{eq:consIdSexp}.

\begin{proposition}[identity with a variable coefficient on $S_h^\star\times T_h$]\label{prop:cons:idST:mu}
Let $b=\frac{7-6a}{18}$ and $\vartheta\in\Dcal$. For $\eta\in H^t$,
\begin{alignat*}{2}
|\{r_h,\Delta_h^b\bs\vartheta\Eh\eta\}-(r_h^\star,\vartheta\eta)|&\le Ch^t\|r_h^\star\|_0\|\eta\|_t,&\qquad&t\in[0,4],\\
|\{r_h,\Delta_h^b\bs\vartheta\Eh\eta\}-(r_h^\star,\vartheta\eta)+d_2h^4(r_h^\star,\DD^4(\vartheta\eta))|&\le Ch^t\|r_h^\star\|_0\|\eta\|_t,&&t\in[4,6],
\end{alignat*}
with $d_2$ as in Theorem \ref{th:cons:id}. The constant $C$ depends on $\vartheta$ through a finite number of its derivatives.
\end{proposition}

\begin{remark}[a coefficient on a logarithmic operator]\label{rem:cons:mu}
For $\AA\in\mathcal E(-1)$, the operators $\bs\vartheta\AA$ and $\AA\bs\vartheta$ are again in $\mathcal E(-1)$: their kernels are $\vartheta(t)A(t,\tau)$ and $A(t,\tau)\vartheta(\tau)$, which are of the form \eqref{eq:logkernel} with $\kappa_1$, $\kappa_2$ multiplied by $\vartheta(t)$ or $\vartheta(\tau)$. Hence Theorems \ref{th:cons:log:T} and \ref{th:cons:log:S} apply to both as they stand. The method, however, treats the two sides differently.
\begin{enumerate}[nosep,label=\textup{(\alph*)}]
\item \emph{A coefficient on the right, $\AA\bs\vartheta$,} is rule (ii) of Section \ref{sec:method:eqs}: the unknown is multiplied by the coefficient, and the discrete form is the one of Theorems \ref{th:cons:log:T} and \ref{th:cons:log:S} for the operator $\AA\bs\vartheta$.
\item \emph{A coefficient on the left, $\bs\vartheta\AA$, is never discretized as such in deltaBEM.} It could be: the coefficient would be evaluated where the kernel is, at the $2N$ observation nodes, which is the variant $(\alpha\mathrm A)_h$ of Section \ref{sec:num} (there $\vartheta=\alpha$). But this requires the two matrices $\mathrm A_h^\pm$ before mixing, either stored or recomputed, whereas rule (iv) only uses the assembled matrices of Section \ref{sec:method:nutshell} and diagonal matrices at the nodes. In the formulations of this text a coefficient on the left only appears in front of a whole Dirichlet-type identity, which is then tested with the Neumann rule: this is rule (iv), and the next lemma and Corollary \ref{cor:cons:log:mu} cover it.
\end{enumerate}
\end{remark}

\paragraph{A coefficient on a Dirichlet-type identity.} In \fm{BM-D}, \fm{BM-N} and \fm{BM-R} a coefficient multiplies a whole Dirichlet-type identity, which is then tested with the rule \eqref{eq:testN}. Rule (iv) of Section \ref{sec:method:eqs} computes this product without new evaluations of the kernels: the vector of averaged evaluations of the identity is read as an element of $S_h$, as the data in \eqref{eq:dataproj}, and the identity with a coefficient \eqref{eq:idmu} is applied to it. In the forms, this amounts to replacing the test element $\bQh^\star\Delta_h^{1/24}r_h^\star$ of \eqref{eq:formC} and \eqref{eq:formD} by another element of $T_h^\star$.

Let $b=\frac{7-6a}{18}$, $\vartheta\in\Dcal$ and $r_h^\star=\Delta_h^\star r_h\in S_h^\star$, with coefficient vector $\bs r_h$. Let $s_{\vartheta,h}\in S_h$ be the element with coefficient vector $\mathrm M_b^{-1}\Qm\Dg{\overline\vartheta}\mathrm M_b\bs r_h$, and
\begin{equation}\label{eq:teststar:mu}
\psi_{\vartheta,h}^\star:=\Delta_h^\star\bQh s_{\vartheta,h}\in T_h^\star .
\end{equation}
For $\vartheta\equiv1$, $s_{\vartheta,h}=\Delta_h^{1/24}r_h$ and $\psi_{\vartheta,h}^\star=\bQh^\star\Delta_h^{1/24}r_h^\star$ is the test element of Lemma \ref{lemma:quadstar}. For $\eta\in H^t$, $t>\frac12$, $\widetilde\eta_h\in S_h$ denotes its projection \eqref{eq:dataproj}, with coefficient vector $\mathrm M_b^{-1}\avg{\eta}$.

\begin{lemma}[test elements with a coefficient]\label{lemma:quadstar:mu}
Let $\psi_{\vartheta,h}^\star$ be the test element \eqref{eq:teststar:mu}. For $\eta\in H^t$, $t>\frac12$,
\begin{equation}\label{eq:quadstar:mu}
(\psi_{\vartheta,h}^\star,\eta)=(r_h^\star,\widetilde\eta_h)_{\vartheta,h}=\bs r_h^*\,h\mathrm M_b\Dg{\vartheta}\Qm\mathrm M_b^{-1}\avg{\eta},
\end{equation}
and there exists $C$ independent of $h$ such that:
\begin{enumerate}[nosep,label=\textup{(\alph*)},ref=\textup{(\alph*)}]
\item\label{item:lemma:quadstar:mu:a} Stability:
\[
\|\psi_{\vartheta,h}^\star\|_{-1}\le C\|r_h^\star\|_0,\qquad
|(\psi_{\vartheta,h}^\star,\eta)|\le C\|r_h^\star\|_0\|\eta\|_h\ \text{ for all }\eta\in H^1;
\]
\item\label{item:lemma:quadstar:mu:b} Consistency: for $\eta\in H^t$,
\begin{alignat*}{2}
|(\psi_{\vartheta,h}^\star,\eta)-(r_h^\star,\vartheta\eta)|&\le Ch^t\|r_h^\star\|_0\|\eta\|_t,&\qquad&t\in(\tfrac12,4],\\
|(\psi_{\vartheta,h}^\star,\eta)-(r_h^\star,\vartheta\eta)-h^4(r_h^\star,\mathrm P_\vartheta'\eta)|&\le Ch^t\|r_h^\star\|_0\|\eta\|_t,&&t\in[4,6],
\end{alignat*}
with
\[
\mathrm P_\vartheta':=\tfrac{17}{5760}\,\vartheta\,\DD^4+d_2\big(\vartheta\,\DD^4-\DD^4\vartheta\big)
\]
and $d_2$ as in Theorem \ref{th:cons:id}.
\item\label{item:lemma:quadstar:mu:c} The analogue of Lemma \ref{lemma:quadstar}\ref{item:lemma:quadstar:c}: with $\psi_{\vartheta,h}^\pm:=\Delta_h^\pm\bQh s_{\vartheta,h}$, so that $\psi_{\vartheta,h}^\star=\frac12\psi_{\vartheta,h}^++\frac12\psi_{\vartheta,h}^-$,
\begin{alignat*}{2}
|\tfrac12(\psi_{\vartheta,h}^+-\psi_{\vartheta,h}^-,w)|&\le Ch\|r_h^\star\|_0\|w\|_1,&\qquad&w\in H^1,\\
|\tfrac12(\psi_{\vartheta,h}^+-\psi_{\vartheta,h}^-,w)+(\tfrac56-a)h(\psi_{\vartheta,h}^\star,\DD w)|&\le Ch^t\|r_h^\star\|_0\|w\|_t,&&w\in H^t,\ t\in[2,3].
\end{alignat*}
\end{enumerate}
\end{lemma}
For $\vartheta\equiv1$, $\mathrm P_\vartheta'=\frac{17}{5760}\DD^4$ and \ref{item:lemma:quadstar:mu:b} is Lemma \ref{lemma:quadstar}\ref{item:lemma:quadstar:b}.

\begin{corollary}[logarithmic forms with a coefficient on the test side]\label{cor:cons:log:mu}
Let $\AA\in\mathcal E(-1)$, $\vartheta\in\Dcal$ and $\psi_{\vartheta,h}^\star$ as in Lemma \ref{lemma:quadstar:mu}. The forms
\begin{alignat}{2}
S_h^\star\times T_h\ni(r_h^\star,\eta_h)&\longmapsto\{\psi_{\vartheta,h}^\star,\AA\eta_h\}&&=\bs r_h^*\,h\,\mathrm M_b\Dg{\vartheta}\Qm\mathrm M_b^{-1}\mathrm A_h\bs\eta_h,\label{eq:formC:mu}\\
S_h^\star\times S_h\ni(r_h^\star,f_h)&\longmapsto\{\psi_{\vartheta,h}^\star,\AA\bQh\Delta_h^{1/24}f_h\}&&=\bs r_h^*\,h^2\,\mathrm M_b\Dg{\vartheta}\Qm\mathrm M_b^{-1}\mathrm A_h\Qm\bs f_h,\label{eq:formD:mu}
\end{alignat}
are \eqref{eq:formC} and \eqref{eq:formD} for $\vartheta\equiv1$. For $t\in[0,3]$,
\begin{subequations}
\begin{alignat}{6}
|(r_h^\star,\vartheta\AA\eta)-\{\psi_{\vartheta,h}^\star,\AA\Eh\eta\}|&\le Ch^t\|r_h^\star\|_0\|\eta\|_{t-1},&\qquad&\eta\in H^{t-1},\label{eq:consC:mu}\\
|(r_h^\star,\vartheta\AA\eta)-\{\psi_{\vartheta,h}^\star,\AA\bQh\Delta_h^{1/24}\Dh\eta\}|&\le Ch^t\|r_h^\star\|_0\|\eta\|_t,&&\eta\in H^t,\label{eq:consD:mu}
\end{alignat}
the error expansions are
\begin{alignat}{6}
|(r_h^\star,\vartheta\AA\eta)-\{\psi_{\vartheta,h}^\star,\AA\Eh\eta\}+h^3(r_h^\star,\vartheta\PA\eta)|&\le Ch^t\|r_h^\star\|_0\|\eta\|_{t-1},&\qquad&t\in[3,4],\label{eq:consCexp:mu}\\
|(r_h^\star,\vartheta\AA\eta)-\{\psi_{\vartheta,h}^\star,\AA\bQh\Delta_h^{1/24}\Dh\eta\}+h^3(r_h^\star,\vartheta\PA\eta)|&\le Ch^t\|r_h^\star\|_0\|\eta\|_t,&&t\in[3,4],\label{eq:consDexp:mu}
\end{alignat}
and, for $t\in[4,5]$, they continue with a term in $h^4$:
\begin{equation}
\big|(r_h^\star,\vartheta\AA\eta)-\{\psi_{\vartheta,h}^\star,\AA\Eh\eta\}+h^3(r_h^\star,\vartheta\PA\eta)+h^4(r_h^\star,\mathrm P_\vartheta'\AA\eta)\big|\le Ch^t\|r_h^\star\|_0\|\eta\|_{t-1},\label{eq:consCexp4:mu}
\end{equation}
\begin{multline}
\big|(r_h^\star,\vartheta\AA\eta)-\{\psi_{\vartheta,h}^\star,\AA\bQh\Delta_h^{1/24}\Dh\eta\}+h^3(r_h^\star,\vartheta\PA\eta)\\
+h^4\big(r_h^\star,(\mathrm P_\vartheta'\AA+\tfrac{17}{5760}\vartheta\AA\DD^4)\eta\big)\big|\le Ch^t\|r_h^\star\|_0\|\eta\|_t.\label{eq:consDexp4:mu}
\end{multline}
\end{subequations}
Moreover, $|\{\psi_{\vartheta,h}^\star,\AA\eta_h\}|\le C\|r_h^\star\|_0\|\eta_h\|_{-1}$ and $|\{\psi_{\vartheta,h}^\star,\AA\bQh\Delta_h^{1/24}f_h\}|\le C\|r_h^\star\|_0\|f_h\|_0$. For $\vartheta\equiv1$ these are the estimates of Theorem \ref{th:cons:log:S} for the forms \eqref{eq:formC} and \eqref{eq:formD}.
\end{corollary}
The form \eqref{eq:formD:mu} with $\vartheta=-\imath\alpha$ and $\AA=\KK$ is the term $-\imath\bs\alpha\KK g$ of \fm{BM-N} computed with rule (iv), and \eqref{eq:formC:mu} with $\AA=\VV$ is its right-hand side $-\imath\bs\alpha\VV\lambda$; in \fm{BM-D} the roles are exchanged, with $\vartheta=(\imath\alpha)^{-1}$ (Section \ref{sec:helmholtz}). The proof is given in Section \ref{sec:cons:proofs}, after that of Theorem \ref{th:cons:log:S}.

\begin{proposition}[boundedness of the discrete forms]\label{prop:cons:bound}
Let $\AA\in\mathcal E(-1)$. There exists $C$ independent of $h$ such that the following bounds hold. The forms with a quadrature on at least one side are uniformly bounded:
\begin{alignat*}{2}
|\{\psi_h^\star,\AA\bQh\Delta_h^{1/24}f_h\}|&\le C\|\psi_h^\star\|_{-1}\|f_h\|_0,&\qquad&\text{form \eqref{eq:formB}},\\
|\{\bQh^\star\Delta_h^{1/24}r_h^\star,\AA\eta_h\}|&\le C\|r_h^\star\|_0\|\eta_h\|_{-1},&&\text{form \eqref{eq:formC}},\\
|\{\bQh^\star\Delta_h^{1/24}r_h^\star,\AA\bQh\Delta_h^{1/24}f_h\}|&\le C\|r_h^\star\|_0\|f_h\|_0,&&\text{form \eqref{eq:formD}}.
\end{alignat*}
The forms with Dirac deltas on both sides are bounded with a factor $h^{-1}$:
\begin{alignat*}{2}
|\{\psi_h^\star,\AA\eta_h\}|&\le Ch^{-1}\|\psi_h^\star\|_{-1}\|\eta_h\|_{-1},&\qquad&\text{form \eqref{eq:formA}},\\
|\{\DD r_h^\star,\AA\DD f_h\}|&\le Ch^{-1}\|r_h^\star\|_0\|f_h\|_0,&&\text{form \eqref{eq:formE}}.
\end{alignat*}
The discrete identities \eqref{eq:fakeform} satisfy
\begin{alignat*}{2}
|\{\psi_h,\Delta_h^b f_h\}|&\le Ch^{-1}\|\psi_h^\star\|_{-1}\|f_h\|_0,&\qquad&\text{form \eqref{eq:fakeform:TS}},\\
|\{r_h,\Delta_h^b\eta_h\}|&\le Ch^{-1}\|r_h^\star\|_0\|\eta_h\|_{-1},&&\text{form \eqref{eq:fakeform:ST}},\\
|(r_h^\star,f_h)_h|&\le C\|r_h^\star\|_0\|f_h\|_0,&&\text{form \eqref{eq:pairingSS}}.
\end{alignat*}
\end{proposition}
\begin{remark}[the factor $h^{-1}$]\label{rem:cons:hinv}
The factor $h^{-1}$ in Proposition \ref{prop:cons:bound} cannot be removed in general: already for the fake inner products, the pairing of the highest frequencies of $S_h$ and $T_h$ grows like $N$, while their norms stay bounded. It reflects an inverse inequality on the highest frequencies, not a lack of consistency: consistency concerns projections of smooth functions. It does no harm: the abstract convergence theorem does not use upper bounds of the forms (Remark \ref{rem:conv:abstract}\ref{item:rem:conv:abstract:c}), and where the bound does enter, for instance in the right-hand sides of Lemma \ref{lemma:conv:rhs}, the factor $h^{-1}$ only costs one more derivative of the data.
\end{remark}

\subsection{Proofs of the consistency theorems}\label{sec:cons:proofs}

The algebra of the proofs is the one of Section \ref{sec:cons:cancel}: which terms cancel and which remain is already known. What is left is to bound everything that was neglected there, namely the remainders of Theorem \ref{th:expDh} and the terms of order higher than three, in the norms of the theorems. All the proofs do this in the same way, and we first make the common steps explicit.

\paragraph{Three reductions.}
\begin{enumerate}[nosep,label=\textup{(R\arabic*)}]
\item\label{R1} \emph{Reduction to trigonometric polynomials.} Since $\Eh\Fh=\Eh$ and $\Dh\Fh=\Dh$, \eqref{eq:DhFhQh}, each estimate for $\eta$ follows from the same estimate for $\Fh\eta\in\Uh$, \eqref{eq:def:Uh}--\eqref{eq:def:Fh}, and an estimate for $\eta-\Fh\eta$, which is immediate from Lemma \ref{lemma:approx}: for instance,
\begin{align*}
|(\psi_h^\star,\AA(\eta-\Fh\eta))|&\le C\|\psi_h^\star\|_{-1}\|\eta-\Fh\eta\|_0\le Ch^t\|\psi_h^\star\|_{-1}\|\eta\|_t,\\
h^3|(\psi_h^\star,\PA(\eta-\Fh\eta))|&\le Ch^3\|\psi_h^\star\|_{-1}\|\eta-\Fh\eta\|_3\le Ch^t\|\psi_h^\star\|_{-1}\|\eta\|_t\qquad(t\ge3).
\end{align*}
The same holds for the $S_h^\star$ forms, with $r_h^\star$ and $\|\cdot\|_0$ in place of $\psi_h^\star$ and $\|\cdot\|_{-1}$, and with the norm of $\eta$ of the corresponding estimate. Hence it suffices to take $\eta=\eta_h\in\Uh$.
\item\label{R2} \emph{Reduction to the top order.} For $\eta_h\in\Uh$ the inverse inequality
\[
\|\eta_h\|_{t'}\le(2h)^{t-t'}\|\eta_h\|_t,\qquad t\le t',
\]
converts a bound $Ch^{t'}\|\eta_h\|_{t'}$ into a bound $Ch^t\|\eta_h\|_t$. Hence it suffices to prove the expansion with the largest number of terms at the top value of $t$. The statements with fewer terms follow by bounding the dropped terms directly, e.g.
\[
h^3|(\psi_h^\star,\PA\eta_h)|\le Ch^3\|\psi_h^\star\|_{-1}\|\eta_h\|_3\le Ch^t\|\psi_h^\star\|_{-1}\|\eta_h\|_t\qquad(t\le3).
\]
\item\label{R3} \emph{Two bounds for the test functions.} For $\psi_h^\star\in T_h^\star$ we only have the trivial bound, whereas for $r_h^\star\in S_h^\star$ the element $\bQh^\star\Delta_h^{1/24}r_h^\star\in T_h^\star$ is bounded by Lemma \ref{lemma:quadstar}\ref{item:lemma:quadstar:a}:
\[
|(\psi_h^\star,w)|\le Ch^{-1}\|\psi_h^\star\|_{-1}\|w\|_h,\qquad
|(\bQh^\star\Delta_h^{1/24}r_h^\star,w)|\le C\|r_h^\star\|_0\|w\|_h .
\]
The first bound follows from the Cauchy--Schwarz inequality, \eqref{eq:hnorm} on the four shifted grids of the observation nodes, Lemma \ref{lemma:quad}\ref{item:lemma:quad:a} and Lemma \ref{lemma:separation}. One power of $h$ is gained when the test function comes from $S_h^\star$. This is why the regularity index of $\eta$ is one less in \eqref{eq:consC} than in \eqref{eq:consA}. In \eqref{eq:consD} the gain is lost again, because the quadrature on the trial side brings back the form \eqref{eq:formB}, which needs one more derivative. In \eqref{eq:consE} the two factors $\DD$ cost two derivatives, so that the index is one more than in \eqref{eq:consA}.
\end{enumerate}

\begin{lemma}[the forms on interpolants]\label{lemma:cons:interp}
Let $\AA\in\mathcal E(-1)$. Then, for all $\psi_h^\star\in T_h^\star$ and $w\in H^1$,
\[
|\{\psi_h^\star,\AA\Qh w\}|\le C\|\psi_h^\star\|_{-1}\|w\|_h .
\]
\end{lemma}

\begin{proof}
The interpolant is written as a trigonometric polynomial plus the difference $\Eh-\Fh$ applied to it, which Theorem \ref{th:expDh}\ref{item:th:expDh:b} expands with $m=1$. The term with the train $c_1^h$ has zero bracket by \eqref{eq:bracketc}, and the other two terms are bounded with \ref{R3}. Since $\Qh=\Qh\Th$, $\Qh\Fh=\Eh$, \eqref{eq:DhFhQh}, and $\Fh\Th=\Th$, we have $\Qh=\Th+(\Eh-\Fh)\Th$, and Theorem \ref{th:expDh}\ref{item:th:expDh:b} with $m=1$ gives
\[
\AA\Qh w=\AA\Th w-\mathcal S^h_{1,\AA}\Th w-h\,\bs c_1^h\LA1\Th w .
\]
The bracket of the last term with $\psi_h^\star$ vanishes by \eqref{eq:bracketc}. For the other two,
\begin{align*}
|(\psi_h^\star,\AA\Th w)|&\le\|\psi_h^\star\|_{-1}\|\AA\Th w\|_1\le C\|\psi_h^\star\|_{-1}\|\Th w\|_0,\\
|(\psi_h^\star,\mathcal S^h_{1,\AA}\Th w)|&\le Ch^{-1}\|\psi_h^\star\|_{-1}\|\mathcal S^h_{1,\AA}\Th w\|_h\le Ch\|\psi_h^\star\|_{-1}\|\Th w\|_1,
\end{align*}
and the stability of the trigonometric interpolant \cite{SaVa:2002},
\[
\|\Th w\|_0+h\|\Th w\|_1\le C\|w\|_h ,
\]
gives the bound. This stability estimate also follows from \eqref{eq:hnorm} and the inverse inequality in $\Uh$. By the orthogonality of the discrete exponentials and \eqref{eq:hnorm},
\[
\|\Th w\|_0^2=h\sumN i|w(t_i)|^2\le2\pi\|w\|_h^2 ,
\]
and the inverse inequality in $\Uh$ gives $h\|\Th w\|_1\le\frac12\|\Th w\|_0$.
\end{proof}

\begin{lemma}[key lemma]\label{lemma:cons:key}
Let $\AA\in\mathcal E(-1)$ and $\eta_h\in\Uh$.
\begin{subequations}
\begin{enumerate}[nosep,label=\textup{(\alph*)},ref=\textup{(\alph*)}]
\item\label{item:lemma:cons:key:a} For all $\psi_h^\star\in T_h^\star$,
\begin{equation}
|(\psi_h^\star,\AA\eta_h)-\{\psi_h^\star,\AA\Eh\eta_h\}+h^3(\psi_h^\star,\PA\eta_h)|\le Ch^5\|\psi_h^\star\|_{-1}\|\eta_h\|_5.\label{eq:key:T}
\end{equation}
\item\label{item:lemma:cons:key:b} For all $r_h^\star\in S_h^\star$, with $\psi_h^\star:=\bQh^\star\Delta_h^{1/24}r_h^\star\in T_h^\star$,
\begin{equation}
|(\psi_h^\star,\AA\eta_h)-\{\psi_h^\star,\AA\Eh\eta_h\}+h^3(r_h^\star,\PA\eta_h)|\le Ch^5\|r_h^\star\|_0\|\eta_h\|_4 .\label{eq:key:S}
\end{equation}
\item\label{item:lemma:cons:key:c} For all $r_h^\star\in S_h^\star$ and $\vartheta\in\Dcal$, with $\psi_{\vartheta,h}^\star\in T_h^\star$ as in Lemma \ref{lemma:quadstar:mu},
\begin{equation}
|(\psi_{\vartheta,h}^\star,\AA\eta_h)-\{\psi_{\vartheta,h}^\star,\AA\Eh\eta_h\}+h^3(r_h^\star,\vartheta\PA\eta_h)|\le Ch^5\|r_h^\star\|_0\|\eta_h\|_4 .\label{eq:key:Smu}
\end{equation}
\end{enumerate}
\end{subequations}
\end{lemma}

\begin{proof}
In the three cases the test element is in $T_h^\star$; we call it $\psi_h^\star$ and write $\psi_h^\star=\frac12\psi_h^++\frac12\psi_h^-$. Since $\Fh\eta_h=\eta_h$, Theorem \ref{th:expDh}\ref{item:th:expDh:b} gives
\[
\AA\eta_h-\AA\Eh\eta_h=\mathcal S^h_{m,\AA}\eta_h+\sum_{\ell=1}^mh^\ell\bs c_\ell^h\LA\ell\eta_h ,
\]
and, as in Section \ref{sec:cons:cancel}, \eqref{eq:bracketc} removes the term $\ell=1$ and sends the odd $\ell$ to $\psi_h^\star$ and the even ones to $\frac12\psi_h^+-\frac12\psi_h^-$:
\begin{align*}
(\psi_h^\star,\AA\eta_h)-\{\psi_h^\star,\AA\Eh\eta_h\}
&=(\psi_h^\star,\mathcal S^h_{m,\AA}\eta_h)
+h^2\big(\tfrac12\psi_h^+-\tfrac12\psi_h^-,\ulC_2(\tfrac16)\LA2\eta_h\big)
+h^3\big(\psi_h^\star,\ulC_3(\tfrac16)\LA3\eta_h\big)\\
&\qquad+h^4\big(\tfrac12\psi_h^+-\tfrac12\psi_h^-,\ulC_4(\tfrac16)\LA4\eta_h\big)
+\big[h^5\big(\psi_h^\star,\ulC_5(\tfrac16)\LA5\eta_h\big)\big]_{m=5}.
\end{align*}
Adding $h^3(\psi_h^\star,\PA\eta_h)$ with $\PA$ as in \eqref{eq:PA}, the $\ell=3$ term cancels and the $\ell=2$ term becomes the difference between it and its $h^3$ part,
\[
T_2:=h^2\,\ulC_2(\tfrac16)\Big[\big(\tfrac12\psi_h^+-\tfrac12\psi_h^-,\LA2\eta_h\big)+h(\tfrac56-a)\big(\psi_h^\star,\DD\LA2\eta_h\big)\Big].
\]
We call $T_0$, $T_4$, $T_5$ the remaining terms, so that the left-hand side of each estimate is $|T_0+T_2+T_4+T_5|$.

\proofstep{Case \eqref{eq:key:T}.} We take $m=5$ and use \ref{R3}, \eqref{eq:pmdiff} with $t=3$ and with $t=1$ (the latter in the form $|(\frac12\psi_h^+-\frac12\psi_h^-,w)|\le Ch\|\psi_h^\star\|_{-1}\|w\|_2$), and $\LA\ell\in\DO(\ell-1)$:
\begin{alignat*}{6}
|T_0|&\le Ch^{-1}\|\psi_h^\star\|_{-1}\|\mathcal S^h_{5,\AA}\eta_h\|_h&&\le Ch^5\|\psi_h^\star\|_{-1}\|\eta_h\|_5,\\
|T_2|&\le Ch^5\|\psi_h^\star\|_{-1}\|\LA2\eta_h\|_4&&\le Ch^5\|\psi_h^\star\|_{-1}\|\eta_h\|_5,\\
|T_4|&\le Ch^5\|\psi_h^\star\|_{-1}\|\LA4\eta_h\|_2&&\le Ch^5\|\psi_h^\star\|_{-1}\|\eta_h\|_5,\\
|T_5|&\le Ch^5\|\psi_h^\star\|_{-1}\|\LA5\eta_h\|_1&&\le Ch^5\|\psi_h^\star\|_{-1}\|\eta_h\|_5 .
\end{alignat*}

\proofstep{Case \eqref{eq:key:S}.} We take $m=4$, so that there is no $T_5$, and use Lemma \ref{lemma:quadstar}\ref{item:lemma:quadstar:a} for $T_0$ and Lemma \ref{lemma:quadstar}\ref{item:lemma:quadstar:c} for $T_2$ (with $t=3$) and $T_4$ (the first bound):
\begin{alignat*}{6}
|T_0|&\le C\|r_h^\star\|_0\|\mathcal S^h_{4,\AA}\eta_h\|_h&&\le Ch^5\|r_h^\star\|_0\|\eta_h\|_4,\\
|T_2|&\le Ch^5\|r_h^\star\|_0\|\LA2\eta_h\|_3&&\le Ch^5\|r_h^\star\|_0\|\eta_h\|_4,\\
|T_4|&\le Ch^5\|r_h^\star\|_0\|\LA4\eta_h\|_1&&\le Ch^5\|r_h^\star\|_0\|\eta_h\|_4 .
\end{alignat*}
Finally, $(\psi_h^\star,\PA\eta_h)$ is replaced by $(r_h^\star,\PA\eta_h)$ at the cost of
\[
h^3|(\bQh^\star\Delta_h^{1/24}r_h^\star-r_h^\star,\PA\eta_h)|\le Ch^5\|r_h^\star\|_0\|\PA\eta_h\|_2\le Ch^5\|r_h^\star\|_0\|\eta_h\|_4 .
\]
Here we have used Lemma \ref{lemma:quadstar}\ref{item:lemma:quadstar:b} with $t=2$.

\proofstep{Case \eqref{eq:key:Smu}.} The same, with Lemma \ref{lemma:quadstar:mu} in place of Lemma \ref{lemma:quadstar}: its item \ref{item:lemma:quadstar:mu:a} for $T_0$, item \ref{item:lemma:quadstar:mu:c} for $T_2$ and $T_4$, and item \ref{item:lemma:quadstar:mu:b} with $t=2$ to replace $(\psi_{\vartheta,h}^\star,\PA\eta_h)$ by $(r_h^\star,\vartheta\PA\eta_h)$.
\end{proof}

\begin{proof}[Proof of Theorem \ref{th:cons:log:T}]
The two forms are treated separately.

\proofstep{Form \eqref{eq:formA}.} The form is $\{\psi_h^\star,\AA\,\cdot\,\}$ on $T_h$, applied to $\Eh\eta$. By \ref{R1}--\ref{R2} it suffices to prove, for $\eta_h\in\Uh$,
\[
|(\psi_h^\star,\AA\eta_h)-\{\psi_h^\star,\AA\Eh\eta_h\}+h^3(\psi_h^\star,\PA\eta_h)|\le Ch^5\|\psi_h^\star\|_{-1}\|\eta_h\|_5 ,
\]
which is \eqref{eq:consAexp} for $t=5$. This is \eqref{eq:key:T}.

\proofstep{Form \eqref{eq:formB}.} The form is $\{\psi_h^\star,\AA\bQh\Delta_h^{1/24}\,\cdot\,\}$ on $S_h$, applied to $\Dh\eta$. By \ref{R1}--\ref{R2} it suffices to prove, for $\eta_h\in\Uh$,
\begin{multline*}
\big|(\psi_h^\star,\AA\eta_h)-\{\psi_h^\star,\AA\bQh\Delta_h^{1/24}\Dh\eta_h\}+h^3(\psi_h^\star,\PA\eta_h)+\tfrac{17}{5760}h^4(\psi_h^\star,\AA\DD^4\eta_h)\big|\\
\le Ch^5\|\psi_h^\star\|_{-1}\|\eta_h\|_5 ,
\end{multline*}
which is \eqref{eq:consBexp4} for $t=5$. Write $\widetilde\eta_h:=\Delta_h^{1/24}\eta_h\in\Uh$, so that
\[
\bQh\Delta_h^{1/24}\Dh\eta_h=\Qh\Dh\widetilde\eta_h .
\]
This holds because $\Delta_h^{1/24}$ commutes with $\Dh$ (Lemma \ref{lemma:approx}), and because $\bQh f_h=\Qh f_h$ for $f_h\in S_h$, both being determined by the values of $f_h$ at the nodes. Three ingredients are used.
\begin{enumerate}[nosep,label=\textup{(\roman*)}]
\item By Lemma \ref{lemma:avg} with $c=\frac1{24}$, the remainders
\[
\varepsilon_h^{(0)}:=\widetilde\eta_h-\eta_h,\qquad 
\varepsilon_h^{(2)}:=\widetilde\eta_h-\eta_h-\tfrac1{24}h^2\DD^2\eta_h,\qquad \varepsilon_h^{(4)}:=\widetilde\eta_h-\eta_h-\tfrac1{24}h^2\DD^2\eta_h-\tfrac1{288}h^4\DD^4\eta_h
\]
satisfy, by \eqref{eq:avgb} and \eqref{eq:avgb4},
\[
\|\varepsilon_h^{(j)}\|_s\le Ch^t\|\eta_h\|_{s+t},\qquad t\in[j,j+2],\quad j=0,2,4.
\]
\item Theorem \ref{th:expDh}\ref{item:th:expDh:a} with $m=4$ and \eqref{eq:Qb}, together with $\Qh=\Eh$ on $\Uh$:
\[
\Qh\Dh\widetilde\eta_h=\Eh\widetilde\eta_h-\tfrac1{24}h^2\Eh\DD^2\widetilde\eta_h+\tfrac7{5760}h^4\Eh\DD^4\widetilde\eta_h+\Qh\mathcal R_h^4\widetilde\eta_h .
\]
\item Lemma \ref{lemma:cons:key} for $\widetilde\eta_h$, the already proved estimate \eqref{eq:consA} for $\DD^2\widetilde\eta_h$ (with $t=3$) and $\DD^4\widetilde\eta_h$ (with $t=1$), and Lemma \ref{lemma:cons:interp} with Theorem \ref{th:expDh}\ref{item:th:expDh:a} for the remainder:
\begin{alignat*}{6}
\{\psi_h^\star,\AA\Eh\widetilde\eta_h\}&=(\psi_h^\star,\AA\widetilde\eta_h)+h^3(\psi_h^\star,\PA\widetilde\eta_h)+\mathcal O(h^5)\|\psi_h^\star\|_{-1}\|\eta_h\|_5,\\
h^2\{\psi_h^\star,\AA\Eh\DD^2\widetilde\eta_h\}&=h^2(\psi_h^\star,\AA\DD^2\widetilde\eta_h)+\mathcal O(h^5)\|\psi_h^\star\|_{-1}\|\eta_h\|_5,\\
h^4\{\psi_h^\star,\AA\Eh\DD^4\widetilde\eta_h\}&=h^4(\psi_h^\star,\AA\DD^4\widetilde\eta_h)+\mathcal O(h^5)\|\psi_h^\star\|_{-1}\|\eta_h\|_5,\\
|\{\psi_h^\star,\AA\Qh\mathcal R_h^4\widetilde\eta_h\}|&\le C\|\psi_h^\star\|_{-1}\|\mathcal R_h^4\widetilde\eta_h\|_h\le Ch^5\|\psi_h^\star\|_{-1}\|\eta_h\|_5 .
\end{alignat*}
\end{enumerate}
Applying $\{\psi_h^\star,\AA\,\cdot\,\}$ to (ii) and using (iii),
\begin{equation}\label{eq:formB:step1}
\begin{aligned}
\{\psi_h^\star,\AA\bQh\Delta_h^{1/24}\Dh\eta_h\}
&=(\psi_h^\star,\AA\widetilde\eta_h)+h^3(\psi_h^\star,\PA\widetilde\eta_h)-\tfrac1{24}h^2(\psi_h^\star,\AA\DD^2\widetilde\eta_h)\\
&\qquad+\tfrac7{5760}h^4(\psi_h^\star,\AA\DD^4\widetilde\eta_h)+\mathcal O(h^5)\|\psi_h^\star\|_{-1}\|\eta_h\|_5 .
\end{aligned}
\end{equation}
Now we insert (i) in each term of \eqref{eq:formB:step1}, keeping the powers up to $h^4$:
\begin{align*}
(\psi_h^\star,\AA\widetilde\eta_h)&=(\psi_h^\star,\AA\eta_h)+\tfrac1{24}h^2(\psi_h^\star,\AA\DD^2\eta_h)+\tfrac1{288}h^4(\psi_h^\star,\AA\DD^4\eta_h)+\mathcal O(h^5),\\
-\tfrac1{24}h^2(\psi_h^\star,\AA\DD^2\widetilde\eta_h)&=-\tfrac1{24}h^2(\psi_h^\star,\AA\DD^2\eta_h)-\tfrac1{576}h^4(\psi_h^\star,\AA\DD^4\eta_h)+\mathcal O(h^5),\\
h^3(\psi_h^\star,\PA\widetilde\eta_h)&=h^3(\psi_h^\star,\PA\eta_h)+\mathcal O(h^5),\\
\tfrac7{5760}h^4(\psi_h^\star,\AA\DD^4\widetilde\eta_h)&=\tfrac7{5760}h^4(\psi_h^\star,\AA\DD^4\eta_h)+\mathcal O(h^5),
\end{align*}
where the remainders of the four lines are, up to constant factors, the left-hand sides of
\begin{align*}
|(\psi_h^\star,\AA\varepsilon_h^{(4)})|&\le C\|\psi_h^\star\|_{-1}\|\varepsilon_h^{(4)}\|_0\le Ch^5\|\psi_h^\star\|_{-1}\|\eta_h\|_5,\\
h^2|(\psi_h^\star,\AA\DD^2\varepsilon_h^{(2)})|&\le Ch^2\|\psi_h^\star\|_{-1}\|\varepsilon_h^{(2)}\|_2\le Ch^5\|\psi_h^\star\|_{-1}\|\eta_h\|_5,\\
h^3|(\psi_h^\star,\PA\varepsilon_h^{(0)})|&\le Ch^3\|\psi_h^\star\|_{-1}\|\varepsilon_h^{(0)}\|_3\le Ch^5\|\psi_h^\star\|_{-1}\|\eta_h\|_5,\\
h^4|(\psi_h^\star,\AA\DD^4\varepsilon_h^{(0)})|&\le Ch^4\|\psi_h^\star\|_{-1}\|\varepsilon_h^{(0)}\|_4\le Ch^5\|\psi_h^\star\|_{-1}\|\eta_h\|_5 .
\end{align*}
Here we have used that $\AA\in\mathcal E(-1)$ maps $H^s$ into $H^{s+1}$, that $\PA\in\DO(2)$ maps $H^{s+2}$ into $H^s$, and (i) with $(s,t)\in\{ (0,5),\ (2,3),\ (3,2),\ (4,1)\}$, respectively. The quadratic ($h^2$) terms cancel, and the $h^4$ terms add up to
\[
\big(\tfrac1{288}-\tfrac1{576}+\tfrac7{5760}\big)h^4(\psi_h^\star,\AA\DD^4\eta_h)=\tfrac{17}{5760}h^4(\psi_h^\star,\AA\DD^4\eta_h).
\]
Therefore
\[
(\psi_h^\star,\AA\eta_h)-\{\psi_h^\star,\AA\bQh\Delta_h^{1/24}\Dh\eta_h\}+h^3(\psi_h^\star,\PA\eta_h)+\tfrac{17}{5760}h^4(\psi_h^\star,\AA\DD^4\eta_h)=\mathcal O(h^5)\|\psi_h^\star\|_{-1}\|\eta_h\|_5 ,
\]
which is \eqref{eq:consBexp4} for $t=5$; \ref{R2} gives \eqref{eq:consB} and \eqref{eq:consBexp}.
\end{proof}

\begin{proof}[Proof of Theorem \ref{th:cons:log:S}]
The three forms are treated in turn; the first two are reduced to the previous proofs and the third is a variant of Lemma \ref{lemma:cons:key}.

\proofstep{Form \eqref{eq:formC}.} The form is $\{\bQh^\star\Delta_h^{1/24}r_h^\star,\AA\,\cdot\,\}$ on $T_h$, applied to $\Eh\eta$. By \ref{R1}--\ref{R2} it suffices to prove, for $\eta_h\in\Uh$,
\begin{multline*}
\big|(r_h^\star,\AA\eta_h)-\{\bQh^\star\Delta_h^{1/24}r_h^\star,\AA\Eh\eta_h\}+h^3(r_h^\star,\PA\eta_h)+\tfrac{17}{5760}h^4(r_h^\star,\DD^4\AA\eta_h)\big|\\
\le Ch^5\|r_h^\star\|_0\|\eta_h\|_4 ,
\end{multline*}
which is \eqref{eq:consCexp4} for $t=5$. Let $\psi_h^\star:=\bQh^\star\Delta_h^{1/24}r_h^\star$. We split the left-hand side into the error of the test-side quadrature and the error of the form with the test element $\psi_h^\star$:
\begin{align*}
(r_h^\star,\AA\eta_h)&-\{\psi_h^\star,\AA\Eh\eta_h\}+h^3(r_h^\star,\PA\eta_h)+\tfrac{17}{5760}h^4(r_h^\star,\DD^4\AA\eta_h)\\
&=\big[(r_h^\star-\psi_h^\star,\AA\eta_h)+\tfrac{17}{5760}h^4(r_h^\star,\DD^4\AA\eta_h)\big]\\
&\qquad+\big[(\psi_h^\star,\AA\eta_h)-\{\psi_h^\star,\AA\Eh\eta_h\}+h^3(r_h^\star,\PA\eta_h)\big]=:E_1+E_2 .
\end{align*}
By the second estimate of Lemma \ref{lemma:quadstar}\ref{item:lemma:quadstar:b}, with $t=5$ and $w=\AA\eta_h$,
\[
|E_1|\le Ch^5\|r_h^\star\|_0\|\AA\eta_h\|_5\le Ch^5\|r_h^\star\|_0\|\eta_h\|_4 .
\]
The term $E_2$ is bounded by \eqref{eq:key:S}. This is the two-term expansion for $t=5$. \ref{R1}--\ref{R2} give the other estimates, with $\|\eta\|_{t-1}$ as explained in \ref{R3}.

\proofstep{Form \eqref{eq:formD}.} The form is $\{\bQh^\star\Delta_h^{1/24}r_h^\star,\AA\bQh\Delta_h^{1/24}\,\cdot\,\}$ on $S_h$, applied to $\Dh\eta$. By \ref{R1}--\ref{R2} it suffices to prove, for $\eta_h\in\Uh$,
\begin{multline*}
\big|(r_h^\star,\AA\eta_h)-\{\bQh^\star\Delta_h^{1/24}r_h^\star,\AA\bQh\Delta_h^{1/24}\Dh\eta_h\}+h^3(r_h^\star,\PA\eta_h)\\
+\tfrac{17}{5760}h^4\big(r_h^\star,(\DD^4\AA+\AA\DD^4)\eta_h\big)\big|\le Ch^5\|r_h^\star\|_0\|\eta_h\|_5 ,
\end{multline*}
which is \eqref{eq:consDexp4} for $t=5$. Let again $\psi_h^\star:=\bQh^\star\Delta_h^{1/24}r_h^\star$, so that $\|\psi_h^\star\|_{-1}\le C\|r_h^\star\|_0$ by Lemma \ref{lemma:quadstar}\ref{item:lemma:quadstar:a}. This time the test-side quadrature and the form \eqref{eq:formB} with the test element $\psi_h^\star$ are split as
\begin{align*}
(r_h^\star,\AA\eta_h)&-\{\psi_h^\star,\AA\bQh\Delta_h^{1/24}\Dh\eta_h\}+h^3(r_h^\star,\PA\eta_h)+\tfrac{17}{5760}h^4\big(r_h^\star,(\DD^4\AA+\AA\DD^4)\eta_h\big)\\
&=\big[(r_h^\star-\psi_h^\star,\AA\eta_h)+\tfrac{17}{5760}h^4(r_h^\star,\DD^4\AA\eta_h)\big]\\
&\qquad+\big[(\psi_h^\star,\AA\eta_h)-\{\psi_h^\star,\AA\bQh\Delta_h^{1/24}\Dh\eta_h\}+h^3(\psi_h^\star,\PA\eta_h)+\tfrac{17}{5760}h^4(\psi_h^\star,\AA\DD^4\eta_h)\big]\\
&\qquad+h^3(r_h^\star-\psi_h^\star,\PA\eta_h)+\tfrac{17}{5760}h^4(r_h^\star-\psi_h^\star,\AA\DD^4\eta_h)=:E_1+E_2+E_3+E_4 .
\end{align*}
The term $E_1$ is the one of the previous case. The term $E_2$ is the two-term expansion \eqref{eq:consBexp4} of the form \eqref{eq:formB}, already proved for every element of $T_h^\star$:
\[
|E_2|\le Ch^5\|\psi_h^\star\|_{-1}\|\eta_h\|_5\le Ch^5\|r_h^\star\|_0\|\eta_h\|_5 .
\]
The last two terms are errors of the test-side quadrature, Lemma \ref{lemma:quadstar}\ref{item:lemma:quadstar:b} with $t=2$ and $t=1$:
\begin{alignat*}{2}
|E_3|&\le Ch^3\,h^2\|r_h^\star\|_0\|\PA\eta_h\|_2&&\le Ch^5\|r_h^\star\|_0\|\eta_h\|_4,\\
|E_4|&\le Ch^4\,h\|r_h^\star\|_0\|\AA\DD^4\eta_h\|_1&&\le Ch^5\|r_h^\star\|_0\|\eta_h\|_4 .
\end{alignat*}
This is the two-term expansion for $t=5$, with $\|\eta\|_t$ as explained in \ref{R3}. \ref{R1}--\ref{R2} give the other estimates.

\proofstep{Form \eqref{eq:formE}.} The form is $\{\DD r_h^\star,\AA\DD\,\cdot\,\}$ on $S_h$, applied to $\Dh\eta$. By \ref{R1}--\ref{R2} it suffices to prove, for $\eta_h\in\Uh$,
\[
|(\DD r_h^\star,\AA\DD\eta_h)-\{\DD r_h^\star,\AA\DD\Dh\eta_h\}-h^3(r_h^\star,\DD\PA\DD\eta_h)|\le Ch^5\|r_h^\star\|_0\|\eta_h\|_6 ,
\]
which is \eqref{eq:consEexp} for $t=5$. Theorem \ref{th:expDh}\ref{item:th:expDh:c} with $m=5$ and \eqref{eq:bracketctilde} give
\begin{align*}
(\DD r_h^\star,\AA\DD\eta_h)-\{\DD r_h^\star,\AA\DD\Dh\eta_h\}
&=(\DD r_h^\star,\mathcal S'^h_{5,\AA}\eta_h)-h^2\big(\tfrac12r_h^+-\tfrac12r_h^-,\ulC_2(\tfrac16)\DD\LA2\DD\eta_h\big)\\
&\qquad-h^3\big(r_h^\star,\ulC_3(\tfrac16)\DD\LA3\DD\eta_h\big)-h^4\big(\tfrac12r_h^+-\tfrac12r_h^-,\ulC_4(\tfrac16)\DD\LA4\DD\eta_h\big)\\
&\qquad-h^5\big(r_h^\star,\ulC_5(\tfrac16)\DD\LA5\DD\eta_h\big).
\end{align*}
Subtracting $h^3(r_h^\star,\DD\PA\DD\eta_h)$ cancels the $\ell=3$ term and turns the $\ell=2$ term into
\[
T_2':=-h^2\,\ulC_2(\tfrac16)\Big[\big(\tfrac12r_h^+-\tfrac12r_h^-,\DD\LA2\DD\eta_h\big)+h(\tfrac56-a)\big(r_h^\star,\DD^2\LA2\DD\eta_h\big)\Big].
\]
We name the three remaining terms,
\begin{gather*}
T_4':=-h^4\big(\tfrac12r_h^+-\tfrac12r_h^-,\ulC_4(\tfrac16)\DD\LA4\DD\eta_h\big),\qquad
T_5':=-h^5\big(r_h^\star,\ulC_5(\tfrac16)\DD\LA5\DD\eta_h\big),\\
T_0':=(\DD r_h^\star,\mathcal S'^h_{5,\AA}\eta_h),
\end{gather*}
and bound the four of them as $T_2$, $T_4$, $T_5$ and $T_0$ in the proof of Lemma \ref{lemma:cons:key}, case \eqref{eq:key:T}:
\begin{alignat*}{2}
|T_2'|&\le Ch^2\,h^3\|r_h^\star\|_0\|\DD\LA2\DD\eta_h\|_3&&\le Ch^5\|r_h^\star\|_0\|\eta_h\|_6,\\
|T_4'|&\le Ch^4\,h\|r_h^\star\|_0\|\DD\LA4\DD\eta_h\|_1&&\le Ch^5\|r_h^\star\|_0\|\eta_h\|_6,\\
|T_5'|&\le Ch^5\|r_h^\star\|_0\|\DD\LA5\DD\eta_h\|_0&&\le Ch^5\|r_h^\star\|_0\|\eta_h\|_6,\\
|T_0'|&\le Ch^{-1}\|\DD r_h^\star\|_{-1}\|\mathcal S'^h_{5,\AA}\eta_h\|_h&&\le Ch^5\|r_h^\star\|_0\|\eta_h\|_6 .
\end{alignat*}
Here we have used the $S_h^\star$ version of \eqref{eq:pmdiff} with $t=3$ for $T_2'$ and with $t=1$ for $T_4'$, the trivial bound for $T_5'$, and, for $T_0'$, the trivial bound of \ref{R3} applied to $\EE{-h/2}\DD r_h^\star\in T_h^\star$, with $\|\cdot\|_h$ on the grid shifted by $\frac h2$, together with $\|\DD r_h^\star\|_{-1}\le C\|r_h^\star\|_0$. In each line $\LA\ell\in\DO(\ell-1)$, and the two factors $\DD$ cost one more derivative than in the lemma. This is \eqref{eq:consEexp} for $t=5$ (with $\|\eta\|_{t+1}$); \ref{R1}--\ref{R2} finish the proof.
\end{proof}

\begin{proof}[Proof of Theorem \ref{th:cons:id}]
Both fake inner products are diagonal in the central Fourier coefficients, with the same discrete symbol in the sense of \eqref{eq:discsymbol}. We compute this discrete symbol with Lemma \ref{lemma:bracketTS}, expand it in powers of $nh$, and bound the error with the Cauchy--Schwarz inequality. Throughout, $x=nh$ with $n\in\LambdaN$, so that $|x|\le\frac12$.

\step{the two forms in Fourier space.} Let $\psi_h\in T_h$, $r_h\in S_h$ and $\eta\in H^0$. By \eqref{eq:DhEh}, the elements $\Dh\eta\in S_h$ and $\Eh\eta\in T_h$ have the central Fourier coefficients $\widehat\eta(n)$, $n\in\LambdaN$. The operator $\Delta_h^b$ maps $S_h$ into $S_h$ and $T_h$ into $T_h$, and multiplies these coefficients by $\sigma_b(nh)$ (Lemma \ref{lemma:approx}). We apply Lemma \ref{lemma:bracketTS}\ref{item:lemma:bracketTS:c} to the pairs $(\psi_h,\Delta_h^b\Dh\eta)$ and $(\Delta_h^b\Eh\eta,r_h)$. Since $\{r_h,\cdot\}$ is the conjugate of $\{\cdot,r_h\}$, and $\sigma_b$ and $G$ are real,
\begin{equation}\label{eq:fake:fourier}
\begin{aligned}
\{\psi_h,\Delta_h^b\Dh\eta\}&=\sum_{n\in\LambdaN}\sigma_b(nh)\,G(nh)\,\overline{\widehat\psi_h(n)}\,\widehat\eta(n),\\
\{r_h,\Delta_h^b\Eh\eta\}&=\sum_{n\in\LambdaN}\sigma_b(nh)\,G(nh)\,\overline{\widehat r_h(n)}\,\widehat\eta(n).
\end{aligned}
\end{equation}
The exact pairings are computed with Parseval's identity. The operator $\Delta_h^\star$ is self-adjoint, with symbol $g_a(nh)$ (Lemma \ref{lemma:avg}), and $\Fh\eta$ only has central coefficients. Hence
\[
(\psi_h^\star,\Fh\eta)=(\psi_h,\Delta_h^\star\Fh\eta)=\sum_{n\in\LambdaN}g_a(nh)\,\overline{\widehat\psi_h(n)}\,\widehat\eta(n),\qquad
(r_h^\star,\Fh\eta)=\sum_{n\in\LambdaN}g_a(nh)\,\overline{\widehat r_h(n)}\,\widehat\eta(n).
\]
Subtracting, the errors are exact sums,
\begin{equation}\label{eq:fake:error}
\begin{aligned}
\{\psi_h,\Delta_h^b\Dh\eta\}-(\psi_h^\star,\Fh\eta)&=\sum_{n\in\LambdaN}\varepsilon_a(nh)\,\overline{\widehat\psi_h(n)}\,\widehat\eta(n),\\
\{r_h,\Delta_h^b\Eh\eta\}-(r_h^\star,\Fh\eta)&=\sum_{n\in\LambdaN}\varepsilon_a(nh)\,\overline{\widehat r_h(n)}\,\widehat\eta(n),
\end{aligned}
\qquad
\varepsilon_a(x):=\sigma_b(x)\,G(x)-g_a(x).
\end{equation}

\step{the symbol.} The three functions $\sigma_b$, $G$ and $g_a$ are even and analytic in $(-1,1)$. Their Taylor expansions are, by \eqref{eq:G:props} and by the proof of Lemma \ref{lemma:avg},
\begin{align*}
G(x)&=1+\tfrac16\pi^2x^2+\tfrac7{360}\pi^4x^4+\mathcal O(x^6),\\
\sigma_b(x)&=1-4b\,\pi^2x^2+\tfrac43b\,\pi^4x^4+\mathcal O(x^6),\\
g_a(x)&=1-\tfrac{25-24a}{18}\pi^2x^2+\tfrac{625-624a}{1944}\pi^4x^4+\mathcal O(x^6).
\end{align*}
Multiplying the first two and subtracting the third, the coefficient of $\pi^2x^2$ in $\varepsilon_a$ is $\frac16-4b+\frac{25-24a}{18}$, which vanishes for $b=\frac{7-6a}{18}$: this is how $b$ is chosen (Section \ref{sec:cons:cancel}). The coefficient of $\pi^4x^4$ is $\frac7{360}+\frac23b-\frac{625-624a}{1944}=-16\,d_2$, with $d_2=\frac{13-30a}{4860}$ as in the statement.
Since $(2\pi\imath x)^4=16\pi^4x^4$, we have obtained
\begin{equation}\label{eq:fake:symbol}
\varepsilon_a(x)=-d_2\,(2\pi\imath x)^4+\mathcal O(x^6).
\end{equation}
The functions $\varepsilon_a(x)$ and $\varepsilon_a(x)+d_2(2\pi\imath x)^4g_a(x)$ are bounded on $[-\frac12,\frac12]$, and they vanish at $x=0$ to the orders four and six, respectively (for the second one, use $g_a(x)=1+\mathcal O(x^2)$). By Lemma \ref{lemma:Mq}\ref{item:lemma:Mq:c}, with constants depending only on $a$,
\begin{equation}\label{eq:fake:bound}
\varepsilon_a\in\mathcal M_4([-\tfrac12,\tfrac12]),\qquad
\varepsilon_a+d_2(2\pi\imath\,\cdot)^4g_a\in\mathcal M_6([-\tfrac12,\tfrac12]).
\end{equation}

\step{proof of \eqref{eq:consIdT} and \eqref{eq:consIdTexp}.} We prove \eqref{eq:consIdTexp}; the proof of \eqref{eq:consIdT} is the same without the term in $d_2$. We split the left-hand side into the part with $\Fh\eta$ and the truncation error:
\begin{align*}
\{\psi_h,\Delta_h^b\Dh\eta\}-(\psi_h^\star,\eta)+d_2h^4(\psi_h^\star,\DD^4\eta)
&=\big[\{\psi_h,\Delta_h^b\Dh\eta\}-(\psi_h^\star,\Fh\eta)+d_2h^4(\psi_h^\star,\DD^4\Fh\eta)\big]\\
&\qquad-(\psi_h^\star,\eta-\Fh\eta)+d_2h^4\big(\psi_h^\star,\DD^4(\eta-\Fh\eta)\big).
\end{align*}
By \eqref{eq:fake:error}, and since $(\psi_h^\star,\DD^4\Fh\eta)=\sum_{n\in\LambdaN}g_a(nh)(2\pi\imath n)^4\overline{\widehat\psi_h(n)}\widehat\eta(n)$, the bracket is
\[
\sum_{n\in\LambdaN}\big[\varepsilon_a(nh)+d_2(2\pi\imath nh)^4g_a(nh)\big]\,\overline{\widehat\psi_h(n)}\,\widehat\eta(n).
\]
By \eqref{eq:fake:bound} and Lemma \ref{lemma:Mq}\ref{item:lemma:Mq:f} with $r=1$, for $t\in[4,6]$,
\[
\Big|\sum_{n\in\LambdaN}\big[\varepsilon_a(nh)+d_2(2\pi\imath nh)^4g_a(nh)\big]\,\overline{\widehat\psi_h(n)}\,\widehat\eta(n)\Big|
\le Ch^t\,\|\Fh\psi_h\|_{-1}\|\eta\|_{t+1}\le Ch^t\,\|\psi_h^\star\|_{-1}\|\eta\|_{t+1}.
\]
The two truncation terms are bounded by
\begin{align*}
|(\psi_h^\star,\eta-\Fh\eta)|&\le\|\psi_h^\star\|_{-1}\|\eta-\Fh\eta\|_1\le(2h)^t\|\psi_h^\star\|_{-1}\|\eta\|_{t+1},\\
h^4\big|\big(\psi_h^\star,\DD^4(\eta-\Fh\eta)\big)\big|&\le Ch^4\|\psi_h^\star\|_{-1}\|\eta-\Fh\eta\|_5\le Ch^t\|\psi_h^\star\|_{-1}\|\eta\|_{t+1}.
\end{align*}
Here we have used \eqref{eq:Hs} and the duality \eqref{eq:duality}; Lemma \ref{lemma:approx} for $\Fh$, with $(s,t)$ replaced by $(1,t+1)$ and $(5,t+1)$; and $\|\Fh\psi_h\|_{-1}\le\|\psi_h\|_{-1}\le C_a^{-1}\|\psi_h^\star\|_{-1}$ (Lemma \ref{lemma:separation}).

\step{proof of \eqref{eq:consIdS} and \eqref{eq:consIdSexp}.} The proof is the same, with the second identity of \eqref{eq:fake:error}, the test function $r_h^\star$ and the norm $\|\cdot\|_0$. Lemma \ref{lemma:Mq}\ref{item:lemma:Mq:f} is now applied with $r=0$:
\[
\Big|\sum_{n\in\LambdaN}\big[\varepsilon_a(nh)+d_2(2\pi\imath nh)^4g_a(nh)\big]\,\overline{\widehat r_h(n)}\,\widehat\eta(n)\Big|
\le Ch^t\,\|\Fh r_h\|_0\|\eta\|_t\le Ch^t\,\|r_h^\star\|_0\|\eta\|_t ,
\]
and the truncation terms are bounded by $\|r_h^\star\|_0\|\eta-\Fh\eta\|_0$ and $Ch^4\|r_h^\star\|_0\|\eta-\Fh\eta\|_4$, that is, by $Ch^t\|r_h^\star\|_0\|\eta\|_t$.
\end{proof}

\begin{proof}[Proof of Proposition \ref{prop:cons:idSS}]
As in the proof of Theorem \ref{th:cons:id}, the pairing $(r_h^\star,\Dh f)_h$ is diagonal in the central Fourier coefficients. We compute its discrete symbol and compare it with the discrete symbol $\sigma_b(nh)G(nh)$ of the fake inner products.

\step{the pairing in Fourier space.} Let $r_h\in S_h$ and $f\in H^0$. By \eqref{eq:pairingSS},
\[
(r_h^\star,\Dh f)_h=\{r_h,\Delta_h^b\bQh\Delta_h^{1/24}\Dh f\}.
\]
We follow the central Fourier coefficients from the inside out. The element $\Dh f\in S_h$ has the coefficients $\widehat f(n)$, and $\Delta_h^{1/24}\Dh f\in S_h$ the coefficients $\sigma_{1/24}(nh)\widehat f(n)$, where $\sigma_{1/24}$ is $\sigma_c$ with $c=\frac1{24}$. By Lemma \ref{lemma:bracketTS}\ref{item:lemma:bracketTS:a}, the element $\bQh\Delta_h^{1/24}\Dh f\in T_h$ has the coefficients $G(nh)\sigma_{1/24}(nh)\widehat f(n)$, and $\Delta_h^b$ multiplies them by $\sigma_b(nh)$. Lemma \ref{lemma:bracketTS}\ref{item:lemma:bracketTS:c}, conjugated as in \eqref{eq:fake:fourier}, gives
\[
(r_h^\star,\Dh f)_h=\sum_{n\in\LambdaN}\sigma_b(nh)\,\sigma_{1/24}(nh)\,G(nh)^2\,\overline{\widehat r_h(n)}\,\widehat f(n).
\]
Compared with \eqref{eq:fake:fourier}, the symbol has the additional factor $\sigma_{1/24}G$, which comes from the quadrature on the trial side.

\step{the symbol.} By \eqref{eq:nodal:taylor} (in the proof of Lemma \ref{lemma:corrinterp}) and $G(x)=1+\mathcal O(x^2)$, \eqref{eq:G:props},
\[
\sigma_{1/24}(x)\,G(x)^2-G(x)=G(x)\big(\sigma_{1/24}(x)\,G(x)-1\big)=\tfrac{17}{5760}(2\pi\imath x)^4+\mathcal O(x^6).
\]
The term in $x^2$ has canceled, which is the effect of $\Qm$. Let $\varepsilon_a=\sigma_bG-g_a$ be the symbol of \eqref{eq:fake:error}. Then
\[
g_a(x)-\sigma_b(x)\,\sigma_{1/24}(x)\,G(x)^2=-\varepsilon_a(x)-\sigma_b(x)\big(\sigma_{1/24}(x)\,G(x)^2-G(x)\big),
\]
and by \eqref{eq:fake:symbol} and $\sigma_b(x)=1+\mathcal O(x^2)$,
\[
g_a(x)-\sigma_b(x)\,\sigma_{1/24}(x)\,G(x)^2=\big(d_2-\tfrac{17}{5760}\big)(2\pi\imath x)^4+\mathcal O(x^6).
\]
As for \eqref{eq:fake:bound}, the two functions below are bounded on $[-\frac12,\frac12]$ and vanish at $x=0$ to the orders four and six (for the second one, use $g_a(x)=1+\mathcal O(x^2)$), so that, by Lemma \ref{lemma:Mq}\ref{item:lemma:Mq:c},
\begin{equation}\label{eq:idSS:bound}
\begin{aligned}
g_a-\sigma_b\,\sigma_{1/24}\,G^2&\in\mathcal M_4([-\tfrac12,\tfrac12]),\\
g_a-\sigma_b\,\sigma_{1/24}\,G^2+\big(\tfrac{17}{5760}-d_2\big)(2\pi\imath\,\cdot)^4g_a&\in\mathcal M_6([-\tfrac12,\tfrac12]).
\end{aligned}
\end{equation}

\step{the estimates.} We prove the second estimate; the first one is the same without the term in $h^4$. As in the proof of Theorem \ref{th:cons:id},
\begin{align*}
&(r_h^\star,f)-(r_h^\star,\Dh f)_h+\big(\tfrac{17}{5760}-d_2\big)h^4(r_h^\star,\DD^4f)\\
&\qquad=\sum_{n\in\LambdaN}\Big[g_a-\sigma_b\,\sigma_{1/24}\,G^2+\big(\tfrac{17}{5760}-d_2\big)(2\pi\imath\,\cdot)^4g_a\Big](nh)\,\overline{\widehat r_h(n)}\,\widehat f(n)\\
&\qquad\qquad+(r_h^\star,f-\Fh f)+\big(\tfrac{17}{5760}-d_2\big)h^4\big(r_h^\star,\DD^4(f-\Fh f)\big).
\end{align*}
By \eqref{eq:idSS:bound} and Lemma \ref{lemma:Mq}\ref{item:lemma:Mq:f} with $r=0$, the sum is bounded by
\[
Ch^t\|\Fh r_h\|_0\|f\|_t\le Ch^t\|r_h^\star\|_0\|f\|_t ,
\]
and the last two terms by $\|r_h^\star\|_0\|f-\Fh f\|_0+Ch^4\|r_h^\star\|_0\|f-\Fh f\|_4\le Ch^t\|r_h^\star\|_0\|f\|_t$. Here we have used Lemma \ref{lemma:approx} for $\Fh$ and Lemma \ref{lemma:separation} for $\|\Fh r_h\|_0\le\|r_h\|_0\le C_a^{-1}\|r_h^\star\|_0$.
\end{proof}

\begin{proof}[Proof of Proposition \ref{prop:cons:idSS:mu}]
The idea is to write the element $\bQh\Delta_h^{1/24}\Dh f$, on which the coefficient acts, as the samples of a trigonometric polynomial $g_h$ close to $f$. Then $\vartheta$ acts on $g_h$ by pointwise multiplication, and Theorem \ref{th:cons:id} applies to $\vartheta g_h$, up to an interpolation error.

\proofstep{The corrected interpolant.} Let $g_h:=\Th\Delta_h^{1/24}\Dh f$ be the corrected interpolant of Lemma \ref{lemma:corrinterp}. By its item \ref{item:lemma:corrinterp:a},
\begin{equation}\label{eq:idSSmu:Eg}
\bQh\Delta_h^{1/24}\Dh f=\Qh g_h=\Eh g_h ,
\end{equation}
and by its item \ref{item:lemma:corrinterp:b}, $\|g_h\|_t\le C\|f\|_t$, and $g_h-\Fh f$ satisfies \eqref{eq:corrinterp:est}.

\proofstep{The coefficient moves to the function.} Since $\bs\vartheta\delta_j=\vartheta(t_j)\delta_j$, $\bs\vartheta\Qh g_h=\Qh(\vartheta g_h)$. Moreover $\Qh=\Qh\Th$, and $\Qh=\Eh$ on $\Uh$, by \eqref{eq:DhFhQh}. Hence, by \eqref{eq:idSSmu:Eg}, the coefficient acts on $g_h$ through the interpolant:
\[
\bs\vartheta\,\bQh\Delta_h^{1/24}\Dh f=\bs\vartheta\Eh g_h=\Eh\Th(\vartheta g_h)=\Eh(\vartheta g_h)+\Eh v,\qquad v:=(\Th-\Fh)(\vartheta g_h)\in\Uh ,
\]
and
\[
(r_h^\star,\Dh f)_{\vartheta,h}=\{r_h,\Delta_h^b\Eh(\vartheta g_h)\}+\{r_h,\Delta_h^b\Eh v\}.
\]
The first term is the identity form of Theorem \ref{th:cons:id} applied to the smooth function $\vartheta g_h$. The second one is an interpolation error.

\proofstep{The interpolation error.} By \eqref{eq:consIdS} with $t=0$, $|\{r_h,\Delta_h^b\Eh v\}|\le C\|r_h^\star\|_0\|v\|_0$. For $t>\frac12$, \eqref{eq:interp:err} gives $\|v\|_0\le Ch^t\|\vartheta g_h\|_t\le Ch^t\|f\|_t$. For $t\in[0,\frac12]$ we use \eqref{eq:interp:err} with the exponent $1$ and the inverse inequality in $\Uh$:
\[
\|v\|_0\le Ch\|\vartheta g_h\|_1\le Ch\|g_h\|_1\le Ch^t\|g_h\|_t\le Ch^t\|f\|_t .
\]
In both cases,
\begin{equation}\label{eq:idSSmu:alias}
|\{r_h,\Delta_h^b\Eh(\Th-\Fh)(\vartheta g_h)\}|\le Ch^t\|r_h^\star\|_0\|f\|_t,\qquad t\ge0 .
\end{equation}

\proofstep{The main term.} Theorem \ref{th:cons:id}, estimates \eqref{eq:consIdS} and \eqref{eq:consIdSexp} with $\eta=\vartheta g_h$, together with \eqref{eq:idSSmu:alias}, gives, with $\|\vartheta g_h\|_t\le C\|g_h\|_t\le C\|f\|_t$,
\begin{alignat*}{2}
|(r_h^\star,\Dh f)_{\vartheta,h}-(r_h^\star,\vartheta g_h)|&\le Ch^t\|r_h^\star\|_0\|f\|_t,&\qquad&t\in[0,4],\\
|(r_h^\star,\Dh f)_{\vartheta,h}-(r_h^\star,\vartheta g_h)+d_2h^4(r_h^\star,\DD^4(\vartheta g_h))|&\le Ch^t\|r_h^\star\|_0\|f\|_t,&&t\in[4,6].
\end{alignat*}

\proofstep{Back to $f$.} For $t\in[0,4]$, by \eqref{eq:corrinterp:est} with $s=0$ and Lemma \ref{lemma:approx},
\[
|(r_h^\star,\vartheta(g_h-f))|\le\|r_h^\star\|_0\|\vartheta\|_\infty\big(\|g_h-\Fh f\|_0+\|\Fh f-f\|_0\big)\le Ch^t\|r_h^\star\|_0\|f\|_t ,
\]
which proves the first estimate. For $t\in[4,6]$, the second estimate of the main term has to be completed with two more, one for each term of $\mathrm P_\vartheta$.

\proofstep{The zero order term.} We write
\[
\begin{aligned}
(r_h^\star,\vartheta g_h)-(r_h^\star,\vartheta f)-\tfrac{17}{5760}h^4(r_h^\star,\vartheta\DD^4f)
&=\big(r_h^\star,\vartheta(g_h-\Fh f-\tfrac{17}{5760}h^4\DD^4\Fh f)\big)\\
&\quad+(r_h^\star,\vartheta(\Fh f-f))+\tfrac{17}{5760}h^4\big(r_h^\star,\vartheta\DD^4(\Fh f-f)\big).
\end{aligned}
\]
By the second bound of \eqref{eq:corrinterp:est} with $s=0$ and Lemma \ref{lemma:approx}, the three terms on the right are bounded by
\[
C\|r_h^\star\|_0\big(h^t+h^t+h^4\,h^{t-4}\big)\|f\|_t=Ch^t\|r_h^\star\|_0\|f\|_t .
\]

\proofstep{The term of order four.} This step replaces $g_h$ by $f$ in the term $d_2h^4(r_h^\star,\DD^4(\vartheta g_h))$ of the main term. We have
\[
h^4\big|(r_h^\star,\DD^4(\vartheta(g_h-f)))\big|\le Ch^4\|r_h^\star\|_0\|g_h-f\|_4\le Ch^t\|r_h^\star\|_0\|f\|_t ,
\]
as a consequence of the first bound of \eqref{eq:corrinterp:est} with $s=4$ and Lemma \ref{lemma:approx} for $\Fh f-f$.

Adding the three estimates gives the second bound of the proposition.
\end{proof}

\begin{proof}[Proof of Proposition \ref{prop:cons:idST:mu}]
Theorem \ref{th:cons:id} compares $\{r_h,\Delta_h^b\Eh w\}$ with $(r_h^\star,w)$ for any $w$, and we would like to apply it with $w=\vartheta\eta$. However, the element that is tested is $\bs\vartheta\Eh\eta$, not $\Eh(\vartheta\eta)$: the coefficient multiplies the deltas, not the function.

\proofstep{The coefficient moves to the function.} Since $\Eh\eta=\Qh\Fh\eta$, \eqref{eq:DhFhQh}, and $\bs\vartheta\delta_j=\vartheta(t_j)\delta_j$,
\[
\bs\vartheta\Eh\eta=\Qh(\vartheta\Fh\eta)=\Eh\Th(\vartheta\Fh\eta)=\Eh(\vartheta\eta)+\Eh\big(\vartheta(\Fh\eta-\eta)\big)+\Eh(\Th-\Fh)(\vartheta\Fh\eta),
\]
and therefore
\[
\{r_h,\Delta_h^b\bs\vartheta\Eh\eta\}=\{r_h,\Delta_h^b\Eh(\vartheta\eta)\}+\{r_h,\Delta_h^b\Eh(\vartheta(\Fh\eta-\eta))\}+\{r_h,\Delta_h^b\Eh(\Th-\Fh)(\vartheta\Fh\eta)\}.
\]
The first term is the one of Theorem \ref{th:cons:id} with $w=\vartheta\eta$: estimates \eqref{eq:consIdS} and \eqref{eq:consIdSexp}, with $\|\vartheta\eta\|_t\le C\|\eta\|_t$, give the two bounds of the proposition for it. The other two terms are errors of order $h^t$.

\proofstep{The truncation error.} By \eqref{eq:consIdS} with $t=0$ and by Lemma \ref{lemma:approx},
\begin{align*}
|\{r_h,\Delta_h^b\Eh(\vartheta(\Fh\eta-\eta))\}|&\le C\|r_h^\star\|_0\|\vartheta(\Fh\eta-\eta)\|_0\le C\|r_h^\star\|_0\|\Fh\eta-\eta\|_0\\
&\le Ch^t\|r_h^\star\|_0\|\eta\|_t,\qquad t\ge0 .
\end{align*}

\proofstep{The interpolation error.} The last term is the interpolation error of the proof of Proposition \ref{prop:cons:idSS:mu}, with $\Fh\eta\in\Uh$ in place of $g_h$ and $\|\Fh\eta\|_t\le\|\eta\|_t$ in place of $\|g_h\|_t\le C\|f\|_t$. It is bounded as in \eqref{eq:idSSmu:alias}, by $Ch^t\|r_h^\star\|_0\|\eta\|_t$ for $t\ge0$.

Adding the three bounds proves the proposition.
\end{proof}

\begin{proof}[Proof of Lemma \ref{lemma:quadstar:mu}]
The identity \eqref{eq:quadstar:mu} turns every pairing of $\psi_{\vartheta,h}^\star$ into the pairing \eqref{eq:pairingSS:mu} of $r_h^\star$ with the projection $\widetilde\eta_h$. Item \ref{item:lemma:quadstar:mu:a} then follows from Lemma \ref{lemma:quad}\ref{item:lemma:quad:a}, and item \ref{item:lemma:quadstar:mu:b} from a comparison of $\widetilde\eta_h$ with $\Dh\eta$ and from Proposition \ref{prop:cons:idSS:mu}. Throughout, $\bs c:=\mathrm M_b^{-1}\Qm\Dg{\overline\vartheta}\mathrm M_b\bs r_h$ is the coefficient vector of $s_{\vartheta,h}$, so that $\bQh s_{\vartheta,h}=h\sumN ic_i\delta_i$, and we use that, for $f_h\in S_h$ with coefficient vector $\bs f$,
\begin{equation}\label{eq:quadstar:mu:norm}
\|f_h\|_0^2=h\,|\bs f|^2=\sum_{n\in\LambdaN}G(nh)^2|\widehat f_h(n)|^2\le\tfrac{\pi^2}4\|\Fh f_h\|_0^2 ,
\end{equation}
where $|\cdot|$ is the Euclidean norm: the first two equalities are \eqref{eq:quad:parseval} and Lemma \ref{lemma:bracketTS}\ref{item:lemma:bracketTS:a}, and the bound is $G\le\frac\pi2$, \eqref{eq:G:props}.

\proofstep{The identity \eqref{eq:quadstar:mu}.} Since $\Delta_h^\star$ is self-adjoint and $(\delta_i,\Delta_h^\star\eta)=(\delta_i^\star,\eta)=\{\eta\}_i$,
\[
(\psi_{\vartheta,h}^\star,\eta)=(\bQh s_{\vartheta,h},\Delta_h^\star\eta)=h\sumN i\overline{c_i}\,\{\eta\}_i=h\,\bs c^*\avg{\eta}=\bs r_h^*\,h\mathrm M_b\Dg{\vartheta}\Qm\mathrm M_b^{-1}\avg{\eta},
\]
because $\mathrm M_b$ and $\Qm$ are real and symmetric. The right-hand side is $(r_h^\star,\widetilde\eta_h)_{\vartheta,h}$, \eqref{eq:pairingSS:mu}, since $\mathrm M_b^{-1}\avg\eta$ is the coefficient vector of $\widetilde\eta_h$.

\proofstep{Proof of \ref{item:lemma:quadstar:mu:a}.} The matrices $\mathrm M_b$ and $\Qm$ are circulant and symmetric, with eigenvalues $\sigma_b(nh)\in[1-4b,1]$ and $\sigma_{1/24}(nh)\in[\frac56,1]$, $n\in\LambdaN$, and $1-4b=\frac{12a-5}9\ge\frac19$ for $a\in(\frac12,1]$. Hence
\[
|\bs c|\le|\mathrm M_b^{-1}|\,|\Qm|\,|\Dg{\overline\vartheta}|\,|\mathrm M_b|\,|\bs r_h|\le9\,\|\vartheta\|_\infty\,|\bs r_h| ,
\]
that is, by \eqref{eq:quadstar:mu:norm} and Lemma \ref{lemma:separation},
\begin{equation}\label{eq:quadstar:mu:s}
\|s_{\vartheta,h}\|_0\le9\,\|\vartheta\|_\infty\|r_h\|_0\le C\|r_h^\star\|_0 .
\end{equation}
The symbol of $\Delta_h^\star$ is bounded by $1$, so that $\|\Delta_h^\star\eta\|_h\le\|\eta\|_h$ and $\|\Delta_h^\star\bQh s_{\vartheta,h}\|_{-1}\le\|\bQh s_{\vartheta,h}\|_{-1}$. Lemma \ref{lemma:quad}\ref{item:lemma:quad:a} with $f_h=s_{\vartheta,h}$ and \eqref{eq:quadstar:mu:s} give
\begin{align*}
|(\psi_{\vartheta,h}^\star,\eta)|&=|(\bQh s_{\vartheta,h},\Delta_h^\star\eta)|\le C\|s_{\vartheta,h}\|_0\|\Delta_h^\star\eta\|_h\le C\|r_h^\star\|_0\|\eta\|_h,\\
\|\psi_{\vartheta,h}^\star\|_{-1}&\le\|\bQh s_{\vartheta,h}\|_{-1}\le C\|s_{\vartheta,h}\|_0\le C\|r_h^\star\|_0 .
\end{align*}

\proofstep{The projection in Fourier variables.} Let $u:=\Delta_h^\star\eta$. The entries of $\avg\eta$ are $\{\eta\}_i=(\delta_i,\Delta_h^\star\eta)=u(t_i)$, so that the element $f_h\in S_h$ with coefficient vector $\avg\eta$ satisfies, by Lemma \ref{lemma:bracketTS}\ref{item:lemma:bracketTS:a} and \eqref{eq:DhFhQh},
\[
G(nh)\,\widehat f_h(n)=\widehat{\Qh u}(n)=\widehat{\Th u}(n)=g_a(nh)\,\widehat\eta(n)+\widehat w_h(n),\qquad w_h:=(\Th-\Fh)u\in\Uh,\quad n\in\LambdaN ,
\]
since $\Qh u=\Qh\Th u=\Eh\Th u$ and the symbol of $\Delta_h^\star$ is $g_a$. The matrix $\mathrm M_b^{-1}$ divides the central coefficients by $\sigma_b(nh)$ (it is the operator $(\Delta_h^b)^{-1}$ on $S_h$). Hence the central coefficients of $\widetilde\eta_h$ are
\[
\widehat{\widetilde\eta_h}(n)=\frac{g_a(nh)\,\widehat\eta(n)+\widehat w_h(n)}{\sigma_b(nh)\,G(nh)},\qquad n\in\LambdaN,\qquad\text{with}\qquad\|w_h\|_0\le Ch^t\|\eta\|_t\quad(t>\tfrac12),
\]
by \eqref{eq:interp:err} and $\|u\|_t\le\|\eta\|_t$. On the other hand, the central coefficients of $\Dh\eta$ and of $\Dh\DD^4\eta$ are $\widehat\eta(n)$ and $(2\pi\imath n)^4\widehat\eta(n)$, \eqref{eq:DhEh}. With $\varepsilon_a:=\sigma_bG-g_a$ as in \eqref{eq:fake:error}, and
\[
\rho:=-\frac{\varepsilon_a}{\sigma_bG},\qquad
\rho':=\rho-d_2(2\pi\imath\,\cdot)^4=-\frac{\varepsilon_a+d_2(2\pi\imath\,\cdot)^4\sigma_bG}{\sigma_bG},
\]
we obtain, for $n\in\LambdaN$,
\begin{equation}\label{eq:dataproj:fourier}
\begin{aligned}
\widehat{\widetilde\eta_h-\Dh\eta}(n)&=\rho(nh)\,\widehat\eta(n)+\frac{\widehat w_h(n)}{(\sigma_bG)(nh)},\\
\widehat{\widetilde\eta_h-\Dh(\eta+d_2h^4\DD^4\eta)}(n)&=\rho'(nh)\,\widehat\eta(n)+\frac{\widehat w_h(n)}{(\sigma_bG)(nh)} .
\end{aligned}
\end{equation}

\proofstep{The projection: the estimates.} We prove that, for $\eta\in H^t$,
\begin{equation}\label{eq:dataproj:est}
\begin{alignedat}{2}
\|\widetilde\eta_h-\Dh\eta\|_0&\le Ch^t\|\eta\|_t,&\qquad&t\in(\tfrac12,4],\\
\|\widetilde\eta_h-\Dh(\eta+d_2h^4\DD^4\eta)\|_0&\le Ch^t\|\eta\|_t,&&t\in[4,6].
\end{alignedat}
\end{equation}
The symbols in \eqref{eq:dataproj:fourier} satisfy
\[
\rho\in\mathcal M_4([-\tfrac12,\tfrac12]),\qquad\rho'\in\mathcal M_6([-\tfrac12,\tfrac12]),\qquad\frac1{\sigma_bG}\in\mathcal M_0([-\tfrac12,\tfrac12]) .
\]
Indeed, $\sigma_bG\ge1-4b\ge\frac19$ on $[-\frac12,\frac12]$, so $1/(\sigma_bG)$ is bounded by $9$; $\varepsilon_a\in\mathcal M_4$ by \eqref{eq:fake:bound}; and
\[
\varepsilon_a+d_2(2\pi\imath\,\cdot)^4\sigma_bG=\big[\varepsilon_a+d_2(2\pi\imath\,\cdot)^4g_a\big]+d_2(2\pi\imath\,\cdot)^4\varepsilon_a\in\mathcal M_6 ,
\]
the first bracket by \eqref{eq:fake:bound} and the second term by Lemma \ref{lemma:Mq}\ref{item:lemma:Mq:d} and \ref{item:lemma:Mq:a} ($\mathcal M_8\subset\mathcal M_6$). The products with $1/(\sigma_bG)$ stay in $\mathcal M_4$ and $\mathcal M_6$ by Lemma \ref{lemma:Mq}\ref{item:lemma:Mq:d}. Now \eqref{eq:dataproj:fourier} says that $\widetilde\eta_h-\Dh\eta$ and $\mathrm T_{\rho,h}\eta+\mathrm T_{1/(\sigma_bG),h}w_h$ have the same central coefficients, with the operators \eqref{eq:Mh} for $\Lambda=\LambdaN$. By \eqref{eq:quadstar:mu:norm} and Lemma \ref{lemma:Mq}\ref{item:lemma:Mq:f} with $s=0$,
\[
\|\widetilde\eta_h-\Dh\eta\|_0\le\tfrac\pi2\big(\|\mathrm T_{\rho,h}\eta\|_0+\|\mathrm T_{1/(\sigma_bG),h}w_h\|_0\big)\le\tfrac\pi2\big(Ch^t\|\eta\|_t+9\|w_h\|_0\big)\le Ch^t\|\eta\|_t
\]
for $t\in(\frac12,4]$,
and the same argument with $\rho'$ gives the second estimate for $t\in[4,6]$.

\proofstep{Proof of \ref{item:lemma:quadstar:mu:b}.} The pairing \eqref{eq:pairingSS:mu} is bounded in $L^2$: by \eqref{eq:quadstar:mu:norm} and Lemma \ref{lemma:separation},
\begin{equation}\label{eq:pairingSS:mu:bound}
|(r_h^\star,f_h)_{\vartheta,h}|=h\,|\bs r_h^*\mathrm M_b\Dg{\vartheta}\Qm\bs f_h|\le\|\vartheta\|_\infty\|r_h\|_0\|f_h\|_0\le C\|r_h^\star\|_0\|f_h\|_0\qquad\forall f_h\in S_h .
\end{equation}
For $t\in(\frac12,4]$, by \eqref{eq:quadstar:mu}, \eqref{eq:pairingSS:mu:bound} and the first estimate of \eqref{eq:dataproj:est},
\[
|(\psi_{\vartheta,h}^\star,\eta)-(r_h^\star,\Dh\eta)_{\vartheta,h}|=|(r_h^\star,\widetilde\eta_h-\Dh\eta)_{\vartheta,h}|\le Ch^t\|r_h^\star\|_0\|\eta\|_t,
\]
and the first estimate of Proposition \ref{prop:cons:idSS:mu} compares $(r_h^\star,\Dh\eta)_{\vartheta,h}$ with $(r_h^\star,\vartheta\eta)$. This proves the first estimate of \ref{item:lemma:quadstar:mu:b}.

For $t\in[4,6]$ we write
\[
(\psi_{\vartheta,h}^\star,\eta)=(r_h^\star,\Dh\eta)_{\vartheta,h}+d_2h^4(r_h^\star,\Dh\DD^4\eta)_{\vartheta,h}+\big(r_h^\star,\widetilde\eta_h-\Dh(\eta+d_2h^4\DD^4\eta)\big)_{\vartheta,h}=:T_1+T_2+T_3 .
\]
By \eqref{eq:pairingSS:mu:bound} and the second estimate of \eqref{eq:dataproj:est}, $|T_3|\le Ch^t\|r_h^\star\|_0\|\eta\|_t$. By the second estimate of Proposition \ref{prop:cons:idSS:mu},
\[
|T_1-(r_h^\star,\vartheta\eta)-h^4(r_h^\star,\mathrm P_\vartheta\eta)|\le Ch^t\|r_h^\star\|_0\|\eta\|_t ,
\]
and by its first estimate, applied to $\DD^4\eta\in H^{t-4}$ with $t-4\in[0,2]$,
\[
|T_2-d_2h^4(r_h^\star,\vartheta\DD^4\eta)|\le Ch^4h^{t-4}\|r_h^\star\|_0\|\DD^4\eta\|_{t-4}\le Ch^t\|r_h^\star\|_0\|\eta\|_t .
\]
Adding the three bounds, and since $\mathrm P_\vartheta+d_2\vartheta\DD^4=\mathrm P_\vartheta'$, the second estimate of \ref{item:lemma:quadstar:mu:b} follows.

\proofstep{Proof of \ref{item:lemma:quadstar:mu:c}.} The proof of Lemma \ref{lemma:quadstar}\ref{item:lemma:quadstar:c} only uses that the test element is $\Delta_h^\star\bQh f_h$ with $f_h\in S_h$ and $\|f_h\|_0\le C\|r_h^\star\|_0$. Here $f_h=s_{\vartheta,h}$, and \eqref{eq:quadstar:mu:s} is that bound.
\end{proof}

\begin{proof}[Proof of Corollary \ref{cor:cons:log:mu}]
The proof is that of Theorem \ref{th:cons:log:S}, with Lemma \ref{lemma:quadstar:mu} in place of Lemma \ref{lemma:quadstar} and with $\psi_{\vartheta,h}^\star$ in place of $\psi_h^\star$. We write it for the top value $t=5$ of \eqref{eq:consCexp4:mu} and \eqref{eq:consDexp4:mu}; \ref{R1}--\ref{R2} give the other estimates. Let $\eta_h\in\Uh$.

\proofstep{Form \eqref{eq:formD:mu}.} We split
\begin{align*}
(r_h^\star,\vartheta\AA\eta_h)&-\{\psi_{\vartheta,h}^\star,\AA\bQh\Delta_h^{1/24}\Dh\eta_h\}+h^3(r_h^\star,\vartheta\PA\eta_h)+h^4\big(r_h^\star,(\mathrm P_\vartheta'\AA+\tfrac{17}{5760}\vartheta\AA\DD^4)\eta_h\big)\\
&=\big[(r_h^\star,\vartheta\AA\eta_h)-(\psi_{\vartheta,h}^\star,\AA\eta_h)+h^4(r_h^\star,\mathrm P_\vartheta'\AA\eta_h)\big]\\
&\qquad+\big[(\psi_{\vartheta,h}^\star,\AA\eta_h)-\{\psi_{\vartheta,h}^\star,\AA\bQh\Delta_h^{1/24}\Dh\eta_h\}\\
&\qquad\qquad+h^3(\psi_{\vartheta,h}^\star,\PA\eta_h)+\tfrac{17}{5760}h^4(\psi_{\vartheta,h}^\star,\AA\DD^4\eta_h)\big]\\
&\qquad+h^3\big[(r_h^\star,\vartheta\PA\eta_h)-(\psi_{\vartheta,h}^\star,\PA\eta_h)\big]\\
&\qquad+\tfrac{17}{5760}h^4\big[(r_h^\star,\vartheta\AA\DD^4\eta_h)-(\psi_{\vartheta,h}^\star,\AA\DD^4\eta_h)\big]\\
&=:E_1+E_2+E_3+E_4 .
\end{align*}
By Lemma \ref{lemma:quadstar:mu}\ref{item:lemma:quadstar:mu:b}, second estimate with $t=5$, and since $\AA$ gains one derivative,
\[
|E_1|\le Ch^5\|r_h^\star\|_0\|\AA\eta_h\|_5\le Ch^5\|r_h^\star\|_0\|\eta_h\|_4 .
\]
The term $E_2$ is \eqref{eq:consBexp4} with the test element $\psi_{\vartheta,h}^\star$, and Lemma \ref{lemma:quadstar:mu}\ref{item:lemma:quadstar:mu:a} gives
\[
|E_2|\le Ch^5\|\psi_{\vartheta,h}^\star\|_{-1}\|\eta_h\|_5\le Ch^5\|r_h^\star\|_0\|\eta_h\|_5 .
\]
The first estimate of Lemma \ref{lemma:quadstar:mu}\ref{item:lemma:quadstar:mu:b}, with $t=2$ and $t=1$, gives
\begin{alignat*}{2}
|E_3|&\le Ch^3\,h^2\|r_h^\star\|_0\|\PA\eta_h\|_2&&\le Ch^5\|r_h^\star\|_0\|\eta_h\|_4,\\
|E_4|&\le Ch^4\,h\|r_h^\star\|_0\|\AA\DD^4\eta_h\|_1&&\le Ch^5\|r_h^\star\|_0\|\eta_h\|_4 .
\end{alignat*}
This is \eqref{eq:consDexp4:mu} for $t=5$. The bound of the form follows from that of \eqref{eq:formB} in Proposition \ref{prop:cons:bound}, whose proof below uses only \eqref{eq:consB}, and from Lemma \ref{lemma:quadstar:mu}\ref{item:lemma:quadstar:mu:a}.

\proofstep{Form \eqref{eq:formC:mu}.} In the same way,
\begin{align*}
(r_h^\star,\vartheta\AA\eta_h)&-\{\psi_{\vartheta,h}^\star,\AA\Eh\eta_h\}+h^3(r_h^\star,\vartheta\PA\eta_h)+h^4(r_h^\star,\mathrm P_\vartheta'\AA\eta_h)\\
&=E_1+\big[(\psi_{\vartheta,h}^\star,\AA\eta_h)-\{\psi_{\vartheta,h}^\star,\AA\Eh\eta_h\}+h^3(r_h^\star,\vartheta\PA\eta_h)\big],
\end{align*}
with $E_1$ as before, and the bracket is \eqref{eq:key:Smu}. Both are bounded by $Ch^5\|r_h^\star\|_0\|\eta_h\|_4$, which is \eqref{eq:consCexp4:mu} for $t=5$. The bound of the form follows from that of \eqref{eq:formC} in Proposition \ref{prop:cons:bound} and Lemma \ref{lemma:quadstar:mu}\ref{item:lemma:quadstar:mu:a}, as for \eqref{eq:formD:mu}.
\end{proof}

\begin{proof}[Proof of Proposition \ref{prop:cons:bound}]
The five logarithmic forms are compared with the exact pairing of the test function with $\AA$ applied to the Fourier truncation of the discrete argument, using the lowest order consistency estimates ($t=0$) and the identities $\Dh\Fh=\Dh$, $\Eh\Fh=\Eh$ of \eqref{eq:DhFhQh}. The exact pairing is then bounded by the mapping properties of $\AA$ and, where needed, by an inverse inequality in $\Uh$. The fake inner products are bounded directly.

\proofstep{Forms with a quadrature on at least one side.} For \eqref{eq:formB}, by \eqref{eq:consB} with $t=0$ applied to $\Fh f_h$ and $\AA:H^0\to H^1$,
\begin{align*}
|\{\psi_h^\star,\AA\bQh\Delta_h^{1/24}f_h\}|&\le\big|\{\psi_h^\star,\AA\bQh\Delta_h^{1/24}\Dh\Fh f_h\}-(\psi_h^\star,\AA\Fh f_h)\big|+|(\psi_h^\star,\AA\Fh f_h)|\\
&\le C\|\psi_h^\star\|_{-1}\|\Fh f_h\|_0\le C\|\psi_h^\star\|_{-1}\|f_h\|_0 .
\end{align*}
In the same way, \eqref{eq:consC} with $t=0$ and $\AA:H^{-1}\to H^0$ give
\[
|\{\bQh^\star\Delta_h^{1/24}r_h^\star,\AA\eta_h\}|\le C\|r_h^\star\|_0\|\Fh\eta_h\|_{-1}\le C\|r_h^\star\|_0\|\eta_h\|_{-1},
\]
and \eqref{eq:consD} with $t=0$ and $\AA:H^0\to H^1$ give
\[
|\{\bQh^\star\Delta_h^{1/24}r_h^\star,\AA\bQh\Delta_h^{1/24}f_h\}|\le C\|r_h^\star\|_0\|\Fh f_h\|_0\le C\|r_h^\star\|_0\|f_h\|_0 .
\]

\proofstep{Forms with Dirac deltas on both sides.} For \eqref{eq:formA}, by \eqref{eq:consA} with $t=0$ applied to $\Fh\eta_h$,
\begin{align*}
|\{\psi_h^\star,\AA\eta_h\}|&\le\big|\{\psi_h^\star,\AA\Eh\Fh\eta_h\}-(\psi_h^\star,\AA\Fh\eta_h)\big|+|(\psi_h^\star,\AA\Fh\eta_h)|\\
&\le C\|\psi_h^\star\|_{-1}\|\Fh\eta_h\|_0\le Ch^{-1}\|\psi_h^\star\|_{-1}\|\eta_h\|_{-1},
\end{align*}
by the inverse inequality $\|\Fh\eta_h\|_0\le(2h)^{-1}\|\Fh\eta_h\|_{-1}$ in $\Uh$. For \eqref{eq:formE}, by \eqref{eq:consE} with $t=0$,
\begin{align*}
|\{\DD r_h^\star,\AA\DD f_h\}|&\le\big|\{\DD r_h^\star,\AA\DD\Dh\Fh f_h\}-(\DD r_h^\star,\AA\DD\Fh f_h)\big|+|(\DD r_h^\star,\AA\DD\Fh f_h)|\\
&\le C\|r_h^\star\|_0\|\Fh f_h\|_1\le Ch^{-1}\|r_h^\star\|_0\|f_h\|_0 .
\end{align*}

\proofstep{The fake inner products.} Let $\psi_h=\sumN i\psi_i\delta_i$ and $f_h=\sumN jf_j\chi_j$. By \eqref{eq:fakeform:TS},
\[
\{\psi_h,\Delta_h^bf_h\}=\bs\psi_h^*\mathrm M_b\bs f_h ,
\]
where $\mathrm M_b$ is the symmetric circulant matrix of $\Delta_h^b$ acting on the coefficients. Its eigenvalues are $\sigma_b(nh)\in[1-4b,1]\subset(0,1]$, $n\in\LambdaN$. Hence
\[
|\{\psi_h,\Delta_h^bf_h\}|\le\|\bs\psi_h\|_2\|\bs f_h\|_2 .
\]
The two Euclidean norms are bounded by Sobolev norms. First, $\|\bs f_h\|_2=h^{-1/2}\|f_h\|_0$. Second, let $r_h:=h^{-1}\sumN i\psi_i\chi_i\in S_h$, so that
\[
\bQh r_h=\psi_h,\qquad \|r_h\|_0^2=h^{-1}\|\bs\psi_h\|_2^2 .
\]
Lemma \ref{lemma:quad}\ref{item:lemma:quad:a} states that $2h\|r_h\|_0\le\|\bQh r_h\|_{-1}$, that is,
\[
\|\bs\psi_h\|_2\le\tfrac12h^{-1/2}\|\psi_h\|_{-1}.
\]
Therefore, with Lemma \ref{lemma:separation},
\[
|\{\psi_h,\Delta_h^bf_h\}|\le\tfrac12h^{-1}\|\psi_h\|_{-1}\|f_h\|_0\le Ch^{-1}\|\psi_h^\star\|_{-1}\|f_h\|_0 .
\]
The second fake inner product is the conjugate of the first with the roles exchanged,
\[
\{r_h,\Delta_h^b\eta_h\}=\overline{\{\eta_h,\Delta_h^br_h\}},
\]
and the same bound follows with $\|r_h\|_0\le C_a^{-1}\|r_h^\star\|_0$. Finally, by \eqref{eq:pairingSS},
\[
(r_h^\star,f_h)_h=\bs r_h^*\,h\mathrm M_b\Qm\bs f_h .
\]
The matrices $\mathrm M_b$ and $\Qm$ are symmetric circulant matrices with eigenvalues in $(0,1]$, and $\|\bs r_h\|_2=h^{-1/2}\|r_h\|_0$. Hence
\[
|(r_h^\star,f_h)_h|\le h\|\bs r_h\|_2\|\bs f_h\|_2=\|r_h\|_0\|f_h\|_0\le C_a^{-1}\|r_h^\star\|_0\|f_h\|_0 .
\]
No inverse inequality is needed here, because the quadrature acts on both sides.
\end{proof}

\paragraph{Consistency is not convergence.} Theorems \ref{th:cons:log:T}--\ref{th:cons:id} compare a computable form with the exact pairing it replaces \emph{when the form is applied to the projection $\Eh\eta$ or $\Dh\eta$ of a smooth function}. They say nothing yet about the discrete solution: the discrete forms are not uniformly bounded in the natural norms (Proposition \ref{prop:cons:bound} and Remark \ref{rem:cons:hinv}), and no Strang-type lemma applies without an inf-sup condition for the discrete forms. The consistency expansions become \emph{error} expansions only when combined with the stability of Section \ref{sec:stab}; this is Theorem \ref{th:conv:abstract}, and the difficulty is entirely in the inf-sup conditions.

\section{From consistency and stability to error expansions}\label{sec:conv:abstract}

Stability and consistency are combined once, in abstract form: an inf-sup condition, a consistency expansion and an expansion of the right-hand side give an error estimate \emph{and} an asymptotic error expansion (Theorem \ref{th:conv:abstract}). The elementary facts that transfer the estimates to potentials and nodal values follow (Lemma \ref{lemma:conv:transfer}, Corollary \ref{cor:conv:transfer}). The stability theorems are proved in Section \ref{sec:stab}, and the generic equations are treated in Section \ref{sec:conv}.

\paragraph{Setting.} In this section and in Section \ref{sec:conv}, $X_h\in\{T_h,S_h\}$ is the trial space and $Y_h^\star\in\{T_h^\star,S_h^\star\}$ the test space of one of the schemes of Section \ref{sec:method}. The \emph{natural norms} on the trial and the test space are
\begin{alignat*}{2}
\|\cdot\|_X&:=\|\cdot\|_{-1}\ \text{ if }X_h=T_h,&\qquad \|\cdot\|_X&:=\|\cdot\|_0\ \text{ if }X_h=S_h,\\
\|\cdot\|_{Y^\star}&:=\|\cdot\|_{-1}\ \text{ if }Y_h^\star=T_h^\star,&\qquad \|\cdot\|_{Y^\star}&:=\|\cdot\|_0\ \text{ if }Y_h^\star=S_h^\star .
\end{alignat*}
The map $\Pi_h:\dist\to X_h$ is the Fourier-matching projection on the trial space ($\Pi_h=\Eh$ if $X_h=T_h$, $\Pi_h=\Dh$ if $X_h=S_h$). We are given an operator $\AA\in\PDO(p)$, $p\in\Z$, that is an isomorphism from $H^s$ onto $H^{s-p}$ for every $s\in\R$, so that $\AA^{-1}\in\PDO(-p)$. We are also given a datum $\beta$ and an operator $\mathrm B$, in $\PDO(p')$ for some $p'\in\Z$, applied to it: $\mathrm B=\II$ in the indirect formulations, and an operator of the equation in the direct ones (Section \ref{sec:conv:direct}). The continuous problem is
\begin{equation}\label{eq:abstract:cont}
\AA u=\mathrm B\beta,\qquad\text{with exact solution }u=\AA^{-1}\mathrm B\beta .
\end{equation}
Its discretization is given by a discrete sesquilinear form $a_h:Y_h^\star\times X_h\to\C$ and a discrete right-hand side $\ell_h:Y_h^\star\to\C$. The discrete problem is
\begin{equation}\label{eq:abstract:scheme}
u_h\in X_h,\qquad a_h(v_h^\star,u_h)=\ell_h(v_h^\star)\quad\forall v_h^\star\in Y_h^\star .
\end{equation}
We make three hypotheses. The first one is \emph{stability}: there exist $c>0$ and $h_0>0$ such that
\begin{equation}\tag{STAB}\label{hyp:S}
\sup_{0\ne v_h^\star\in Y_h^\star}\frac{|a_h(v_h^\star,w_h)|}{\|v_h^\star\|_{Y^\star}}\ge c\,\|w_h\|_X\qquad\forall w_h\in X_h,\quad h\le h_0 .
\end{equation}
An inf-sup condition gives, by itself, the unique solvability of the discrete problem and a bound of its solution, for every antilinear functional $\ell_h$ on $Y_h^\star$ in the right-hand side of \eqref{eq:abstract:scheme}. Problem \eqref{eq:abstract:scheme} is a square linear system, since $\dim X_h=\dim Y_h^\star=N$. For the test spaces this is Lemma \ref{lemma:stab:testfourier} below, which uses $a>\frac12$. If $\ell_h=0$, then \eqref{hyp:S} gives $\|u_h\|_X\le0$, that is, $u_h=0$: the system is injective, hence invertible. For general $\ell_h$, \eqref{hyp:S} applied to the solution gives, since $a_h(v_h^\star,u_h)=\ell_h(v_h^\star)$,
\begin{equation}\label{eq:abstract:solve}
\|u_h\|_X\le c^{-1}\sup_{0\ne v_h^\star\in Y_h^\star}\frac{|\ell_h(v_h^\star)|}{\|v_h^\star\|_{Y^\star}}.
\end{equation}
Besides \eqref{hyp:S}, the argument only uses that the two spaces have the same dimension. Hence it applies verbatim to an inf-sup condition with any other pair of norms. It is used in this form, in the scale $H^s$, in the proof of Theorem \ref{lemma:stab:pert}.

The second hypothesis is \emph{consistency with an asymptotic expansion}: there exist an integer $m\in\{3,4,5,6\}$, a regularity shift $r\in\{0,1\}$ and operators $\mathrm P_3,\ldots,\mathrm P_{m-1}$, independent of $h$ and possibly zero, with $\AA^{-1}\mathrm P_j\in\PDO(j)$, such that for all $t\in[0,m]$ and $w\in H^{t+r}$
\begin{equation}\tag{CONS}\label{hyp:C}
\Big|(v_h^\star,\AA w)-a_h(v_h^\star,\Pi_hw)+\sum_{3\le j<t}h^j\,(v_h^\star,\mathrm P_jw)\Big|\le C\,h^t\,\|v_h^\star\|_{Y^\star}\|w\|_{t+r}\qquad\forall v_h^\star\in Y_h^\star .
\end{equation}
The sum is empty for $t\le3$, where \eqref{hyp:C} is a plain consistency estimate; for $t\in(3,4]$ it contains the term $j=3$, for $t\in(4,5]$ the terms $j=3,4$, and so on. The third hypothesis concerns the \emph{right-hand side}: there exist $t_0\in\{0,1\}$, a second regularity shift $r'\in\{0,1,2\}$ and functions $\beta_j=\mathrm P_j'\beta$, $j=3,\ldots,m-1$, with $\mathrm P_j'$ independent of $h$, possibly zero and $\AA^{-1}\mathrm P_j'\in\PDO(j+r'-r)$, such that for $t\in[t_0,m]$
\begin{equation}\tag{RHS}\label{hyp:R}
\Big|\ell_h(v_h^\star)-(v_h^\star,\mathrm B\beta)-\sum_{3\le j<t}h^j\,(v_h^\star,\beta_j)\Big|\le C\,h^t\,\|v_h^\star\|_{Y^\star}\,\|\beta\|_{t+r'}\qquad\forall v_h^\star\in Y_h^\star .
\end{equation}
The functions $\beta_j$ play for the right-hand side the role of the $\mathrm P_jw$ in \eqref{hyp:C}, and the $\mathrm P_j'$ are operators of the same kind as the $\mathrm P_j$: differential operators, possibly composed with one of the operators of the equation. The conditions on the orders of $\AA^{-1}\mathrm P_j$ and $\AA^{-1}\mathrm P_j'$ say that the term in $h^j$ of the expansion costs $j$ derivatives, which bounds the coefficients of the expansion by the solution and the datum, \eqref{eq:rhoj:bound} below. The right-hand sides that occur, and the values of $t_0$, $r'$ and $\beta_j$ for each of them, are listed at the beginning of Section \ref{sec:conv} (indirect formulations) and in Lemma \ref{lemma:conv:rhs} (direct formulations).

\begin{theorem}[error estimates and error expansion]\label{th:conv:abstract}
Assume \eqref{hyp:S}, \eqref{hyp:C} and \eqref{hyp:R}. Then, for $h\le h_0$, problem \eqref{eq:abstract:scheme} is uniquely solvable. The functions
\begin{equation}\label{eq:rhoj}
\rho_j:=\AA^{-1}\big(\mathrm P_ju-\beta_j\big),\qquad j=3,\ldots,m-1,
\end{equation}
satisfy, for every $s\in\R$,
\begin{equation}\label{eq:rhoj:bound}
\|\rho_j\|_{s+r}\le C\big(\|u\|_{s+j+r}+\|\beta\|_{s+j+r'}\big),
\end{equation}
and the discrete solution satisfies, for every $t\in[t_0,m]$,
\begin{equation}\label{eq:abstract:expansion}
\Big\|u_h-\Pi_h\Big(u-\sum_{3\le j<t}h^j\rho_j\Big)\Big\|_X\le C\,h^t\,\big(\|u\|_{t+r}+\|\beta\|_{t+r'}\big).
\end{equation}
\end{theorem}

\begin{proof}
We first show that the scheme is uniquely solvable and prove the bound \eqref{eq:rhoj:bound}. Then we bound the error with respect to an auxiliary discrete function, and finally we replace the auxiliary terms by projections.

\step{unique solvability.} Problem \eqref{eq:abstract:scheme} is uniquely solvable for $h\le h_0$ by \eqref{hyp:S}, as shown before the statement.

\step{the bound \eqref{eq:rhoj:bound}.} It follows from the definition \eqref{eq:rhoj} and from the orders required in \eqref{hyp:C} and \eqref{hyp:R}, $\AA^{-1}\mathrm P_j\in\PDO(j)$ and $\AA^{-1}\mathrm P_j'\in\PDO(j+r'-r)$. Since $\beta_j=\mathrm P_j'\beta$,
\[
\|\rho_j\|_{s+r}\le\|\AA^{-1}\mathrm P_ju\|_{s+r}+\|\AA^{-1}\mathrm P_j'\beta\|_{s+r}\le C\|u\|_{s+j+r}+C\|\beta\|_{s+j+r'} .
\]

\step{the error equation.} Fix $t\in[t_0,m]$ and let
\[
J_t:=\{j\in\{3,\ldots,m-1\}\,:\,j<t\}.
\]
For $j\in J_t$ let $\rho_{j,h}\in X_h$ be the discrete solution with exact right-hand side $\AA\rho_j$,
\[
a_h(v_h^\star,\rho_{j,h})=(v_h^\star,\AA\rho_j)=(v_h^\star,\mathrm P_ju-\beta_j)\qquad\forall v_h^\star\in Y_h^\star,
\]
which exists and is unique by Step 1, since it is \eqref{eq:abstract:scheme} with the right-hand side $v_h^\star\mapsto(v_h^\star,\AA\rho_j)$ in place of $\ell_h$. For every $v_h^\star\in Y_h^\star$, using $\mathrm B\beta=\AA u$,
\begin{align*}
a_h\Big(v_h^\star,u_h-\Pi_hu+\sum_{j\in J_t}h^j\rho_{j,h}\Big)
&=\ell_h(v_h^\star)-a_h(v_h^\star,\Pi_hu)+\sum_{j\in J_t}h^j(v_h^\star,\mathrm P_ju-\beta_j)\\
&=\Big[\ell_h(v_h^\star)-(v_h^\star,\mathrm B\beta)-\sum_{j\in J_t}h^j(v_h^\star,\beta_j)\Big]\\
&\qquad+\Big[(v_h^\star,\AA u)-a_h(v_h^\star,\Pi_hu)+\sum_{j\in J_t}h^j(v_h^\star,\mathrm P_ju)\Big]=:T_1+T_2.
\end{align*}
By \eqref{hyp:R},
\[
|T_1|\le Ch^t\|v_h^\star\|_{Y^\star}\|\beta\|_{t+r'}.
\]
On the other hand, \eqref{hyp:C} with $w=u$ implies
\[
|T_2|\le Ch^t\|v_h^\star\|_{Y^\star}\|u\|_{t+r}.
\]
Hence \eqref{hyp:S} gives
\begin{equation}\label{eq:abstract:step1}
\Big\|u_h-\Pi_hu+\sum_{j\in J_t}h^j\rho_{j,h}\Big\|_X\le Ch^t\big(\|u\|_{t+r}+\|\beta\|_{t+r'}\big).
\end{equation}
\step{from $\rho_{j,h}$ to $\Pi_h\rho_j$.} Let $j\in J_t$. Since $3\le j<t\le m\le6$, we have $t-j\in(0,3]$. By the definition of $\rho_{j,h}$,
\[
a_h(v_h^\star,\rho_{j,h}-\Pi_h\rho_j)=(v_h^\star,\AA\rho_j)-a_h(v_h^\star,\Pi_h\rho_j)\qquad\forall v_h^\star\in Y_h^\star .
\]
The right-hand side is the consistency error of \eqref{hyp:C} with $w=\rho_j$ at the level $t-j\le3$, where the sum is empty:
\[
|(v_h^\star,\AA\rho_j)-a_h(v_h^\star,\Pi_h\rho_j)|\le Ch^{t-j}\|v_h^\star\|_{Y^\star}\|\rho_j\|_{t-j+r}.
\]
Hence, by \eqref{hyp:S},
\[
h^j\|\rho_{j,h}-\Pi_h\rho_j\|_X\le Ch^t\|\rho_j\|_{t-j+r}.
\]
The bound \eqref{eq:rhoj:bound} of Step 2, with $s=t-j$, gives
\[
h^j\|\rho_{j,h}-\Pi_h\rho_j\|_X\le Ch^t\big(\|u\|_{t+r}+\|\beta\|_{t+r'}\big),
\]
and the triangle inequality in \eqref{eq:abstract:step1} proves \eqref{eq:abstract:expansion}.
\end{proof}

\begin{remark}[what the theorem says]\label{rem:conv:abstract}
Theorem \ref{th:conv:abstract} is the main tool of the convergence analysis: every estimate of Sections \ref{sec:conv} and \ref{sec:helmholtz} is an instance of \eqref{eq:abstract:expansion} or of Corollary \ref{cor:conv:transfer} below, which is derived from it. Hypotheses \eqref{hyp:C} and \eqref{hyp:S} are provided by the consistency and stability results of Sections \ref{sec:cons} and \ref{sec:stab}, and \eqref{hyp:R} is checked in Section \ref{sec:conv} (by Lemma \ref{lemma:conv:rhs} for the direct formulations). Before applying it, we point out what it says and what it does not.
\begin{enumerate}[nosep,label=\textup{(\alph*)},ref=\textup{(\alph*)}]
\item\label{item:rem:conv:abstract:a} \emph{The leading term of the error.} The discrete solution approximates $\Pi_h(u-h^3\rho_3-h^4\rho_4-\cdots)$ with a higher order than $\Pi_hu$. The functions $\rho_j$ solve the \emph{same} integral equation with right-hand sides $\mathrm P_ju-\beta_j$. For the indirect formulations $\beta_3=0$ and $\rho_3=\AA^{-1}\mathrm P_3u$, where $\mathrm P_3$ is the differential operator of Table \ref{tab:conv:hyp}, built from \eqref{eq:PA}. Hence the leading term of the error is the solution of the boundary integral equation with a \emph{local} right-hand side computed from $u$.
\item\label{item:rem:conv:abstract:b} \emph{Orders.} An error expansion of order $h^t$ costs $t+r$ derivatives of the solution and $t+r'$ derivatives of the datum, as in a conforming method of order $t$. For the indirect formulations $\beta=\AA u$, and the bound is a Sobolev norm of the solution alone. In the direct formulations \ref{d1}, \ref{d3}, \ref{d4} and \ref{d5} of Lemma \ref{lemma:conv:rhs} the discrete right-hand side costs one more derivative of the datum.
\item\label{item:rem:conv:abstract:c} \emph{What is not used.} Only an inf-sup condition, a consistency expansion and an expansion of the right-hand side enter the proof. Neither the uniform boundedness of $a_h$ (which is not available for the forms with Dirac deltas on both sides and for the fake inner products, Proposition \ref{prop:cons:bound} and Remark \ref{rem:cons:hinv}) nor any approximation property of $X_h$ in the natural norm is needed. This is what makes the argument work for a method that is non-conforming on both sides.
\end{enumerate}
\end{remark}

\paragraph{From the natural norms to potentials and nodal values.} Theorem \ref{th:conv:abstract} measures the error in $\|\cdot\|_X$, the norm in which stability is proved. What one computes in practice, however, are discrete potentials at points away from $\Gamma$ and nodal values on $\Gamma$. A discrete potential is a pairing of the discrete density with a smooth function $\xi$, the kernel of the potential at the observation point:
\[
\text{$(\eta_h,\xi)$ for $\SL_h$}, \quad \text{$(\bQh\Delta_h^{1/24}f_h,\xi)$ for $\DL_h$.}
\]
The nodal values are, in $T_h$, the coefficients of $\eta_h=\sumN i\eta_i\delta_i$ divided by $h$, that is, $h^{-1}\eta_i$, and, in $S_h$, the coefficients of the postprocessed density $\Delta_h^{1/24}f_h$.

The next lemma collects what is needed to pass from $\|\cdot\|_X$ to these quantities. In it, $\Qh$ plays the role of an interpolant in $T_h$, and $\Delta_h^{1/24}$ that of a nodal postprocessing in $S_h$. Nothing in it is new: it restates results of Section \ref{sec:cons} (Lemmas \ref{lemma:approx}, \ref{lemma:quad} and \ref{lemma:nodal}) in the form used by Corollary \ref{cor:conv:transfer}.

\begin{lemma}[transfer]\label{lemma:conv:transfer}
There exists $C$ independent of $h$ such that:
\begin{enumerate}[nosep,label=\textup{(\alph*)},ref=\textup{(\alph*)}]
\item\label{item:lemma:conv:transfer:a} for 
\[ 
\psi_h=\sumN i\psi_i\delta_i\in T_h, \quad f_h=\sumN if_i\chi_i\in S_h,
\]
we have
\[
\max_i|\psi_i|\le\tfrac12h^{-1/2}\|\psi_h\|_{-1},\qquad \max_i|f_i|\le h^{-1/2}\|f_h\|_0,\qquad \|\Delta_h^{1/24}f_h\|_0\le\|f_h\|_0 ;
\]
\item\label{item:lemma:conv:transfer:b} for $t\ge1$, $\eta\in H^t$ and $\xi\in H^t$,
\[
\|\Qh\eta-\Eh\eta\|_{-1}\le Ch^t\|\eta\|_t,\qquad |(\Qh\eta-\eta,\xi)|\le Ch^t\|\eta\|_t\|\xi\|_t ;
\]
\item\label{item:lemma:conv:transfer:c} for $s\ge0$, $f\in H^1$ and $\xi\in H^s$,
\[
|(\Dh f-f,\xi)|\le Ch^{1+s}\|f\|_1\|\xi\|_s ;
\]
\item\label{item:lemma:conv:transfer:d} for $f\in H^1$,
\[
\max_i|(\Dh f)(t_i)|+\max_i|(\Delta_h^{1/24}\Dh f)(t_i)|\le C\|f\|_1,
\]
for $f\in H^s$ with $\frac12<s<\frac92$,
\[
\max_i\big|(\Delta_h^{1/24}\Dh f)(t_i)-f(t_i)\big|\le Ch^{s-1/2}\|f\|_s ,
\]
and for $f\in H^s$ with $\frac92<s<\frac{13}2$,
\[
\max_i\big|(\Delta_h^{1/24}\Dh f)(t_i)-f(t_i)-\tfrac{17}{5760}h^4(\DD^4f)(t_i)\big|\le Ch^{s-1/2}\|f\|_s .
\]
\end{enumerate}
\end{lemma}

\begin{proof}
All four items are consequences of results of Section \ref{sec:cons}: items \ref{item:lemma:conv:transfer:a}--\ref{item:lemma:conv:transfer:c} of Lemmas \ref{lemma:approx} and \ref{lemma:quad}, and item \ref{item:lemma:conv:transfer:d} is Lemma \ref{lemma:nodal}.

\proofstep{Proof of \ref{item:lemma:conv:transfer:a}, the coefficients in $T_h$.} Let
\[
r_h:=h^{-1}\sumN i\psi_i\chi_i\in S_h .
\]
Then $\bQh r_h=\psi_h$ and, since the $\chi_i$ have disjoint supports of length $h$,
\[
\|r_h\|_0^2=h\sumN i|h^{-1}\psi_i|^2=h^{-1}\sumN i|\psi_i|^2 .
\]
The lower bound in Lemma \ref{lemma:quad}\ref{item:lemma:quad:a}, $2h\|r_h\|_0\le\|\bQh r_h\|_{-1}=\|\psi_h\|_{-1}$, gives
\[
\max_i|\psi_i|^2\le\sumN i|\psi_i|^2=h\|r_h\|_0^2\le\tfrac14h^{-1}\|\psi_h\|_{-1}^2 .
\]

\proofstep{Proof of \ref{item:lemma:conv:transfer:a}, the coefficients in $S_h$.} For the same reason,
\[
\max_i|f_i|^2\le\sumN i|f_i|^2=h^{-1}\|f_h\|_0^2 .
\]
The operator $\Delta_h^{1/24}$ maps $f_h$ to $\sumN i\widetilde f_i\chi_i$, with
\[
\widetilde f_i:=\tfrac1{24}(f_{i-1}+22f_i+f_{i+1})\qquad(\text{indices modulo }N).
\]
Each $\widetilde f_i$ is a weighted mean of $f_{i-1}$, $f_i$, $f_{i+1}$, with weights $\frac1{24}$, $\frac{22}{24}$, $\frac1{24}$ that add up to one. By the convexity of $x\mapsto|x|^2$,
\[
|\widetilde f_i|^2\le\tfrac1{24}\big(|f_{i-1}|^2+22|f_i|^2+|f_{i+1}|^2\big).
\]
Adding over $i$, each $|f_i|^2$ appears with total weight one, so that
\[
\|\Delta_h^{1/24}f_h\|_0^2=h\sumN i|\widetilde f_i|^2\le h\sumN i|f_i|^2=\|f_h\|_0^2 .
\]

\proofstep{Proof of \ref{item:lemma:conv:transfer:b}.} The first estimate is the last one of Lemma \ref{lemma:approx}, with $s=-1$:
\[
\|\Qh\eta-\Eh\eta\|_{-1}\le Ch^t\|\eta\|_t,\qquad t>\tfrac12 .
\]
For the second one we use the duality \eqref{eq:duality} and Lemma \ref{lemma:quad}\ref{item:lemma:quad:b}:
\[
|(\Qh\eta-\eta,\xi)|\le\|\Qh\eta-\eta\|_{-t}\|\xi\|_t\le Ch^t\|\eta\|_t\|\xi\|_t .
\]

\proofstep{Proof of \ref{item:lemma:conv:transfer:c}.} The estimate of Lemma \ref{lemma:approx} for $\Dh$, with $(s,t)$ replaced by $(-s,1)$, is valid because $-s\le0<\frac12$:
\[
\|\Dh f-f\|_{-s}\le Ch^{1+s}\|f\|_1 .
\]
With the duality \eqref{eq:duality},
\[
|(\Dh f-f,\xi)|\le\|\Dh f-f\|_{-s}\|\xi\|_s\le Ch^{1+s}\|f\|_1\|\xi\|_s .
\]

\proofstep{Proof of \ref{item:lemma:conv:transfer:d}.} It is Lemma \ref{lemma:nodal}.
\end{proof}

\begin{corollary}[potentials and nodal values]\label{cor:conv:transfer}
Under the hypotheses of Theorem \ref{th:conv:abstract}, with $r=0$ if $X_h=T_h$ and $r=1$ if $X_h=S_h$ (as in all the applications), let
\[
w_t:=u-\sum_{3\le j<t}h^j\rho_j
\]
and
\begin{equation}\label{eq:Rt}
R_t:=\begin{cases}
\|u\|_{\lceil t\rceil}+\|\beta\|_{\lceil t\rceil+r'}, & \text{if $X_h=T_h$, $t>3$, $t\notin\Z$ and $\rho_{\lceil t\rceil-1}\ne0$},\\
\|u\|_{t+r}+\|\beta\|_{t+r'}, & \text{otherwise}.
\end{cases}
\end{equation}
Then:
\begin{enumerate}[nosep,label=\textup{(\alph*)},ref=\textup{(\alph*)}]
\item\label{item:cor:conv:transfer:a} If $X_h=T_h$ and $u_h=\sumN iu_i\delta_i$, then for $t\in[\max\{t_0,1\},m]$ and $\xi\in H^t$
\[
\|u_h-\Qh w_t\|_{-1}\le Ch^tR_t,\qquad
|(u_h,\xi)-(w_t,\xi)|\le Ch^tR_t\|\xi\|_t,
\]
and the nodal values satisfy, for the same $t$,
\begin{equation}\label{eq:transfer:nodal}
\max_i|h^{-1}u_i-w_t(t_i)|\le Ch^{t-3/2}R_t ;
\end{equation}
in particular, if $m\ge5$,
\[
\max_i|h^{-1}u_i-u(t_i)|\le Ch^3R_{9/2},\qquad
\max_i|h^{-1}u_i-u(t_i)+h^3\rho_3(t_i)|\le Ch^{7/2}R_5 .
\]
\item\label{item:cor:conv:transfer:b} If $X_h=S_h$, then for $t\in[\max\{t_0,1\},\min\{m,4\}]$ and $\xi\in H^t$
\[
|(\bQh\Delta_h^{1/24}u_h,\xi)-(w_t,\xi)|\le Ch^tR_t\|\xi\|_t ,
\]
and, if $m\ge4$,
\begin{align*}
\max_i\big|(\Delta_h^{1/24}u_h)(t_i)-u(t_i)\big|&\le Ch^3R_{7/2},\\
\max_i\big|(\Delta_h^{1/24}u_h)(t_i)-u(t_i)+h^3\rho_3(t_i)\big|&\le Ch^{7/2}R_4,
\end{align*}
and, if $m\ge5$,
\[
\max_i\big|(\Delta_h^{1/24}u_h)(t_i)-u(t_i)+h^3\rho_3(t_i)+h^4\rho_4(t_i)-\tfrac{17}{5760}h^4(\DD^4u)(t_i)\big|\le Ch^{9/2}R_5 .
\]
\end{enumerate}
\end{corollary}

\begin{proof}
We prove the estimates with $R_t$ replaced by
\begin{equation}\label{eq:Nt}
\widetilde R_t:=\|u\|_{t+r}+\|\beta\|_{t+r'}+\sum_{3\le j<t}\|\rho_j\|_{\max\{t-j+r,1\}},
\end{equation}
which can be smaller in particular cases (the proofs of Propositions \ref{prop:conv:direct:d1} and \ref{prop:conv:direct:d3} use it in this form). This is enough, because
\begin{equation}\label{eq:Nt:bound}
\widetilde R_t\le C\,R_t .
\end{equation}
We first prove \eqref{eq:Nt:bound}. Then we treat the two trial spaces in turn, first the potentials and then the nodal values.

\proofstep{Proof of \eqref{eq:Nt:bound}.} The first two terms of $\widetilde R_t$ are bounded by $R_t$ in both cases of \eqref{eq:Rt}. For $3\le j<t$ let $\sigma_j:=\max\{t-j+r,1\}$. The bound \eqref{eq:rhoj:bound} with $s=\sigma_j-r$ gives
\[
\|\rho_j\|_{\sigma_j}\le C\big(\|u\|_{\tau_j+r}+\|\beta\|_{\tau_j+r'}\big),\qquad \tau_j:=\sigma_j+j-r=\max\{t,j+1-r\} .
\]
If $r=1$, then $\tau_j=t$, because $j<t$. If $r=0$ and $j\le t-1$, then $\tau_j=t$ as well. In the remaining case, $r=0$ (that is, $X_h=T_h$), $t\notin\Z$ and $j=\lceil t\rceil-1$, we have $\tau_j=\lceil t\rceil$; if $\rho_j\ne0$, this is the first case of \eqref{eq:Rt}. Hence every nonzero term of the sum is bounded by $CR_t$, and \eqref{eq:Nt:bound} follows.

\proofstep{Proof of \ref{item:cor:conv:transfer:a}, the potentials.} Let $s_j:=\max\{t-j,1\}$, so that $j+s_j\ge t$ and $s_j\le t$. By Lemma \ref{lemma:conv:transfer}\ref{item:lemma:conv:transfer:b}, applied to $u$ with the index $t$ and to each $\rho_j$ with the index $s_j$,
\begin{align*}
\|\Eh w_t-\Qh w_t\|_{-1}&\le\|\Eh u-\Qh u\|_{-1}+\sum_{3\le j<t}h^j\|\Eh\rho_j-\Qh\rho_j\|_{-1}\\
&\le Ch^t\|u\|_t+C\sum_{3\le j<t}h^{j+s_j}\|\rho_j\|_{s_j}\le Ch^t\widetilde R_t .
\end{align*}
Estimate \eqref{eq:abstract:expansion} states that $\|u_h-\Eh w_t\|_{-1}\le Ch^t(\|u\|_t+\|\beta\|_{t+r'})\le Ch^t\widetilde R_t$. The triangle inequality gives the first estimate. For the second one we split
\[
(u_h-w_t,\xi)=(u_h-\Qh w_t,\xi)+(\Qh w_t-w_t,\xi).
\]
The first term is bounded by $\|u_h-\Qh w_t\|_{-1}\|\xi\|_1\le Ch^t\widetilde R_t\|\xi\|_t$. For the second one, Lemma \ref{lemma:conv:transfer}\ref{item:lemma:conv:transfer:b}, applied to $u$ and to each $\rho_j$ as before, gives
\[
|(\Qh w_t-w_t,\xi)|\le Ch^t\|u\|_t\|\xi\|_t+C\sum_{3\le j<t}h^{j+s_j}\|\rho_j\|_{s_j}\|\xi\|_{s_j}\le Ch^t\widetilde R_t\|\xi\|_t .
\]

\proofstep{Proof of \ref{item:cor:conv:transfer:a}, the nodal values.} The coefficients of $\Qh w_t$ are $hw_t(t_i)$. Hence Lemma \ref{lemma:conv:transfer}\ref{item:lemma:conv:transfer:a} and the first estimate give \eqref{eq:transfer:nodal}:
\[
\max_i|h^{-1}u_i-w_t(t_i)|\le\tfrac12h^{-3/2}\|u_h-\Qh w_t\|_{-1}\le Ch^{t-3/2}\widetilde R_t .
\]
For the last two estimates we take $t=\frac92$ and $t=5$ in \eqref{eq:transfer:nodal}, which are admissible since $m\ge5$. The differences
\[
w_{9/2}-u=-h^3\rho_3-h^4\rho_4,\qquad w_5-u+h^3\rho_3=-h^4\rho_4
\]
are bounded at the nodes with the Sobolev embedding, $h^j|\rho_j(t_i)|\le Ch^j\|\rho_j\|_1$, and $\|\rho_j\|_1\le \widetilde R_t$. This gives the two nodal estimates.

\proofstep{Proof of \ref{item:cor:conv:transfer:b}, the potentials.} We split
\[
(\bQh\Delta_h^{1/24}u_h-w_t,\xi)=E_1+E_2+E_3,
\]
with
\[
E_1:=(\bQh\Delta_h^{1/24}u_h-u_h,\xi),\qquad E_2:=(u_h-\Dh w_t,\xi),\qquad E_3:=(\Dh w_t-w_t,\xi).
\]
The three terms are bounded by
\begin{align*}
|E_1|&\le Ch^t\|u_h\|_0\|\xi\|_t,\\
|E_2|&\le\|u_h-\Dh w_t\|_0\|\xi\|_0\le Ch^t\widetilde R_t\|\xi\|_0,\\
|E_3|&\le Ch^t\|w_t\|_1\|\xi\|_{t-1}.
\end{align*}
Here we have used Lemma \ref{lemma:quad}\ref{item:lemma:quad:c}, the estimate of the corrected rule with $t\le4$, for $E_1$; \eqref{eq:abstract:expansion} for $E_2$; and Lemma \ref{lemma:conv:transfer}\ref{item:lemma:conv:transfer:c} with $s=t-1\ge0$ for $E_3$. It remains to bound $\|u_h\|_0$ and $\|w_t\|_1$ by $\widetilde R_t$. By \eqref{eq:abstract:expansion} at the level $t_0\le t$ and Lemma \ref{lemma:approx},
\[
\|u_h\|_0\le\|u_h-\Dh u\|_0+\|\Dh u\|_0\le Ch^{t_0}\big(\|u\|_{t_0+1}+\|\beta\|_{t_0+r'}\big)+C\|u\|_1\le C\widetilde R_t ,
\]
since $r=1$ for $X_h=S_h$, and, by the definition of $w_t$,
\[
\|w_t\|_1\le\|u\|_1+\sum_{3\le j<t}h^j\|\rho_j\|_1\le 2\widetilde R_t .
\]

\proofstep{Proof of \ref{item:cor:conv:transfer:b}, the nodal values.} By Lemma \ref{lemma:conv:transfer}\ref{item:lemma:conv:transfer:a} and \eqref{eq:abstract:expansion} with $t=\frac72$, which is admissible since $m\ge4$,
\[
\max_i\big|(\Delta_h^{1/24}u_h)(t_i)-(\Delta_h^{1/24}\Dh w_{7/2})(t_i)\big|\le h^{-1/2}\|u_h-\Dh w_{7/2}\|_0\le Ch^3\widetilde R_{7/2} .
\]
Since $w_{7/2}=u-h^3\rho_3$, Lemma \ref{lemma:conv:transfer}\ref{item:lemma:conv:transfer:d} gives
\begin{align*}
\big|(\Delta_h^{1/24}\Dh w_{7/2})(t_i)-u(t_i)\big|&\le\big|(\Delta_h^{1/24}\Dh u)(t_i)-u(t_i)\big|+h^3\big|(\Delta_h^{1/24}\Dh\rho_3)(t_i)\big|\\
&\le Ch^{7/2}\|u\|_4+Ch^3\|\rho_3\|_1 .
\end{align*}
Since $\|\rho_3\|_1\le \widetilde R_{7/2}$ and $\|u\|_4\le\|u\|_{9/2}\le \widetilde R_{7/2}$, this proves the first nodal estimate. For the second one we take $t=4$, which is admissible since $m\ge4$, so that $w_4=u-h^3\rho_3$ as well. As above,
\[
\max_i\big|(\Delta_h^{1/24}u_h)(t_i)-(\Delta_h^{1/24}\Dh w_4)(t_i)\big|\le h^{-1/2}\|u_h-\Dh w_4\|_0\le Ch^{7/2}\widetilde R_4 .
\]
Now Lemma \ref{lemma:conv:transfer}\ref{item:lemma:conv:transfer:d} is applied to $u$ with $s=4$ and to $\rho_3$ with $s=1$:
\[
\big|(\Delta_h^{1/24}\Dh w_4)(t_i)-w_4(t_i)\big|\le Ch^{7/2}\|u\|_4+Ch^{3}\,h^{1/2}\|\rho_3\|_1 .
\]
Since $w_4(t_i)=u(t_i)-h^3\rho_3(t_i)$ and $\|u\|_4+\|\rho_3\|_1\le2\widetilde R_4$, this proves the second nodal estimate. For the third one we take $t=5$, which is admissible since $m\ge5$, so that $w_5=u-h^3\rho_3-h^4\rho_4$ and, as above,
\[
\max_i\big|(\Delta_h^{1/24}u_h)(t_i)-(\Delta_h^{1/24}\Dh w_5)(t_i)\big|\le h^{-1/2}\|u_h-\Dh w_5\|_0\le Ch^{9/2}\widetilde R_5 .
\]
Lemma \ref{lemma:conv:transfer}\ref{item:lemma:conv:transfer:d} is now applied to $u$ with $s=5$, which produces the term in $h^4$, to $\rho_3$ with $s=2$ and to $\rho_4$ with $s=1$:
\begin{align*}
\big|(\Delta_h^{1/24}\Dh w_5)(t_i)-w_5(t_i)-\tfrac{17}{5760}h^4(\DD^4u)(t_i)\big|
&\le Ch^{9/2}\|u\|_5+Ch^3\,h^{3/2}\|\rho_3\|_2+Ch^4\,h^{1/2}\|\rho_4\|_1\\
&\le Ch^{9/2}\widetilde R_5 .
\end{align*}
Since $w_5(t_i)=u(t_i)-h^3\rho_3(t_i)-h^4\rho_4(t_i)$, this proves the third nodal estimate.
\end{proof}

\begin{remark}[extrapolation: the orders are integers]\label{rem:conv:extrap}
The expansion of Theorem \ref{th:conv:abstract} proceeds in integer powers $h^3,h^4,\ldots$ (the structure of the consistency expansions, Section \ref{sec:cons:cancel}, is inherited). Richardson extrapolation of two solutions computed with $h$ and $h/2$ cancels the term in $h^3$, and it is justified as far as Corollary \ref{cor:conv:transfer} carries the expansion. After one step, the corollary gives the following.
\begin{enumerate}[nosep,label=\textup{(\alph*)},ref=\textup{(\alph*)}]
\item\label{item:rem:conv:extrap:a} \emph{Potentials.} The second estimate of Corollary \ref{cor:conv:transfer}\ref{item:cor:conv:transfer:a} and the first one of Corollary \ref{cor:conv:transfer}\ref{item:cor:conv:transfer:b}, with $t=4$ (if $m\ge4$), give order four.
\item\label{item:rem:conv:extrap:b} \emph{Nodal values in $S_h$.} If $m\ge5$, the third nodal estimate of Corollary \ref{cor:conv:transfer}\ref{item:cor:conv:transfer:b} gives order four, with remainder $\mathcal O(h^{9/2})$ and with the term in $h^4$ written out. If $m=4$, only the second nodal estimate is available, and it gives order $\frac72$. This is the case of the hypersingular equation (Proposition \ref{prop:conv:hyp}): carrying its consistency expansion one term further would give $m=5$ and order four, by the same argument; we do not write it out.
\item\label{item:rem:conv:extrap:c} \emph{Nodal values in $T_h$.} The second nodal estimate of Corollary \ref{cor:conv:transfer}\ref{item:cor:conv:transfer:a} gives order $\frac72$. In the applications of Section \ref{sec:conv}, $m=5$, and the remainder of \eqref{eq:abstract:expansion} with $t=5$ is $\mathcal O(h^5)$ in $H^{-1}$. Reading the nodal values from it costs $h^{-3/2}$: $h^{-1/2}$ from the inverse inequality of Lemma \ref{lemma:conv:transfer}\ref{item:lemma:conv:transfer:a}, and $h^{-1}$ from the factor that turns the coefficients into nodal values. This leaves $\mathcal O(h^{7/2})$, half an order below four. In general, \eqref{eq:transfer:nodal} with $t=m$ gives the remainder $\mathcal O(h^{m-3/2})$, so that order four after one step would need $m\ge6$.
\end{enumerate}
In the cases where the corollary only gives $\frac72$, this is a limitation of the argument, not of deltaBEM: the experiments of Section \ref{sec:num} show order at least four after one step for all the nodal values. Further steps of extrapolation are justified in the same way, with longer expansions, which we do not write out.
\end{remark}

\section{Stability}\label{sec:stab}

This section proves the inf-sup conditions \eqref{hyp:S} of deltaBEM, stated in Section \ref{sec:conv:abstract} (p.~\pageref{hyp:S}): for the fake inner products (identity), for the logarithmic forms and for the hypersingular form, in the whole scale $H^s$ with $s$ in a half line. The strategy is the same in the three cases: (i) a model operator with constant coefficients, whose discrete form can be computed in Fourier space thanks to the aliasing structure of the discrete spaces, and for which the inf-sup condition reduces to the positivity of an explicit function of $nh$; (ii) a perturbation argument, which uses the stability of the model form \emph{in the scale} $H^s$ together with the consistency estimates of Section \ref{sec:cons} to absorb compact perturbations; (iii) for variable coefficients, a discrete change of variables. The positivity of the function in (i) is one of the places where the mixing parameter $a>\frac12$ enters the stability analysis, and it is proved in Appendix \ref{app:F}.

All the stability results are stated as inf-sup conditions. For a discrete form $a_h$ on $Y_h^\star\times X_h$ and two norms, the condition
\[
\inf_{0\ne w_h\in X_h}\sup_{0\ne v_h^\star\in Y_h^\star}\frac{|a_h(v_h^\star,w_h)|}{\|w_h\|_X\|v_h^\star\|_{Y^\star}}\ge c
\]
is equivalent to
\[
\sup_{0\ne v_h^\star\in Y_h^\star}\frac{|a_h(v_h^\star,w_h)|}{\|v_h^\star\|_{Y^\star}}\ge c\,\|w_h\|_X\qquad\forall w_h\in X_h,
\]
which is the form of \eqref{hyp:S} and the one used in the proofs.

Table \ref{tab:stab:map} is the index of this section: for each operator, the spaces, the norms, the range of $s$, the result that proves the inf-sup condition, and the method of proof. The index of the test norm is shifted by one for the identity, $\|\Delta_h^\star\psi_h\|_{s-1}$ and $\|\Delta_h^\star r_h\|_{s+1}$, and not shifted for $\VV$ and $\WW$, $\|\psi_h^\star\|_s$ and $\|r_h^\star\|_s$. This is the order of each operator: for the identity, the pairing of $H^s$ with $H^{-s}$ is replaced by that of $H^s$ with $H^{s\mp1}$, and the estimate holds for $s<\frac12$ on $T_h^\star\times S_h$ and for $s<-\frac12$ on $S_h^\star\times T_h$; for $\VV\in\PDO(-1)$ and $\WW\in\PDO(1)$ the two norms of the inf-sup condition carry the same index $s$. The ranges of $s$ match those of the consistency estimates of Table \ref{tab:cons:map}, which the perturbation arguments use. The intermediate results, for the model operators and for a constant leading coefficient, are included because the error analysis of Section \ref{sec:conv:abstract} only needs the final rows, whereas the proofs of Section \ref{sec:helmholtz} occasionally use the intermediate ones.

\begin{table}
\centering\footnotesize
\setlength{\tabcolsep}{4pt}
\begin{tabular}{@{}lllllll@{}}
\toprule
Operator & Test $\times$ trial & Form & Norms (trial, test) & $s$ & Result & Method\\
\midrule
$\II$ & $T_h^\star\times S_h$ & \eqref{eq:fakeform:TS} & \begin{tabular}[t]{@{}l@{}}$\|f_h\|_s$\\$\|\Delta_h^\star\psi_h\|_{s-1}$\end{tabular} & $<\frac12$ & \begin{tabular}[t]{@{}l@{}}Th.~\ref{th:stab:id}\\\eqref{eq:stab:id:a}\end{tabular} & Fourier\\
$\II$ & $S_h^\star\times T_h$ & \eqref{eq:fakeform:ST} & \begin{tabular}[t]{@{}l@{}}$\|\eta_h\|_s$\\$\|\Delta_h^\star r_h\|_{s+1}$\end{tabular} & $<-\frac12$ & \begin{tabular}[t]{@{}l@{}}Th.~\ref{th:stab:id}\\\eqref{eq:stab:id:b}\end{tabular} & Fourier\\
$\II+\AA$ & $T_h^\star\times S_h$ & \begin{tabular}[t]{@{}l@{}}\eqref{eq:fakeform:TS}\\\eqref{eq:formB}\end{tabular} & \begin{tabular}[t]{@{}l@{}}$\|f_h\|_s$\\$\|\Delta_h^\star\psi_h\|_{s-1}$\end{tabular} & $<\frac12$ & \begin{tabular}[t]{@{}l@{}}Th.~\ref{th:stab:id:pert}\\\eqref{eq:stab:id:pert:a}\end{tabular} & perturbation\\
$\II+\AA$ & $S_h^\star\times T_h$ & \begin{tabular}[t]{@{}l@{}}\eqref{eq:fakeform:ST}\\\eqref{eq:formC}\end{tabular} & \begin{tabular}[t]{@{}l@{}}$\|\eta_h\|_s$\\$\|\Delta_h^\star r_h\|_{s+1}$\end{tabular} & $<-\frac12$ & \begin{tabular}[t]{@{}l@{}}Th.~\ref{th:stab:id:pert}\\\eqref{eq:stab:id:pert:b}\end{tabular} & perturbation\\
$\II+\bs\vartheta\AA$ & $S_h^\star\times T_h$ & \begin{tabular}[t]{@{}l@{}}\eqref{eq:fakeform:ST}\\\eqref{eq:formC:mu}\end{tabular} & \begin{tabular}[t]{@{}l@{}}$\|\eta_h\|_s$\\$\|\Delta_h^\star r_h\|_{s+1}$\end{tabular} & $<-\frac12$ & Cor.~\ref{cor:stab:id:pert:mu} & perturbation\\
\midrule
$\VV_0$ (model) & $T_h^\star\times T_h$ & \eqref{eq:formA} & \begin{tabular}[t]{@{}l@{}}$\|\eta_h\|_s$\\$\|\psi_h^\star\|_s$\end{tabular} & $<-\frac12$ & Th.~\ref{th:stab:log:model} & Fourier, $F(a,\cdot)>0$\\
$\VV$ & $T_h^\star\times T_h$ & \eqref{eq:formA} & \begin{tabular}[t]{@{}l@{}}$\|\eta_h\|_s$\\$\|\psi_h^\star\|_s$\end{tabular} & $<-\frac12$ & Th.~\ref{th:stab:log} & \begin{tabular}[t]{@{}l@{}}perturbation,\\$a_1$ factored out\end{tabular}\\
\midrule
$\WW_0$ (model) & $S_h^\star\times S_h$ & \eqref{eq:omegah} & \begin{tabular}[t]{@{}l@{}}$\|f_h\|_s$\\$\|r_h^\star\|_s$\end{tabular} & $<\frac12$ & Prop.~\ref{prop:stab:hyp:model} & \begin{tabular}[t]{@{}l@{}}$\mathrm L_h$ reduces\\to $\VV_0$\end{tabular}\\
$\WW$, $a_1$ constant & $S_h^\star\times S_h$ & \eqref{eq:omegah:semi} & \begin{tabular}[t]{@{}l@{}}$\|f_h\|_s$\\$\|r_h^\star\|_s$\end{tabular} & $<\frac12$ & Prop.~\ref{prop:stab:hyp:pert} & perturbation\\
$\WW$, $a_1$ variable & $S_h^\star\times S_h$ & \eqref{eq:omegah} & \begin{tabular}[t]{@{}l@{}}$\|f_h\|_s$\\$\|r_h^\star\|_s$\end{tabular} & $<\frac12$ & Prop.~\ref{prop:stab:hyp:var} & change of unknown\\
$\WW+\bs\vartheta$ & $S_h^\star\times S_h$ & \eqref{eq:omegah:gamma} & \begin{tabular}[t]{@{}l@{}}$\|f_h\|_s$\\$\|r_h^\star\|_s$\end{tabular} & $<\frac12$ & Th.~\ref{th:stab:hyp} & \begin{tabular}[t]{@{}l@{}}perturbation,\\$\WW$ not injective\end{tabular}\\
\bottomrule
\end{tabular}
\caption[Map of the stability results]{Map of the inf-sup conditions of Section \ref{sec:stab}. For each operator, the spaces in which it is discretized (test $\times$ trial), the discrete form, the two norms of the inf-sup condition (trial and test), the range of $s$, the result, and how it is proved: in Fourier variables for the model operators, with Theorem \ref{lemma:stab:pert} for the perturbations, and with a change of unknown for a variable leading coefficient. The forms are those of Table \ref{tab:cons:map}; $\VV_0$ and $\WW_0$ are the model operators \eqref{eq:V0model} and \eqref{eq:W0model}, and $a_1$ is the leading coefficient of $\VV_p$ in $\WW=-\DD\VV_p\DD+\VV_r$, that is, of its expansion \eqref{eq:logclass}.}
\label{tab:stab:map}
\end{table}

\paragraph{The symbol of the averaging operator.} Everything in this section is computed in Fourier variables (the symbols are collected in Table \ref{tab:symbols}), and the test spaces enter only through the averaging operator $\Delta_h^\star$ of \eqref{eq:Deltastar}, which maps the trial spaces onto them,
\[
T_h^\star=\Delta_h^\star T_h,\qquad S_h^\star=\Delta_h^\star S_h .
\]
This operator is diagonal in Fourier space,
\[
\widehat{\Delta_h^\star u}(n)=g_a(nh)\,\widehat u(n),\qquad n\in\Z,
\]
and its symbol $g_a$, defined in \eqref{eq:symbol:ga}, is the weighted average of the symbols $e^{\pm\imath\pi x/3}$, $e^{\pm5\imath\pi x/3}$ of the four shifts $\pm\frac h6$, $\pm\frac56h$ in \eqref{eq:Deltastar}. It is even and $6$-periodic, and $|g_a|\le1$ for $a\in[0,1]$, since it is a convex combination of two cosines. These three facts are used throughout without further mention.

What matters for stability is the size of $g_a$ on the central frequencies, $|x|=|nh|\le\frac12$. An element of a trial space is determined by its central Fourier coefficients (Lemma \ref{lemma:aliasing}), and $\Delta_h^\star$ multiplies them by $g_a(nh)$. Hence $\Delta_h^\star$ maps $T_h$ onto $T_h^\star$ and $S_h$ onto $S_h^\star$ with an inverse bounded uniformly in $h$ as soon as $g_a$ is bounded away from zero on $[-\frac12,\frac12]$. By Lemma \ref{cor:ga} in Appendix \ref{app:F}, $g_a$ is decreasing on $[0,\frac12]$ for $a\in[0,1]$, so that the minimum is attained at the highest frequency:
\begin{equation}\label{eq:ga}
c_a:=\min_{|x|\le1/2}g_a(x)=g_a(\tfrac12)=\sqrt3\,\big(a-\tfrac12\big).
\end{equation}
This constant is positive exactly when $a>\frac12$, and it tends to zero as $a\to\frac12$. It is the first of the places where the mixing parameter enters the stability analysis: it gives the test spaces the same structure as the trial spaces, with the same dimension and the same description by central Fourier coefficients (Lemma \ref{lemma:stab:testfourier} and Corollary \ref{cor:stab:Deltastar}). For $a=\frac12$ it fails at the highest frequency, $x=\frac12$: when $N$ is even, the alternating combinations $\sumN i(-1)^i\delta_i^\star$ and $\sumN i(-1)^i\chi_i^\star$ vanish, and the test spaces lose a dimension (Remark \ref{rem:stab:a}). The second place is the function $F(a,x)$ of the model logarithmic form (Section \ref{sec:stab:log}), which collects the values of $g_a$ at all the frequencies aliased with $n$, and whose positivity also requires $a>\frac12$ (Appendix \ref{app:F}).

\subsection{The scale $H^s$ and a perturbation theorem}\label{sec:stab:scale}

\paragraph{Monotonicity in $s$.} The stability theorems of this section are stated for all $s$ in a half line, $s<s_0$. Those obtained by perturbation are proved only for $s$ in a bounded interval, $s\in(-1,-\frac12)$ or $s\in(0,\frac12)$, where the perturbation arguments work. The gap is closed by a simple observation: an inf-sup condition in the scale $H^s$ becomes weaker when the Sobolev indices are lowered.

Let $a_h$ be a sesquilinear form on $Y_h^\star\times X_h$, with $X_h\in\{T_h,S_h\}$ and $Y_h^\star\in\{T_h^\star,S_h^\star\}$, and assume that
\[
\sup_{0\ne v_h^\star\in Y_h^\star}\frac{|a_h(v_h^\star,w_h)|}{\|v_h^\star\|_{s_Y}}\ge c\,\|w_h\|_{s_X}\qquad\forall w_h\in X_h .
\]
If $s_X'\le s_X$ and $s_Y'\le s_Y$, then lowering the index in the denominator increases the supremum, and lowering the index in the right-hand side decreases the norm, so that
\[
\sup_{0\ne v_h^\star\in Y_h^\star}\frac{|a_h(v_h^\star,w_h)|}{\|v_h^\star\|_{s_Y'}}
\ge\sup_{0\ne v_h^\star\in Y_h^\star}\frac{|a_h(v_h^\star,w_h)|}{\|v_h^\star\|_{s_Y}}
\ge c\,\|w_h\|_{s_X}\ge c\,\|w_h\|_{s_X'}\qquad\forall w_h\in X_h ,
\]
that is, the same condition holds with the lower indices and the same constant. In particular, if the condition holds, with indices $s_X=s+c_X$ and $s_Y=s+c_Y$, for every $s$ in an interval $(s_1,s_0)$, then it holds for every $s<s_0$: apply it with some $s'\in(s_1,s_0)$, $s'>s$, and lower both indices by $s'-s$.

\paragraph{A perturbation theorem.} In this section the stability of a form with variable coefficients, or with terms of lower order, is deduced from the stability of a simpler form. The setting is always the same. The continuous operator is $\mathrm B+\AA$, where $\mathrm B$ is a principal part and $\AA$ a perturbation; $b_h$ is a discrete form of $\mathrm B$, already known to be stable; $p_h$ is a discrete form of $\AA$; and the question is whether $b_h+p_h$, the discrete form of $\mathrm B+\AA$, is stable. It is, provided that $b_h$ and $p_h$ are consistent with $\mathrm B$ and $\AA$, in the sense of Section \ref{sec:cons}, and that $\mathrm B+\AA$ is injective. The argument is the same every time, and it is used five times. We state it once, in abstract form.

\begin{theorem}[perturbation]\label{lemma:stab:pert}
Let $X_h\in\{T_h,S_h\}$ and $Y_h^\star\in\{T_h^\star,S_h^\star\}$. Three Sobolev indices are involved: $s_X$ and $s_Y$, with $X_h\subset H^{s_X}$, are the indices of the inf-sup condition, for the trial and the test space respectively; $s_W$ is the index of an auxiliary space $W$, where the perturbation gains regularity (with $s_W\ge s_X$; in all our applications $s_W=s_X+1$) and where the consistency of $b_h$ is measured. We write
\[
\|\cdot\|_X:=\|\cdot\|_{s_X},\qquad\|\cdot\|_{Y^\star}:=\|\cdot\|_{s_Y},\qquad W:=H^{s_W}.
\]
Let $b_h$ and $p_h$ be sesquilinear forms on $Y_h^\star\times X_h$, which we think of as discrete forms of two linear operators $\mathrm B$ and $\AA$, with $\mathrm B$ injective; the precise relation is in \ref{item:lemma:stab:pert:c} and \ref{item:lemma:stab:pert:d} below. We assume that the pairings
\[
(v_h^\star,\mathrm Bw),\qquad (v_h^\star,\AA u_h),
\]
with $w\in W$ and $u_h\in X_h$, are defined for all $v_h^\star\in Y_h^\star$. Assume that there exist $\varepsilon>0$, $h_0>0$ and $c_b,C>0$ such that the following four conditions hold for $h\le h_0$: one on the continuous operators, and three on the discrete forms.
\begin{enumerate}[nosep,label=\textup{(\alph*)},ref=\textup{(\alph*)}]
\item\label{item:lemma:stab:pert:a} The continuous operators: $\mathrm B^{-1}\AA$ is a bounded operator from $H^{s_X}$ into $W$, and $\II+\mathrm B^{-1}\AA$ is invertible in $H^{s_X}$.
\item\label{item:lemma:stab:pert:b} Stability of $b_h$:
\[
\sup_{0\ne v_h^\star\in Y_h^\star}\frac{|b_h(v_h^\star,u_h)|}{\|v_h^\star\|_{Y^\star}}\ge c_b\|u_h\|_X\qquad\forall u_h\in X_h .
\]
\item\label{item:lemma:stab:pert:c} Consistency of $b_h$ with $\mathrm B$: there is a linear map $\Pi_h:W\to X_h$ such that, for all $w\in W$,
\[
|(v_h^\star,\mathrm Bw)-b_h(v_h^\star,\Pi_hw)|\le Ch^\varepsilon\|v_h^\star\|_{Y^\star}\|w\|_W\quad\forall v_h^\star\in Y_h^\star,
\qquad
\|\Pi_hw-w\|_X\le Ch^\varepsilon\|w\|_W .
\]
\item\label{item:lemma:stab:pert:d} Consistency of $p_h$ with $\AA$:
\[
|p_h(v_h^\star,u_h)-(v_h^\star,\AA u_h)|\le Ch^\varepsilon\|v_h^\star\|_{Y^\star}\|u_h\|_X\qquad\forall v_h^\star\in Y_h^\star,\ u_h\in X_h .
\]
\end{enumerate}
Then there exist $c>0$ and $h_1\in(0,h_0]$ such that, for $h\le h_1$,
\[
\sup_{0\ne v_h^\star\in Y_h^\star}\frac{|b_h(v_h^\star,u_h)+p_h(v_h^\star,u_h)|}{\|v_h^\star\|_{Y^\star}}\ge c\|u_h\|_X\qquad\forall u_h\in X_h .
\]
\end{theorem}

\begin{proof}
We fix $u_h\in X_h$. We construct an element $\rho_h\in X_h$ such that $b_h(\cdot,\rho_h)$ is the perturbed form applied to $u_h$, and we show that $\rho_h$ is close to $(\II+\mathrm B^{-1}\AA)u_h$.

\step{the element $\rho_h$.} By \ref{item:lemma:stab:pert:b} and the discrete solvability that follows from an inf-sup condition (Section \ref{sec:conv:abstract}, before \eqref{eq:abstract:solve}), there is a unique $\rho_h\in X_h$ such that
\[
b_h(v_h^\star,\rho_h)=b_h(v_h^\star,u_h)+p_h(v_h^\star,u_h)\qquad\forall v_h^\star\in Y_h^\star .
\]
By \ref{item:lemma:stab:pert:b},
\begin{equation}\label{eq:stab:pert:rho}
\sup_{0\ne v_h^\star\in Y_h^\star}\frac{|b_h(v_h^\star,u_h)+p_h(v_h^\star,u_h)|}{\|v_h^\star\|_{Y^\star}}
=\sup_{0\ne v_h^\star\in Y_h^\star}\frac{|b_h(v_h^\star,\rho_h)|}{\|v_h^\star\|_{Y^\star}}\ge c_b\|\rho_h\|_X .
\end{equation}
It remains to bound $\|\rho_h\|_X$ from below.

\step{comparison with the continuous operator.} Let $w:=\mathrm B^{-1}\AA u_h$. By \ref{item:lemma:stab:pert:a},
\[
w\in W,\qquad \mathrm Bw=\AA u_h,\qquad \|w\|_W\le C\|u_h\|_X .
\]
We split
\[
\rho_h-(\II+\mathrm B^{-1}\AA)u_h=\big(\rho_h-u_h-\Pi_hw\big)+\big(\Pi_hw-w\big).
\]
The second term is bounded by \ref{item:lemma:stab:pert:c}:
\[
\|\Pi_hw-w\|_X\le Ch^\varepsilon\|w\|_W\le Ch^\varepsilon\|u_h\|_X .
\]
For the first term we use the definition of $\rho_h$ and the equality $\mathrm Bw=\AA u_h$. For all $v_h^\star\in Y_h^\star$,
\[
b_h(v_h^\star,\rho_h-u_h-\Pi_hw)=\big[p_h(v_h^\star,u_h)-(v_h^\star,\AA u_h)\big]+\big[(v_h^\star,\mathrm Bw)-b_h(v_h^\star,\Pi_hw)\big].
\]
The first bracket is bounded by \ref{item:lemma:stab:pert:d} and the second one by \ref{item:lemma:stab:pert:c}:
\[
|b_h(v_h^\star,\rho_h-u_h-\Pi_hw)|\le Ch^\varepsilon\|v_h^\star\|_{Y^\star}\big(\|u_h\|_X+\|w\|_W\big)\le Ch^\varepsilon\|v_h^\star\|_{Y^\star}\|u_h\|_X .
\]
By \eqref{eq:abstract:solve}, with $c=c_b$ and the norms $\|\cdot\|_X$, $\|\cdot\|_{Y^\star}$ of the statement,
\[
\|\rho_h-u_h-\Pi_hw\|_X\le Ch^\varepsilon\|u_h\|_X .
\]
Adding the two bounds,
\begin{equation}\label{eq:stab:pert:close}
\|\rho_h-(\II+\mathrm B^{-1}\AA)u_h\|_X\le Ch^\varepsilon\|u_h\|_X .
\end{equation}

\step{conclusion.} By \ref{item:lemma:stab:pert:a} there is $c_0>0$ such that
\[
\|(\II+\mathrm B^{-1}\AA)u\|_{s_X}\ge c_0\|u\|_{s_X}\qquad\forall u\in H^{s_X}.
\]
Together with \eqref{eq:stab:pert:close},
\[
\|\rho_h\|_X\ge\|(\II+\mathrm B^{-1}\AA)u_h\|_X-Ch^\varepsilon\|u_h\|_X\ge(c_0-Ch^\varepsilon)\|u_h\|_X .
\]
We choose $h_1\le h_0$ such that $Ch_1^\varepsilon\le\frac12c_0$. Then \eqref{eq:stab:pert:rho} gives the statement with $c=\frac12c_bc_0$.
\end{proof}

\subsection{Fourier representation of the test elements}\label{sec:stab:fourier}

The trial spaces are characterized in Lemma \ref{lemma:aliasing} by the aliasing relations of their Fourier coefficients. That lemma states that, for $\psi_h\in T_h$ and $f_h\in S_h$,
\begin{equation}\label{eq:stab:aliasing}
\widehat\psi_h(n+kN)=\widehat\psi_h(n),\qquad
(n+kN)\,\widehat f_h(n+kN)=(-1)^kn\,\widehat f_h(n)\qquad\forall n\in\LambdaN,\ k\in\Z,
\end{equation}
and that an element of $T_h$ or $S_h$ is determined by, and can be prescribed through, its $N$ central Fourier coefficients. The test spaces are the images of the trial spaces under $\Delta_h^\star$, and they inherit the aliasing relations, with a factor $g_a$.

\begin{lemma}[the test spaces in Fourier space]\label{lemma:stab:testfourier}
Let $a\in[0,1]$, and let $g_a$ be the symbol \eqref{eq:symbol:ga} of $\Delta_h^\star$.
\begin{enumerate}[nosep,label=\textup{(\alph*)},ref=\textup{(\alph*)}]
\item\label{item:lemma:stab:testfourier:a} For $\psi_h\in T_h$ and $r_h\in S_h$, with $\psi_h^\star=\Delta_h^\star\psi_h$ and $r_h^\star=\Delta_h^\star r_h$,
\begin{equation}\label{eq:stab:testalias}
\begin{aligned}
\widehat{\psi_h^\star}(n+kN)&=g_a(nh+k)\,\widehat\psi_h(n),\\
(n+kN)\,\widehat{r_h^\star}(n+kN)&=(-1)^kg_a(nh+k)\,n\,\widehat r_h(n),
\end{aligned}
\qquad\forall n\in\LambdaN,\ k\in\Z .
\end{equation}
\item\label{item:lemma:stab:testfourier:b} If $g_a(nh)\ne0$ for all $n\in\LambdaN$, which holds for $a\in(\frac12,1]$ by \eqref{eq:ga}, then $\Delta_h^\star$ is injective on $T_h$ and on $S_h$, the test spaces have dimension $N$, and they are
\begin{subequations}\label{eq:char:ShstarThstar}
\begin{align}
T_h^\star&=\Big\{\psi\in\dist\,:\,\widehat\psi(n+kN)=\frac{g_a(nh+k)}{g_a(nh)}\,\widehat\psi(n)\quad\forall n\in\LambdaN,\ 0\ne k\in\Z\Big\},\label{eq:char:Thstar}\\
S_h^\star&=\Big\{r\in\dist\,:\,\widehat r(kN)=0,\ \ \widehat r(n+kN)=\frac{g_a(nh+k)}{g_a(nh)}\,\frac{(-1)^kn}{n+kN}\,\widehat r(n)\notag\\
&\hspace{14em}\forall\,0\ne n\in\LambdaN,\ 0\ne k\in\Z\Big\}.\label{eq:char:Shstar}
\end{align}
\end{subequations}
An element of $T_h^\star$ or $S_h^\star$ is then determined by, and can be prescribed through, its $N$ central Fourier coefficients.
\item\label{item:lemma:stab:testfourier:c} Let $a\in(\frac12,1]$ and let $\Fh$ be the truncation \eqref{eq:def:Fh}. For every $s<-\frac12$ there exists $C_{a,s}$ such that
\begin{equation}\label{eq:stab:Fhequiv:T}
\|\Fh\psi_h^\star\|_s\le\|\psi_h^\star\|_s\le C_{a,s}\|\Fh\psi_h^\star\|_s\qquad\forall\psi_h^\star\in T_h^\star,
\end{equation}
and for every $s<\frac12$ there exists $C_{a,s}$ such that
\begin{equation}\label{eq:stab:Fhequiv:S}
\|\Fh r_h^\star\|_s\le\|r_h^\star\|_s\le C_{a,s}\|\Fh r_h^\star\|_s\qquad\forall r_h^\star\in S_h^\star .
\end{equation}
The same inequalities hold in $T_h$ and in $S_h$, with constants $C_s$ independent of $a$.
\end{enumerate}
\end{lemma}

\begin{proof}
We first prove the identities \eqref{eq:stab:testalias} and the characterization of the test spaces. Then we prove the norm equivalences, grouping the Fourier coefficients by classes modulo $N$.

\step{the identities \eqref{eq:stab:testalias}.} The operator $\Delta_h^\star$ multiplies the $m$-th Fourier coefficient by $g_a(mh)$, and $(n+kN)h=nh+k$. Hence, for $\psi_h\in T_h$ and $r_h\in S_h$, by \eqref{eq:stab:aliasing},
\begin{align*}
\widehat{\psi_h^\star}(n+kN)&=g_a(nh+k)\,\widehat\psi_h(n+kN)=g_a(nh+k)\,\widehat\psi_h(n),\\
(n+kN)\,\widehat{r_h^\star}(n+kN)&=g_a(nh+k)\,(n+kN)\,\widehat r_h(n+kN)=(-1)^kg_a(nh+k)\,n\,\widehat r_h(n),
\end{align*}
for all $n\in\LambdaN$ and $k\in\Z$. This is \eqref{eq:stab:testalias}, for every $a\in[0,1]$.

\step{the characterization.} We prove the result for the pair $T_h$ and $T_h^\star$, the other case is analogous. Assume now that $g_a(nh)\ne0$ for all $n\in\LambdaN$.  If $\Delta_h^\star\psi_h=0$, then \eqref{eq:stab:testalias} with $k=0$ gives $g_a(nh)\widehat\psi_h(n)=0$, hence $\widehat\psi_h(n)=0$ for all $n\in\LambdaN$, and $\psi_h=0$ by Lemma \ref{lemma:aliasing}. Thus $\Delta_h^\star$ is injective on $T_h$, and $T_h^\star$ has dimension $N$. The space on the right-hand side of \eqref{eq:char:Thstar} has dimension $N$ too, since its elements are determined by their $N$ central Fourier coefficients. By \eqref{eq:stab:testalias}, $T_h^\star$ is contained in this space. Thus, they coincide.

\step{the norm equivalence in $T_h^\star$.} Let $a\in(\frac12,1]$, so that $g_a(nh)\ge c_a=\sqrt3(a-\frac12)>0$ for all $n\in\LambdaN$, by \eqref{eq:ga}. Let $s<-\frac12$ and $\psi_h^\star\in T_h^\star$. The first inequality in \eqref{eq:stab:Fhequiv:T} holds because $\Fh$ truncates the Fourier series. For the second one, the characterization and $|g_a|\le1$ give
\[
|\widehat\psi_h^\star(n+kN)|\le c_a^{-1}|\widehat\psi_h^\star(n)|\qquad\forall n\in\LambdaN,\ k\in\Z .
\]
Therefore, with the norm \eqref{eq:Hs} and the second bound of \eqref{eq:aliasing:sum} (in the proof of Lemma \ref{lemma:approx}) with $\alpha=-2s>1$,
\[
\sum_{k\in\Z}\max\{1,|n+kN|\}^{2s}|\widehat\psi_h^\star(n+kN)|^2\le c_a^{-2}\big(1+2\zeta(-2s)\big)\max\{1,|n|\}^{2s}|\widehat\psi_h^\star(n)|^2,\qquad n\in\LambdaN .
\]
Adding over $n\in\LambdaN$,
\[
\|\psi_h^\star\|_s^2\le c_a^{-2}\big(1+2\zeta(-2s)\big)\|\Fh\psi_h^\star\|_s^2,
\]
which is \eqref{eq:stab:Fhequiv:T}.

\step{the norm equivalence in $S_h^\star$.} Let $s<\frac12$ and $r_h^\star\in S_h^\star$. Again, the first inequality in \eqref{eq:stab:Fhequiv:S} is trivial. By the characterization, $\widehat r_h^\star(kN)=0$ for $k\ne0$, and
\[
|\widehat r_h^\star(n+kN)|\le c_a^{-1}\frac{|n|}{|n+kN|}\,|\widehat r_h^\star(n)|\qquad\forall\,0\ne n\in\LambdaN,\ k\in\Z .
\]
Hence, by the second bound of \eqref{eq:aliasing:sum}, now with $\alpha=2-2s>1$, for $0\ne n\in\LambdaN$
\begin{align*}
\sum_{k\in\Z}|n+kN|^{2s}|\widehat r_h^\star(n+kN)|^2&\le c_a^{-2}|n|^2\sum_{k\in\Z}|n+kN|^{2s-2}|\widehat r_h^\star(n)|^2\\
&\le c_a^{-2}\big(1+2\zeta(2-2s)\big)|n|^{2s}|\widehat r_h^\star(n)|^2 .
\end{align*}
Adding over $0\ne n\in\LambdaN$, and adding the term with $n=0$,
\[
\|r_h^\star\|_s^2\le c_a^{-2}\big(1+2\zeta(2-2s)\big)\|\Fh r_h^\star\|_s^2,
\]
which is \eqref{eq:stab:Fhequiv:S}.

\step{the trial spaces.} By \eqref{eq:stab:aliasing}, the elements of $T_h$ and $S_h$ satisfy the same relations with $g_a$ replaced by $1$. Steps 3 and 4, with $c_a$ replaced by $1$, give the inequalities in $T_h$ and $S_h$.
\end{proof}

\begin{corollary}\label{cor:stab:Deltastar}
Let $a\in(\frac12,1]$ and $s<\frac12$. There exists $C_{a,s}$ such that
\begin{alignat*}{2}
\|\Delta_h^\star r_h\|_s&\le\|r_h\|_s\le C_{a,s}\|\Delta_h^\star r_h\|_s&\qquad&\forall r_h\in S_h,\\
\|\Delta_h^\star\psi_h\|_{s-1}&\le\|\psi_h\|_{s-1}\le C_{a,s}\|\Delta_h^\star\psi_h\|_{s-1}&&\forall\psi_h\in T_h .
\end{alignat*}
In particular, $\Delta_h^\star$ is a bijection from $S_h$ onto $S_h^\star$ and from $T_h$ onto $T_h^\star$.
\end{corollary}

\begin{proof}
The operator $\Delta_h^\star$ is diagonal in Fourier space, with symbol $g_a(mh)$, $m\in\Z$, and $|g_a|\le1$. Hence $\|\Delta_h^\star u\|_t\le\|u\|_t$ for every periodic distribution $u$ and every $t\in\R$. This gives the left inequalities.

For the right inequality in $S_h$, let $r_h\in S_h$. The central coefficients of $\Delta_h^\star r_h$ are $g_a(nh)\widehat r_h(n)$, $n\in\LambdaN$, and $g_a(nh)\ge c_a$ there. Therefore
\[
\|\Fh r_h\|_s\le c_a^{-1}\|\Fh\Delta_h^\star r_h\|_s .
\]
By Lemma \ref{lemma:stab:testfourier} in $S_h$, with index $s<\frac12$,
\[
\|r_h\|_s\le C_s\|\Fh r_h\|_s\le C_sc_a^{-1}\|\Fh\Delta_h^\star r_h\|_s\le C_sc_a^{-1}\|\Delta_h^\star r_h\|_s .
\]
For the right inequality in $T_h$, let $\psi_h\in T_h$. In the same way, and by Lemma \ref{lemma:stab:testfourier} in $T_h$, with index $s-1<-\frac12$,
\[
\|\psi_h\|_{s-1}\le C_{s-1}\|\Fh\psi_h\|_{s-1}\le C_{s-1}c_a^{-1}\|\Fh\Delta_h^\star\psi_h\|_{s-1}\le C_{s-1}c_a^{-1}\|\Delta_h^\star\psi_h\|_{s-1} .
\]
The right inequalities show that $\Delta_h^\star$ is injective on $S_h$ and on $T_h$. Since $S_h^\star=\Delta_h^\star S_h$ and $T_h^\star=\Delta_h^\star T_h$, it is a bijection onto them.
\end{proof}

\subsection{Identity: the fake inner products}\label{sec:stab:id}

The identity is discretized by the fake inner products \eqref{eq:fakeform:TS} and \eqref{eq:fakeform:ST}. In them the test function is $\psi_h\in T_h$ or $r_h\in S_h$, and the averaging $\Delta_h^\star$ has been replaced by the mass matrix $\mathrm M_b$, with $b=\frac{7-6a}{18}$. Their stability is measured, however, with the norm of the test element $\Delta_h^\star\psi_h$ or $\Delta_h^\star r_h$, which is the norm that appears in the consistency estimates.

\begin{theorem}[stability of the fake inner products]\label{th:stab:id}
Let $a\in(\frac12,1]$ and $b=\frac{7-6a}{18}$.
\begin{subequations}\label{eq:stab:id}
For every $s<\frac12$ there exists $c_s>0$, independent of $h$, such that
\begin{equation}\label{eq:stab:id:a}
\sup_{0\ne\psi_h\in T_h}\frac{|\{\psi_h,\Delta_h^b f_h\}|}{\|\Delta_h^\star\psi_h\|_{s-1}}\ge c_s\|f_h\|_s\qquad\forall f_h\in S_h .
\end{equation}
For every $s<-\frac12$ there exists $c_s>0$, independent of $h$, such that
\begin{equation}\label{eq:stab:id:b}
\sup_{0\ne r_h\in S_h}\frac{|\{r_h,\Delta_h^b\eta_h\}|}{\|\Delta_h^\star r_h\|_{s+1}}\ge c_s\|\eta_h\|_s\qquad\forall\eta_h\in T_h .
\end{equation}
\end{subequations}
\end{theorem}

\begin{proof}
We first write the fake inner product \eqref{eq:fakeform:TS} in Fourier space, and we relate the two fake inner products to each other. Then, in each case, we choose a test function with prescribed central Fourier coefficients, for which the fake inner product is a sum of nonnegative terms.

\step{the fake inner product in Fourier space.} Let $\psi_h\in T_h$ and $f_h\in S_h$. The symbol $\sigma_b(mh)$, $m\in\Z$, of $\Delta_h^b$ (Section \ref{sec:cons:forms}) is $N$-periodic in $m$. Hence, by Lemma \ref{lemma:aliasing}, $\Delta_h^b$ maps $S_h$ into $S_h$, and it multiplies the central Fourier coefficients by $\sigma_b(nh)$. Lemma \ref{lemma:bracketTS}\ref{item:lemma:bracketTS:c}, applied to $\psi_h$ and $\Delta_h^bf_h$, gives
\begin{equation}\label{eq:stab:id:fourier}
\{\psi_h,\Delta_h^bf_h\}=\sum_{n\in\LambdaN}\sigma_b(nh)\,G(nh)\,\overline{\widehat\psi_h(n)}\,\widehat f_h(n),
\end{equation}
with $G(x)=\pi x/\sin\pi x$ as in \eqref{eq:G}. The factors are bounded below. On the one hand, $G(x)\ge1$ for $|x|\le\frac12$, by \eqref{eq:G:props}. On the other hand, since $b\ge0$,
\[
\sigma_b(x)\ge1-4b=\frac{12a-5}9=:m_a\in\big(\tfrac19,\tfrac79\big].
\]
Therefore
\begin{equation}\label{eq:stab:id:lower}
\sigma_b(nh)\,G(nh)\ge m_a\qquad\forall n\in\LambdaN .
\end{equation}

\step{the two fake inner products.} Let $r_h\in S_h$ and $\eta_h\in T_h$, with coefficient vectors $\bs r_h$ and $\bs\eta_h$. By \eqref{eq:fakeform:ST}, and by \eqref{eq:fakeform:TS} with $\psi_h=\eta_h$ and $f_h=r_h$,
\[
\{r_h,\Delta_h^b\eta_h\}=\bs r_h^*\mathrm M_b\bs\eta_h,\qquad
\{\eta_h,\Delta_h^br_h\}=\bs\eta_h^*\mathrm M_b\bs r_h .
\]
The circulant matrix $\mathrm M_b=\mathrm{circ}(1-2b,b,0,\ldots,0,b)$ of \eqref{eq:MbQ} is real and symmetric. Hence
\begin{equation}\label{eq:stab:id:conj}
\{r_h,\Delta_h^b\eta_h\}=\overline{\{\eta_h,\Delta_h^br_h\}} .
\end{equation}

\step{proof of \eqref{eq:stab:id:a}.} Let $s<\frac12$ and $0\ne f_h\in S_h$. We write $\underline{n}:=\max\{1,|n|\}$, so that the norm \eqref{eq:Hs} is $\|u\|_s^2=\sum_n\underline{n}^{2s}|\widehat u(n)|^2$. Let $\widetilde\psi_h\in T_h$ be the element with central Fourier coefficients
\[
\widehat{\widetilde\psi}_h(n)=\underline{n}\,\widehat f_h(n),\qquad n\in\LambdaN .
\]
Then
\[
\|\Fh\widetilde\psi_h\|_{s-1}=\|\Fh f_h\|_s .
\]
By \eqref{eq:stab:id:fourier} and \eqref{eq:stab:id:lower},
\begin{alignat*}{2}
\{\widetilde\psi_h,\Delta_h^bf_h\}&=\sum_{n\in\LambdaN}\sigma_b(nh)\,G(nh)\,\underline{n}\,|\widehat f_h(n)|^2\\
&\ge m_a\|\Fh f_h\|_{1/2}^2\\
&\ge m_a\|\Fh f_h\|_s^2=m_a\|\Fh f_h\|_s\,\|\Fh\widetilde\psi_h\|_{s-1}\\
&\ge m_aC_s^{-1}C_{s-1}^{-1}\|f_h\|_s\,\|\widetilde\psi_h\|_{s-1}\\
&\ge m_aC_s^{-1}C_{s-1}^{-1}\|f_h\|_s\,\|\Delta_h^\star\widetilde\psi_h\|_{s-1}.
\end{alignat*}
Here we have used that $\|\cdot\|_{1/2}\ge\|\cdot\|_s$ for $s\le\frac12$ in the third line; Lemma \ref{lemma:stab:testfourier}, in $S_h$ with index $s<\frac12$ and in $T_h$ with index $s-1<-\frac12$, in the fourth line; and the left inequality of Corollary \ref{cor:stab:Deltastar} in the last one. Taking $\psi_h=\widetilde\psi_h$ in the supremum gives \eqref{eq:stab:id:a}, with $c_s=m_aC_s^{-1}C_{s-1}^{-1}$.

\step{proof of \eqref{eq:stab:id:b}.} Let $s<-\frac12$ and $0\ne\eta_h\in T_h$. Let $\widetilde r_h\in S_h$ be the element with central Fourier coefficients
\[
\widehat{\widetilde r}_h(n)=\underline{n}^{-1}\,\widehat\eta_h(n),\qquad n\in\LambdaN .
\]
Then
\[
\|\Fh\widetilde r_h\|_{s+1}=\|\Fh\eta_h\|_s .
\]
By \eqref{eq:stab:id:conj}, and by \eqref{eq:stab:id:fourier} with $\psi_h=\eta_h$ and $f_h=\widetilde r_h$,
\[
\{\widetilde r_h,\Delta_h^b\eta_h\}=\overline{\{\eta_h,\Delta_h^b\widetilde r_h\}}=\sum_{n\in\LambdaN}\sigma_b(nh)\,G(nh)\,\underline{n}^{-1}|\widehat\eta_h(n)|^2 .
\]
Hence, by \eqref{eq:stab:id:lower},
\begin{alignat*}{2}
\{\widetilde r_h,\Delta_h^b\eta_h\}&\ge m_a\|\Fh\eta_h\|_{-1/2}^2\\
&\ge m_a\|\Fh\eta_h\|_s^2=m_a\|\Fh\eta_h\|_s\,\|\Fh\widetilde r_h\|_{s+1}\\
&\ge m_aC_s^{-1}C_{s+1}^{-1}\|\eta_h\|_s\,\|\widetilde r_h\|_{s+1}\\
&\ge m_aC_s^{-1}C_{s+1}^{-1}\|\eta_h\|_s\,\|\Delta_h^\star\widetilde r_h\|_{s+1}.
\end{alignat*}
Here we have used that $\|\cdot\|_{-1/2}\ge\|\cdot\|_s$ for $s\le-\frac12$ in the second line; Lemma \ref{lemma:stab:testfourier}, in $T_h$ with index $s<-\frac12$ and in $S_h$ with index $s+1<\frac12$, in the third line; and the left inequality of Corollary \ref{cor:stab:Deltastar} in the last one. Taking $r_h=\widetilde r_h$ in the supremum gives \eqref{eq:stab:id:b}, with $c_s=m_aC_s^{-1}C_{s+1}^{-1}$.
\end{proof}

\begin{theorem}[identity plus logarithmic operator]\label{th:stab:id:pert}
Let $a\in(\frac12,1]$ and $b=\frac{7-6a}{18}$. Let $\AA\in\mathcal E(-1)$ be such that $\II+\AA$ is injective on $\Dcal$. By Lemma \ref{lemma:fredholm}, with $\mathrm T_0=\II$ and $\mathrm C=\AA$, this is equivalent to the invertibility of $\II+\AA$ in every $H^s$. Then there exist $c_s>0$ and $h_0>0$ such that for $h\le h_0$, with $s<\frac12$ in the first case and $s<-\frac12$ in the second,
\begin{subequations}\label{eq:stab:id:pert}
\begin{alignat}{6}
\inf_{0\ne f_h\in S_h}\sup_{0\ne\psi_h\in T_h}\frac{|\{\psi_h,\Delta_h^b f_h\}+\{\Delta_h^\star\psi_h,\AA\bQh\Delta_h^{1/24}f_h\}|}{\|f_h\|_s\|\Delta_h^\star\psi_h\|_{s-1}}&\ge c_s,\label{eq:stab:id:pert:a}\\
\inf_{0\ne\eta_h\in T_h}\sup_{0\ne r_h\in S_h}\frac{|\{r_h,\Delta_h^b\eta_h\}+\{\bQh^\star\Delta_h^{1/24}\Delta_h^\star r_h,\AA\eta_h\}|}{\|\eta_h\|_{s}\|\Delta_h^\star r_h\|_{s+1}}&\ge c_s.\label{eq:stab:id:pert:b}
\end{alignat}
\end{subequations}
\end{theorem}

\begin{proof}
By the monotonicity of Section \ref{sec:stab:scale}, it suffices to prove \eqref{eq:stab:id:pert:a} for $s\in(0,\frac12)$ and \eqref{eq:stab:id:pert:b} for $s\in(-1,-\frac12)$. Both estimates are instances of Theorem \ref{lemma:stab:pert}, with $\mathrm B=\II$, the fake inner product as the form $b_h$, and the discrete form of $\AA$ as the perturbation $p_h$. We check its four hypotheses in each case. The test elements are written as $\Delta_h^\star\psi_h$ with $\psi_h\in T_h$, or as $\Delta_h^\star r_h$ with $r_h\in S_h$. By Corollary \ref{cor:stab:Deltastar}, $\Delta_h^\star$ is a bijection from $T_h$ onto $T_h^\star$ and from $S_h$ onto $S_h^\star$.

\proofstep{Case \eqref{eq:stab:id:pert:a}: the setting.} The trial space is $X_h=S_h$ and the test space is $Y_h^\star=T_h^\star$. We take
\[
s_X=s,\qquad s_Y=s-1,\qquad W=H^{s+1},\qquad\varepsilon=s,\qquad\Pi_h=\Dh ,
\]
and, for $\psi_h\in T_h$ and $f_h\in S_h$,
\[
b_h(\Delta_h^\star\psi_h,f_h):=\{\psi_h,\Delta_h^bf_h\},\qquad
p_h(\Delta_h^\star\psi_h,f_h):=\{\Delta_h^\star\psi_h,\AA\bQh\Delta_h^{1/24}f_h\}.
\]
We write $\psi_h^\star:=\Delta_h^\star\psi_h$. The pairings
\[
(\psi_h^\star,w),\qquad(\psi_h^\star,\AA f_h),
\]
with $w\in W$, are defined, because $w$ and $\AA f_h$ belong to $H^{s+1}$ and are therefore continuous functions.

\proofstep{Case \eqref{eq:stab:id:pert:a}: hypotheses \ref{item:lemma:stab:pert:b} and \ref{item:lemma:stab:pert:a}.} Hypothesis \ref{item:lemma:stab:pert:b} is \eqref{eq:stab:id:a} in Theorem \ref{th:stab:id}. For hypothesis \ref{item:lemma:stab:pert:a}, the operator $\AA\in\mathcal E(-1)$ maps $H^s$ into $H^{s+1}=W$, and $\II+\AA$ is invertible in $H^s$ by assumption.

\proofstep{Case \eqref{eq:stab:id:pert:a}: hypothesis \ref{item:lemma:stab:pert:c}.} Theorem \ref{th:cons:id} states that, for $t\in[0,4]$ and $\eta\in H^{t+1}$,
\[
|\{\psi_h,\Delta_h^b\Dh\eta\}-(\psi_h^\star,\eta)|\le Ch^t\|\psi_h^\star\|_{-1}\|\eta\|_{t+1}.
\]
We apply it with $t=s$ and $\eta=w\in W$. Since $s-1>-1$, the norm $\|\psi_h^\star\|_{-1}$ is bounded by $\|\psi_h^\star\|_{s-1}$, and therefore
\[
|(\psi_h^\star,w)-b_h(\psi_h^\star,\Dh w)|\le Ch^s\|\psi_h^\star\|_{s-1}\|w\|_{s+1}.
\]
Lemma \ref{lemma:approx} states that, for $\sigma\le t\le1$ and $\sigma<\frac12$,
\[
\|\Dh\eta-\eta\|_\sigma\le Ch^{t-\sigma}\|\eta\|_t .
\]
We apply it with $\sigma=s$ and $t=1$. Since $1-s>s$,
\[
\|\Dh w-w\|_s\le Ch^{1-s}\|w\|_1\le Ch^s\|w\|_{s+1}.
\]

\proofstep{Case \eqref{eq:stab:id:pert:a}: hypothesis \ref{item:lemma:stab:pert:d}.} Theorem \ref{th:cons:log:T} states that, for $t\in[0,3]$ and $\eta\in H^t$,
\[
|(\psi_h^\star,\AA\eta)-\{\psi_h^\star,\AA\bQh\Delta_h^{1/24}\Dh\eta\}|\le Ch^t\|\psi_h^\star\|_{-1}\|\eta\|_t .
\]
We apply it with $t=s$ and $\eta=f_h$, which is in $H^s$ because $s<\frac12$. Since $\Dh f_h=f_h$ and $\|\psi_h^\star\|_{-1}\le\|\psi_h^\star\|_{s-1}$,
\[
|p_h(\psi_h^\star,f_h)-(\psi_h^\star,\AA f_h)|\le Ch^s\|\psi_h^\star\|_{s-1}\|f_h\|_s .
\]
Theorem \ref{lemma:stab:pert} gives \eqref{eq:stab:id:pert:a}.

\proofstep{Case \eqref{eq:stab:id:pert:b}: the setting.} The trial space is $X_h=T_h$ and the test space is $Y_h^\star=S_h^\star$. We take
\[
s_X=s,\qquad s_Y=s+1,\qquad W=H^{s+1},\qquad\varepsilon=s+1,\qquad\Pi_h=\Eh ,
\]
and, for $r_h\in S_h$ and $\eta_h\in T_h$,
\[
b_h(\Delta_h^\star r_h,\eta_h):=\{r_h,\Delta_h^b\eta_h\},\qquad
p_h(\Delta_h^\star r_h,\eta_h):=\{\bQh^\star\Delta_h^{1/24}\Delta_h^\star r_h,\AA\eta_h\}.
\]
We write $r_h^\star:=\Delta_h^\star r_h$. The pairings
\[
(r_h^\star,w),\qquad(r_h^\star,\AA\eta_h),
\]
with $w\in W$, are $L^2$ products, because $r_h^\star$ is piecewise constant and $w$ and $\AA\eta_h$ belong to $H^{s+1}\subset L^2$.

\proofstep{Case \eqref{eq:stab:id:pert:b}: hypotheses \ref{item:lemma:stab:pert:b} and \ref{item:lemma:stab:pert:a}.} Hypothesis \ref{item:lemma:stab:pert:b} is \eqref{eq:stab:id:b} in Theorem \ref{th:stab:id}. For hypothesis \ref{item:lemma:stab:pert:a}, the operator $\AA\in\mathcal E(-1)$ maps $H^s$ into $H^{s+1}=W$, and $\II+\AA$ is invertible in $H^s$ by assumption.

\proofstep{Case \eqref{eq:stab:id:pert:b}: hypothesis \ref{item:lemma:stab:pert:c}.} Theorem \ref{th:cons:id} states that, for $t\in[0,4]$ and $\eta\in H^t$,
\[
|\{r_h,\Delta_h^b\Eh\eta\}-(r_h^\star,\eta)|\le Ch^t\|r_h^\star\|_0\|\eta\|_t .
\]
We apply it with $t=s+1$ and $\eta=w\in W$. Since $s+1>0$, the norm $\|r_h^\star\|_0$ is bounded by $\|r_h^\star\|_{s+1}$, and therefore
\[
|(r_h^\star,w)-b_h(r_h^\star,\Eh w)|\le Ch^{s+1}\|r_h^\star\|_{s+1}\|w\|_{s+1}.
\]
Lemma \ref{lemma:approx} states that, for $\sigma\le t\le0$ and $\sigma<-\frac12$,
\[
\|\Eh\eta-\eta\|_\sigma\le Ch^{t-\sigma}\|\eta\|_t .
\]
We apply it with $\sigma=s$ and $t=0$. Since $-s>s+1$,
\[
\|\Eh w-w\|_s\le Ch^{-s}\|w\|_0\le Ch^{s+1}\|w\|_{s+1}.
\]

\proofstep{Case \eqref{eq:stab:id:pert:b}: hypothesis \ref{item:lemma:stab:pert:d}.} Theorem \ref{th:cons:log:S} states that, for $t\in[0,3]$ and $\eta\in H^{t-1}$,
\[
|(r_h^\star,\AA\eta)-\{\bQh^\star\Delta_h^{1/24}r_h^\star,\AA\Eh\eta\}|\le Ch^t\|r_h^\star\|_0\|\eta\|_{t-1}.
\]
We apply it with $t=s+1$ and $\eta=\eta_h\in H^s$. Since $\Eh\eta_h=\eta_h$ and $\|r_h^\star\|_0\le\|r_h^\star\|_{s+1}$,
\[
|p_h(r_h^\star,\eta_h)-(r_h^\star,\AA\eta_h)|\le Ch^{s+1}\|r_h^\star\|_{s+1}\|\eta_h\|_s .
\]
Theorem \ref{lemma:stab:pert} gives \eqref{eq:stab:id:pert:b}.
\end{proof}

\begin{corollary}[identity plus logarithmic operator with a coefficient]\label{cor:stab:id:pert:mu}
Let $a\in(\frac12,1]$, $b=\frac{7-6a}{18}$, $\AA\in\mathcal E(-1)$ and $\vartheta\in\Dcal$ be such that $\II+\bs\vartheta\AA$ is injective on $\Dcal$. For $r_h\in S_h$ let $\psi_{\vartheta,h}^\star\in T_h^\star$ be the test element of Lemma \ref{lemma:quadstar:mu} built from $r_h^\star=\Delta_h^\star r_h$. Then for every $s<-\frac12$ there exist $c_s>0$ and $h_0>0$ such that for $h\le h_0$
\begin{equation}\label{eq:stab:id:pert:mu}
\inf_{0\ne\eta_h\in T_h}\sup_{0\ne r_h\in S_h}\frac{|\{r_h,\Delta_h^b\eta_h\}+\{\psi_{\vartheta,h}^\star,\AA\eta_h\}|}{\|\eta_h\|_{s}\|\Delta_h^\star r_h\|_{s+1}}\ge c_s .
\end{equation}
\end{corollary}
\begin{proof}
The proof is that of \eqref{eq:stab:id:pert:b} with $\bs\vartheta\AA\in\mathcal E(-1)$ (Remark \ref{rem:cons:mu}) in place of $\AA$ as the perturbation, and $p_h(\Delta_h^\star r_h,\eta_h):=\{\psi_{\vartheta,h}^\star,\AA\eta_h\}$, the form \eqref{eq:formC:mu}. Hypotheses \ref{item:lemma:stab:pert:b} and \ref{item:lemma:stab:pert:c} of Theorem \ref{lemma:stab:pert} do not involve the perturbation. For hypothesis \ref{item:lemma:stab:pert:a}, $\bs\vartheta\AA$ maps $H^s$ into $H^{s+1}$, and $\II+\bs\vartheta\AA$ is invertible in $H^s$ by Lemma \ref{lemma:fredholm}. For hypothesis \ref{item:lemma:stab:pert:d}, the consistency estimate \eqref{eq:consC} of the form \eqref{eq:formC} is replaced by \eqref{eq:consC:mu}, Corollary \ref{cor:cons:log:mu}, which has the same form with $(r_h^\star,\bs\vartheta\AA\eta)$ in place of $(r_h^\star,\AA\eta)$.
\end{proof}

\subsection{Logarithmic operators}\label{sec:stab:log}

In this subsection
\[
\VV=\bs a_1\HH\DD_{-1}+\mathcal R,\qquad \mathcal R\in\mathcal E(-2),
\]
with a non-vanishing coefficient $a_1\in\Dcal$, so that $\VV$ is elliptic. We also assume that $\VV$ is injective on $\Dcal$. Then, by Corollary \ref{cor:logiso}, $\VV:H^s\to H^{s+1}$ is an isomorphism for every $s$, and $\VV^{-1}\in\PDO(1)$. The discrete form is \eqref{eq:formA}, $\{\psi_h^\star,\VV\eta_h\}$, on $T_h^\star\times T_h$.

\paragraph{The model operator.} The model operator is
\begin{equation}\label{eq:V0model}
\VV_0:=2\pi\imath\,\theta\,\HH\DD_{-1}+\JJ,\qquad \theta\in\C\setminus\{0\},
\end{equation}
where $\JJ\eta=\widehat\eta(0)$ is the mean value of \eqref{eq:diagops}, the rank-one projection on constants. Its symbol is
\[
\widehat{\VV_0\eta}(n)=\theta\,\frac{\widehat\eta(n)}{|n|}\quad(n\ne0),\qquad\widehat{\VV_0\eta}(0)=\widehat\eta(0).
\]
For $\theta=1$, $\VV_0$ is an isometry from $H^s$ onto $H^{s+1}$ for every $s$, by \eqref{eq:Hs}. It plays the role of the Bessel potential of order $-1$. The term $\JJ$ does not scale with $\theta$, and this is why the phase of $\theta$ appears below.

The discrete form of the model operator is diagonal in the central Fourier coefficients of the trial and test functions, in the sense of \eqref{eq:discsymbol}. Its discrete symbol is given by the function
\begin{equation}\label{eq:Fax}
F(a,x):=g_a(x)+|x|\sum_{k=1}^\infty\Big(\frac{g_a(k+x)}{k+x}+\frac{g_a(k-x)}{k-x}\Big),\quad0\ne x\in[-\tfrac12,\tfrac12],\qquad F(a,0):=1,
\end{equation}
whose positivity for $a>\frac12$ is proved in Appendix \ref{app:F}. This positivity is essential in the proof of Theorem \ref{th:stab:log:model} below, the first step towards the stability of the single layer and hypersingular equations. The function $g_a$, and hence the series \eqref{eq:Fax}, make sense for every $a\in\R$. We restrict ourselves to $a\in[0,1]$, the values for which the test elements \eqref{eq:teststar} are averages with nonnegative weights; the case $a\le\frac12$ is discussed in Remark \ref{rem:stab:a}.

\begin{lemma}\label{lemma:stab:log:symbol}
Let $a\in[0,1]$. For all $\psi_h,\eta_h\in T_h$,
\begin{equation}\label{eq:stab:log:symbol}
\{\Delta_h^\star\psi_h,\VV_0\eta_h\}=\overline{\widehat\psi_h(0)}\,\widehat\eta_h(0)+\theta\sum_{0\ne n\in\LambdaN}\frac{F(a,nh)}{|n|}\,\overline{\widehat\psi_h(n)}\,\widehat\eta_h(n).
\end{equation}
\end{lemma}

\begin{proof}
We write the bracket as a series of Fourier coefficients, and we sum it by classes modulo $N$.

\step{the bracket in Fourier space.} Let $\psi_h^\star:=\Delta_h^\star\psi_h$. The function $\DD_{-1}\eta_h$ is piecewise affine, with jumps at the nodes. Hence $\VV_0\eta_h$ is integrable, and smooth away from the nodes. By the Riemann localization principle, its Fourier series converges to its point values, in the sense of symmetric partial sums, at the observation nodes $t_i\pm\frac h6$, $t_i\pm\frac56h$. The test element $\psi_h^\star$ is a finite combination of Dirac deltas at these points. Therefore
\begin{equation}\label{eq:stab:bracketFourier}
\{\psi_h^\star,\VV_0\eta_h\}=\lim_{M\to\infty}\sum_{m=-M}^M\overline{\widehat\psi_h^\star(m)}\,\widehat{\VV_0\eta_h}(m).
\end{equation}
The series is not absolutely convergent, since $|\widehat\psi_h^\star(m)|$ does not decay.

\step{summation by classes.} By the aliasing relation \eqref{eq:stab:aliasing} in $T_h$,
\[
\widehat\psi_h^\star(n+kN)=g_a(nh+k)\,\widehat\psi_h(n),\qquad
\widehat\eta_h(n+kN)=\widehat\eta_h(n)\qquad\forall n\in\LambdaN,\ k\in\Z .
\]
We sum \eqref{eq:stab:bracketFourier} by classes modulo $N$. The partial sums over $n\in\LambdaN$ and $|k|\le M$ differ from symmetric partial sums by at most one term, which tends to zero. Hence
\[
\{\psi_h^\star,\VV_0\eta_h\}=\sum_{n\in\LambdaN}\overline{\widehat\psi_h(n)}\lim_{M\to\infty}\sum_{k=-M}^Mg_a(nh+k)\,\widehat{\VV_0\eta_h}(n+kN).
\]

\step{the classes with $n\ne0$.} Let $0\ne n\in\LambdaN$ and $x:=nh$. Summing in $k$ symmetrically,
\begin{align*}
\sum_{k\in\Z}g_a(nh+k)\,\widehat{\VV_0\eta_h}(n+kN)&=\theta\,\widehat\eta_h(n)\sum_{k\in\Z}\frac{g_a(x+k)}{|n+kN|}\\
&=\frac{\theta}{|n|}\,\widehat\eta_h(n)\,|x|\sum_{k\in\Z}\frac{g_a(x+k)}{|x+k|}\\
&=\frac{\theta}{|n|}\,F(a,x)\,\widehat\eta_h(n).
\end{align*}
In the last equality we have grouped the terms with $k$ and $-k$. Since $|x|<1\le k$ and $g_a$ is even,
\[
\frac{g_a(x+k)}{|x+k|}+\frac{g_a(x-k)}{|x-k|}=\frac{g_a(k+x)}{k+x}+\frac{g_a(k-x)}{k-x},\qquad k\ge1 .
\]

\step{the class $n=0$.} The coefficients of $\VV_0\eta_h$ on $N\Z:=\{jN\}_{j\in\Z}$, the set of multiples of $N$, are $\widehat\eta_h(0)$ at $0$ and $\theta\,\widehat\eta_h(0)/|kN|$ at $kN\ne0$. Since $g_a(0)=1$ and $g_a$ is even,
\[
\sum_{k\in\Z}g_a(k)\,\widehat{\VV_0\eta_h}(kN)=\widehat\eta_h(0)\Big[1+\frac{2\theta}N\sum_{k=1}^\infty\frac{g_a(k)}k\Big]=\widehat\eta_h(0).
\]
Here we have used that the series vanishes. Indeed, $g_a(k)=a\cos(2\pi k\,\tfrac16)+(1-a)\cos(2\pi k\,\tfrac56)$ and $\sum_{k\ge1}\cos(2\pi kt)/k=-\log|2\sin\pi t|=\pi\imath\log_\#(t)$, so that
\[
\sum_{k=1}^\infty\frac{g_a(k)}k=\pi\imath\big(a\log_\#(\tfrac16)+(1-a)\log_\#(\tfrac56)\big)=0
\]
by \eqref{eq:loghash}. This is the zero of the periodic logarithm at the observation nodes, and it holds for every $a$.

Adding the contributions of all the classes gives \eqref{eq:stab:log:symbol}.
\end{proof}

\begin{theorem}[the model logarithmic operator]\label{th:stab:log:model}
Let $a\in(\frac12,1]$ and $s<-\frac12$. There exists $c>0$, independent of $h$, such that
\begin{equation}\label{eq:stab:log:model}
\inf_{0\ne\eta_h\in T_h}\sup_{0\ne\psi_h^\star\in T_h^\star}\frac{|\{\psi_h^\star,\VV_0\eta_h\}|}{\|\eta_h\|_s\|\psi_h^\star\|_s}\ge c .
\end{equation}
\end{theorem}

\begin{proof}
We choose the test function with the help of Lemma \ref{lemma:stab:log:symbol}, so that the bracket becomes a sum of nonnegative terms, and then we compare norms. Let $0\ne\eta_h\in T_h$, and let $\psi_h\in T_h$ be the element with central Fourier coefficients
\[
\widehat\psi_h(0)=\widehat\eta_h(0),\qquad\widehat\psi_h(n)=\frac\theta{|\theta|}\,\widehat\eta_h(n),\quad 0\ne n\in\LambdaN .
\]
Then
\[
\|\Fh\psi_h\|_s=\|\Fh\eta_h\|_s,
\]
and, by \eqref{eq:stab:log:symbol},
\[
\{\Delta_h^\star\psi_h,\VV_0\eta_h\}=|\widehat\eta_h(0)|^2+|\theta|\sum_{0\ne n\in\LambdaN}\frac{F(a,nh)}{|n|}\,|\widehat\eta_h(n)|^2 .
\]
Proposition \ref{prop:Fpositive} in Appendix \ref{app:F} states that, for $a>\frac12$,
\[
c_a':=\min_{|x|\le1/2}F(a,x)>0 .
\]
Let $c_0:=\min\{1,|\theta|c_a'\}$. Then
\begin{alignat*}{2}
|\{\Delta_h^\star\psi_h,\VV_0\eta_h\}|&\ge c_0\|\Fh\eta_h\|_{-1/2}^2\\
&\ge c_0\|\Fh\eta_h\|_s^2=c_0\|\Fh\eta_h\|_s\|\Fh\psi_h\|_s\\
&\ge c_0 C_s^{-2}\|\eta_h\|_s\|\psi_h\|_s\\
&\ge c_0 C_s^{-2}\|\eta_h\|_s\|\Delta_h^\star\psi_h\|_s .
\end{alignat*}
Here we have used that $\|\cdot\|_{-1/2}\ge\|\cdot\|_s$ for $s\le-\frac12$ in the second line; Lemma \ref{lemma:stab:testfourier} in $T_h$, with index $s<-\frac12$, in the third line; and $\|\Delta_h^\star\psi_h\|_s\le\|\psi_h\|_s$ in the last one. Taking $\psi_h^\star=\Delta_h^\star\psi_h$ in the supremum gives \eqref{eq:stab:log:model}, with $c=c_0 C_s^{-2}$.
\end{proof}

\begin{theorem}[stability for logarithmic operators]\label{th:stab:log}
For any $a\in(\frac12,1]$ and $s<-\frac12$ there exist $c_s>0$ and $h_0>0$ such that for $h\le h_0$
\begin{equation}\label{eq:stab:log}
\inf_{0\ne\eta_h\in T_h}\sup_{0\ne\psi_h^\star\in T_h^\star}\frac{|\{\psi_h^\star,\VV\eta_h\}|}{\|\eta_h\|_s\|\psi_h^\star\|_s}\ge c_s .
\end{equation}
\end{theorem}

\begin{proof}
By the monotonicity of Section \ref{sec:stab:scale}, it suffices to take $s\in(-1,-\frac12)$. We first treat a constant principal coefficient with Theorem \ref{lemma:stab:pert}, and then reduce the general case to it by a multiplication.

\step{constant leading coefficient.} Assume that $a_1$ is constant. In this case
\[
\VV=\VV_0+\mathcal R_0,\qquad \mathcal R_0:=\mathcal R-\JJ\in\mathcal E(-2),
\]
where $\VV_0$ is the model operator \eqref{eq:V0model} with $\theta=a_1/(2\pi\imath)$. We apply Theorem \ref{lemma:stab:pert} with $X_h=T_h$, $Y_h^\star=T_h^\star$,
\[
s_X=s_Y=s,\qquad W=H^{s+1},\qquad\varepsilon=s+1,\qquad\Pi_h=\Eh,\qquad\mathrm B=\VV_0,\qquad\AA=\mathcal R_0,
\]
and
\[
b_h(\psi_h^\star,\eta_h):=\{\psi_h^\star,\VV_0\eta_h\},\qquad p_h(\psi_h^\star,\eta_h):=\{\psi_h^\star,\mathcal R_0\eta_h\}.
\]
Then $b_h+p_h$ is the discrete form $\{\psi_h^\star,\VV\eta_h\}$. The pairings of the theorem are defined, because $\VV_0w$, with $w\in W$, and $\mathcal R_0\eta_h$ belong to $H^{s+2}$ and are therefore continuous functions. We check the four hypotheses.

\begin{hypcheck}
\item The operator $\VV_0^{-1}$ belongs to $\PDO(1)$, and $\mathcal R_0\in\PDO(-2)$. Hence $\VV_0^{-1}\mathcal R_0\in\PDO(-1)$ is bounded from $H^s$ into $H^{s+1}$. Moreover
\[
\II+\VV_0^{-1}\mathcal R_0=\VV_0^{-1}\VV ,
\]
which is invertible in $H^s$ because $\VV$ is.
\item This is the inf-sup condition \eqref{eq:stab:log:model} of Theorem \ref{th:stab:log:model}.
\item We use Theorem \ref{th:cons:log:T}. It states that, for $\mathrm G\in\mathcal E(-1)$, $t\in[0,3]$ and $\eta\in H^t$,
\[
|(\psi_h^\star,\mathrm G\eta)-\{\psi_h^\star,\mathrm G\Eh\eta\}|\le Ch^t\|\psi_h^\star\|_{-1}\|\eta\|_t .
\]
We apply it to $\VV_0\in\mathcal E(-1)$, with $t=s+1$ and $\eta=w\in W$. Since $s>-1$, the norm $\|\psi_h^\star\|_{-1}$ is bounded by $\|\psi_h^\star\|_s$, and
\[
|(\psi_h^\star,\VV_0w)-b_h(\psi_h^\star,\Eh w)|\le Ch^{s+1}\|\psi_h^\star\|_s\|w\|_{s+1}.
\]
Lemma \ref{lemma:approx}, applied as in case \eqref{eq:stab:id:pert:b} of Theorem \ref{th:stab:id:pert}, gives
\[
\|\Eh w-w\|_s\le Ch^{-s}\|w\|_0\le Ch^{s+1}\|w\|_{s+1}.
\]
\item The operator $\mathcal R_0\in\mathcal E(-2)$ maps $H^s$ into $H^{s+2}$, and $s+2>1$. Hence $\mathcal R_0\eta_h$ is continuous, and its bracket with $\psi_h^\star$ is the pairing:
\[
p_h(\psi_h^\star,\eta_h)=(\psi_h^\star,\mathcal R_0\eta_h)\qquad\forall\psi_h^\star\in T_h^\star,\ \eta_h\in T_h .
\]
The estimate holds with zero on the right-hand side.
\end{hypcheck}

Theorem \ref{lemma:stab:pert} gives \eqref{eq:stab:log} when $a_1$ is constant.

\step{variable $a_1$.} We factor the coefficient out on the right:
\[
\VV=\bs a_1\HH\DD_{-1}+\mathcal R=\big(\HH\DD_{-1}+\mathcal R_1\big)\bs a_1,\qquad \mathcal R_1:=\big(\bs a_1\HH\DD_{-1}-\HH\DD_{-1}\bs a_1+\mathcal R\big)\bs a_1^{-1}.
\]
The commutator $\bs a_1\HH\DD_{-1}-\HH\DD_{-1}\bs a_1$ belongs to $\mathcal E(-2)$, and so does $\mathcal R_1$, by rule \ref{item:closure:mult} of Section \ref{sec:bie:periodic}: multiplications by smooth functions do not change the class, and their commutators gain one order. The operator $\HH\DD_{-1}+\mathcal R_1=\VV\bs a_1^{-1}$ is injective on $\Dcal$, because $\VV$ is. Hence Step 1, with $a_1\equiv1$, applies to it:
\begin{equation}\label{eq:stab:log:step2}
\sup_{0\ne\psi_h^\star\in T_h^\star}\frac{|\{\psi_h^\star,(\HH\DD_{-1}+\mathcal R_1)\nu_h\}|}{\|\psi_h^\star\|_s}\ge c_s\|\nu_h\|_s\qquad\forall\nu_h\in T_h .
\end{equation}
The multiplication by $a_1$ maps $T_h$ onto $T_h$:
\[
\bs a_1\sumN i\eta_i\delta_i=\sumN i a_1(t_i)\eta_i\delta_i .
\]
Multiplication by a smooth function is bounded in $H^s$, and $a_1^{-1}$ is smooth. Therefore
\[
c\|\eta_h\|_s\le\|\bs a_1\eta_h\|_s\le C\|\eta_h\|_s\qquad\forall\eta_h\in T_h .
\]
We take $\nu_h=\bs a_1\eta_h$ in \eqref{eq:stab:log:step2}:
\begin{align*}
\sup_{0\ne\psi_h^\star\in T_h^\star}\frac{|\{\psi_h^\star,\VV\eta_h\}|}{\|\psi_h^\star\|_s}
&=\sup_{0\ne\psi_h^\star\in T_h^\star}\frac{|\{\psi_h^\star,(\HH\DD_{-1}+\mathcal R_1)\bs a_1\eta_h\}|}{\|\psi_h^\star\|_s}\\
&\ge c_s\|\bs a_1\eta_h\|_s\ge c\,c_s\|\eta_h\|_s\qquad\forall\eta_h\in T_h .
\end{align*}
\end{proof}

\begin{remark}[the mixing parameter]\label{rem:stab:a}
The analysis of this section holds for $a\in(\frac12,1]$. The restriction is not an artifact of the proof, for the following two reasons.

For $a=\frac12$ and $N$ even, the test spaces lose a dimension. The symbol of $\Delta_h^\star$ is then
\[
g_{1/2}(x)=\cos(\pi x)\cos\tfrac{2\pi x}3 ,
\]
which vanishes at $x\in\frac12+\Z$. By \eqref{eq:stab:testalias} with $n=\frac N2$, all the Fourier coefficients of $\Delta_h^\star\psi_h$ on $\frac N2+N\Z$ vanish, whatever $\widehat\psi_h(\frac N2)$, whereas $g_{1/2}(nh)\ne0$ for $|nh|<\frac12$. Hence $\Delta_h^\star$ annihilates the mode $n=\frac N2$ of $T_h$, the highest frequency $\sumN i(-1)^i\delta_i$, and nothing else; likewise on $S_h$. Therefore $T_h^\star$ and $S_h^\star$ have dimension $N-1$, one less than the trial spaces, and the matrices \eqref{eq:matrices}, which are built by testing with the $\delta_i^\star$ or the $\chi_i^\star$, are singular. The first kind and the hypersingular systems are therefore singular. The mass matrix $\mathrm M_b$ is not: for $a=\frac12$, $b=\frac29$ and its symbol is bounded below by $1-4b=\frac19$, so that the second kind systems remain solvable; we do not analyze them for $a=\frac12$.

For $a<\frac12$ there are two obstructions. First, $g_a(\frac12)<0<g_a(0)$, so that $g_a$ vanishes in $(0,\frac12)$: for some $N$ the operator $\Delta_h^\star$ may fail to be injective on $T_h$ and on $S_h$, and even when this is avoided the constants of the norm equivalences \eqref{eq:stab:Fhequiv:T} and \eqref{eq:stab:Fhequiv:S}, which depend on $\min_{n\in\LambdaN}|g_a(nh)|$, deteriorate as $N$ grows. Second, the function $F(a,\cdot)$ in Lemma \ref{lemma:stab:log:symbol} has a zero $x_0\in(0,\frac12)$. Indeed, $F(a,0)=1$, and by Lemmas \ref{lemma:Fmono} and \ref{lemma:Fhalf}
\[
F(a,\tfrac12)<F(\tfrac12,\tfrac12)=0 .
\]
By Lemma \ref{lemma:stab:log:symbol}, the discrete symbol of $\VV_0$, with $\theta=1$, is $F(a,nh)/|n|$, which nearly vanishes when $nh$ is close to $x_0$. The proof of Theorem \ref{th:stab:log:model} breaks down, and the experiments of Section \ref{sec:num} show the loss of uniform stability.

For $\VV_0$ the restriction $a>\frac12$ is also necessary, in the norms used by the analysis. For $N$ large, let $n_0$ be the integer closest to $Nx_0$, and let $\eta_h\in T_h$ have $\widehat\eta_h(n_0)$ as its only nonzero central Fourier coefficient. By \eqref{eq:stab:log:symbol}, for every $\psi_h\in T_h$
\[
\{\Delta_h^\star\psi_h,\VV_0\eta_h\}=F(a,n_0h)|n_0|^{-1}\,\overline{\widehat\psi_h(n_0)}\,\widehat\eta_h(n_0).
\]
The Fourier coefficients of $\eta_h$ on the class $n_0+N\Z$ are all equal to $\widehat\eta_h(n_0)$, and those of $\Delta_h^\star\psi_h$ are $g_a((n_0+mN)h)\,\widehat\psi_h(n_0)$, not all zero. Since $s<-\frac12$ and $n_0h$ is close to $x_0\in(0,\frac12)$,
\[
\|\eta_h\|_s\simeq N^s|\widehat\eta_h(n_0)|,\qquad \|\Delta_h^\star\psi_h\|_s\ge c\,N^s|\widehat\psi_h(n_0)|.
\]
Since $F(a,\cdot)$ is Lipschitz (Lemma \ref{lemma:Fexp}) and vanishes at $x_0$, $|F(a,n_0h)|\le Ch\operatorname{dist}(Nx_0,\Z)$. Hence
\[
\sup_{0\ne\psi_h^\star\in T_h^\star}\frac{|\{\psi_h^\star,\VV_0\eta_h\}|}{\|\psi_h^\star\|_s}\le C\,|F(a,n_0h)|\,N^{-1-2s}\,\|\eta_h\|_s\le C\,h^{2+2s}\operatorname{dist}(Nx_0,\Z)\,\|\eta_h\|_s ,
\]
and the inf-sup constant of \eqref{eq:stab:log:model} is at most $C\,h^{2+2s}\operatorname{dist}(Nx_0,\Z)$. For $s\in(-1,-\frac12)$, the range in which the stability of general operators is derived from that of the model operator, it tends to zero as $N\to\infty$. For $s=-1$, the norm of the convergence estimates, it is small whenever $Nx_0$ is close to an integer. The test space is fixed by the method, through $\Delta_h^\star$, so no other choice of test element can restore the condition.

For $a\in(\frac12,1]$ none of this happens: $g_a$ and $F(a,\cdot)$ are bounded from below by positive constants, which only depend on $a$ and tend to zero as $a\to\frac12$.
\end{remark}

\subsection{Hypersingular operators}\label{sec:stab:hyp}\label{sec:stab:hyp:pert}

This subsection proves the inf-sup condition for the hypersingular form, alone or with the zero order terms of the combined formulations \fm{BW-N}, \fm{BM-N} and of the Robin equations \fm{R2}, \fm{BM-R}. The main result is Theorem \ref{th:stab:hyp}. The stability of the order two version of the scheme, with a single shifted grid, was proved in \cite{DoLuSa:2014}; the argument here follows the same lines. The norms are those of $H^s$ with $s<\frac12$, and the proof requires $s>0$.

\paragraph{The setting.} The operator is the hypersingular operator of Remark \ref{rem:generic},
\[
\WW=-\DD\VV_p\DD+\VV_r,\qquad \VV_r\in\mathcal E(-1).
\]
The operator $\VV_p$ is elliptic,
\[
\VV_p=\bs a_1\HH\DD_{-1}+\mathcal R_p,\qquad \mathcal R_p\in\mathcal E(-2),
\]
with a non-vanishing coefficient $a_1\in\Dcal$. Hence $\WW\in\PDO(1)$.

The combined formulations \fm{BW-N} and \fm{BM-N} add two terms to $\WW$. The first one is an operator of logarithmic type, $\AA\in\mathcal E(-1)$, like $\VV_r$. It is discretized by the same form \eqref{eq:formD} (by \eqref{eq:formD:mu} in the classical \fm{BM-N} and \fm{BM-R}, see Section \ref{sec:helmholtz}), and from now on it is absorbed into $\VV_r$. The second one is a multiple $\bs\vartheta$ of the identity, with $\vartheta\in\Dcal$: a constant $\vartheta=\mp\frac{\imath\alpha}2$ (upper sign for \fm{BW-N}, lower sign for \fm{BM-N}) in the weighted formulations of Remark \ref{rem:weighted}, the function $\mp\frac\imath2|\mathbf x'|\alpha_\Gamma$ in the classical ones, $\mp\frac12\mu$ in the exterior and interior Robin equation \eqref{eq:robin:bie}, and $-\frac12\mu+\frac{\imath\alpha}2$ in \fm{BM-R}. It is discretized by the pairing \eqref{eq:pairingSS:mu}, which is \eqref{eq:pairingSS} multiplied by $\vartheta$ when $\vartheta$ is constant. The hypersingular equations of Table \ref{tab:bie} are the case $\vartheta=0$.

We assume that $\WW+\bs\vartheta$ is injective on $\Dcal$. The operator $\WW$ alone need not be injective.

The discrete form is therefore
\begin{equation}\label{eq:omegah:gamma}
\omega_{\vartheta,h}(r_h^\star,f_h):=\omega_h(r_h^\star,f_h)+(r_h^\star,f_h)_{\vartheta,h} ,
\end{equation}
where $\omega_h$ is the hypersingular form \eqref{eq:omegah}. In the formulations \fm{BW-N} and \fm{BM-N} of Table \ref{tab:combined}, whose discrete versions are in Table \ref{tab:combsystems}, its matrix is
\[
\mathrm W_h\mp\tfrac{\imath\alpha}2h\mathrm M_b\Qm\pm\imath\alpha h\Qm\mathrm X_h\Qm,\qquad \mathrm X_h=\mathrm J_h\ \text{in \fm{BW-N}},\quad \mathrm X_h=\mathrm K_h\ \text{in \fm{BM-N}}.
\]
The second term is the pairing \eqref{eq:pairingSS} multiplied by $\vartheta$; with a variable $\vartheta$ it is $h\mathrm M_b\Dg{\vartheta}\Qm$. The third one is the matrix of the perturbation $\AA$, discretized like $\VV_r$ by the form \eqref{eq:formD}.

\paragraph{Plan.} The proof has five steps.
\begin{enumerate}[nosep,label=\textup{(\roman*)}]
\item Lemma \ref{lemma:stab:hyp:semi} replaces $\omega_h$ by a semidiscrete form, in which the regular part is integrated exactly. The difference is of order $h^s$, and this is why $s>0$.
\item For the model operator $\WW_0=-\DD\VV_0\DD+\JJ$, the isomorphism $\mathrm L_h$ of Lemma \ref{lemma:stab:Lh} transforms the discrete form into the model logarithmic form of Section \ref{sec:stab:log} (Proposition \ref{prop:stab:hyp:model}).
\item A perturbation argument covers a principal part with constant coefficients (Proposition \ref{prop:stab:hyp:pert}).
\item Proposition \ref{prop:stab:hyp:var} reaches a variable coefficient $a_1$ by a continuous and a discrete change of unknown (Lemmas \ref{lemma:stab:M} and \ref{lemma:stab:Mh}).
\item Theorem \ref{th:stab:hyp} adds the term $\bs\vartheta$, and removes the injectivity of $\WW$, by a second perturbation argument.
\end{enumerate}

\paragraph{The semidiscrete form.} Besides the fully discrete form $\omega_h$ of \eqref{eq:omegah} we use the \emph{semidiscrete} form
\begin{equation}\label{eq:omegah:semi}
\widetilde\omega_h(r_h^\star,f_h):=\{\DD r_h^\star,\VV_p\DD f_h\}+(r_h^\star,\VV_r f_h),
\end{equation}
in which the regular part is integrated exactly. By the following lemma, it suffices to prove the inf-sup condition for $\widetilde\omega_h$.

\begin{lemma}\label{lemma:stab:hyp:semi}
Let $s\in(0,\frac12)$. There exists $C$, independent of $h$, such that
\[
|\widetilde\omega_h(r_h^\star,f_h)-\omega_h(r_h^\star,f_h)|\le Ch^s\|r_h^\star\|_s\|f_h\|_s\qquad\forall r_h^\star\in S_h^\star,\ f_h\in S_h .
\]
Consequently, $\omega_h$ satisfies the inf-sup condition
\[
\inf_{0\ne f_h\in S_h}\sup_{0\ne r_h^\star\in S_h^\star}\frac{|\omega_h(r_h^\star,f_h)|}{\|f_h\|_s\|r_h^\star\|_s}\ge c_s
\]
for $h$ small enough if and only if $\widetilde\omega_h$ does, with a different constant.
\end{lemma}

\begin{proof}
The two forms differ only in the regular part:
\[
\widetilde\omega_h(r_h^\star,f_h)-\omega_h(r_h^\star,f_h)=(r_h^\star,\VV_rf_h)-\{\bQh^\star\Delta_h^{1/24}r_h^\star,\VV_r\bQh\Delta_h^{1/24}f_h\}.
\]
Theorem \ref{th:cons:log:S} states, in \eqref{eq:consD}, that for $\mathrm G\in\mathcal E(-1)$, $t\in[0,3]$ and $\eta\in H^t$,
\[
|(r_h^\star,\mathrm G\eta)-\{\bQh^\star\Delta_h^{1/24}r_h^\star,\mathrm G\bQh\Delta_h^{1/24}\Dh\eta\}|\le Ch^t\|r_h^\star\|_0\|\eta\|_t .
\]
We apply it with $\mathrm G=\VV_r$, $t=s$ and $\eta=f_h$, which belongs to $H^s$ because $s<\frac12$. Since $\Dh f_h=f_h$ and $\|r_h^\star\|_0\le\|r_h^\star\|_s$, we obtain the first statement. It implies that, for every $f_h\in S_h$,
\[
\Big|\sup_{0\ne r_h^\star\in S_h^\star}\frac{|\omega_h(r_h^\star,f_h)|}{\|r_h^\star\|_s}-\sup_{0\ne r_h^\star\in S_h^\star}\frac{|\widetilde\omega_h(r_h^\star,f_h)|}{\|r_h^\star\|_s}\Big|\le Ch^s\|f_h\|_s .
\]
Hence the two inf-sup constants differ at most by $Ch^s$, which is the second statement.
\end{proof}

\paragraph{The model operator.} Let $\VV_0=\HH\DD_{-1}+\JJ$ be the model operator \eqref{eq:V0model} with $\theta=\frac1{2\pi\imath}$, and let
\begin{equation}\label{eq:W0model}
\WW_0:=-\DD\VV_0\DD+\JJ,\qquad
\omega_{0,h}(r_h^\star,f_h):=\{\DD r_h^\star,\VV_0\DD f_h\}+(r_h^\star,\JJ f_h).
\end{equation}
The quadrature rule in the regular part of $\omega_h$ is exact for the constant kernel of $\JJ$. Hence $\omega_{0,h}$ is both the fully discrete form \eqref{eq:omegah} and the semidiscrete form \eqref{eq:omegah:semi} of $\WW_0$, that is, with $\VV_p=\VV_0$ and $\VV_r=\JJ$. We will use the Dirac combs $\xi_h$ and $\xi_h^\star$ of \eqref{eq:comb}. Their Fourier coefficients are
\[
\widehat{\xi_h}(kN)=1,\qquad\widehat{\xi_h^\star}(kN)=g_a(k)\qquad\forall k\in\Z,
\]
where $g_a$ is the symbol \eqref{eq:symbol:ga} of $\Delta_h^\star$, and all the other coefficients vanish. In particular, the only nonzero central coefficient of either comb is the one at $n=0$, which equals $1$.

\begin{lemma}\label{lemma:stab:comb}
Let $\VV_0=\HH\DD_{-1}+\JJ$. For every $\eta_h\in T_h$,
\[
\{\xi_h^\star,\VV_0\eta_h\}=\widehat\eta_h(0).
\]
If $\psi_h^\star\in T_h^\star$ has $\widehat\psi_h^\star(0)=0$, then
\[
\{\psi_h^\star,\VV_0\xi_h\}=0,\qquad\{\psi_h^\star,\VV_0(\xi_h-1)\}=0 .
\]
\end{lemma}

\begin{proof}
Both statements follow from Lemma \ref{lemma:stab:log:symbol}, which states that, for $\psi_h,\eta_h\in T_h$,
\[
\{\Delta_h^\star\psi_h,\VV_0\eta_h\}=\overline{\widehat\psi_h(0)}\,\widehat\eta_h(0)+\theta\sum_{0\ne n\in\LambdaN}\frac{F(a,nh)}{|n|}\,\overline{\widehat\psi_h(n)}\,\widehat\eta_h(n).
\]
We apply it with $\psi_h=\xi_h$, for which $\Delta_h^\star\xi_h=\xi_h^\star$. Since the only nonzero central coefficient of $\xi_h$ is $\widehat{\xi_h}(0)=1$, only the first term remains, and it equals $\widehat\eta_h(0)$. This is the first statement.

For the second one, we write $\psi_h^\star=\Delta_h^\star\psi_h$ with $\psi_h\in T_h$. Since $g_a(0)=1$,
\[
\widehat\psi_h(0)=\widehat\psi_h^\star(0)=0 .
\]
We apply the lemma with $\eta_h=\xi_h$. The first term vanishes because $\widehat\psi_h(0)=0$, and the sum vanishes because $\widehat{\xi_h}(n)=0$ for $0\ne n\in\LambdaN$. Hence $\{\psi_h^\star,\VV_0\xi_h\}=0$. Finally, $\VV_01=1$, and the bracket of $\psi_h^\star$ with a constant is
\[
\{\psi_h^\star,1\}=\overline{\widehat\psi_h^\star(0)}=0 .
\]
Subtracting, $\{\psi_h^\star,\VV_0(\xi_h-1)\}=0$.
\end{proof}

\begin{lemma}[an isomorphism between the discrete spaces]\label{lemma:stab:Lh}
Let $a\in(\frac12,1]$ and
\begin{equation}\label{eq:Lhdef}
\mathrm L_h:=\EE{-h/2}\DD+\xi_h\JJ,\qquad \mathrm L_h^\star:=\EE{-h/2}\DD+\xi_h^\star\JJ .
\end{equation}
\begin{enumerate}[nosep,label=\textup{(\alph*)},ref=\textup{(\alph*)}]
\item\label{item:lemma:stab:Lh:a} $\mathrm L_h$ is a bijection from $S_h$ onto $T_h$, and $\mathrm L_h^\star$ is a bijection from $S_h^\star$ onto $T_h^\star$, with inverses
\begin{equation}\label{eq:stab:Lhinv}
\mathrm L_h^{-1}=\DD_{-1}\EE{h/2}(\II-\xi_h\JJ)+\JJ,\qquad
(\mathrm L_h^\star)^{-1}=\DD_{-1}\EE{h/2}(\II-\xi_h^\star\JJ)+\JJ .
\end{equation}
The two operators preserve the mean value,
\[
\JJ\mathrm L_hf_h=\JJ f_h,\qquad\JJ\mathrm L_h^\star r_h^\star=\JJ r_h^\star\qquad\forall f_h\in S_h,\ r_h^\star\in S_h^\star .
\]
\item\label{item:lemma:stab:Lh:b} For $s<\frac12$ there exist $c,C>0$ independent of $h$ such that
\begin{equation}\label{eq:stab:Lh}
\begin{aligned}
c\|f_h\|_s&\le\|\mathrm L_h f_h\|_{s-1}\le C\|f_h\|_s&&\forall f_h\in S_h,\\
c\|r_h^\star\|_s&\le\|\mathrm L_h^\star r_h^\star\|_{s-1}\le C\|r_h^\star\|_s&&\forall r_h^\star\in S_h^\star .
\end{aligned}
\end{equation}
\item\label{item:lemma:stab:Lh:c} Every $\psi_h\in T_h$ can be written in a unique way as
\begin{equation}\label{eq:stab:Th:split}
\psi_h=\widehat\psi_h(0)\,\xi_h+\EE{-h/2}\DD f_h,\qquad f_h\in S_h,\quad \JJ f_h=0,
\end{equation}
and every $\psi_h^\star\in T_h^\star$ as
\[
\psi_h^\star=\widehat\psi_h^\star(0)\,\xi_h^\star+\EE{-h/2}\DD r_h^\star,\qquad r_h^\star\in S_h^\star,\quad \JJ r_h^\star=0.
\]
The two terms of each decomposition have their Fourier coefficients supported on $N\Z$ and on $\Z\setminus N\Z$, respectively.
\end{enumerate}
\end{lemma}

\begin{proof}
The operator $\mathrm L_h$ is the discrete counterpart of $\DD+\JJ$, the isomorphism of $H^s$ onto $H^{s-1}$ that reduces the continuous hypersingular operator to the logarithmic one. We prove the three items in order.

\proofstep{Proof of \ref{item:lemma:stab:Lh:a}.} The operator $\EE{-h/2}\DD$ moves the Dirac deltas of $\DD f_h$ from the breakpoints to the nodes, and the second term adds the mean value times the comb. Hence $\mathrm L_h$ maps $S_h$ into $T_h$. The operator $\Delta_h^\star$ commutes with $\DD$ and with the shifts, $\Delta_h^\star\xi_h=\xi_h^\star$ and $\JJ\Delta_h^\star=\JJ$. Therefore $\mathrm L_h^\star\Delta_h^\star=\Delta_h^\star \mathrm L_h$, and $\mathrm L_h^\star$ maps $S_h^\star=\Delta_h^\star S_h$ into $T_h^\star=\Delta_h^\star T_h$. The central Fourier coefficients of $\mathrm L_hf_h$ are
\[
\widehat{\mathrm L_hf_h}(0)=\widehat f_h(0),\qquad\widehat{\mathrm L_hf_h}(n)=2\pi\imath n\,e^{\pi\imath nh}\,\widehat f_h(n),\quad0\ne n\in\LambdaN,
\]
and the same formulas hold for $\mathrm L_h^\star r_h^\star$, with $r_h^\star$ in place of $f_h$. They follow from
\[
\widehat{\DD u}(n)=2\pi\imath n\,\widehat u(n),\qquad
\widehat{\EE{\tau}u}(n)=e^{-2\pi\imath n\tau}\widehat u(n),\qquad
\widehat{\xi_h}(n)=\begin{cases}1,&n\in N\Z,\\0,&n\notin N\Z.\end{cases}
\]
The elements of the four spaces are determined by their central coefficients, by Lemmas \ref{lemma:aliasing} and \ref{lemma:stab:testfourier}, and the maps between central coefficients are invertible. Hence $\mathrm L_h$ and $\mathrm L_h^\star$ are bijections. The coefficient at $n=0$ is the mean value, so that $\mathrm L_h$ and $\mathrm L_h^\star$ preserve it. For \eqref{eq:stab:Lhinv}, let $\psi_h\in T_h$ and $g_h:=\mathrm L_h^{-1}\psi_h$. Then $\JJ g_h=\JJ\psi_h$, since $\mathrm L_h$ preserves the mean value, and $\EE{-h/2}\DD g_h=\psi_h-\xi_h\JJ\psi_h$, by \eqref{eq:Lhdef}. Since $\DD_{-1}\DD=\II-\JJ$,
\[
g_h=\DD_{-1}\DD g_h+\JJ g_h=\DD_{-1}\EE{h/2}(\psi_h-\xi_h\JJ\psi_h)+\JJ\psi_h .
\]
The same argument, with $\xi_h^\star$ in place of $\xi_h$, gives $(\mathrm L_h^\star)^{-1}$.

\proofstep{Proof of \ref{item:lemma:stab:Lh:b}.} From the formulas for the central coefficients,
\[
\|\Fh f_h\|_s\le\|\Fh \mathrm L_hf_h\|_{s-1}\le2\pi\|\Fh f_h\|_s ,
\]
and the same holds for $\mathrm L_h^\star$. We combine this with the norm equivalences of Lemma \ref{lemma:stab:testfourier}, in $S_h$ and $S_h^\star$ with index $s<\frac12$, and in $T_h$ and $T_h^\star$ with index $s-1<-\frac12$, and \eqref{eq:stab:Lh} follows.

\proofstep{Proof of \ref{item:lemma:stab:Lh:c}.} Let $\psi_h\in T_h$ and $g_h:=\mathrm L_h^{-1}\psi_h\in S_h$. Then $\widehat g_h(0)=\widehat\psi_h(0)$ and
\[
\psi_h=\EE{-h/2}\DD g_h+\widehat\psi_h(0)\,\xi_h=\widehat\psi_h(0)\,\xi_h+\EE{-h/2}\DD f_h,\qquad f_h:=g_h-\widehat g_h(0)\in S_h,\quad\JJ f_h=0 ,
\]
since $\DD$ kills constants. The Fourier coefficients of $\xi_h$ are supported on $N\Z$. Those of $\EE{-h/2}\DD f_h$ vanish on $N\Z$: at $n=0$ because $\DD$ kills the mean value, and at $0\ne n\in N\Z$ because the elements of $S_h$ have no Fourier coefficients there, by Lemma \ref{lemma:aliasing}. This proves the existence and the statement about the supports. For the uniqueness, it suffices to show that the linear map
\[
\C\times\{f_h\in S_h:\ \JJ f_h=0\}\ni(c,f_h)\longmapsto c\,\xi_h+\EE{-h/2}\DD f_h\in T_h
\]
is injective. Let $c\,\xi_h+\EE{-h/2}\DD f_h=0$. The Fourier coefficient at $n=0$ of $\xi_h$ is $1$, and that of $\EE{-h/2}\DD f_h$ vanishes. Hence $c=0$. Then $\DD f_h=0$, so that $f_h$ is constant, and $f_h=\JJ f_h=0$. The starred case is identical, with $\xi_h^\star$ in place of $\xi_h$, whose coefficient at $n=0$ is also $1$, and with $r_h^\star\in S_h^\star$ in place of $f_h$.
\end{proof}

We note that the inverse \eqref{eq:stab:Lhinv} of $\mathrm L_h$ is not $\EE{h/2}\DD_{-1}+\JJ$: it contains the correction $-\DD_{-1}\EE{h/2}\xi_h\JJ$. The operator $\EE{h/2}\DD_{-1}+\JJ$ has the right central coefficients, but it does not map $T_h$ into $S_h$: when $\widehat\psi_h(0)\ne0$, it produces nonzero coefficients on $N\Z\setminus\{0\}$, and the elements of $S_h$ have none there. The decomposition \eqref{eq:stab:Th:split} is the tool to move between Dirac deltas and piecewise constant functions; it is used in Appendix \ref{app:tech}.

\begin{proposition}[the model hypersingular operator]\label{prop:stab:hyp:model}
For $a\in(\frac12,1]$ and $s<\frac12$ there exists $c_s>0$ such that for every $h$
\[
\inf_{0\ne f_h\in S_h}\sup_{0\ne r_h^\star\in S_h^\star}\frac{|\omega_{0,h}(r_h^\star,f_h)|}{\|f_h\|_s\|r_h^\star\|_s}\ge c_s .
\]
\end{proposition}

\begin{proof}
We transform $\omega_{0,h}$ into the model logarithmic form with the isomorphism $\mathrm L_h$ of Lemma \ref{lemma:stab:Lh}, used as a change of variables, and then we apply Theorem \ref{th:stab:log:model}.

\step{the identity.} We claim that
\begin{equation}\label{eq:stab:hyp:identity}
\omega_{0,h}(r_h^\star,f_h)=\{\mathrm L_h^\star r_h^\star,\VV_0\mathrm L_h f_h\}\qquad\forall r_h^\star\in S_h^\star,\ f_h\in S_h .
\end{equation}
Let $\psi_h^\star:=\mathrm L_h^\star r_h^\star$ and $\eta_h:=\mathrm L_hf_h$. Since $\VV_0$ maps constants to themselves, we can split
\[
\VV_0\eta_h=\VV_0\big(\eta_h-\widehat\eta_h(0)\big)+\widehat\eta_h(0).
\]
For the constant term, since $\widehat\psi_h^\star(0)=\widehat r_h^\star(0)$ and $\widehat\eta_h(0)=\widehat f_h(0)$,
\[
\{\psi_h^\star,\widehat\eta_h(0)\}=\overline{\widehat\psi_h^\star(0)}\,\widehat\eta_h(0)=\overline{\widehat r_h^\star(0)}\,\widehat f_h(0)=(r_h^\star,\JJ f_h).
\]
For the other term we write, directly from the definition \eqref{eq:Lhdef} of $\mathrm L_h$ and $\mathrm L_h^\star$,
\[
\eta_h-\widehat\eta_h(0)=\EE{-h/2}\DD f_h+\widehat f_h(0)(\xi_h-1),\qquad
\psi_h^\star=\EE{-h/2}\DD r_h^\star+\widehat r_h^\star(0)\,\xi_h^\star .
\]
The bracket is invariant under a simultaneous shift of both arguments, and $\VV_0$ commutes with shifts. Hence
\begin{align*}
\{\psi_h^\star,\VV_0(\eta_h-\widehat\eta_h(0))\}
&=\{\DD r_h^\star,\VV_0\DD f_h\}
+\widehat f_h(0)\,\{\EE{-h/2}\DD r_h^\star,\VV_0(\xi_h-1)\}\\
&\qquad+\overline{\widehat r_h^\star(0)}\,\{\xi_h^\star,\VV_0\EE{-h/2}\DD f_h\}
+\overline{\widehat r_h^\star(0)}\,\widehat f_h(0)\,\{\xi_h^\star,\VV_0(\xi_h-1)\}.
\end{align*}
The last three brackets vanish by Lemma \ref{lemma:stab:comb}. In the second bracket, $\EE{-h/2}\DD r_h^\star=\psi_h^\star-\widehat r_h^\star(0)\xi_h^\star$ belongs to $T_h^\star$ and has zero mean. In the third one, $\EE{-h/2}\DD f_h\in T_h$ has zero mean. In the fourth one,
\[
\{\xi_h^\star,\VV_0(\xi_h-1)\}=\{\xi_h^\star,\VV_0\xi_h\}-\{\xi_h^\star,1\}=\widehat{\xi_h}(0)-1=0 .
\]
Adding up,
\[
\{\psi_h^\star,\VV_0\eta_h\}=\{\DD r_h^\star,\VV_0\DD f_h\}+(r_h^\star,\JJ f_h)=\omega_{0,h}(r_h^\star,f_h),
\]
which is \eqref{eq:stab:hyp:identity}.

\step{conclusion.} Theorem \ref{th:stab:log:model}, with $\theta=\frac1{2\pi\imath}$ and index $s-1<-\frac12$, states that
\[
\sup_{0\ne\psi_h^\star\in T_h^\star}\frac{|\{\psi_h^\star,\VV_0\eta_h\}|}{\|\psi_h^\star\|_{s-1}}\ge c\|\eta_h\|_{s-1}\qquad\forall\eta_h\in T_h .
\]
Let $f_h\in S_h$ and $\eta_h:=\mathrm L_hf_h$. Since $\mathrm L_h^\star$ is a bijection from $S_h^\star$ onto $T_h^\star$, we can write $\psi_h^\star=\mathrm L_h^\star r_h^\star$ in the supremum. By \eqref{eq:stab:hyp:identity} and \eqref{eq:stab:Lh},
\[
\sup_{0\ne r_h^\star\in S_h^\star}\frac{|\omega_{0,h}(r_h^\star,f_h)|}{\|r_h^\star\|_s}
\ge c\,\sup_{0\ne r_h^\star\in S_h^\star}\frac{|\{\mathrm L_h^\star r_h^\star,\VV_0\mathrm L_hf_h\}|}{\|\mathrm L_h^\star r_h^\star\|_{s-1}}
\ge c\,\|\mathrm L_hf_h\|_{s-1}\ge c\,\|f_h\|_s .
\]
This is the statement.
\end{proof}

The next step is a constant leading coefficient $a_1$. A constant $a_1\equiv c\ne0$ reduces to $a_1\equiv1$ after division of $\WW$ by $c$. It is also the case to which Lemma \ref{lemma:stab:M} reduces the general one, by a change of unknown.

\begin{proposition}[constant leading coefficient]\label{prop:stab:hyp:pert}
Let $a\in(\frac12,1]$ and $s<\frac12$. Assume that the leading coefficient of $\VV_p$ is constant, $a_1\equiv1$, so that
\[
\VV_p=\VV_0+\mathcal R_p,\qquad \VV_0=\HH\DD_{-1}+\JJ,\quad \mathcal R_p\in\mathcal E(-2),
\]
with $\VV_0$ the model operator \eqref{eq:V0model}. Assume also that $\WW=-\DD\VV_p\DD+\VV_r$ is injective on $\Dcal$. Then there exist $c_s>0$ and $h_0>0$ such that the semidiscrete form
\[
\widetilde\omega_h(r_h^\star,f_h)=\{\DD r_h^\star,(\VV_0+\mathcal R_p)\DD f_h\}+(r_h^\star,\VV_rf_h)
\]
of \eqref{eq:omegah:semi} satisfies
\[
\inf_{0\ne f_h\in S_h}\sup_{0\ne r_h^\star\in S_h^\star}\frac{|\widetilde\omega_h(r_h^\star,f_h)|}{\|f_h\|_s\|r_h^\star\|_s}\ge c_s\qquad\forall h\le h_0 .
\]
The fully discrete form
\[
\omega_h(r_h^\star,f_h)=\{\DD r_h^\star,(\VV_0+\mathcal R_p)\DD f_h\}+\{\bQh^\star\Delta_h^{1/24}r_h^\star,\VV_r\bQh\Delta_h^{1/24}f_h\}
\]
of \eqref{eq:omegah} satisfies the same inf-sup condition.
\end{proposition}

\begin{proof}
We prove the inf-sup condition for $s\in(0,\frac12)$. This is enough: by the monotonicity of Section \ref{sec:stab:scale}, an inf-sup condition that holds for every $s$ in an interval $(s_1,\frac12)$ holds for every $s<\frac12$. For $s\in(0,\frac12)$, Lemma \ref{lemma:stab:hyp:semi} shows that $\omega_h$ and the semidiscrete form $\widetilde\omega_h$ differ by $\mathcal O(h^s)$ in these norms. Hence we prove the inf-sup condition for $\widetilde\omega_h$. We split $\WW$ into the model operator \eqref{eq:W0model} and a perturbation,
\[
\WW=\WW_0+\AA,\qquad \AA:=-\DD\mathcal R_p\DD+\VV_r',\qquad\VV_r':=\VV_r-\JJ\in\mathcal E(-1),
\]
so that
\[
\widetilde\omega_h(r_h^\star,f_h)=\omega_{0,h}(r_h^\star,f_h)+\{\DD r_h^\star,\mathcal R_p\DD f_h\}+(r_h^\star,\VV_r'f_h).
\]
We apply Theorem \ref{lemma:stab:pert} with $X_h=S_h$, $Y_h^\star=S_h^\star$,
\[
s_X=s_Y=s,\qquad W=H^{s+1},\qquad\varepsilon=s,\qquad\Pi_h=\Dh,\qquad\mathrm B=\WW_0,
\]
the operator $\AA$ above, and
\[
b_h:=\omega_{0,h},\qquad p_h(r_h^\star,f_h):=\{\DD r_h^\star,\mathcal R_p\DD f_h\}+(r_h^\star,\VV_r'f_h).
\]
For $w\in W$, the pairing of $r_h^\star$ with $\WW_0w$ is
\[
(r_h^\star,\WW_0w):=(\DD r_h^\star,\VV_0\DD w)+(r_h^\star,\JJ w),
\]
which is defined because $\VV_0\DD w\in H^{s+1}$ is continuous. In the same way,
\[
(r_h^\star,\AA f_h)=(\DD r_h^\star,\mathcal R_p\DD f_h)+(r_h^\star,\VV_r'f_h),
\]
where $\mathcal R_p\DD f_h\in H^{s+1}$ is continuous. We check the four hypotheses:

\begin{hypcheck}
\item The operator $\WW_0$ is diagonal in Fourier space, with symbol $1$ at $n=0$ and $-2\pi\imath|n|$ at $n\ne0$. Hence it is an isomorphism from $H^t$ onto $H^{t-1}$ for every $t$. In particular it is injective, as Theorem \ref{lemma:stab:pert} requires of $\mathrm B$. Since $\AA\in\PDO(0)$,
\[
\WW_0^{-1}\AA\in\PDO(-1).
\]
Hence $\WW_0^{-1}\AA$ is bounded from $H^s$ into $H^{s+1}=W$. Moreover,
\[
\WW=\WW_0(\II+\WW_0^{-1}\AA),
\]
and $\WW$ is injective on $\Dcal$. Lemma \ref{lemma:fredholm}\ref{item:lemma:fredholm:b}, with $\mathrm T_0=\WW_0$, $m=1$ and $\mathrm C=\WW_0^{-1}\AA$, shows that $\WW$ is an isomorphism from $H^s$ onto $H^{s-1}$. Hence $\II+\WW_0^{-1}\AA=\WW_0^{-1}\WW$ is invertible in $H^s$.
\item This is Proposition \ref{prop:stab:hyp:model}.
\item We use Theorem \ref{th:cons:log:S}. It states that, for $\mathrm G\in\mathcal E(-1)$ and $t\in[0,3]$,
\begin{alignat*}{6}
|(r_h^\star,\mathrm G\eta)-\{\bQh^\star\Delta_h^{1/24}r_h^\star,\mathrm G\bQh\Delta_h^{1/24}\Dh\eta\}|&\le Ch^t\|r_h^\star\|_0\|\eta\|_t,&\qquad&\eta\in H^t,\\
|(\DD r_h^\star,\mathrm G\DD\eta)-\{\DD r_h^\star,\mathrm G\DD\Dh\eta\}|&\le Ch^t\|r_h^\star\|_0\|\eta\|_{t+1},&&\eta\in H^{t+1}.
\end{alignat*}
We apply the second estimate to $\VV_0$, with $t=s$ and $\eta=w$. The term with $\JJ$ is exact, because $\Dh w$ and $w$ have the same mean value. Since $s>0$, the norm $\|r_h^\star\|_0$ is bounded by $\|r_h^\star\|_s$, and
\[
|(r_h^\star,\WW_0w)-\omega_{0,h}(r_h^\star,\Dh w)|\le Ch^s\|r_h^\star\|_s\|w\|_{s+1}.
\]
Lemma \ref{lemma:approx}, applied as in case \eqref{eq:stab:id:pert:a} of Theorem \ref{th:stab:id:pert}, gives
\[
\|\Dh w-w\|_s\le Ch^{1-s}\|w\|_1\le Ch^s\|w\|_{s+1}.
\]
\item The operator $\mathcal R_p\in\mathcal E(-2)$ maps $H^{s-1}$ into $H^{s+1}$, so that $\mathcal R_p\DD f_h$ is continuous and its bracket with $\DD r_h^\star$ is a pairing. Hence
\[
p_h(r_h^\star,f_h)=(\DD r_h^\star,\mathcal R_p\DD f_h)+(r_h^\star,\VV_r'f_h)=(r_h^\star,\AA f_h),
\]
and the estimate holds with zero on the right-hand side.
\end{hypcheck}
Theorem \ref{lemma:stab:pert} gives the inf-sup condition for $\widetilde\omega_h$, and Lemma \ref{lemma:stab:hyp:semi} gives it for $\omega_h$.
\end{proof}

The last step for $\vartheta=0$ is a variable leading coefficient $a_1$. The Helmholtz operators do not need it, since their leading coefficient $a_1\equiv\frac\imath2$ is constant (Proposition \ref{prop:classes}). We include it for completeness, because it covers the generic class. The proof is based on a change of unknown that moves $a_1$ from the operator to the unknown. Lemma \ref{lemma:stab:M} makes it at the continuous level, and transforms $\WW$ into an operator with leading coefficient $1$, to which Proposition \ref{prop:stab:hyp:pert} applies. Lemma \ref{lemma:stab:Mh} builds its discrete counterpart, and Proposition \ref{prop:stab:hyp:var} compares the two discrete forms.

The principal part of $\WW=-\DD\VV_p\DD+\VV_r$, with $\VV_p=(\VV_0+\mathcal R_p)\bs a_1$, is $-\DD\VV_0\bs a_1\DD$. The operator $\mathrm M$ of the next lemma moves $a_1$ from the operator to the unknown: $\DD\mathrm Mf$ and $\bs a_1\DD f$ differ by a constant plus a multiple of $a_1$, and $\DD\VV_0$ kills the constant. Hence $-\DD\VV_0\bs a_1\DD f$ and $-\DD\VV_0\DD(\mathrm Mf)$ differ by a smoothing operator of rank one, and in the unknown $\mathrm Mf$ the leading coefficient is $1$.

\begin{lemma}[a continuous change of unknown]\label{lemma:stab:M}
Let $a_1\in\Dcal$ be a non-vanishing function, and let $\WW=-\DD\VV_p\DD+\VV_r$, with
\[
\VV_p=(\VV_0+\mathcal R_p)\bs a_1,\qquad\VV_0=\HH\DD_{-1}+\JJ,\qquad\mathcal R_p\in\mathcal E(-2),\quad\VV_r\in\mathcal E(-1).
\]
Let
\[
\mathrm M:=(\DD_{-1}+\JJ)\bs a_1(\DD+\JJ),\qquad\mathrm M^{-1}=(\DD_{-1}+\JJ)\bs a_1^{-1}(\DD+\JJ).
\]
\begin{enumerate}[nosep,label=\textup{(\alph*)},ref=\textup{(\alph*)}]
\item\label{item:lemma:stab:M:a} $\mathrm M$ is an isomorphism of $H^t$ for every $t$, with inverse $\mathrm M^{-1}$, and it maps $\Dcal$ onto $\Dcal$.
\item\label{item:lemma:stab:M:b} The operator $\WW_1:=\WW\mathrm M^{-1}$ is
\begin{equation}\label{eq:stab:W1}
\begin{aligned}
\WW_1&=-\DD\VV_0\DD-\DD\mathcal R_p\DD+\mathcal R_1,\\
\mathcal R_1&:=-\DD\mathcal R_p\JJ+\DD(\VV_0+\mathcal R_p)\bs a_1\JJ\bs a_1^{-1}(\DD+\JJ)+\VV_r\mathrm M^{-1}\in\mathcal E(-1).
\end{aligned}
\end{equation}
\end{enumerate}
\end{lemma}

\begin{proof}
We prove the two items in order.

\proofstep{Proof of \ref{item:lemma:stab:M:a}.} The operators $\DD+\JJ:H^t\to H^{t-1}$ and $\DD_{-1}+\JJ:H^{t-1}\to H^t$ are inverse to each other. The multiplications by $a_1$ and by $a_1^{-1}$ are bounded in every $H^t$, since $a_1$ is smooth and does not vanish. Hence $\mathrm M$ is an isomorphism of $H^t$, with inverse $\mathrm M^{-1}$. The four operators map $\Dcal$ into $\Dcal$, and so do $\mathrm M$ and $\mathrm M^{-1}$.

\proofstep{Proof of \ref{item:lemma:stab:M:b}.} Since $\DD\mathrm M^{-1}=(\II-\JJ)\bs a_1^{-1}(\DD+\JJ)$,
\[
\begin{aligned}
-\DD\VV_p\DD\mathrm M^{-1}&=-\DD(\VV_0+\mathcal R_p)\bs a_1(\II-\JJ)\bs a_1^{-1}(\DD+\JJ)\\
&=-\DD(\VV_0+\mathcal R_p)(\DD+\JJ)+\DD(\VV_0+\mathcal R_p)\bs a_1\JJ\bs a_1^{-1}(\DD+\JJ).
\end{aligned}
\]
Since $\DD\VV_0\JJ=0$, the first term is $-\DD\VV_0\DD-\DD\mathcal R_p\DD-\DD\mathcal R_p\JJ$. Adding $\VV_r\mathrm M^{-1}$ gives the identity \eqref{eq:stab:W1} for $\WW_1$. It remains to show that $\mathcal R_1\in\mathcal E(-1)$. The first two terms of $\mathcal R_1$ are of rank one with smooth kernels. For the third one, we expand
\[
\mathrm M^{-1}=\DD_{-1}\bs a_1^{-1}\DD+\big(\DD_{-1}\bs a_1^{-1}\JJ+\JJ\bs a_1^{-1}\DD+\JJ\bs a_1^{-1}\JJ\big).
\]
The three terms in brackets contain $\JJ\in\PDO(-\infty)$, and they are smoothing. For the first term we use three rules of Section \ref{sec:bie:periodic}. A composition with $\DD_{-1}$ maps $\mathcal E(-1)$ into $\mathcal E(-2)$, by rule \ref{item:closure:int}. A multiplication by a smooth function does not change the class, by rule \ref{item:closure:mult}. A composition with $\DD$ maps $\mathcal E(-2)$ into $\mathcal E(-1)$, by rule \ref{item:closure:diff}. Hence
\[
\VV_r\DD_{-1}\in\mathcal E(-2),\qquad\VV_r\DD_{-1}\bs a_1^{-1}\in\mathcal E(-2),\qquad\VV_r\DD_{-1}\bs a_1^{-1}\DD\in\mathcal E(-1),
\]
and therefore
\[
\VV_r\mathrm M^{-1}=\VV_r\DD_{-1}\bs a_1^{-1}\DD+\PDO(-\infty)\in\mathcal E(-1).
\]
\end{proof}

The discrete counterpart of $\mathrm M$ is the operator $\mathrm M_h$ of the next lemma. It maps $f_h\in S_h$ with $\mathrm L_h$ to a combination of Dirac deltas, where the multiplication by the values of $a_1$ at the breakpoints is well defined, and it maps the result back to $S_h$ with $\mathrm L_h^{-1}$. Now $\DD\mathrm M_hf_h$ and $\bs a_1\DD f_h$ differ by a comb at the breakpoints, the rectangular rule for a smooth function $u$ that depends on $f_h$ through two numbers. The comb is not smooth, and this is the price of the discrete change of unknown. However, as the proof of Proposition \ref{prop:stab:hyp:var} shows, when tested with the discrete forms the comb differs from $u$ by a term of order $h$. Therefore the discrete form of $\WW$ is a perturbation of order $h$ of the discrete form of $\WW_1=\WW\mathrm M^{-1}$, written in the unknown $\mathrm M_hf_h$. The latter satisfies the inf-sup condition, by Proposition \ref{prop:stab:hyp:pert}, and for $h$ small enough the condition is transferred to the former. The lemma collects the identities and bounds of $\mathrm M_h$ that this proof needs.

\begin{lemma}[a discrete change of unknown]\label{lemma:stab:Mh}
Let $a_1\in\Dcal$ be a non-vanishing function, and let $a_{-h/2}:=a_1(\cdot+\frac h2)$. Let
\[
\mathrm M:=(\DD_{-1}+\JJ)\bs a_1(\DD+\JJ),\qquad\mathrm M^{-1}=(\DD_{-1}+\JJ)\bs a_1^{-1}(\DD+\JJ),
\]
and
\[
\mathrm M_h:=\mathrm L_h^{-1}\bs a_{-h/2}\mathrm L_h:S_h\to S_h,
\]
where $\mathrm L_h=\EE{-h/2}\DD+\xi_h\JJ$ is the bijection of Lemma \ref{lemma:stab:Lh}. For $f_h\in S_h$, let
\[
\mu:=\JJ(\mathrm M_hf_h),\qquad u:=\widehat f_h(0)\,a_1-\mu,\qquad w:=\mathrm M^{-1}\mathrm M_hf_h-f_h,\qquad\nu:=\mu\JJ\big(\bs a_1^{-1}(1-\EE{h/2}\xi_h)\big).
\]
The following holds, with constants independent of $h$ and $f_h$.
\begin{enumerate}[nosep,label=\textup{(\alph*)},ref=\textup{(\alph*)}]
\item\label{item:lemma:stab:Mh:a} For $s<\frac12$,
\[
c\|f_h\|_s\le\|\mathrm M_hf_h\|_s\le C\|f_h\|_s\qquad\forall f_h\in S_h .
\]
\item\label{item:lemma:stab:Mh:b} For $f_h\in S_h$,
\begin{equation}\label{eq:stab:MMh}
\DD\mathrm M_hf_h=\bs a_1\DD f_h+\bs u\EE{h/2}\xi_h,\qquad\JJ\bs a_1^{-1}(\DD+\JJ)\mathrm M_hf_h=\widehat f_h(0)+\nu .
\end{equation}
\item\label{item:lemma:stab:Mh:c} For $t\ge1$ and $f_h\in S_h$,
\[
|\mu|\le C\|f_h\|_0,\qquad\|u\|_t\le C\|f_h\|_0,\qquad|\nu|\le Ch^t\|f_h\|_0,\qquad\|w\|_{-t}\le Ch^t\|f_h\|_0 ,
\]
with $C$ independent of $h$ and $f_h$.
\end{enumerate}
\end{lemma}

\begin{proof}
The operator $\mathrm L_h$ is the discrete counterpart of $\DD+\JJ$, and the multiplication by $a_{-h/2}$ on $T_h$ takes the values of $a_1$ at the breakpoints. We prove the three items in order.

\proofstep{Proof of \ref{item:lemma:stab:Mh:a}.} Straightforward from \eqref{eq:stab:Lh} in Lemma \ref{lemma:stab:Lh}, since the multiplication by $a_{-h/2}^{\pm1}$ is bounded in $H^{s-1}$ uniformly in $h$: $a_1$ is smooth and does not vanish.

\proofstep{Proof of \ref{item:lemma:stab:Mh:b}.} By definition, 
\[
\EE{-h/2}\DD\mathrm M_hf_h+\mu\,\xi_h=\mathrm L_h\mathrm M_hf_h=\bs a_{-h/2}\mathrm L_hf_h=\bs a_{-h/2}\EE{-h/2}\DD f_h+\widehat f_h(0)\,\bs a_{-h/2}\xi_h .
\]
Applying $\EE{h/2}$ and using that $\EE{h/2}(\bs a_{-h/2}\varphi)=\bs a_1\EE{h/2}\varphi$ yield 
\[
\DD\mathrm M_hf_h+\mu\EE{h/2}\xi_h=\bs a_1\DD f_h+\widehat f_h(0)\,\bs a_1\EE{h/2}\xi_h ,
\]
which is the first identity of \eqref{eq:stab:MMh}. Both terms on its right-hand side are combinations of Dirac deltas at the breakpoints.

\proofstep{An expression for $\bs a_1^{-1}(\DD+\JJ)\mathrm M_hf_h$.} By the first identity of \eqref{eq:stab:MMh} and $\JJ\mathrm M_hf_h=\mu$,
\[
(\DD+\JJ)\mathrm M_hf_h=\bs a_1\DD f_h+\bs u\EE{h/2}\xi_h+\mu .
\]
We multiply by $a_1^{-1}$. Since $a_1^{-1}u=\widehat f_h(0)-\mu\,a_1^{-1}$,
\begin{equation}\label{eq:stab:MMh2}
\bs a_1^{-1}(\DD+\JJ)\mathrm M_hf_h=\DD f_h+\widehat f_h(0)\EE{h/2}\xi_h+\mu\,\bs a_1^{-1}(1-\EE{h/2}\xi_h) .
\end{equation}
The mean value of $\DD f_h$ vanishes, and that of $\EE{h/2}\xi_h$ is $1$. Hence the mean value of the right-hand side is $\widehat f_h(0)+\nu$, which is the second identity of \eqref{eq:stab:MMh}.

\proofstep{Proof of \ref{item:lemma:stab:Mh:c}.} We begin with $\mu$ and $u$. The number $\mu$ is the mean value of $\mathrm M_hf_h$, and it depends linearly on $f_h$. By \ref{item:lemma:stab:Mh:a} with $s=0$,
\[
|\mu|\le\|\mathrm M_hf_h\|_0\le C\|f_h\|_0 .
\]
Since $|\widehat f_h(0)|\le\|f_h\|_0$,
\[
\|u\|_t\le|\widehat f_h(0)|\,\|a_1\|_t+|\mu|\le C\|f_h\|_0 .
\]
The remaining bounds follow from the norm of the comb \eqref{eq:comb:norm},
\[
\|\xi_h-1\|_{-t}=\big(2\zeta(2t)\big)^{1/2}\,h^t .
\]
The shift $\EE{h/2}$ is an isometry of every Sobolev space and fixes the constants, so that
\[
\|1-\EE{h/2}\xi_h\|_{-t}=\|1-\xi_h\|_{-t}\le Ch^t .
\]
We continue with $\nu$. It is $\mu$ times the mean value of the product of $a_1^{-1}$ and $1-\EE{h/2}\xi_h$, that is, $\mu$ times the error of the rectangular rule for $a_1^{-1}$ on the grid of breakpoints. Hence
\[
|\nu|\le|\mu|\,\|a_1^{-1}\|_t\|1-\EE{h/2}\xi_h\|_{-t}\le Ch^t|\mu|\le Ch^t\|f_h\|_0 .
\]
Finally, we bound $w$. We apply $\DD_{-1}+\JJ$ to \eqref{eq:stab:MMh2}. Since $\DD_{-1}\DD=\II-\JJ$,
\[
(\DD_{-1}+\JJ)\DD f_h=f_h-\widehat f_h(0),\qquad(\DD_{-1}+\JJ)\EE{h/2}\xi_h=\DD_{-1}\EE{h/2}\xi_h+1 .
\]
Therefore
\[
w=\mathrm M^{-1}\mathrm M_hf_h-f_h=\widehat f_h(0)\DD_{-1}\EE{h/2}\xi_h+\mu(\DD_{-1}+\JJ)\big(\bs a_1^{-1}(1-\EE{h/2}\xi_h)\big).
\]
The operator $\DD_{-1}$ vanishes on the constants and maps $H^{-t-1}$ into $H^{-t}$, the multiplication by $a_1^{-1}$ is bounded in $H^{-t}$, and $\DD_{-1}+\JJ$ maps $H^{-t}$ into $H^{1-t}$. Therefore
\begin{align*}
\|w\|_{-t}&\le|\widehat f_h(0)|\,\|\DD_{-1}\EE{h/2}(\xi_h-1)\|_{-t}+|\mu|\,\big\|(\DD_{-1}+\JJ)\big(\bs a_1^{-1}(1-\EE{h/2}\xi_h)\big)\big\|_{1-t}\\
&\le C\big(\|\xi_h-1\|_{-t-1}+\|1-\EE{h/2}\xi_h\|_{-t}\big)\|f_h\|_0\le Ch^t\|f_h\|_0 .
\end{align*}
\end{proof}

\begin{proposition}[variable leading coefficient]\label{prop:stab:hyp:var}
Let $a\in(\frac12,1]$ and $s<\frac12$. Let $\WW=-\DD\VV_p\DD+\VV_r$, with
\[
\VV_p=\bs a_1\HH\DD_{-1}+\mathcal R_p,\qquad \mathcal R_p\in\mathcal E(-2),\quad \VV_r\in\mathcal E(-1),
\]
where the leading coefficient $a_1\in\Dcal$ is a non-vanishing function. Assume that $\WW$ is injective on $\Dcal$. Then there exist $c_s>0$ and $h_0>0$ such that the discrete form
\[
\omega_h(r_h^\star,f_h)=\{\DD r_h^\star,\VV_p\DD f_h\}+\{\bQh^\star\Delta_h^{1/24}r_h^\star,\VV_r\bQh\Delta_h^{1/24}f_h\}
\]
of \eqref{eq:omegah} satisfies
\[
\inf_{0\ne f_h\in S_h}\sup_{0\ne r_h^\star\in S_h^\star}\frac{|\omega_h(r_h^\star,f_h)|}{\|f_h\|_s\|r_h^\star\|_s}\ge c_s\qquad\forall h\le h_0 .
\]
\end{proposition}

\begin{proof}
By the monotonicity of Section \ref{sec:stab:scale}, it suffices to prove the inf-sup condition for every $s\in(0,\frac12)$. Lemma \ref{lemma:stab:hyp:semi} shows that $\omega_h$ and the semidiscrete form
\[
\widetilde\omega_h(r_h^\star,f_h)=\{\DD r_h^\star,\VV_p\DD f_h\}+(r_h^\star,\VV_rf_h)
\]
of \eqref{eq:omegah:semi} differ by $\mathcal O(h^s)$ in these norms. Hence we prove the inf-sup condition for $\widetilde\omega_h$. As in Step 2 of Theorem \ref{th:stab:log}, we write
\[
\VV_p=(\VV_0+\mathcal R_p)\bs a_1,\qquad\VV_0=\HH\DD_{-1}+\JJ,\qquad\mathcal R_p\in\mathcal E(-2),
\]
where $\mathcal R_p$ has been renamed. Then $\WW$ satisfies the hypotheses of Lemma \ref{lemma:stab:M}. Let $\mathrm M$ be the operator of that lemma. By Lemma \ref{lemma:stab:M}\ref{item:lemma:stab:M:b},
\[
\WW_1:=\WW\mathrm M^{-1}=-\DD(\VV_0+\mathcal R_p)\DD+\mathcal R_1,\qquad\mathcal R_1\in\mathcal E(-1).
\]
By Lemma \ref{lemma:stab:M}\ref{item:lemma:stab:M:a}, $\mathrm M^{-1}$ maps $\Dcal$ onto $\Dcal$. Since $\WW$ is injective on $\Dcal$, so is $\WW_1$. Hence Proposition \ref{prop:stab:hyp:pert} applies to $\WW_1$, with $\mathcal R_1$ in place of $\VV_r$: there exist $c_s^{(1)}>0$ and $h_0>0$ such that its semidiscrete form
\[
\widetilde\omega_h^{(1)}(r_h^\star,g_h):=\{\DD r_h^\star,(\VV_0+\mathcal R_p)\DD g_h\}+(r_h^\star,\mathcal R_1g_h),\qquad r_h^\star\in S_h^\star,\ g_h\in S_h,
\]
satisfies, for $h\le h_0$,
\[
\sup_{0\ne r_h^\star\in S_h^\star}\frac{|\widetilde\omega_h^{(1)}(r_h^\star,g_h)|}{\|r_h^\star\|_s}\ge c_s^{(1)}\|g_h\|_s\qquad\forall g_h\in S_h .
\]
We now insert the discrete change of unknown $\mathrm M_h=\mathrm L_h^{-1}\bs a_{-h/2}\mathrm L_h$ of Lemma \ref{lemma:stab:Mh}. We take $g_h=\mathrm M_hf_h$ and use the lower bound $\|\mathrm M_hf_h\|_s\ge c\|f_h\|_s$ of Lemma \ref{lemma:stab:Mh}\ref{item:lemma:stab:Mh:a}. Then, with $\widetilde c_s^{(1)}:=c\,c_s^{(1)}$,
\begin{equation}\label{eq:stab:hyp:W1infsup}
\sup_{0\ne r_h^\star\in S_h^\star}\frac{|\widetilde\omega_h^{(1)}(r_h^\star,\mathrm M_hf_h)|}{\|r_h^\star\|_s}\ge\widetilde c_s^{(1)}\|f_h\|_s\qquad\forall f_h\in S_h .
\end{equation}
This is an inf-sup condition for the form $\widetilde\omega_h^{(1)}(\cdot,\mathrm M_h\,\cdot)$ on $S_h^\star\times S_h$. It remains to compare this form with $\widetilde\omega_h$.

\proofstep{The claim.} For $f_h\in S_h$, let $\mu$, $u$, $w$ and $\nu$ be the quantities of Lemma \ref{lemma:stab:Mh}. We claim that
\begin{equation}\label{eq:stab:hyp:compare}
|\widetilde\omega_h^{(1)}(r_h^\star,\mathrm M_hf_h)-\widetilde\omega_h(r_h^\star,f_h)|\le Ch\|r_h^\star\|_0\|f_h\|_0\qquad\forall r_h^\star\in S_h^\star,\ f_h\in S_h .
\end{equation}
We first show that the claim gives the inf-sup condition. Then we write the difference of the two forms as a sum of three terms, and we bound them.

\proofstep{The claim gives the inf-sup condition.} Since $s>0$, the norms $\|r_h^\star\|_0$ and $\|f_h\|_0$ are bounded by $\|r_h^\star\|_s$ and $\|f_h\|_s$. Hence, by \eqref{eq:stab:hyp:W1infsup} and the claim,
\begin{align*}
\sup_{0\ne r_h^\star\in S_h^\star}\frac{|\widetilde\omega_h(r_h^\star,f_h)|}{\|r_h^\star\|_s}
&\ge\sup_{0\ne r_h^\star\in S_h^\star}\frac{|\widetilde\omega_h^{(1)}(r_h^\star,\mathrm M_hf_h)|}{\|r_h^\star\|_s}-Ch\|f_h\|_s\\
&\ge\big(\widetilde c_s^{(1)}-Ch\big)\|f_h\|_s .
\end{align*}
For $h$ small enough, the right-hand side is bounded below by $\frac12\widetilde c_s^{(1)}\|f_h\|_s$. This is the inf-sup condition for $\widetilde\omega_h$.

\proofstep{The difference of the forms.} We compute the form of $\WW_1$ at $\mathrm M_hf_h$,
\[
\widetilde\omega_h^{(1)}(r_h^\star,\mathrm M_hf_h)=\{\DD r_h^\star,(\VV_0+\mathcal R_p)\DD\mathrm M_hf_h\}+(r_h^\star,\mathcal R_1\mathrm M_hf_h),
\]
where, by \eqref{eq:stab:W1},
\[
\mathcal R_1=-\DD\mathcal R_p\JJ+\DD(\VV_0+\mathcal R_p)\bs a_1\JJ\bs a_1^{-1}(\DD+\JJ)+\VV_r\mathrm M^{-1}.
\]
We treat the two terms separately. In the first one, Lemma \ref{lemma:stab:Mh}\ref{item:lemma:stab:Mh:b} gives
\[
\DD\mathrm M_hf_h=\bs a_1\DD f_h+\bs u\EE{h/2}\xi_h,
\]
where the two terms on the right-hand side are combinations of Dirac deltas at the breakpoints. The operator $\VV_0+\mathcal R_p$ maps each of them to a function that is smooth away from the breakpoints, so that the bracket with $\DD r_h^\star$ is defined. Therefore, we can write
\[
\{\DD r_h^\star,(\VV_0+\mathcal R_p)\DD\mathrm M_hf_h\}=\{\DD r_h^\star,(\VV_0+\mathcal R_p)\bs a_1\DD f_h\}+\{\DD r_h^\star,(\VV_0+\mathcal R_p)\bs u\EE{h/2}\xi_h\}.
\]
In the first term on the right-hand side we recall that $\VV_p=(\VV_0+\mathcal R_p)\bs a_1$. Hence it is
\[
\{\DD r_h^\star,(\VV_0+\mathcal R_p)\bs a_1\DD f_h\}=\{\DD r_h^\star,\VV_p\DD f_h\},
\]
the first term of $\widetilde\omega_h(r_h^\star,f_h)$.
In the second term of $\widetilde\omega_h^{(1)}(r_h^\star,\mathrm M_hf_h)$ we insert the three terms of $\mathcal R_1$. We use that $\JJ\mathrm M_hf_h=\mu$, the second identity of \eqref{eq:stab:MMh},
\[
\JJ\bs a_1^{-1}(\DD+\JJ)\mathrm M_hf_h=\widehat f_h(0)+\nu,
\]
and the definition of $w$. Then
\[
\mathcal R_1\mathrm M_hf_h=-\mu\,\DD\mathcal R_p1+\big(\widehat f_h(0)+\nu\big)\DD(\VV_0+\mathcal R_p)a_1+\VV_rf_h+\VV_rw .
\]
Two of the terms on the right-hand side combine. Since $\DD\VV_01=0$, 
\[
-\mu\,\DD\mathcal R_p1+\widehat f_h(0)\,\DD(\VV_0+\mathcal R_p)a_1=\DD(\VV_0+\mathcal R_p)\big(\widehat f_h(0)\,a_1-\mu\big)=\DD(\VV_0+\mathcal R_p)u .
\]
Since $(r_h^\star,\DD\varphi)=-(\DD r_h^\star,\varphi)$ for a smooth function $\varphi$, we get
\[
(r_h^\star,\mathcal R_1\mathrm M_hf_h)=-(\DD r_h^\star,(\VV_0+\mathcal R_p)u)+\nu\,(r_h^\star,\DD(\VV_0+\mathcal R_p)a_1)+(r_h^\star,\VV_rf_h)+(r_h^\star,\VV_rw).
\]
The terms $\{\DD r_h^\star,\VV_p\DD f_h\}$ and $(r_h^\star,\VV_rf_h)$ add up to $\widetilde\omega_h(r_h^\star,f_h)$. Therefore
\begin{equation}\label{eq:stab:hyp:diff}
\widetilde\omega_h^{(1)}(r_h^\star,\mathrm M_hf_h)-\widetilde\omega_h(r_h^\star,f_h)=T_1+T_2+T_3,
\end{equation}
with
\begin{align*}
T_1&:=\{\DD r_h^\star,(\VV_0+\mathcal R_p)\bs u\EE{h/2}\xi_h\}-(\DD r_h^\star,(\VV_0+\mathcal R_p)u),\\
T_2&:=\nu\,(r_h^\star,\DD(\VV_0+\mathcal R_p)a_1),\\
T_3&:=(r_h^\star,\VV_rw).
\end{align*}
The term $T_1$ compares $u$ with the comb $\bs u\EE{h/2}\xi_h$, the rectangular rule for $u$ on the grid of breakpoints. The terms $T_2$ and $T_3$ carry the small quantities $\nu$ and $w$. We bound the three terms by $Ch\|r_h^\star\|_0\|f_h\|_0$.

\proofstep{The terms $T_2$ and $T_3$.} By Lemma \ref{lemma:stab:Mh}\ref{item:lemma:stab:Mh:c} with $t=1$,
\[
|\nu|\le Ch\|f_h\|_0,\qquad\|w\|_{-1}\le Ch\|f_h\|_0 .
\]
The function $\DD(\VV_0+\mathcal R_p)a_1$ is smooth and does not depend on $h$, and $\VV_r\in\PDO(-1)$ maps $H^{-1}$ into $H^0$. Hence
\begin{align*}
|T_2|&\le|\nu|\,\|r_h^\star\|_0\|\DD(\VV_0+\mathcal R_p)a_1\|_0\le Ch\|r_h^\star\|_0\|f_h\|_0,\\
|T_3|&\le\|r_h^\star\|_0\|\VV_rw\|_0\le C\|r_h^\star\|_0\|w\|_{-1}\le Ch\|r_h^\star\|_0\|f_h\|_0 .
\end{align*}

\proofstep{The term $T_1$.} We split it into the part with $\VV_0$ and the part with $\mathcal R_p$:
\begin{align*}
T_1&=T_1^0+T_1^p,\\
T_1^0&:=\{\DD r_h^\star,\VV_0\bs u\EE{h/2}\xi_h\}-(\DD r_h^\star,\VV_0u),\\
T_1^p&:=\{\DD r_h^\star,\mathcal R_p\bs u\EE{h/2}\xi_h\}-(\DD r_h^\star,\mathcal R_pu).
\end{align*}
We begin with $T_1^p$. Since $\mathcal R_p\in\PDO(-2)$ maps $H^{-1}$ into $H^1$, the function $\mathcal R_p\bs u\EE{h/2}\xi_h$ is continuous, and its bracket with $\DD r_h^\star$ is a pairing. Hence
\begin{align*}
|T_1^p|&=|(\DD r_h^\star,\mathcal R_p\bs u(\EE{h/2}\xi_h-1))|\\
&\le\|\DD r_h^\star\|_{-1}\|\mathcal R_p\bs u(\EE{h/2}\xi_h-1)\|_1\\
&\le C\|r_h^\star\|_0\|\bs u(\EE{h/2}\xi_h-1)\|_{-1}\\
&\le C\|r_h^\star\|_0\|f_h\|_0\|\EE{h/2}\xi_h-1\|_{-1}\le Ch\|r_h^\star\|_0\|f_h\|_0 .
\end{align*}
Here we have used that $\|\DD r_h^\star\|_{-1}\le C\|r_h^\star\|_0$, that $\|\EE{h/2}\xi_h-1\|_{-1}=\|\xi_h-1\|_{-1}\le Ch$, by \eqref{eq:comb:norm}, and that the multiplication by $a_1$ is bounded in $H^{-1}$, so that
\[
\|\bs u\varphi\|_{-1}\le C\big(|\widehat f_h(0)|+|\mu|\big)\|\varphi\|_{-1}\le C\|f_h\|_0\|\varphi\|_{-1}\qquad\forall\varphi\in H^{-1}.
\]

We continue with $T_1^0$. Let $u_{-h/2}:=u(\cdot+\frac h2)$. The comb $\bs u\EE{h/2}\xi_h$ carries the values of $u$ at the breakpoints, and
\[
\bs u\EE{h/2}\xi_h=\EE{h/2}\Qh u_{-h/2} .
\]
Since $\VV_0$ commutes with the shifts, a shift of both arguments by $-\frac h2$ gives
\[
T_1^0=\{\psi_h^\star,\VV_0\Qh u_{-h/2}\}-(\psi_h^\star,\VV_0u_{-h/2}),\qquad\psi_h^\star:=\EE{-h/2}\DD r_h^\star\in T_h^\star .
\]
We compare $\Qh$ with $\Eh$:
\[
T_1^0=\big[\{\psi_h^\star,\VV_0\Eh u_{-h/2}\}-(\psi_h^\star,\VV_0u_{-h/2})\big]+\{\psi_h^\star,\VV_0(\Qh u_{-h/2}-\Eh u_{-h/2})\}.
\]
Three results bound these two terms.
\begin{enumerate}[nosep,label=\textup{(\roman*)},ref=\textup{(\roman*)}]
\item\label{item:stab:hyp:var:i} Theorem \ref{th:cons:log:T} with $t=3$ states that, for $\eta\in H^3$,
\[
|\{\psi_h^\star,\VV_0\Eh\eta\}-(\psi_h^\star,\VV_0\eta)|\le Ch^3\|\psi_h^\star\|_{-1}\|\eta\|_3 .
\]
\item\label{item:stab:hyp:var:ii} Proposition \ref{prop:cons:bound} states that, for $\eta_h\in T_h$,
\[
|\{\psi_h^\star,\VV_0\eta_h\}|\le Ch^{-1}\|\psi_h^\star\|_{-1}\|\eta_h\|_{-1} .
\]
\item\label{item:stab:hyp:var:iii} Lemma \ref{lemma:approx} states that, for $\eta\in H^3$,
\[
\|\Qh\eta-\Eh\eta\|_{-1}\le Ch^3\|\eta\|_3 .
\]
\end{enumerate}
We apply \ref{item:stab:hyp:var:i} and \ref{item:stab:hyp:var:iii} with $\eta=u_{-h/2}$, and \ref{item:stab:hyp:var:ii} with $\eta_h=\Qh u_{-h/2}-\Eh u_{-h/2}$. Then
\[
|T_1^0|\le C\big(h^3+h^{-1}h^3\big)\|\psi_h^\star\|_{-1}\|u_{-h/2}\|_3\le Ch^2\|r_h^\star\|_0\|f_h\|_0 .
\]
Here we have used that $\|\psi_h^\star\|_{-1}=\|\DD r_h^\star\|_{-1}\le C\|r_h^\star\|_0$ and that $\|u_{-h/2}\|_3=\|u\|_3\le C\|f_h\|_0$, by Lemma \ref{lemma:stab:Mh}\ref{item:lemma:stab:Mh:c} with $t=3$.

The bounds for $T_1^0$, $T_1^p$, $T_2$ and $T_3$, inserted in \eqref{eq:stab:hyp:diff}, prove the claim \eqref{eq:stab:hyp:compare}. Hence $\widetilde\omega_h$ satisfies the inf-sup condition, and Lemma \ref{lemma:stab:hyp:semi} gives it for $\omega_h$.
\end{proof}

\begin{theorem}[stability for hypersingular operators]\label{th:stab:hyp}\label{th:stab:hyp:pert}
Let $\WW=-\DD\VV_p\DD+\VV_r$, with $\VV_p=\bs a_1\HH\DD_{-1}+\mathcal R_p$, $a_1\in\Dcal$ non-vanishing, $\mathcal R_p\in\mathcal E(-2)$ and $\VV_r\in\mathcal E(-1)$. Let $a\in(\frac12,1]$, $s<\frac12$ and $\vartheta\in\Dcal$, and assume that $\WW+\bs\vartheta$ is injective on $\Dcal$. Then there exist $c_s>0$ and $h_0>0$ such that the discrete form
\[
\omega_{\vartheta,h}(r_h^\star,f_h)=\{\DD r_h^\star,\VV_p\DD f_h\}+\{\bQh^\star\Delta_h^{1/24}r_h^\star,\VV_r\bQh\Delta_h^{1/24}f_h\}+(r_h^\star,f_h)_{\vartheta,h}
\]
of \eqref{eq:omegah:gamma}, with $(\cdot,\cdot)_{\vartheta,h}$ the pairing \eqref{eq:pairingSS:mu}, satisfies
\begin{equation}\label{eq:stab:hyp}
\inf_{0\ne f_h\in S_h}\sup_{0\ne r_h^\star\in S_h^\star}\frac{|\omega_{\vartheta,h}(r_h^\star,f_h)|}{\|f_h\|_s\|r_h^\star\|_s}\ge c_s\qquad\forall h\le h_0 .
\end{equation}
\end{theorem}

\begin{proof}
By the monotonicity of Section \ref{sec:stab:scale}, it suffices to take $s\in(0,\frac12)$. The case $\vartheta=0$, with $\WW$ injective on $\Dcal$, is Proposition \ref{prop:stab:hyp:var}. For the general case, Step 1 builds an injective reference operator $\WW_{\rm ref}=\WW+\mathrm F$, with $\mathrm F$ of finite rank, to which Proposition \ref{prop:stab:hyp:var} applies. Step 2 adds $\bs\vartheta-\mathrm F$ as a perturbation, with Theorem \ref{lemma:stab:pert}. As in the proof of Proposition \ref{prop:stab:hyp:var}, we write $\VV_p=(\VV_0+\mathcal R_p)\bs a_1$, so that $\WW$ satisfies the hypotheses of Lemma \ref{lemma:stab:M}, and we use its notation.

\step{an invertible reference operator.} Here $\vartheta$ is arbitrary, and only $\WW+\bs\vartheta$ is assumed to be injective on $\Dcal$. We first show that $\WW:H^s\to H^{s-1}$ is Fredholm of index zero, with kernel contained in $\Dcal$. Lemma \ref{lemma:stab:M}\ref{item:lemma:stab:M:b}, which does not use the injectivity of $\WW$, gives
\[
\WW=\WW_1\mathrm M,\qquad\WW_1=\WW_0+\big(-\DD\mathcal R_p\DD+\mathcal R_1-\JJ\big),
\]
where $\WW_0$ is the model operator \eqref{eq:W0model}. The operator $\WW_0$ is an isomorphism from $H^t$ onto $H^{t-1}$ for every $t$, and
\[
\WW_1=\WW_0(\II+\mathrm C),\qquad\mathrm C:=\WW_0^{-1}\big(-\DD\mathcal R_p\DD+\mathcal R_1-\JJ\big)\in\PDO(-1).
\]
By Lemma \ref{lemma:fredholm}\ref{item:lemma:fredholm:a}, with $m=1$, the operator $\WW_1:H^s\to H^{s-1}$ is Fredholm of index zero, with kernel contained in $\Dcal$. The same holds for $\WW$, because $\mathrm M$ is an isomorphism of $H^s$ that maps $\Dcal$ onto $\Dcal$, by Lemma \ref{lemma:stab:M}\ref{item:lemma:stab:M:a}.

As a consequence, there is a finite rank operator
\[
\mathrm F=\sum_{j=1}^m(\psi_j,\cdot)\,\varphi_j,\qquad\varphi_j,\psi_j\in\Dcal,
\]
such that $\WW_{\rm ref}:=\WW+\mathrm F$ is injective. It suffices to take the $\varphi_j$ spanning a complement of the range of $\WW$, and the $\psi_j$ biorthogonal to a basis of its kernel. This is possible because the range of $\WW$ is closed, of finite codimension, and $\Dcal$ is dense in $H^{s-1}$. The operator $\WW_{\rm ref}$ is an isomorphism from $H^t$ onto $H^{t-1}$ for every $t$, and $\WW_{\rm ref}^{-1}\in\PDO(-1)$. Indeed,
\[
\WW_{\rm ref}\mathrm M^{-1}=\WW_0\big(\II+\mathrm C+\WW_0^{-1}\mathrm F\mathrm M^{-1}\big),\qquad\mathrm C+\WW_0^{-1}\mathrm F\mathrm M^{-1}\in\PDO(-1),
\]
and $\WW_{\rm ref}\mathrm M^{-1}$ is injective on $\Dcal$, because $\mathrm M^{-1}$ maps $\Dcal$ onto $\Dcal$. Lemma \ref{lemma:fredholm}\ref{item:lemma:fredholm:b}, with $m=1$, shows that $\WW_{\rm ref}\mathrm M^{-1}$ is an isomorphism from $H^t$ onto $H^{t-1}$ for every $t$, with inverse in $\PDO(-1)$. Since $\mathrm M$ is an isomorphism of every $H^t$, the same holds for $\WW_{\rm ref}$. Since $\mathrm F\in\PDO(-\infty)\subset\mathcal E(-1)$, the operator
\[
\WW_{\rm ref}=-\DD\VV_p\DD+(\VV_r+\mathrm F)
\]
satisfies the hypotheses of Proposition \ref{prop:stab:hyp:var}, with $\VV_r+\mathrm F$ in place of $\VV_r$. Its discrete form
\[
\omega_h^{\rm ref}(r_h^\star,f_h):=\omega_h(r_h^\star,f_h)+\{\bQh^\star\Delta_h^{1/24}r_h^\star,\mathrm F\bQh\Delta_h^{1/24}f_h\}
\]
therefore satisfies the inf-sup condition in $H^s$. Finally,
\begin{equation}\label{eq:stab:hyp:ref}
\omega_{\vartheta,h}(r_h^\star,f_h)=\omega_h^{\rm ref}(r_h^\star,f_h)+(r_h^\star,f_h)_{\vartheta,h}-\{\bQh^\star\Delta_h^{1/24}r_h^\star,\mathrm F\bQh\Delta_h^{1/24}f_h\}.
\end{equation}

\step{perturbation.} We apply Theorem \ref{lemma:stab:pert} with $X_h=S_h$, $Y_h^\star=S_h^\star$,
\[
s_X=s_Y=s,\qquad W=H^{s+1},\qquad\varepsilon=s,\qquad\Pi_h=\Dh,\qquad\mathrm B=\WW_{\rm ref},\qquad\AA=\bs\vartheta-\mathrm F,
\]
and
\[
b_h:=\omega_h^{\rm ref},\qquad p_h(r_h^\star,f_h):=(r_h^\star,f_h)_{\vartheta,h}-\{\bQh^\star\Delta_h^{1/24}r_h^\star,\mathrm F\bQh\Delta_h^{1/24}f_h\}.
\]
By \eqref{eq:stab:hyp:ref}, $b_h+p_h=\omega_{\vartheta,h}$. As in Proposition \ref{prop:stab:hyp:pert}, the pairing of $r_h^\star$ with $\WW_{\rm ref}w$, for $w\in W$, is $(\DD r_h^\star,\VV_p\DD w)+(r_h^\star,(\VV_r+\mathrm F)w)$. We check the four hypotheses.

\begin{hypcheck}
\item The argument is the one of Proposition \ref{prop:stab:hyp:pert}. The multiplication by $\vartheta\in\Dcal$ is bounded in every $H^t$, and hence $\bs\vartheta-\mathrm F\in\PDO(0)$. Since $\WW_{\rm ref}^{-1}\in\PDO(-1)$,
\[
\WW_{\rm ref}^{-1}(\bs\vartheta-\mathrm F)\in\PDO(-1),
\]
which is bounded from $H^s$ into $H^{s+1}=W$. Moreover,
\[
\WW+\bs\vartheta=\WW_{\rm ref}\big(\II+\WW_{\rm ref}^{-1}(\bs\vartheta-\mathrm F)\big),
\]
and $\WW+\bs\vartheta$ is injective on $\Dcal$. Lemma \ref{lemma:fredholm}\ref{item:lemma:fredholm:b}, with $\mathrm T_0=\WW_{\rm ref}$, $m=1$ and $\mathrm C=\WW_{\rm ref}^{-1}(\bs\vartheta-\mathrm F)$, shows that $\WW+\bs\vartheta$ is an isomorphism from $H^s$ onto $H^{s-1}$. Hence $\II+\WW_{\rm ref}^{-1}(\bs\vartheta-\mathrm F)=\WW_{\rm ref}^{-1}(\WW+\bs\vartheta)$ is invertible in $H^s$.
\item This was proved in Step 1.
\item We use the two estimates of Theorem \ref{th:cons:log:S} recalled in the proof of Proposition \ref{prop:stab:hyp:pert}, with $t=s$ and $\eta=w$: the second one for $\VV_p$ and the first one for $\VV_r+\mathrm F$. Since $\|r_h^\star\|_0\le\|r_h^\star\|_s$,
\[
|(r_h^\star,\WW_{\rm ref}w)-\omega_h^{\rm ref}(r_h^\star,\Dh w)|\le Ch^s\|r_h^\star\|_s\|w\|_{s+1}.
\]
The bound $\|\Dh w-w\|_s\le Ch^s\|w\|_{s+1}$ is the one of Proposition \ref{prop:stab:hyp:pert}.
\item We use Proposition \ref{prop:cons:idSS:mu}. It states that, for $t\in[0,4]$ and $f\in H^t$,
\[
|(r_h^\star,\vartheta f)-(r_h^\star,\Dh f)_{\vartheta,h}|\le Ch^t\|r_h^\star\|_0\|f\|_t .
\]
We apply it with $t=s$ and $f=f_h$, and the first estimate of Theorem \ref{th:cons:log:S} to $\mathrm F$, with $t=s$ and $\eta=f_h$. Since $\Dh f_h=f_h$,
\begin{align*}
|p_h(r_h^\star,f_h)-(r_h^\star,(\bs\vartheta-\mathrm F)f_h)|
&\le|(r_h^\star,f_h)_{\vartheta,h}-(r_h^\star,\vartheta f_h)|\\
&\qquad+|\{\bQh^\star\Delta_h^{1/24}r_h^\star,\mathrm F\bQh\Delta_h^{1/24}f_h\}-(r_h^\star,\mathrm Ff_h)|\\
&\le Ch^s\|r_h^\star\|_s\|f_h\|_s .
\end{align*}
\end{hypcheck}
Theorem \ref{lemma:stab:pert} gives \eqref{eq:stab:hyp}.
\end{proof}

\chapter{Convergence}\label{part:results}

With consistency and stability in place, we now turn to convergence and numerical validation. Section \ref{sec:conv} applies the abstract convergence theorem of Section \ref{sec:conv:abstract} to the generic equations, combining it with the results of Chapter \ref{part:analysis}. Section \ref{sec:helmholtz} matches each deltaBEM system of Section \ref{sec:method} to its corresponding generic scheme and states the convergence theorems for the Helmholtz formulations, closing with a brief discussion of transmission problems. Finally, Section \ref{sec:num} illustrates the theory with numerical experiments.

\section{Convergence for the generic equations}\label{sec:conv}

Section \ref{sec:conv:abstract} reduced convergence to three hypotheses: stability \eqref{hyp:S}, consistency \eqref{hyp:C} and an expansion of the right-hand side \eqref{hyp:R}. Consistency was proved in Section \ref{sec:cons} and stability in Section \ref{sec:stab}. The expansions of the right-hand side are checked here, and Theorem \ref{th:conv:abstract} (p.~\pageref{th:conv:abstract}) and Corollary \ref{cor:conv:transfer} are applied to the four types of discrete problems of Section \ref{sec:method:pg} (trial space $T_h$ or $S_h$, test space $T_h^\star$ or $S_h^\star$). We first take a given right-hand side (indirect formulations, Section \ref{sec:conv:indirect}), and then a right-hand side computed by the method from a Cauchy datum (direct formulations, Section \ref{sec:conv:direct}). The operators are generic elements of the classes of Section \ref{sec:bie:periodic}, so that each statement covers several rows of Tables \ref{tab:systems}--\ref{tab:varsystems}. The Helmholtz equations are read off in Section \ref{sec:helmholtz}.

\paragraph{Conventions.} Throughout, $h\le h_0$, with $h_0$ given by the stability theorem that is invoked. As usual in this work, $C$ denotes a generic constant, independent of $h$, of the solution $u$, of the datum $\beta$ and of the test functions. Two constants appear in many of the coefficients and estimates below:
\begin{equation}\label{eq:d2prime}
d_2=\frac{13-30a}{4860},\qquad d_2':=d_2+\tfrac{17}{5760}.
\end{equation}
The first one is the constant of the expansion of the fake inner products (Theorem \ref{th:cons:id}). The second one appears whenever the fake inner product and the quadrature rule, with its constant $\frac{17}{5760}$ (Lemma \ref{lemma:quadstar}), act on the same function. In the proofs, an estimate stated for $t$ in an interval contains a term in $h^j$, or a norm of $\rho_j$, only for $t>j$, as do the sums $\sum_{3\le j<t}$ of \eqref{hyp:C}, \eqref{hyp:R} and \eqref{eq:abstract:expansion} (pp.~\pageref{hyp:C}--\pageref{eq:abstract:expansion}). For instance, the estimate
\[
\big|(r_h^\star,\eta)-\{r_h,\Delta_h^b\Eh\eta\}-d_2h^4(r_h^\star,\DD^4\eta)\big|\le Ch^t\|r_h^\star\|_0\|\eta\|_t,\qquad t\in[0,6],
\]
contains the term in $h^4$ only for $t>4$.

\subsection{Indirect formulations}\label{sec:conv:indirect}

In the indirect formulations the right-hand side of the discrete problem is computed from a given function $\beta$, and the operator applied to the datum is the identity, $\mathrm B=\II$. Table \ref{tab:conv:hyp} lists, for each of the four types of problem, where the hypotheses \eqref{hyp:S} and \eqref{hyp:C} come from and what the coefficients of the error expansion are. Each row is the subject of one of the Propositions \ref{prop:conv:log}--\ref{prop:conv:2nd:S} below. Before them, we check \eqref{hyp:R}, which depends only on the test space, and describe the common structure of the four proofs.

\paragraph{The right-hand side.} The discrete right-hand side depends only on the test space. There are two cases.
\begin{enumerate}[label=\textup{(\roman*)},ref=\textup{(\roman*)}]
\item\label{item:conv:rhs:T} \emph{Test space $T_h^\star$.} The right-hand side is exact,
\[
\ell_h(\psi_h^\star)=(\psi_h^\star,\beta),\qquad \psi_h^\star\in T_h^\star .
\]
Hence \eqref{hyp:R} holds with
\begin{equation}\label{eq:conv:rhs:T}
t_0=0,\qquad r'=0,\qquad \beta_j=0 .
\end{equation}
\item\label{item:conv:rhs:S} \emph{Test space $S_h^\star$.} The test function is integrated with the quadrature rule,
\[
\ell_h(r_h^\star)=(\bQh^\star\Delta_h^{1/24}r_h^\star,\beta),\qquad r_h^\star\in S_h^\star .
\]
The Euler--Maclaurin estimate of Lemma \ref{lemma:quadstar}\ref{item:lemma:quadstar:b} states that, for $\beta\in H^t$,
\begin{alignat*}{2}
|(\bQh^\star\Delta_h^{1/24}r_h^\star,\beta)-(r_h^\star,\beta)|&\le Ch^t\|r_h^\star\|_0\|\beta\|_t,&\qquad&t\in(\tfrac12,4],\\
|(\bQh^\star\Delta_h^{1/24}r_h^\star,\beta)-(r_h^\star,\beta)-\tfrac{17}{5760}h^4(r_h^\star,\DD^4\beta)|&\le Ch^t\|r_h^\star\|_0\|\beta\|_t,&&t\in[4,6].
\end{alignat*}
Hence \eqref{hyp:R} holds with
\begin{equation}\label{eq:conv:rhs:S}
t_0=1,\qquad r'=0,\qquad \beta_3=0,\qquad \beta_4=\tfrac{17}{5760}\DD^4\beta .
\end{equation}
\end{enumerate}

\paragraph{The terms of the expansions.} The term in $h^3$ of the consistency expansions always comes from the operator $\PA$ of \eqref{eq:PA}, applied to the logarithmic parts of the operator. The terms in $h^4$ have two sources. The quadrature rule contributes the constant $\frac{17}{5760}$ (Lemma \ref{lemma:quadstar} and Theorems \ref{th:cons:log:T}--\ref{th:cons:log:S}), and the fake inner products contribute the constant $d_2$ of Theorem \ref{th:cons:id}. When both enter, they combine in the constant $d_2'$; see \eqref{eq:d2prime}.

\paragraph{The three steps of the proofs.} The four proofs below have the same three steps.
\begin{enumerate}[nosep,label=\textup{(\roman*)}]
\item \emph{Hypotheses.} We identify \eqref{hyp:S}, \eqref{hyp:C} and \eqref{hyp:R}, together with the parameters $r$, $m$, $\mathrm P_3$, $\mathrm P_4$ of \eqref{hyp:C} and $t_0$, $r'$, $\beta_j$ of \eqref{hyp:R}.
\item \emph{Coefficients.} We identify the functions $\rho_j=\AA^{-1}(\mathrm P_ju-\beta_j)$ and check the orders of $\AA^{-1}\mathrm P_j$ and $\AA^{-1}\mathrm P_j'$ required in \eqref{hyp:C} and \eqref{hyp:R}. Then we write the bound $\|u\|_{t+r}+\|\beta\|_{t+r'}$ of \eqref{eq:abstract:expansion} and the constant $R_t$ of Corollary \ref{cor:conv:transfer} in terms of the density $u$ alone. This needs no work, since $\beta=\AA u$.
\item \emph{Estimates.} We read off the items of the statement from \eqref{eq:abstract:expansion} and Corollary \ref{cor:conv:transfer}.
\end{enumerate}
Some of the estimates are stated at an endpoint $t=j$ together with the term $h^j\rho_j$, which the sum in \eqref{eq:abstract:expansion} does not contain yet. This term is added with the bound
\begin{equation}\label{eq:conv:endpoint}
h^j\|\Pi_h\rho_j\|_X\le Ch^j\|\rho_j\|_r .
\end{equation}
It follows from Lemma \ref{lemma:approx} and the triangle inequality. With $(s,t)=(-1,0)$ for $\Eh$ and $(s,t)=(0,1)$ for $\Dh$, that lemma gives
\[
\|\Eh w-w\|_{-1}\le C\|w\|_0,\qquad \|\Dh w-w\|_0\le Ch\|w\|_1 ,
\]
and hence $\|\Eh w\|_{-1}\le C\|w\|_0$ on $T_h$, where $r=0$, and $\|\Dh w\|_0\le C\|w\|_1$ on $S_h$, where $r=1$.

\begin{table}[ht]
\centering\footnotesize
\renewcommand{\arraystretch}{1.4}\setlength{\tabcolsep}{4pt}
\begin{tabular}{@{}lllp{2.3cm}llll@{}}
\toprule
equation & $X_h$, $Y_h^\star$ & \eqref{hyp:S} & \eqref{hyp:C}: estimates & $r$ & $m$ & $\mathrm P_3$ & $\mathrm P_4$\\
\midrule
$\VV\eta=\beta$ & $T_h$, $T_h^\star$ & Th.~\ref{th:stab:log}, $s=-1$ & \eqref{eq:consA}, \eqref{eq:consAexp} & $0$ & $5$ & $\mathrm P_\VV$ & $0$\\
$(\WW+\bs\vartheta)f=\beta$ & $S_h$, $S_h^\star$ & Th.~\ref{th:stab:hyp}, $s=0$ & \eqref{eq:consE}, \eqref{eq:consEexp}, \eqref{eq:consD}, \eqref{eq:consDexp}, Prop.~\ref{prop:cons:idSS:mu} & $1$ & $4$ & $\mathrm P_\WW:=\mathrm P_{\VV_r}-\DD\mathrm P_{\VV_p}\DD$ & --\\
$(\tfrac12\II+\mathrm M)\eta=\beta$ & $T_h$, $S_h^\star$ & Th.~\ref{th:stab:id:pert}, $s=-1$ & \eqref{eq:consIdS}, \eqref{eq:consIdSexp}, \eqref{eq:consC}, \eqref{eq:consCexp}, \eqref{eq:consCexp4} & $0$ & $5$ & $\mathrm P_\mathrm M$ & $\frac{17}{5760}\DD^4\mathrm M-\frac12d_2\DD^4$\\
$(\tfrac12\II+\mathrm M)f=\beta$ & $S_h$, $T_h^\star$ & Th.~\ref{th:stab:id:pert}, $s=0$ & \eqref{eq:consIdT}, \eqref{eq:consIdTexp}, \eqref{eq:consB}, \eqref{eq:consBexp}, \eqref{eq:consBexp4} & $1$ & $5$ & $\mathrm P_\mathrm M$ & $\frac{17}{5760}\mathrm M\DD^4-\frac12d_2\DD^4$\\
\bottomrule
\end{tabular}
\caption[Hypotheses of Theorem \ref{th:conv:abstract} for the indirect formulations]{Hypotheses \eqref{hyp:S} and \eqref{hyp:C} of Theorem \ref{th:conv:abstract} for the indirect formulations.}\label{tab:conv:hyp}
\end{table}

\begin{proposition}[logarithmic equation of the first kind, $T_h$]\label{prop:conv:log}
Let $\VV\in\mathcal E(-1)$ be elliptic and injective on $\Dcal$, hence invertible with $\VV^{-1}\in\PDO(1)$, $\eta:=\VV^{-1}\beta$ and
\[
\eta_h=\sumN i\eta_i\delta_i\in T_h,\qquad\{\psi_h^\star,\VV\eta_h\}=(\psi_h^\star,\beta)\quad\forall\psi_h^\star\in T_h^\star .
\]
Let $\rho:=\VV^{-1}\mathrm P_{\VV}\eta$, with $\mathrm P_\VV\in\DO(2)$ given by \eqref{eq:PA}. Then:
\begin{enumerate}[label=\textup{(\alph*)},ref=\textup{(\alph*)}]
\item\label{item:prop:conv:log:a} \emph{Density.}
\begin{alignat*}{2}
\|\eta_h-\Eh\eta\|_{-1}&\le Ch^t\|\eta\|_t,&\qquad&t\in[0,3],\\
\|\eta_h-\Qh\eta\|_{-1}&\le Ch^t\|\eta\|_t,&&t\in[1,3].
\end{alignat*}
\item\label{item:prop:conv:log:b} \emph{Error expansion.}
\begin{alignat*}{2}
\|\eta_h-\Eh\eta+h^3\Eh\rho\|_{-1}&\le Ch^t\|\eta\|_t,&\qquad&t\in[3,5],\\
\|\eta_h-\Qh\eta+h^3\Qh\rho\|_{-1}&\le Ch^t\|\eta\|_t,&&t\in[4,5].
\end{alignat*}
\item\label{item:prop:conv:log:c} \emph{Potentials.} For $\xi\in H^t$,
\begin{alignat*}{2}
|(\eta_h-\eta,\xi)|&\le Ch^3\|\eta\|_3\|\xi\|_3,&\qquad&t=3,\\
|(\eta_h-\eta+h^3\rho,\xi)|&\le Ch^t\|\eta\|_t\|\xi\|_t,&&t\in[4,5].
\end{alignat*}
\item\label{item:prop:conv:log:d} \emph{Nodal values.}
\begin{align*}
\max_i|h^{-1}\eta_i-\eta(t_i)|&\le Ch^3\|\eta\|_{9/2},\\
\max_i|h^{-1}\eta_i-\eta(t_i)+h^3\rho(t_i)|&\le Ch^{7/2}\|\eta\|_5 .
\end{align*}
\end{enumerate}
\end{proposition}
\begin{proof}
This is the simplest of the four cases. The right-hand side is exact and the expansion of the form stops at $h^3$, so that $\rho_4=0$. The proof goes through the three steps (i)--(iii) listed above.

\step{hypotheses.} We apply Theorem \ref{th:conv:abstract} with
\[
X_h=T_h,\quad Y_h^\star=T_h^\star,\quad \Pi_h=\Eh,\quad \AA=\VV,\qquad a_h(\psi_h^\star,\eta_h)=\{\psi_h^\star,\VV\eta_h\},\quad \ell_h(\psi_h^\star)=(\psi_h^\star,\beta).
\]
Hypothesis \eqref{hyp:S} is Theorem \ref{th:stab:log} with $s=-1$. Hypothesis \eqref{hyp:C} is Theorem \ref{th:cons:log:T}: by \eqref{eq:consA} and \eqref{eq:consAexp},
\[
\big|(\psi_h^\star,\VV\eta)-\{\psi_h^\star,\VV\Eh\eta\}+h^3(\psi_h^\star,\mathrm P_\VV\eta)\big|\le Ch^t\|\psi_h^\star\|_{-1}\|\eta\|_t,\qquad t\in[0,5].
\]
This is \eqref{hyp:C} with
\[
r=0,\qquad m=5,\qquad \mathrm P_3=\mathrm P_\VV,\qquad \mathrm P_4=0 .
\]
The right-hand side is exact, and \eqref{hyp:R} holds with the parameters \eqref{eq:conv:rhs:T}.

\step{coefficients.} By \eqref{eq:rhoj},
\[
\rho_3=\VV^{-1}\mathrm P_\VV\eta=\rho,\qquad \rho_4=0 .
\]
Since $\VV^{-1}\in\PDO(1)$ and $\mathrm P_\VV\in\DO(2)$, the operator $\VV^{-1}\mathrm P_\VV$ belongs to $\PDO(3)$, as \eqref{hyp:C} requires, and
\[
\|\rho\|_s\le C\|\eta\|_{s+3},\qquad s\in\R .
\]
Since $\beta=\VV\eta$ and $\VV\in\PDO(-1)$,
\[
\|\beta\|_t\le C\|\eta\|_{t-1}\le C\|\eta\|_t .
\]
Hence the bound of \eqref{eq:abstract:expansion} is $C\|\eta\|_t$. Since $\rho_4=0$, the first case of \eqref{eq:Rt} occurs only for $t\in(3,4)$, and
\[
R_t\le C\|\eta\|_4\ \text{ for }t\in(3,4),\qquad R_t\le C\|\eta\|_t\ \text{ otherwise}.
\]

\step{estimates.} We take the items in turn.

Item \ref{item:prop:conv:log:a}. The first bound is \eqref{eq:abstract:expansion} with $t\in[0,3]$. The second one is the first estimate of Corollary \ref{cor:conv:transfer}\ref{item:cor:conv:transfer:a} with $t\in[1,3]$.

Item \ref{item:prop:conv:log:b}. The first bound is \eqref{eq:abstract:expansion} with $t\in[3,5]$. At $t=3$ the sum in \eqref{eq:abstract:expansion} is empty, and the term $h^3\Eh\rho$ is added with \eqref{eq:conv:endpoint}:
\[
h^3\|\Eh\rho\|_{-1}\le Ch^3\|\rho\|_0\le Ch^3\|\eta\|_3 .
\]
The second bound is the first estimate of Corollary \ref{cor:conv:transfer}\ref{item:cor:conv:transfer:a} with $t\in[4,5]$, where $R_t\le C\|\eta\|_t$.

Item \ref{item:prop:conv:log:c}. It is the second estimate of Corollary \ref{cor:conv:transfer}\ref{item:cor:conv:transfer:a}, with $t=3$ for the first bound and $t\in[4,5]$ for the second.

Item \ref{item:prop:conv:log:d}. It is the pair of nodal estimates of Corollary \ref{cor:conv:transfer}\ref{item:cor:conv:transfer:a}, which apply because $m=5$. Their constants are
\[
R_{9/2}\le C\|\eta\|_{9/2},\qquad R_5\le C\|\eta\|_5 .
\]
\end{proof}

The following proposition covers the equations whose principal part is the hypersingular operator
\[
\WW=-\DD\VV_p\DD+\VV_r ,
\]
perturbed by a multiple $\bs\vartheta$ of the identity, $\vartheta\in\Dcal$. For $\vartheta=0$ this is the hypersingular equation $\WW f=\beta$. The case $\vartheta\ne0$ occurs in the combined formulations \fm{BW-N}, \fm{BM-N}, \fm{BM-R} and in the Robin equation \fm{R2}. The leading term of the error expansion is built from the differential operator
\[
\mathrm P_\WW:=\mathrm P_{\VV_r}-\DD\mathrm P_{\VV_p}\DD\in\DO(4),
\]
with $\mathrm P_{\VV_r}$ and $\mathrm P_{\VV_p}$ given by \eqref{eq:PA}.

\begin{proposition}[hypersingular equation, $S_h$]\label{prop:conv:hyp}
Let $\WW=-\DD\VV_p\DD+\VV_r$ and $\vartheta\in\Dcal$ be as in Theorem \ref{th:stab:hyp}, with $\WW+\bs\vartheta$ injective on $\Dcal$, $f:=(\WW+\bs\vartheta)^{-1}\beta$ and
\[
f_h\in S_h,\qquad\omega_{\vartheta,h}(r_h^\star,f_h)=(\bQh^\star\Delta_h^{1/24}r_h^\star,\beta)\quad\forall r_h^\star\in S_h^\star,
\]
with $\omega_{\vartheta,h}=\omega_h+(\cdot,\cdot)_{\vartheta,h}$ given by \eqref{eq:omegah} and \eqref{eq:pairingSS:mu}. Let $\rho:=(\WW+\bs\vartheta)^{-1}\mathrm P_\WW f$. Then:
\begin{enumerate}[label=\textup{(\alph*)},ref=\textup{(\alph*)}]
\item\label{item:prop:conv:hyp:a} \emph{Density.}
\[
\|f_h-\Dh f\|_0\le Ch^t\|f\|_{t+1},\qquad t\in[1,3].
\]
\item\label{item:prop:conv:hyp:b} \emph{Error expansion.}
\[
\|f_h-\Dh f+h^3\Dh\rho\|_0\le Ch^t\|f\|_{t+1},\qquad t\in[3,4].
\]
\item\label{item:prop:conv:hyp:c} \emph{Potentials.} For $\xi\in H^t$,
\begin{alignat*}{2}
|(\bQh\Delta_h^{1/24}f_h-f,\xi)|&\le Ch^3\|f\|_4\|\xi\|_3,&\qquad&t=3,\\
|(\bQh\Delta_h^{1/24}f_h-f+h^3\rho,\xi)|&\le Ch^4\|f\|_5\|\xi\|_4,&&t=4.
\end{alignat*}
\item\label{item:prop:conv:hyp:d} \emph{Nodal values.}
\begin{align*}
\max_i|(\Delta_h^{1/24}f_h)(t_i)-f(t_i)|&\le Ch^3\|f\|_{9/2},\\
\max_i|(\Delta_h^{1/24}f_h)(t_i)-f(t_i)+h^3\rho(t_i)|&\le Ch^{7/2}\|f\|_5 .
\end{align*}
\end{enumerate}
\end{proposition}
\begin{proof}
The new ingredient is the consistency of $\omega_{\vartheta,h}$, which is the sum of three forms. We expand each of them, and then compute the coefficient and read off the estimates as in Proposition \ref{prop:conv:log}.

\step{hypotheses.} We apply Theorem \ref{th:conv:abstract} with
\[
X_h=S_h,\quad Y_h^\star=S_h^\star,\quad \Pi_h=\Dh,\quad \AA=\WW+\bs\vartheta,\qquad a_h=\omega_{\vartheta,h},\quad \ell_h(r_h^\star)=(\bQh^\star\Delta_h^{1/24}r_h^\star,\beta).
\]
Hypothesis \eqref{hyp:S} is Theorem \ref{th:stab:hyp} with $s=0$. For \eqref{hyp:C} we write the exact form as
\[
(r_h^\star,(\WW+\bs\vartheta)f)=(\DD r_h^\star,\VV_p\DD f)+(r_h^\star,\VV_rf)+(r_h^\star,\vartheta f).
\]
With the definitions \eqref{eq:omegah} and \eqref{eq:pairingSS:mu}, the consistency error splits into three brackets:
\begin{equation}\label{eq:hyp:Csplit}
\begin{aligned}
(r_h^\star,(\WW+\bs\vartheta)f)-\omega_{\vartheta,h}(r_h^\star,\Dh f)
&=\big[(\DD r_h^\star,\VV_p\DD f)-\{\DD r_h^\star,\VV_p\DD\Dh f\}\big]\\
&\qquad+\big[(r_h^\star,\VV_rf)-\{\bQh^\star\Delta_h^{1/24}r_h^\star,\VV_r\bQh\Delta_h^{1/24}\Dh f\}\big]\\
&\qquad+\big[(r_h^\star,\vartheta f)-(r_h^\star,\Dh f)_{\vartheta,h}\big].
\end{aligned}
\end{equation}
We bound them separately. By \eqref{eq:consE} and \eqref{eq:consEexp}, the first bracket satisfies
\[
\Big|(\DD r_h^\star,\VV_p\DD f)-\{\DD r_h^\star,\VV_p\DD\Dh f\}-h^3(r_h^\star,\DD\mathrm P_{\VV_p}\DD f)\Big|\le Ch^t\|r_h^\star\|_0\|f\|_{t+1},\qquad t\in[0,4].
\]
By \eqref{eq:consD} and \eqref{eq:consDexp}, the second one satisfies
\[
\Big|(r_h^\star,\VV_rf)-\{\bQh^\star\Delta_h^{1/24}r_h^\star,\VV_r\bQh\Delta_h^{1/24}\Dh f\}+h^3(r_h^\star,\mathrm P_{\VV_r}f)\Big|\le Ch^t\|r_h^\star\|_0\|f\|_t,\qquad t\in[0,4].
\]
The expansion of Proposition \ref{prop:cons:idSS:mu} starts at $h^4$. Hence the third bracket satisfies
\[
\big|(r_h^\star,\vartheta f)-(r_h^\star,\Dh f)_{\vartheta,h}\big|\le Ch^t\|r_h^\star\|_0\|f\|_t,\qquad t\in[0,4].
\]
Adding the three bounds, and using $\|f\|_t\le\|f\|_{t+1}$,
\[
\big|(r_h^\star,(\WW+\bs\vartheta)f)-\omega_{\vartheta,h}(r_h^\star,\Dh f)+h^3(r_h^\star,\mathrm P_\WW f)\big|\le Ch^t\|r_h^\star\|_0\|f\|_{t+1},\qquad t\in[0,4].
\]
This is \eqref{hyp:C} with
\[
r=1,\qquad m=4,\qquad \mathrm P_3=\mathrm P_\WW .
\]
Hypothesis \eqref{hyp:R} holds with the parameters \eqref{eq:conv:rhs:S}; only $t_0=1$, $r'=0$ and $\beta_3=0$ are used, since $m=4$.

\step{coefficients.} By \eqref{eq:rhoj},
\[
\rho_3=(\WW+\bs\vartheta)^{-1}\mathrm P_\WW f=\rho .
\]
The operator $\WW+\bs\vartheta\in\PDO(1)$ is Fredholm of index zero and injective, hence invertible, and $(\WW+\bs\vartheta)^{-1}\in\PDO(-1)$: as in Step 1 of the proof of Theorem \ref{th:stab:hyp}, $(\WW+\bs\vartheta)\mathrm M^{-1}=\WW_0(\II+\mathrm C')$ with $\mathrm C'\in\PDO(-1)$, and Lemma \ref{lemma:fredholm} applies. Since $\mathrm P_\WW\in\DO(4)$, the operator $(\WW+\bs\vartheta)^{-1}\mathrm P_\WW$ belongs to $\PDO(3)$, as \eqref{hyp:C} requires, and
\[
\|\rho\|_s\le C\|f\|_{s+3},\qquad s\in\R .
\]
Since $\beta=(\WW+\bs\vartheta)f$,
\[
\|\beta\|_t\le C\|f\|_{t+1} .
\]
Hence the bound of \eqref{eq:abstract:expansion} is $C\|f\|_{t+1}$. Since $X_h=S_h$, the constant \eqref{eq:Rt} is the same bound:
\[
R_t\le C\|f\|_{t+1} .
\]

\step{estimates.} The unknown is in $S_h$, and Corollary \ref{cor:conv:transfer} enters through its item \ref{item:cor:conv:transfer:b}.

Items \ref{item:prop:conv:hyp:a} and \ref{item:prop:conv:hyp:b} are \eqref{eq:abstract:expansion} with $t\in[1,3]$ and $t\in[3,4]$; the lower limit is $t_0=1$. At $t=3$ the term $h^3\Dh\rho$ is added with \eqref{eq:conv:endpoint}:
\[
h^3\|\Dh\rho\|_0\le Ch^3\|\rho\|_1\le Ch^3\|f\|_4 .
\]

Item \ref{item:prop:conv:hyp:c}. It is the first estimate of Corollary \ref{cor:conv:transfer}\ref{item:cor:conv:transfer:b}, whose range is $t\in[1,4]$ here, with $t=3$ and $t=4$. The constants are
\[
R_3\le C\|f\|_4,\qquad R_4\le C\|f\|_5 .
\]

Item \ref{item:prop:conv:hyp:d}. It is the pair of nodal estimates of Corollary \ref{cor:conv:transfer}\ref{item:cor:conv:transfer:b} that require $m\ge4$. Their constants are
\[
R_{7/2}\le C\|f\|_{9/2},\qquad R_4\le C\|f\|_5 .
\]
\end{proof}

The next two propositions cover the second kind equations, with the operator
\[
\AA=\tfrac12\II+\mathrm M,\qquad \mathrm M\in\mathcal E(-1),
\]
and the unknown in $T_h$ (Proposition \ref{prop:conv:2nd:T}) or in $S_h$ (Proposition \ref{prop:conv:2nd:S}). The identity is discretized with the fake inner product, and $\mathrm M$ with the form \eqref{eq:formC} or \eqref{eq:formB}. The leading term of the error expansion is built from the differential operator $\mathrm P_\mathrm M\in\DO(2)$ of \eqref{eq:PA}. The next one combines the constants $d_2$ and $\frac{17}{5760}$ in the constant $d_2'$ of \eqref{eq:d2prime}.

\begin{proposition}[second kind equation, $T_h$]\label{prop:conv:2nd:T}
Let $\AA=\frac12\II+\mathrm M$ with $\mathrm M\in\mathcal E(-1)$ and $\AA$ injective on $\Dcal$ (hence $\AA^{-1}\in\PDO(0)$), $\eta:=\AA^{-1}\beta$ and
\[
\eta_h=\sumN i\eta_i\delta_i\in T_h,\qquad \tfrac12\{r_h,\Delta_h^b\eta_h\}+\{\bQh^\star\Delta_h^{1/24}r_h^\star,\mathrm M\eta_h\}=(\bQh^\star\Delta_h^{1/24}r_h^\star,\beta)\quad\forall r_h^\star=\Delta_h^\star r_h\in S_h^\star .
\]
Let $\rho:=\AA^{-1}\mathrm P_{\mathrm M}\eta$ and $\rho_4:=-\frac12d_2'\AA^{-1}\DD^4\eta$. Then:
\begin{enumerate}[label=\textup{(\alph*)},ref=\textup{(\alph*)}]
\item\label{item:prop:conv:2nd:T:a} \emph{Density.}
\begin{alignat*}{2}
\|\eta_h-\Eh\eta\|_{-1}&\le Ch^t\|\eta\|_t,&\qquad&t\in[1,3],\\
\|\eta_h-\Qh\eta\|_{-1}&\le Ch^t\|\eta\|_t,&&t\in[1,3].
\end{alignat*}
\item\label{item:prop:conv:2nd:T:b} \emph{Error expansion.}
\begin{alignat*}{2}
\|\eta_h-\Eh\eta+h^3\Eh\rho\|_{-1}&\le Ch^t\|\eta\|_t,&\qquad&t\in[3,4],\\
\|\eta_h-\Eh\eta+h^3\Eh\rho+h^4\Eh\rho_4\|_{-1}&\le Ch^t\|\eta\|_t,&&t\in[4,5].
\end{alignat*}
\item\label{item:prop:conv:2nd:T:c} \emph{Potentials.} For $\xi\in H^t$,
\begin{alignat*}{2}
|(\eta_h-\eta,\xi)|&\le Ch^3\|\eta\|_3\|\xi\|_3,&\qquad&t=3,\\
|(\eta_h-\eta+h^3\rho,\xi)|&\le Ch^4\|\eta\|_4\|\xi\|_4,&&t=4.
\end{alignat*}
\item\label{item:prop:conv:2nd:T:d} \emph{Nodal values.}
\begin{align*}
\max_i|h^{-1}\eta_i-\eta(t_i)|&\le Ch^3\|\eta\|_5,\\
\max_i|h^{-1}\eta_i-\eta(t_i)+h^3\rho(t_i)|&\le Ch^{7/2}\|\eta\|_5 .
\end{align*}
\end{enumerate}
\end{proposition}
\begin{proof}
The discrete form is the sum of one half of a fake inner product and a logarithmic form, and its consistency expansion is the sum of theirs. We first add the two expansions, then compute $\rho_3$ and $\rho_4$, and finally read off the estimates. In $\rho_4$ the quadrature term of the right-hand side cancels that of the logarithmic form.

\step{hypotheses.} The unknown is in $T_h$ and the test functions are in $S_h^\star$. Hence $\Pi_h=\Eh$, and the natural norms are $\|\cdot\|_{-1}$ on the trial side and $\|\cdot\|_0$ on the test side. The form and the right-hand side are
\[
a_h(r_h^\star,\eta_h)=\tfrac12\{r_h,\Delta_h^b\eta_h\}+\{\bQh^\star\Delta_h^{1/24}r_h^\star,\mathrm M\eta_h\},\qquad \ell_h(r_h^\star)=(\bQh^\star\Delta_h^{1/24}r_h^\star,\beta).
\]
The form $a_h$ is one half of the form of Theorem \ref{th:stab:id:pert} with $2\mathrm M$ in place of $\AA$, and $\II+2\mathrm M=2\AA$ is injective on $\Dcal$. Hence \eqref{hyp:S} is \eqref{eq:stab:id:pert:b} with $s=-1$.

For the fake inner product, Theorem \ref{th:cons:id} gives, by \eqref{eq:consIdS} and \eqref{eq:consIdSexp},
\[
\big|(r_h^\star,\eta)-\{r_h,\Delta_h^b\Eh\eta\}-d_2h^4(r_h^\star,\DD^4\eta)\big|\le Ch^t\|r_h^\star\|_0\|\eta\|_t,\qquad t\in[0,6].
\]
For the logarithmic form, Theorem \ref{th:cons:log:S} gives, by \eqref{eq:consC}, \eqref{eq:consCexp} and \eqref{eq:consCexp4},
\[
\begin{aligned}
&\big|(r_h^\star,\mathrm M\eta)-\{\bQh^\star\Delta_h^{1/24}r_h^\star,\mathrm M\Eh\eta\}+h^3(r_h^\star,\mathrm P_\mathrm M\eta)+\tfrac{17}{5760}h^4(r_h^\star,\DD^4\mathrm M\eta)\big|\\
&\qquad\le Ch^t\|r_h^\star\|_0\|\eta\|_{t-1},\qquad t\in[0,5].
\end{aligned}
\]
We add one half of the first expansion to the second one, and use $\|\eta\|_{t-1}\le\|\eta\|_t$. This is \eqref{hyp:C} with
\[
r=0,\qquad m=5,\qquad \mathrm P_3=\mathrm P_\mathrm M,\qquad \mathrm P_4=\tfrac{17}{5760}\DD^4\mathrm M-\tfrac12d_2\DD^4 .
\]
The right-hand side is integrated with the quadrature rule, which is the case \ref{item:conv:rhs:S} at the beginning of this subsection. Hence \eqref{hyp:R} holds with the parameters \eqref{eq:conv:rhs:S}.

\step{coefficients.} The first coefficient is $\rho_3=\AA^{-1}\mathrm P_\mathrm M\eta=\rho$. In the second one, the term $\frac{17}{5760}\DD^4\mathrm M\eta$ of $\mathrm P_4\eta$ is canceled by the same term in $\beta_4=\frac{17}{5760}\DD^4\beta$, since $\beta=\frac12\eta+\mathrm M\eta$:
\[
\begin{aligned}
\rho_4=\AA^{-1}\big(\mathrm P_4\eta-\beta_4\big)
&=\AA^{-1}\big(\tfrac{17}{5760}\DD^4\mathrm M\eta-\tfrac12d_2\DD^4\eta-\tfrac12\cdot\tfrac{17}{5760}\DD^4\eta-\tfrac{17}{5760}\DD^4\mathrm M\eta\big)\\
&=-\tfrac12d_2'\AA^{-1}\DD^4\eta .
\end{aligned}
\]
What survives are the fake inner product and the quadrature of the identity part of $\beta$, and they combine into $d_2'$.

The orders required in \eqref{hyp:C} and \eqref{hyp:R} follow from $\AA^{-1}\in\PDO(0)$, $\mathrm P_\mathrm M\in\DO(2)$ and $\mathrm M\in\PDO(-1)$:
\[
\AA^{-1}\mathrm P_3\in\PDO(2),\qquad \AA^{-1}\mathrm P_4\in\PDO(4),\qquad \AA^{-1}\mathrm P_4'=\tfrac{17}{5760}\AA^{-1}\DD^4\in\PDO(4).
\]
Since $r=r'=0$, these orders are at most $j$, as required. The same mapping properties give
\[
\|\rho\|_s\le C\|\eta\|_{s+2},\qquad \|\rho_4\|_s\le C\|\eta\|_{s+4},\qquad \|\beta\|_t\le C\|\eta\|_t .
\]
Hence the bound of \eqref{eq:abstract:expansion} is $C\|\eta\|_t$ for all $t\in[1,5]$. Since $\rho_4\ne0$, the value $t=\frac92$ falls in the first case of \eqref{eq:Rt}. In the cases used below,
\[
R_t\le C\|\eta\|_t\ \ (t\in[1,3]\cup\{4,5\}),\qquad R_{9/2}\le C\|\eta\|_5 .
\]

\step{estimates.} Each item is read off \eqref{eq:abstract:expansion} or Corollary \ref{cor:conv:transfer}\ref{item:cor:conv:transfer:a}.

Item \ref{item:prop:conv:2nd:T:a} is \eqref{eq:abstract:expansion} with $t\in[1,3]$; the estimate with $\Qh$ is the first estimate of the corollary in the same range.

For item \ref{item:prop:conv:2nd:T:b} we take \eqref{eq:abstract:expansion} with $t\in[3,4]$ and $t\in[4,5]$. At $t=3$ and $t=4$ the sum in \eqref{eq:abstract:expansion} does not yet contain $h^3\Eh\rho$ and $h^4\Eh\rho_4$, respectively. These terms are added with \eqref{eq:conv:endpoint}:
\[
h^3\|\Eh\rho\|_{-1}\le Ch^3\|\rho\|_0\le Ch^3\|\eta\|_2,\qquad h^4\|\Eh\rho_4\|_{-1}\le Ch^4\|\rho_4\|_0\le Ch^4\|\eta\|_4 .
\]

Item \ref{item:prop:conv:2nd:T:c} follows from the second estimate of the corollary with $t=3$ and $t=4$, where $R_3\le C\|\eta\|_3$ and $R_4\le C\|\eta\|_4$.

Item \ref{item:prop:conv:2nd:T:d} is the pair of nodal estimates of the corollary, available because $m=5$, with the constants
\[
R_{9/2}\le C\|\eta\|_5,\qquad R_5\le C\|\eta\|_5 .
\]
\end{proof}

\begin{proposition}[second kind equation, $S_h$]\label{prop:conv:2nd:S}
Let $\AA=\frac12\II+\mathrm M$ be as in Proposition \ref{prop:conv:2nd:T}, $f:=\AA^{-1}\beta$ and
\[
f_h\in S_h,\qquad \tfrac12\{\psi_h,\Delta_h^b f_h\}+\{\psi_h^\star,\mathrm M\bQh\Delta_h^{1/24}f_h\}=(\psi_h^\star,\beta)\quad\forall\psi_h^\star=\Delta_h^\star\psi_h\in T_h^\star .
\]
Let $\rho:=\AA^{-1}\mathrm P_\mathrm M f$ and $\rho_4:=\AA^{-1}\big(\tfrac{17}{5760}\mathrm M\DD^4-\tfrac12d_2\DD^4\big)f$. Then:
\begin{enumerate}[label=\textup{(\alph*)},ref=\textup{(\alph*)}]
\item\label{item:prop:conv:2nd:S:a} \emph{Density.}
\[
\|f_h-\Dh f\|_0\le Ch^t\|f\|_{t+1},\qquad t\in[0,3].
\]
\item\label{item:prop:conv:2nd:S:b} \emph{Error expansion.}
\begin{alignat*}{2}
\|f_h-\Dh f+h^3\Dh\rho\|_0&\le Ch^t\|f\|_{t+1},&\qquad&t\in[3,4],\\
\|f_h-\Dh f+h^3\Dh\rho+h^4\Dh\rho_4\|_0&\le Ch^t\|f\|_{t+1},&&t\in[4,5].
\end{alignat*}
\item\label{item:prop:conv:2nd:S:c} \emph{Potentials.} For $\xi\in H^t$,
\begin{alignat*}{2}
|(\bQh\Delta_h^{1/24}f_h-f,\xi)|&\le Ch^3\|f\|_4\|\xi\|_3,&\qquad&t=3,\\
|(\bQh\Delta_h^{1/24}f_h-f+h^3\rho,\xi)|&\le Ch^4\|f\|_5\|\xi\|_4,&&t=4.
\end{alignat*}
\item\label{item:prop:conv:2nd:S:d} \emph{Nodal values.}
\begin{align*}
\max_i|(\Delta_h^{1/24}f_h)(t_i)-f(t_i)|&\le Ch^3\|f\|_{9/2},\\
\max_i\big|(\Delta_h^{1/24}f_h)(t_i)-f(t_i)+h^3\rho(t_i)-\tfrac12d_2'h^4(\AA^{-1}\DD^4f)(t_i)\big|&\le Ch^{9/2}\|f\|_6 .
\end{align*}
\end{enumerate}
\end{proposition}
\begin{proof}
With respect to Proposition \ref{prop:conv:2nd:T}, the unknown and the test functions exchange their spaces. This introduces two small modifications. First, the right-hand side is now exact, so that no quadrature term enters $\rho_4$. Second, the quadrature term reappears in the nodal values, through Lemma \ref{lemma:nodal}, where it combines with $\rho_4$ into the single term in $h^4$ of \ref{item:prop:conv:2nd:S:d}.

\step{hypotheses.} Now $\Pi_h=\Dh$, and the natural norms are $\|\cdot\|_0$ on $S_h$ and $\|\cdot\|_{-1}$ on $T_h^\star$. The form and the right-hand side are
\[
a_h(\psi_h^\star,f_h)=\tfrac12\{\psi_h,\Delta_h^bf_h\}+\{\psi_h^\star,\mathrm M\bQh\Delta_h^{1/24}f_h\},\qquad \ell_h(\psi_h^\star)=(\psi_h^\star,\beta).
\]
Stability comes from the other half of Theorem \ref{th:stab:id:pert}. The form is again one half of the form of that theorem with $2\mathrm M$ in place of $\AA$, now on $S_h\times T_h^\star$, and \eqref{hyp:S} is \eqref{eq:stab:id:pert:a} with $s=0$.

The consistency expansions are now those for test functions in $T_h^\star$. For the fake inner product, \eqref{eq:consIdT} and \eqref{eq:consIdTexp} of Theorem \ref{th:cons:id} give
\[
\big|(\psi_h^\star,f)-\{\psi_h,\Delta_h^b\Dh f\}-d_2h^4(\psi_h^\star,\DD^4f)\big|\le Ch^t\|\psi_h^\star\|_{-1}\|f\|_{t+1},\qquad t\in[0,6].
\]
This expansion costs one derivative of $f$, and this is why $r=1$ below. For the logarithmic form, \eqref{eq:consB}, \eqref{eq:consBexp} and \eqref{eq:consBexp4} of Theorem \ref{th:cons:log:T} give
\[
\begin{aligned}
&\big|(\psi_h^\star,\mathrm Mf)-\{\psi_h^\star,\mathrm M\bQh\Delta_h^{1/24}\Dh f\}+h^3(\psi_h^\star,\mathrm P_\mathrm Mf)+\tfrac{17}{5760}h^4(\psi_h^\star,\mathrm M\DD^4f)\big|\\
&\qquad\le Ch^t\|\psi_h^\star\|_{-1}\|f\|_t,\qquad t\in[0,5].
\end{aligned}
\]
The quadrature now acts on the trial side, and its term in $h^4$ is $\mathrm M\DD^4$ instead of $\DD^4\mathrm M$. One half of the first expansion plus the second one, with $\|f\|_t\le\|f\|_{t+1}$, gives \eqref{hyp:C} with
\[
r=1,\qquad m=5,\qquad \mathrm P_3=\mathrm P_\mathrm M,\qquad \mathrm P_4=\tfrac{17}{5760}\mathrm M\DD^4-\tfrac12d_2\DD^4 .
\]
The right-hand side is exact, which is the case \ref{item:conv:rhs:T} at the beginning of this subsection, and \eqref{hyp:R} holds with the parameters \eqref{eq:conv:rhs:T}.

\step{coefficients.} Since all the $\beta_j$ vanish, the coefficients are $\AA^{-1}$ applied to $\mathrm P_jf$,
\[
\rho_3=\AA^{-1}\mathrm P_\mathrm Mf=\rho,\qquad \rho_4=\AA^{-1}\mathrm P_4f,
\]
as in the statement. From $\AA^{-1}\in\PDO(0)$, $\mathrm P_\mathrm M\in\DO(2)$ and $\mathrm P_4\in\PDO(4)$,
\[
\AA^{-1}\mathrm P_3\in\PDO(2),\qquad \AA^{-1}\mathrm P_4\in\PDO(4),
\]
which are the orders required in \eqref{hyp:C}. With $\mathrm M\in\PDO(-1)$, they give
\[
\|\rho\|_s\le C\|f\|_{s+2},\qquad \|\rho_4\|_s\le C\|f\|_{s+4},\qquad \|\beta\|_t=\|(\tfrac12\II+\mathrm M)f\|_t\le C\|f\|_t .
\]
The bound of \eqref{eq:abstract:expansion} is therefore $C\|f\|_{t+1}$. On $S_h$ the constant \eqref{eq:Rt} has no exceptional case, and it is the same bound,
\[
R_t\le C\|f\|_{t+1},\qquad t\in[0,5] .
\]

\step{estimates.} The estimates are read off as in Proposition \ref{prop:conv:hyp}, with one more term in the expansion.

Items \ref{item:prop:conv:2nd:S:a} and \ref{item:prop:conv:2nd:S:b} come from \eqref{eq:abstract:expansion} with $t\in[0,3]$, $t\in[3,4]$ and $t\in[4,5]$. The range starts at $t_0=0$, because the right-hand side is exact. At the endpoints $t=3$ and $t=4$ we add $h^3\Dh\rho$ and $h^4\Dh\rho_4$ with \eqref{eq:conv:endpoint}, now with the norm of $H^1$:
\[
h^3\|\Dh\rho\|_0\le Ch^3\|\rho\|_1\le Ch^3\|f\|_3,\qquad h^4\|\Dh\rho_4\|_0\le Ch^4\|\rho_4\|_1\le Ch^4\|f\|_5 .
\]

The potentials of item \ref{item:prop:conv:2nd:S:c} are given by the first estimate of Corollary \ref{cor:conv:transfer}\ref{item:cor:conv:transfer:b}, with $t=3$ and $t=4$ in its range $[1,4]$, and with the constants
\[
R_3\le C\|f\|_4,\qquad R_4\le C\|f\|_5 .
\]

For item \ref{item:prop:conv:2nd:S:d} we use two of the three nodal estimates of that corollary. The first one needs $m\ge4$ and has the constant $R_{7/2}\le C\|f\|_{9/2}$. The third one needs $m=5$ and has the constant $R_5\le C\|f\|_6$. It contains, besides $h^4\rho_4$, the term $-\frac{17}{5760}h^4\DD^4f$ of Lemma \ref{lemma:nodal}. Since $\AA^{-1}(\frac12\II+\mathrm M)=\II$, the two combine into one:
\[
h^4\rho_4-\tfrac{17}{5760}h^4\DD^4f=h^4\AA^{-1}\Big(\tfrac{17}{5760}\mathrm M\DD^4-\tfrac12d_2\DD^4-\tfrac{17}{5760}(\tfrac12\II+\mathrm M)\DD^4\Big)f=-\tfrac12d_2'h^4\AA^{-1}\DD^4f .
\]
\end{proof}

\subsection{Direct formulations}\label{sec:conv:direct}

A direct formulation and its discrete version are of the form
\begin{equation}\label{eq:direct:proto}
\AA u=\mathrm B\beta,\qquad a_h(v_h^\star,u_h)=b_h(v_h^\star,\beta_h)\quad\forall v_h^\star\in Y_h^\star,\qquad (u,\beta)\in\{(\lambda,g),\,(g,\lambda)\},
\end{equation}
where $\beta$ is the known Cauchy datum, $u$ the other one, $\mathrm B$ the operator applied to the datum, $b_h$ its discrete form (Section \ref{sec:cons:forms}) and $\beta_h\in\{g_h,\lambda_h\}$ the projected datum, on the discrete space of its type. The right-hand side is thus computed by deltaBEM itself, in two steps: the datum is projected (Proposition \ref{prop:conv:proj}), and the discrete form is applied to the projection (Lemma \ref{lemma:conv:rhs}). The error is controlled by the datum, not by the solution.

\begin{proposition}[projection of the data]\label{prop:conv:proj}
For $g,\lambda\in\spC$ the projected data $g_h\in S_h$ and $\lambda_h\in T_h$,
\[
\begin{gathered}
g_h\in S_h,\ \ \{\psi_h,\Delta_h^bg_h\}=(\psi_h^\star,g)\ \ \forall\psi_h\in T_h,\\
\lambda_h\in T_h,\ \ \{r_h,\Delta_h^b\lambda_h\}=(\bQh^\star\Delta_h^{1/24}r_h^\star,\lambda)\ \ \forall r_h\in S_h
\end{gathered}
\]
(i.e., $\bs g_h=\mathrm M_b^{-1}\avg{g}$ and $\bs\lambda_h=\mathrm M_b^{-1}\Qm h\avg{\lambda}$, \eqref{eq:dataproj}) are well defined for every $h$ and satisfy, with $d_2$ and $d_2'$ as in \eqref{eq:d2prime},
\begin{alignat*}{6}
\|g_h-\Dh g\|_0&\le Ch^t\|g\|_{t+1},&\quad&t\in[0,4],&\qquad
\|g_h-\Dh(g+d_2h^4\DD^4g)\|_0&\le Ch^t\|g\|_{t+1},&\quad&t\in[4,6],\\
\|\lambda_h-\Eh\lambda\|_{-1}&\le Ch^t\|\lambda\|_t,&&t\in[1,4],&
\|\lambda_h-\Eh(\lambda+d_2'h^4\DD^4\lambda)\|_{-1}&\le Ch^t\|\lambda\|_t,&&t\in[4,6].
\end{alignat*}
The last two estimates also hold with $\Qh$ instead of $\Eh$, the second one with $\|\lambda\|_{\max\{t,5\}}$ on the right-hand side.
\end{proposition}

\begin{proof}
Both projections are instances of Theorem \ref{th:conv:abstract} with $\AA=\II$, so that $u=\beta$ and the forms are the fake inner products \eqref{eq:fakeform}.

\proofstep{The projection $g_h$.} In this case
\[
X_h=S_h,\quad Y_h^\star=T_h^\star,\quad \Pi_h=\Dh,\quad a_h(\psi_h^\star,f_h)=\{\psi_h,\Delta_h^bf_h\},\quad \ell_h(\psi_h^\star)=(\psi_h^\star,g).
\]
Hypothesis \eqref{hyp:S} is \eqref{eq:stab:id:a} with $s=0$, which holds for every $h$. Hypothesis \eqref{hyp:C} is \eqref{eq:consIdT} with its expansion \eqref{eq:consIdTexp},
\[
\big|(\psi_h^\star,g)-\{\psi_h,\Delta_h^b\Dh g\}-d_2h^4(\psi_h^\star,\DD^4g)\big|\le Ch^t\|\psi_h^\star\|_{-1}\|g\|_{t+1},\qquad t\in[0,6],
\]
that is,
\[
r=1,\qquad m=6,\qquad \mathrm P_3=\mathrm P_5=0,\qquad \mathrm P_4=-d_2\DD^4 .
\]
The elements of $T_h^\star$ are linear combinations of Dirac deltas, so the right-hand side only uses point values of $g$ and is exact. This is case \ref{item:conv:rhs:T} of Section \ref{sec:conv:indirect}, and \eqref{hyp:R} holds with \eqref{eq:conv:rhs:T}. The order conditions hold with $\AA=\II$. By \eqref{eq:rhoj},
\[
\rho_3=\rho_5=0,\qquad \rho_4=\mathrm P_4g=-d_2\DD^4g,
\]
and \eqref{eq:abstract:expansion}, whose bound is $\|g\|_{t+1}+\|g\|_t$, gives
\[
\|g_h-\Dh g\|_0\le Ch^t\|g\|_{t+1}\quad(t\in[0,4]),\quad
\|g_h-\Dh(g+d_2h^4\DD^4g)\|_0\le Ch^t\|g\|_{t+1}\ \ (t\in[4,6]).
\]
At $t=4$ the sum in \eqref{eq:abstract:expansion} is empty, and the term $h^4\Dh\rho_4$ is added with \eqref{eq:conv:endpoint} and $\|\rho_4\|_1\le C\|g\|_5$.

\proofstep{The projection $\lambda_h$.} In this case
\[
X_h=T_h,\quad Y_h^\star=S_h^\star,\quad \Pi_h=\Eh,\quad a_h(r_h^\star,\eta_h)=\{r_h,\Delta_h^b\eta_h\},\quad \ell_h(r_h^\star)=(\bQh^\star\Delta_h^{1/24}r_h^\star,\lambda).
\]
Hypothesis \eqref{hyp:S} is \eqref{eq:stab:id:b} with $s=-1$, again for every $h$. Hypothesis \eqref{hyp:C} is \eqref{eq:consIdS} with its expansion \eqref{eq:consIdSexp},
\[
\big|(r_h^\star,\lambda)-\{r_h,\Delta_h^b\Eh\lambda\}-d_2h^4(r_h^\star,\DD^4\lambda)\big|\le Ch^t\|r_h^\star\|_0\|\lambda\|_t,\qquad t\in[0,6],
\]
that is,
\[
r=0,\qquad m=6,\qquad \mathrm P_3=\mathrm P_5=0,\qquad \mathrm P_4=-d_2\DD^4 .
\]
Now the test functions are integrated with the quadrature rule, as in case \ref{item:conv:rhs:S} of Section \ref{sec:conv:indirect}. Lemma \ref{lemma:quadstar}\ref{item:lemma:quadstar:b} gives
\[
\big|(\bQh^\star\Delta_h^{1/24}r_h^\star,\lambda)-(r_h^\star,\lambda)-\tfrac{17}{5760}h^4(r_h^\star,\DD^4\lambda)\big|\le Ch^t\|r_h^\star\|_0\|\lambda\|_t,\qquad t\in[1,6],
\]
so that \eqref{hyp:R} holds with
\[
t_0=1,\qquad r'=0,\qquad \beta_3=\beta_5=0,\qquad \beta_4=\tfrac{17}{5760}\DD^4\lambda .
\]
By \eqref{eq:rhoj}, with $\AA=\II$,
\[
\rho_3=\rho_5=0,\qquad \rho_4=\mathrm P_4\lambda-\beta_4=-\big(d_2+\tfrac{17}{5760}\big)\DD^4\lambda=-d_2'\DD^4\lambda ,
\]
and \eqref{eq:abstract:expansion}, whose bound is $2\|\lambda\|_t$, gives
\[
\|\lambda_h-\Eh\lambda\|_{-1}\le Ch^t\|\lambda\|_t\quad(t\in[1,4]),\qquad
\|\lambda_h-\Eh(\lambda+d_2'h^4\DD^4\lambda)\|_{-1}\le Ch^t\|\lambda\|_t\quad(t\in[4,6]).
\]
At $t=4$ the term $h^4\Eh\rho_4$ is added with \eqref{eq:conv:endpoint} and $\|\rho_4\|_0\le C\|\lambda\|_4$.

\proofstep{The estimates with $\Qh$.} By Lemma \ref{lemma:conv:transfer}\ref{item:lemma:conv:transfer:b}, 
\[ 
\|\Eh w-\Qh w\|_{-1}\le Ch^s\|w\|_s, \quad s\ge1.
\]  
With $w=\lambda$ and $s=t\in[1,4]$ this gives the first estimate with $\Qh$. For $t\in[4,6]$ we apply it to $w=\lambda+d_2'h^4\DD^4\lambda$ with $s=t$ for the first summand and $s=\max\{t-4,1\}$ for the second to obtain
\[
\|\Eh w-\Qh w\|_{-1}\le Ch^t\|\lambda\|_t+Ch^{4+\max\{t-4,1\}}\|\lambda\|_{4+\max\{t-4,1\}}\le Ch^t\|\lambda\|_{\max\{t,5\}} .
\]
\end{proof}

\paragraph{The five right-hand sides.} The discrete right-hand side is the discrete form of $\mathrm B$ applied to the projected datum,
\[
\ell_h(v_h^\star):=b_h(v_h^\star,\beta_h).
\]
Five cases occur. In all of them $\mathrm B_1,\mathrm M\in\mathcal E(-1)$ and $c_0,c\in\C$, and the corresponding systems of Tables \ref{tab:dirsystems}, \ref{tab:combsystems} and \ref{tab:varsystems} are given in brackets.
\begin{enumerate}[label=\textup{(d\arabic*)},ref=\textup{(d\arabic*)}]
\item\label{d1} \emph{First kind equation, unknown in $T_h$} [\fm{dD1}]. The operators are $\AA=\VV$ on $T_h\times T_h^\star$ and $\mathrm B=c_0\II+\mathrm B_1$, the datum is $g$, and
\[
\ell_h(\psi_h^\star)=c_0\{\psi_h,\Delta_h^bg_h\}+\{\psi_h^\star,\mathrm B_1\bQh\Delta_h^{1/24}g_h\}.
\]
\item\label{d2} \emph{Hypersingular equation, unknown in $S_h$} [\fm{dN2}, \fm{BM-N}, \fm{R2}, \fm{BM-R}]. The operators are $\AA=\WW+\bs\vartheta$ on $S_h\times S_h^\star$ and $\mathrm B=c_0\II+\mathrm B_1$, the datum is $\lambda$, and
\[
\ell_h(r_h^\star)=c_0\{r_h,\Delta_h^b\lambda_h\}+\{\bQh^\star\Delta_h^{1/24}r_h^\star,\mathrm B_1\lambda_h\}.
\]
\item\label{d3} \emph{Second kind equation, unknown in $T_h$} [\fm{dD2}]. The operators are $\AA=\frac12\II+\mathrm M$ on $T_h\times S_h^\star$ and $\mathrm B=c\,\WW$, the datum is $g$, and
\[
\ell_h(r_h^\star)=c\,\omega_h(r_h^\star,g_h).
\]
\item\label{d4} \emph{Second kind equation, unknown in $S_h$} [\fm{dN1}]. The operators are $\AA=\frac12\II+\mathrm M$ on $S_h\times T_h^\star$ and $\mathrm B=c\,\VV$, the datum is $\lambda$, and
\[
\ell_h(\psi_h^\star)=c\{\psi_h^\star,\VV\lambda_h\}.
\]
\item\label{d5} \emph{A Dirichlet-type datum tested with the rule \eqref{eq:testN}} [\fm{BM-D}, together with \ref{d3}]. The operators are $\AA=\frac12\II+\mathrm M$ on $T_h\times S_h^\star$ and $\mathrm B=c_0\II+\mathrm B_1$, the datum is $g$, and
\[
\ell_h(r_h^\star)=c_0(\bQh^\star\Delta_h^{1/24}r_h^\star,g)+\{\bQh^\star\Delta_h^{1/24}r_h^\star,\mathrm B_1\bQh\Delta_h^{1/24}g_h\}.
\]
\end{enumerate}

\paragraph{Sums of right-hand sides.} Case \ref{d5} never occurs alone: in \fm{BM-D} it is added to a right-hand side of type \ref{d3}. This causes no difficulty, because a sum of right-hand sides that satisfy \eqref{hyp:R} satisfies it too. More precisely, let
\[
\mathrm B=\mathrm B'+\mathrm B'',\qquad \ell_h=\ell_h'+\ell_h'',
\]
and assume that $\ell_h'$ satisfies \eqref{hyp:R} for $\mathrm B'$ with the parameters $t_0'$, $r_1'$, $\beta_j'$, and that $\ell_h''$ satisfies it for $\mathrm B''$ with $t_0''$, $r_2'$, $\beta_j''$, both with the same datum $\beta$ and the same $m$. Since $\|\beta\|_{t+r_1'}$ and $\|\beta\|_{t+r_2'}$ are bounded by $\|\beta\|_{t+r'}$, the triangle inequality shows that $\ell_h$ satisfies \eqref{hyp:R} for $\mathrm B$ with
\[
t_0=\max\{t_0',t_0''\},\qquad r'=\max\{r_1',r_2'\},\qquad \beta_j=\beta_j'+\beta_j''.
\]
The order conditions of \eqref{hyp:R} also pass to the sum, since the order $j+r'-r$ that they allow grows with $r'$.

\paragraph{The parameters of \eqref{hyp:R}.} The next lemma gives the parameters of \eqref{hyp:R} in the five cases. It does not involve the operator $\AA$: it depends only on the form $b_h$ and on the projected datum.

\begin{lemma}[right-hand sides computed from projected data]\label{lemma:conv:rhs}
In each of the cases \ref{d1}--\ref{d5}, the right-hand side $\ell_h$ satisfies \eqref{hyp:R} with $m=5$, with the operator $\mathrm B$ and the datum $\beta\in\{g,\lambda\}$ of that case, and with the following parameters.
\begin{enumerate}[label=\textup{(d\arabic*)},ref=\textup{(d\arabic*)}]
\item\label{item:lemma:conv:rhs:d1} \emph{First kind equation, unknown in $T_h$.}
\[
t_0=0,\qquad r'=1,\qquad \beta_3=\mathrm P_{\mathrm B_1}g,\qquad \beta_4=d_2'\mathrm B_1\DD^4g .
\]
\item\label{item:lemma:conv:rhs:d2} \emph{Hypersingular equation, unknown in $S_h$.}
\[
t_0=1,\qquad r'=0,\qquad \beta_3=\mathrm P_{\mathrm B_1}\lambda,\qquad \beta_4=\big(\tfrac{17}{5760}c_0\DD^4+d_2'\mathrm B_1\DD^4+\tfrac{17}{5760}\DD^4\mathrm B_1\big)\lambda .
\]
\item\label{item:lemma:conv:rhs:d3} \emph{Second kind equation, unknown in $T_h$.}
\[
t_0=0,\qquad r'=2,\qquad \beta_3=c\,\mathrm P_\WW g,\qquad \beta_4=c\big(d_2\WW\DD^4+\tfrac{17}{5760}(\DD^4\VV_r+\VV_r\DD^4)\big)g .
\]
\item\label{item:lemma:conv:rhs:d4} \emph{Second kind equation, unknown in $S_h$.}
\[
t_0=0,\qquad r'=1,\qquad \beta_3=c\,\mathrm P_\VV\lambda,\qquad \beta_4=c\,d_2'\VV\DD^4\lambda .
\]
\item\label{item:lemma:conv:rhs:d5} \emph{Dirichlet-type datum tested with the rule.}
\[
t_0=1,\qquad r'=1,\qquad \beta_3=\mathrm P_{\mathrm B_1}g,\qquad \beta_4=\big(\tfrac{17}{5760}c_0\DD^4+d_2'\mathrm B_1\DD^4+\tfrac{17}{5760}\DD^4\mathrm B_1\big)g ,
\]
and $t_0=0$ if $c_0=0$.
\end{enumerate}
\end{lemma}

\begin{proof}
In each case we split the discrete minus the exact right-hand side into simple pieces and expand each of them. By \eqref{hyp:R}, the coefficients $\beta_j$ are those of the expansion
\[
\ell_h(v_h^\star)-(v_h^\star,\mathrm B\beta)=h^3(v_h^\star,\beta_3)+h^4(v_h^\star,\beta_4)+\cdots,
\]
so every expansion below is written in the same order, discrete minus exact, and each of its terms enters $\beta_j$ with its own sign.

\proofstep{The splitting.} Let $\mathrm B_0$ be one of the operators $\mathrm B_1$, $\WW$ or $\VV$ of the right-hand side, $b_h$ its discrete form, and $\Pi_h\beta\in\{\Dh g,\Eh\lambda\}$ the projection of Section \ref{sec:cons:forms} of the datum onto the space of $\beta_h$. We write
\[
b_h(v_h^\star,\beta_h)-(v_h^\star,\mathrm B_0\beta)=\underbrace{b_h(v_h^\star,\beta_h-\Pi_h\beta)}_{=:E_1}+\underbrace{\big[b_h(v_h^\star,\Pi_h\beta)-(v_h^\star,\mathrm B_0\beta)\big]}_{=:E_2}.
\]
The second term is the consistency error of $b_h$ on $\Pi_h\beta$, and its expansion is one of those of Section \ref{sec:cons:results}. The first one is the form applied to the error of the projection, and it is bounded with Propositions \ref{prop:cons:bound} and \ref{prop:conv:proj}. The identity parts of \ref{d1}, \ref{d2} and \ref{d5} do not need the splitting and are treated separately.

\proofstep{The projected data.} Proposition \ref{prop:conv:proj} gives an expansion of the projection error that stops at $h^4$. With the remainders
\[
\mathcal R_h^g:=g_h-\Dh\big(g+d_2h^4\DD^4g\big),\qquad \mathcal R_h^\lambda:=\lambda_h-\Eh\big(\lambda+d_2'h^4\DD^4\lambda\big),
\]
it reads
\begin{alignat*}{4}
\|g_h-\Dh g\|_0&\le Ch^t\|g\|_{t+1},&\quad&t\in[0,4],&\qquad
\|\mathcal R_h^g\|_0&\le Ch^t\|g\|_{t+1},&\quad&t\in[4,6],\\
\|\lambda_h-\Eh\lambda\|_{-1}&\le Ch^t\|\lambda\|_t,&&t\in[1,4],&
\|\mathcal R_h^\lambda\|_{-1}&\le Ch^t\|\lambda\|_t,&&t\in[4,6].
\end{alignat*}
When the remainder is used, $E_1$ splits once more, into the form applied to the remainder and $h^4$ times the consistency error of the form on $\DD^4\beta$. For the datum $g$, for instance,
\[
E_1-d_2h^4(v_h^\star,\mathrm B_0\DD^4g)=b_h(v_h^\star,\mathcal R_h^g)+d_2h^4\big[b_h(v_h^\star,\Dh\DD^4g)-(v_h^\star,\mathrm B_0\DD^4g)\big].
\]
The first term is bounded with Proposition \ref{prop:cons:bound}, and the second one with the consistency estimate of $b_h$ at a low level, applied to $\DD^4g$.

\proofstep{Case \ref{d1}.} By the definition of $g_h$ (Proposition \ref{prop:conv:proj}), the identity part is exact:
\[
c_0\{\psi_h,\Delta_h^bg_h\}=c_0(\psi_h^\star,g).
\]
The other part is the form \eqref{eq:formB} for $\mathrm B_1$,
\[
\begin{aligned}
\{\psi_h^\star,\mathrm B_1\bQh\Delta_h^{1/24}g_h\}-(\psi_h^\star,\mathrm B_1g)
&=\{\psi_h^\star,\mathrm B_1\bQh\Delta_h^{1/24}(g_h-\Dh g)\}\\
&\qquad+\big[\{\psi_h^\star,\mathrm B_1\bQh\Delta_h^{1/24}\Dh g\}-(\psi_h^\star,\mathrm B_1g)\big]=:E_1+E_2.
\end{aligned}
\]
By \eqref{eq:consB}, \eqref{eq:consBexp} and \eqref{eq:consBexp4},
\[
\big|E_2-h^3(\psi_h^\star,\mathrm P_{\mathrm B_1}g)-\tfrac{17}{5760}h^4(\psi_h^\star,\mathrm B_1\DD^4g)\big|\le Ch^t\|\psi_h^\star\|_{-1}\|g\|_t,\qquad t\in[0,5].
\]
The form \eqref{eq:formB} is uniformly bounded (Proposition \ref{prop:cons:bound}). For $t\in[0,4]$ this and Proposition \ref{prop:conv:proj} give
\[
|E_1|\le C\|\psi_h^\star\|_{-1}\|g_h-\Dh g\|_0\le Ch^t\|\psi_h^\star\|_{-1}\|g\|_{t+1}.
\]
For $t\in[4,5]$ we split $E_1$ as above,
\[
E_1-d_2h^4(\psi_h^\star,\mathrm B_1\DD^4g)=\{\psi_h^\star,\mathrm B_1\bQh\Delta_h^{1/24}\mathcal R_h^g\}+d_2h^4\big[\{\psi_h^\star,\mathrm B_1\bQh\Delta_h^{1/24}\Dh\DD^4g\}-(\psi_h^\star,\mathrm B_1\DD^4g)\big].
\]
The first term is bounded by $C\|\psi_h^\star\|_{-1}\|\mathcal R_h^g\|_0$, and the second one by \eqref{eq:consB} at the level $t-4\in[0,1]$, applied to $\DD^4g$:
\[
\big|E_1-d_2h^4(\psi_h^\star,\mathrm B_1\DD^4g)\big|\le Ch^t\|\psi_h^\star\|_{-1}\|g\|_{t+1}+Ch^4h^{t-4}\|\psi_h^\star\|_{-1}\|\DD^4g\|_{t-4}\le Ch^t\|\psi_h^\star\|_{-1}\|g\|_{t+1}.
\]
Adding the three parts, the terms in $h^4$ combine into $(\frac{17}{5760}+d_2)\mathrm B_1\DD^4g=d_2'\mathrm B_1\DD^4g$, and the largest norm is $\|g\|_{t+1}$, for $t\in[0,5]$. This gives \ref{item:lemma:conv:rhs:d1}.

\proofstep{Case \ref{d2}.} By the definition of $\lambda_h$, the identity part is a quadrature,
\[
c_0\{r_h,\Delta_h^b\lambda_h\}=c_0(\bQh^\star\Delta_h^{1/24}r_h^\star,\lambda),
\]
which expands as in case \ref{item:conv:rhs:S} of Section \ref{sec:conv:indirect}:
\[
\big|(\bQh^\star\Delta_h^{1/24}r_h^\star,\lambda)-(r_h^\star,\lambda)-\tfrac{17}{5760}h^4(r_h^\star,\DD^4\lambda)\big|\le Ch^t\|r_h^\star\|_0\|\lambda\|_t,\qquad t\in[1,6].
\]
The other part is the form \eqref{eq:formC} for $\mathrm B_1$,
\[
\begin{aligned}
\{\bQh^\star\Delta_h^{1/24}r_h^\star,\mathrm B_1\lambda_h\}-(r_h^\star,\mathrm B_1\lambda)
&=\{\bQh^\star\Delta_h^{1/24}r_h^\star,\mathrm B_1(\lambda_h-\Eh\lambda)\}\\
&\qquad+\big[\{\bQh^\star\Delta_h^{1/24}r_h^\star,\mathrm B_1\Eh\lambda\}-(r_h^\star,\mathrm B_1\lambda)\big]=:E_1+E_2.
\end{aligned}
\]
By \eqref{eq:consC}, \eqref{eq:consCexp} and \eqref{eq:consCexp4},
\[
\big|E_2-h^3(r_h^\star,\mathrm P_{\mathrm B_1}\lambda)-\tfrac{17}{5760}h^4(r_h^\star,\DD^4\mathrm B_1\lambda)\big|\le Ch^t\|r_h^\star\|_0\|\lambda\|_{t-1},\qquad t\in[0,5].
\]
The form \eqref{eq:formC} is uniformly bounded. For $t\in[1,4]$, Proposition \ref{prop:conv:proj} gives
\[
|E_1|\le C\|r_h^\star\|_0\|\lambda_h-\Eh\lambda\|_{-1}\le Ch^t\|r_h^\star\|_0\|\lambda\|_t .
\]
For $t\in[4,5]$,
\[
E_1-d_2'h^4(r_h^\star,\mathrm B_1\DD^4\lambda)=\{\bQh^\star\Delta_h^{1/24}r_h^\star,\mathrm B_1\mathcal R_h^\lambda\}+d_2'h^4\big[\{\bQh^\star\Delta_h^{1/24}r_h^\star,\mathrm B_1\Eh\DD^4\lambda\}-(r_h^\star,\mathrm B_1\DD^4\lambda)\big],
\]
and the bound of the form and \eqref{eq:consC} at the level $t-4\in[0,1]$, applied to $\DD^4\lambda$, give
\[
\big|E_1-d_2'h^4(r_h^\star,\mathrm B_1\DD^4\lambda)\big|\le Ch^t\|r_h^\star\|_0\|\lambda\|_t+Ch^4h^{t-4}\|r_h^\star\|_0\|\DD^4\lambda\|_{t-5}\le Ch^t\|r_h^\star\|_0\|\lambda\|_t .
\]
The three parts are expanded for $t\in[1,5]$, with the norm $\|\lambda\|_t$. Adding them gives \ref{item:lemma:conv:rhs:d2}.

\proofstep{Case \ref{d3}.} Now
\[
\ell_h(r_h^\star)-(r_h^\star,c\,\WW g)=c\,\omega_h(r_h^\star,g_h-\Dh g)+c\big[\omega_h(r_h^\star,\Dh g)-(r_h^\star,\WW g)\big]=:c\,(E_1+E_2).
\]
The form $\omega_h$ is the form \eqref{eq:formE} for $\VV_p$ plus the form \eqref{eq:formD} for $\VV_r$. Adding \eqref{eq:consE} and \eqref{eq:consEexp} for the first one, which have no term in $h^4$, and \eqref{eq:consD}, \eqref{eq:consDexp} and \eqref{eq:consDexp4} for the second one, we obtain, with $\mathrm P_\WW=\mathrm P_{\VV_r}-\DD\mathrm P_{\VV_p}\DD$,
\[
\big|E_2-h^3(r_h^\star,\mathrm P_\WW g)-\tfrac{17}{5760}h^4\big(r_h^\star,(\DD^4\VV_r+\VV_r\DD^4)g\big)\big|\le Ch^t\|r_h^\star\|_0\|g\|_{t+1},\qquad t\in[0,5].
\]
Similarly, for every $s\in[0,1]$ and $\varphi\in H^{s+1}$,
\begin{equation}\label{eq:conv:omega:low}
|\omega_h(r_h^\star,\Dh\varphi)-(r_h^\star,\WW\varphi)|\le Ch^s\|r_h^\star\|_0\|\varphi\|_{s+1}.
\end{equation}
The form \eqref{eq:formE} has Dirac deltas on both sides, and Proposition \ref{prop:cons:bound} gives only
\[
|\omega_h(r_h^\star,v_h)|\le Ch^{-1}\|r_h^\star\|_0\|v_h\|_0,\qquad v_h\in S_h .
\]
One more derivative of the datum compensates the factor $h^{-1}$. For $t\in[0,3]$, Proposition \ref{prop:conv:proj} at the level $t+1\in[1,4]$ gives
\[
|E_1|\le Ch^{-1}\|r_h^\star\|_0\|g_h-\Dh g\|_0\le Ch^{-1}h^{t+1}\|r_h^\star\|_0\|g\|_{t+2}=Ch^t\|r_h^\star\|_0\|g\|_{t+2}.
\]
For $t\in[3,5]$ we use the remainder at the level $t+1\in[4,6]$, $\|\mathcal R_h^g\|_0\le Ch^{t+1}\|g\|_{t+2}$, and split
\[
E_1-d_2h^4(r_h^\star,\WW\DD^4g)=\omega_h(r_h^\star,\mathcal R_h^g)+d_2h^4\big[\omega_h(r_h^\star,\Dh\DD^4g)-(r_h^\star,\WW\DD^4g)\big].
\]
Let $s:=\max\{t-4,0\}$. The bound of $\omega_h$ and \eqref{eq:conv:omega:low} with $\varphi=\DD^4g$ give
\[
\big|E_1-d_2h^4(r_h^\star,\WW\DD^4g)\big|\le Ch^{-1}h^{t+1}\|r_h^\star\|_0\|g\|_{t+2}+Ch^{4+s}\|r_h^\star\|_0\|g\|_{s+5}\le Ch^t\|r_h^\star\|_0\|g\|_{t+2},
\]
since $4+s\ge t$ and $s+5\le t+2$ for $t\in[3,5]$. The largest norm is $\|g\|_{t+2}$, for $t\in[0,5]$, and adding the expansions of $E_1$ and $E_2$ gives \ref{item:lemma:conv:rhs:d3}.

\proofstep{Case \ref{d4}.} In the same way, with the form \eqref{eq:formA} for $\VV$,
\[
\ell_h(\psi_h^\star)-(\psi_h^\star,c\,\VV\lambda)=c\{\psi_h^\star,\VV(\lambda_h-\Eh\lambda)\}+c\big[\{\psi_h^\star,\VV\Eh\lambda\}-(\psi_h^\star,\VV\lambda)\big]=:c\,(E_1+E_2).
\]
By \eqref{eq:consA} and \eqref{eq:consAexp}, which have no term in $h^4$,
\[
\big|E_2-h^3(\psi_h^\star,\mathrm P_\VV\lambda)\big|\le Ch^t\|\psi_h^\star\|_{-1}\|\lambda\|_t,\qquad t\in[0,5].
\]
The form \eqref{eq:formA} also has Dirac deltas on both sides. By Proposition \ref{prop:cons:bound},
\[
|\{\psi_h^\star,\VV\eta_h\}|\le Ch^{-1}\|\psi_h^\star\|_{-1}\|\eta_h\|_{-1},\qquad\eta_h\in T_h .
\]
For $t\in[0,3]$, Proposition \ref{prop:conv:proj} at the level $t+1\in[1,4]$ gives
\[
|E_1|\le Ch^{-1}\|\psi_h^\star\|_{-1}\|\lambda_h-\Eh\lambda\|_{-1}\le Ch^t\|\psi_h^\star\|_{-1}\|\lambda\|_{t+1}.
\]
For $t\in[3,5]$ we use the remainder at the level $t+1\in[4,6]$, $\|\mathcal R_h^\lambda\|_{-1}\le Ch^{t+1}\|\lambda\|_{t+1}$, and split
\[
E_1-d_2'h^4(\psi_h^\star,\VV\DD^4\lambda)=\{\psi_h^\star,\VV\mathcal R_h^\lambda\}+d_2'h^4\big[\{\psi_h^\star,\VV\Eh\DD^4\lambda\}-(\psi_h^\star,\VV\DD^4\lambda)\big].
\]
With $s:=\max\{t-4,0\}$, the bound of the form and \eqref{eq:consA} at the level $s$, applied to $\DD^4\lambda$, give
\[
\big|E_1-d_2'h^4(\psi_h^\star,\VV\DD^4\lambda)\big|\le Ch^{-1}h^{t+1}\|\psi_h^\star\|_{-1}\|\lambda\|_{t+1}+Ch^{4+s}\|\psi_h^\star\|_{-1}\|\lambda\|_{s+4}\le Ch^t\|\psi_h^\star\|_{-1}\|\lambda\|_{t+1}.
\]
The largest norm is $\|\lambda\|_{t+1}$, for $t\in[0,5]$, and adding the expansions of $E_1$ and $E_2$ gives \ref{item:lemma:conv:rhs:d4}.

\proofstep{Case \ref{d5}.} The identity part is the quadrature of case \ref{item:conv:rhs:S} of Section \ref{sec:conv:indirect}, applied to $g$ and multiplied by $c_0$:
\[
\big|(\bQh^\star\Delta_h^{1/24}r_h^\star,g)-(r_h^\star,g)-\tfrac{17}{5760}h^4(r_h^\star,\DD^4g)\big|\le Ch^t\|r_h^\star\|_0\|g\|_t,\qquad t\in[1,6].
\]
The other part is the form \eqref{eq:formD} for $\mathrm B_1$, and we split it as in \ref{d1}:
\[
\begin{aligned}
&\{\bQh^\star\Delta_h^{1/24}r_h^\star,\mathrm B_1\bQh\Delta_h^{1/24}g_h\}-(r_h^\star,\mathrm B_1g)\\
&\qquad=\{\bQh^\star\Delta_h^{1/24}r_h^\star,\mathrm B_1\bQh\Delta_h^{1/24}(g_h-\Dh g)\}\\
&\qquad\quad+\big[\{\bQh^\star\Delta_h^{1/24}r_h^\star,\mathrm B_1\bQh\Delta_h^{1/24}\Dh g\}-(r_h^\star,\mathrm B_1g)\big]=:E_1+E_2 .
\end{aligned}
\]
By \eqref{eq:consD}, \eqref{eq:consDexp} and \eqref{eq:consDexp4},
\[
\big|E_2-h^3(r_h^\star,\mathrm P_{\mathrm B_1}g)-\tfrac{17}{5760}h^4\big(r_h^\star,(\DD^4\mathrm B_1+\mathrm B_1\DD^4)g\big)\big|\le Ch^t\|r_h^\star\|_0\|g\|_t,\qquad t\in[0,5].
\]
The form has the quadrature on both sides, so it is uniformly bounded (Proposition \ref{prop:cons:bound}), with no factor $h^{-1}$. For $t\in[0,4]$,
\[
|E_1|\le C\|r_h^\star\|_0\|g_h-\Dh g\|_0\le Ch^t\|r_h^\star\|_0\|g\|_{t+1}.
\]
For $t\in[4,5]$,
\[
\begin{aligned}
E_1-d_2h^4(r_h^\star,\mathrm B_1\DD^4g)&=\{\bQh^\star\Delta_h^{1/24}r_h^\star,\mathrm B_1\bQh\Delta_h^{1/24}\mathcal R_h^g\}\\
&\qquad+d_2h^4\big[\{\bQh^\star\Delta_h^{1/24}r_h^\star,\mathrm B_1\bQh\Delta_h^{1/24}\Dh\DD^4g\}-(r_h^\star,\mathrm B_1\DD^4g)\big],
\end{aligned}
\]
and the bound of the form and \eqref{eq:consD} at the level $t-4\in[0,1]$, applied to $\DD^4g$, give
\[
\big|E_1-d_2h^4(r_h^\star,\mathrm B_1\DD^4g)\big|\le Ch^t\|r_h^\star\|_0\|g\|_{t+1}+Ch^4h^{t-4}\|r_h^\star\|_0\|\DD^4g\|_{t-4}\le Ch^t\|r_h^\star\|_0\|g\|_{t+1}.
\]
The three parts are expanded for $t\in[1,5]$, with the norm $\|g\|_{t+1}$. Adding them, the terms in $h^4$ with $\mathrm B_1\DD^4$ combine into $d_2'\mathrm B_1\DD^4g$, and this gives \ref{item:lemma:conv:rhs:d5}. The restriction $t\ge1$ comes only from the identity part: if $c_0=0$, the expansions of $E_1$ and $E_2$ hold for $t\in[0,5]$.
\end{proof}

\paragraph{Convergence.} The four propositions below are the direct counterparts of Propositions \ref{prop:conv:log}--\ref{prop:conv:2nd:S}, in the cases \ref{d1}--\ref{d5}; a fifth one, Proposition \ref{prop:conv:direct:d6}, combines the second kind equation on $S_h$ with the right-hand side \ref{d1}, for the Robin equation \fm{R1}. The discrete form $a_h$ is that of the corresponding indirect proposition, so that \eqref{hyp:S} and \eqref{hyp:C} hold as there, and \eqref{hyp:R} holds with the parameters of Lemma \ref{lemma:conv:rhs}. The new point is in the coefficients. Now $\beta_j\ne0$, so that $\rho_j=\AA^{-1}(\mathrm P_ju-\beta_j)$ contains the datum, and the order conditions of \eqref{hyp:R} have to be checked. All the constants are bounded by norms of the datum, through the mapping properties
\[
\begin{gathered}
\VV^{-1}\in\PDO(1),\qquad(\WW+\bs\vartheta)^{-1}\in\PDO(-1),\qquad(\tfrac12\II+\mathrm M)^{-1}\in\PDO(0),\\
\VV,\ \mathrm B_1,\ \mathrm M\in\PDO(-1),\qquad\WW\in\PDO(1),\qquad
\mathrm P_\VV,\ \mathrm P_{\mathrm B_1},\ \mathrm P_\mathrm M\in\DO(2),\qquad\mathrm P_\WW\in\DO(4).
\end{gathered}
\]
In the cases with the unknown in $T_h$ we use Corollary \ref{cor:conv:transfer} with the constant $\widetilde R_t$ of \eqref{eq:Nt}, with which it is proved, instead of $R_t$. Case \ref{d5} only occurs together with \ref{d3}, in \fm{BM-D}, and Proposition \ref{prop:conv:direct:d3} covers the sum of the two.

\begin{proposition}[direct method, first kind equation, $T_h$]\label{prop:conv:direct:d1}
Let $\VV$ be as in Proposition \ref{prop:conv:log}, $\mathrm B=c_0\II+\mathrm B_1$ with $c_0\in\C$ and $\mathrm B_1\in\mathcal E(-1)$, $g\in\spC$, $u:=\VV^{-1}\mathrm Bg$ and
\[
u_h=\sumN iu_i\delta_i\in T_h,\qquad \{\psi_h^\star,\VV u_h\}=c_0\{\psi_h,\Delta_h^bg_h\}+\{\psi_h^\star,\mathrm B_1\bQh\Delta_h^{1/24}g_h\}\quad\forall\psi_h^\star\in T_h^\star,
\]
with $g_h$ given by Proposition \ref{prop:conv:proj} (case \ref{d1}). Let
\[
\rho:=\VV^{-1}\big(\mathrm P_\VV u-\mathrm P_{\mathrm B_1}g\big),\qquad \rho_4:=-d_2'\VV^{-1}\mathrm B_1\DD^4g .
\]
Then:
\begin{enumerate}[label=\textup{(\alph*)},ref=\textup{(\alph*)}]
\item\label{item:prop:conv:direct:d1:a} \emph{Density.}
\begin{alignat*}{2}
\|u_h-\Eh u\|_{-1}&\le Ch^t\|g\|_{t+1},&\qquad&t\in[0,3],\\
\|u_h-\Qh u\|_{-1}&\le Ch^t\|g\|_{t+1},&&t\in[1,3].
\end{alignat*}
\item\label{item:prop:conv:direct:d1:b} \emph{Error expansion.}
\begin{alignat*}{2}
\|u_h-\Eh u+h^3\Eh\rho\|_{-1}&\le Ch^t\|g\|_{t+1},&\qquad&t\in[3,4],\\
\|u_h-\Eh u+h^3\Eh\rho+h^4\Eh\rho_4\|_{-1}&\le Ch^t\|g\|_{t+1},&&t\in[4,5].
\end{alignat*}
\item\label{item:prop:conv:direct:d1:c} \emph{Potentials.} For $\xi\in H^t$,
\begin{alignat*}{2}
|(u_h-u,\xi)|&\le Ch^3\|g\|_4\|\xi\|_3,&\qquad&t=3,\\
|(u_h-u+h^3\rho,\xi)|&\le Ch^4\|g\|_5\|\xi\|_4,&&t=4.
\end{alignat*}
\item\label{item:prop:conv:direct:d1:d} \emph{Nodal values.}
\begin{align*}
\max_i|h^{-1}u_i-u(t_i)|&\le Ch^3\|g\|_{11/2},\\
\max_i|h^{-1}u_i-u(t_i)+h^3\rho(t_i)|&\le Ch^{7/2}\|g\|_6 .
\end{align*}
\end{enumerate}
\end{proposition}
\begin{proof}
The scheme is that of Proposition \ref{prop:conv:log} with the right-hand side \ref{d1}. What changes is the coefficient $\rho_4$, which was zero there, and the norms, now of the datum $g$.

\step{hypotheses.} We apply Theorem \ref{th:conv:abstract} with
\[
X_h=T_h,\quad Y_h^\star=T_h^\star,\quad \Pi_h=\Eh,\quad \AA=\VV,\quad \mathrm B=c_0\II+\mathrm B_1,\quad \beta=g.
\]
As in the proof of Proposition \ref{prop:conv:log}, \eqref{hyp:S} holds, and \eqref{hyp:C} holds with
\[
r=0,\qquad m=5,\qquad \mathrm P_3=\mathrm P_\VV,\qquad \mathrm P_4=0 .
\]
By Lemma \ref{lemma:conv:rhs}\ref{item:lemma:conv:rhs:d1}, \eqref{hyp:R} holds with
\[
t_0=0,\qquad r'=1,\qquad \beta_3=\mathrm P_{\mathrm B_1}g,\qquad \beta_4=d_2'\mathrm B_1\DD^4g .
\]
The order conditions of \eqref{hyp:R} require $\AA^{-1}\mathrm P_j'\in\PDO(j+r'-r)=\PDO(j+1)$. They hold, since
\[
\VV^{-1}\mathrm P_{\mathrm B_1}\in\PDO(3),\qquad \VV^{-1}\mathrm B_1\DD^4\in\PDO(4).
\]

\step{coefficients.} By \eqref{eq:rhoj}, with $\mathrm P_4=0$,
\[
\rho_3=\VV^{-1}\big(\mathrm P_\VV u-\mathrm P_{\mathrm B_1}g\big)=\rho,\qquad \rho_4=-\VV^{-1}\beta_4=-d_2'\VV^{-1}\mathrm B_1\DD^4g,
\]
as in the statement. Since $\VV^{-1}\mathrm B\in\PDO(1)$, $\VV^{-1}\mathrm P_\VV,\VV^{-1}\mathrm P_{\mathrm B_1}\in\PDO(3)$ and $\VV^{-1}\mathrm B_1\DD^4\in\PDO(4)$,
\[
\|u\|_s\le C\|g\|_{s+1},\qquad \|\rho\|_s\le C\big(\|u\|_{s+3}+\|g\|_{s+3}\big)\le C\|g\|_{s+4},\qquad \|\rho_4\|_s\le C\|g\|_{s+4}.
\]
The bound of \eqref{eq:abstract:expansion} is therefore
\[
\|u\|_t+\|g\|_{t+1}\le C\|g\|_{t+1}.
\]
With $r=0$ and $r'=1$, the constant \eqref{eq:Nt} is $\widetilde R_t=\|u\|_t+\|g\|_{t+1}+\sum_{3\le j<t}\|\rho_j\|_{\max\{t-j,1\}}$. Hence $\widetilde R_t\le C\|g\|_{t+1}$ for $t\le3$, and
\begin{align*}
\widetilde R_4&\le C\big(\|g\|_5+\|\rho\|_1\big)\le C\|g\|_5,\\
\widetilde R_{9/2}&\le C\big(\|g\|_{11/2}+\|\rho\|_{3/2}+\|\rho_4\|_1\big)\le C\|g\|_{11/2},\\
\widetilde R_5&\le C\big(\|g\|_6+\|\rho\|_2+\|\rho_4\|_1\big)\le C\|g\|_6 .
\end{align*}
The constant $R_{9/2}$ would give $C\|g\|_6$. It is in the first case of \eqref{eq:Rt}, since $\rho_4\ne0$, and it assumes that $\VV^{-1}\mathrm P_4'$ has the maximal order $j+r'-r=5$ allowed by \eqref{hyp:R}, whereas here it has order $4$.

\step{estimates.} We take the items in turn.

Item \ref{item:prop:conv:direct:d1:a}. The first bound is \eqref{eq:abstract:expansion} with $t\in[0,3]$. The second one is the first estimate of Corollary \ref{cor:conv:transfer}\ref{item:cor:conv:transfer:a} with $t\in[1,3]$.

Item \ref{item:prop:conv:direct:d1:b}. It is \eqref{eq:abstract:expansion} with $t\in[3,4]$ and $t\in[4,5]$. At the endpoints $t=3$ and $t=4$ we add $h^3\Eh\rho$ and $h^4\Eh\rho_4$ with \eqref{eq:conv:endpoint}:
\[
h^3\|\Eh\rho\|_{-1}\le Ch^3\|\rho\|_0\le Ch^3\|g\|_4,\qquad h^4\|\Eh\rho_4\|_{-1}\le Ch^4\|\rho_4\|_0\le Ch^4\|g\|_4 .
\]

Item \ref{item:prop:conv:direct:d1:c}. It is the second estimate of Corollary \ref{cor:conv:transfer}\ref{item:cor:conv:transfer:a}, with $t=3$ and $t=4$, and the constants $\widetilde R_3\le C\|g\|_4$ and $\widetilde R_4\le C\|g\|_5$.

Item \ref{item:prop:conv:direct:d1:d}. It is the pair of nodal estimates of Corollary \ref{cor:conv:transfer}\ref{item:cor:conv:transfer:a}, which apply because $m=5$, with the constants $\widetilde R_{9/2}\le C\|g\|_{11/2}$ and $\widetilde R_5\le C\|g\|_6$.
\end{proof}

\begin{proposition}[direct method, hypersingular equation, $S_h$]\label{prop:conv:direct:d2}
Let $\WW$ and $\vartheta$ be as in Proposition \ref{prop:conv:hyp}, $\mathrm B=c_0\II+\mathrm B_1$ with $c_0\in\C$ and $\mathrm B_1\in\mathcal E(-1)$, $\lambda\in\spC$, $u:=(\WW+\bs\vartheta)^{-1}\mathrm B\lambda$ and
\[
u_h\in S_h,\qquad \omega_{\vartheta,h}(r_h^\star,u_h)=c_0\{r_h,\Delta_h^b\lambda_h\}+\{\bQh^\star\Delta_h^{1/24}r_h^\star,\mathrm B_1\lambda_h\}\quad\forall r_h^\star\in S_h^\star,
\]
with $\lambda_h$ given by Proposition \ref{prop:conv:proj} (case \ref{d2}). Let
\[
\rho:=(\WW+\bs\vartheta)^{-1}\big(\mathrm P_\WW u-\mathrm P_{\mathrm B_1}\lambda\big).
\]
Then:
\begin{enumerate}[label=\textup{(\alph*)},ref=\textup{(\alph*)}]
\item\label{item:prop:conv:direct:d2:a} \emph{Density.}
\[
\|u_h-\Dh u\|_0\le Ch^t\|\lambda\|_t,\qquad t\in[1,3].
\]
\item\label{item:prop:conv:direct:d2:b} \emph{Error expansion.}
\[
\|u_h-\Dh u+h^3\Dh\rho\|_0\le Ch^t\|\lambda\|_t,\qquad t\in[3,4].
\]
\item\label{item:prop:conv:direct:d2:c} \emph{Potentials.} For $\xi\in H^t$,
\begin{alignat*}{2}
|(\bQh\Delta_h^{1/24}u_h-u,\xi)|&\le Ch^3\|\lambda\|_3\|\xi\|_3,&\qquad&t=3,\\
|(\bQh\Delta_h^{1/24}u_h-u+h^3\rho,\xi)|&\le Ch^4\|\lambda\|_4\|\xi\|_4,&&t=4.
\end{alignat*}
\item\label{item:prop:conv:direct:d2:d} \emph{Nodal values.}
\begin{align*}
\max_i|(\Delta_h^{1/24}u_h)(t_i)-u(t_i)|&\le Ch^3\|\lambda\|_{7/2},\\
\max_i|(\Delta_h^{1/24}u_h)(t_i)-u(t_i)+h^3\rho(t_i)|&\le Ch^{7/2}\|\lambda\|_4 .
\end{align*}
\end{enumerate}
\end{proposition}
\begin{proof}
The scheme is that of Proposition \ref{prop:conv:hyp}, now with the right-hand side \ref{d2}. As there, the expansion stops at $h^3$, so that only $\beta_3$ enters from Lemma \ref{lemma:conv:rhs}.

\step{hypotheses.} The data of Theorem \ref{th:conv:abstract} are
\[
X_h=S_h,\quad Y_h^\star=S_h^\star,\quad \Pi_h=\Dh,\quad \AA=\WW+\bs\vartheta,\quad \mathrm B=c_0\II+\mathrm B_1,\quad \beta=\lambda.
\]
Hypotheses \eqref{hyp:S} and \eqref{hyp:C} only involve the form $\omega_{\vartheta,h}$, and they were checked in the proof of Proposition \ref{prop:conv:hyp}:
\[
r=1,\qquad m=4,\qquad \mathrm P_3=\mathrm P_\WW .
\]
Lemma \ref{lemma:conv:rhs}\ref{item:lemma:conv:rhs:d2}, restricted to $t\le4$, gives \eqref{hyp:R} with
\[
t_0=1,\qquad r'=0,\qquad \beta_3=\mathrm P_{\mathrm B_1}\lambda .
\]
Its order condition asks for $\AA^{-1}\mathrm P_3'\in\PDO(3+r'-r)=\PDO(2)$, and indeed
\[
(\WW+\bs\vartheta)^{-1}\mathrm P_{\mathrm B_1}\in\PDO(1).
\]

\step{coefficients.} By \eqref{eq:rhoj},
\[
\rho_3=(\WW+\bs\vartheta)^{-1}\big(\mathrm P_\WW u-\mathrm P_{\mathrm B_1}\lambda\big)=\rho .
\]
Since $(\WW+\bs\vartheta)^{-1}\mathrm B\in\PDO(-1)$ and $(\WW+\bs\vartheta)^{-1}\mathrm P_\WW\in\PDO(3)$,
\[
\|u\|_{s+1}\le C\|\lambda\|_s,\qquad \|\rho\|_s\le C\big(\|u\|_{s+3}+\|\lambda\|_{s+1}\big)\le C\|\lambda\|_{s+2}.
\]
The bound of \eqref{eq:abstract:expansion} is $\|u\|_{t+1}+\|\lambda\|_t\le C\|\lambda\|_t$, and so is the constant \eqref{eq:Rt}, which has no exceptional case on $S_h$: $R_t\le C\|\lambda\|_t$.

\step{estimates.} Items \ref{item:prop:conv:direct:d2:a} and \ref{item:prop:conv:direct:d2:b} are \eqref{eq:abstract:expansion} with $t\in[1,3]$ and $t\in[3,4]$, with the endpoint term added by \eqref{eq:conv:endpoint}. Item \ref{item:prop:conv:direct:d2:c} is the first estimate of Corollary \ref{cor:conv:transfer}\ref{item:cor:conv:transfer:b} with $t=3$ and $t=4$, and item \ref{item:prop:conv:direct:d2:d} is its pair of nodal estimates for $m\ge4$. The constants that enter are
\[
h^3\|\Dh\rho\|_0\le Ch^3\|\rho\|_1\le Ch^3\|\lambda\|_3,\qquad
R_3\le C\|\lambda\|_3,\quad R_{7/2}\le C\|\lambda\|_{7/2},\quad R_4\le C\|\lambda\|_4 .
\]
\end{proof}

\begin{proposition}[direct method, second kind equation, $T_h$]\label{prop:conv:direct:d3}
Let $\AA=\frac12\II+\mathrm M$ be as in Proposition \ref{prop:conv:2nd:T}, $\WW=-\DD\VV_p\DD+\VV_r$ with $\VV_p,\VV_r\in\mathcal E(-1)$, $\mathrm B_1\in\mathcal E(-1)$, $c,c_0\in\C$, $g\in\spC$,
\[
\mathrm B:=c\,\WW+c_0\II+\mathrm B_1,\qquad u:=\AA^{-1}\mathrm Bg,
\]
and
\[
\begin{gathered}
u_h=\sumN iu_i\delta_i\in T_h,\qquad \tfrac12\{r_h,\Delta_h^bu_h\}+\{\bQh^\star\Delta_h^{1/24}r_h^\star,\mathrm Mu_h\}=\ell_h(r_h^\star)\quad\forall r_h^\star=\Delta_h^\star r_h\in S_h^\star,\\
\ell_h(r_h^\star)=c\,\omega_h(r_h^\star,g_h)+c_0(\bQh^\star\Delta_h^{1/24}r_h^\star,g)+\{\bQh^\star\Delta_h^{1/24}r_h^\star,\mathrm B_1\bQh\Delta_h^{1/24}g_h\},
\end{gathered}
\]
with $g_h$ given by Proposition \ref{prop:conv:proj}: the right-hand side is the sum of the cases \ref{d3} and \ref{d5}, and it reduces to \ref{d3} when $c_0=0$ and $\mathrm B_1=0$. Let
\[
\begin{aligned}
\rho&:=\AA^{-1}\big(\mathrm P_\mathrm M u-c\,\mathrm P_\WW g-\mathrm P_{\mathrm B_1}g\big),\\
\rho_4&:=\AA^{-1}\Big(\big(\tfrac{17}{5760}\DD^4\mathrm M-\tfrac12d_2\DD^4\big)u-c\big(d_2\WW\DD^4+\tfrac{17}{5760}(\DD^4\VV_r+\VV_r\DD^4)\big)g\\
&\qquad\qquad-\big(\tfrac{17}{5760}c_0\DD^4+d_2'\mathrm B_1\DD^4+\tfrac{17}{5760}\DD^4\mathrm B_1\big)g\Big).
\end{aligned}
\]
Then:
\begin{enumerate}[label=\textup{(\alph*)},ref=\textup{(\alph*)}]
\item\label{item:prop:conv:direct:d3:a} \emph{Density.}
\begin{alignat*}{2}
\|u_h-\Eh u\|_{-1}&\le Ch^t\|g\|_{t+2},&\qquad&t\in[1,3]\ \ (t\in[0,3]\text{ if }c_0=0),\\
\|u_h-\Qh u\|_{-1}&\le Ch^t\|g\|_{t+2},&&t\in[1,3].
\end{alignat*}
\item\label{item:prop:conv:direct:d3:b} \emph{Error expansion.}
\begin{alignat*}{2}
\|u_h-\Eh u+h^3\Eh\rho\|_{-1}&\le Ch^t\|g\|_{t+2},&\qquad&t\in[3,4],\\
\|u_h-\Eh u+h^3\Eh\rho+h^4\Eh\rho_4\|_{-1}&\le Ch^t\|g\|_{t+2},&&t\in[4,5].
\end{alignat*}
\item\label{item:prop:conv:direct:d3:c} \emph{Potentials.} For $\xi\in H^t$,
\begin{alignat*}{2}
|(u_h-u,\xi)|&\le Ch^3\|g\|_5\|\xi\|_3,&\qquad&t=3,\\
|(u_h-u+h^3\rho,\xi)|&\le Ch^4\|g\|_6\|\xi\|_4,&&t=4.
\end{alignat*}
\item\label{item:prop:conv:direct:d3:d} \emph{Nodal values.}
\begin{align*}
\max_i|h^{-1}u_i-u(t_i)|&\le Ch^3\|g\|_{13/2},\\
\max_i|h^{-1}u_i-u(t_i)+h^3\rho(t_i)|&\le Ch^{7/2}\|g\|_7 .
\end{align*}
\end{enumerate}
\end{proposition}
\begin{proof}
The scheme is that of Proposition \ref{prop:conv:2nd:T}, with the right-hand side \ref{d3} of a hypersingular operator, to which we add a right-hand side of type \ref{d5} because the two occur together in the combined formulation \fm{BM-D}. In Proposition \ref{prop:conv:2nd:T} the quadrature term of the right-hand side cancelled that of the form, and $\rho_4$ was a multiple of $\AA^{-1}\DD^4\eta$. Here there is no such cancellation, and $\rho_4$ is the full expression of the statement. The factor $h^{-1}$ in the bound of $\omega_h$ costs one more derivative of the datum, $r'=2$.

\step{hypotheses.} We apply Theorem \ref{th:conv:abstract} with
\[
X_h=T_h,\quad Y_h^\star=S_h^\star,\quad \Pi_h=\Eh,\quad \AA=\tfrac12\II+\mathrm M,\quad \mathrm B=c\,\WW+c_0\II+\mathrm B_1,\quad \beta=g.
\]
As in the proof of Proposition \ref{prop:conv:2nd:T}, \eqref{hyp:S} holds, and \eqref{hyp:C} holds with
\[
r=0,\qquad m=5,\qquad \mathrm P_3=\mathrm P_\mathrm M,\qquad \mathrm P_4=\tfrac{17}{5760}\DD^4\mathrm M-\tfrac12d_2\DD^4 .
\]
By Lemma \ref{lemma:conv:rhs}\ref{item:lemma:conv:rhs:d3} and \ref{item:lemma:conv:rhs:d5} and the additivity of \eqref{hyp:R} (p.~\pageref{lemma:conv:rhs}), \eqref{hyp:R} holds with
\[
\begin{gathered}
t_0=1\ \ (t_0=0\text{ if }c_0=0),\qquad r'=\max\{2,1\}=2,\qquad \beta_3=c\,\mathrm P_\WW g+\mathrm P_{\mathrm B_1}g,\\
\beta_4=c\big(d_2\WW\DD^4+\tfrac{17}{5760}(\DD^4\VV_r+\VV_r\DD^4)\big)g+\big(\tfrac{17}{5760}c_0\DD^4+d_2'\mathrm B_1\DD^4+\tfrac{17}{5760}\DD^4\mathrm B_1\big)g .
\end{gathered}
\]
The operator $\mathrm P_4'$ of $\beta_4$ has order $5$, since $\WW\DD^4\in\PDO(5)$, $\VV_r,\mathrm B_1\in\PDO(-1)$ and the other terms have order at most $4$. The order conditions of \eqref{hyp:R} require $\AA^{-1}\mathrm P_j'\in\PDO(j+r'-r)=\PDO(j+2)$. They hold, since
\[
\AA^{-1}\mathrm P_\WW\in\PDO(4),\qquad \AA^{-1}\mathrm P_{\mathrm B_1}\in\PDO(2),\qquad \AA^{-1}\mathrm P_4'\in\PDO(5).
\]

\step{coefficients.} By \eqref{eq:rhoj}, $\rho_3=\AA^{-1}(\mathrm P_\mathrm Mu-\beta_3)=\rho$ and $\rho_4=\AA^{-1}(\mathrm P_4u-\beta_4)$ are those of the statement. Since $\AA^{-1}\mathrm B\in\PDO(1)$, $\AA^{-1}\mathrm P_\mathrm M\in\PDO(2)$, $\AA^{-1}\mathrm P_4\in\PDO(4)$, and $\beta_3$, $\beta_4$ are operators of orders $4$ and $5$ applied to $g$,
\begin{align*}
\|u\|_s&\le C\|g\|_{s+1},\\
\|\rho\|_s&\le C\big(\|u\|_{s+2}+\|g\|_{s+4}\big)\le C\|g\|_{s+4},\\
\|\rho_4\|_s&\le C\big(\|u\|_{s+4}+\|g\|_{s+5}\big)\le C\|g\|_{s+5}.
\end{align*}
The bound of \eqref{eq:abstract:expansion} is therefore
\[
\|u\|_t+\|g\|_{t+2}\le C\|g\|_{t+2}.
\]
With $r=0$ and $r'=2$, the constant \eqref{eq:Nt} is $\widetilde R_t=\|u\|_t+\|g\|_{t+2}+\sum_{3\le j<t}\|\rho_j\|_{\max\{t-j,1\}}$. Hence $\widetilde R_t\le C\|g\|_{t+2}$ for $t\le3$, and
\begin{align*}
\widetilde R_4&\le C\big(\|g\|_6+\|\rho\|_1\big)\le C\|g\|_6,\\
\widetilde R_{9/2}&\le C\big(\|g\|_{13/2}+\|\rho\|_{3/2}+\|\rho_4\|_1\big)\le C\|g\|_{13/2},\\
\widetilde R_5&\le C\big(\|g\|_7+\|\rho\|_2+\|\rho_4\|_1\big)\le C\|g\|_7 .
\end{align*}
As in Proposition \ref{prop:conv:direct:d1}, this is half a derivative better than $R_{9/2}\le C\|g\|_7$, because $\AA^{-1}\mathrm P_4'$ has order $5$, below the maximal order $6$.

\step{estimates.} The four items are read off \eqref{eq:abstract:expansion} and Corollary \ref{cor:conv:transfer}\ref{item:cor:conv:transfer:a} exactly as in Proposition \ref{prop:conv:direct:d1}, with the same values of $t$, except that the first estimate of \ref{item:prop:conv:direct:d3:a} starts at $t_0$. Only the constants change. The endpoint terms of \ref{item:prop:conv:direct:d3:b} are bounded by
\[
h^3\|\Eh\rho\|_{-1}\le Ch^3\|\rho\|_0\le Ch^3\|g\|_4,\qquad h^4\|\Eh\rho_4\|_{-1}\le Ch^4\|\rho_4\|_0\le Ch^4\|g\|_5,
\]
the potentials of \ref{item:prop:conv:direct:d3:c} use $\widetilde R_3\le C\|g\|_5$ and $\widetilde R_4\le C\|g\|_6$, and the nodal values of \ref{item:prop:conv:direct:d3:d} use $\widetilde R_{9/2}\le C\|g\|_{13/2}$ and $\widetilde R_5\le C\|g\|_7$.
\end{proof}

\begin{remark}[a variable coefficient on the datum]\label{rem:conv:d5:var}
In case \ref{d5}, and in Proposition \ref{prop:conv:direct:d3}, the Dirichlet-type identity $(c_0'\II+\mathrm B_1')g$, with $c_0'\in\C$ and $\mathrm B_1'\in\mathcal E(-1)$, may carry a variable coefficient $\vartheta\in\Dcal$, that is, $c_0=c_0'\vartheta$ and $\mathrm B_1=\bs\vartheta\mathrm B_1'$. This is the case of the classical \fm{BM-D}, Section \ref{sec:helmholtz}, with $\vartheta=(\imath\alpha)^{-1}$, $c_0'=-\frac12$ and $\mathrm B_1'=\KK$. By rule (iv) of Section \ref{sec:method:eqs}, the whole identity is tested with the element $\psi_{\vartheta,h}^\star$ of Lemma \ref{lemma:quadstar:mu}, and the right-hand side of case \ref{d5} becomes
\[
\ell_h(r_h^\star)=c_0'(\psi_{\vartheta,h}^\star,g)+\{\psi_{\vartheta,h}^\star,\mathrm B_1'\bQh\Delta_h^{1/24}g_h\},
\]
the pairing \eqref{eq:quadstar:mu} and the form \eqref{eq:formD:mu}. The proof of Lemma \ref{lemma:conv:rhs} goes through with Lemma \ref{lemma:quadstar:mu}\ref{item:lemma:quadstar:mu:b} for the identity part, in place of case \ref{item:conv:rhs:S}, and with Corollary \ref{cor:cons:log:mu} for the operator part, in place of \eqref{eq:consD}, \eqref{eq:consDexp} and \eqref{eq:consDexp4}. The parameters $t_0=1$ and $r'=1$ do not change, and the coefficients become
\[
\beta_3=\vartheta\,\mathrm P_{\mathrm B_1'}g,\qquad
\beta_4=\big(c_0'\mathrm P_\vartheta'+d_2'\,\vartheta\,\mathrm B_1'\DD^4+\mathrm P_\vartheta'\mathrm B_1'\big)g,
\]
with $\mathrm P_\vartheta'$ the differential operator of Lemma \ref{lemma:quadstar:mu}. For a constant $\vartheta$, $\mathrm P_\vartheta'=\frac{17}{5760}\vartheta\DD^4$ and these are the coefficients of \ref{item:lemma:conv:rhs:d5}. Proposition \ref{prop:conv:direct:d3} then holds with $\beta_3$ in place of $\mathrm P_{\mathrm B_1}g$ in $\rho$ and $\beta_4$ in place of the last line of $\rho_4$. Nothing else changes: $\mathrm P_\vartheta'\mathrm B_1'\in\PDO(3)$ as $\DD^4\mathrm B_1$, and $\mathrm M$ and $\mathrm B_1'$ belong to $\mathcal E(-1)$ whatever smooth coefficients they contain. Rule (iii), the coefficient applied to the datum before sampling, would give a different discretization, with $\frac{17}{5760}\DD^4(c_0g)$ in $\beta_4$; it is not the one of Table \ref{tab:varsystems}.
\end{remark}

\begin{proposition}[direct method, second kind equation, $S_h$]\label{prop:conv:direct:d4}
Let $\AA=\frac12\II+\mathrm M$ be as in Proposition \ref{prop:conv:2nd:T}, $\VV\in\mathcal E(-1)$, $c\in\C$, $\lambda\in\spC$, $u:=c\,\AA^{-1}\VV\lambda$ and
\[
u_h\in S_h,\qquad \tfrac12\{\psi_h,\Delta_h^bu_h\}+\{\psi_h^\star,\mathrm M\bQh\Delta_h^{1/24}u_h\}=c\{\psi_h^\star,\VV\lambda_h\}\quad\forall\psi_h^\star=\Delta_h^\star\psi_h\in T_h^\star,
\]
with $\lambda_h$ given by Proposition \ref{prop:conv:proj} (case \ref{d4}). Let
\[
\rho:=\AA^{-1}\big(\mathrm P_\mathrm Mu-c\,\mathrm P_\VV\lambda\big),\qquad
\rho_4:=\AA^{-1}\Big(\big(\tfrac{17}{5760}\mathrm M\DD^4-\tfrac12d_2\DD^4\big)u-c\,d_2'\VV\DD^4\lambda\Big).
\]
Then:
\begin{enumerate}[label=\textup{(\alph*)},ref=\textup{(\alph*)}]
\item\label{item:prop:conv:direct:d4:a} \emph{Density.}
\[
\|u_h-\Dh u\|_0\le Ch^t\|\lambda\|_{t+1},\qquad t\in[0,3].
\]
\item\label{item:prop:conv:direct:d4:b} \emph{Error expansion.}
\begin{alignat*}{2}
\|u_h-\Dh u+h^3\Dh\rho\|_0&\le Ch^t\|\lambda\|_{t+1},&\qquad&t\in[3,4],\\
\|u_h-\Dh u+h^3\Dh\rho+h^4\Dh\rho_4\|_0&\le Ch^t\|\lambda\|_{t+1},&&t\in[4,5].
\end{alignat*}
\item\label{item:prop:conv:direct:d4:c} \emph{Potentials.} For $\xi\in H^t$,
\begin{alignat*}{2}
|(\bQh\Delta_h^{1/24}u_h-u,\xi)|&\le Ch^3\|\lambda\|_4\|\xi\|_3,&\qquad&t=3,\\
|(\bQh\Delta_h^{1/24}u_h-u+h^3\rho,\xi)|&\le Ch^4\|\lambda\|_5\|\xi\|_4,&&t=4.
\end{alignat*}
\item\label{item:prop:conv:direct:d4:d} \emph{Nodal values.}
\begin{align*}
\max_i|(\Delta_h^{1/24}u_h)(t_i)-u(t_i)|&\le Ch^3\|\lambda\|_{9/2},\\
\max_i\big|(\Delta_h^{1/24}u_h)(t_i)-u(t_i)+h^3\rho(t_i)-d_2'h^4\big(\AA^{-1}(\tfrac12\DD^4u+c\,\VV\DD^4\lambda)\big)(t_i)\big|&\le Ch^{9/2}\|\lambda\|_6 .
\end{align*}
\end{enumerate}
\end{proposition}
\begin{proof}
The scheme is that of Proposition \ref{prop:conv:2nd:S}, with the right-hand side \ref{d4} of a logarithmic operator. The coefficient $\rho_4$ now contains the term $\beta_4$ of the datum, which also enters the term in $h^4$ of the nodal values.

\step{hypotheses.} Now
\[
X_h=S_h,\quad Y_h^\star=T_h^\star,\quad \Pi_h=\Dh,\quad \AA=\tfrac12\II+\mathrm M,\quad \mathrm B=c\,\VV,\quad \beta=\lambda,
\]
and \eqref{hyp:S} and \eqref{hyp:C} are those of the proof of Proposition \ref{prop:conv:2nd:S}:
\[
r=1,\qquad m=5,\qquad \mathrm P_3=\mathrm P_\mathrm M,\qquad \mathrm P_4=\tfrac{17}{5760}\mathrm M\DD^4-\tfrac12d_2\DD^4 .
\]
Lemma \ref{lemma:conv:rhs}\ref{item:lemma:conv:rhs:d4} gives \eqref{hyp:R} with
\[
t_0=0,\qquad r'=1,\qquad \beta_3=c\,\mathrm P_\VV\lambda,\qquad \beta_4=c\,d_2'\VV\DD^4\lambda ,
\]
and its order conditions, $\AA^{-1}\mathrm P_j'\in\PDO(j+r'-r)=\PDO(j)$, hold because
\[
\AA^{-1}\mathrm P_\VV\in\PDO(2),\qquad \AA^{-1}\VV\DD^4\in\PDO(3).
\]

\step{coefficients.} By \eqref{eq:rhoj}, $\rho_3=\AA^{-1}(\mathrm P_\mathrm Mu-\beta_3)=\rho$ and $\rho_4=\AA^{-1}(\mathrm P_4u-\beta_4)$ are those of the statement. Since $\AA^{-1}\VV\in\PDO(-1)$, $\AA^{-1}\mathrm P_\mathrm M\in\PDO(2)$ and $\AA^{-1}\mathrm P_4\in\PDO(4)$,
\begin{align*}
\|u\|_{s+1}&\le C\|\lambda\|_s,\\
\|\rho\|_s&\le C\big(\|u\|_{s+2}+\|\lambda\|_{s+2}\big)\le C\|\lambda\|_{s+2},\\
\|\rho_4\|_s&\le C\big(\|u\|_{s+4}+\|\lambda\|_{s+3}\big)\le C\|\lambda\|_{s+3}.
\end{align*}
The bound of \eqref{eq:abstract:expansion} is $\|u\|_{t+1}+\|\lambda\|_{t+1}\le C\|\lambda\|_{t+1}$, and, on $S_h$, so is the constant \eqref{eq:Rt}: $R_t\le C\|\lambda\|_{t+1}$.

\step{estimates.} Items \ref{item:prop:conv:direct:d4:a}--\ref{item:prop:conv:direct:d4:c} are read off as in Proposition \ref{prop:conv:2nd:S}: \eqref{eq:abstract:expansion} with $t\in[0,3]$, $t\in[3,4]$ and $t\in[4,5]$, and the first estimate of Corollary \ref{cor:conv:transfer}\ref{item:cor:conv:transfer:b} with $t=3$ and $t=4$. The constants are
\[
h^3\|\Dh\rho\|_0\le Ch^3\|\lambda\|_3,\quad h^4\|\Dh\rho_4\|_0\le Ch^4\|\lambda\|_4,\qquad R_3\le C\|\lambda\|_4,\quad R_4\le C\|\lambda\|_5 .
\]
For item \ref{item:prop:conv:direct:d4:d} we use the first and the third nodal estimates of that corollary, with $R_{7/2}\le C\|\lambda\|_{9/2}$ and $R_5\le C\|\lambda\|_6$. The terms in $h^4$ of the third one combine as in Proposition \ref{prop:conv:2nd:S}, since $\AA^{-1}(\frac12\II+\mathrm M)=\II$:
\[
\begin{aligned}
h^4\rho_4-\tfrac{17}{5760}h^4\DD^4u
&=h^4\AA^{-1}\Big(\tfrac{17}{5760}\mathrm M\DD^4u-\tfrac12d_2\DD^4u-c\,d_2'\VV\DD^4\lambda-\tfrac{17}{5760}\big(\tfrac12\II+\mathrm M\big)\DD^4u\Big)\\
&=-d_2'h^4\AA^{-1}\big(\tfrac12\DD^4u+c\,\VV\DD^4\lambda\big).
\end{aligned}
\]
\end{proof}
\begin{proposition}[direct method, second kind equation, $S_h$, Dirichlet-type datum]\label{prop:conv:direct:d6}
Let $\AA=\frac12\II+\mathrm M$ be as in Proposition \ref{prop:conv:2nd:T}, $\mathrm B_1\in\mathcal E(-1)$, $c_0\in\C$, $g\in\spC$, $\mathrm B:=c_0\II+\mathrm B_1$, $u:=\AA^{-1}\mathrm Bg$ and
\[
\begin{gathered}
u_h\in S_h,\qquad \tfrac12\{\psi_h,\Delta_h^bu_h\}+\{\psi_h^\star,\mathrm M\bQh\Delta_h^{1/24}u_h\}=c_0\{\psi_h,\Delta_h^bg_h\}+\{\psi_h^\star,\mathrm B_1\bQh\Delta_h^{1/24}g_h\}\\
\forall\psi_h^\star=\Delta_h^\star\psi_h\in T_h^\star,
\end{gathered}
\]
with $g_h$ given by Proposition \ref{prop:conv:proj}: the right-hand side is that of case \ref{d1}. Let
\[
\rho:=\AA^{-1}\big(\mathrm P_\mathrm Mu-\mathrm P_{\mathrm B_1}g\big),\qquad
\rho_4:=\AA^{-1}\Big(\big(\tfrac{17}{5760}\mathrm M\DD^4-\tfrac12d_2\DD^4\big)u-d_2'\mathrm B_1\DD^4g\Big).
\]
Then:
\begin{enumerate}[label=\textup{(\alph*)},ref=\textup{(\alph*)}]
\item\label{item:prop:conv:direct:d6:a} \emph{Density.}
\[
\|u_h-\Dh u\|_0\le Ch^t\|g\|_{t+1},\qquad t\in[0,3].
\]
\item\label{item:prop:conv:direct:d6:b} \emph{Error expansion.}
\begin{alignat*}{2}
\|u_h-\Dh u+h^3\Dh\rho\|_0&\le Ch^t\|g\|_{t+1},&\qquad&t\in[3,4],\\
\|u_h-\Dh u+h^3\Dh\rho+h^4\Dh\rho_4\|_0&\le Ch^t\|g\|_{t+1},&&t\in[4,5].
\end{alignat*}
\item\label{item:prop:conv:direct:d6:c} \emph{Potentials.} For $\xi\in H^t$,
\begin{alignat*}{2}
|(\bQh\Delta_h^{1/24}u_h-u,\xi)|&\le Ch^3\|g\|_4\|\xi\|_3,&\qquad&t=3,\\
|(\bQh\Delta_h^{1/24}u_h-u+h^3\rho,\xi)|&\le Ch^4\|g\|_5\|\xi\|_4,&&t=4.
\end{alignat*}
\item\label{item:prop:conv:direct:d6:d} \emph{Nodal values.}
\begin{align*}
\max_i|(\Delta_h^{1/24}u_h)(t_i)-u(t_i)|&\le Ch^3\|g\|_{9/2},\\
\max_i\big|(\Delta_h^{1/24}u_h)(t_i)-u(t_i)+h^3\rho(t_i)-d_2'h^4\big(\AA^{-1}(\tfrac12\DD^4u+\mathrm B_1\DD^4g)\big)(t_i)\big|&\le Ch^{9/2}\|g\|_6 .
\end{align*}
\end{enumerate}
\end{proposition}
\begin{proof}
The scheme is that of Proposition \ref{prop:conv:direct:d4}, with the right-hand side of case \ref{d1} in place of that of case \ref{d4}. Only the parameters of \eqref{hyp:R} and the bounds of the constants change.

\step{hypotheses.} Now
\[
X_h=S_h,\quad Y_h^\star=T_h^\star,\quad \Pi_h=\Dh,\quad \AA=\tfrac12\II+\mathrm M,\quad \mathrm B=c_0\II+\mathrm B_1,\quad \beta=g,
\]
and \eqref{hyp:S} and \eqref{hyp:C} are those of the proof of Proposition \ref{prop:conv:2nd:S}:
\[
r=1,\qquad m=5,\qquad \mathrm P_3=\mathrm P_\mathrm M,\qquad \mathrm P_4=\tfrac{17}{5760}\mathrm M\DD^4-\tfrac12d_2\DD^4 .
\]
The right-hand side is the functional $\ell_h$ of case \ref{d1}, on the same test space $T_h^\star$; Lemma \ref{lemma:conv:rhs} does not involve the operator $\AA$, so \ref{item:lemma:conv:rhs:d1} gives \eqref{hyp:R} with
\[
t_0=0,\qquad r'=1,\qquad \beta_3=\mathrm P_{\mathrm B_1}g,\qquad \beta_4=d_2'\mathrm B_1\DD^4g ,
\]
and its order conditions, $\AA^{-1}\mathrm P_j'\in\PDO(j+r'-r)=\PDO(j)$, hold because
\[
\AA^{-1}\mathrm P_{\mathrm B_1}\in\PDO(2),\qquad \AA^{-1}\mathrm B_1\DD^4\in\PDO(3).
\]

\step{coefficients.} By \eqref{eq:rhoj}, $\rho_3=\AA^{-1}(\mathrm P_\mathrm Mu-\beta_3)=\rho$ and $\rho_4=\AA^{-1}(\mathrm P_4u-\beta_4)$ are those of the statement. Since $\AA^{-1}\mathrm B\in\PDO(0)$, $\AA^{-1}\mathrm P_\mathrm M\in\PDO(2)$, $\AA^{-1}\mathrm P_{\mathrm B_1}\in\PDO(2)$, $\AA^{-1}\mathrm P_4\in\PDO(4)$ and $\AA^{-1}\mathrm B_1\DD^4\in\PDO(3)$,
\begin{align*}
\|u\|_{s}&\le C\|g\|_s,\\
\|\rho\|_s&\le C\big(\|u\|_{s+2}+\|g\|_{s+2}\big)\le C\|g\|_{s+2},\\
\|\rho_4\|_s&\le C\big(\|u\|_{s+4}+\|g\|_{s+3}\big)\le C\|g\|_{s+4}.
\end{align*}
The bound of \eqref{eq:abstract:expansion} is $\|u\|_{t+1}+\|g\|_{t+1}\le C\|g\|_{t+1}$, and, on $S_h$, so is the constant \eqref{eq:Rt}: $R_t\le C\|g\|_{t+1}$.

\step{estimates.} Items \ref{item:prop:conv:direct:d6:a}--\ref{item:prop:conv:direct:d6:c} are read off as in Proposition \ref{prop:conv:2nd:S}: \eqref{eq:abstract:expansion} with $t\in[0,3]$, $t\in[3,4]$ and $t\in[4,5]$, and the first estimate of Corollary \ref{cor:conv:transfer}\ref{item:cor:conv:transfer:b} with $t=3$ and $t=4$. The constants are
\[
h^3\|\Dh\rho\|_0\le Ch^3\|g\|_3,\quad h^4\|\Dh\rho_4\|_0\le Ch^4\|g\|_5,\qquad R_3\le C\|g\|_4,\quad R_4\le C\|g\|_5 .
\]
For item \ref{item:prop:conv:direct:d6:d} we use the first and the third nodal estimates of that corollary, with $R_{7/2}\le C\|g\|_{9/2}$ and $R_5\le C\|g\|_6$. The terms in $h^4$ of the third one combine as in Proposition \ref{prop:conv:direct:d4}, since $\AA^{-1}(\frac12\II+\mathrm M)=\II$ and $\frac{17}{5760}+d_2=d_2'$:
\[
\begin{aligned}
h^4\rho_4-\tfrac{17}{5760}h^4\DD^4u
&=h^4\AA^{-1}\Big(\tfrac{17}{5760}\mathrm M\DD^4u-\tfrac12d_2\DD^4u-d_2'\mathrm B_1\DD^4g-\tfrac{17}{5760}\big(\tfrac12\II+\mathrm M\big)\DD^4u\Big)\\
&=-d_2'h^4\AA^{-1}\big(\tfrac12\DD^4u+\mathrm B_1\DD^4g\big).
\end{aligned}
\]
\end{proof}

\begin{remark}[potentials at points away from $\Gamma$]\label{rem:conv:potentials}
For $\bs z\notin\Gamma$ let $\xi_{\bs z}$ and $\zeta_{\bs z}$ be the kernels of the potentials \eqref{eq:pot},
\[
\xi_{\bs z}:=\Phi_k(\bs z-\mathbf x(\cdot)),\qquad \zeta_{\bs z}:=\nabla_{\bs y}\Phi_k(\bs z-\bs y)\big|_{\bs y=\mathbf x(\cdot)}\cdot\bs n(\cdot) .
\]
With the bilinear pairing \eqref{eq:bilinear}, the discrete and the exact single layer potentials are
\[
\SL_h(\bs z)\bs\eta_h=\langle\xi_{\bs z},\eta_h\rangle,\qquad (\SL\eta)(\bs z)=\langle\xi_{\bs z},\eta\rangle,
\]
and the discrete and the exact double layer potentials are
\[
\DL_h(\bs z)\bs f_h=\langle\zeta_{\bs z},\bQh\Delta_h^{1/24}f_h\rangle,\qquad (\DL f)(\bs z)=\langle\zeta_{\bs z},f\rangle;
\]
this is where the factor $\Qm\bs f_h$ in $\DL_h$ comes from. The norms $\|\xi_{\bs z}\|_t$ and $\|\zeta_{\bs z}\|_t$ are bounded uniformly for $\bs z$ in compact subsets of $\R^2\setminus\Gamma$.

Let $u_h$ be the discrete unknown of one of Propositions \ref{prop:conv:log}--\ref{prop:conv:2nd:S} or \ref{prop:conv:direct:d1}--\ref{prop:conv:direct:d6}, $u$ the exact one and $\rho$ the coefficient of $h^3$ in that proposition. Since $\langle\xi_{\bs z},\cdot\rangle=(\overline{\xi_{\bs z}},\cdot)$, item (c) of the proposition with $t=4$ and $\xi=\overline{\xi_{\bs z}}$ gives
\[
\langle\xi_{\bs z},u_h\rangle=\langle\xi_{\bs z},u\rangle-h^3\langle\xi_{\bs z},\rho\rangle+\mathcal O(h^4)
\]
for an unknown in $T_h$, and, with $\xi=\overline{\zeta_{\bs z}}$,
\[
\langle\zeta_{\bs z},\bQh\Delta_h^{1/24}u_h\rangle=\langle\zeta_{\bs z},u\rangle-h^3\langle\zeta_{\bs z},\rho\rangle+\mathcal O(h^4)
\]
for an unknown in $S_h$, uniformly for $\bs z$ in compact subsets of $\R^2\setminus\Gamma$. The leading term of the error is thus itself a layer potential, with density $\rho$.

In the direct formulations the potential contains also the projected datum $g_h$ or $\lambda_h$ of Proposition \ref{prop:conv:proj}. For $\lambda_h$, Proposition \ref{prop:conv:proj} with $t=4$ and Lemma \ref{lemma:conv:transfer}\ref{item:lemma:conv:transfer:b} give, for $\xi\in H^4$,
\[
|(\lambda_h-\lambda,\xi)|\le\|\lambda_h-\Qh\lambda\|_{-1}\|\xi\|_1+|(\Qh\lambda-\lambda,\xi)|\le Ch^4\|\lambda\|_4\|\xi\|_4 .
\]
For $g_h$ we use the splitting of the proof of Corollary \ref{cor:conv:transfer}\ref{item:cor:conv:transfer:b}, with $g_h$ in place of $u_h$ and $g$ in place of $w_t$,
\[
(\bQh\Delta_h^{1/24}g_h-g,\xi)=(\bQh\Delta_h^{1/24}g_h-g_h,\xi)+(g_h-\Dh g,\xi)+(\Dh g-g,\xi).
\]
Lemma \ref{lemma:quad}\ref{item:lemma:quad:c} with $t=4$, Proposition \ref{prop:conv:proj} with $t=4$, and Lemma \ref{lemma:conv:transfer}\ref{item:lemma:conv:transfer:c} with $s=3$ bound the three terms, and $\|g_h\|_0\le\|g_h-\Dh g\|_0+\|\Dh g\|_0\le C\|g\|_1$:
\[
|(\bQh\Delta_h^{1/24}g_h-g,\xi)|\le Ch^4\|g_h\|_0\|\xi\|_4+\|g_h-\Dh g\|_0\|\xi\|_0+Ch^4\|g\|_1\|\xi\|_3\le Ch^4\|g\|_5\|\xi\|_4 .
\]
With $\xi=\overline{\zeta_{\bs z}}$ and $\xi=\overline{\xi_{\bs z}}$,
\[
\langle\zeta_{\bs z},\bQh\Delta_h^{1/24}g_h\rangle=\langle\zeta_{\bs z},g\rangle+\mathcal O(h^4),\qquad
\langle\xi_{\bs z},\lambda_h\rangle=\langle\xi_{\bs z},\lambda\rangle+\mathcal O(h^4),
\]
uniformly on compact sets away from $\Gamma$. The datum therefore does not contribute to the term in $h^3$.
\end{remark}
\section{The Helmholtz formulations}\label{sec:helmholtz}

Every deltaBEM system of Tables \ref{tab:systems}--\ref{tab:varsystems} discretizes one of the generic schemes of Section \ref{sec:conv}, with the operators of the parametrized Helmholtz equations. Tables \ref{tab:helm} and \ref{tab:helm:comb} list the correspondence. The structural hypotheses of the schemes (operators of logarithmic type, elliptic operators, hypersingular operators of the form $-\DD\VV_p\DD+\VV_r$) hold by Proposition \ref{prop:classes}. The injectivity hypotheses are the solvability conditions of Theorem \ref{prop:solvability}, transferred to the parametrized operators by \eqref{eq:HsGamma}. For the equations of Table \ref{tab:bie} they exclude a discrete set of wave numbers; for the combined equations of Table \ref{tab:combined} they hold for every $k$, with $\mathrm{Im}\,\mu_\Gamma\ge0$ for \fm{BM-R}.

\begin{table}[ht]
\centering\small
\renewcommand{\arraystretch}{1.25}
\resizebox{\textwidth}{!}{%
\begin{tabular}{@{}llll@{}}
\toprule
system & unknown & equation & scheme\\
\midrule
\fm{iD1} & $\eta\in T_h$ & $\VV\eta=g$ & Prop.~\ref{prop:conv:log}\\
\fm{iD2} & $f\in S_h$ & $(\tfrac12\II+\KK)f=g$ & Prop.~\ref{prop:conv:2nd:S}, $\mathrm M=\KK$\\
\fm{iN1} & $\eta\in T_h$ & $(-\tfrac12\II+\KK^\top)\eta=\lambda$ & Prop.~\ref{prop:conv:2nd:T}, $\mathrm M=-\KK^\top$\\
\fm{iN2} & $f\in S_h$ & $\WW f=-\lambda$ & Prop.~\ref{prop:conv:hyp}, $\vartheta=0$\\
\fm{dD1} & $\lambda\in T_h$ & $\VV\lambda=(-\tfrac12\II+\KK)g$ & Prop.~\ref{prop:conv:direct:d1}, $c_0=-\frac12$, $\mathrm B_1=\KK$\\
\fm{dD2} & $\lambda\in T_h$ & $(\tfrac12\II+\KK^\top)\lambda=-\WW g$ & Prop.~\ref{prop:conv:direct:d3}, $\mathrm M=\KK^\top$, $c=-1$\\
\fm{dN1} & $g\in S_h$ & $(-\tfrac12\II+\KK)g=\VV\lambda$ & Prop.~\ref{prop:conv:direct:d4}, $\mathrm M=-\KK$, $c=-1$\\
\fm{dN2} & $g\in S_h$ & $\WW g=-(\tfrac12\II+\KK^\top)\lambda$ & Prop.~\ref{prop:conv:direct:d2}, $\vartheta=0$, $c_0=-\frac12$, $\mathrm B_1=-\KK^\top$\\
\fm{R1} & $p\in S_h$ & $(\tfrac12\II-\KK-\VV\bs\mu)p=(\tfrac12\II-\KK)\bs\mu^{-1}\ell$ & Prop.~\ref{prop:conv:direct:d6}, $\mathrm M=-\KK-\VV\bs\mu$, $c_0=\frac12$, $\mathrm B_1=-\KK$, datum $\mu^{-1}\ell$\\
\fm{R2} & $g\in S_h$ & $(\WW-(\tfrac12\II+\KK^\top)\bs\mu)g=-(\tfrac12\II+\KK^\top)\ell$ & Prop.~\ref{prop:conv:direct:d2}, $\vartheta=-\frac12\mu$, $\VV_r=-k^2\Vn-\KK^\top\bs\mu$, $c_0=-\frac12$, $\mathrm B_1=-\KK^\top$\\
\bottomrule
\end{tabular}}
\caption[The Helmholtz systems and the generic schemes]{The discrete systems of Tables \ref{tab:systems}, \ref{tab:dirsystems} and \ref{tab:varsystems} (exterior problems) and the generic schemes of Section \ref{sec:conv} that they discretize. The equations are those of Table \ref{tab:bie} with the upper signs; those of \fm{iN1}, \fm{dN1} and \fm{R1} are multiplied by $-1$, which brings the operator to the form $\frac12\II+\mathrm M$ of Section \ref{sec:conv} and does not change the discrete solution. The hypersingular operator is $\WW=-\DD\VV\DD-k^2\Vn$, that is, $\VV_p=\VV$ and $\VV_r=-k^2\Vn$ in Proposition \ref{prop:conv:hyp}.}\label{tab:helm}
\end{table}

\begin{theorem}[the Helmholtz systems]\label{th:helm}
Let $k$ be as in Section \ref{sec:bie:geom} and $a\in(\frac12,1]$. Let $U$ be the solution of the exterior Dirichlet, Neumann or Robin problem with smooth datum, $g=\gamma^+U$, $\lambda=\partial_n^+U$ or $\ell=\partial_n^+U+\mu\gamma^+U$. Consider a system of Table \ref{tab:helm} whose continuous equation is uniquely solvable, and let $u$ be the function on $\Gamma$ that its unknown approximates: the density in the indirect formulations, the missing Cauchy datum ($\lambda$ or $g$) in the direct ones, and $p=\mu^{-1}\lambda=(\mu_\Gamma^{-1}\partial_\nu^+U)\circ\mathbf x$ in \fm{R1}. Let $\rho$ be the leading error density of the scheme of the table, as defined in the corresponding proposition. There is $h_0>0$ such that, for $h\le h_0$:
\begin{enumerate}[nosep,label=\textup{(\alph*)},ref=\textup{(\alph*)}]
\item\label{item:th:helm:a} the system is uniquely solvable;
\item\label{item:th:helm:b} the nodal values converge with order three:
\begin{align*}
\max_i|h^{-1}\eta_i-u(t_i)|&\le Ch^3 &&\text{if the unknown is }\eta_h=\sumN i\eta_i\delta_i\in T_h,\\
\max_i|(\Qm\bs f_h)_i-u(t_i)|&\le Ch^3 &&\text{if it is }f_h=\sumN if_i\chi_i\in S_h;
\end{align*}
\item\label{item:th:helm:c} for every compact set $\mathcal K\subset\Omega_+$, the discrete potential $U_h$ of Tables \ref{tab:systems}, \ref{tab:dirsystems} and \ref{tab:varsystems} satisfies
\[
\max_{\bs z\in\mathcal K}\big|U_h(\bs z)-U(\bs z)+h^3U_3(\bs z)\big|\le Ch^4 ,
\]
where $U_3$ is obtained from the representation of $U$ in Table \ref{tab:bie}, or in \eqref{eq:robin1:bie} and \eqref{eq:robin:bie} for \fm{R1} and \fm{R2}, by replacing the unknown with $\rho$ and the datum with zero. In particular, $\max_{\bs z\in\mathcal K}|U_h(\bs z)-U(\bs z)|\le Ch^3$.
\end{enumerate}
The threshold $h_0$ depends only on $k$, $\Gamma$, $a$ and the system. The constants $C$ depend also on $\mathcal K$ and on a finite number of Sobolev norms of the datum. None of them depends on $h$.

The same holds for the interior problems, with the lower signs of Table \ref{tab:bie} and of Tables \ref{tab:systems}--\ref{tab:dirsystems} and \ref{tab:varsystems}, with $\Omega_-$ in \ref{item:th:helm:c}, and under the solvability condition of Theorem \ref{prop:solvability}\ref{item:prop:solvability:b} (item \ref{item:prop:solvability:e} for \fm{R1} and \fm{R2}) for the interior problems.
\end{theorem}

In the direct formulations, (b) reads as follows. For \fm{dD1} and \fm{dD2} the unknown is $\lambda$, and $\lambda(t_i)=h^{-1}\nabla U(\bs m_i)\cdot\bs n_i$ with the scaled normal $\bs n_i=h\bs n(t_i)$; hence
\[
\max_i|\eta_i-\nabla U(\bs m_i)\cdot\bs n_i|\le Ch^4 .
\]
For \fm{dN1} and \fm{dN2} the unknown is $g$, and $g(t_i)=U(\bs m_i)$; hence
\[
\max_i|(\Qm\bs f_h)_i-U(\bs m_i)|\le Ch^3 .
\]
For \fm{R2} the same holds, and for \fm{R1} the unknown is $p=\mu^{-1}\lambda$, which is $\mu_\Gamma^{-1}\partial_\nu^+U$ on $\Gamma$; hence
\[
\max_i\Big|(\Qm\bs p_h)_i-\frac{\partial_\nu U(\bs m_i)}{\mu_\Gamma(\bs m_i)}\Big|\le Ch^3 .
\]

\begin{proof}
We first check the hypotheses of the propositions of Table \ref{tab:helm}, and then read off \ref{item:th:helm:a}, \ref{item:th:helm:b} and \ref{item:th:helm:c} from their conclusions.

\proofstep{Hypotheses.} Each row of Table \ref{tab:helm} is the scheme of the proposition indicated, with the operators of the equation in that row. The hypotheses on the operators hold by Proposition \ref{prop:classes}. The injectivity hypothesis is the unique solvability of the continuous equation. The norms of $u$ that enter the estimates are bounded by norms of the datum through
\[
\VV^{-1}\in\PDO(1),\qquad (\WW+\bs\vartheta)^{-1}\in\PDO(-1),\qquad (\tfrac12\II+\mathrm M)^{-1}\in\PDO(0).
\]
In \fm{R1} and \fm{R2} the operators contain the coefficient $\mu$: $\VV\bs\mu$, $\KK^\top\bs\mu\in\mathcal E(-1)$ by Remark \ref{rem:cons:mu}, the zero order term of \fm{R2} is the pairing \eqref{eq:pairingSS:mu}, and the datum of \fm{R1} is $\tilde g=\mu^{-1}\ell$. The discrete form of $\VV\bs\mu$ on $S_h\times T_h^\star$ is the form \eqref{eq:formB} for the operator $\VV\bs\mu$, since $\bs\mu\bQh\Delta_h^{1/24}p_h=h\sum_j\mu(t_j)(\Qm\bs p_h)_j\delta_j$; its matrix is $h\mathrm V_h\Dg{\mu}\Qm$, as in \fm{R1} of Table \ref{tab:varsystems}.

\proofstep{Proof of \ref{item:th:helm:a}.} Unique solvability for $h\le h_0$ is part of the conclusion of Theorem \ref{th:conv:abstract}, on which all the propositions rest.

\proofstep{Proof of \ref{item:th:helm:b}.} For an unknown in $T_h$ the estimate is Proposition \ref{prop:conv:log}\ref{item:prop:conv:log:d}, Proposition \ref{prop:conv:2nd:T}\ref{item:prop:conv:2nd:T:d}, Proposition \ref{prop:conv:direct:d1}\ref{item:prop:conv:direct:d1:d} and Proposition \ref{prop:conv:direct:d3}\ref{item:prop:conv:direct:d3:d}. For an unknown in $S_h$ it is Proposition \ref{prop:conv:hyp}\ref{item:prop:conv:hyp:d}, Proposition \ref{prop:conv:2nd:S}\ref{item:prop:conv:2nd:S:d}, Proposition \ref{prop:conv:direct:d2}\ref{item:prop:conv:direct:d2:d}, Proposition \ref{prop:conv:direct:d4}\ref{item:prop:conv:direct:d4:d} and Proposition \ref{prop:conv:direct:d6}\ref{item:prop:conv:direct:d6:d}. These estimates are written for $(\Delta_h^{1/24}f_h)(t_i)$, and
\[
(\Delta_h^{1/24}f_h)(t_i)=\tfrac1{24}\big(f_{i-1}+22f_i+f_{i+1}\big)=(\Qm\bs f_h)_i .
\]

\proofstep{Proof of \ref{item:th:helm:c}.} By Remark \ref{rem:conv:potentials}, which rests on Corollary \ref{cor:conv:transfer} with $t=4$, the part of $U_h$ built from the discrete unknown is
\[
U^{\rm unk}(\bs z)-h^3U_3(\bs z)+\mathcal O(h^4),
\]
uniformly for $\bs z\in\mathcal K$, where $U^{\rm unk}$ is the corresponding part of $U$. In the indirect formulations this is all of $U_h$. In the direct formulations $U_h$ contains also the potential of the projected datum, $\DL_h\bs g_h$ or $-\SL_h\bs\lambda_h$. By Remark \ref{rem:conv:potentials}, this potential differs from the exact one by $\mathcal O(h^4)$, uniformly on $\mathcal K$. In \fm{R1} the single layer part of $U_h$ is $\SL_h(h\Dg{\mu}\Qm\bs p_h)=(\xi_{\bs z},\bs\mu\bQh\Delta_h^{1/24}p_h)=(\bar\mu\xi_{\bs z},\bQh\Delta_h^{1/24}p_h)$, and item (c) of Proposition \ref{prop:conv:direct:d6} applies with $\xi=\bar\mu\xi_{\bs z}$, whose norms are bounded like those of $\xi_{\bs z}$; the leading term is $\SL(\mu\rho)$, as stated. In \fm{R2} the single layer part contains $\SL_h(h\Dg{\mu}\Qm\bs g_h)=(\bar\mu\xi_{\bs z},\bQh\Delta_h^{1/24}g_h)$, built from the unknown, and item \ref{item:prop:conv:direct:d2:c} of Proposition \ref{prop:conv:direct:d2} applies to the unknown part of $U_h$ with $\xi=\zeta_{\bs z}+\bar\mu\xi_{\bs z}$; the leading term is $\DL\rho+\SL(\mu\rho)$, as stated. The same applies to \fm{BM-R} in Theorem \ref{th:helm:comb}. Adding the two parts gives \ref{item:th:helm:c}.

\proofstep{Interior problems.} The schemes are the same, with the lower signs: the second kind operators $\mp\frac12\II+\KK$ and $\mp\frac12\II+\KK^\top$ are covered by the propositions in the same way, and the potentials are evaluated in $\Omega_-$. The unique solvability of the continuous equation is the hypothesis, and the proof is otherwise unchanged.
\end{proof}

\begin{remark}[what the theorem says and what it does not]\label{rem:helm}
We comment on the scope of Theorem \ref{th:helm}:
\begin{enumerate}[nosep,label=\textup{(\alph*)},ref=\textup{(\alph*)}]
\item\label{item:rem:helm:a} The discrete methods are uniquely solvable for $h$ small whenever the continuous equations are. At the spurious resonances of the first and second kind formulations the analysis says nothing. The constants and $h_0$ given by the proofs depend on the norms of the continuous inverses, and they deteriorate as $k^2$ approaches an interior eigenvalue. Nothing explicit in $k$ is claimed.
\item\label{item:rem:helm:b} The leading term of the error is a layer potential with an explicit density $\rho$, the solution of the same integral equation with a local right-hand side. For the second kind equations \fm{iD2} and \fm{iN1}, $\mathrm P_\KK$ and $\mathrm P_{\KK^\top}$ are the multiplication by $\ulC_3(\frac16)a_3$. Indeed, $a_1=a_2=0$ for $\KK$ by Proposition \ref{prop:classes}\ref{item:prop:classes:b}, so that $\LA2=0$ and $\LA3=-\bs a_3$ in \eqref{eq:PA}. In these two cases the leading error density is as smooth as the solution itself.
\item\label{item:rem:helm:c} The error has an expansion in integer powers of $h$, which justifies Richardson extrapolation (Remark \ref{rem:conv:extrap}). For the first kind equation \fm{iD1} this expansion has no term in $h^4$: in Proposition \ref{prop:conv:log}, $\rho_4=0$, because the right-hand side is exact and the consistency expansion \eqref{eq:consAexp} of the logarithmic form has no term of that order. Proposition \ref{prop:conv:log}\ref{item:prop:conv:log:c} with $t=5$ then gives $U_h=U-h^3U_3+\mathcal O(h^5)$, uniformly on compact subsets of $\Omega_+$, so that one step of Richardson extrapolation raises the order of the potential from three to five. A second step, canceling $h^5$, gives order six in the experiments of Section \ref{sec:num}. This would follow by carrying the consistency expansion of the logarithmic forms one term further and applying Theorem \ref{th:conv:abstract} with $m=6$; we do not pursue it. The nodal values of the density behave in the same way; the order $\frac72$ of \eqref{eq:transfer:nodal} is the loss of the inverse inequality, which one more term of the expansion would absorb (Remark \ref{rem:conv:extrap}\ref{item:rem:conv:extrap:c}).
\item\label{item:rem:helm:d} The regularity required of the data is not sharp (compare, in Section \ref{sec:conv}, the indices for \fm{dD1} and \fm{dD2}, which compute the same $\lambda$). It is harmless for smooth data, such as incident waves, for which all densities are $\mathcal C^\infty$.
\item\label{item:rem:helm:e} The direct methods are analyzed with projected data \eqref{eq:dataproj}. With plain nodal values of the data instead, \fm{dD1}, \fm{dN1} and \fm{dN2} keep order three, because the datum enters them through $\Qm$, whereas \fm{dD2} drops to order two, because $\bs g_h$ enters $\mathrm W_h$ without $\Qm$ (Section \ref{sec:method:eqs}). This is observed in practice, but the variant is not analyzed here.
\end{enumerate}
\end{remark}

\paragraph{Combined formulations.} With either choice of Remark \ref{rem:weighted}, the weighted one ($\alpha>0$ a constant) or the classical one ($\alpha_\Gamma>0$ a constant, $\alpha=|\mathbf x'|\alpha_\Gamma\circ\mathbf x$ or its inverse, \eqref{eq:alphaparam}), the systems of Tables \ref{tab:combsystems} and \ref{tab:varsystems} are again instances of the schemes of Section \ref{sec:conv}. Compared with Table \ref{tab:helm}, a perturbation in $\mathcal E(-1)$ is added to the operator (with the coefficient inside its kernel, rule (ii) of Section \ref{sec:method:eqs}), and the Neumann-type equations contain a zero order term with a coefficient $\vartheta\in\Dcal$, given in Table \ref{tab:helm:comb} and discretized by \eqref{eq:pairingSS:mu}. Table \ref{tab:helm:comb} lists the correspondence. By Theorem \ref{prop:solvability}\ref{item:prop:solvability:c} and \eqref{eq:HsGamma}, the four operators are injective for every $k$, and no eigenvalue condition appears.

\begin{table}[ht]
\centering\small
\renewcommand{\arraystretch}{1.2}
\begin{tabular}{@{}lll@{\ \ }l@{}}
\toprule
system & unknown & equation & scheme\\
\midrule
\fm{BW-D} & $f\in S_h$ & $(\tfrac12\II+\KK-\imath\VV\bs\alpha)f=g$ & Prop.~\ref{prop:conv:2nd:S}, $\mathrm M=\KK-\imath\VV\bs\alpha$\\[1mm]
\fm{BW-N} & $f\in S_h$ & $(\WW-\tfrac{\imath}2\bs\alpha+\imath\KK^\top\bs\alpha)f=-\lambda$ & \begin{tabular}[t]{@{}l@{}}Prop.~\ref{prop:conv:hyp}, $\vartheta=-\frac{\imath}2\alpha$,\\ $\VV_r=-k^2\Vn+\imath\KK^\top\bs\alpha$\end{tabular}\\[5mm]
\fm{BM-D} & $\lambda\in T_h$ & \begin{tabular}[t]{@{}l@{}}$\big(\tfrac12\II+\KK^\top+(\imath\bs\alpha)^{-1}\VV\big)\lambda$\\ $\quad=(\imath\bs\alpha)^{-1}(-\tfrac12\II+\KK)g-\WW g$\end{tabular} & \begin{tabular}[t]{@{}l@{}}Prop.~\ref{prop:conv:direct:d3}, $\mathrm M=\KK^\top+(\imath\bs\alpha)^{-1}\VV$,\\ $c=-1$, $c_0=-(2\imath\alpha)^{-1}$, $\mathrm B_1=(\imath\alpha)^{-1}\KK$\\ (classical $\alpha$: Remark \ref{rem:conv:d5:var})\end{tabular}\\[5mm]
\fm{BM-N} & $g\in S_h$ & \begin{tabular}[t]{@{}l@{}}$(\WW+\tfrac{\imath}2\bs\alpha-\imath\bs\alpha\KK)g$\\ $\quad=-(\tfrac12\II+\KK^\top)\lambda-\imath\bs\alpha\VV\lambda$\end{tabular} & \begin{tabular}[t]{@{}l@{}}Prop.~\ref{prop:conv:direct:d2}, $\vartheta=\frac{\imath\alpha}2$,\\ $\VV_r=-k^2\Vn-\imath\bs\alpha\KK$,\\ $c_0=-\frac12$, $\mathrm B_1=-\KK^\top-\imath\bs\alpha\VV$\end{tabular}\\[6mm]
\fm{BM-R} & $g\in S_h$ & \begin{tabular}[t]{@{}l@{}}$(\WW-(\tfrac12\II+\KK^\top)\bs\mu+\imath\bs\alpha(\tfrac12\II-\KK-\VV\bs\mu))g$\\ $\quad=-(\tfrac12\II+\KK^\top)\ell-\imath\bs\alpha\VV\ell$\end{tabular} & \begin{tabular}[t]{@{}l@{}}Prop.~\ref{prop:conv:direct:d2}, $\vartheta=-\frac12\mu+\frac{\imath\alpha}2$,\\ $\VV_r=-k^2\Vn-\KK^\top\bs\mu-\imath\bs\alpha(\KK+\VV\bs\mu)$,\\ $c_0=-\frac12$, $\mathrm B_1=-\KK^\top-\imath\bs\alpha\VV$\end{tabular}\\[6mm]
\bottomrule
\end{tabular}
\caption[The combined systems and the generic schemes]{The discrete combined systems of Table \ref{tab:combsystems} (exterior problems, $\alpha$ a positive constant or a smooth positive function) and the generic schemes of Section \ref{sec:conv} that they discretize. The equations are \eqref{eq:combined}, with \fm{BM-D} divided by $\imath\alpha$ as in Section \ref{sec:method:eqs}. In \fm{BW-N} and \fm{BM-N}, $\VV_p=\VV$.}\label{tab:helm:comb}
\end{table}

\begin{theorem}[the combined systems]\label{th:helm:comb}
Let $k$ be as in Section \ref{sec:bie:geom}, $a\in(\frac12,1]$ and $\alpha$ as in Remark \ref{rem:weighted}, a positive constant or the classical choice. Let $U$ be the solution of the exterior Dirichlet, Neumann or Robin problem with smooth datum. For each system of Table \ref{tab:helm:comb} whose continuous equation is uniquely solvable (for every one of them, with $\mathrm{Im}\,\mu_\Gamma\ge0$ for \fm{BM-R}, by Theorem \ref{prop:solvability}\ref{item:prop:solvability:c} and \ref{item:prop:solvability:e}) there is $h_0>0$ such that, for $h\le h_0$:
\begin{enumerate}[nosep,label=\textup{(\alph*)},ref=\textup{(\alph*)}]
\item\label{item:th:helm:comb:a} the system is uniquely solvable;
\item\label{item:th:helm:comb:b} in \fm{BW-D} and \fm{BW-N}, the density $f_h$ converges to the density $f$ of \eqref{eq:combined} with the orders of Propositions \ref{prop:conv:2nd:S} and \ref{prop:conv:hyp}; in \fm{BM-D}, \fm{BM-N} and \fm{BM-R}, the nodal values of the computed Cauchy datum converge with order three, as in Theorem \ref{th:helm}\ref{item:th:helm:b};
\item\label{item:th:helm:comb:c} for every compact set $\mathcal K\subset\Omega_+$, the discrete potential $U_h$ of Table \ref{tab:combsystems} or \ref{tab:varsystems} satisfies
\[
\max_{\bs z\in\mathcal K}\big|U_h(\bs z)-U(\bs z)+h^3U_3(\bs z)\big|\le Ch^4,
\]
where $U_3$ is obtained from the representation of $U$ in \eqref{eq:combined} or, for \fm{BM-R}, in Table \ref{tab:combined}, by replacing the unknown with the leading error density $\rho$ of the scheme and the datum with zero.
\end{enumerate}
\end{theorem}

\begin{proof}
We check, system by system, that the discrete forms of Table \ref{tab:combsystems} are those of the scheme indicated in Table \ref{tab:helm:comb}. The conclusions then follow as in the proof of Theorem \ref{th:helm}. The hypotheses on the operators hold by Proposition \ref{prop:classes}, since the perturbations $\VV\bs\alpha$, $\KK^\top\bs\alpha$, $\bs\alpha\KK$, $\bs\alpha\VV$ and $\bs\alpha^{-1}\VV$ are in $\mathcal E(-1)$, by Remark \ref{rem:cons:mu} when $\alpha$ is variable. The injectivity holds by Theorem \ref{prop:solvability}\ref{item:prop:solvability:c}, and by \ref{item:prop:solvability:e} for \fm{BM-R}.

\proofstep{Formulation \textup{\fm{BW-D}}.} The equation is a second kind equation, with $\mathrm M'=\KK-\imath\VV\bs\alpha$. The discrete form of $\mathrm M'$ on $S_h\times T_h^\star$ is the form \eqref{eq:formB} for $\KK$ and for $\VV\bs\alpha$, with the conversion \eqref{eq:StoT} of $f_h$, which is exactly $\bQh\Delta_h^{1/24}f_h$. This is rule (ii) of Section \ref{sec:method:eqs}: the coefficient multiplies the nodal values, since $\bs\alpha\delta_j=\alpha(t_j)\delta_j$. The matrix is
\[
\mathrm K_h\Qm-\imath h\mathrm V_h\Dg{\alpha}\Qm ,
\]
with $\Dg{\alpha}=\alpha\mathrm I$ for a constant $\alpha$ (Tables \ref{tab:combsystems} and \ref{tab:varsystems}). The identity is the fake inner product, with matrix $\frac12\mathrm M_b$, and the scheme is that of Proposition \ref{prop:conv:2nd:S}. By Remark \ref{rem:conv:potentials}, the potential $U_h=\DL_h\bs f_h-\imath h\SL_h\Dg{\alpha}\Qm\bs f_h$ is
\[
U_h(\bs z)=(\zeta_{\bs z}+\imath\alpha\xi_{\bs z},\bQh\Delta_h^{1/24}f_h),
\]
and $\alpha\xi_{\bs z}$ is as smooth as $\xi_{\bs z}$. The sign of $\imath$ changes because the pairing is conjugate-linear in its first argument and $\alpha$ is real.

\proofstep{Formulation \textup{\fm{BW-N}}.} Equation \eqref{eq:combined:BWN} is
\[
(\WW'+\bs\vartheta)f=-\lambda,\qquad \WW'=-\DD\VV\DD+\VV_r',\quad \VV_r'=-k^2\Vn+\imath\KK^\top\bs\alpha,\quad \vartheta=-\tfrac{\imath}2\alpha ,
\]
with $\VV_r'\in\mathcal E(-1)$. Its discrete form on $S_h\times S_h^\star$ is $\omega_{\vartheta,h}$. The form \eqref{eq:formE} for $\VV$ and the form \eqref{eq:formD} for $\VV_r'$ give the matrix
\[
\mathrm W_h+\imath h\Qm\mathrm J_h\Dg{\alpha}\Qm ,
\]
where the factor $h$ comes from \eqref{eq:formD}, $h\mathrm A_h=\mathrm J_h$, and $\Dg{\alpha}$ is rule (ii), as in \fm{BW-D}. The identity pairing \eqref{eq:pairingSS:mu} gives $-\frac{\imath}2h\mathrm M_b\Dg{\alpha}\Qm$, which is $-\frac{\imath\alpha}2$ times \eqref{eq:pairingSS} for a constant $\alpha$. This is Proposition \ref{prop:conv:hyp} with $\vartheta\ne0$. The potential is that of \fm{BW-D}.

\proofstep{Formulation \textup{\fm{BM-D}}.} Divided by $\imath\alpha$, equation \eqref{eq:combined:BMD} is a second kind equation,
\[
\big(\tfrac12\II+\mathrm M'\big)\lambda=\big(-\WW-\tfrac1{2\imath\alpha}\II+\tfrac1{\imath\alpha}\KK\big)g,\qquad \mathrm M'=\KK^\top+(\imath\bs\alpha)^{-1}\VV\in\mathcal E(-1),
\]
that is, the equation of Proposition \ref{prop:conv:direct:d3} with $\mathrm M=\mathrm M'$, $c=-1$, $c_0=-(2\imath\alpha)^{-1}$ and $\mathrm B_1=(\imath\alpha)^{-1}\KK$ (for the classical choice, Remark \ref{rem:conv:d5:var}). On the left, the form on $T_h\times S_h^\star$ is the fake inner product plus the form \eqref{eq:formC} for $\mathrm M'$. The Dirichlet-type quantity $\VV\lambda_h$ is tested with the rule \eqref{eq:testN}, which is \eqref{eq:formC}. The matrix is
\[
\tfrac12\mathrm M_b+\Qm\mathrm J_h+\tfrac h{\imath\alpha}\Qm\mathrm V_h .
\]
On the right, $-\WW g$ is discretized by $-\omega_h(r_h^\star,g_h)$, with matrix $-\mathrm W_h$ on $\bs g_h$, and $(\imath\alpha)^{-1}(-\frac12\II+\KK)g$ by the forms of case \ref{d5}, with matrices $-\frac h{2\imath\alpha}\Qm$ on $\avg g$ and $\frac h{\imath\alpha}\Qm\mathrm K_h\Qm$ on $\bs g_h$. Together they give $\bs r_{\rm BM}$ of Table \ref{tab:combsystems}. Hence the scheme is that of Proposition \ref{prop:conv:direct:d3}, and the potential $U_h=\DL_h\bs g_h-\SL_h\bs\eta_h$ is handled as in the direct formulations. For the classical $\alpha$, rule (iv) of Section \ref{sec:method:eqs} applies to the Dirichlet-type terms $(\imath\alpha)^{-1}\big(\VV\lambda-(-\frac12\II+\KK)g\big)$, with $\vartheta=(\imath\alpha)^{-1}$: on the left, $\VV\lambda_h$ is tested as the form \eqref{eq:formC:mu}; on the right, $-\frac12g$ becomes $-\frac12(\psi_{\vartheta,h}^\star,g)$ and $\KK g_h$ the form \eqref{eq:formD:mu}. The stability is Corollary \ref{cor:stab:id:pert:mu}, whose proof applies without change to the sum of the two perturbations, $\KK^\top$ tested with \eqref{eq:formC} and $\bs\vartheta\VV$ with \eqref{eq:formC:mu}: each of them satisfies hypothesis \ref{item:lemma:stab:pert:d} of Theorem \ref{lemma:stab:pert}, and $\tfrac12\II+\KK^\top+\bs\vartheta\VV$ is injective. The consistency of the left-hand side is Corollary \ref{cor:cons:log:mu}, and that of the right-hand side is Remark \ref{rem:conv:d5:var}, with $\vartheta=(\imath\alpha)^{-1}$, $c_0'=-\frac12$ and $\mathrm B_1'=\KK$: only the coefficients $\beta_3,\beta_4$ of the expansion change. The scheme is again that of Proposition \ref{prop:conv:direct:d3}.

\proofstep{Formulation \textup{\fm{BM-N}}.} Equation \eqref{eq:combined:BMN} is
\[
(\WW'+\bs\vartheta)g=(c_0\II+\mathrm B_1)\lambda,\qquad \WW'=-\DD\VV\DD+\VV_r',\quad \VV_r'=-k^2\Vn-\imath\bs\alpha\KK,\quad \vartheta=\tfrac{\imath\alpha}2,
\]
with $c_0=-\frac12$ and $\mathrm B_1=-\KK^\top-\imath\bs\alpha\VV\in\mathcal E(-1)$. On the left, the discrete form is $\omega_{\vartheta,h}$ for $\WW'$. The term $-\imath\bs\alpha\KK g$ is a Dirichlet-type quantity tested with the rule, that is, the form \eqref{eq:formD}. The matrix is
\[
\mathrm W_h-\imath\alpha h\Qm\mathrm K_h\Qm+\tfrac{\imath\alpha}2h\mathrm M_b\Qm .
\]
On the right, $c_0\lambda$ is tested with the rule and $\mathrm B_1\lambda_h$ is the form \eqref{eq:formC}. This gives
\[
-\tfrac12h\Qm\avg\lambda-\Qm\mathrm J_h\bs\lambda_h-\imath\alpha h\Qm\mathrm V_h\bs\lambda_h ,
\]
which is $\bs s_{\rm BM}$ of Table \ref{tab:combsystems}. For the classical $\alpha$, rule (iv) of Section \ref{sec:method:eqs} replaces the factor $-\imath\alpha h\Qm$ in front of the Dirichlet-type terms by $-\imath h\mathrm M_b\Dg{\alpha}\Qm\mathrm M_b^{-1}$. The identity term is then the pairing \eqref{eq:pairingSS:mu}, and the terms in $\KK$ and $\VV$ are the forms \eqref{eq:formD:mu} and \eqref{eq:formC:mu}. By Corollary \ref{cor:cons:log:mu} these forms satisfy the estimates used for \eqref{eq:formD} and \eqref{eq:formC}, with $\vartheta\PA$ in place of $\PA$ in the expansions. The term $-\imath\bs\alpha\KK g$, now discretized by \eqref{eq:formD:mu}, is added to the perturbation in the proof of Theorem \ref{th:stab:hyp}, which uses, of the discretization of $\VV_r$, only the estimate \eqref{eq:consD} with $t=s$; Corollary \ref{cor:cons:log:mu} gives it for \eqref{eq:formD:mu}, by \eqref{eq:consD:mu}, so that Theorem \ref{th:stab:hyp} holds with that form. This is Proposition \ref{prop:conv:direct:d2}, with $\AA=\WW'+\bs\vartheta$ as allowed by Proposition \ref{prop:conv:hyp}. The potential is handled as in \fm{BM-D}.

\proofstep{Formulation \textup{\fm{BM-R}}.} Equation \fm{BM-R} is \fm{BM-N} with $\lambda=\ell-\bs\mu g$: it has the form of the previous case with
\[
\VV_r'=-k^2\Vn-\KK^\top\bs\mu-\imath\bs\alpha(\KK+\VV\bs\mu),\qquad \vartheta=-\tfrac12\mu+\tfrac{\imath\alpha}2,\qquad c_0=-\tfrac12,\qquad \mathrm B_1=-\KK^\top-\imath\bs\alpha\VV,
\]
with $\VV_r'\in\mathcal E(-1)$ and $\vartheta\in\Dcal$ (constant $\alpha$ or classical $\alpha=|\mathbf x'|\alpha_\Gamma$). The discrete form is $\omega_{\vartheta,h}$ for $\WW'$, where the three new terms are discretized by the form \eqref{eq:formD} for $\KK^\top\bs\mu$ and $\bs\alpha\VV\bs\mu$ (whose matrices are $h\Qm\mathrm J_h\Dg{\mu}\Qm$ and $\alpha h^2\Qm\mathrm V_h\Dg{\mu}\Qm$, with the coefficient $\mu$ on the nodal values by rule (ii)) and by the pairing \eqref{eq:pairingSS:mu} for the identity. This is \fm{BM-R} of Table \ref{tab:varsystems}, the scheme is again Proposition \ref{prop:conv:direct:d2}, and the potential is that of \fm{R2}. For the classical $\alpha$, rule (iv) applies to the Dirichlet-type terms as in \fm{BM-N}, with $\AA=\KK+\VV\bs\mu$ in \eqref{eq:formD:mu} and $\AA=\VV$ in \eqref{eq:formC:mu}.
\end{proof}
\begin{remark}[the wave number]\label{rem:helm:k}
Nothing in the analysis uses the sign or the physical meaning of $k$. For every $k\in\C\setminus\{0\}$ the kernels of the four operators have the structure of Proposition \ref{prop:classes}, and Theorems \ref{th:helm} and \ref{th:helm:comb} hold for the integral equations, with their unique solvability as the only hypothesis, whether or not they come from a boundary value problem. The restriction $\mathrm{Im}\,k\ge0$ of Section \ref{sec:bie:geom} only serves to give the equations their physical meaning. The case $\mathrm{Im}\,k>0$ is the one that arises when deltaBEM is used as the space discretization of a Convolution Quadrature scheme for the wave equation \cite{DoLuSa:2014b,DoSaSa:2015}; see \cite{Sayas:2016,BaSa:2022} for the subject.
\end{remark}

\paragraph{Transmission problems.} We do not analyze the discrete transmission systems of Table \ref{tab:transsystems} in this text. The analysis would follow the same lines, and we only sketch it. In \eqref{eq:KR} the principal part is the identity in both rows, and everything else is a perturbation: $\rho\KK^--\KK^+$ and $\rho\KK^{\top,+}-\KK^{\top,-}$ are in $\PDO(-3)$, $\VV^+-\VV^-\in\PDO(-3)$ (the logarithmic parts of the two kernels cancel, and the next term is a multiple of $(k_+^2-k_-^2)\,r^2\log r$), and $\WW^+-\WW^-=-\DD(\VV^+-\VV^-)\DD+(k_-^2\Vn^--k_+^2\Vn^+)$ has a smoothing hypersingular part and a logarithmic regular part. In \eqref{eq:CS} the principal part is block diagonal, with the hypersingular operator $\WW^++\rho\WW^-$ (of the form $-\DD\VV_p\DD+\VV_r$ with $\VV_p=\VV^++\rho\VV^-$ elliptic) and the logarithmic operator $\VV^++\rho^{-1}\VV^-$, and the couplings are $\KK^++\KK^-$ and $\KK^{\top,+}+\KK^{\top,-}$. In both cases the couplings are discretized by forms with a quadrature on at least one side, or with a continuous kernel (for which the bracket is a pairing), so that they are bounded without the factor $h^{-1}$ of Proposition \ref{prop:cons:bound} and consistent by Theorems \ref{th:cons:log:T}--\ref{th:cons:log:S}; the continuous block operators are injective by Theorem \ref{prop:solvability}\ref{item:prop:solvability:d}. The perturbation Theorem \ref{lemma:stab:pert}, used in Theorems \ref{th:stab:id:pert} and \ref{th:stab:hyp}, should apply to the $2\times2$ block forms on $S_h\times T_h$ with test space $S_h^\star\times T_h^\star$, and give the inf-sup condition \eqref{hyp:S} (p.~\pageref{hyp:S}) for $h$ small. The hypotheses \eqref{hyp:C} and \eqref{hyp:R} of a block version of Theorem \ref{th:conv:abstract}, whose proof does not use the structure of the discrete spaces, are sums of the estimates already established (the right-hand sides of Table \ref{tab:transsystems} are of the types \ref{d1}--\ref{d4} of Lemma \ref{lemma:conv:rhs}), and the expected conclusions are those of Theorem \ref{th:helm}: order three for the Cauchy data on $\Gamma$ and for $U^\pm$, with an asymptotic expansion of the error. The experiments of Section \ref{sec:num} agree with this.

\section{Numerical experiments}\label{sec:num}

This section illustrates the performance of the method with a few experiments, which confirm the stability and the convergence predicted by the theory. We recall that the aim of this text is to give theoretical support to a method that had already been shown to work in practice. Its purpose is to show that the theorems describe what happens, not to explore the method. More extensive experiments with the method, for time-harmonic and for transient waves, can be found in \cite{DoLuSa:2014b}. The experiments of this section, together with the code, are part of the deltaBEM package \cite{deltaBEM2027}, an extension of the original package \cite{deltaBEM2019}. They are in the folder \texttt{Test/Experiments\_Helmholtz} and run in both MATLAB and GNU Octave, each one in seconds, or in a few minutes for the more demanding problems. The script that produces each table and figure is named in its caption. The reader is invited to browse both repositories, the original one \cite{deltaBEM2019} and the new one \cite{deltaBEM2027}, to find more examples and to download the code to build their own experiments.

\begin{figure}[htb]
\centering
\includegraphics[width=0.62\textwidth]{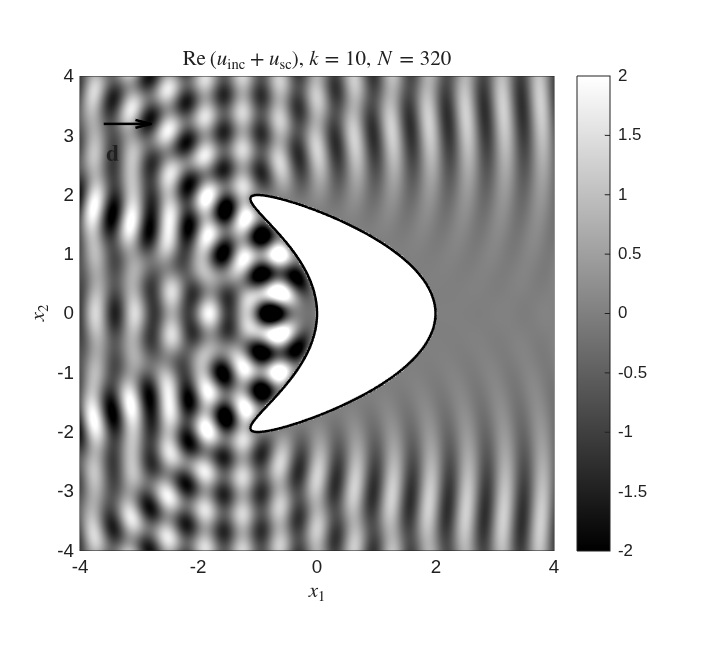}
\caption[Scattering by the sound-soft kite]{Scattering of a plane wave by the sound-soft kite: real part of the total field $u_{\mathrm{inc}}+u_{\mathrm{sc}}$ for $k=10$, direction $\bs d=(1,0)$, computed with \fm{BW-D}, $\alpha=k$, $N=320$, $a=1$. Script \texttt{figScattering}.}
\label{fig:num:scattering}
\end{figure}

\paragraph{Setting.} The curve of the experiments is the kite-shaped curve
\[
\bs x(t)=(\cos2\pi t+\cos4\pi t,\,2\sin2\pi t),
\]
and the wave number is $k=3$. The curve is smooth but not convex: its concave part produces multiple reflections, which makes kite-shaped obstacles a standard test case for Helmholtz problems \cite{CoKr:1998}. The exact solution is the field of a point source,
\[
U(\bs z)=H_0^{(1)}(k|\bs z-\bs z_0|),
\]
with $\bs z_0$ inside the obstacle for the exterior problems and outside for the interior ones. The data are computed from $U$ with the rules of Section \ref{sec:method:eqs}. Two errors are measured. The first one is the maximum error of the discrete potential at a few observation points away from the curve, four for the exterior problems and three for the interior ones. The second one is the maximum error of the nodal values of the unknown density, read as in Theorem \ref{th:main}\ref{item:th:main:b}. For the direct formulations the density is a physical quantity, namely a Cauchy datum of $U$: the trace $\gamma^\pm U$ or the normal derivative $\partial_n^\pm U$ of \eqref{eq:cauchy}, taken with respect to the non-normalized normal vector \eqref{eq:normal}. In both cases its nodal values are known. For the indirect formulations the density is not available in analytical form, and the nodal errors are computed with a reference density obtained on a much finer grid (see the paragraph on all the formulations below). The estimated order of convergence (e.o.c.) between two consecutive grids is $\log(e_{N}/e_{2N})/\log2$. Unless stated otherwise, $a=1$ and $N=40,80,\ldots,640$. Figure \ref{fig:num:scattering} shows, for orientation, what the method computes in a scattering problem. A plane wave $u_{\mathrm{inc}}(\bs z)=e^{\imath k\bs z\cdot\bs d}$ hits the sound-soft kite. The scattered field solves the exterior Dirichlet problem with datum $-u_{\mathrm{inc}}$ on $\Gamma$, and it is computed with the Brakhage--Werner system \fm{BW-D}. The experiments below use a point source instead, so that the exact solution is known and the errors can be measured.

\paragraph{Order three and the error expansion.} Table \ref{tab:num:expansion} shows the first kind equation \fm{iD1}, with unknown in $T_h$ (Dirac deltas), and the hypersingular equation \fm{dN2}, with unknown in $S_h$ (piecewise constant functions), for the exterior problems. The plain errors have order three, as Theorem \ref{th:helm} states. For \fm{dN2} the unknown is of Dirichlet type, and its nodal values are not the coefficients $f_i$ of $f_h\in S_h$. They are obtained by the postprocessing $\Qm\bs f_h\sim \Delta_h^{1/24}f_h$ of Theorem \ref{th:main}\ref{item:th:main:b}. The order three of the nodal values of \fm{dN2} refers to these postprocessed values.

The other columns show Richardson extrapolation. By Theorem \ref{th:main}\ref{item:th:main:d}, a quantity $X_N$ computed with $N$ points (a potential, or any other postprocessed quantity that is a duality pairing of the unknown with a smooth function, such as a far field; for the nodal values, see Remark \ref{rem:conv:extrap}) satisfies
\[
X_N=X+c_3h^3+c_4h^4+c_5h^5+\cdots,
\]
with $c_j$ independent of $h$. One and two extrapolation steps,
\[
X^{(1)}_N:=\frac{8X_{2N}-X_N}{7}=X+\mathcal O(h^4),\qquad
X^{(2)}_N:=\frac{16X^{(1)}_{2N}-X^{(1)}_N}{15}=X+\mathcal O(h^5),
\]
give orders four and five for \fm{dN2}. For the nodal values after one step, Corollary \ref{cor:conv:transfer} proves order four for \fm{iD2} and \fm{dN1}, and $\frac72$ for the others (Remark \ref{rem:conv:extrap}); the tables show order four in all cases.

For \fm{iD1} the extrapolation is adapted to the structure of the expansion. Its expansion has no term in $h^4$, that is, $c_4=0$, as Remark \ref{rem:helm}\ref{item:rem:helm:c} shows and as the table confirms: one step already gives order five,
\[
X^{(1)}_N=X+\mathcal O(h^5).
\]
A second step with the factor $2^4$ would have nothing to cancel. The second step is therefore taken with $2^5$, which cancels the term in $h^5$:
\[
X^{(2)}_N:=\frac{32X^{(1)}_{2N}-X^{(1)}_N}{31}=X+\mathcal O(h^6),
\]
and the order becomes six. The first step is proved; the second is not, although it would follow from the same machinery (Remark \ref{rem:helm}\ref{item:rem:helm:c}). With three grids, $N=160,320,640$, the error of \fm{iD1} goes from $8\mathrm{e}{-07}$ to $3\mathrm{e}{-11}$.

\begin{table}[htb]
\centering\footnotesize
\setlength{\tabcolsep}{3pt}
\resizebox{\textwidth}{!}{
\begin{tabular}{rcccccccccccc}
\toprule
 $N$ & \multicolumn{6}{c}{\fm{iD1}, potential} & \multicolumn{6}{c}{\fm{dN2}, nodal values}\\
\cmidrule(lr){2-7}\cmidrule(lr){8-13}
  & \multicolumn{2}{c}{plain} & \multicolumn{2}{c}{Extr.: 1st step} & \multicolumn{2}{c}{Extr.: 2nd step} & \multicolumn{2}{c}{plain} & \multicolumn{2}{c}{Extr.: 1st step} & \multicolumn{2}{c}{Extr.: 2nd step}\\
  & error & e.o.c. & error & e.o.c. & error & e.o.c. & error & e.o.c. & error & e.o.c. & error & e.o.c.\\
\midrule
40 & $3.67\mathrm{e}{-03}$ &  & $2.33\mathrm{e}{-05}$ &  & $1.36\mathrm{e}{-07}$ &  & $1.55\mathrm{e}{-02}$ &  & $1.02\mathrm{e}{-03}$ &  & $4.52\mathrm{e}{-06}$ & \\
80 & $4.39\mathrm{e}{-04}$ & 3.07 & $7.99\mathrm{e}{-07}$ & 4.86 & $1.93\mathrm{e}{-09}$ & 6.14 & $1.14\mathrm{e}{-03}$ & 3.76 & $6.05\mathrm{e}{-05}$ & 4.07 & $8.37\mathrm{e}{-08}$ & 5.76\\
160 & $5.42\mathrm{e}{-05}$ & 3.02 & $2.66\mathrm{e}{-08}$ & 4.91 & $3.33\mathrm{e}{-11}$ & 5.85 & $1.12\mathrm{e}{-04}$ & 3.35 & $3.74\mathrm{e}{-06}$ & 4.02 & $2.63\mathrm{e}{-09}$ & 4.99\\
320 & $6.75\mathrm{e}{-06}$ & 3.00 & $8.61\mathrm{e}{-10}$ & 4.95 & &  & $1.40\mathrm{e}{-05}$ & 3.00 & $2.32\mathrm{e}{-07}$ & 4.01 & & \\
640 & $8.43\mathrm{e}{-07}$ & 3.00 & &  & &  & $1.81\mathrm{e}{-06}$ & 2.95 & &  & & \\
\bottomrule
\end{tabular}
}
\caption[Order three and the error expansion]{Order three and the error expansion. Kite, $k=3$, $a=1$, exterior problems. Errors and e.o.c.\ of the potential in \fm{iD1} and of the nodal values in \fm{dN2}: plain, after one Richardson step (combining $N$ and $2N$) and after two steps (combining $N$, $2N$ and $4N$; the second step cancels $h^4$ for \fm{dN2} and $h^5$ for \fm{iD1}). Script \texttt{expExpansion}.}
\label{tab:num:expansion}
\end{table}

\paragraph{All the formulations.} Table \ref{tab:num:summary} collects the twelve systems of Tables \ref{tab:systems}, \ref{tab:dirsystems} and \ref{tab:combsystems} on the finest grid. Error, e.o.c.\ and error after one extrapolation step are given for the potential and the nodal values. The reference density of the indirect formulations is computed with $N=1280,2560$ and extrapolated once.

Every formulation has order three in every quantity, and one extrapolation step gives order four (five for \fm{iD1}). The gain is largest, up to a factor $10^3$, for \fm{iD1}, \fm{dD1} and \fm{dN1}. It is small for the formulations with $\mathrm W_h$, whose e.o.c.\ has not settled at three for these values of $N$, and none for \fm{dD2} in the interior problem. The indirect second kind equations \fm{iD2} and \fm{iN1} have the smallest errors.

\begin{table}[htb]
\centering\footnotesize
\setlength{\tabcolsep}{5pt}
\begin{tabular}{lcccccccc}
\toprule
 & \multicolumn{8}{c}{exterior problem}\\
\cmidrule(lr){2-9}
 & \multicolumn{4}{c}{potential} & \multicolumn{4}{c}{nodal values}\\
\cmidrule(lr){2-5}\cmidrule(lr){6-9}
 & \multicolumn{2}{c}{plain} & \multicolumn{2}{c}{Extr.: 1st step} & \multicolumn{2}{c}{plain} & \multicolumn{2}{c}{Extr.: 1st step}\\
 & error & e.o.c. & error & e.o.c. & error & e.o.c. & error & e.o.c.\\
\midrule
iD1 & $8.43\mathrm{e}{-07}$ & 3.00 & $8.61\mathrm{e}{-10}$ & 4.95 & $2.78\mathrm{e}{-05}$ & 3.00 & $2.90\mathrm{e}{-08}$ & 4.87\\
iD2 & $2.03\mathrm{e}{-08}$ & 3.09 & $2.30\mathrm{e}{-09}$ & 4.05 & $2.50\mathrm{e}{-07}$ & 3.08 & $2.59\mathrm{e}{-08}$ & 4.03\\
iN1 & $4.28\mathrm{e}{-08}$ & 2.99 & $1.30\mathrm{e}{-09}$ & 3.99 & $4.17\mathrm{e}{-07}$ & 3.16 & $8.52\mathrm{e}{-08}$ & 4.05\\
iN2 & $5.89\mathrm{e}{-07}$ & 3.07 & $1.36\mathrm{e}{-07}$ & 4.00 & $4.02\mathrm{e}{-06}$ & 3.21 & $1.21\mathrm{e}{-06}$ & 4.01\\
dD1 & $2.98\mathrm{e}{-07}$ & 3.00 & $9.11\mathrm{e}{-10}$ & 4.51 & $5.50\mathrm{e}{-06}$ & 3.00 & $1.04\mathrm{e}{-08}$ & 4.71\\
dD2 & $8.04\mathrm{e}{-07}$ & 3.08 & $8.58\mathrm{e}{-08}$ & 4.02 & $6.19\mathrm{e}{-06}$ & 2.92 & $1.15\mathrm{e}{-06}$ & 4.01\\
dN1 & $6.96\mathrm{e}{-07}$ & 3.00 & $1.07\mathrm{e}{-09}$ & 4.14 & $2.56\mathrm{e}{-06}$ & 2.99 & $9.87\mathrm{e}{-09}$ & 3.96\\
dN2 & $2.84\mathrm{e}{-07}$ & 3.01 & $5.40\mathrm{e}{-09}$ & 4.00 & $1.81\mathrm{e}{-06}$ & 2.95 & $2.32\mathrm{e}{-07}$ & 4.01\\
\midrule
BW-D & $4.97\mathrm{e}{-08}$ & 3.01 & $1.48\mathrm{e}{-09}$ & 4.06 & $2.81\mathrm{e}{-07}$ & 3.00 & $1.49\mathrm{e}{-08}$ & 4.03\\
BW-N & $5.57\mathrm{e}{-07}$ & 3.04 & $5.09\mathrm{e}{-08}$ & 4.01 & $3.20\mathrm{e}{-06}$ & 3.02 & $5.63\mathrm{e}{-07}$ & 4.01\\
BM-D & $7.61\mathrm{e}{-07}$ & 3.08 & $8.03\mathrm{e}{-08}$ & 4.02 & $5.87\mathrm{e}{-06}$ & 2.91 & $1.13\mathrm{e}{-06}$ & 4.01\\
BM-N & $3.05\mathrm{e}{-07}$ & 3.00 & $7.12\mathrm{e}{-09}$ & 4.00 & $1.73\mathrm{e}{-06}$ & 2.97 & $1.86\mathrm{e}{-07}$ & 4.00\\
\bottomrule
\end{tabular}
\par\medskip
\begin{tabular}{lcccccccc}
\toprule
 & \multicolumn{8}{c}{interior problem}\\
\cmidrule(lr){2-9}
 & \multicolumn{4}{c}{potential} & \multicolumn{4}{c}{nodal values}\\
\cmidrule(lr){2-5}\cmidrule(lr){6-9}
 & \multicolumn{2}{c}{plain} & \multicolumn{2}{c}{Extr.: 1st step} & \multicolumn{2}{c}{plain} & \multicolumn{2}{c}{Extr.: 1st step}\\
 & error & e.o.c. & error & e.o.c. & error & e.o.c. & error & e.o.c.\\
\midrule
iD1 & $8.31\mathrm{e}{-07}$ & 3.00 & $1.43\mathrm{e}{-09}$ & 4.94 & $8.66\mathrm{e}{-06}$ & 3.00 & $1.65\mathrm{e}{-08}$ & 4.91\\
iD2 & $6.69\mathrm{e}{-08}$ & 3.08 & $6.88\mathrm{e}{-09}$ & 3.98 & $1.29\mathrm{e}{-07}$ & 3.05 & $2.59\mathrm{e}{-08}$ & 4.00\\
iN1 & $4.71\mathrm{e}{-08}$ & 3.06 & $2.76\mathrm{e}{-09}$ & 4.08 & $1.19\mathrm{e}{-06}$ & 3.05 & $5.85\mathrm{e}{-08}$ & 4.10\\
iN2 & $3.49\mathrm{e}{-07}$ & 3.41 & $1.35\mathrm{e}{-07}$ & 4.00 & $2.57\mathrm{e}{-06}$ & 3.02 & $7.42\mathrm{e}{-07}$ & 4.00\\
dD1 & $4.58\mathrm{e}{-07}$ & 2.99 & $5.28\mathrm{e}{-09}$ & 3.95 & $3.77\mathrm{e}{-06}$ & 3.00 & $2.36\mathrm{e}{-08}$ & 4.20\\
dD2 & $2.00\mathrm{e}{-07}$ & 4.15 & $2.89\mathrm{e}{-07}$ & 4.00 & $3.89\mathrm{e}{-06}$ & 2.89 & $1.57\mathrm{e}{-06}$ & 3.99\\
dN1 & $2.13\mathrm{e}{-07}$ & 3.01 & $3.65\mathrm{e}{-09}$ & 4.05 & $1.47\mathrm{e}{-06}$ & 2.99 & $2.04\mathrm{e}{-08}$ & 3.95\\
dN2 & $2.63\mathrm{e}{-07}$ & 3.37 & $8.89\mathrm{e}{-08}$ & 4.01 & $1.66\mathrm{e}{-06}$ & 3.10 & $4.38\mathrm{e}{-07}$ & 4.00\\
\bottomrule
\end{tabular}

\caption[All the formulations]{All the formulations. Kite, $k=3$, $a=1$, $N=640$: error and e.o.c.\ (from $N=320$) of the potential and of the nodal values, plain and after one Richardson step (combining $N=320$ and $640$; its e.o.c.\ uses the extrapolated values from $N=160$ and $320$). The nodal values of the indirect formulations are compared with a reference density (one Richardson step of $N=1280$ and $2560$). Top: exterior problems. Bottom: interior problems. The combined formulations are for exterior problems only, with $\alpha=k$. Script \texttt{expSummary}.}
\label{tab:num:summary}
\end{table}

\begin{figure}[htb]
\centering
\includegraphics[width=\textwidth]{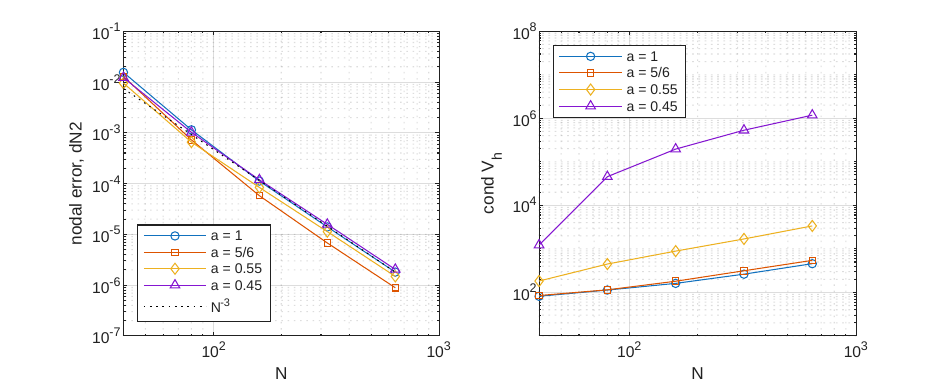}
\caption[The mixing parameter: errors and condition numbers]{The mixing parameter. Kite, $k=3$, exterior problems, $N=40,80,\ldots,640$. Left: error of the nodal values of \fm{dN2} (Neumann problem). Right: condition number of $\mathrm V_h$ in \fm{iD1} (Dirichlet problem). The case $a=\frac12$ is in Table \ref{tab:num:mixing}. Script \texttt{expMixing('as',[1 5/6 0.55 0.45],'Nbad',[])}.}
\label{fig:num:mixing}
\end{figure}

\paragraph{The mixing parameter.} The analysis holds for $a\in(\frac12,1]$, and Remark \ref{rem:stab:a} shows that the restriction is genuine. The stability of the single layer and of the hypersingular equations rests on the function $F(a,\cdot)$ of \eqref{eq:Fax}, which is positive on $[-\frac12,\frac12]$ if and only if $a>\frac12$ (Appendix \ref{app:F}). This positivity is what gives the inf-sup conditions for the single layer and hypersingular formulations, at least with the technique of Section \ref{sec:stab}. There are three regimes. For $a\in(\frac12,1]$ the method is stable. For $a=\frac12$ and $N$ even the test spaces lose a dimension, and the matrices $\mathrm V_h$ and $\mathrm W_h$ are singular. For $a<\frac12$ the function $F(a,\cdot)$ has a zero $x_0$, and the inf-sup constant of the discrete model form tends to zero in $H^s$, $s\in(-1,-\frac12)$, and in $H^{-1}$ it is small whenever $Nx_0$ is close to an integer; moreover, $g_a$ vanishes as well (Remark \ref{rem:stab:a}). For the model operator on the circle, $\mathrm V_h$ is circulant, with eigenvalue $N$ for the constant mode and of the order of $\operatorname{dist}(Nx_0,\Z)/N$ for the mode closest to $Nx_0$, so that $\kappa(\mathrm V_h)\gtrsim N^2/\operatorname{dist}(Nx_0,\Z)$. The growth of $\kappa(\mathrm V_h)$ in Table \ref{tab:num:mixing}, between $N^2$ and $N^3$ with peaks at $N=126,252,504$, against less than $N$ for $a=1$, is of this form. Figure \ref{fig:num:mixing} and Table \ref{tab:num:mixing} show the three regimes on the exterior problems. They give the condition number of $\mathrm V_h$ in \fm{iD1}, for the Dirichlet problem, and the nodal values of \fm{dN2}, for the Neumann problem.

For $a\in(\frac12,1]$ the method behaves as proved. The order is three for every $a$, and the choice $a=\frac56$ is slightly better than $a=1$. The constants grow as $a\to\frac12$. At $N=640$ the condition number of $\mathrm V_h$ for $a=0.55$ is seven times that for $a=1$. The ratio grows with $N$ toward $7.6$, the quotient of the constants $c_a'$ of Proposition \ref{prop:Fpositive} for the two values of $a$.

For $a=\frac12$ the matrices are singular up to rounding whenever $N$ is even, with condition numbers of order $10^{18}$, and the nodal values do not converge. For the only odd $N$ of the table, $N=63$, the system is solvable and accurate, although $\kappa(\mathrm V_h)$ is already about $500$ times larger than for $a=1$, since $F(\frac12,\cdot)$ nearly vanishes at the highest frequency: $F(\frac12,\frac{31}{63})\approx10^{-3}$. The potential away from the curve converges in every case. The reason is that the null mode is the highest frequency, $\sumN i(-1)^i\delta_i$, and its potential is negligible there.

For $a=0.45$ the condition number of $\mathrm V_h$ grows by a factor of a thousand between $N=40$ and $N=640$, against six for $a=1$, while the errors of smooth solutions still decrease with order three, since the unstable mode is a single high frequency.

\begin{table}[htb]
\centering\footnotesize
\setlength{\tabcolsep}{4pt}
\resizebox{\textwidth}{!}{
\begin{tabular}{rccccccccc}
\toprule
$N$ & \multicolumn{3}{c}{$a=1$} & \multicolumn{3}{c}{$a=1/2$} & \multicolumn{3}{c}{$a=0.45$}\\
 & potential & nodal & $\kappa(\mathrm V_h)$ & potential & nodal & $\kappa(\mathrm V_h)$ & potential & nodal & $\kappa(\mathrm V_h)$\\
\midrule
40 & $3.7\mathrm{e}{-03}$ & $1.5\mathrm{e}{-02}$ & $8.1\mathrm{e}{+01}$ & $1.1\mathrm{e}{-03}$ & $3.8\mathrm{e}{-01}$ & $9.9\mathrm{e}{+17}$ & $1.2\mathrm{e}{-03}$ & $1.2\mathrm{e}{-02}$ & $1.3\mathrm{e}{+03}$\\
63 & $9.1\mathrm{e}{-04}$ & $2.7\mathrm{e}{-03}$ & $8.8\mathrm{e}{+01}$ & $2.2\mathrm{e}{-04}$ & $2.0\mathrm{e}{-03}$ & $4.8\mathrm{e}{+04}$ & $2.7\mathrm{e}{-04}$ & $3.1\mathrm{e}{-03}$ & $3.6\mathrm{e}{+04}$\\
80 & $4.4\mathrm{e}{-04}$ & $1.1\mathrm{e}{-03}$ & $1.1\mathrm{e}{+02}$ & $1.1\mathrm{e}{-04}$ & $1.9\mathrm{e}{-01}$ & $1.8\mathrm{e}{+18}$ & $1.3\mathrm{e}{-04}$ & $1.0\mathrm{e}{-03}$ & $4.6\mathrm{e}{+04}$\\
126 & $1.1\mathrm{e}{-04}$ & $2.5\mathrm{e}{-04}$ & $1.4\mathrm{e}{+02}$ & $2.7\mathrm{e}{-05}$ & $2.2\mathrm{e}{-01}$ & $5.1\mathrm{e}{+17}$ & $3.2\mathrm{e}{-05}$ & $2.4\mathrm{e}{-04}$ & $4.2\mathrm{e}{+05}$\\
160 & $5.4\mathrm{e}{-05}$ & $1.1\mathrm{e}{-04}$ & $1.5\mathrm{e}{+02}$ & $1.3\mathrm{e}{-05}$ & $3.3\mathrm{e}{-01}$ & $1.2\mathrm{e}{+18}$ & $1.5\mathrm{e}{-05}$ & $1.2\mathrm{e}{-04}$ & $2.0\mathrm{e}{+05}$\\
252 & $1.4\mathrm{e}{-05}$ & $2.8\mathrm{e}{-05}$ & $2.1\mathrm{e}{+02}$ & $3.3\mathrm{e}{-06}$ & $1.5\mathrm{e}{-01}$ & $5.4\mathrm{e}{+17}$ & $3.9\mathrm{e}{-06}$ & $3.2\mathrm{e}{-05}$ & $5.9\mathrm{e}{+06}$\\
320 & $6.7\mathrm{e}{-06}$ & $1.4\mathrm{e}{-05}$ & $2.3\mathrm{e}{+02}$ & $1.6\mathrm{e}{-06}$ & $1.7\mathrm{e}{+00}$ & $3.7\mathrm{e}{+18}$ & $1.9\mathrm{e}{-06}$ & $1.6\mathrm{e}{-05}$ & $5.3\mathrm{e}{+05}$\\
504 & $1.7\mathrm{e}{-06}$ & $3.7\mathrm{e}{-06}$ & $3.8\mathrm{e}{+02}$ & $4.2\mathrm{e}{-07}$ & $2.4\mathrm{e}{-01}$ & $1.3\mathrm{e}{+18}$ & $4.9\mathrm{e}{-07}$ & $4.1\mathrm{e}{-06}$ & $4.0\mathrm{e}{+06}$\\
640 & $8.4\mathrm{e}{-07}$ & $1.8\mathrm{e}{-06}$ & $4.5\mathrm{e}{+02}$ & $2.0\mathrm{e}{-07}$ & $1.7\mathrm{e}{+00}$ & $1.4\mathrm{e}{+18}$ & $2.4\mathrm{e}{-07}$ & $2.0\mathrm{e}{-06}$ & $1.2\mathrm{e}{+06}$\\
\bottomrule
\end{tabular}
}
\caption[The mixing parameter at and below $\frac12$]{The mixing parameter at and below $\frac12$. Kite, $k=3$, exterior problems: error of the potential and condition number of $\mathrm V_h$ (1-norm estimate) in \fm{iD1}, Dirichlet problem, and error of the nodal values in \fm{dN2}, Neumann problem. For $a=\frac12$ the only odd value, $N=63$, is the only one with a nonsingular matrix. Script \texttt{expMixing('as',[1 0.5 0.45])}.}
\label{tab:num:mixing}
\end{table}

\paragraph{The special value $a^*$.} Section \ref{sec:cons:tools} singles out the value $a^*=0.7705\ldots$ of the mixing parameter, see \eqref{eq:astar}, which removes the term in $\DD^2$ of $\mathrm P_\VV$. Table \ref{tab:num:astar} tests it on the single layer equation \fm{iD1}. Part (a) is the exterior Laplace problem on the kite, with exact solution $U(\bs z)=(z_1-0.8)/|\bs z-\bs z_0|^2$, $\bs z_0=(0.8,0.1)$, and the same observation points as for the Helmholtz problems. The matrix $\mathrm V_h$ of the Laplace equation is augmented with the constants, which is the usual modification for this equation. The order is three for $a=1$ and $a=\frac56$, and five for $a=a^*$, as predicted. Part (b) is the Helmholtz problem for several wave numbers. For each $k$, $a_{\min}$ is the value of $a\in[0.55,1]$ that minimizes the error of the potential. It approaches $a^*$ as $k\to0$. It does not depend on $N$, because it minimizes the coefficient of $h^3$ in the error expansion, which is an affine function of $a$. For $k=0.05$ the error for $a=a^*$ is three hundred to five hundred times smaller than for $a=1$, while for $k=3$ the gain is less than a factor of two.

\begin{table}[htb]
\centering\footnotesize
\textup{(a)} Laplace equation\\[1mm]
\begin{tabular}{rccc}
\toprule
 $N$ & $a=1$ & $a=\frac56$ & $a=a^*$\\
\midrule
40 & $3.80\mathrm{e}{-05}$ & $1.03\mathrm{e}{-05}$ & $8.37\mathrm{e}{-07}$\\
80 & $4.75\mathrm{e}{-06}$ (3.00) & $1.30\mathrm{e}{-06}$ (2.99) & $2.38\mathrm{e}{-08}$ (5.14)\\
160 & $5.94\mathrm{e}{-07}$ (3.00) & $1.63\mathrm{e}{-07}$ (3.00) & $7.30\mathrm{e}{-10}$ (5.03)\\
320 & $7.43\mathrm{e}{-08}$ (3.00) & $2.03\mathrm{e}{-08}$ (3.00) & $2.27\mathrm{e}{-11}$ (5.01)\\
640 & $9.29\mathrm{e}{-09}$ (3.00) & $2.54\mathrm{e}{-09}$ (3.00) & $7.08\mathrm{e}{-13}$ (5.00)\\
\bottomrule
\end{tabular}

\bigskip
\textup{(b)} Helmholtz equation\\[1mm]
\begin{tabular}{rcccccccc}
\toprule
 & \multicolumn{4}{c}{$N=160$} & \multicolumn{4}{c}{$N=320$}\\
\cmidrule(lr){2-5}\cmidrule(lr){6-9}
 $k$ & $a_{\min}$ & $a=1$ & $a=a^*$ & $a=a_{\min}$ & $a_{\min}$ & $a=1$ & $a=a^*$ & $a=a_{\min}$\\
\midrule
3 & $0.5613$ & $5.42\mathrm{e}{-05}$ & $3.00\mathrm{e}{-05}$ & $1.03\mathrm{e}{-05}$ & $0.5611$ & $6.75\mathrm{e}{-06}$ & $3.73\mathrm{e}{-06}$ & $1.28\mathrm{e}{-06}$\\
1 & $0.7269$ & $1.84\mathrm{e}{-06}$ & $4.48\mathrm{e}{-07}$ & $3.42\mathrm{e}{-07}$ & $0.7272$ & $2.30\mathrm{e}{-07}$ & $5.59\mathrm{e}{-08}$ & $4.29\mathrm{e}{-08}$\\
0.5 & $0.7545$ & $7.98\mathrm{e}{-07}$ & $7.53\mathrm{e}{-08}$ & $4.13\mathrm{e}{-08}$ & $0.7546$ & $9.97\mathrm{e}{-08}$ & $9.32\mathrm{e}{-09}$ & $5.17\mathrm{e}{-09}$\\
0.2 & $0.7675$ & $5.55\mathrm{e}{-07}$ & $1.13\mathrm{e}{-08}$ & $6.47\mathrm{e}{-09}$ & $0.7675$ & $6.93\mathrm{e}{-08}$ & $1.33\mathrm{e}{-09}$ & $8.30\mathrm{e}{-10}$\\
0.05 & $0.7701$ & $4.70\mathrm{e}{-07}$ & $1.53\mathrm{e}{-09}$ & $6.27\mathrm{e}{-10}$ & $0.7703$ & $5.87\mathrm{e}{-08}$ & $1.08\mathrm{e}{-10}$ & $5.42\mathrm{e}{-11}$\\
\bottomrule
\end{tabular}

\caption[The special value $a^*$]{The special value $a^*=0.7705\ldots$ Kite, exterior Dirichlet problem, single layer equation \fm{iD1}. (a) Laplace equation: error of the potential (e.o.c.) for $a=1$, $\frac56$ and $a^*$. (b) Helmholtz equation, $N=160$ and $320$: the minimizer $a_{\min}$ of the error of the potential over $a\in[0.55,1]$, and the errors for $a=1$, $a^*$ and $a_{\min}$. Script \texttt{astar\_table}.}
\label{tab:num:astar}
\end{table}

\paragraph{Robin problems.} Table \ref{tab:num:robin} shows the three Robin systems \fm{R1}, \fm{R2} and \fm{BM-R}, that is, the systems of Table \ref{tab:varsystems}, for the exterior problem with $\mu_\Gamma\equiv1$. In \fm{BM-R} the coupling constant is the parametrized one of Remark \ref{rem:weighted}, $\alpha=k$. Besides the potential, we measure the error of the nodal values of the unknown each system delivers: $p=\partial_\nu U/\mu_\Gamma$ for \fm{R1}, and $U$ for \fm{R2} and \fm{BM-R}. The three systems are of order three, as Theorems \ref{th:helm} and \ref{th:helm:comb} predict. The orders are the same with $\mu_\Gamma\equiv\imath k$ and with $a=\frac56$.

\begin{table}[ht]
\centering\small
\setlength{\tabcolsep}{3.5pt}
\begin{tabular}{lcccccc}
\toprule
 & \multicolumn{2}{c}{\fm{R1}} & \multicolumn{2}{c}{\fm{R2}} & \multicolumn{2}{c}{\fm{BM-R}, $\alpha=k$}\\
$N$ & potential & nodal & potential & nodal & potential & nodal\\
\midrule
40 & 3.21e-03 & 1.31e-02 & 3.59e-03 & 2.02e-02 & 3.57e-03 & 1.85e-02\\
80 & 3.77e-04 (3.09) & 1.31e-03 (3.32) & 2.91e-04 (3.63) & 1.40e-03 (3.85) & 3.06e-04 (3.55) & 1.11e-03 (4.06)\\
160 & 4.66e-05 (3.01) & 1.83e-04 (2.84) & 3.00e-05 (3.28) & 1.26e-04 (3.48) & 3.34e-05 (3.20) & 1.05e-04 (3.40)\\
320 & 5.82e-06 (3.00) & 2.07e-05 (3.15) & 3.50e-06 (3.10) & 1.40e-05 (3.17) & 3.98e-06 (3.07) & 1.12e-05 (3.23)\\
640 & 7.28e-07 (3.00) & 2.60e-06 (2.99) & 4.28e-07 (3.03) & 1.67e-06 (3.07) & 4.89e-07 (3.02) & 1.45e-06 (2.95)\\
\bottomrule
\end{tabular}
\caption[Robin formulations]{Robin formulations with $\mu_\Gamma\equiv1$: kite, $k=3$, $a=1$, exterior problem; maximum error of the potential and of the nodal values ($\partial_\nu U/\mu_\Gamma$ in \fm{R1}, $U$ in \fm{R2} and \fm{BM-R}), with e.o.c. in parentheses. Script \texttt{expRobin}.}\label{tab:num:robin}
\end{table}

\paragraph{Variable coefficients.} In the classical combined formulations the coupling function is constant, $\alpha_\Gamma\equiv k$, but the parametrized coefficient $\alpha=|\mathbf x'|\,k$ is not. These formulations therefore test the rules of Section \ref{sec:method:eqs} for terms with a variable coefficient. With these rules, \fm{BW-N} and \fm{BM-N} are of order three (Table \ref{tab:num:robin:comb}). In \fm{BM-N}, rule (iv), which uses only the matrices of the weighted formulation, and the variant that evaluates $\alpha$ at the observation nodes, inside the averages of $\mathrm K_h$ and $\mathrm V_h$,
\[
(\alpha\mathrm A)_h:=\mathrm P_{a,+}\Dg{\alpha}^+\mathrm A_h^++\mathrm P_{a,-}\Dg{\alpha}^-\mathrm A_h^-,\qquad\Dg{\alpha}^\pm:=\mathrm{diag}\big(\alpha(t_i\pm\tfrac h6)\big),\qquad \mathrm A=\mathrm K,\mathrm V,
\]
where $\mathrm A_h^\pm$ are the matrices of evaluations at the $\bs x_i^\pm$ from which $\mathrm A_h=\mathrm P_{a,+}\mathrm A_h^++\mathrm P_{a,-}\mathrm A_h^-$ is built \eqref{eq:Ppm}, give errors that agree to within $1\%$. The same happens in \fm{BM-D}, where the coefficient is $(\imath\alpha)^{-1}$: the variant and rule (iv) give $4.50\mathrm{e}{-07}$ and $4.53\mathrm{e}{-07}$ for the potential at $N=640$, both of order three (script \texttt{expBMDclassical}). Placing the coefficient elsewhere loses accuracy:
\begin{enumerate}[label=\textup{(\roman*)},ref=\textup{(\roman*)}]
\item in \fm{BW-N}, sampling the coefficient of the identity at the breakpoints $t_{j-1/2}$ instead of at the nodes, that is, $h\mathrm M_b\Qm[\alpha]'_h$, with $[\alpha]'_h:=\mathrm{diag}(\alpha(t_{j-1/2}))$, instead of $h\mathrm M_b\Dg{\alpha}\Qm$ as in \eqref{eq:idmu}, gives order one;
\item in \fm{BM-N}, applying the coefficient of $\bs\alpha\KK$ after the average, $\Dg{\alpha}\mathrm K_h$, while the identity keeps \eqref{eq:idmu}, gives an e.o.c.\ that decreases towards two ($2.50$ at $N=640$).
\end{enumerate}

\begin{table}[ht]
\centering\small
\begin{tabular}{lccccc}
\toprule
 & \multicolumn{2}{c}{\fm{BW-N}} & \multicolumn{3}{c}{\fm{BM-N}}\\
$N$ & potential & \emph{breakpoints} & $(\alpha\mathrm K)_h$ & rule (iv) & \emph{outside}\\
\midrule
40 & 1.28e-03 & 8.92e-03 & 1.61e-03 & 1.62e-03 & 1.56e-03\\
80 & 1.34e-04 (3.25) & 4.22e-03 (1.08) & 1.70e-04 (3.25) & 1.71e-04 (3.24) & 1.55e-04 (3.33)\\
160 & 1.55e-05 (3.11) & 2.06e-03 (1.03) & 1.98e-05 (3.10) & 1.99e-05 (3.10) & 1.70e-05 (3.19)\\
320 & 1.88e-06 (3.05) & 1.02e-03 (1.02) & 2.39e-06 (3.05) & 2.41e-06 (3.04) & 2.46e-06 (2.79)\\
640 & 2.31e-07 (3.02) & 5.06e-04 (1.01) & 2.95e-07 (3.02) & 2.97e-07 (3.02) & 4.36e-07 (2.50)\\
\bottomrule
\end{tabular}
\caption[Classical combined formulations]{Classical combined formulations with $\alpha_\Gamma\equiv k$: kite, $k=3$, $a=1$, exterior Neumann problem; maximum error of the potential, with e.o.c. in parentheses. The columns \emph{breakpoints} and \emph{outside} are the wrong placements of the coefficient described in the text. Script \texttt{expRobin}.}\label{tab:num:robin:comb}
\end{table}

\paragraph{Conditioning.} Table \ref{tab:num:condition} gives the condition numbers, in the $2$-norm, of the matrices of \fm{iD1}, \fm{iN2}, \fm{iD2}, \fm{iN1} and \fm{BW-D}. Those of $\mathrm V_h$ and $\mathrm W_h$ grow like $N$, as for any discretization of an operator of order $\pm1$; those of the second kind and combined systems are bounded.

\begin{table}[htb]
\centering\footnotesize
\begin{tabular}{rccccc}
\toprule
 $N$ & $\kappa(\mathrm V_h)$ & $\kappa(\mathrm W_h)$ & $\kappa(\frac12\mathrm M_b+\mathrm K_h\mathrm Q)$ & $\kappa(-\frac12\mathrm M_b+\mathrm Q\mathrm J_h)$ & $\kappa(\mathrm{BW\text{-}D})$\\
\midrule
40 & $2.48\mathrm{e}{+01}$ & $1.64\mathrm{e}{+01}$ & $1.50\mathrm{e}{+01}$ & $2.70\mathrm{e}{+01}$ & $9.87\mathrm{e}{+00}$\\
80 & $2.57\mathrm{e}{+01}$ & $2.46\mathrm{e}{+01}$ & $1.49\mathrm{e}{+01}$ & $2.66\mathrm{e}{+01}$ & $9.85\mathrm{e}{+00}$\\
160 & $4.17\mathrm{e}{+01}$ & $4.94\mathrm{e}{+01}$ & $1.49\mathrm{e}{+01}$ & $2.65\mathrm{e}{+01}$ & $9.84\mathrm{e}{+00}$\\
320 & $8.36\mathrm{e}{+01}$ & $9.88\mathrm{e}{+01}$ & $1.49\mathrm{e}{+01}$ & $2.65\mathrm{e}{+01}$ & $9.84\mathrm{e}{+00}$\\
640 & $1.67\mathrm{e}{+02}$ & $1.98\mathrm{e}{+02}$ & $1.49\mathrm{e}{+01}$ & $2.65\mathrm{e}{+01}$ & $9.84\mathrm{e}{+00}$\\
\bottomrule
\end{tabular}

\caption[Conditioning]{Conditioning. Kite, $k=3$, $a=1$: condition numbers in the $2$-norm of the matrices of \fm{iD1}, \fm{iN2}, \fm{iD2}, \fm{iN1} and \fm{BW-D} with $\alpha=k$. Script \texttt{expCondition}.}
\label{tab:num:condition}
\end{table}

\paragraph{Discrete Calder\'on products.} The whole discretization is compatible with the composition of operators, and this paragraph illustrates it. The projections \eqref{eq:dataproj} turn the output of one matrix into an element of the trial space that the next matrix expects. Since $\mathrm W_h\bs f_h$ approximates $h\Qm\avg{\WW f_h}$, the vector $\mathrm M_b^{-1}\mathrm W_h\bs f_h$ holds the coefficients of the element of $T_h$ that represents $\WW f_h$. In the same way, $\mathrm M_b^{-1}\mathrm V_h\bs\eta_h$ holds those of the element of $S_h$ that represents $\VV\eta_h$. Hence the matrices
\[
\mathrm C_S:=\mathrm M_b^{-1}\mathrm V_h\mathrm M_b^{-1}\mathrm W_h,\qquad
\mathrm C_T:=\mathrm M_b^{-1}\mathrm W_h\mathrm M_b^{-1}\mathrm V_h
\]
are discretizations of $\VV\WW$ and $\WW\VV$. By \eqref{eq:CalderonGamma},
\[
\VV\WW=\tfrac14\II-\KK^2,\qquad \WW\VV=\tfrac14\II-(\KK^\top)^2,
\]
two operators of the second kind. This is the principle of Calder\'on preconditioning, and deltaBEM reproduces it with the matrices it already has. For $k=3$ and $a=1$ the condition numbers of $\mathrm C_S$ and $\mathrm C_T$ are $14.2$ for every $N\ge80$ (Table \ref{tab:num:calderon}), whereas those of $\mathrm V_h$ and $\mathrm W_h$ grow like $N$ (Table \ref{tab:num:condition}). The same holds for $a=\frac56$ and $a=0.55$, with the same values. The product $\mathrm V_h\mathrm W_h$ without the matrices $\mathrm M_b$ is also bounded, but its condition number is $398$ for $a=0.55$.

\begin{figure}[htb]
\centering
\begin{tikzpicture}
\begin{groupplot}[group style={group size=2 by 2, horizontal sep=1.6cm, vertical sep=2.cm},
  scale only axis, width=5.8cm, height=4.2cm, enlargelimits=false, axis on top,
  xlabel={$\mathrm{Re}\,\lambda$}, ylabel={$\mathrm{Im}\,\lambda$},
  tick label style={font=\scriptsize}, label style={font=\footnotesize}, title style={font=\footnotesize},
  scaled x ticks=false, xticklabel style={/pgf/number format/1000 sep={}}]
\nextgroupplot[title={$h^{-1}\mathrm M_b^{-1}\mathrm W_h$, $a=1$}, xmin=-300, xmax=2900, ymin=-460, ymax=460, xtick={0,1000,2000}, ytick={-400,-200,0,200,400}, legend style={font=\scriptsize, at={(0.97,0.97)}, anchor=north east}]
\addplot[forget plot] graphics[xmin=-300, xmax=2900, ymin=-460, ymax=460]{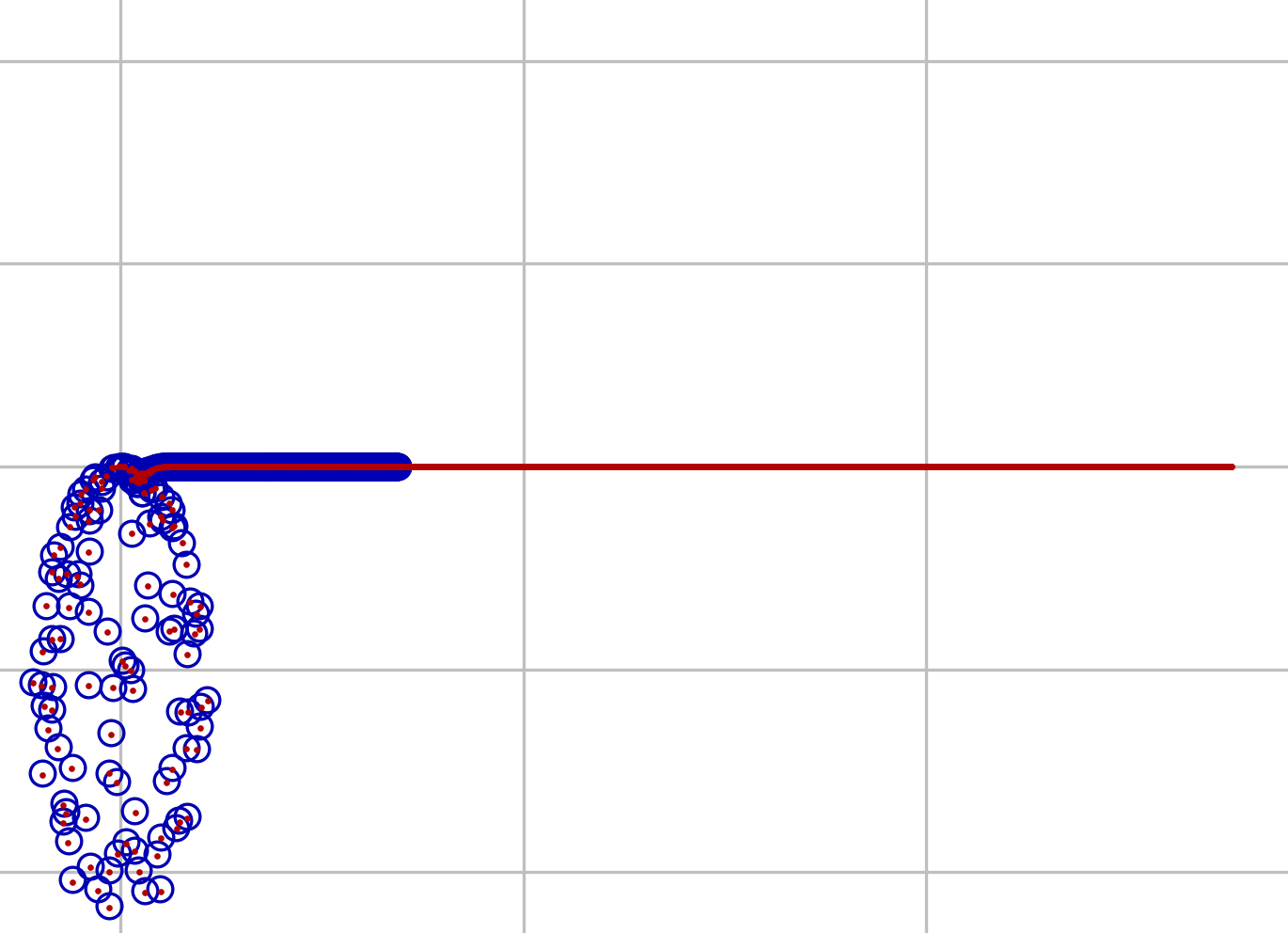};
\addlegendimage{only marks, mark=o, mark size=1.6pt, blue!70!black}\addlegendentry{$N=640$}
\addlegendimage{only marks, mark=*, mark size=0.8pt, red!70!black}\addlegendentry{$N=2560$}
\nextgroupplot[title={$\mathrm C_S$, $a=1$}, xmin=-0.05, xmax=0.62, ymin=-0.32, ymax=0.32, xtick={0,0.2,0.4,0.6}, ytick={-0.2,0,0.2}]
\addplot[forget plot] graphics[xmin=-0.05, xmax=0.62, ymin=-0.32, ymax=0.32]{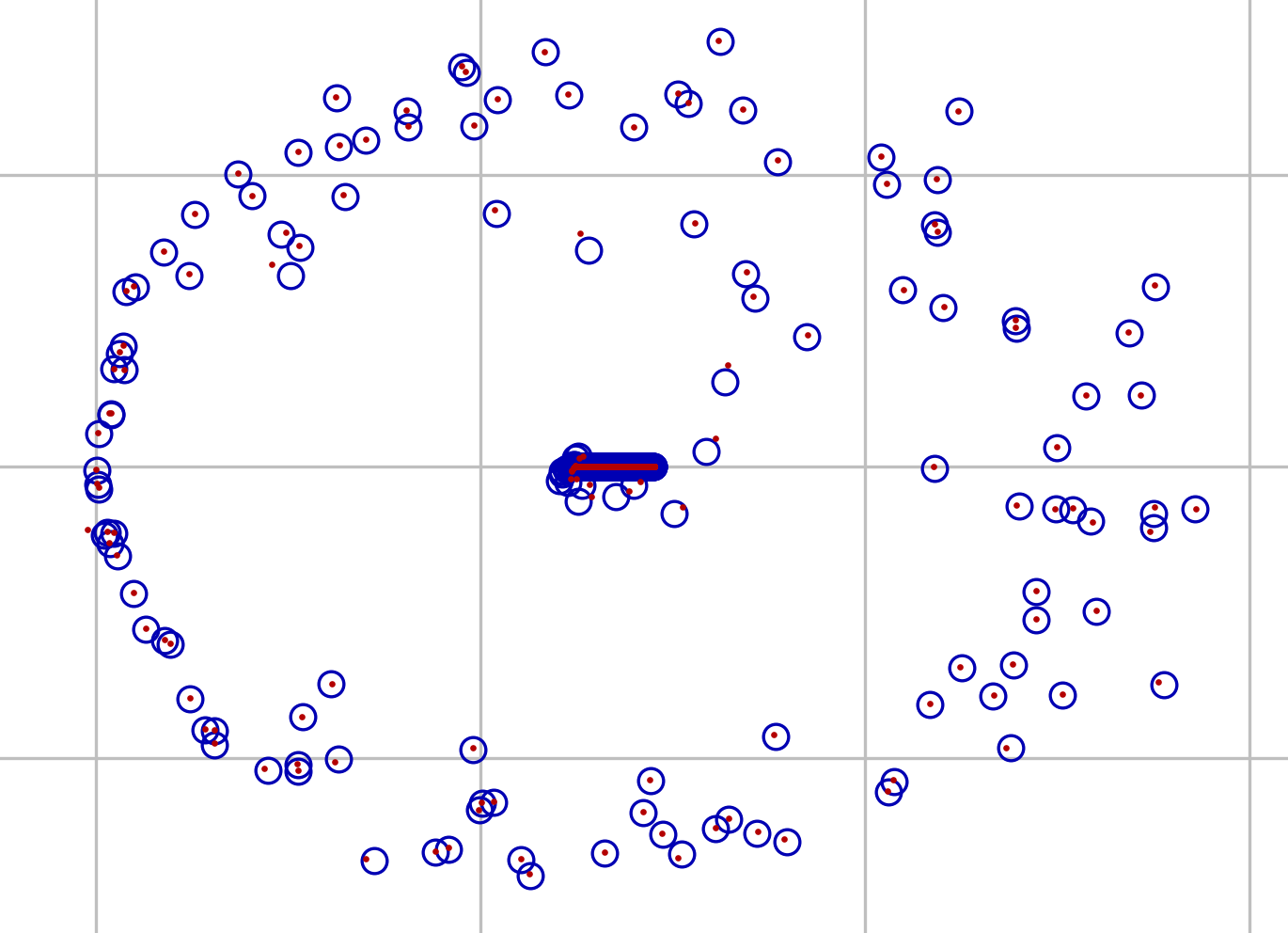};
\addplot[only marks, mark=+, mark size=4pt, thick, black] coordinates {(0.25,0)};
\nextgroupplot[title={$h^{-1}\mathrm M_b^{-1}\mathrm W_h$, $a=\frac56$}, xmin=-300, xmax=2900, ymin=-460, ymax=460, xtick={0,1000,2000}, ytick={-400,-200,0,200,400}]
\addplot[forget plot] graphics[xmin=-300, xmax=2900, ymin=-460, ymax=460]{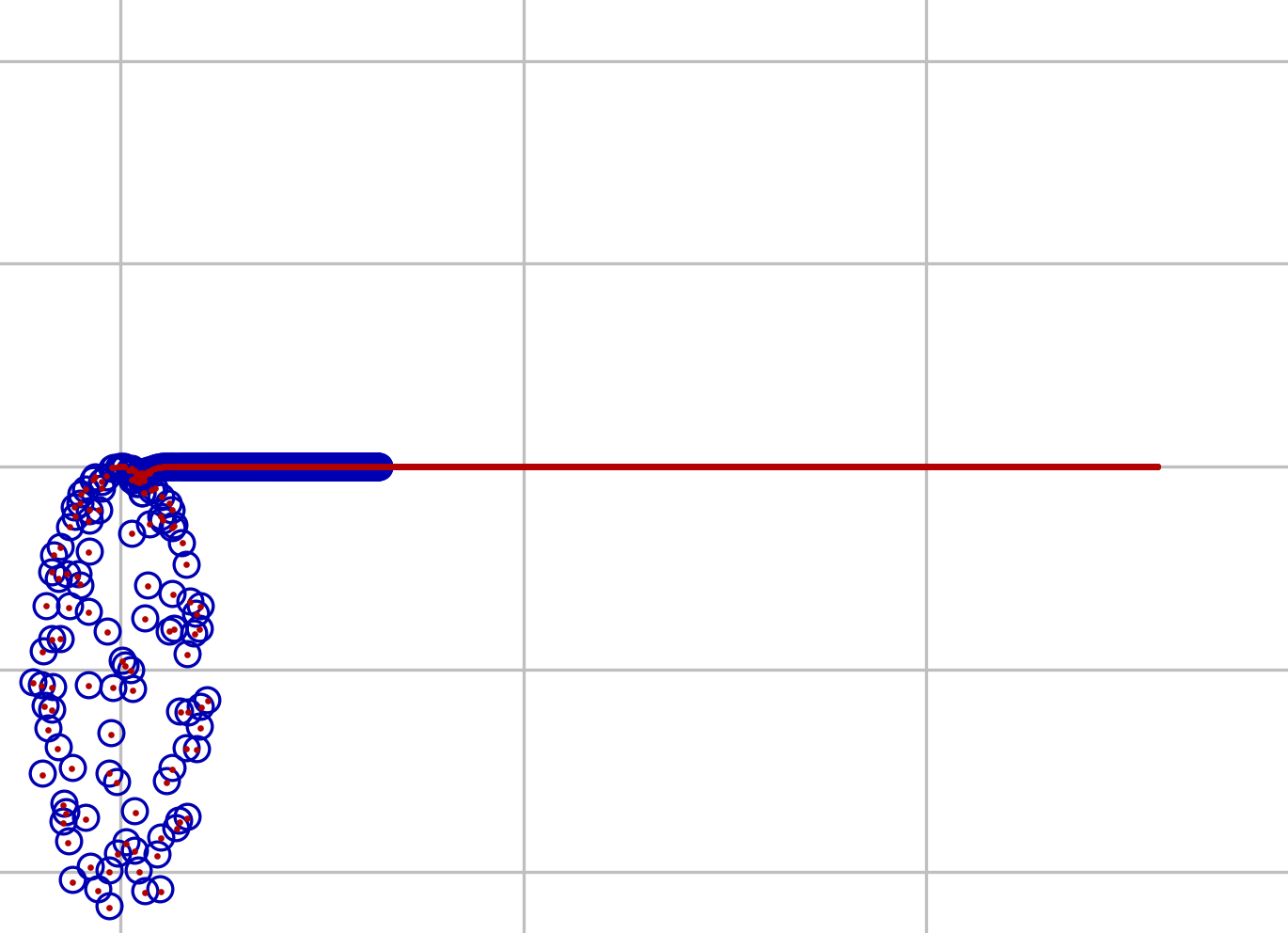};
\nextgroupplot[title={$\mathrm C_S$, $a=\frac56$}, xmin=-0.05, xmax=0.62, ymin=-0.32, ymax=0.32, xtick={0,0.2,0.4,0.6}, ytick={-0.2,0,0.2}]
\addplot[forget plot] graphics[xmin=-0.05, xmax=0.62, ymin=-0.32, ymax=0.32]{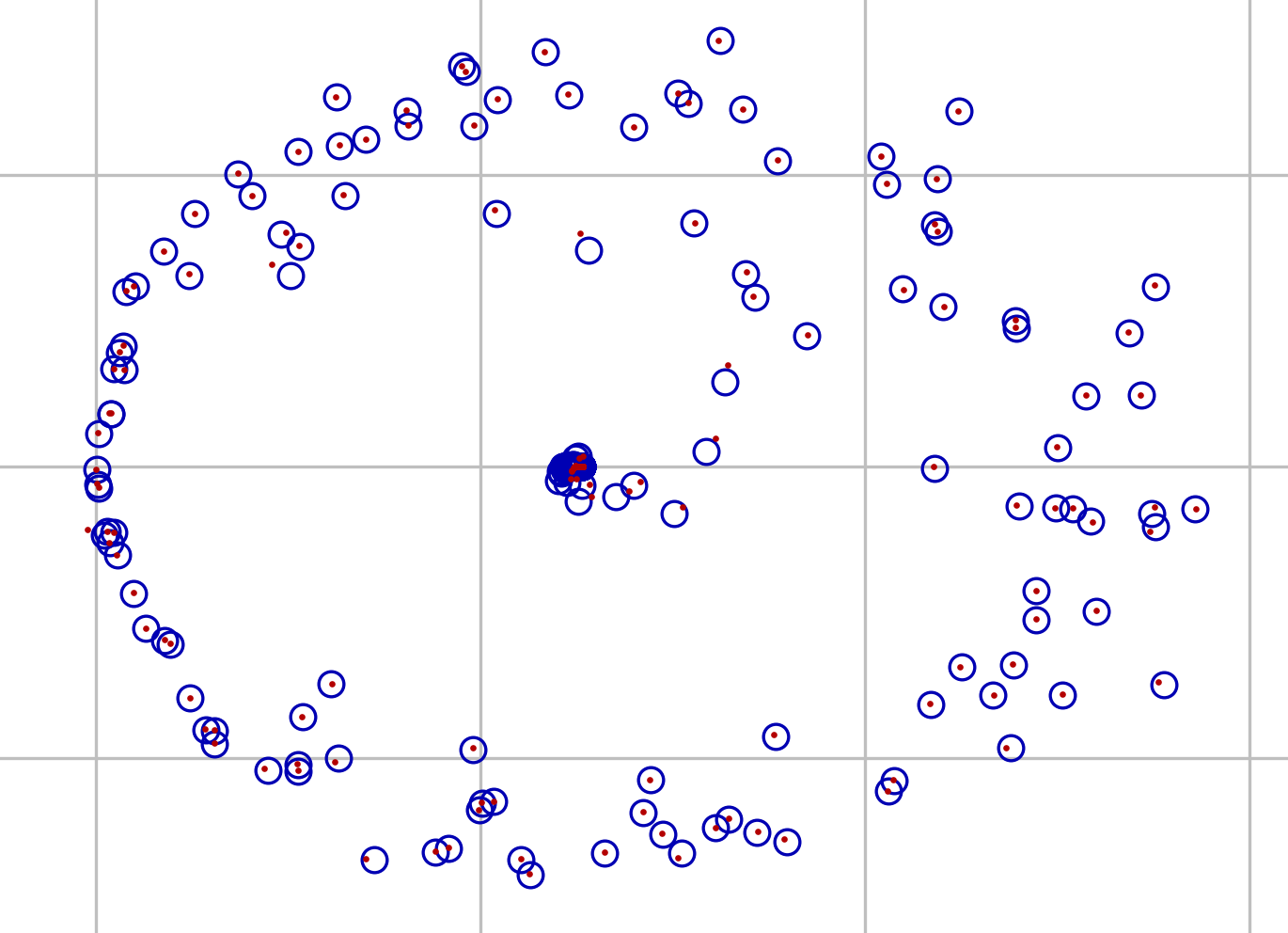};
\addplot[only marks, mark=+, mark size=4pt, thick, black] coordinates {(0.25,0)};
\end{groupplot}
\end{tikzpicture}
\caption[Eigenvalues of the hypersingular and preconditioned matrices]{Eigenvalues of the hypersingular matrix, normalized as $h^{-1}\mathrm M_b^{-1}\mathrm W_h$ (left), and of the preconditioned matrix $\mathrm C_S=\mathrm M_b^{-1}\mathrm V_h\mathrm M_b^{-1}\mathrm W_h$ (right), which has the same eigenvalues as $\mathrm C_T$. Kite, $k=30$, $a=1$ (top) and $a=\frac56$ (bottom), $N=640$ (circles) and $N=2560$ (dots). The cross marks $\frac14$. Note the different scales. Data: \texttt{figures/eigW\_k30\_*.dat} and \texttt{figures/eigCS\_k30\_*.dat}, scripts \texttt{eigW} and \texttt{calderon\_product} (\texttt{Test/Experiments\_Helmholtz} of \cite{deltaBEM2027}).}
\label{fig:num:calderon}
\end{figure}

The two matrices $\mathrm C_S$ and $\mathrm C_T$ have the same eigenvalues, which are shown in Figure \ref{fig:num:calderon}. The figure is for $k=30$, with $N=640$ and $N=2560$, and $a=1$ and $a=\frac56$. The left panels show, for comparison, the eigenvalues of $h^{-1}\mathrm M_b^{-1}\mathrm W_h$, the hypersingular matrix in the normalization of function values. They spread along the real axis up to $690$ for $N=640$ and up to $2760$ for $N=2560$, that is, proportionally to $N$. The eigenvalues of $\mathrm C_S$, in the right panels, do not move with $N$, and they accumulate at $\frac14$. This is the behavior of the continuous operator. Since $\KK$ is compact, $\frac14$ is the only accumulation point of the spectrum of $\frac14\II-\KK^2$. For $a=1$, the fraction of eigenvalues of $\mathrm C_S$ at a distance less than $10^{-3}$ from $\frac14$ grows from $6\%$ for $N=640$ to $14\%$ for $N=2560$. A cloud of eigenvalues does not depend on $N$. They approximate isolated eigenvalues of $\frac14\II-\KK^2$, and there are more of them for larger $k$. The other eigenvalues lie on a real segment with one end at $\frac14$. Its other end depends on $a$ but not on $k$: it is $0.29$ for $a=1$, $0.253$ for $a=\frac56$, where the segment almost reduces to a point, and $0.056$ for $a=0.55$ (not shown), both for $k=3$ and for $k=30$. As $a$ approaches $\frac12$ the segment approaches the origin, in agreement with Remark \ref{rem:stab:a}. This distribution of the eigenvalues is not proved here. The discrete operators do not converge in norm to the continuous ones, so the usual arguments of spectral approximation do not apply. It is not entirely unexpected, though. For the model operators all the matrices are diagonal in the central Fourier coefficients (Section \ref{sec:stab}), and the eigenvalues of the discrete product are the values at $x=nh$ of a function that depends only on $a$ and equals $\frac14$ at $x=0$. The segment is presumably its range: its endpoints are the same for the kite, the ellipse and the flower of the repository, and for $k=0.5$ and $k=3$.

The matrices $\mathrm M_b^{-1}\mathrm W_h\mathrm M_b^{-1}$ and $\mathrm M_b^{-1}\mathrm V_h\mathrm M_b^{-1}$ are therefore left preconditioners for $\mathrm V_h$ and $\mathrm W_h$. Table \ref{tab:num:calderon} compares, for the hypersingular equation \fm{iN2}, the system $\mathrm W_h\bs f_h=\bs g$ with the preconditioned system $\mathrm C_S\bs f_h=\mathrm M_b^{-1}\mathrm V_h\mathrm M_b^{-1}\bs g$, which is the discrete form of $\VV\WW f=\VV g$. The two systems have the same solution, and the error of the potential is the same for Gaussian elimination and for GMRES on either system. The number of GMRES iterations for $\mathrm W_h$ grows with $N$. For the preconditioned system it does not depend on $N$: it is $19$ for $k=3$, $55$ for $k=12$ and $127$ for $k=30$. The condition number of $\mathrm C_S$ settles once the wave is resolved, and it depends on $k$. For $\mathrm V_h$, with $k=3$ and the data of the experiments, plain GMRES needs $31$ iterations for every $N$, and the preconditioner reduces them to $19$. Uniform bounds for $\mathrm C_S$ and its inverse, which are not proved here either, should follow from the stability results of Section \ref{sec:stab} for the three forms involved.

\begin{table}[htb]
\centering\footnotesize
\begin{tabular}{rccccc}
\toprule
$N$ & $\kappa(\mathrm W_h)$ & $\kappa(\mathrm C_S)$ & GMRES, $\mathrm W_h$ & GMRES, $\mathrm C_S$ & error of $U$\\
\midrule
\multicolumn{6}{l}{$k=3$}\\
40 & $1.64\mathrm{e}{+01}$ & $1.39\mathrm{e}{+01}$ & $32$ & $20$ & $8.18\mathrm{e}{-03}$\\
80 & $2.46\mathrm{e}{+01}$ & $1.42\mathrm{e}{+01}$ & $43$ & $19$ & $5.62\mathrm{e}{-04}$\\
160 & $4.94\mathrm{e}{+01}$ & $1.42\mathrm{e}{+01}$ & $59$ & $19$ & $4.70\mathrm{e}{-05}$\\
320 & $9.88\mathrm{e}{+01}$ & $1.42\mathrm{e}{+01}$ & $80$ & $19$ & $4.95\mathrm{e}{-06}$\\
640 & $1.98\mathrm{e}{+02}$ & $1.42\mathrm{e}{+01}$ & $111$ & $19$ & $5.89\mathrm{e}{-07}$\\
\midrule
\multicolumn{6}{l}{$k=12$}\\
80 & $5.73\mathrm{e}{+01}$ & $2.85\mathrm{e}{+02}$ & $78$ & $67$ & $3.68\mathrm{e}{-02}$\\
160 & $6.22\mathrm{e}{+01}$ & $7.83\mathrm{e}{+01}$ & $88$ & $56$ & $1.50\mathrm{e}{-02}$\\
320 & $7.66\mathrm{e}{+01}$ & $7.04\mathrm{e}{+01}$ & $111$ & $55$ & $8.54\mathrm{e}{-04}$\\
640 & $1.51\mathrm{e}{+02}$ & $6.95\mathrm{e}{+01}$ & $148$ & $55$ & $5.45\mathrm{e}{-05}$\\
1280 & $3.00\mathrm{e}{+02}$ & $6.94\mathrm{e}{+01}$ & $203$ & $55$ & $4.35\mathrm{e}{-06}$\\
\midrule
\multicolumn{6}{l}{$k=30$}\\
160 & $3.16\mathrm{e}{+02}$ & $9.27\mathrm{e}{+02}$ & $160$ & $137$ & $6.49\mathrm{e}{-02}$\\
320 & $1.49\mathrm{e}{+02}$ & $1.31\mathrm{e}{+02}$ & $185$ & $131$ & $1.04\mathrm{e}{-02}$\\
640 & $6.10\mathrm{e}{+02}$ & $4.87\mathrm{e}{+02}$ & $228$ & $127$ & $1.77\mathrm{e}{-03}$\\
1280 & $1.66\mathrm{e}{+03}$ & $6.67\mathrm{e}{+02}$ & $303$ & $127$ & $2.18\mathrm{e}{-04}$\\
2560 & $3.47\mathrm{e}{+03}$ & $6.97\mathrm{e}{+02}$ & $415$ & $127$ & $2.57\mathrm{e}{-05}$\\
\bottomrule
\end{tabular}
\caption[Discrete Calder\'on products]{Discrete Calder\'on products. Kite, $a=1$, hypersingular equation \fm{iN2}: the system $\mathrm W_h\bs f_h=\bs g$ against the preconditioned system $\mathrm C_S\bs f_h=\mathrm M_b^{-1}\mathrm V_h\mathrm M_b^{-1}\bs g$, the discrete form of $\VV\WW f=\VV g$. Condition numbers in the $2$-norm, GMRES iterations (relative tolerance $10^{-10}$, no restart), and error of the potential, which is the same for Gaussian elimination and for GMRES on either system. Script \texttt{compare\_W\_VW}.}
\label{tab:num:calderon}
\end{table}

\paragraph{Transmission problems.} The transmission systems of Table \ref{tab:transsystems} are not covered by the analysis (see the end of Section \ref{sec:helmholtz}). Tables \ref{tab:num:transmission:CS} and \ref{tab:num:transmission:KR} show the Costabel--Stephan and Kress--Roach systems with $k_+=3$ outside, $k_-=5$ inside and contrast $\rho=2$, for the field outside and inside and for the two interior Cauchy data. The e.o.c.\ values approach three in every quantity, as the sketch at the end of Section \ref{sec:helmholtz} predicts.

\begin{table}[htb]
\centering\footnotesize
\begin{tabular}{rcccccccc}
\toprule
$N$ & \multicolumn{2}{c}{$U_+$} & \multicolumn{2}{c}{$U_-$} & \multicolumn{2}{c}{$f$} & \multicolumn{2}{c}{$\eta$} \\
\cmidrule(lr){2-3}\cmidrule(lr){4-5}\cmidrule(lr){6-7}\cmidrule(lr){8-9}
 & error & e.o.c. & error & e.o.c. & error & e.o.c. & error & e.o.c. \\
\midrule
40 & $1.94\mathrm{e}{-02}$ &  & $1.98\mathrm{e}{-02}$ &  & $2.05\mathrm{e}{-01}$ &  & $5.04\mathrm{e}{-01}$ &  \\
80 & $1.17\mathrm{e}{-03}$ & 4.05 & $1.48\mathrm{e}{-03}$ & 3.74 & $7.98\mathrm{e}{-03}$ & 4.69 & $2.64\mathrm{e}{-02}$ & 4.25 \\
160 & $1.03\mathrm{e}{-04}$ & 3.51 & $1.24\mathrm{e}{-04}$ & 3.58 & $5.53\mathrm{e}{-04}$ & 3.85 & $1.83\mathrm{e}{-03}$ & 3.85 \\
320 & $1.10\mathrm{e}{-05}$ & 3.22 & $1.20\mathrm{e}{-05}$ & 3.37 & $4.73\mathrm{e}{-05}$ & 3.55 & $1.56\mathrm{e}{-04}$ & 3.56 \\
640 & $1.30\mathrm{e}{-06}$ & 3.08 & $1.29\mathrm{e}{-06}$ & 3.22 & $4.81\mathrm{e}{-06}$ & 3.30 & $1.62\mathrm{e}{-05}$ & 3.27 \\
\bottomrule
\end{tabular}

\caption[Transmission problems, Costabel--Stephan system]{Transmission problems, Costabel--Stephan system \eqref{eq:CS}. Kite, $k_+=3$, $k_-=5$, $\rho=2$, $a=1$: errors and e.o.c.\ of the fields $U_\pm$ at observation points outside and inside, and of the interior Cauchy data $f$ (Dirichlet) and $\eta$ (Neumann) at the nodes. Script \texttt{expTransmission}.}
\label{tab:num:transmission:CS}
\end{table}

\begin{table}[htb]
\centering\footnotesize
\begin{tabular}{rcccccccc}
\toprule
$N$ & \multicolumn{2}{c}{$U_+$} & \multicolumn{2}{c}{$U_-$} & \multicolumn{2}{c}{$f$} & \multicolumn{2}{c}{$\eta$} \\
\cmidrule(lr){2-3}\cmidrule(lr){4-5}\cmidrule(lr){6-7}\cmidrule(lr){8-9}
 & error & e.o.c. & error & e.o.c. & error & e.o.c. & error & e.o.c. \\
\midrule
40 & $1.90\mathrm{e}{-02}$ &  & $2.78\mathrm{e}{-02}$ &  & $1.07\mathrm{e}{-01}$ &  & $3.55\mathrm{e}{-01}$ &  \\
80 & $1.13\mathrm{e}{-03}$ & 4.07 & $2.00\mathrm{e}{-03}$ & 3.80 & $7.17\mathrm{e}{-03}$ & 3.90 & $2.45\mathrm{e}{-02}$ & 3.86 \\
160 & $1.38\mathrm{e}{-04}$ & 3.03 & $1.84\mathrm{e}{-04}$ & 3.45 & $5.81\mathrm{e}{-04}$ & 3.63 & $1.97\mathrm{e}{-03}$ & 3.64 \\
320 & $1.80\mathrm{e}{-05}$ & 2.93 & $1.92\mathrm{e}{-05}$ & 3.26 & $5.57\mathrm{e}{-05}$ & 3.38 & $1.83\mathrm{e}{-04}$ & 3.43 \\
640 & $2.32\mathrm{e}{-06}$ & 2.96 & $2.18\mathrm{e}{-06}$ & 3.14 & $6.02\mathrm{e}{-06}$ & 3.21 & $1.94\mathrm{e}{-05}$ & 3.24 \\
\bottomrule
\end{tabular}

\caption[Transmission problems, Kress--Roach system]{Transmission problems, Kress--Roach system \eqref{eq:KR}. Same setting and quantities as in Table \ref{tab:num:transmission:CS}. Script \texttt{expTransmission}.}
\label{tab:num:transmission:KR}
\end{table}

\paragraph{Interior resonances.} Remark \ref{rem:helm}\ref{item:rem:helm:a} says that the analysis is silent when $k^2$ is an eigenvalue of the interior Laplacian. Table \ref{tab:num:resonance} shows what happens there, on the exterior Dirichlet problem. The resonances are located numerically: $k_D\approx2.8918$ is the minimum, near $k=3$, of the smallest singular value of $\mathrm V_h(k)$ for $N=320$, the discrete trace of a Dirichlet eigenvalue, and $k_N\approx3.3598$ is the same for $\frac12\mathrm M_b+\mathrm K_h\mathrm Q$, a Neumann eigenvalue. At $k_D$ the first kind equation \fm{iD1} does not converge, and $\kappa(\mathrm V_h)$ grows like $N^3$ up to $N=160$: the eigenvalue of the discrete operator approaches $k_D$ with order three, and at $N=320$, the grid used to locate $k_D$, the matrix is nearly singular. The direct equation \fm{dD1}, which uses the same matrix, is less affected: its right-hand side is compatible with the continuous equation, which has a solution although $\VV$ is not injective, and only at $N=320$ does the accuracy drop. \fm{iD2} and \fm{BW-D} do not notice $k_D$, since $\frac12\mathrm I+\KK$ fails at the Neumann eigenvalues and not at the Dirichlet ones. At $k_N$ the roles are exchanged: \fm{iD2} stalls at $10^{-2}$, while the equations built on $\VV$ and \fm{BW-D} keep order three. The combined formulation, designed for this purpose, is the only one that works in both parts of the table. The resonances are narrow: at $k_D+0.01$ and $k_N+0.01$ every formulation has order three again, with condition numbers of about $280$ and $220$, independent of $N$.

\begin{table}[htb]
\centering\footnotesize
\textup{(a)} $k=k_D\approx2.8918$, a Dirichlet eigenvalue\\[1mm]
\begin{tabular}{rccccc}
\toprule
$N$ & $\kappa(\mathrm V_h)$ & \fm{iD1} & \fm{dD1} & \fm{iD2} & \fm{BW-D}\\
\midrule
40 & $7.23\mathrm{e}{+02}$ & $5.18\mathrm{e}{-02}$ & $1.19\mathrm{e}{-03}$ & $8.48\mathrm{e}{-04}$ & $2.83\mathrm{e}{-04}$\\
80 & $6.19\mathrm{e}{+03}$ & $5.08\mathrm{e}{-02}$ & $1.37\mathrm{e}{-04}$ & $6.60\mathrm{e}{-05}$ & $2.93\mathrm{e}{-05}$\\
160 & $5.64\mathrm{e}{+04}$ & $5.69\mathrm{e}{-02}$ & $1.66\mathrm{e}{-05}$ & $6.44\mathrm{e}{-06}$ & $3.44\mathrm{e}{-06}$\\
320 & $6.23\mathrm{e}{+08}$ & $7.82\mathrm{e}{+01}$ & $5.49\mathrm{e}{-04}$ & $7.06\mathrm{e}{-07}$ & $4.21\mathrm{e}{-07}$\\
640 & $4.53\mathrm{e}{+05}$ & $7.10\mathrm{e}{-03}$ & $2.72\mathrm{e}{-07}$ & $8.24\mathrm{e}{-08}$ & $5.22\mathrm{e}{-08}$\\
\bottomrule
\end{tabular}
\\[4mm]
\textup{(b)} $k=k_N\approx3.3598$, a Neumann eigenvalue\\[1mm]
\begin{tabular}{rccccc}
\toprule
$N$ & $\kappa(\frac12\mathrm M_b+\mathrm K_h\mathrm Q)$ & \fm{iD1} & \fm{dD1} & \fm{iD2} & \fm{BW-D}\\
\midrule
40 & $3.90\mathrm{e}{+03}$ & $4.97\mathrm{e}{-03}$ & $1.87\mathrm{e}{-03}$ & $1.19\mathrm{e}{-02}$ & $4.87\mathrm{e}{-04}$\\
80 & $5.78\mathrm{e}{+04}$ & $6.01\mathrm{e}{-04}$ & $2.14\mathrm{e}{-04}$ & $1.22\mathrm{e}{-02}$ & $4.25\mathrm{e}{-05}$\\
160 & $6.43\mathrm{e}{+05}$ & $7.39\mathrm{e}{-05}$ & $2.61\mathrm{e}{-05}$ & $1.17\mathrm{e}{-02}$ & $4.63\mathrm{e}{-06}$\\
320 & $6.49\mathrm{e}{+06}$ & $9.19\mathrm{e}{-06}$ & $3.24\mathrm{e}{-06}$ & $1.18\mathrm{e}{-02}$ & $5.54\mathrm{e}{-07}$\\
640 & $1.68\mathrm{e}{+07}$ & $1.15\mathrm{e}{-06}$ & $4.04\mathrm{e}{-07}$ & $3.39\mathrm{e}{-03}$ & $6.82\mathrm{e}{-08}$\\
\bottomrule
\end{tabular}

\caption[Interior resonances]{Interior resonances. Kite, $a=1$, exterior Dirichlet problem. (a) At $k=k_D$: condition number of $\mathrm V_h$, which becomes singular, and error of the potential for \fm{iD1}, \fm{dD1}, \fm{iD2} and \fm{BW-D}. (b) The same at $k=k_N$, with the condition number of $\frac12\mathrm M_b+\mathrm K_h\mathrm Q$, which becomes singular there. Script \texttt{expResonance}, with \texttt{'operator','V'} for (a) and \texttt{'operator','K'} for (b).}
\label{tab:num:resonance}
\end{table}

\paragraph{What is not shown.} The experiments in the repository also cover the ellipse and a five-petal flower (where the asymptotic regime starts at $N\approx320$), and the other geometries for the combined and transmission systems. One question that the theory leaves open is only touched here, in the Calder\'on products. It is the dependence of the constants on $k$, since the analysis is asymptotic in $h$ for fixed $k$, and it would deserve experiments of its own. This dependence is not only of theoretical interest. When the method is used as the spatial discretization of a Convolution Quadrature scheme, the wave number becomes a complex parameter $k=\imath s$ with $\mathrm{Re}\,s>0$, and the analysis of the full scheme needs stability bounds that are explicit in $s$ \cite{Lubich:1994,Sayas:2016,BaSa:2022}. These bounds are usually obtained from the coercivity of the boundary integral operators in the Laplace domain, which Galerkin discretizations inherit. This is why the numerical analysis of Convolution Quadrature methods is carried out with Galerkin boundary elements, although deltaBEM discretizations have been shown to work well in practice \cite{DoLuSa:2014b,DoSaSa:2015}. The inf-sup conditions of Section \ref{sec:stab} are obtained by perturbation arguments, and their constants are not explicit in $s$. Bounds of that kind for deltaBEM would require a different argument, closer to coercivity, and remain as an open problem.

\FloatBarrier
\chapter{Conclusions}\label{sec:conclusions}

We have analyzed the deltaBEM of order three for the Helmholtz equation on smooth closed curves of the plane. The analysis covers the eight standard direct and indirect formulations of the Dirichlet and Neumann problems, the four combined formulations of Brakhage--Werner and Burton--Miller type, and the three Robin formulations. All of them use the same four matrices, and the results hold for every value of the mixing parameter $a\in(\frac12,1]$.

The analysis has two ingredients. Stability is written as a discrete inf-sup condition in a scale of periodic Sobolev spaces (Section \ref{sec:stab}). Consistency is not an estimate but an expansion in powers of $h$ with explicit terms (Section \ref{sec:cons}). Together they give an expansion of the error (Theorem \ref{th:conv:abstract}), and this has three consequences. First, the order of convergence is sharp: the error is not only bounded by $Ch^3$, it contains a term $h^3\rho_3$, with $\rho_3$ explicitly defined and not zero in general. Second, the expansion turns convergence in weak norms, where the inf-sup conditions hold, into convergence in strong norms: inverse inequalities applied to the remainder give the uniform convergence of the nodal values of the density (Corollary \ref{cor:conv:transfer}). Third, back to computation, it justifies Richardson extrapolation as a way to improve the error. One step raises the order of the potentials to four, and to five for the first kind equation \fm{iD1}, whose expansion has no term in $h^4$.

The analysis is not specific to the Helmholtz kernel. It is carried out for generic classes of logarithmic, hypersingular and second kind periodic pseudodifferential equations (Section \ref{sec:bie:periodic}), and the Helmholtz formulations are read off at the end. The method requires neither numerical nor singular integration, and no splitting of the kernels. It only needs evaluations of the fundamental solution and of its gradient at sampled points.

The consistency analysis also singles out one value of the mixing parameter, $a^*=0.7705\ldots$ in \eqref{eq:astar}, for which the leading term $\rho_3$ of the error of the single layer equation is as smooth as the solution. For the Laplace equation the consistency expansion indicates that $\rho_3$ vanishes, and since $\rho_4=0$ as well, the single layer equation is of order five, two orders higher, as the experiments confirm. The experiments of Section \ref{sec:num} confirm order three in every formulation.

Several questions remain open. The constants are not explicit in the wave number. The analysis is asymptotic in $h$ for fixed $k$, and it says nothing about the high frequency regime. It covers complex wave numbers with no change (Remark \ref{rem:helm:k}). The analysis of deltaBEM as the space discretization of Convolution Quadrature schemes, however, would need bounds that are explicit in the wave number, and these are not available (Section \ref{sec:num}). The value $a=\frac12$ is excluded, and necessarily so. For $N$ even, the test spaces have dimension $N-1$ and the matrices \eqref{eq:matrices} are singular (Remark \ref{rem:stab:a}). For $a<\frac12$ the function $F(a,\cdot)$ has a zero and the stability proof breaks down, but the behavior of the method, observed in Section \ref{sec:num}, has not been analyzed. The transmission problems are discretized with the same matrices and converge with order three in the experiments. Their analysis, a block version of Theorem \ref{th:conv:abstract}, is not carried out here. Singular integral equations and the elastic Calder\'on calculus \cite{DoSaSa:2015}, for which the value $a=\frac56$ is required, are left for future work.

\appendix

\chapter{Appendices}\label{app}

Three technical proofs used in Chapter \ref{part:analysis} are collected here. Section \ref{app:F} establishes the positivity of the series function $F(a,\cdot)$, on which the stability of the logarithmic form rests; Section \ref{app:tech} proves Lemma \ref{lemma:separation} on the norms of the averaged discrete spaces; and Section \ref{app:expDh} proves Theorem \ref{th:expDh} on the asymptotic expansions of the approximation operators.

\section{The series function $F(a,x)$}\label{app:F}

\begin{figure}[ht]
\centering
\begin{tikzpicture}
\begin{axis}[width=0.62\textwidth, height=0.42\textwidth, xmin=0, xmax=0.5, ymin=-1.4, ymax=1.05,
  xlabel={$x$}, ylabel={$F(a,x)$}, tick label style={font=\scriptsize}, label style={font=\small},
  legend style={font=\scriptsize, at={(0.03,0.03)}, anchor=south west, cells={anchor=west}}, legend cell align=left,
  every axis plot/.append style={thick}, grid=none]
\addplot[black] table[x=x,y=F1]{fig_F.dat};        \addlegendentry{$a=1$}
\addplot[blue!70!black] table[x=x,y=F56]{fig_F.dat}; \addlegendentry{$a=5/6$}
\addplot[green!50!black] table[x=x,y=F23]{fig_F.dat}; \addlegendentry{$a=2/3$}
\addplot[red!70!black] table[x=x,y=F05]{fig_F.dat};  \addlegendentry{$a=1/2$}
\addplot[gray, dashed] table[x=x,y=F0]{fig_F.dat};  \addlegendentry{$a=0$}
\addplot[only marks, mark=*, mark size=1.5pt, black] coordinates {(0.5,0)};
\end{axis}
\end{tikzpicture}
\caption[The function $F(a,\cdot)$]{The function $F(a,\cdot)$ on $[0,\frac12]$ for several values of $a$ (it is even). It is positive on $[-\frac12,\frac12]$ only for $a>\frac12$: $F(\frac12,\frac12)=0$ (dot) and $F(a,\frac12)<0$ for $a<\frac12$.}\label{fig:F}
\end{figure}
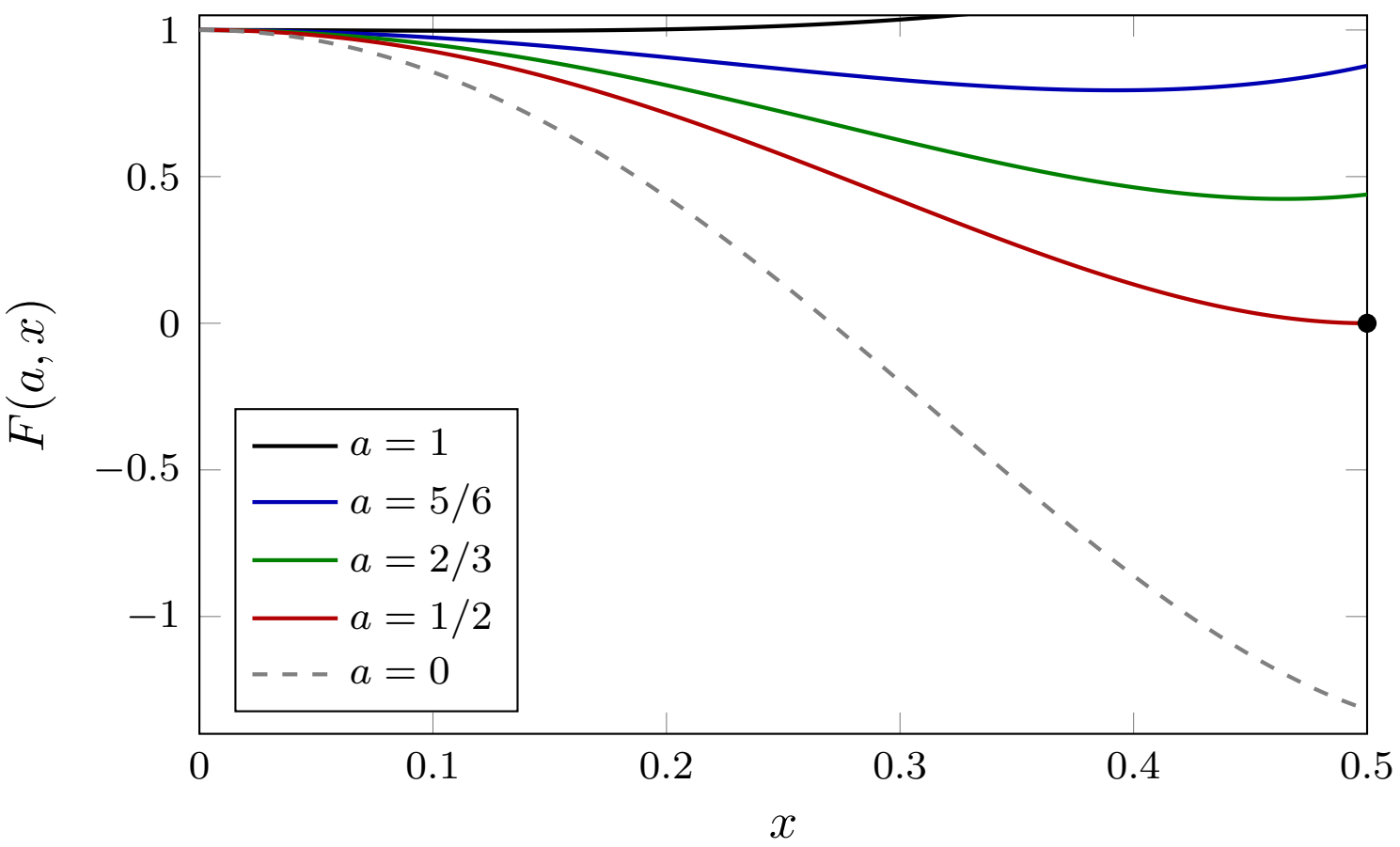

We prove here that the function $F(a,\cdot)$ of \eqref{eq:Fax}, which appears in the discrete symbol of the model logarithmic form (Lemma \ref{lemma:stab:log:symbol}),
\begin{equation}\label{eq:FaxApp}
F(a,x)=g_a(x)+|x|\sum_{k=1}^\infty\Big(\frac{g_a(k+x)}{k+x}+\frac{g_a(k-x)}{k-x}\Big),\quad 0\ne x\in[-\tfrac12,\tfrac12],\qquad F(a,0)=1,
\end{equation}
with $g_a$ the symbol \eqref{eq:symbol:ga} of $\Delta_h^\star$,
\[
g_a(x)=a\cos\tfrac{\pi x}3+(1-a)\cos\tfrac{5\pi x}3,
\]
is strictly positive on $[-\frac12,\frac12]$ if and only if $a>\frac12$. This is the key ingredient in the stability of the model logarithmic form (Theorem \ref{th:stab:log:model}), and through it in everything else. The proofs are elementary but somewhat tedious, and follow this plan: (a) both $g_a$ and $F(a,\cdot)$ are affine functions of $a$; (b) $F(a,x)$ is increasing in $a$ for $x\ne0$ (Lemma \ref{lemma:Fmono}); (c) $F(\frac12,\cdot)\ge0$, with equality only at $x=\pm\frac12$ (Lemma \ref{lemma:Fhalf}). The result is then a consequence of these three properties (Proposition \ref{prop:Fpositive}). Figure \ref{fig:F} shows $F(a,\cdot)$ for several values of $a$ and serves as an illustration of the ideas used in the proof.

Two auxiliary functions appear in the analysis, $g_{1/2}$ and $\varsigma:=\partial_ag_a$, given by
\[
g_{1/2}(x)=\tfrac12\big(\cos\tfrac{\pi x}3+\cos\tfrac{5\pi x}3\big)=\cos\pi x\cos\tfrac{2\pi x}3,\qquad
\varsigma(x):=\cos\tfrac{\pi x}3-\cos\tfrac{5\pi x}3=2\sin\pi x\sin\tfrac{2\pi x}3 .
\]
Both are even and $6$-periodic, reflecting the $h/6$ shifts present throughout this work. Moreover
\begin{equation}\label{eq:gperiod}
g_a(x+3)=-g_a(x),\qquad \varsigma(x+3)=-\varsigma(x),\qquad x\in\R,
\end{equation}
since $\cos\frac{\pi(x+3)}3=-\cos\frac{\pi x}3$ and $\cos\frac{5\pi(x+3)}3=-\cos\frac{5\pi x}3$.

\paragraph{Convergence of the series.} The series in \eqref{eq:FaxApp}, and the similar ones with $\varsigma$ in place of $g_a$ that appear below, converge for every $x$, although not absolutely. The reason is the $6$-periodicity, together with the vanishing of the sum over a period: for every $y\in\R$,
\begin{equation}\label{eq:gsum6}
\sum_{r=1}^6g_a(r+y)=0,\qquad \sum_{r=1}^6\varsigma(r+y)=0 ,
\end{equation}
because six consecutive values of $\cos\frac{\pi(r+y)}3$, or of $\cos\frac{5\pi(r+y)}3$, add up to zero. Grouping the terms with $k=6m+r$, $r=1,\ldots,6$, and subtracting \eqref{eq:gsum6} multiplied by $\frac1{6m+y}$,
\begin{equation}\label{eq:gblocks}
\sum_{r=1}^6\frac{g_a(r+y)}{6m+r+y}=\sum_{r=1}^6g_a(r+y)\Big[\frac1{6m+r+y}-\frac1{6m+y}\Big]=\mathcal O(m^{-2}),
\end{equation}
uniformly in $y$ on compact sets. Hence the series of blocks converges absolutely, and since the general term $g_a(k+y)/(k+y)$ tends to zero, the original series converges to the same sum. The same holds for $\varsigma$. We use this freely below, also to regroup the series in other ways.

The first two lemmas collect the sign properties of $g_{1/2}$ and $\varsigma$ that are needed later.

\begin{lemma}\label{lemma:ghalf} The following properties hold:

\begin{enumerate}[nosep,label=\textup{(\alph*)},ref=\textup{(\alph*)}]
\item\label{item:lemma:ghalf:a} For $x\in[0,\frac12)$, $g_{1/2}(x)>0$ and $g_{1/2}(x+1)>0$.
\item\label{item:lemma:ghalf:b} $g_{1/2}(x+2)<0$ for $x\in(0,\frac14)$, $g_{1/2}(\frac94)=0$, and $g_{1/2}(x+2)>0$ for $x\in(\frac14,\frac12)$.
\item\label{item:lemma:ghalf:c} For $x\in[\frac14,\frac12]$, $g_{1/2}(x+2)\le(4x-1)g_{1/2}(x)\le g_{1/2}(x)$.
\end{enumerate}
\end{lemma}

\begin{proof}
Parts \ref{item:lemma:ghalf:a} and \ref{item:lemma:ghalf:b} follow from the signs of the two factors of $g_{1/2}$, and part \ref{item:lemma:ghalf:c} from a chord of the tangent function.

\proofstep{Proof of \ref{item:lemma:ghalf:a} and \ref{item:lemma:ghalf:b}.} We use the factorization
\[
g_{1/2}(y)=\cos\pi y\,\cos\tfrac{2\pi y}3 .
\]
For $y\in[0,\frac12)$ both factors are positive. For $y=x+1$ with $x\in[0,\frac12)$, we have $\pi y\in[\pi,\frac{3\pi}2)$ and $\frac{2\pi y}3\in[\frac{2\pi}3,\pi)$, so both factors are negative. This proves \ref{item:lemma:ghalf:a}. For $y=x+2$ with $x\in(0,\frac12)$, we have $\pi y\in(2\pi,\frac{5\pi}2)$, so the first factor is positive, and $\frac{2\pi y}3\in(\frac{4\pi}3,\frac{5\pi}3)$, so the second factor is negative for $x<\frac14$, zero for $x=\frac14$ and positive for $x>\frac14$. This proves \ref{item:lemma:ghalf:b}.

\proofstep{Proof of \ref{item:lemma:ghalf:c}.} Let $x\in[\frac14,\frac12]$ and $z:=\frac{2\pi x}3\in[\frac\pi6,\frac\pi3]$. Since $\tan$ is convex on $(0,\frac\pi2)$, it lies below its chord between $\frac\pi6$ and $\frac\pi3$:
\[
\tan z\le-\frac1{\sqrt3}+\frac{4\sqrt3}\pi\,z=\frac{8x-1}{\sqrt3},\qquad z\in[\tfrac\pi6,\tfrac\pi3].
\]
Since $\cos(z+\frac{4\pi}3)=-\frac12\cos z+\frac{\sqrt3}2\sin z$, we have
\begin{align*}
g_{1/2}(x+2)-(4x-1)g_{1/2}(x)
&=\cos\pi x\big(\cos(z+\tfrac{4\pi}3)-(4x-1)\cos z\big)\\
&=\tfrac12\cos\pi x\cos z\,\big((1-8x)+\sqrt3\tan z\big)\le0 .
\end{align*}
Here we have used that $\cos\pi x\cos z=g_{1/2}(x)\ge0$ by \ref{item:lemma:ghalf:a} and that the last bracket is nonpositive by the chord inequality. The second inequality in \ref{item:lemma:ghalf:c} holds because $0\le4x-1\le1$ and $g_{1/2}(x)\ge0$.
\end{proof}

\begin{lemma}\label{lemma:varsigma} The following properties hold:
\begin{enumerate}[nosep,label=\textup{(\alph*)},ref=\textup{(\alph*)}]
\item\label{item:lemma:varsigma:a} For $x\in[0,\frac12]$,
\[
\varsigma(x+2)\le\varsigma(x+1)\le0\le\varsigma(x),\qquad \varsigma(1-x)\ge0,\qquad \varsigma(2-x)\ge0 .
\]
In particular, $\varsigma\ge0$ on $[-\frac12,\frac12]$, and $\varsigma>0$ on $(0,\frac12]$.
\item\label{item:lemma:varsigma:b} For $x\in(0,\frac14]$, $\varsigma(x+2)\ge-\frac1{2x}\varsigma(x)$.
\item\label{item:lemma:varsigma:c} For $x\in[\frac14,\frac12]$, $\varsigma(x+2)\ge(4x-3)\varsigma(x)$.
\end{enumerate}
\end{lemma}

\begin{proof}
All the claims follow from the factorization
\[
\varsigma(y)=2\sin\pi y\,\sin\tfrac{2\pi y}3,
\]
combined, for \ref{item:lemma:varsigma:b} and \ref{item:lemma:varsigma:c}, with elementary bounds for the sine and the cotangent.

\proofstep{Proof of \ref{item:lemma:varsigma:a}.} Let $x\in[0,\frac12]$. For $y\in[0,1]$ both factors of $\varsigma(y)$ are nonnegative. For $y\in[1,\frac32]$ the first factor is nonpositive and the second one is nonnegative. For $y\in[\frac32,2]$ both factors are nonpositive. For $y\in[2,\frac52]$ the first factor is nonnegative and the second one is nonpositive. Since $x,1-x\in[0,1]$, $1+x\in[1,\frac32]$, $2-x\in[\frac32,2]$ and $2+x\in[2,\frac52]$, this gives
\[
\varsigma(x)\ge0,\qquad \varsigma(1-x)\ge0,\qquad \varsigma(1+x)\le0,\qquad \varsigma(2-x)\ge0,\qquad \varsigma(2+x)\le0 .
\]
Moreover, for $x\in(0,\frac12]$ both factors of $\varsigma(x)$ are positive. The remaining inequality $\varsigma(x+2)\le\varsigma(x+1)$ follows from the identity
\[
\varsigma(x+2)-\varsigma(x+1)
=2\sin\pi x\,\Big(\sin\big(\tfrac{2\pi x}3+\tfrac{4\pi}3\big)+\sin\big(\tfrac{2\pi x}3+\tfrac{2\pi}3\big)\Big)
=-2\sin\pi x\,\sin\tfrac{2\pi x}3=-\varsigma(x)\le0 .
\]
Finally, $\varsigma$ is even, so $\varsigma\ge0$ on $[-\frac12,\frac12]$.

\proofstep{Proof of \ref{item:lemma:varsigma:b}.} Let $x\in(0,\frac14]$. Note that $\sin z\ge\frac3\pi z$  since $\sin$ is concave on $[0,\frac\pi6]$. With $z=\frac{2\pi x}3\in(0,\frac\pi6]$ this gives
\[
\sin\tfrac{2\pi x}3\ge2x>0 .
\]
On the other hand, $\frac{2\pi}3(x+2)\in(\frac{4\pi}3,\frac{3\pi}2]$, so that $\sin\frac{2\pi}3(x+2)\in[-1,0)$. Since $\sin\pi(x+2)=\sin\pi x>0$,
\[
\frac{\varsigma(x+2)}{\varsigma(x)}=\frac{\sin\frac{2\pi}3(x+2)}{\sin\frac{2\pi x}3}\ge\frac{\sin\frac{2\pi}3(x+2)}{2x}\ge-\frac1{2x}.
\]

\proofstep{Proof of \ref{item:lemma:varsigma:c}.} Let $x\in[\frac14,\frac12]$ and $z:=\frac{2\pi x}3\in[\frac\pi6,\frac\pi3]$. Since $\cot$ is convex on $(0,\frac\pi2)$, it lies below its chord between $\frac\pi6$ and $\frac\pi3$:
\[
\cot z\le\frac5{\sqrt3}-\frac{4\sqrt3}\pi\,z=\frac{5-8x}{\sqrt3},\qquad z\in[\tfrac\pi6,\tfrac\pi3].
\]
Note also that $\sin(z+\frac{4\pi}3)=-\frac12\sin z-\frac{\sqrt3}2\cos z$ and $\sin\pi(x+2)=\sin\pi x$, which yield
\[
\frac{\varsigma(x+2)}{\varsigma(x)}=\frac{\sin(z+\frac{4\pi}3)}{\sin z}=-\frac12-\frac{\sqrt3}2\cot z\ge-\frac12-\frac{5-8x}2=4x-3 .
\]
\end{proof}

\begin{lemma}\label{cor:ga}
The function $g_a$ is even for every $a\in\R$. For $a\in[0,1]$ it is decreasing on $[0,\frac12]$, and hence
\[
\min_{|x|\le1/2}g_a(x)=g_a(\tfrac12)=\sqrt3\,(a-\tfrac12).
\]
In particular, this minimum is strictly positive if and only if $a>\frac12$, and the constant $c_a$ of \eqref{eq:ga} is $c_a=\sqrt3\,(a-\frac12)$ for $a\in(\frac12,1]$.
\end{lemma}

\begin{proof}
Evenness is clear. Let $a\in[0,1]$. For $x\in[0,\frac12]$,
\[
g_a'(x)=-\tfrac{5\pi}3(1-a)\sin\tfrac{5\pi x}3-\tfrac\pi3\,a\sin\tfrac{\pi x}3\le0,
\]
since $\frac{5\pi x}3\in[0,\frac{5\pi}6]$, $\frac{\pi x}3\in[0,\frac\pi6]$ and both coefficients $1-a$ and $a$ are nonnegative. Therefore the minimum of $g_a$ on $[-\frac12,\frac12]$ is attained at $x=\pm\frac12$, where
\[
g_a(\tfrac12)=(1-a)\cos\tfrac{5\pi}6+a\cos\tfrac\pi6=\tfrac{\sqrt3}2\,(2a-1) .
\]
\end{proof}

\begin{lemma}\label{lemma:Fexp}
For any $a\in\R$, there is $R_a\in\mathcal C^\infty[-\frac12,\frac12]$ such that
\[
F(a,x)=g_a(x)+|x|^3R_a(x),\qquad x\in[-\tfrac12,\tfrac12].
\]
In particular $F(a,\cdot)$ is continuous and Lipschitz on $[-\frac12,\frac12]$, and the value $F(a,0)=1$ in \eqref{eq:FaxApp} is the limit of the series expression as $x\to0$.
\end{lemma}

\begin{proof}
The function $g_a$ is the symbol of the averaging operator $\Delta_h^\star$ of \eqref{eq:Deltastar}, which evaluates at the observation nodes $t_i\pm\frac h6$ and $t_i\pm\frac56h$ with weights $\frac a2$ and $\frac{1-a}2$. Accordingly, we write it as a combination of the two frequencies $\frac16$ and $\frac56$:
\[
g_a(x)=\sum_\omega c_\omega\cos2\pi\omega x, \quad \text{with $\omega\in\left\{\tfrac16,\tfrac56\right\}$, $c_{1/6}=a$ and $c_{5/6}=1-a$.}
\]
Let $k\ge1$ and $|x|\le\frac12$. For each frequency $\omega$,
\begin{align*}
\frac{\cos2\pi\omega(k+x)}{k+x}+\frac{\cos2\pi\omega(k-x)}{k-x}
&=\frac{2\cos2\pi\omega k}k\cos2\pi\omega x\\
&\qquad+\frac{2x^2\cos2\pi\omega k}{k(k^2-x^2)}\cos2\pi\omega x+\frac{2x\sin2\pi\omega k}{k^2-x^2}\sin2\pi\omega x .
\end{align*}
We now sum in $k$. The first series converges, as in \eqref{eq:gblocks} with $y=0$, and it vanishes by \eqref{eq:loghash}, since
\[
\sum_{k\ge1}\frac{\cos2\pi\omega k}k=-\log|2\sin\pi\omega|=\pi\imath\,\ulC_1(\omega).
\]
The other two series converge absolutely and uniformly in $|x|\le\frac12$, because $k^2-x^2\ge\frac34k^2$. Therefore
\[
\sum_{k\ge1}\Big(\frac{g_a(k+x)}{k+x}+\frac{g_a(k-x)}{k-x}\Big)=x^2R_a(x),
\]
with
\[
R_a(x):=2\sum_\omega c_\omega\Big[\cos2\pi\omega x\sum_{k\ge1}\frac{\cos2\pi\omega k}{k(k^2-x^2)}+\frac{\sin2\pi\omega x}x\sum_{k\ge1}\frac{\sin2\pi\omega k}{k^2-x^2}\Big].
\]
Every derivative of $(k^2-x^2)^{-1}$ with respect to $x$ is $\mathcal O(k^{-2})$ uniformly in $|x|\le\frac12$, and $\sin(2\pi\omega x)/x$ is an entire function. Hence the series of the derivatives of any order converge absolutely and uniformly, and $R_a\in\mathcal C^\infty[-\frac12,\frac12]$. Multiplying by $|x|$ gives the expansion of $F(a,x)$ for $x\ne0$, and the right-hand side equals $g_a(0)=1=F(a,0)$ at $x=0$. The Lipschitz continuity follows, since $g_a$ is smooth and $|x|^3R_a(x)$ has a bounded derivative on $[-\frac12,\frac12]$.
\end{proof}

\begin{lemma}[monotonicity in $a$]\label{lemma:Fmono}
For $x\in(0,\frac12]$ and $a_2>a_1$, $F(a_2,x)>F(a_1,x)$.
\end{lemma}

\begin{proof}
Since $g_a=(1-a)g_0+ag_1$ and the series \eqref{eq:FaxApp} is linear in $g_a$, the function $F(\cdot,x)$ is affine in $a$:
\[
F(a,x)=(1-a)F(0,x)+aF(1,x).
\]
Hence, for $x\in(0,\frac12]$,
\begin{equation}\label{eq:twoseries:lacrimosa}
\partial_aF(a,x)=F(1,x)-F(0,x)=\varsigma(x)+x\sum_{k=1}^\infty\Big(\frac{\varsigma(k+x)}{k+x}+\frac{\varsigma(k-x)}{k-x}\Big).
\end{equation} 
We prove that this series is positive. We first regroup it as a finite ``head'' plus a series with nonnegative terms, and then we bound the head from below on $(0,\frac14]$ and on $[\frac14,\frac12]$.

\step{regrouping.} Each of the two series in \eqref{eq:twoseries:lacrimosa} converges, by \eqref{eq:gblocks}. By \eqref{eq:gperiod}, $\varsigma(j+3+y)=-\varsigma(j+y)$. We pair the term $k=j$ with the term $k=j+3$:
\[
\frac{\varsigma(j+y)}{j+y}+\frac{\varsigma(j+3+y)}{j+3+y}=\Big[\frac1{j+y}-\frac1{j+3+y}\Big]\varsigma(j+y)=\frac{3\,\varsigma(j+y)}{(j+y)(j+3+y)} .
\]
For the terms with $+x$ we keep $k=1,2,3$ apart and pair $j=6m+r$ with $j+3$, for $m\ge0$ and $r\in\{4,5,6\}$. For the terms with $-x$ we keep $k=3$ apart and pair $j=6m+r'$ with $j+3$, for $m\ge0$ and $r'\in\{1,2,6\}$. In both cases every index $k\ge1$ that is not kept apart appears exactly once. The paired series converge absolutely, since their terms are $\mathcal O(m^{-2})$, and they have the same sums as the original series. Hence
\begin{align*}
\partial_aF(a,x)
&=\varsigma(x)+x\sum_{k=1}^3\frac{\varsigma(k+x)}{k+x}+x\,\frac{\varsigma(3-x)}{3-x}\\
&\qquad+3x\sum_{m=0}^\infty\sum_{r\in\{4,5,6\}}\frac{\varsigma(r+x)}{(6m+r+x)(6m+r+3+x)}\\
&\qquad+3x\sum_{m=0}^\infty\sum_{r'\in\{1,2,6\}}\frac{\varsigma(r'-x)}{(6m+r'-x)(6m+r'+3-x)}.
\end{align*}
Here we have used the $6$-periodicity of $\varsigma$ to replace $\varsigma(6m+r\pm x)$ by $\varsigma(r\pm x)$. By periodicity and parity, $\varsigma(4+x)=\varsigma(2-x)$, $\varsigma(5+x)=\varsigma(1-x)$, $\varsigma(6+x)=\varsigma(x)$ and $\varsigma(6-x)=\varsigma(x)$. Lemma \ref{lemma:varsigma}\ref{item:lemma:varsigma:a} then shows that all the terms of the series are nonnegative. In the finite part we use $\varsigma(3\pm x)=-\varsigma(x)$, and we obtain
\[
\partial_aF(a,x)\ge\mathsf h(x):=\varsigma(x)\Big[1-\frac x{3+x}-\frac x{3-x}\Big]+\frac x{1+x}\varsigma(1+x)+\frac x{2+x}\varsigma(2+x).
\]
It remains to prove that $\mathsf h(x)>0$ on $(0,\frac12]$. The remainder of the proof is devoted to this. First, note that $\varsigma(x)>0$ there, by Lemma \ref{lemma:varsigma}\ref{item:lemma:varsigma:a}.

\step{$\mathsf{h}(x)>0$ for $x\in(0,\frac14]$.} By Lemma \ref{lemma:varsigma}\ref{item:lemma:varsigma:a} and \ref{item:lemma:varsigma:b},
\[
0\ge\varsigma(1+x)\ge\varsigma(2+x)\ge-\frac1{2x}\varsigma(x).
\]
Therefore
\[
\mathsf h(x)\ge\varsigma(x)\Big[1-\frac x{3+x}-\frac x{3-x}-\frac1{2(1+x)}-\frac1{2(2+x)}\Big]
=\frac{9+12x-19x^2-16x^3-2x^4}{2(3-x)(1+x)(2+x)(3+x)}\,\varsigma(x)>0,
\]
since on $[0,\frac14]$ the polynomial in the numerator is greater than $7$.

\step{$\mathsf{h}(x)>0$ for $x\in[\frac14,\frac12]$.} By Lemma \ref{lemma:varsigma}\ref{item:lemma:varsigma:a} and \ref{item:lemma:varsigma:c},
\[
0\ge\varsigma(1+x)\ge\varsigma(2+x)\ge(4x-3)\varsigma(x).
\]
Therefore
\begin{align*}
\mathsf h(x)&\ge\varsigma(x)\Big[1-\frac x{3+x}-\frac x{3-x}+(4x-3)\Big(\frac x{1+x}+\frac x{2+x}\Big)\Big]\\
&=\frac{18-66x+43x^2+72x^3-7x^4-8x^5}{(3-x)(1+x)(2+x)(3+x)}\,\varsigma(x).
\end{align*}
We prove that the numerator is positive on $[\frac14,\frac12]$. Since $7x^4+8x^5\le\frac7{16}+\frac8{32}=\frac{11}{16}$ there,
\[
18-66x+43x^2+72x^3-7x^4-8x^5\ge q(x):=\tfrac{277}{16}-66x+43x^2+72x^3 .
\]
The polynomial $q$ is convex on $[0,\frac12]$, because $q''(x)=86+432x>0$, so it lies above its tangent line at $x=\frac25$:
\[
q(x)\ge q(\tfrac25)+q'(\tfrac25)(x-\tfrac25)=\tfrac{4801}{2000}+\tfrac{74}{25}(x-\tfrac25)\ge\tfrac{4801}{2000}-\tfrac{74}{25}\cdot\tfrac3{20}=\tfrac{3913}{2000}>0,\qquad x\in[\tfrac14,\tfrac12].
\]
Hence $\mathsf h(x)>0$ on $[\frac14,\frac12]$ as well, and $\partial_aF(a,x)>0$ for $x\in(0,\frac12]$.
\end{proof} 

\begin{lemma}\label{lemma:Fhalf}
$F(\frac12,x)>0$ for $x\in(-\frac12,\frac12)$ and $F(\frac12,\frac12)=0$.
\end{lemma}

\begin{proof}
By parity, and since $F(\frac12,0)=1$, we take $x\in(0,\frac12)$ throughout. We first split the series into blocks of six consecutive indices, then express each block through $g_{1/2}(x)$, $g_{1/2}(x+1)$ and $g_{1/2}(x+2)$ with explicit rational coefficients, and finally prove that every block is positive, first for $x\le\frac14$ and then for $x\ge\frac14$.

\step{blocks of six.} We write
\begin{align*}
F(\tfrac12,x)&=\underbrace{g_{1/2}(x)+\sum_{r=1}^4\frac x{r+x}g_{1/2}(r+x)+\sum_{r=1}^5\frac x{r-x}g_{1/2}(r-x)}_{=:\,\mathsf h_0(x)}\\
&\qquad+\sum_{k=1}^\infty\underbrace{\Big[\sum_{r=0}^5\frac x{6k+r-1+x}g_{1/2}(r-1+x)+\sum_{r=0}^5\frac x{6k+r-x}g_{1/2}(r-x)\Big]}_{=:\,\mathsf h_k(x)} .
\end{align*}
Here we have used the $6$-periodicity of $g_{1/2}$. The block $\mathsf h_k$, $k\ge1$, collects the indices $6k-1,\ldots,6k+4$ of the terms with $+x$ and the indices $6k,\ldots,6k+5$ of the terms with $-x$; the block $\mathsf h_0$ collects the remaining ones. This is a grouping of consecutive terms of a convergent series, so the equality holds. Since $g_{1/2}(r\pm\frac12)=0$ for every integer $r$, every block vanishes at $x=\frac12$, and the formula also gives $F(\frac12,\frac12)=0$.

\step{the coefficients.} By \eqref{eq:gperiod}, periodicity and evenness, every value $g_{1/2}(r\pm x)$ with $r\in\Z$ equals $\pm g_{1/2}(x+j)$ for some $j\in\{0,1,2\}$. Collecting terms,
\begin{align*}
\mathsf h_0(x)&=c_0(x)g_{1/2}(x)+c_1(x)g_{1/2}(x+1)+c_2(x)g_{1/2}(x+2),\\
\mathsf h_k(x)&=x\big(c_0^k(x)g_{1/2}(x)+c_1^k(x)g_{1/2}(x+1)+c_2^k(x)g_{1/2}(x+2)\big),\qquad k\ge1,
\end{align*}
with
\begin{align*}
c_0(x)&=1-\frac x{3-x}-\frac x{3+x}=\frac{9-6x-x^2}{(3-x)(3+x)},\\
c_1(x)&=x\Big[\frac1{1+x}-\frac1{4+x}-\frac1{2-x}+\frac1{5-x}\Big]=\frac{18x(1-2x)}{(1+x)(4+x)(2-x)(5-x)},\\
c_2(x)&=x\Big[\frac1{2+x}+\frac1{4-x}-\frac1{1-x}\Big]=-\frac{x(2+8x-x^2)}{(1-x)(4-x)(2+x)},\\
c_0^k(x)&=\frac{6(36k^2+18k+x^2)}{(6k-x)(6k+3-x)(6k+x)(6k+3+x)},\\
c_1^k(x)&=\frac{18(2k+1)(1-2x)}{(6k+2-x)(6k+5-x)(6k+1+x)(6k+4+x)},\\
c_2^k(x)&=-c_0^k(1-x)=-\frac{6\big(36k^2+18k+(1-x)^2\big)}{(6k+1-x)(6k+4-x)(6k-1+x)(6k+2+x)} .
\end{align*}
The factorized forms show the signs: for $x\in(0,\frac12)$,
\[
c_0(x)>0,\qquad c_1(x)>0,\qquad c_2(x)<0,\qquad c_0^k(x)>0,\qquad c_1^k(x)>0,\qquad c_2^k(x)<0\quad(k\ge1).
\]

\step{positivity for $x\in(0,\frac14]$.} By Lemma \ref{lemma:ghalf}\ref{item:lemma:ghalf:a} and \ref{item:lemma:ghalf:b},
\[
g_{1/2}(x)>0,\qquad g_{1/2}(x+1)>0,\qquad g_{1/2}(x+2)\le0 .
\]
With the signs of the coefficients, every term of $\mathsf h_k$ is nonnegative and the first one is positive. Hence $\mathsf h_k(x)>0$ for all $k\ge0$.

\step{positivity for $x\in[\frac14,\frac12)$.} Now $g_{1/2}(x+2)\ge0$ and the terms with $c_2$, $c_2^k$ are nonpositive. We absorb them with Lemma \ref{lemma:ghalf}\ref{item:lemma:ghalf:c}, which states that
\[
g_{1/2}(x+2)\le(4x-1)g_{1/2}(x)\le g_{1/2}(x),\qquad x\in[\tfrac14,\tfrac12].
\]
For the block $\mathsf h_0$, we use $c_0g_{1/2}(x)\ge c_0g_{1/2}(x+2)$ and obtain
\[
\mathsf h_0(x)\ge\big(c_0(x)+c_2(x)\big)g_{1/2}(x+2)+c_1(x)g_{1/2}(x+1)>0,
\]
since $g_{1/2}(x+1)>0$, $g_{1/2}(x+2)\ge0$ by Lemma \ref{lemma:ghalf}\ref{item:lemma:ghalf:a}, \ref{item:lemma:ghalf:b}, and
\[
c_0(x)+c_2(x)=\frac{(1-2x)(72+24x-23x^2-2x^3+x^4)}{(1-x)(3-x)(4-x)(2+x)(3+x)}>0 .
\]
For the blocks $k\ge1$, we use $c_2^kg_{1/2}(x+2)\ge(4x-1)c_2^kg_{1/2}(x)$ and obtain
\[
\mathsf h_k(x)\ge x\big(r_k(x)g_{1/2}(x)+c_1^k(x)g_{1/2}(x+1)\big),\qquad r_k(x):=c_0^k(x)+(4x-1)c_2^k(x).
\]
We now write
\[
c_0^k(x)=6\varphi_k(x),\qquad c_2^k(x)=-6\varphi_k(1-x), \quad
\varphi_k(u):=\frac{36k^2+18k+u^2}{\big((6k)^2-u^2\big)\big((6k+3)^2-u^2\big)}.
\]
Hence
\[
r_k(x)=6\big(\varphi_k(x)-(4x-1)\varphi_k(1-x)\big).
\]
For $u\in[0,1]$ and $k\ge1$, clearly $\varphi_k(u)>0$. Its logarithmic derivative is given by
\[
\frac{\varphi_k'(u)}{\varphi_k(u)}=\frac{2u}{36k^2+18k+u^2}+\frac{2u}{(6k)^2-u^2}+\frac{2u}{(6k+3)^2-u^2}\le\frac2{54}+\frac2{35}+\frac2{80}<\frac18 .
\]
Integrating between $x$ and $1-x$, and using $e^s\le1+\frac87s$ for $s\in[0,\frac1{16}]$,
\[
\varphi_k(1-x)\le e^{(1-2x)/8}\varphi_k(x)\le\Big(1+\frac{1-2x}7\Big)\varphi_k(x),\qquad x\in[\tfrac14,\tfrac12].
\]
Therefore, since $0\le4x-1\le1$,
\begin{align*}
r_k(x)&\ge6\varphi_k(x)\Big[1-(4x-1)\Big(1+\frac{1-2x}7\Big)\Big]\\
&=6\varphi_k(x)(1-2x)\Big[2-\frac{4x-1}7\Big]\ge\frac{78}7\,\varphi_k(x)(1-2x)>0,\qquad x\in[\tfrac14,\tfrac12).
\end{align*} Hence $\mathsf h_k(x)>0$ for $k\ge1$ on $[\frac14,\frac12)$. Together with the previous step, we conclude that $\mathsf h_k(x)>0$ for all $k\ge0$ and $x\in(0,\frac12)$, and therefore  $F(\frac12,x)=\sum_{k\ge0}\mathsf h_k(x)>0$, which completes the proof.
\end{proof} 

\begin{proposition}\label{prop:Fpositive}
Let $a\in\R$. Then $F(a,x)>0$ for all $x\in[-\frac12,\frac12]$ if and only if $a>\frac12$. In that case
\[
c_a':=\min_{|x|\le1/2}F(a,x)>0 .
\]
\end{proposition}

\begin{proof}
The function $F(a,\cdot)$ is even and continuous (Lemma \ref{lemma:Fexp}), with $F(a,0)=1$. Let $a>\frac12$ and $x\in(0,\frac12]$. By Lemmas \ref{lemma:Fmono} and \ref{lemma:Fhalf},
\[
F(a,x)>F(\tfrac12,x)\ge0 .
\]
Hence $F(a,\cdot)>0$ on $[-\frac12,\frac12]$, and the minimum $c_a'$ of a positive continuous function on a compact interval is positive. Conversely, let $a\le\frac12$. By the same two lemmas,
\[
F(a,\tfrac12)\le F(\tfrac12,\tfrac12)=0 ,
\]
so $F(a,\cdot)$ is not positive on $[-\frac12,\frac12]$.
\end{proof}

\section{The averaged discrete spaces: proof of Lemma \ref{lemma:separation}}\label{app:tech}

Lemma \ref{lemma:separation} compares the $L^2$ norm of $r_h\in S_h$ and the $H^{-1}$ norm of $\psi_h\in T_h$ with their averaged versions $r_h^\circ:=\Delta_h^\circ r_h$ and $\psi_h^\circ:=\Delta_h^\circ\psi_h$, for $\circ\in\{+,-,\star\}$. We recall the averaging operators \eqref{eq:Deltastar},
\[
\Delta_h^\pm=(1-a)\EE{\mp\frac56h}+a\EE{\pm\frac16h},\qquad \Delta_h^\star=\tfrac12\Delta_h^++\tfrac12\Delta_h^-. 
\] 
The claims are
\begin{equation}\label{eq:app:sep}
C_a\|r_h\|_0\le\|r_h^\star\|_0\le\|r_h\|_0,\qquad |1-2a|\,\|r_h\|_0\le\|r_h^\pm\|_0\le\|r_h\|_0,
\end{equation}
and the same inequalities in $T_h$ with the norm $\|\cdot\|_{-1}$ and the constant $|1-2a|$ replaced by $|1-2a|/\sqrt{1+\pi^2/75}$, with
\[
C_a=\sqrt{\tfrac23}\,|1-2a|\quad\text{for }a\ge a_\flat:=\tfrac14(3-\sqrt2),\qquad
C_a=\sqrt{\tfrac23}\,(1-2a_\flat)=\frac{\sqrt2-1}{\sqrt6}\quad\text{for }a<a_\flat .
\]  
We first write the norms in $S_h$ with Gram matrices, which are circulant, then bound their spectra, and finally transfer the bounds to $T_h$ through the derivative.

\begin{proof}
\step{the Gram matrices.} Observe first that, since the $\chi_i$ have disjoint supports of length $h$,
\[
\|r_h\|_0^2=h\sumN i|r_i|^2,\qquad r_h=\sumN ir_i\chi_i\in S_h .
\]
The averaged versions are combinations of shifted characteristic functions, and two of them overlap on a set of length $h\max\{0,1-|d|/h\}$ if their supports are shifted by $d$. Hence
\[
\|r_h^\star\|_0^2=h\sum_{i,j}\overline{r_i}\,r_j\,A_{ij},\qquad
\|r_h^\pm\|_0^2=h\sum_{i,j}\overline{r_i}\,r_j\,B_{ij},
\]
where $A$ and $B$ are real symmetric circulant matrices. A direct computation of the overlaps of the four shifts $\pm\frac h6$, $\pm\frac56h$ gives
\begin{align*}
A&=\mathrm{circ}\Big(a^2-\tfrac23a+\tfrac12,\ \ -\tfrac23a^2+\tfrac23a+\tfrac1{12},\ \ \tfrac16(1-a)^2,\ \ 0,\ \ldots,\ 0,\ \ \tfrac16(1-a)^2,\ \ -\tfrac23a^2+\tfrac23a+\tfrac1{12}\Big),\\
B&=\mathrm{circ}\Big(2a^2-2a+1,\ \ a(1-a),\ \ 0,\ \ldots,\ 0,\ \ a(1-a)\Big).
\end{align*}
Here $N\ge5$ guarantees that the five entries of $A$ do not overlap. The inequalities \eqref{eq:app:sep} in $S_h$ are therefore bounds for the spectra of $A$ and $B$:
\[
\sigma(B)\subset[(1-2a)^2,1],\qquad \sigma(A)\subset[C_a^2,1].
\]

\step{the spectrum of $B$.} The eigenvalues of a symmetric circulant matrix with first row $(c_0,c_1,c_2,0,\ldots,0,c_2,c_1)$ are
\[
c_0+2c_1\cos\theta+2c_2\cos2\theta,\qquad \theta=\tfrac{2\pi j}N,\quad j=1,\ldots,N .
\]
For $B$ this gives $2a^2-2a+1+2a(1-a)\cos\theta$, which lies between its values at $\cos\theta=-1$ and $\cos\theta=1$:
\[
(1-2a)^2\le2a^2-2a+1+2a(1-a)\cos\theta\le1 .
\]
Hence $\sigma(B)\subset[(1-2a)^2,1]$, and $|1-2a|\,\|r_h\|_0\le\|r_h^\pm\|_0\le\|r_h\|_0$.

\step{the spectrum of $A$.} For $A$ the eigenvalues are $\lambda_a(\cos\theta)$, where, after $\cos2\theta=2\cos^2\theta-1$,
\[
\lambda_a(x):=\tfrac23(1-a)^2x^2+\big(\tfrac16+\tfrac43a-\tfrac43a^2\big)x+\tfrac23a^2+\tfrac16,\qquad x\in[-1,1].
\]
This is a convex parabola (linear for $a=1$), with
\[
\lambda_a(1)=1,\qquad \lambda_a(-1)=\tfrac23(1-2a)^2 .
\]
Hence its maximum over $[-1,1]$ is $\lambda_a(1)=1$. For the minimum we locate the vertex,
\[
x_a=-\frac{\frac16+\frac43a-\frac43a^2}{\frac43(1-a)^2}=\frac{8a^2-8a-1}{8(1-a)^2},\qquad a<1 .
\]
Since $x_a=-1$ exactly when $8a^2-8a-1=-8(1-a)^2$, that is, $16a^2-24a+7=0$, the vertex lies in $[-1,1]$ if and only if $a\le a_\flat=\frac14(3-\sqrt2)$ (the other root, $\frac14(3+\sqrt2)$, is larger than $1$). We distinguish the two cases of the lemma.

\proofstep{Case $a\ge a_\flat$.} The vertex is to the left of $-1$, or $\lambda_a$ is linear ($a=1$). In both cases $\lambda_a$ is increasing on $[-1,1]$, and
\[
\min_{[-1,1]}\lambda_a=\lambda_a(-1)=\tfrac23(1-2a)^2=C_a^2 .
\]

\proofstep{Case $a<a_\flat$.} The minimum is attained at the vertex,
\[
\min_{[-1,1]}\lambda_a=\lambda_a(x_a)=\frac{32a^2-48a+15}{96(1-a)^2}=:\mu(a).
\]
The function $\mu$ is decreasing on $[0,a_\flat]$, since
\[
\mu'(a)=-\frac{9-8a}{48(1-a)^3}<0,
\]
and at $a=a_\flat$ the two cases meet: $\mu(a_\flat)=\lambda_{a_\flat}(-1)=\frac23(1-2a_\flat)^2=\frac16(3-2\sqrt2)$. Hence $\mu(a)\ge\frac23(1-2a_\flat)^2=C_a^2$ for $a<a_\flat$.

In both cases $\sigma(A)\subset[C_a^2,1]$, which proves $C_a\|r_h\|_0\le\|r_h^\star\|_0\le\|r_h\|_0$. This completes the proof in $S_h$.

\step{the space $T_h$: a decomposition.} By Lemma \ref{lemma:stab:Lh}\ref{item:lemma:stab:Lh:c}, whose proof does not depend on this appendix and whose first part does not depend on $a$, every $\psi_h\in T_h$ can be written as
\[
\psi_h=c\,\xi_h+\DD r_h,\qquad c:=\widehat\psi_h(0),\quad r_h:=\EE{-h/2}f_h\in\EE{-h/2}S_h,\quad \JJ r_h=0 ,
\]
where $f_h\in S_h$ is the element of \eqref{eq:stab:Th:split}; we have used that $\DD$ commutes with the shift. The averaging operators commute with $\DD$, with $\EE{-h/2}$ and with $\JJ$. Hence, for $\circ\in\{+,-,\star\}$,
\[
\psi_h^\circ=c\,\xi_h^\circ+\DD r_h^\circ,\qquad \xi_h^\circ:=\Delta_h^\circ\xi_h,\quad r_h^\circ:=\Delta_h^\circ r_h\in\EE{-h/2}\Delta_h^\circ S_h,\quad \JJ r_h^\circ=0 .
\]

\step{the space $T_h$: the norms.} The two parts of the decomposition have disjoint Fourier supports, $N\Z$ for the comb and its complement for $\DD r_h$, by Lemma \ref{lemma:stab:Lh}\ref{item:lemma:stab:Lh:c}. The averaging operators are Fourier multipliers, so the same holds for $\xi_h^\circ$ and $\DD r_h^\circ$. By \eqref{eq:Hs}, the decomposition is orthogonal in $H^{-1}$, and
\begin{align*}
\|\psi_h^\circ\|_{-1}^2&=|c|^2\|\xi_h^\circ\|_{-1}^2+\|\DD r_h^\circ\|_{-1}^2,\\
\|\DD r_h^\circ\|_{-1}^2&=\sum_{n\ne0}|n|^{-2}\,|2\pi n\,\widehat{r_h^\circ}(n)|^2=4\pi^2\|r_h^\circ\|_0^2,\qquad \circ\in\{+,-,\star\},
\end{align*}
and the same two identities hold for $\psi_h$, $\xi_h$ and $r_h$ themselves. The norms of the combs are explicit: the coefficients of $\xi_h$ on $N\Z$ are $1$, and those of $\xi_h^\circ$ are the symbol of $\Delta_h^\circ$ at $kN$, which equals $1$ at $k=0$ and has modulus at most $1$ elsewhere. Hence
\[
\|\xi_h\|_{-1}^2=1+2\sum_{k\ge1}\frac1{(kN)^2}=1+\tfrac{\pi^2}3h^2,\qquad 1\le\|\xi_h^\circ\|_{-1}^2\le\|\xi_h\|_{-1}^2 .
\]
The norms of $r_h^\circ$ are controlled by the $S_h$ case: the shift $\EE{-h/2}$ is an isometry of $L^2$ that commutes with $\Delta_h^\circ$, so Steps 2 and 3 apply to $\EE{h/2}r_h=f_h\in S_h$ and give
\[
|1-2a|\,\|r_h\|_0\le\|r_h^\pm\|_0\le\|r_h\|_0,\qquad C_a\|r_h\|_0\le\|r_h^\star\|_0\le\|r_h\|_0 .
\]

\step{the space $T_h$: conclusion.} The upper bounds follow from the orthogonal decomposition and the previous estimates:
\[
\|\psi_h^\circ\|_{-1}^2=|c|^2\|\xi_h^\circ\|_{-1}^2+4\pi^2\|r_h^\circ\|_0^2\le|c|^2\|\xi_h\|_{-1}^2+4\pi^2\|r_h\|_0^2=\|\psi_h\|_{-1}^2,\qquad\circ\in\{+,-,\star\}.
\]
For the lower bound we use $\|\xi_h^\star\|_{-1}\ge1$ and the lower bound for $r_h^\star$:
\begin{align*}
\|\psi_h^\star\|_{-1}^2&\ge|c|^2+4\pi^2C_a^2\|r_h\|_0^2\\
&\ge C_a^2\Big(|c|^2\big(1+\tfrac{\pi^2}3h^2\big)+4\pi^2\|r_h\|_0^2\Big)=C_a^2\|\psi_h\|_{-1}^2 .
\end{align*}
In the second line we have used that $C_a^2(1+\frac{\pi^2}3h^2)\le1$, which holds because $C_a^2\le\frac23$ and $h\le\frac15$:
\[
C_a^2\big(1+\tfrac{\pi^2}3h^2\big)\le\tfrac23\big(1+\tfrac{\pi^2}{75}\big)<1 .
\]
The lower bound for $\psi_h^\pm$ is obtained in the same way, with $\|\xi_h^\pm\|_{-1}\ge1$ and the lower bound for $r_h^\pm$:
\begin{align*}
\|\psi_h^\pm\|_{-1}^2&\ge|c|^2+4\pi^2(1-2a)^2\|r_h\|_0^2\\
&\ge\frac{(1-2a)^2}{1+\pi^2/75}\Big(|c|^2\big(1+\tfrac{\pi^2}3h^2\big)+4\pi^2\|r_h\|_0^2\Big)=\frac{(1-2a)^2}{1+\pi^2/75}\,\|\psi_h\|_{-1}^2 ,
\end{align*}
since $(1-2a)^2\le1$ and $1+\frac{\pi^2}3h^2\le1+\frac{\pi^2}{75}$.
\end{proof}

\section{Expansion of the approximation operators: proof of Theorem \ref{th:expDh}}\label{app:expDh}

We prove Theorem \ref{th:expDh} for completeness; its sources are discussed after its statement. Everything is computed in Fourier variables with the formulas for $\Eh$ and $\Dh$ of Lemma \ref{lemma:aliasing}. For $n\in\LambdaN$ and $k\ne0$ the coefficient of $e_{n+kN}$ in $\Dh\eta-\Fh\eta$ (with $\Fh$ as in \eqref{eq:def:Fh}), respectively in $\HH\DD_{-r}(\Eh-\Fh)\eta$, is a Fourier coefficient of $\eta$ (of $\DD_{-r}\eta$ in the second case) times a function of
\[
x:=\frac{nh}k=\frac{n}{kN}\in[-\tfrac12,\tfrac12] .
\]
Expanding that function in Taylor series at $x=0$, each power $x^\ell=h^\ell(2\pi\imath n)^\ell(2\pi\imath k)^{-\ell}$ splits into $(2\pi\imath n)^\ell$, a derivative acting on $\eta$, and $(2\pi\imath k)^{-\ell}$, which, summed over $k$ against $e_{kN}$, gives a train. Recall the trains and the Dirac comb \eqref{eq:comb},
\begin{equation}\label{eq:app:trains}
\begin{gathered}
b_\ell^h=(-1)^{\ell+1}\sum_{k\ne0}\frac{(-1)^k}{(2\pi\imath k)^\ell}\,e_{kN},\qquad
c_\ell^h=(-1)^{\ell+1}\sum_{k\ne0}\frac{\mathrm{sign}(k)}{(2\pi\imath k)^\ell}\,e_{kN},\\
\xi_h=h\sumN i\delta_i=\sum_{k\in\Z}e_{kN}=\Eh e_0,
\end{gathered}
\end{equation}
and that $\mathrm{sign}(n+kN)=\mathrm{sign}(k)$ for $n\in\LambdaN$ and $k\ne0$. The remainders of the Taylor expansions are controlled by the following lemma.

\begin{lemma}[remainder]\label{lemma:app:rem}
Let $m\ge0$ and let $\{\alpha_k\}_{k\ne0}$ be a family of functions satisfying 
\[ 
\alpha_k:[-\tfrac12,\tfrac12]\to\C,\quad |\alpha_k(x)|\le C_\alpha|x|^{m+1}
\] 
with $C_\alpha$ independent of $k$.
Then
\[
\mathcal R\eta:=\sum_{n\in\LambdaN}\sum_{k\ne0}\alpha_k\Big(\frac{nh}k\Big)\widehat\eta(n)\,e_{n+kN}
\]
satisfies, for $0\le t<m+\frac12$,
\[
\|\mathcal R\eta\|_t\le Ch^{m+1-t}\|\Fh\eta\|_{m+1},
\]
with $C$ depending only on $C_\alpha$, $m$ and $t$.
\end{lemma}

\begin{proof}
The functions $e_{n+kN}$ are orthogonal in every $H^t$, and 
\[
|n+kN|=N|k+nh|\le N(|k|+\tfrac12)\le\tfrac32N|k|.
\] 
Hence
\begin{align*}
\|\mathcal R\eta\|_t^2
&\le \sum_{n\in\LambdaN}\sum_{k\ne0}\left|\alpha_k\Big(\frac{nh}k\Big)\right|^2 |n+kN|^{2t}|\widehat\eta(n)|^2
\le
\sum_{n\in\LambdaN}\sum_{k\ne0}C_\alpha^2\Big|\frac{nh}k\Big|^{2m+2}\big(\tfrac32N|k|\big)^{2t}|\widehat\eta(n)|^2\\
&=\big(\tfrac32\big)^{2t}C_\alpha^2\,h^{2(m+1-t)}\Big(\sum_{k\ne0}|k|^{-2(m+1-t)}\Big)\sum_{n\in\LambdaN}|n|^{2m+2}|\widehat\eta(n)|^2 .
\end{align*}
The series in $k$ converges because $2(m+1-t)>1$, and the last sum is bounded by $\|\Fh\eta\|_{m+1}^2$.
\end{proof}

In what follows $m\ge1$ and $t\in\{0,1\}$, so that $t<m+\frac12$ and the lemma bounds the norm $\|\cdot\|_h$ of \eqref{eq:hnorm}.

For $0\ne n\in\LambdaN$ and $k\ne0$, the coefficients of $\Dh-\Fh$ and of $\HH\DD_{-r}(\Eh-\Fh)$ are of the form $(-1)^k\frac n{n+kN}$ and $\mathrm{sign}(k)\big(\frac n{n+kN}\big)^r$, respectively. The next lemma expands both.

\begin{lemma}[the basic expansion]\label{lemma:app:T}
Let $1\le r\le m$ and
\[
\mathcal T_r\zeta:=\sum_{n\in\LambdaN}\sum_{k\ne0}\mathrm{sign}(k)\Big(\frac n{n+kN}\Big)^r\widehat\zeta(n)\,e_{n+kN}.
\]
Then
\begin{equation}\label{eq:app:T}
\mathcal T_r\zeta=(-1)^{r+1}\sum_{j=r}^m\binom{j-1}{j-r}h^j\,\bs c_j^h\DD^j\Fh\zeta+\mathcal R_{m,r}\zeta,
\end{equation}
where $\mathcal R_{m,r}\zeta$ only contains the frequencies $n+kN$ with $0\ne n\in\LambdaN$, $k\ne0$, and
\begin{equation}\label{eq:app:Tbound}
\|\mathcal R_{m,r}\zeta\|_t\le Ch^{m+1-t}\|\Fh\zeta\|_{m+1},\qquad t=0,1 .
\end{equation}
Moreover,
\begin{equation}\label{eq:app:Dh}
\Dh\eta-\Fh\eta=\sum_{\ell=1}^mh^\ell\,\bs b_\ell^h\DD^\ell\Fh\eta+\mathcal R_h^m\eta,
\end{equation}
where $\mathcal R_h^m\eta$ has the same two properties.
\end{lemma}

\begin{proof}
Both sides of \eqref{eq:app:T} only depend on $\Fh\zeta$, and the mode $n=0$ contributes neither to $\mathcal T_r\zeta$ nor to $\DD^j\Fh\zeta$; it suffices to consider $\zeta=e_n$, $0\ne n\in\LambdaN$.

\proofstep{The binomial series.} With $x=\frac{nh}k\in[-\frac12,\frac12]$ we have $\frac n{n+kN}=\frac x{1+x}$, and, by the binomial series of $(1+x)^{-r}$,
\[
\Big(\frac x{1+x}\Big)^r=\sum_{j=r}^m(-1)^{j-r}\binom{j-1}{j-r}x^j+\rho_{m,r}(x),\qquad|\rho_{m,r}(x)|\le C_{m,r}|x|^{m+1}\quad(|x|\le\tfrac12).
\]

\proofstep{The modes.} Writing
\[
x^j=h^j(2\pi\imath n)^j(2\pi\imath k)^{-j}
\]
and using $e_ne_{kN}=e_{n+kN}$ and \eqref{eq:app:trains},
\begin{align*}
\mathcal T_re_n&=\sum_{j=r}^m(-1)^{j-r}\binom{j-1}{j-r}h^j\,(2\pi\imath n)^j\,e_n\sum_{k\ne0}\frac{\mathrm{sign}(k)}{(2\pi\imath k)^j}e_{kN}+\sum_{k\ne0}\mathrm{sign}(k)\,\rho_{m,r}\Big(\frac{nh}k\Big)e_{n+kN}\\
&=(-1)^{r+1}\sum_{j=r}^m\binom{j-1}{j-r}h^j\,c_j^h\,\DD^je_n+\sum_{k\ne0}\mathrm{sign}(k)\,\rho_{m,r}\Big(\frac{nh}k\Big)e_{n+kN},
\end{align*}
since $(2\pi\imath n)^je_n=\DD^je_n$ and $(-1)^{j-r}(-1)^{j+1}=(-1)^{r+1}$. This is \eqref{eq:app:T} for $\zeta=e_n$, with
\[
\mathcal R_{m,r}\zeta:=\sum_{0\ne n\in\LambdaN}\sum_{k\ne0}\mathrm{sign}(k)\,\rho_{m,r}\Big(\frac{nh}k\Big)\,\widehat\zeta(n)\,e_{n+kN}.
\]

\proofstep{The bound.} The bound \eqref{eq:app:Tbound} is Lemma \ref{lemma:app:rem} with $\alpha_k=\mathrm{sign}(k)\rho_{m,r}$, since $t\in\{0,1\}$ and $m\ge1$.

\proofstep{The operator $\Dh$.} By Lemma \ref{lemma:aliasing}, the coefficient of $e_{n+kN}$ in $\Dh\eta-\Fh\eta$ is $(-1)^k\frac n{n+kN}\,\widehat\eta(n)$ for $k\ne0$ and $0$ for $k=0$. This is the computation above with $r=1$ and $(-1)^k$ in place of $\mathrm{sign}(k)$. By \eqref{eq:app:trains}, the trains change accordingly:
\[
\sum_{k\ne0}\frac{(-1)^k}{(2\pi\imath k)^\ell}\,e_{kN}=(-1)^{\ell+1}b_\ell^h\qquad\text{in place of}\qquad\sum_{k\ne0}\frac{\mathrm{sign}(k)}{(2\pi\imath k)^\ell}\,e_{kN}=(-1)^{\ell+1}c_\ell^h .
\]
For $r=1$ the binomial coefficients equal $1$ and $(-1)^{r+1}=1$. Hence \eqref{eq:app:T} becomes \eqref{eq:app:Dh}, with the remainder
\[
\mathcal R_h^m\eta:=\sum_{0\ne n\in\LambdaN}\sum_{k\ne0}(-1)^k\rho_{m,1}\Big(\frac{nh}k\Big)\widehat\eta(n)\,e_{n+kN}.
\]
Lemma \ref{lemma:app:rem} with $\alpha_k=(-1)^k\rho_{m,1}$ bounds it.
\end{proof}

\begin{lemma}[the operators $\HH\DD_{-r}\Eh$]\label{lemma:app:HDr}
For $1\le r\le m$,
\begin{equation}\label{eq:app:HDr}
\HH\DD_{-r}(\Eh-\Fh)\eta=(-1)^{r+1}\sum_{j=r}^mh^j\binom{j-1}{j-r}\bs c_j^h\DD^{j-r}\Fh\eta+\mathcal R_{m,r}\DD_{-r}\eta,
\end{equation}
with $\mathcal R_{m,r}$ as in Lemma \ref{lemma:app:T}, and
\begin{equation}\label{eq:app:HDrbound}
\|\mathcal R_{m,r}\DD_{-r}\eta\|_t\le Ch^{m+1-t}\|\eta\|_{m+1-r},\qquad t=0,1 .
\end{equation}
\end{lemma}

\begin{proof}
We write the operator in terms of $\mathcal T_r$ and apply Lemma \ref{lemma:app:T}.

\proofstep{The coefficients.} By Lemma \ref{lemma:aliasing} and $\mathrm{sign}(n+kN)=\mathrm{sign}(k)$, the coefficient of $e_{n+kN}$, $k\ne0$, in $\HH\DD_{-r}(\Eh-\Fh)\eta$ is
\[
\frac{\mathrm{sign}(k)}{(2\pi\imath(n+kN))^r}\,\widehat\eta(n)=
\begin{cases}
\mathrm{sign}(k)\Big(\dfrac n{n+kN}\Big)^r\widehat{\DD_{-r}\eta}(n),& n\ne0,\\[3mm]
h^r\,\dfrac{\mathrm{sign}(k)}{(2\pi\imath k)^r}\,\widehat\eta(0),& n=0,
\end{cases}
\]
that is, by \eqref{eq:app:trains},
\[
\HH\DD_{-r}(\Eh-\Fh)\eta=\mathcal T_r(\DD_{-r}\eta)+(-1)^{r+1}h^r\,\widehat\eta(0)\,c_r^h .
\]

\proofstep{The term $j=r$.} By \eqref{eq:app:T} with $\zeta=\DD_{-r}\eta$,
\[
\mathcal T_r(\DD_{-r}\eta)=(-1)^{r+1}\sum_{j=r}^mh^j\binom{j-1}{j-r}\bs c_j^h\DD^j\DD_{-r}\Fh\eta+\mathcal R_{m,r}\DD_{-r}\eta .
\]
Now $\DD^j\DD_{-r}=\DD^{j-r}(\II-\JJ)$, and $\DD^{j-r}\JJ=0$ for $j>r$. Hence only the term $j=r$ differs from the one in \eqref{eq:app:HDr}: it is $\DD^r\DD_{-r}\Fh\eta=\Fh\eta-\widehat\eta(0)$, and it combines with the mode $n=0$,
\[
(-1)^{r+1}h^r\,c_r^h\big(\Fh\eta-\widehat\eta(0)\big)+(-1)^{r+1}h^r\,\widehat\eta(0)\,c_r^h=(-1)^{r+1}h^r\,c_r^h\,\Fh\eta .
\]
This is \eqref{eq:app:HDr}.

\proofstep{The bound.} By \eqref{eq:app:Tbound}, $\|\mathcal R_{m,r}\DD_{-r}\eta\|_t\le Ch^{m+1-t}\|\Fh\DD_{-r}\eta\|_{m+1}\le Ch^{m+1-t}\|\eta\|_{m+1-r}$.
\end{proof}

\begin{lemma}[from $\Eh$ to $\Dh$]\label{lemma:app:shift}
For every $\eta$,
\begin{equation}\label{eq:app:shift}
\EE{h/2}\Eh\EE{-h/2}\DD\eta=\DD\Dh\eta .
\end{equation}
Moreover, for a multiplication by an $h$-periodic function $c$, $\EE{h/2}\bs c\,\EE{-h/2}$ is the multiplication by $c(\cdot-\frac h2)$; in particular $\EE{h/2}\bs c_j^h\EE{-h/2}=\widetilde{\bs c}_j^h$.
\end{lemma}

\begin{proof}
Both sides only depend on $\Fh\eta$, so it suffices to check the identity on $e_n$, $n\in\LambdaN$; recall that $e_{-n}(\frac h2)\,e_{n+kN}(\frac h2)=(-1)^k$.

\proofstep{The identity.} Since  $\DD e_0=0$ and $\Dh e_0=e_0$ it suffices to check the identity for $n\ne0$:
\[
\begin{aligned}
\EE{h/2}\Eh\EE{-h/2}\DD e_n&=\sum_{k\in\Z}e_{-(n+kN)}(\tfrac h2)\,e_n(\tfrac h2)\,2\pi\imath n\,e_{n+kN}\\
&=\sum_{k\in\Z}2\pi\imath(n+kN)\,\frac{(-1)^kn}{n+kN}\,e_{n+kN}=\DD\Dh e_n .
\end{aligned}
\]

\proofstep{The trains.} Finally, 
\[
\big(\EE{h/2}(c\,\EE{-h/2}u)\big)(t)=c(t-\frac h2)\,u(t), \qquad c_j^h(\cdot-\frac h2)=c_j^h(\cdot+\frac h2)=\widetilde c_j^h
\]
 because $c_j^h$ is $h$-periodic.
\end{proof}

\begin{proof}[Proof of Theorem \ref{th:expDh}]
The three items are proved in turn; \ref{item:th:expDh:b} and \ref{item:th:expDh:c} use the expansion $\AA_m:=\sum_{r=1}^m\bs a_r\HH\DD_{-r}$ of $\AA$, so that $\AA-\AA_m\in\PDO(-m-1)$ by \eqref{eq:logclass}.

\proofstep{Proof of \ref{item:th:expDh:a}.} It is \eqref{eq:app:Dh}, with the bound of Lemma \ref{lemma:app:T} for $t=0,1$ and $\|\Fh\eta\|_{m+1}\le\|\eta\|_{m+1}$.

\proofstep{Proof of \ref{item:th:expDh:b}.} We split
\[
\mathcal S^h_{m,\AA}=(\AA-\AA_m)(\Fh-\Eh)+\Big[\AA_m(\Fh-\Eh)-\sum_{\ell=1}^mh^\ell\bs c_\ell^h\LA\ell\Fh\Big].
\]
By \eqref{eq:app:HDr} and \eqref{eq:LA}, and since multiplication operators commute,
\begin{align*}
\AA_m(\Fh-\Eh)\eta&=-\sum_{r=1}^m\bs a_r\mathcal R_{m,r}\DD_{-r}\eta-\sum_{r=1}^m\sum_{j=r}^m(-1)^{r+1}h^j\binom{j-1}{j-r}\bs a_r\bs c_j^h\DD^{j-r}\Fh\eta,\\
\sum_{\ell=1}^mh^\ell\bs c_\ell^h\LA\ell\Fh\eta&=\sum_{\ell=1}^m\sum_{r=1}^\ell(-1)^rh^\ell\binom{\ell-1}{\ell-r}\bs a_r\bs c_\ell^h\DD^{\ell-r}\Fh\eta .
\end{align*}
The two double sums run over the same pairs $1\le r\le j\le m$ and cancel, so the bracket equals $-\sum_{r=1}^m\bs a_r\mathcal R_{m,r}\DD_{-r}$. Since the multiplications by $a_r\in\Dcal$ are bounded in $H^0$ and $H^1$, \eqref{eq:app:HDrbound} gives
\[
\Big\|\sum_{r=1}^m\bs a_r\mathcal R_{m,r}\DD_{-r}\eta\Big\|_h\le Ch^{m+1}\|\eta\|_m .
\]
For the first term we use $\AA-\AA_m\in\PDO(-m-1)$ and Lemma \ref{lemma:approx}, with the estimates for $\Fh$ and $\Eh$ for $t=0$ and $s=t'-m-1\le-1$:
\[
\|(\AA-\AA_m)(\Fh-\Eh)\eta\|_{t'}\le C\|(\Fh-\Eh)\eta\|_{t'-m-1}\le Ch^{m+1-t'}\|\eta\|_0,\qquad t'=0,1 .
\]
With the previous bound, this gives the bound of $\mathcal S^h_{m,\AA}$ in \ref{item:th:expDh:b}.

\proofstep{Proof of \ref{item:th:expDh:c}, the conjugate identity.} The operators $\DD$ and $\Fh$ commute with the shifts, so that $\DD\Fh\eta=\EE{h/2}\Fh\EE{-h/2}\DD\eta$. Subtracting this from the second identity of \eqref{eq:app:shift},
\[
\DD(\Dh-\Fh)\eta=\EE{h/2}(\Eh-\Fh)\EE{-h/2}\DD\eta .
\]
The operator $\HH\DD_{-r}$ also commutes with the shifts. We apply it to this identity and use \eqref{eq:app:HDr} with $\EE{-h/2}\DD\eta$ in place of $\eta$:
\[
\HH\DD_{-r}\DD(\Dh-\Fh)\eta=\EE{h/2}\Big[(-1)^{r+1}\sum_{j=r}^mh^j\binom{j-1}{j-r}\bs c_j^h\DD^{j-r}\Fh\EE{-h/2}\DD\eta+\mathcal R_{m,r}\DD_{-r}\EE{-h/2}\DD\eta\Big].
\]
In each term of the sum, $\DD^{j-r}\Fh$ commutes with $\EE{-h/2}$, and $\EE{h/2}\bs c_j^h\EE{-h/2}=\widetilde{\bs c}_j^h$ by Lemma \ref{lemma:app:shift}. Hence
\begin{multline*}
\HH\DD_{-r}\DD(\Dh-\Fh)\eta=(-1)^{r+1}\sum_{j=r}^mh^j\binom{j-1}{j-r}\widetilde{\bs c}_j^h\DD^{j+1-r}\Fh\eta+\widetilde{\mathcal R}_{m,r}\eta\\
\widetilde{\mathcal R}_{m,r}:=\EE{h/2}\mathcal R_{m,r}\DD_{-r}\EE{-h/2}\DD .
\end{multline*}
The shifts are isometries in every $H^t$. Therefore, by \eqref{eq:app:HDrbound},
\[
\|\widetilde{\mathcal R}_{m,r}\eta\|_t\le Ch^{m+1-t}\|\DD\eta\|_{m+1-r}\le Ch^{m+1-t}\|\eta\|_{m+1},\qquad t=0,1 .
\]

\proofstep{Proof of \ref{item:th:expDh:c}, the cancellation.} We split
\[
\mathcal S'^h_{m,\AA}=(\AA-\AA_m)\DD(\Fh-\Dh)+\Big[\AA_m\DD(\Fh-\Dh)-\sum_{\ell=1}^mh^\ell\widetilde{\bs c}_\ell^h\LA\ell\DD\Fh\Big].
\]
By the previous paragraph and \eqref{eq:LA},
\begin{align*}
\AA_m\DD(\Fh-\Dh)\eta&=-\sum_{r=1}^m\bs a_r\widetilde{\mathcal R}_{m,r}\eta-\sum_{r=1}^m\sum_{j=r}^m(-1)^{r+1}h^j\binom{j-1}{j-r}\bs a_r\widetilde{\bs c}_j^h\DD^{j-r}\DD\Fh\eta,\\
\sum_{\ell=1}^mh^\ell\widetilde{\bs c}_\ell^h\LA\ell\DD\Fh\eta&=\sum_{\ell=1}^m\sum_{r=1}^\ell(-1)^rh^\ell\binom{\ell-1}{\ell-r}\bs a_r\widetilde{\bs c}_\ell^h\DD^{\ell-r}\DD\Fh\eta .
\end{align*}
These are the two double sums of \ref{item:th:expDh:b} with $\bs c_j^h$ replaced by $\widetilde{\bs c}_j^h$ and $\DD^{j-r}$ by $\DD^{j-r}\DD$. They run over the same pairs $1\le r\le j\le m$, with opposite signs, and cancel. Hence
\[
\mathcal S'^h_{m,\AA}=(\AA-\AA_m)\DD(\Fh-\Dh)-\sum_{r=1}^m\bs a_r\widetilde{\mathcal R}_{m,r},
\]
and, by the bound of the previous paragraph,
\[
\Big\|\sum_{r=1}^m\bs a_r\widetilde{\mathcal R}_{m,r}\eta\Big\|_h\le Ch^{m+1}\|\eta\|_{m+1} .
\]

\proofstep{Proof of \ref{item:th:expDh:c}, the remaining term.} Lemma \ref{lemma:approx}, with the estimates for $\Fh$ and $\Dh$ for $t=1$ and $s=t'-m\le0$, gives
\[
\|(\AA-\AA_m)\DD(\Fh-\Dh)\eta\|_{t'}\le C\|(\Fh-\Dh)\eta\|_{t'-m}\le Ch^{m+1-t'}\|\eta\|_1,\qquad t'=0,1 .
\]
With the previous paragraph, this gives the bound of $\mathcal S'^h_{m,\AA}$ in \ref{item:th:expDh:c}.
\end{proof}

\chapter*{Declarations}
\addcontentsline{toc}{chapter}{Declarations}

\paragraph{Funding.}
The first author is partially supported by the project
``T\'ecnicas innovadoras para la resoluci\'on de problemas evolutivos'',
grant PID2022-136441NB-I00, funded by MCIN/\allowbreak AEI/\allowbreak 10.13039/\allowbreak 501100011033
(Ministerio de Ciencia e Innovaci\'on, Government of Spain), and by the project
``Adquisici\'on de conocimiento y miner\'{\i}a de datos, funciones especiales y
m\'etodos num\'ericos avanzados'' of Universidad P\'ublica de Navarra.

\chapter*{Postscript: the history of this work}
\phantomsection\label{sec:postscript}
\addcontentsline{toc}{chapter}{Postscript: the history of this work}

\noindent\emph{This postscript is written by the first author alone, and in the first person. Everything said here, including the accuracy of what I remember, is my sole responsibility.}

\vspace{9\baselineskip}

The ideas in this text are older than the method, and most of them are Javier's. The strategy of Chapter \ref{part:analysis}---combining consistency expansions with stability to obtain asymptotic expansions of the error---was already in his PhD thesis \cite{Sayas:1994,CrSa:1998} for Symm's equation and Galerkin methods. It returned in Ricardo Celorrio's thesis, which he supervised, for collocation methods with logarithmic singularities \cite{Celorrio:1997,CeSa:1999,CeSa:2001}, already in the form of an inf-sup condition, and it was heavily used in my own thesis \cite{Dominguez:2000}, also under his supervision, and in the papers that followed, for spline Petrov--Galerkin and qualocation methods \cite{DoSa:2001a,DoSa:2003}.

At the heart of our consistency analysis is $\Dh$, the Sobolev-optimal projection onto periodic splines, and in particular onto the piecewise constant functions $S_h$. It had appeared earlier in Arnold's spline-trigonometric Petrov--Galerkin method \cite{Arnold:1983}, but it became our own keystone during my thesis, where it replaced the interpolation operator we had used until then \cite{DoSa:2001a}. Around the same time, Javier and I built on our own a subalgebra of periodic integral operators covering the Helmholtz equations, before discovering in Saranen and Vainikko's book \cite{SaVa:2002} a framework that was both older and more general. Those two expansions---for $\Dh$ and for the pseudodifferential operator---paired with stability became our shared machinery, not merely to justify Richardson extrapolation, but to determine the error and prove convergence in strong norms via inverse inequalities, just as we do in Section \ref{sec:conv}. As for the companion grids shifted by $\pm\frac h6$, they came to us from qualocation \cite{Sloan:1988,SlWe:1989,ChSl:1990,Sloan:2000} and from the fully discrete quadrature methods of Sloan and Burn \cite{SlBu:1992} and Saranen, Schroderus and Sloan \cite{SaSl:1992,SaSc:1993}. Sloan and Burn replace the logarithmic integral by the trapezoidal rule, which amounts to taking Dirac deltas as trial functions, and the outer integral by a quadrature rule designed with the Fourier arguments of qualocation: with a single node at a fraction $\xi$ of the mesh size, the method is collocation at shifted points, unstable for $\xi=\frac12$, of order one otherwise, and of order two for $\xi=\frac16$ (or $\frac56$) only; with the two nodes $\frac16$ and $\frac56$ it is of order three. Their explanation of the virtue of $\frac16$ is the one of Section \ref{sec:cons:cancel}: these are the zeros of the periodic logarithm. From there the shift by $\frac h6$ passed into my thesis, and later into our delta methods.

Dirac deltas as trial functions entered our work in \cite{CeDoSa:2002}, together with the matching projection $\Eh$, and grew into the delta-spline and delta-delta methods of \cite{RaSa:2008,DoRaSa:2008} with Mar\'ia-Luisa Rap\'un, another of Javier's students, for Helmholtz transmission problems. Years later, with Sijiang Lu, his student in Delaware, all the pieces came together: first the second-order fully discrete Calder\'on calculus \cite{DoLuSa:2014a}, and then the third-order deltaBEM \cite{DoLuSa:2014b}, with two companion grids at $\pm\frac h6$ serving every Helmholtz equation at once, though without a proof for order three. The same scheme was soon implemented for the elastic wave (Navier) equation with Tonatiuh S\'anchez-Vizuet, also his student \cite{DoSaSa:2015}---again without proofs, in the setting where the Hilbert transform appears and $a=\frac56$ is required.

The analysis was our plan for the years that followed. Between 2016 and 2019 Javier and I wrote a set of lecture notes, \emph{A theory for deltaBEM}, where the consistency theory, the error expansions and most of what is now Chapter \ref{part:analysis} took shape. Stability was probably the most unfinished piece, and it was the goal of my last visit to Delaware, in the first week of February 2019, but by then everything had changed. In August 2018 Javier had received a diagnosis none of us expected and that left us devastated. The first steps towards the inf-sup conditions for $\VV$ and $\WW$ date from that visit: they were taken at a table in a cafeteria in Delaware, playing with Mathematica on my laptop around the terrible function $F(a,x)$ of Appendix \ref{app:F}---in those days before AI, symbolic processors were what we questioned, probed and checked against---trying to find a proof we could no longer work through together. What strength he had left was going to his students, to see their theses finished, and I spent most of that week helping with everyday things and with the obstacles his illness put in his way. Javier---Francisco or Pancho for those who knew him in the United States---passed away in early April 2019, two months later, at the age of fifty, surrounded by friends and colleagues from the States and from Spain who chose to stay with him until the end. The notes, nearly complete but far from finished, stayed in a drawer for six years. What had been a project involving several people, led by Javier, fell apart, and I was left facing a manuscript of this size that I felt I could not carry alone. Having worked alongside him on this line for nearly twenty years, since that very first error expansion, I always felt it as something unfinished between us---a debt I could not leave unpaid.

The push to return to it came from Catalin ``Cat'' Turc, whom I had met in 2012 at a meeting in Banff organized by Javier. Cat saw the potential of deltaBEM perhaps more clearly than I did: a third-order method, simple to code, and a complete discretization with no further quadrature to choose. We have worked together closely in recent years, and it was deltaBEM itself that brought me back to the drawer. Cat implemented the single layer operator for three-dimensional axisymmetric domains, and in our forthcoming paper extending the method to that setting \cite{DoTu:2026} the two-dimensional theory was needed and did not exist in print. That was what finally made me open the notes again. The task was to merge three versions of the draft, close the stability argument, hunt down the errata a manuscript of this length accumulates, and write every proof in full. Working on a text that had been ours without Javier on the other side of the table was strange, and I could not have finished it alone without the help of large language models---Claude (Anthropic) in particular---to organize the old drafts, put them into English, check old and new proofs, and test the codes for the experiments. In this final round the stability theory could even be extended to operators we had left aside in the notes, such as $\WW+\bs\vartheta$, which \fm{BW-N} and the Burton--Miller formulations need.

I miss Javier, as does almost everyone lucky enough to have known him, for many reasons, personal and professional: no one has influenced me more as a mathematician, and few have as a person. Among the professional reasons is wondering what he would have made of this intensive use of artificial intelligence, and of the upheaval---crisis or revolution---it brings to mathematics. It would have surprised him too, though not as much as almost all of our community: AI was never among the many fields he worked on in a life cut far too short, yet he had already taught a course on neural networks back in 2007, a small sign of his foresight. Would he have embraced it without reserve? Would he have used it to test conjectures numerically, or as a sparring partner for proofs? What I am certain of is that he would never have let a single line stand that he had not read, reread and questioned to exhaustion. That is what I tried to do here, as if he were still looking over my shoulder.

I chose to publish the complete text with all the proofs, because that is what our notes were meant to be. A shorter journal version may follow, and a companion paper on singular integral equations and elasticity is the next step; the notes already contain the consistency expansions for the Hilbert transform itself, which that paper needs for the Navier equations, and which are left out of a text centered on the Helmholtz equation. In a sense, this work closes a line of research that Javier opened with his thesis and pursued until the end, from the error expansions of 1994 to deltaBEM: the same question asked of better and better methods, each rigorously analyzed and carefully implemented. The deltaBEM suite \cite{deltaBEM2019}, built by Javier with his students and collaborators, is part of that legacy; it is what put the method in other people's hands. The package accompanying this text \cite{deltaBEM2027} grows out of it, and is my way of keeping that legacy alive.

Javier did not live to see this project finished. It could not be otherwise: this text is dedicated to his memory.

\begin{flushright}
vD \\
Zaragoza/Tudela de Navarra, Spain \\
December 2026
\end{flushright}

\cleardoublepage\phantomsection\addcontentsline{toc}{chapter}{References}
\bibliographystyle{abbrv}
\bibliography{referencesCombined}

\end{document}